\ifdefined\XeTeXversion\else
  \ifdefined\pdfoutput\pdfoutput=1\relax\fi
\fi
\documentclass[11pt]{article}
\usepackage[T1]{fontenc}
\usepackage{lmodern}
\usepackage[margin=0.95in,a4paper]{geometry}
\usepackage{amsmath,amssymb,amsthm,mathrsfs,enumitem,microtype}
\usepackage[dvipsnames]{xcolor}
\usepackage{tikz}
\usetikzlibrary{arrows.meta}
\usepackage[colorlinks=true,linkcolor=MidnightBlue,citecolor=MidnightBlue,urlcolor=MidnightBlue]{hyperref}
\hypersetup{pdftitle={The Geometry of Exact Recovery in Belief Propagation},pdfauthor={Yusuke Watanabe}}
\newtheorem{theorem}{Theorem}
\newtheorem*{application}{Application}
\newtheorem*{comparison}{Comparison theorem}
\newtheorem{proposition}{Proposition}[section]
\newtheorem{lemma}[proposition]{Lemma}
\newtheorem{corollary}[proposition]{Corollary}
\theoremstyle{definition}
\newtheorem{definition}[proposition]{Definition}
\newtheorem{example}[proposition]{Example}
\theoremstyle{remark}
\newtheorem{remark}[proposition]{Remark}
\title{The Geometry of Exact Recovery\\in Belief Propagation}
\author{Yusuke Watanabe}
\date{}
\begin{document}
\maketitle
\begin{abstract}
Which data from belief propagation determine the exact partition
function?  Consider a $q$-state pair model on a finite connected
loopless multigraph $H$ with generic complex weights.  Let $A_m$ be
the mean partition function of a labelled $m$-sheeted cover, with
$A_1=Z_H$.  We prove that finitely many ratios $A_m/Z_H$ at fixed
weights recover $Z_H$ and all $A_m$ rationally.  The smallest sufficient
cutoff remains open in general.  For a graph with one cycle it is
$q+2$ sheets.  The two-sheet ratio and its
vertex-field derivatives through order three (four with parallel edges)
recover every configuration weight.  The ratios arise when a generic extra
edge degenerates to rank one.  At every positive integer exponent the
resonance image of the vanishing classes is exactly the kernel of the
linear form that reads cover averages.  The ratios determine the
unordered Bethe values at all admissible complex fixed points.
These values in turn determine all $A_m$ if
deleting any vertex of degree at least five from the $2$-core leaves
at most one tree component.  This includes all graphs of cycle
rank two.
For real Ising models, inserting endpoint indicators into the same
quotient lines gives a decomposition of the Bethe error.

\end{abstract}
{\small\tableofcontents}
\clearpage
\section{Introduction}\label{sec:introduction}

Let $H$ be a finite connected loopless multigraph whose parallel edges are
distinct factors, with a pair model of $q\ge2$ states: vertex weights
$\phi_v$ and invertible edge matrices $W_e$
(Definition~\ref{def:model-pair}).  Write $b=|E(H)|$, $n=q-1$,
$\nu=b-|V(H)|+1$, and call a statement \emph{generic} if it holds on a
nonempty Zariski open subset of the complex weight space.  For generic
weights the sum-product equations have exactly $N=N_q(H)$ simple
\emph{admissible} complex roots, at which every belief can be normalized
(Definition~\ref{def:model-admissible}); $N_q(H)$ is a state sum over edge
labellings (Proposition~\ref{prop:model-degree}), and for $q=2$ it is the
count of~\cite[Thm.~1.1]{Degree}.  A root $p$ carries its \emph{Bethe
value} $c_p$, the Bethe partition function at $p$ with its absolute scale.
Let $A_m$ be the partition function of a labelled $m$-sheeted cover of $H$
averaged over independent uniform permutations on the edges, so that
$A_1=Z_H$, and put $r_m=A_m/Z_H$ and $F_{\rm cov}=\mathbb C(A_m:m\ge1)$.
We ask which finite parts of the BP solution set determine $Z_H$, and the
whole sequence $(A_m)_{m\ge1}$, exactly at one fixed point of the weights,
and compare two observations of the same model.

\paragraph{Observation I: a rank-one degeneration.}
Here $H=G-e$ for a connected graph $G$ and a non-bridge $e=uv$ whose
interaction is degenerated as $W_e(t)=a_eb_e^{\mathsf T}+tB_e$, the
factors $a_e,b_e$ being absorbed into the weights of $u$ and $v$ at $t=0$.
We retain one quotient line of the exponent-one fibre of $H$ and the images
in it of finitely many marked classes $E_{m-1}(1)$, and from these only
their ratios, the \emph{ratio prefix} $\rho=(r_2,\ldots,r_L)$.  We discard
the labels of the vanishing roots, the normal coordinate $t$ and with it
any scale on the line, the resonance map apart from its image, the deleted
interaction, and the joint law of its endpoints.

\paragraph{Observation II: the unlabelled Bethe values.}
No degeneration is used.  We retain the unordered list of the Bethe values
of all admissible complex roots of $H$, encoded by the coefficients
$\sigma$ of $\chi(X)=\prod_p(X-c_p)$; put
$F=\mathbb C(\operatorname{coeff}\chi)$.  We discard which root has which
value, the beliefs, the messages, the update Jacobians and all derivatives
in the weights.

\paragraph{What is recovered.}
Parts (i)--(iv) concern generic complex weights.
\begin{enumerate}[label=(\roman*), leftmargin=2.2em, itemsep=0pt, topsep=2pt]
\item In Observation~I the resonance image is the kernel of the form that
  reads the cover averages.  The classes $E_0(1)$ and $E_{m-1}(1)$ in
  the quotient line give $r_m$
  (Theorem~\ref{thm:resonance}), and the ratios with $m\le L=2N+bN(2N-1)$
  determine $Z_H$ and every $A_m$ (Theorem~\ref{thm:recovery}).
\item The ratio $r_2$ and all its vertex-field derivatives through order
  three, or through order four with parallel edges, determine every absolute configuration weight
  (Theorem~\ref{thm:jets}).
\item In Observation~II the Bethe values determine $Z_H$ and every $A_m$
  when $H$ is a tree or unicyclic, or when removing any vertex of degree
  at least five from the $2$-core leaves at most one tree component
  (Theorem~\ref{thm:spectral}).  For every $H$ the map from the ratio
  prefix to the Bethe values is dominant of finite degree
  (\hyperref[thm:comparison]{comparison theorem}).
\item The least $m$ such that $r_2,\ldots,r_m$ determine $Z_H$ is $q+2$
  for unicyclic graphs and $N$ for binary models of cycle rank two
  (Section~\ref{sec:thresholds}).
\item For real Ising models an endpoint table at each deletion gives an
  explicit correction to the Bethe error.  These logarithmic corrections
  are all nonnegative exactly for balanced models
  (\hyperref[applic:gap]{application}, Section~\ref{sec:gap}).
\end{enumerate}

\paragraph{What is new.}
Huang's integral~\cite[Prop.~90]{HuangThesis} and the symmetric
projection~\cite[Thm.~42]{HV} compute $A_m$ from the model.  We vary the exponent in the integral to
recover the missing scale from ratios and relate them to the unordered
Bethe values.  The same family carries Observation~II at infinity and
Observation~I at exponent one.  Section~\ref{subsec:intro-related}
compares the results with earlier work.

\subsection{Main results}\label{subsec:intro-observations}

\paragraph{The exponent family.}
In the integral representation of $A_m$, written with the Bethe rational
function $R$, we replace $m$ by an exponent $z$ (Section~\ref{sec:model}).
At $z=\infty$ the fibre of the resulting family of cohomology groups is the
space of functions on the roots.  At a positive integer $z=M$ a horizontal
linear form $\ell^H_M$, the \emph{reading}, satisfies
$\ell^H_M(E_j(M))=A_{M+j}$ on the marked classes with $j\ge0$
(Proposition~\ref{prop:model-reading}).

\paragraph{Theorem~\ref{thm:resonance}: the resonance image.}
Under the degeneration of Observation~I, exactly $N_q(G)-N_q(H)$
admissible roots of $G$ run into the locus where both endpoint factors
vanish (Proposition~\ref{prop:res-lattice}).  At a positive integer
exponent $M$, the residue of the degeneration has
eigenvalue $M$ on the vanishing part and $0$ on the part that survives.
For a vanishing class $k$ we seek a horizontal section of the form
$t^{-M}(k+O(t))$.  The obstruction at order $M$ in the power series
is a linear map $\mathcal R_{e,M}$ from the vanishing space to the
fibre of $H$ (Figure~\ref{fig:intro-resonance}).
For every $M$ this map is the negative transpose of a single map at
exponent zero, under pairings constructed from the degeneration.
Theorem~\ref{thm:resonance} identifies its image for generic weights and
a generic direction of degeneration.  For a non-bridge we obtain
\begin{equation}\label{eq:intro-image}
  \operatorname{im}\mathcal R_{e,M}=\ker\ell^H_M,\qquad
  \operatorname{rank}\mathcal R_{e,M}=N_q(H)-1,
\end{equation}
and for a bridge with $H=H_1\sqcup H_2$ the image is
$\ker\ell^{H_1}_M\otimes\ker\ell^{H_2}_M$.  The rank depends only on the
graph (Corollary~\ref{cor:res-state-sum}); the content of
\eqref{eq:intro-image} is \emph{which} hyperplane occurs.  For a
non-bridge, let $p$ project onto the quotient line at $M=1$.  Then
$r_m=pE_{m-1}(1)/pE_0(1)=A_m(H)/Z_H$ for $m\ge1$
(Corollary~\ref{cor:res-ratios}).  The line has no preferred basis, so it
returns ratios and not $Z_H$.  One further class of period one would
return $Z_H$ \eqref{eq:res-scale}; we do not supply it.

\begin{figure}[tp]
\centering
\begin{tikzpicture}[
  >={Stealth[length=4pt]},
  vtx/.style={circle, fill=black, inner sep=0pt, minimum size=3.5pt},
  absorbed/.style={rectangle, draw=MidnightBlue, fill=MidnightBlue!25,
    inner sep=0pt, minimum size=5pt},
  sp/.style={inner sep=2pt}]
\begin{scope}[shift={(0,0)}]
  \node[vtx, label={[font=\scriptsize]above left:$1$}]  (g1) at (0,1.3) {};
  \node[vtx, label={[font=\scriptsize]above right:$2$}] (g2) at (1.3,1.3) {};
  \node[vtx, label={[font=\scriptsize]below right:$3$}] (g3) at (1.3,0) {};
  \node[vtx, label={[font=\scriptsize]below left:$4$}]  (g4) at (0,0) {};
  \draw (g1)--(g2)--(g3)--(g4)--(g1) (g2)--(g4);
  \draw[very thick, MidnightBlue] (g1) -- node[pos=0.3, above right=-1pt,
    font=\scriptsize] {$e$} (g3);
  \node[font=\small] at (0.65,-0.65) {$G=K_4$};
\end{scope}
\draw[->, thick] (2.0,0.65) -- node[above, font=\scriptsize]
  {$W_e(t)=a_eb_e^{\mathsf T}+tB_e$} node[below, font=\scriptsize]
  {$t\to0$} (5.0,0.65);
\begin{scope}[shift={(5.7,0)}]
  \node[absorbed, label={[font=\scriptsize]above left:$1$}]  (h1) at (0,1.3) {};
  \node[vtx, label={[font=\scriptsize]above right:$2$}] (h2) at (1.3,1.3) {};
  \node[absorbed, label={[font=\scriptsize]below right:$3$}] (h3) at (1.3,0) {};
  \node[vtx, label={[font=\scriptsize]below left:$4$}]  (h4) at (0,0) {};
  \draw (h1)--(h2)--(h3)--(h4)--(h1) (h2)--(h4);
  \node[font=\small] at (0.65,-0.65) {$H=G-e$};
\end{scope}
\node[font=\scriptsize, align=left, anchor=west] at (7.6,0.65)
  {\tikz\node[absorbed]{};\ $a_e$, $b_e$ absorbed\\[1pt]
   into $\phi_1$, $\phi_3$};
\begin{scope}[shift={(0.4,-2.4)}]
  \node[sp] (z0) at (0,0) {$0$};
  \node[sp] (K)  at (1.6,0) {$K_{e,M}$};
  \node[sp] (L)  at (4.2,0) {$L_M|_{t=0}$};
  \node[sp] (Q)  at (6.9,0) {$Q_{H,M}$};
  \node[sp] (z1) at (8.4,0) {$0$};
  \node[sp] (C)  at (9.6,1.0) {$\mathbb C$};
  \draw[->] (z0) -- (K);
  \draw[->] (K) -- (L);
  \draw[->] (L) -- node[above, font=\scriptsize] {$\pi_M$} (Q);
  \draw[->] (Q) -- (z1);
  \draw[->] (Q.north east) to[out=20, in=180]
    node[above, font=\scriptsize] {$\ell^H_M$} (C.west);
  \draw[->, thick, MidnightBlue] (K.south) to[out=-25, in=-155]
    node[below, font=\scriptsize, text=black] {$\mathcal R_{e,M}$} (Q.south);
  \node[font=\tiny, text=black!70] at (1.6,0.45) {$40$};
  \node[font=\tiny, text=black!70] at (4.2,0.45) {$48$};
  \node[font=\tiny, text=black!70] at (6.9,0.45) {$8$};
  \node[font=\scriptsize, align=left, anchor=north west, text width=12.4cm]
    at (-0.2,-1.45)
    {$\dim K_{e,M}=N_q(G)-N_q(H)$ counts the vanishing roots;
     \ $\operatorname{im}\mathcal R_{e,M}=\ker\ell^H_M$ has dimension
     $N_q(H)-1$ (Theorem~\ref{thm:resonance}).\\
     At $M=1$ the quotient map $p$ gives
     $r_m=pE_{m-1}(1)/pE_0(1)$ (Corollary~\ref{cor:res-ratios}).};
\end{scope}
\end{tikzpicture}
\caption{Observation~I on the running example.  The edge $e=13$ of $K_4$ is
degenerated to rank one and its endpoint factors are absorbed, which leaves
the theta graph $H=K_4-13$.  The obstruction $\mathcal R_{e,M}$ to
continuing the vanishing classes maps the vanishing space into the fibre of
$H$; small numbers are dimensions for $q=2$.  Only the quotient line and
the images of the marked classes in it are observed.}
\label{fig:intro-resonance}
\end{figure}

\paragraph{Theorem~\ref{thm:recovery}: the scale from finitely many ratios.}
Let $L=2N+bN(2N-1)$.  Theorem~\ref{thm:recovery} gives a rational function
$\Phi$, depending only on $H$ and $q$, with $Z_H=\Phi(r_2,\ldots,r_L)$,
and the equality of fields $\mathbb C(r_2,\ldots,r_L)=F_{\rm cov}$.
Corollary~\ref{cor:rec-common-open} adds one open set of observations on
which the prefix determines all $A_m$ simultaneously.  For $\nu\ge2$ the
number $b$ in $L$ may be replaced by the number $b_*\le4\nu-3$ of edges of
the graph obtained by removing leaves and suppressing degree-two chains.
The shift on the exponent bundle transports a spanning set from any
block of $L$ successive sheet numbers to exponent one.  Its span
contains the unobserved class with reading $A_0=1$, fixing the scale.
Theorem~\ref{thm:recovery} is a
statement about the functions $r_m$ on the weight space of $H$, holds
however the ratios are observed, and does not use the resonance map.
Theorem~\ref{thm:resonance} says which linear data the vanishing roots
leave behind and nothing about the scale.  Together, finitely many marked
classes in one quotient line determine $Z_H$ and every $A_m(H)$ at generic
weights, but not the deleted interaction, which needs the endpoint law
(Remark~\ref{rem:jets-restore}).

\paragraph{Theorem~\ref{thm:jets}: field derivatives of two sheets.}
Here the number of sheets is two and the input changes.  The vertex weights
are multiplied by multipliers $x$ shared by both sheets, and
$r_2(x)=A_2(x)/Z(x)$ is observed near $x=\mathbf 1$; along multipliers this
function is read from the same quotient line.  For generic weights the
value and the derivatives of $r_2$ up to order three when $H$ has no
parallel edges, and up to order four in general, determine every absolute
configuration weight
$w_\sigma=\prod_v\phi_v(\sigma_v)\prod_eW_e(\sigma_v,\sigma_w)$; the
normalized jet determines their ratios.  For simple graphs only mixed
third derivatives on triangles are needed beyond order two
(Appendix~\ref{app:jets-two}).  A one-site marginal is an
elementary derivative of a quotient in one variable, as with the indicator
derivatives of~\cite[Thms.~1--3]{Dar}; the content of the theorem is
generic nonvanishing and joint identification at an order that does not
grow with $H$.

\paragraph{Theorem~\ref{thm:spectral}: Bethe values alone.}
Theorem~\ref{thm:spectral} shows $F=F_{\rm cov}$, so that $Z_H$ and every
$A_m$ are rational functions of the coefficients of $\chi$, when $H$ is a
tree or unicyclic, and for every $q$ when the $2$-core $C$ of $H$, with its
vertices of degree two retained, satisfies: for every vertex $v$ of $C$ of
degree at least five, $C-v$ has at most one tree component, an isolated
vertex counting as a tree.  This holds in particular when $C$ is
two-vertex-connected or has maximum degree $\delta\le4$, in particular
for all graphs of cycle rank two.  The proof uses
neither Theorem~\ref{thm:resonance} nor Theorem~\ref{thm:recovery}.  The
minimal recurrence of the cover averages has width $N$ and characteristic
polynomial $\chi$, which gives $F\subseteq F_{\rm cov}$
(Corollary~\ref{cor:spec-incl}).  Differential equations in the weights
reduce the converse to the first $\max(0,\delta-3)$ coefficients of the
stationary expansions at the roots (Proposition~\ref{prop:spec-finite}),
and a duality test at a nodal degeneration removes them under the stated
condition except on the figure eight.  There we use a separate argument
with the cavity ratios (Appendix~\ref{sec:spec-app-eight}).

\paragraph{The comparison theorem.}
Let $Y$ and $S$ be the Zariski closures of the images of $\rho$ and
$\sigma$.  The \hyperref[thm:comparison]{comparison theorem} of
Section~\ref{sec:spec-comparison} is the only place where the two
observations are combined.  There is a dominant rational map
$\pi\colon Y\dashrightarrow S$ with $\sigma=\pi(\rho)$, and
$F\subseteq F(Z_H)\subseteq F_{\rm cov}$.  The degree
$\deg\pi=[F_{\rm cov}:F]$ is finite and counts the distinct cover
sequences of generic models over a generic spectrum, and $[F(Z_H):F]$
counts their values of $Z_H$.  For $\nu\ge2$ both images have dimension
$1+nh+n^2l\le N$, with $h$ branch vertices and $l$ maximal paths between
them in the $2$-core.  Under the hypotheses of Theorem~\ref{thm:spectral}
the map $\pi$ is birational.  It inverts the list of ratios of marked
classes, not the resonance map or the interactions.

\begin{figure}[tp]
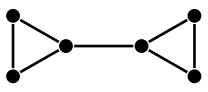

\centering
\tikzset{
  gv/.style={circle, fill=black, inner sep=0pt, minimum size=2.6pt},
  gpic/.style={baseline=-0.5ex, line width=0.5pt}}
\newcommand{\gtree}{\tikz[gpic]{
  \node[gv] (a) at (0,0) {}; \node[gv] (b) at (0.35,0) {};
  \node[gv] (c) at (0.7,0.18) {}; \node[gv] (d) at (0.7,-0.18) {};
  \node[gv] (e) at (-0.3,0.18) {};
  \draw (e)--(a)--(b)--(c) (b)--(d);}}
\newcommand{\gcycle}{\tikz[gpic]{
  \node[gv] (a) at (0,0.2) {}; \node[gv] (b) at (0.35,-0.2) {};
  \node[gv] (c) at (-0.35,-0.2) {}; \node[gv] (d) at (0.75,0.05) {};
  \draw (a)--(b)--(c)--(a) (b)--(d);}}
\newcommand{\geight}{\tikz[gpic]{
  \node[gv] (o) at (0,0) {};
  \node[gv] (a) at (-0.4,0.2) {}; \node[gv] (b) at (-0.4,-0.2) {};
  \node[gv] (c) at (0.4,0.2) {}; \node[gv] (d) at (0.4,-0.2) {};
  \draw (o)--(a)--(b)--(o)--(c)--(d)--(o);}}
\newcommand{\gtheta}{\tikz[gpic]{
  \node[gv] (u) at (-0.45,0) {}; \node[gv] (v) at (0.45,0) {};
  \draw (u) to[out=60, in=120] (v) (u)--(v) (u) to[out=-60, in=-120] (v);}}
\newcommand{\gdumbbell}{\tikz[gpic]{
  \node[gv] (u) at (-0.25,0) {}; \node[gv] (v) at (0.25,0) {};
  \node[gv] (a) at (-0.6,0.2) {}; \node[gv] (b) at (-0.6,-0.2) {};
  \node[gv] (c) at (0.6,0.2) {}; \node[gv] (d) at (0.6,-0.2) {};
  \draw (u)--(v) (u)--(a)--(b)--(u) (v)--(c)--(d)--(v);}}
\renewcommand{\arraystretch}{1.6}
\begin{tabular}{clccccc}
  & $H$ & $N_q(H)$ & $\tau$ & $m_Z$ & values of $Z_H$ at $m_Z-1$ & $m_{\rm all}$\\
  \hline
  \gtree & tree, any $q$ & $1$ & $1$ & $2$ & infinitely many & $2$\\
  \gcycle & unicyclic, any $q$ & $q$ & $q$ & $q+2$ & $q$ & $q+2$\\
  \geight & figure eight, $q=2$ & $6$ & $4$ & $6$ & $4$ & $6$\\
  \gtheta & theta, $q=2$ & $8$ & $6$ & $8$ & $6$ & $8$\\
  \gdumbbell & dumbbell, $q=2$ & $8$ & $6$ & $8$ & $18$ & $8$
\end{tabular}
\caption{Sheet thresholds for the prefix $r_2,\ldots,r_m$ at one point of
the weights (Section~\ref{sec:thresholds}): $Z_H\in\mathbb C(r_2,\ldots,r_m)$ exactly
for $m\ge m_Z$, and $\mathbb C(r_2,\ldots,r_m)=F_{\rm cov}$ exactly for
$m\ge m_{\rm all}$.  The column of values gives the number of values of $Z_H$
compatible with generic $r_2,\ldots,r_{m_Z-1}$, each realized by a generic
model; $\tau=\operatorname{trdeg}F_{\rm cov}$ is the common dimension of the
two images in the \hyperref[thm:comparison]{comparison theorem}.  The
pictures give representatives.  Attached trees and subdivisions
are allowed, and parallel edges count separately (Propositions~\ref{prop:thr-unicyclic}
and~\ref{prop:thr-bicyclic}).}
\label{fig:intro-thresholds}
\end{figure}

\paragraph{Sharp thresholds.}
Section~\ref{sec:thresholds} determines the least $m$, written $m_Z$,
such that $r_2,\ldots,r_m$ determine $Z_H$, and the least $m_{\rm all}$
such that they determine every $A_m$, for the graphs of
Figure~\ref{fig:intro-thresholds} and for binary bouquets of three to five
cycles.  For unicyclic graphs $m_Z=m_{\rm all}=q+2=N+2$, and
$r_2,\ldots,r_{q+1}$ leave exactly $q$ values of $Z_H$.  For binary models
of cycle rank two $m_Z=m_{\rm all}=N$, with $4$, $6$ and $18$ values one
sheet earlier for the figure eight, the theta graph and the dumbbell; there
the prefix $r_2,\ldots,r_N$ is equivalent to the unordered Bethe values.
In general $m_Z\ge\max(2q+2,\nu+4)$ when $\nu\ge2$.

\paragraph{The application.}
The \hyperref[applic:gap]{application} in Section~\ref{sec:gap} uses the
same quotients differently, for real Ising models.  The nonzero couplings outside a
spanning forest of the nonzero support are deleted one by one, and four endpoint indicator classes
per step give the normalized endpoint table of the deleted model on
the open set of Theorem~\ref{thm:resonance}.  These are additional
observations, beyond $\rho$.  Elsewhere the tables are defined by finite
sums.  The sign result holds for all finite fields and couplings.
For every locally
consistent table $\beta$ with positive vertex marginals, with $F_B$ the
Bethe free energy and $Z_B^*$ the maximum of $e^{-F_B}$, the gap
$\log Z+F_B(\beta)$ splits into relative entropies and one explicit term
per deleted edge, built from an information projection and the
two-sheeted cover crossing only that edge.  All terms are nonnegative when
the model is balanced, which gives $Z\ge Z_B^*$ with equality exactly when
the nonzero couplings form a forest; when it is not balanced, some term is
negative for every choice.  The recovery theorems do not use this
application.

\paragraph{Open problems.}
We highlight three open problems.  None is used as a hypothesis.
Problem~B (Section~\ref{sec:thresholds}) asks whether
$Z_H\in\mathbb C(r_2,\ldots,r_{N+2})$ for every connected $H$.
Conjecture~A (Section~\ref{sec:spectrum}) asks whether $Z_H\in F$, and
Conjecture~A$^+$ whether $F=F_{\rm cov}$, for every connected $H$.
We also ask whether second derivatives suffice on simple graphs
(Section~\ref{sec:jets-question}) and whether the shortest prefix
recovering $Z_H$ always recovers the full sequence
(Section~\ref{sec:thresholds}).

\paragraph{Scope.}
Generic statements apply to some positive models, but not necessarily to a
given one.  All counts of sheets, derivatives and Bethe values are numbers of observed
quantities.  We do not bound the cost of computing the resonance quotient,
the rational functions $\Phi$, or the Bethe values, and we make no claim
that any of these observations is cheaper to obtain than $Z_H$ itself.

\paragraph{Organization.}
Section~\ref{sec:model} sets up the model, the roots, the cover averages and
the exponent family.  Sections~\ref{sec:resonance}, \ref{sec:recovery},
\ref{sec:jets} and~\ref{sec:spectrum} state and outline
Theorems~\ref{thm:resonance}--\ref{thm:spectral}; the application ends
Section~\ref{sec:resonance}, the thresholds are in
Section~\ref{sec:thresholds}, and the comparison theorem ends
Section~\ref{sec:spectrum}.  Complete proofs are in the appendices, and
Figure~\ref{fig:intro-dependencies} shows which results each proof uses.
No proof of one of Theorems~\ref{thm:resonance}, \ref{thm:recovery}
and~\ref{thm:spectral} uses another: they share
Appendix~\ref{app:foundations} and the minimal width and comparison in
families of Appendix~\ref{app:periods}, and Appendix~\ref{app:spectrum}
uses the local node lemmas of Appendix~\ref{app:resonance} but not the
resonance map.  Theorems~\ref{thm:recovery} and~\ref{thm:spectral} are
combined only in the comparison theorem.  The identity of the application
is proved in Appendix~\ref{app:gap} from finite real sums.

\paragraph{Lean formalization.}
The \href{https://github.com/ywatanabex/bp-recovery-lean/tree/v1.0.0}{Lean~4
project (version 1.0.0)} verifies
Theorems~\ref{thm:recovery} and~\ref{thm:jets}.  For
Theorem~\ref{thm:recovery} it proves both block lengths by bounding the
generic root count from above by the state sum~\eqref{eq:model-Nq}.
The general forms of Theorems~\ref{thm:resonance} and~\ref{thm:spectral}
are conditional in Lean.  The project README lists the remaining
hypotheses and the corresponding declarations.

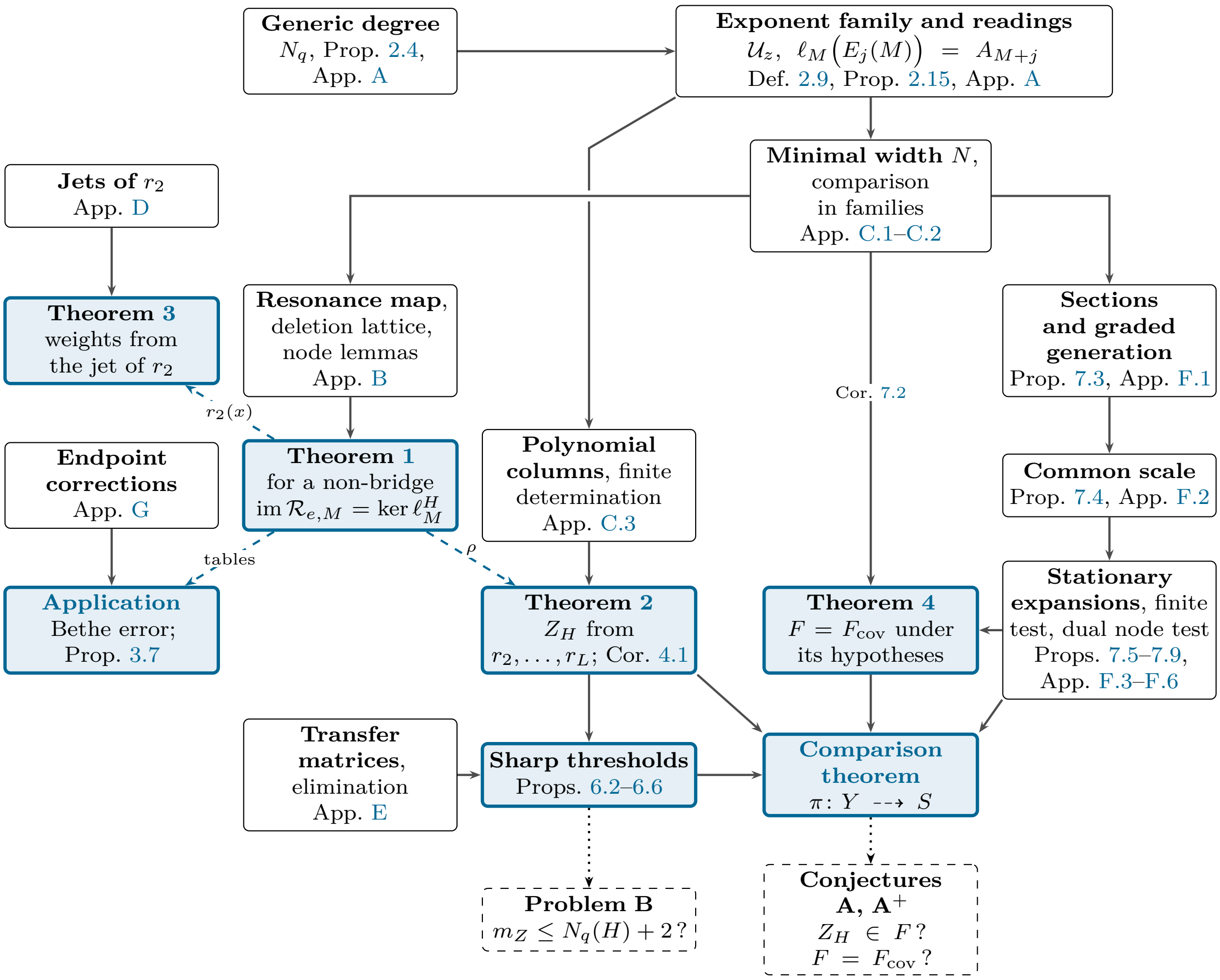
\begin{figure}[tbp]
\centering
\begin{tikzpicture}[
  >={Stealth[length=4pt]},
  every node/.style={font=\scriptsize},
  box/.style={draw, rounded corners=2pt, align=center, text width=2.55cm,
    inner sep=2.5pt, minimum height=0.8cm},
  res/.style={box, very thick, draw=MidnightBlue, fill=MidnightBlue!7},
  open/.style={box, dashed},
  dep/.style={->, thick, draw=black!70},
  inp/.style={->, thick, dashed, draw=MidnightBlue},
  opn/.style={->, thick, dotted},
  lab/.style={font=\tiny, fill=white, inner sep=1pt}]
\def\xa{0}\def\xb{3.05}\def\xc{6.1}\def\xd{9.7}\def\xe{12.75}
\def\ya{0}\def\yb{-1.85}\def\yc{-3.7}\def\yd{-5.55}\def\ye{-7.4}\def\yf{-9.25}\def\yg{-11.1}
\node[box] (deg) at (\xb,\ya)
  {\textbf{Generic degree}\\ $N_q$,\ 
   Prop.~\ref{prop:model-degree}, App.~\ref{app:foundations}};
\node[box, text width=5.4cm] (fam) at (10.0,\ya)
  {\textbf{Exponent family and readings}\\
   $\mathcal U_z$,\ \ $\ell_M\bigl(E_j(M)\bigr)=A_{M+j}$\\
   Def.~\ref{def:model-family}, Prop.~\ref{prop:model-reading},
   App.~\ref{app:foundations}};
\node[box] (jet) at (\xa,\yb)
  {\textbf{Jets of $r_2$}\\ App.~\ref{app:jets}};
\node[box, text width=2.9cm] (c12) at (\xd,\yb)
  {\textbf{Minimal width} $N$,\\ comparison in families\\
   App.~\ref{subsec:per-transport}--\ref{subsec:per-families}};
\node[box] (res) at (\xb,\yc)
  {\textbf{Resonance map}, deletion lattice, node lemmas\\
   App.~\ref{app:resonance}};
\node[box] (c3) at (\xc,\yd)
  {\textbf{Polynomial columns}, finite determination\\
   App.~\ref{subsec:per-finite}};
\node[box] (f1) at (\xe,\yc)
  {\textbf{Sections and graded generation}\\
   Prop.~\ref{prop:spec-graded}, App.~\ref{sec:spec-app-graded}};
\node[box] (f2) at (\xe,\yd)
  {\textbf{Common scale}\\
   Prop.~\ref{prop:spec-scale}, App.~\ref{sec:spec-app-scale}};
\node[box] (f3) at (\xe,\ye)
  {\textbf{Stationary expansions}, finite test, dual node test\\
   Props.~\ref{prop:spec-series}--\ref{prop:spec-eight},
   App.~\ref{sec:spec-app-series}--\ref{sec:spec-app-eight}};
\node[box] (gap) at (\xa,\yd)
  {\textbf{Endpoint corrections}\\ App.~\ref{app:gap}};
\node[box] (thr) at (\xb,\yf)
  {\textbf{Transfer matrices},\\ elimination\\ App.~\ref{app:thresholds}};
\node[res] (t3) at (\xa,\yc)
  {\textbf{Theorem~\ref{thm:jets}}\\ weights from the jet of $r_2$};
\node[res] (t1) at (\xb,\yd)
  {\textbf{Theorem~\ref{thm:resonance}}\\ for a non-bridge\\
   $\operatorname{im}\mathcal R_{e,M}=\ker\ell^H_M$};
\node[res] (t2) at (\xc,\ye)
  {\textbf{Theorem~\ref{thm:recovery}}\\
   $Z_H$ from $r_2,\ldots,r_L$;
   Cor.~\ref{cor:rec-common-open}};
\node[res] (t4) at (\xd,\ye)
  {\textbf{Theorem~\ref{thm:spectral}}\\ $F=F_{\rm cov}$ under its hypotheses};
\node[res] (app) at (\xa,\ye)
  {\textbf{\hyperref[applic:gap]{Application}}\\
   Bethe error; Prop.~\ref{prop:gap-fields}};
\node[res] (sharp) at (\xc,\yf)
  {\textbf{Sharp thresholds}\\
   Props.~\ref{prop:thr-compare}--\ref{prop:thr-flowers}};
\node[res] (cmp) at (\xd,\yf)
  {\textbf{\hyperref[thm:comparison]{Comparison theorem}}\\
   $\pi\colon Y\dashrightarrow S$};
\node[open] (pb) at (\xc,\yg)
  {\textbf{Problem B}\\ $m_Z\le N_q(H)+2$\,?};
\node[open] (ca) at (\xd,\yg)
  {\textbf{Conjectures A, A$^+$}\\ $Z_H\in F$\,?\ \ $F=F_{\rm cov}$\,?};
\draw[dep] (deg) -- (fam);
\draw[dep] (c12.north |- fam.south) -- (c12.north);
\draw[dep] (c12.west) -| (res.north);
\draw[thick, draw=black!70] (fam.south west) -- (\xc,-1.24) -- (\xc,-1.78);
\draw[dep] (\xc,-1.92) -- (c3.north);
\draw[dep] (c12.east) -| (f1.north);
\draw[dep] (c12.south) -- node[lab, pos=0.42] {Cor.~\ref{cor:spec-incl}} (t4.north);
\draw[dep] (jet) -- (t3);
\draw[dep] (res) -- (t1);
\draw[dep] (c3) -- (t2);
\draw[dep] (f1) -- (f2);
\draw[dep] (f2) -- (f3);
\draw[dep] (f3) -- (t4);
\draw[dep] (gap) -- (app);
\draw[dep] (thr) -- (sharp);
\draw[dep] (t2) -- (sharp);
\draw[dep] (t2.south east) -- (cmp.north west);
\draw[dep] (sharp) -- (cmp);
\draw[dep] (t4) -- (cmp);
\draw[dep] (f3.south west) -- (cmp.north east);
\draw[inp] (t1) -- node[lab, above, pos=0.5] {$\rho$} (t2);
\draw[inp] (t1) -- node[lab, pos=0.5] {$r_2(x)$} (t3);
\draw[inp] (t1) -- node[lab, pos=0.5] {tables} (app);
\draw[opn] (sharp) -- (pb);
\draw[opn] (cmp) -- (ca);
\end{tikzpicture}
\caption{Solid arrows show selected proof dependencies.  Dashed arrows
show how Theorem~\ref{thm:resonance} supplies observations.  The jet
requires variation of the fields, and the endpoint tables require
indicator classes at each deletion.  The proofs at the heads of these
arrows are independent of Theorem~\ref{thm:resonance}.  Dotted arrows lead to the open questions,
which are never used as hypotheses.  Two further inputs are not drawn:
Appendix~\ref{app:spectrum} uses the local node lemmas of
Appendix~\ref{app:resonance} but not the resonance map, and
Theorem~\ref{thm:spectral}(a) uses the unicyclic formula of
Proposition~\ref{prop:thr-unicyclic}(1), proved in
Appendix~\ref{app:thr-unicyclic} without Theorem~\ref{thm:recovery}.
Theorems~\ref{thm:recovery} and~\ref{thm:spectral} meet only in the
comparison theorem.}
\label{fig:intro-dependencies}
\end{figure}

\subsection{The running example}\label{subsec:intro-example}

We follow the complete graph $K_4$ on the vertices $1,2,3,4$.  Deleting
the edge $13$ leaves the theta graph $K_4-13$: the vertices $2$ and $4$
have degree three and are joined by the paths $2\,1\,4$, $2\,3\,4$ and
$2\,4$.  Deleting also the diagonal $24$ leaves the square $C_4$ with
edges $12,23,34,41$.  By Proposition~\ref{prop:model-degree} and
Example~\ref{ex:model-k4},
\[
  N_2(K_4)=48,\quad N_3(K_4)=6543,\qquad
  N_2(K_4-13)=8,\quad N_3(K_4-13)=87,\qquad N_q(C_4)=q .
\]

\paragraph{Three different numbers.}
Degenerate the edge $13$ of $K_4$ to rank one, so that $H=K_4-13$
(Figure~\ref{fig:intro-resonance}).  The \emph{number of vanishing roots}
$N_q(K_4)-N_q(H)$ is $40$ for $q=2$ and $6456$ for $q=3$; it is the
dimension of the vanishing space $K_{e,z}$ of
Proposition~\ref{prop:res-lattice}.  The \emph{image dimension}, the rank
of $\mathcal R_{e,M}$, is $N_q(H)-1$ by Theorem~\ref{thm:resonance}, that
is $7$, respectively $86$: a hyperplane in the fibre of $H$, of dimension
$8$, respectively $87$.  The \emph{quotient dimension} is $1$; the
quotient is the line in which the ratios $r_m(H)$ are read.  For $q=2$ the
classes in the $33$-dimensional kernel of $\mathcal R_{e,M}$ are exactly
the vanishing classes that extend to formal horizontal solutions.  The
rank $7$ is a function of the graph alone
(Corollary~\ref{cor:res-state-sum}); the information on the weights is in
the position of the hyperplane, $\ker\ell^H_1$, which the quotient line
records.

One step further, degenerate the diagonal $24$ of the theta graph, a
non-bridge, so that $H=C_4$.  Now $N_q(K_4-13)-q$ roots vanish, $6$ for
$q=2$ and $84$ for $q=3$, and the image has dimension $q-1$.
Example~\ref{ex:res-chord} makes the hyperplane explicit: in the frame
indexed by the $q$ roots of the square, normalized so that the denominator
class is $(1,\ldots,1)$, the image is $\{x:\sum_j\lambda_jx_j=0\}$, where
$\lambda_1,\ldots,\lambda_q$ are the eigenvalues of the transfer matrix $T$
once around the square.  Degenerating an edge of the square leaves a path:
$q-1$ roots vanish, $\mathcal R_{e,M}=0$, and the fibre of the path is
already a line, on which $r_2=Z_H$.
\begin{center}
\begin{tabular}{lccccc}
  degeneration & $q$ & $N_q(G)$ & vanishing roots & image dimension &
  quotient dimension\\ \hline
  $K_4\to K_4-13$ & $2$ & $48$ & $40$ & $7$ & $1$\\
                  & $3$ & $6543$ & $6456$ & $86$ & $1$\\
  $K_4-13\to C_4$ & $2$ & $8$ & $6$ & $1$ & $1$\\
                  & $3$ & $87$ & $84$ & $2$ & $1$\\
  $C_4\to$ path & any & $q$ & $q-1$ & $0$ & $1$
\end{tabular}
\end{center}

\paragraph{What the line returns.}
Take $H=K_4-13$.  After the vertices $1$ and $3$ of degree two are
suppressed, its $2$-core has two vertices joined by three parallel edges.
The reduced bound of Theorem~\ref{thm:recovery} therefore guarantees that
the ratios $r_2,\ldots,r_m$ with $m=376$ for $q=2$, and $m=45327$ for
$q=3$, determine $Z_H$ and every $A_m(H)$.  These bounds need not be sharp.
For $q=2$ the theta graph is one of the three
binary types of cycle rank two, and Proposition~\ref{prop:thr-bicyclic}
gives the exact answer: the ratios up to $m=7$ are algebraically
independent and leave $6$ possible values of $Z_H$, each realized by a
generic model, while the ratios up to $m=8$ determine $Z_H$ and the whole
sequence.  For $q=3$, Proposition~\ref{prop:thr-lower} shows that seven
sheets leave infinitely many values of $Z_H$, so at least eight are needed.
On the square the transfer matrix gives
$1+Z_H\sum_{m\ge1}r_mu^m=\det(I-uT)^{-1}$; the ratios up to $m=q+1$ leave
$q$ possible polynomials $\det(I-uT)$, and $r_{q+2}$ selects one
(Proposition~\ref{prop:thr-unicyclic}).  Since $K_4-13$ has no parallel
edges, Theorem~\ref{thm:jets} applies with order three to its two-sheet
ratio.

\paragraph{The Bethe values.}
Now forget the degeneration and observe $H=K_4-13$ through its Bethe
values.  Its $2$-core has maximum degree $\delta=3$, so
Theorem~\ref{thm:spectral} applies for every $q$, and no correction
coefficient beyond the Bethe values is needed
(Proposition~\ref{prop:spec-finite}).  For $q=2$ the eight Bethe values
determine $Z_H$ and every $A_m$, and by the comparison theorem
\[
  \mathbb C(r_2,\ldots,r_8)=F_{\rm cov}=F,
\]
a purely transcendental field of transcendence degree $6=1+h+l$ with $h=2$
branch vertices and $l=3$ paths.  The ratios $r_2,\ldots,r_8$ and the
eight unlabelled Bethe values determine each other rationally, and neither
is determined by $r_2,\ldots,r_7$.  For $q=3$ the $87$ Bethe values again
determine every $A_m$, and the two images have dimension $1+2h+4l=17$, well
below $N_3=87$.  The same recovery applies to $K_4$, which is
$3$-regular.  There $h=4$, $l=6$, and for $q=3$ the common dimension is
$33$ while $N_3=6543$.  On the square the $q$ Bethe values are the eigenvalues of $T$, and
$F=F_{\rm cov}$ follows from the symmetric-function identity
$A_m=h_m(\operatorname{eig}T)$.

\paragraph{The signs of the Bethe error.}
On $K_4-13$ the direction of the Ising Bethe error can change with the
fields alone.  Put $\tanh J=1/2$ on the four edges of the square $1234$ and
a negative coupling $J_{24}=-\kappa$ with $e^{-2\kappa}=31/32$ on the
diagonal, so that the triangle $234$ is a negative cycle.  At zero field
the two-sheeted cover of the square that crosses one edge is the
eight-cycle, with $Z_{\widetilde{C_4}}/Z_{C_4}^2=257/289<(31/32)^2$, and
the fixed-field test of Proposition~\ref{prop:gap-fields} gives
$Z>Z_B^*$.  With the fields $h_2=h_4=-J$, $h_3=0$ and $h_1=5$ one gets
$Z<Z_B^*$ instead (Section~\ref{sec:gap} and Appendix~\ref{app:gap}).

\subsection{Related work and the recovery problem}\label{subsec:intro-related}
\label{sec:recovery-related}

\paragraph{Exact corrections and elimination.}
Bethe's lattice approximation~\cite{Bethe} and message passing in
probabilistic networks~\cite{Pearl} supply the historical context.
We use the factor-graph sum-product updates~\cite[Eqs.~(5)--(6)]{KFL}.
The correspondence between BP and stationary points of the Bethe
free energy provides the variational starting point~\cite{YFW}.
In the binary case, uniqueness for signed interactions~\cite{WSigned}
and finiteness at fixed finite real parameters~\cite[Thm.~A]{WFinite}
address different aspects of the solution set.  We work on a generic
complex parameter set, using all admissible roots.
Loop calculus already gives exact partition functions from BP data.
Chertkov and Chernyak~\cite{CCcalc,CC} express the correction to a Bethe value as
a sum over generalized loops.  Their single-loop example has two bits
and two checks~\cite[App.~B]{CC}.  Watanabe and Fukumizu~\cite[Thm.~4]{WFloop}
treat binary one-site marginals, and Mori~\cite[Lemma~15]{Mori} treats
observables for general alphabets.  These formulas use local data at a
selected stationary point.  In the positive pairwise setting even a single
full set of labelled fixed-point beliefs gives a reparameterization of the
Gibbs law~\cite[author draft, Sec.~4.1.5]{WJ}.  Thus recovering a distribution from BP
data depends crucially on which coordinates are supplied.

Cavity methods use correlations among the neighbours of a removed
site~\cite{MR}.  Mooij and Kappen~\cite{MK} estimate cavity distributions
after removing incident factors and improve them by imposing consistency
constraints.  The data here come from weakening just one interaction.
Choi and Darwiche~\cite[Thm.~2]{CD06} give an edge-deletion
interpretation of iterative BP by matching the updates to compensation
parameters after deleting all edges of a Bayesian network.  In a
pairwise Markov random field they also give an exact correction for
deleting one equivalence edge~\cite[Prop.~2]{CD08}.  Under their
compensation equations the correction uses the partition function of
the simplified model and a sum of conditional probabilities in that
model.  In our problem the normalization question arises from a
different source.  The quotient line obtained from the degeneration
has no preferred scale, so we observe ratios of its marked classes.

A different elimination operation uses the gauge function of
Chertkov, Chernyak and Maximov~\cite[Def.~III.4 and Thms.~V.1--V.2]{CCM}.
For their binary edge-variable model, BP gauges satisfy stationarity
equations.  Given the gauge function $z$, the operation on the two
half-edge variables $x,y$ is
\[
  z\longmapsto
  \left.(1+\partial_x\partial_y)\big[(1+xy)z\big]\right|_{x=y=0}.
\]
It sums over that edge variable and iteration gives the original partition
function.  Here the rank-one specialization changes the interaction.
Our first target is $Z_H$.  Reinstating the interaction requires additional
information about its endpoints.  Once conditional sums are available,
summing over the endpoint states is an instance of conditioning, as in
Pearl's conditioning method~\cite[Sec.~4.4.2]{Pearl} and its undirected
formulation~\cite[Eq.~(5)]{Reyes}.  The number of conditioning assignments
can grow exponentially.

\paragraph{Which part of the degeneration carries the answer?}
Watanabe~\cite[Thms.~1.1 and~3.4]{Degree} counts the generic complex fixed
points in the binary case and studies the syzygies of a universal
edge-incidence ring.  The Koszul complex of the logarithmic differential
in message space plays a different role here.  Its critical points give
the BP solutions, and it occurs in a family of complexes indexed by an
exponent.  Relevant precedents include the signed Euler characteristic
formula for general logarithmic critical points on smooth very affine
varieties~\cite[Thm.~1]{Huh} and the comparison of likelihood quotients
with twisted cohomology~\cite[Thms.~1.2--1.3]{MHT}.  The BP exponents
are prescribed.  Genericity in the weights of the model does not make
these exponents independent.  The limiting action of integer shifts by
multiplication in a critical algebra also has a precedent in the
constant-basis calculation of Matsubara-Heo and Telen~\cite[Thm.~5.1]{MHT}.
For the deletion map we need a lattice at the resonant exponents
themselves.

There are several uses of homology and degeneration in this context.
Peltre~\cite[Thms.~3 and~5]{Peltre} describes consistency and stationarity
in terms of local fields and fluxes.  Sergeant-Perthuis and
Boitel~\cite[Thm.~1]{SB} study preservation of critical points under
deformation retractions of factor graphs.  Here the number of critical
points can drop.  For hyperplane arrangements, Cohen and
Orlik~\cite[Thm.~5.2]{CO} determine possible eigenvalues of a
Gauss--Manin endomorphism under nonresonance hypotheses.  In our problem
the integer resonance itself supplies the map of interest.  The relevant
background includes regular singular connections~\cite{Dreg} and
nonresonance for arrangement complements~\cite{ESV,STV}.
Cohen et al.~\cite[Thm.~4.1]{CDFV} relate nonzero Orlik--Solomon
cohomology with a weighted differential to bounds on the codimension
of the critical set under hypotheses on the arrangement and degree.
Here resonance means that two residue eigenvalues differ by a positive
integer in the degeneration parameter.

More precisely, at a positive integer exponent $M$ the obstruction at
order $t^M$ to lifting a class in the vanishing part defines a map
$\mathcal R_{e,M}$ to the space for $H$.  For generic complex weights and
weakening direction, and a non-bridge $e$, the key identification is
\[
     \operatorname{im}\mathcal R_{e,M}=\ker\ell_M^H,
     \qquad \ell_M^H(E_j(M))=A_{M+j}(H).
\]
The first equality specifies \emph{which} hyperplane occurs.  Its dimension
alone would leave the statistical functional undetermined.  At $M=1$,
projection $p$ to the quotient line gives
$pE_{m-1}(1)/pE_0(1)=r_m$ without choosing a scale on the line.  For recovery at one fixed set of weights we use
only these ratios.  An additional class with known period one would
supply the missing scale directly.  For a bridge the image is the tensor
product of the two component kernels, and the ratios are read from the
two components separately (Corollary~\ref{cor:res-ratios}).

\paragraph{The Bethe gap for real Ising models.}
Our application uses four more classes at exponent one, one for
each joint endpoint state, at each successive deletion.  It concerns
finite real couplings and fields.  We write $Z_B^*$ for the variational
maximum of $\exp(-F_B)$ over locally consistent tables.
For attractive interactions the inequality $Z_B^*\leq Z$ is
known~\cite[Cor.~4.2]{Ruo}.  There are several precedents for
monotone decompositions.  Sudderth, Wainwright and Willsky
\cite[Thm.~1 and the discussion following its proof]{SWW}
give a sign condition on BP marginals for termwise positivity in the
loop series.  They also describe monotone addition of attractive
reparameterized edges when all the fixed singleton probabilities are
at most one half.  Weller and Jebara~\cite[Thms.~5 and~7]{WJ14}
show that clamping a variable and summing the two optimized Bethe
values improves the lower bound.  Iteration gives a finite sequence
whose logarithmic increments are nonnegative.  Other lower bounds
use ferromagnetic Potts interactions~\cite[Thm.~5.2]{Ruo2}
or real stability on bipartite normal factor graphs~\cite[Thm.~3.2]{SV}.
Under a bi-stability hypothesis, exact edge contractions give
monotonicity of variational BP values~\cite[Thm.~VII.2]{CCM}.

We fix the target singleton marginals once.  Before removing each
interaction outside a spanning forest we adjust the two endpoint fields.
Local edge optimization~\cite[Lemma~1]{WT}, information projection
with prescribed margins~\cite[Thm.~3.2 and Eq.~(4.4)]{CSi}, and
the signed expansion of double covers~\cite[Thm.~5]{V2} are
established tools.  Our formula separates the cost of this projection
from the deletion cost.  The latter is determined by swapping just
that edge between two copies and a quadratic term in the mismatch
of two endpoint tables.  Both costs are nonnegative for attractive
interactions, even when the singleton biases have opposite signs.
An example with unique positive BP fixed points shows why omitting
the field adjustment can reverse an individual step.  The endpoint
tables come from the quotient wherever its identification holds.
The sign argument uses positivity of real weights.  The resulting
finite-sum identities extend to all finite real fields and couplings.

For signed interactions, the reduction of balanced models by spin
flips is classical~\cite{Harary}\cite[Sec.~2.5]{W15}.
Homogeneous cycles were studied in~\cite[Sec.~3]{WTJS}.
Weller~\cite[Sec.~6.3]{W15} gives the reverse bound on a frustrated
single cycle.  Isolating a shortest such cycle by pinning its exterior
gives the converse for a simple graph when the inequality is required
for \emph{every} field at fixed couplings.  A different exact correction
uses fractional beliefs~\cite[Thm.~4.1]{BCfrac}, with both directions
of error observed in mixed models~\cite[Sec.~5.6]{BCfrac}.
We give a sufficient test at a specified field using a single double
cover.  We also quantify how keeping parallel interactions as separate
factors changes the all-fields question.

\paragraph{What finite covers determine.}
Vontobel~\cite[Def.~32 and Thm.~33]{V} relates the large-cover growth
rate $\limsup_m A_m^{1/m}$ to the Bethe partition function in the
nonnegative setting.  His double-cover transformation~\cite[Thm.~4]{V2}
represents $A_2$ by a single transformed factor graph.

For ordinary normal factor graphs Huang and Vontobel~\cite[Sec.~VI,
Def.~40 and Thm.~42]{HV} use exactly the independent uniform edge
permutations considered here.  The average $Z_{\rm B,m}^{\,m}=A_m$
inserts the symmetric projector on each edge.  Their Sec.~VI-D credits
the integral representation to Huang~\cite[Ch.~5, Lemma~88 and
Prop.~90]{HuangThesis}.  The one-edge identity expresses the normalized
projector as a moment of a random unit vector~\cite[Prop.~6]{Harrow}
\cite[Eqs.~(5.49)--(5.50)]{Wood}.  Absorbing the edge matrix at one
endpoint and pairing the vector with its conjugate gives the same
product of Fubini--Study measures and the same factor
$\binom{m+q-1}{q-1}$ per edge.  We use this known formula.  At fixed
$m$ its extension to complex weights follows by polynomiality.
We then complexify the integration space and vary the exponent.
The paired permutations in the double-edge setting of
\cite[Thm.~46]{HV} are a separate case.

Finite covers also enter the degree-$m$ Bethe permanent~\cite[Def.~38]{VP}
and bounds on the permanent of a nonnegative matrix~\cite[Thm.~4]{HKV}.
Individual lifts satisfy inequalities in specific classes, including
binary log-supermodular models~\cite[Thm.~4.1]{Ruo} and two-lifts
with a common nonnegative symmetric matrix whose minors
of order two are nonnegative~\cite[Thm.~1.12]{Cs}.  Our recovery
problem concerns averages for generic complex weights.

Mori and
Tanaka~\cite[Lemma~16]{MT} obtain an asymptotic prefactor under
nondegeneracy and interiority assumptions, related to the graph zeta
function and Bethe Hessian~\cite{WF09,WFzeta}.  They also discuss higher
orders and propose evaluating a truncated expansion at one
sheet~\cite[Sec.~VI.A]{MT}.  The random rewiring in the $M$-layer
construction~\cite{ML,MI} is closely related.  The average of a log
partition function or of a connected correlation differs from the
logarithm or derivative of an averaged partition function.

We ask how to recover the absolute normalization at a single fixed set of
weights.  For connected $H$, write $N$ for its generic number of admissible
complex BP solutions and $b$ for its number of edges.  In the function
field of the model the finite recovery statement is
\[
 \mathbb C(r_2,\ldots,r_L)=\mathbb C(A_m:m\geq1),
 \qquad L=2N+bN(2N-1).
\]
In particular, one rational function of the observed ratios recovers
$Z_H$ at a generic point.  One can even omit the initial sheets and use
the projective coordinates of any fixed block of $L$ consecutive positive
sheet numbers.  The field identity also gives a rational
function for each $A_m$.  A separate localization argument, using
polynomiality in the weights, makes all these functions regular on a
single nonempty open subset of the ratio image.

Another experiment keeps just $r_2$ and varies vertex-state multipliers
shared by both sheets.
The use of indicator derivatives to extract marginals from a known
multilinear network polynomial is classical~\cite[Thms.~1--3]{Dar}.
Here the denominator of the observed ratio is itself unknown.
The local calculation is elementary.  Along one multiplier $Z_H$ is
affine and $A_2$ is at most quadratic, so a nonzero second derivative
gives $\partial_i\log Z_H=-\partial_i^3r_2/(3\partial_i^2r_2)$ at the
unperturbed point.  The substantive issues are nonvanishing and joint
identifiability.  At generic weights the full derivatives through order
three on simple graphs, or four with parallel edges, together with the
value, determine all absolute configuration weights.  These bounds specify
the observations required.  They give no bound on the cost of constructing
the resonance image.

\paragraph{Sharp thresholds for consecutive ratios.}
For a single cycle, the transfer matrix $T$ after absorbing trees connects
BP to eigenvectors~\cite{AHM,Weiss} and gives the familiar spectral
correction~\cite[Example~19]{MT}.  For even cycles with a common
nonnegative matrix $M$, Shams, Ruozzi and Csikv\'ari~\cite[proof of
Thm.~IV.3]{SRC19} and Csikv\'ari, Ruozzi and Shams~\cite[proof of
Prop.~A.2]{CRS} already express the cover average as
$\operatorname{tr}(T^{\otimes m}P_m)$, where $T=(MM^{\mathsf T})^n$
on a cycle of length $2n$ and $P_m$ averages permutations of tensor
factors.  The image of this projector is the symmetric tensor power.  For a
positive binary cycle the two-sheet expression also appears
in~\cite[Prop.~3]{VR}.  With edge-dependent complex weights, the
permutation cycle index gives
$A_m=\operatorname{tr}(\operatorname{Sym}^m T)$ and hence
\[
  1+Z_H\sum_{m\geq1}r_m u^m=\det(I-uT)^{-1}.
\]
This is the classical generating function for complete homogeneous
symmetric polynomials~\cite[Ch.~I, (2.5)]{Mac}.  A related cycle-index determinant occurs for the
square of a permanent in Wu and Vontobel~\cite[Lemma~3]{WuV}.
They trace the double-cover construction to Ng and Vontobel~\cite{NG}
and identify the determinant identity as a special case of the
generalized MacMahon theorem of Chabaud et al.~\cite[Thm.~1]{CDM}.
Here the unknown multiplier $Z_H$ turns the identity into an inverse
problem.  Generically $r_2,\ldots,r_{q+1}$ leave exactly $q$ choices for
$Z_H$, and $r_{q+2}$ separates them.

For binary models of cycle rank two the least sufficient last sheet
is six for the figure eight and eight for both the theta graph and
the dumbbell, allowing subdivisions and attached trees.  One sheet
earlier the numbers of distinct candidate values of $Z_H$ are four,
six and eighteen, respectively.  At each sharp threshold the ratios
already generate the field of the entire cover sequence.  Problem~B
asks whether
$r_2,\ldots,r_{N+2}$ suffice for $Z_H$ on every connected graph.
A separate question asks whether the shortest prefix determining
$Z_H$ always determines the entire sequence.  The latter question
concerns independent generic weights.

\paragraph{What if only critical values are retained?}
Knoll et al.~\cite[Eq.~(23)]{Knoll} and Knoll and
Pernkopf~\cite[Eq.~(15)]{KP} study weighted averages of fixed-point
beliefs.  The identification with true marginals in~\cite[Eq.~(15)]{KP}
is an assumption.  Survey propagation also seeks averages over solutions
in this setting~\cite{SP}.  The one-step replica symmetry breaking
cavity approach models the free energies of states~\cite[Eq.~(37)]{MPglass}.
M\'ezard and Montanari~\cite[author draft, Sec.~19.2]{MM} assign
weights proportional to $e^{xF_n}$ to extremal Bethe measures and
relate their counts to BP under explicit assumptions.  Our question
about a finite graph requires neither this identification of states
nor an additive formula for $Z_H$.  For
every admissible complex BP solution $p$ let $c_p$ be its Bethe partition
value, with its absolute scale.  The data are the coefficients of
$\chi(X)=\prod_p(X-c_p)$.  A geometric analogue is the
Lyashko--Looijenga map sending a meromorphic function with prescribed
pole data to its critical-value polynomial.  See the announcement
\cite[Sec.~2]{ELSV} and the full treatment~\cite[Sec.~1.2]{ELSVfull}.
For BP we ask whether the single invariant $Z_H$ is constant on the
generic fibre of this map, equivalently whether it is rational in the
coefficients of $\chi$.  This is Conjecture~A.  It concerns all complex
solutions, including those inaccessible to positive BP iteration.

\paragraph{When do the two observations agree?}
Write $F=\mathbb C(\operatorname{coeff}\chi)$ and
$F_{\rm cov}=\mathbb C(A_m:m\ge1)$.  Theorem~\ref{thm:spectral} gives $F=F_{\rm cov}$
when removing any vertex of degree at least five from the $2$-core
leaves at most one tree component, counting isolated vertices as trees.
This includes cores that are two-vertex-connected or have maximum
degree at most four.  Conjecture~$\mathrm A^+$ asks for equality on
every connected graph.  In general the projection from the finite
ratio data to the critical values has generic degree $[F_{\rm cov}:F]$.
This counts distinct cover sequences.  The number of distinct
partition functions is $[F(Z_H):F]$.  In cycle rank two both degrees
are one for every $q$.  For $q=2$ we further show that the unordered
Bethe values and the shortest prefix of cover ratios recovering
$Z_H$ determine one another rationally.

The forward map uses the minimal-width scalar recurrence for the cover
averages, whose characteristic polynomial at infinity is $\chi$.
Mellin transforms relate exponent shifts to
multiplication~\cite[Sec.~1.3.1]{LS}, and formal stationary phase
describes local summands of a difference module at infinity~\cite[preprint,
Thm.~4]{GL}.  Here one must also show that the particular scalar period
sees every critical value.

At a root $p$, remove the exponential and leading determinant factor
from its formal stationary expansion and write the remaining series as
$1+\sum_{k\ge1}d_{p,k}z^{-k}$.  Let $P_k$ have degree less than $N$
and interpolate $P_k(c_p)=d_{p,k}$.  For cycle rank at least two,
let $\delta$ be the maximum degree of the $2$-core with degree-two
vertices retained.  A step in the proof of Theorem~\ref{thm:spectral} is
\[
 F_{\rm cov} =
 F\bigl(\operatorname{coeff}P_k : 1\le k\le\max(0,\delta-3)\bigr).
\]
This bounds the extra information needed to generate the field.
The individual series can have infinitely many nonzero terms.

Higher residue pairings go back to Saito~\cite{Saito}.
Matsubara-Heo~\cite[Thm.~2.5]{MH} gives a stationary-phase formula
for cohomological intersection numbers.  In the study of Feynman
integrals, Mizera and Pokraka~\cite[Sec.~3]{MP} discuss the finite
calculation of polynomial connection matrices.  Brunello, Chestnov
and Page~\cite[Sec.~3.4]{BCP} recover the two coefficients of a system
affine in the regulator when the leading regularized intersection
matrix is invertible.  The coefficients $d_{p,k}$ above belong to
individual local periods.  The bound $\delta-3$ comes from the orders of
the vertex differential equations and the normalization at zero sheets.
The object being recovered is the field of the entire cover sequence.

\section{Pair models, BP roots and graph covers}\label{sec:model}

\emph{Content.}  This section fixes the objects of all later sections:
the pair model, its admissible complex BP roots and Bethe values, their
generic number $N_q$, the cover averages $A_m$, and the exponent family
$\mathcal U_z$.  At $z=\infty$ its fibre is the space of functions on the
roots; at a positive integer $z=M$ the reading $\ell_M$ returns cover
averages from marked classes.  \emph{Proofs.}  Appendix~\ref{app:foundations},
except Lemma~\ref{lem:model-wiring}, which is proved here; the integral
representation is known.  \emph{Input.}  None.

A graph is finite, undirected and loopless, and may have parallel edges,
which are distinct factors; we never introduce self-loops.  For a graph
$G$ we write $b=|E(G)|$, $q\ge2$ for the number of states, $n=q-1$,
$B_0=nb$, $d=2B_0$ and, for connected $G$, $\nu=b-|V(G)|+1$.  The letter
$m$ denotes a number of sheets, $z$ an exponent, $M$ a positive integer
value of $z$, and $u$ the variable of a generating function.

\subsection{Pair models and genericity}\label{subsec:model-pair}

\begin{definition}[Pair model]\label{def:model-pair}
A \emph{$q$-state pair model} on a graph $G$ consists of vertex weights
$\phi_v\colon\{1,\ldots,q\}\to\mathbb C^{*}$ for $v\in V(G)$ and, for
each edge $e$, an orientation $e=vw$ and an invertible matrix
$W_e\in GL_q(\mathbb C)$ whose rows are indexed by the states of $v$
and whose columns are indexed by the states of $w$.  At an isolated
vertex we also require $\sum_a\phi_v(a)\neq0$.  The partition function
is
\begin{equation}\label{eq:model-Z}
  Z_G=\sum_{\sigma\colon V(G)\to\{1,\ldots,q\}}
      \prod_{v}\phi_v(\sigma_v)\prod_{e=vw}W_e(\sigma_v,\sigma_w).
\end{equation}
Transposes never carry complex conjugation.  The parameter space
$\mathcal T_G=\prod_v(\mathbb C^*)^q\times\prod_eGL_q(\mathbb C)$ is
irreducible.  A property holds for \emph{generic weights} if it holds
on a nonempty Zariski open subset of $\mathcal T_G$; the open set may
depend on $G$ and $q$.
\end{definition}

Finitely many generic conditions can always be imposed together.  The
positive real points are Zariski dense in $\mathcal T_G$, so every generic
statement applies to some positive models, but not necessarily to a given
one.  For the counts of Propositions~\ref{prop:model-degree}
and~\ref{prop:model-hodge} only the edge matrices need to be generic
(Appendix~\ref{subsec:model-A-critical}).

Results are stated for connected graphs.  When a bridge deletion in
Section~\ref{sec:resonance} produces $H=H_1\sqcup H_2$, possibly with
isolated vertices, all objects below are formed componentwise
(Remark~\ref{rem:model-disconnected}); an isolated vertex contributes the
scalar $\sum_a\phi_v(a)$ to $Z$, its $m$th power to $A_m$, and a point to
the message space.

\subsection{Admissible projective messages}\label{subsec:model-admissible}

A \emph{leg} is a pair $i=(v,e)$ with $v$ an endpoint of $e$.  Let
$I_v$ be the set of legs at $v$.  For $e=vw$ we write $i=(v,e)$ and
$j=(w,e)$ for its two legs.  On each leg we place a projective message
$s_i\in\mathbb P^n$, the message arriving at $v$ along $e$.

\begin{definition}[Admissible roots and Bethe values]\label{def:model-admissible}
On $X=\prod_i\mathbb P^n$ put
\begin{equation}\label{eq:model-R}
  f_v=\sum_{a=1}^{q}\phi_v(a)\prod_{i\in I_v}s_{ia},\qquad
  L_e=s_j^{\mathsf T}W_e^{-1}s_i,\qquad
  R=\frac{\prod_vf_v}{\prod_eL_e}.
\end{equation}
Each leg occurs once in a numerator and once in the denominator, so
$R$ is a rational function on $X$.  Let
$U=\{s\in X:\ f_v(s)\neq0,\ L_e(s)\neq0\ \text{for all }v,e\}$.
The \emph{projective BP equations} are
\begin{equation}\label{eq:model-bp}
  s_i\parallel W_e\,\partial_{s_j}f_w,\qquad
  s_j\parallel W_e^{\mathsf T}\,\partial_{s_i}f_v\qquad(e=vw).
\end{equation}
An \emph{admissible root} is a point of $U$ satisfying
\eqref{eq:model-bp}.  We write $\mathcal P=\mathcal P(G)$ for the set
of admissible roots and call $c_p=R(p)$, also written $Z_B(p)$, the \emph{Bethe value} of
$p\in\mathcal P$.
\end{definition}

The vector $g_i=\partial_{s_i}f_v\in\mathbb C^q$ is the cavity product
at $v$ with the leg $i$ removed, so \eqref{eq:model-bp} is the
sum-product update of~\cite[Eqs.~(5)--(6)]{KFL} for arriving messages.
The set $U$ removes exactly the points where a vertex belief ($f_v=0$) or
an edge belief ($L_e=0$) cannot be normalized; the further solutions on
$X\setminus U$ created by clearing denominators are never counted.  Zero
coordinates $s_{ia}=0$ are \emph{not} excluded.  At an admissible root
\begin{equation}\label{eq:model-bethe}
  g_i^{\mathsf T}W_eg_j=\frac{f_vf_w}{L_e},\qquad
  c_p=\prod_v f_v^{\,1-\deg v}\prod_{e=vw}g_i^{\mathsf T}W_eg_j ,
\end{equation}
the second expression being independent of the representatives; thus
$c_p$ is the Bethe partition function at the fixed point $p$.

\begin{proposition}[Admissible roots as critical points]\label{prop:model-critical}
Let $G$ be a graph and $q\ge2$.
\begin{enumerate}
\item On $U$ the logarithmic differential $d\log R$ vanishes exactly at
  the admissible roots, and its zero scheme coincides with the scheme
  defined by \eqref{eq:model-bp}.
\item There is a resolution $\pi\colon Y\to X$, an isomorphism over $U$,
  such that $B=\pi^{-1}(X\setminus U)$ is a simple normal crossing
  divisor, every component of $B$ has $\operatorname{ord}R=\pm1$, and
  $d\log R$ is a nowhere vanishing section of $\Omega^1_Y(\log B)$ along
  $B$.  In particular no zero of $d\log R$ escapes to the excluded set.
\item For generic weights $\mathcal P$ is finite, every root is a simple
  zero of $d\log R$, and the roots avoid any fixed proper Zariski closed
  subset of $X$; in particular all coordinates $s_{ia}$ and all sums
  $\sum_a s_{ia}$ are nonzero.  The Bethe values $c_p$ are nonzero and
  pairwise distinct, and $Z_G\neq0$.
\item The incidence variety of weights together with one marked
  admissible root is smooth and irreducible, of the dimension of the
  parameter space.  Hence the roots form a single orbit under the
  monodromy of a finite \'etale cover over a nonempty open set of weights.
\item Let $\vartheta$ be one entry of some $\phi_v$ or $W_e$ and
  $\partial_\vartheta=\vartheta\,\partial/\partial\vartheta$.  Then
  $\partial_\vartheta\log c_p=\beta_\vartheta(p)$, the corresponding
  entry of the normalized vertex or edge belief at $p$.
\end{enumerate}
\end{proposition}

The proof is in Appendices~\ref{subsec:model-A-critical}
and~\ref{subsec:model-A-resolution}.  Part~2 replaces a compactness
argument: all residues of $d\log R$ along $B$ are $\pm1$, so no root
degenerates to a non-normalizable point at generic weights.

\subsection{The generic degree}\label{subsec:model-degree}

For a finite set $I$ of legs let
\begin{equation}\label{eq:model-local}
  F_I(x)=\sum_{A\subseteq I,\ |A|\ge2}(|A|-1)\prod_{i\in A}x_i,\qquad
  \mu_q(r_i:i\in I)=[x^r]\sum_{l=0}^{q-1}F_I(x)^l ,
\end{equation}
with $\mu_q=1$ for $I=\varnothing$.  A labelling $r\colon E(G)\to
\{0,\ldots,n\}$ puts the label $r_e$ on both legs of $e$.

\begin{proposition}[Generic degree]\label{prop:model-degree}
For generic weights the number of admissible roots is
\begin{equation}\label{eq:model-Nq}
  N_q(G)=\sum_{r\colon E(G)\to\{0,\ldots,q-1\}}
         \prod_{v\in V(G)}\mu_q\bigl(r_{e(i)}:i\in I_v\bigr),
\end{equation}
where $e(i)$ is the edge of the leg $i$.  Moreover
$N_q(G)=\chi_c(U)=\int_Yc_{d}\bigl(\Omega^1_Y(\log B)\bigr)$.
\begin{enumerate}
\item For $q=2$, $\mu_2$ equals $1$ on the empty label set and $k-1$ on
  a vertex with $k\ge1$ labelled legs, so
  $N_2(G)=\sum_{S\subseteq E}\prod_v\varphi(d_S(v))$ with
  $\varphi(0)=1$, $\varphi(k)=k-1$.  This is the generic degree of
  binary BP in~\cite[Thm.~1.1]{Degree}.
\item A vertex of degree one forces the label $0$ on its edge, and a
  vertex of degree two forces equal labels on its two edges with
  weight $1$.  Hence $N_q=1$ for a tree and $N_q=q$ for a connected
  unicyclic graph, and $N_q$ is unchanged by deleting a leaf or
  subdividing an edge.
\item $N_q$ is multiplicative over connected components.
\end{enumerate}
\end{proposition}

The local factor counts ordered sequences of at most $q-1$ subsets of
the legs, each of size at least two and weighted by $|A|-1$, in which
the leg $i$ occurs exactly $r_i$ times.  Only the number of uses of each
edge is matched between its two endpoints; the order of the subsets at
two adjacent vertices is not.

\begin{example}[The running example]\label{ex:model-k4}
For $K_4$ one gets $N_2(K_4)=48$ and $N_3(K_4)=6543$.  For $q=3$ the
labellings supported on the empty set, on a cycle, and on five edges
contribute $1$, $7\cdot2$ and $6(87-1-3\cdot2)$.  If all six edges are
used, a vertex at which at least two edges carry the label $2$ has
weight $4$, and the other vertices have weight $2$.  The numbers of
labellings with $0,\ldots,4$ such vertices are $10,16,12,16,10$, which
gives $16(10+16\cdot2+12\cdot4+16\cdot8+10\cdot16)$.  Deleting the edge
$13$ leaves a theta graph with $N_2=8$ and $N_3=87$; its two vertices of
degree two can be smoothed, and $87$ is the number for two vertices
joined by three parallel edges.  Deleting also $24$ leaves the square,
with $N_q(C_4)=q$.
\end{example}

The count has a Hodge-theoretic refinement, which controls the shape of
the lattices of Section~\ref{subsec:model-family}.  For an integer
$l\ge2$ let $U^{(l)}=\{(s,y):s\in U,\ y^l=R(s)\}$, and let $\chi$ be a
nontrivial character of the deck group $\mathbb Z/l\mathbb Z$.  Put
\[
  F_I(x;t)=\sum_{A\subseteq I,\ |A|\ge2}(t+\cdots+t^{|A|-1})
           \prod_{i\in A}x_i,\qquad
  \mu_q(r;t)=[x^r]\sum_{k=0}^{n}F_I(x;t)^k .
\]

\begin{proposition}[Hodge refinement]\label{prop:model-hodge}
For generic weights $H^*(U^{(l)},\mathbb C)_\chi$ is concentrated in
degree $d$ and pure of weight $d$.  Its Hodge polynomial is independent
of $l$ and $\chi$ and equals
\begin{equation}\label{eq:model-hodge}
  \begin{aligned}
  \mathcal H_{G,q}(t)&=\sum_p t^p\dim\operatorname{Gr}^p_F
     H^d(U^{(l)},\mathbb C)_\chi\\
  &=\sum_{r\colon E\to\{0,\ldots,n\}}t^{\sum_e(n-r_e)}
     \prod_v\mu_q\bigl(r_{e(i)}:i\in I_v;t\bigr).
  \end{aligned}
\end{equation}
Thus $\mathcal H_{G,q}(1)=N_q(G)$, the polynomial satisfies
$\mathcal H_{G,q}(t)=t^{d}\mathcal H_{G,q}(t^{-1})$, and its
coefficients are unimodal.  Let $\varpi=\sum_C\max(\nu(C)-1,0)$ over the connected
components $C$ and $c_1$ the number of unicyclic components.  Then
\begin{equation}\label{eq:model-width}
  \min\{p:h_p\neq0\}=B_0-n\varpi,\quad
  \max\{p:h_p\neq0\}=B_0+n\varpi,\quad
  h_{B_0\pm n\varpi}=q^{c_1},
\end{equation}
where $h_p=[t^p]\mathcal H_{G,q}(t)$.
\end{proposition}

For connected $G$ with $\nu\ge2$ we write $s=n(\nu-1)$, so the Hodge
numbers live in $[B_0-s,B_0+s]$ and the extreme ones are $1$.  For two
vertices joined by three parallel edges and $q=3$ one finds
$\mathcal H=t^4(1+17t+51t^2+17t^3+t^4)$.

\subsection{Labelled covers}\label{subsec:model-covers}

\begin{definition}[Cover averages]\label{def:model-cover}
Let $m\ge1$.  A \emph{labelled $m$-sheeted cover} of $G$ is given by a
permutation $\pi_e\in S_m$ for each edge $e=vw$: its vertices are
$(v,k)$ with $v\in V(G)$, $k\in\{1,\ldots,m\}$, and each $e$ lifts to
the $m$ edges $(v,k)(w,\pi_e(k))$, carrying the same identifier
structure.  The lifted model copies $\phi_v$ to every $(v,k)$ and $W_e$
to every lift of $e$.  Its partition function is $Z_{G,\pi}$.  Put
\begin{equation}\label{eq:model-Am}
  A_m(G)=\frac1{(m!)^{b}}\sum_{(\pi_e)\in S_m^{E}}Z_{G,\pi},\qquad
  A_0=1,\qquad Z=A_1,\qquad r_m=\frac{A_m}{Z},
\end{equation}
the average over independent uniform permutations on the edges, and
$A(u)=\sum_{m\ge0}A_mu^m$ as a formal power series.
\end{definition}

Each $A_m$ is a polynomial in the weights.  Multiplying all weights of
one factor by $\lambda$ multiplies $A_m$ by $\lambda^m$ and $r_m$ by
$\lambda^{m-1}$.  For disjoint unions
$A_m(H_1\sqcup H_2)=A_m(H_1)A_m(H_2)$.

The finite averages have a known integral representation.  For ordinary
factor graphs with nonnegative local functions, Huang expresses the
$m$-sheeted average by putting a uniformly random complex unit vector
and its conjugate on the two sides of each edge and integrating against
the Fubini--Study probability
measure~\cite[Def.~87, Lemma~88, Prop.~90]{HuangThesis}.  The same
average is computed by the symmetrized projection
$P_e=(m!)^{-1}\sum_{\pi\in S_m}P_{e,\pi}$ on each
edge~\cite[Sec.~VI, Def.~40, Thm.~42]{HV}.  The one-edge identity behind
both, that the $m$-th tensor power of a random pure state averages to the
symmetric projector divided by its rank, is in~\cite[Prop.~6]{Harrow}
and~\cite[Eqs.~(5.49)--(5.50)]{Wood}.  We only rewrite this
representation in the coordinates of $R$.

For each edge $e=vw$ write $s_i=W_ev_e$ and $s_j=w_e$ with column
vectors $v_e,w_e$, so that $L_e=w_e^{\mathsf T}v_e$.  In the affine
chart $v_e=(x_e,1)$, $w_e=(y_e,1)$ put
\begin{equation}\label{eq:model-Omega}
  \Omega=\bigwedge_e\frac{n!}{(2\pi i)^n}
     \frac{\bigwedge_{\alpha=1}^{n}(dy_{e\alpha}\wedge dx_{e\alpha})}
          {(1+y_e^{\mathsf T}x_e)^{q}},\qquad
  \Gamma=\prod_e\bigl\{[w_e]=[\overline{v_e}]\bigr\},\qquad
  \Pi(z)=\binom{z+n}{n}.
\end{equation}
Here $\Omega$ is a nowhere vanishing holomorphic top form on
$X^\circ=\{\prod_eL_e\neq0\}$, independent of the chart, and
$\Gamma\subset X^\circ$ is a real $d$-cycle oriented as the complex
projective spaces; only the restriction of $\Omega$ to $\Gamma$ is a
probability measure.

\begin{proposition}[Integral representation]\label{prop:model-integral}
For every model and every integer $m\ge0$,
\begin{equation}\label{eq:model-integral}
  A_m=\Pi(m)^{b}\int_\Gamma R^m\,\Omega,\qquad
  A(u)=\Pi(\theta)^{b}\int_\Gamma\frac{\Omega}{1-uR}
  \quad(\theta=u\,\partial_u),
\end{equation}
the second identity holding coefficientwise.  The zeros of $R$ on
$\Gamma$ are allowed.
\end{proposition}

For nonnegative weights the first identity is the representation of
\cite{HuangThesis,HV} after absorbing $W_e$ into one endpoint; both
sides are polynomials in the weights, which gives the complex case
(Appendix~\ref{subsec:model-A-integral}).  What follows is not part of
the known representation: we replace $m$ by an exponent $z$ and study
the resulting family of cohomology classes.

\subsection{The exponent family and the Koszul fibre}\label{subsec:model-family}

Let $\pi\colon Y\to X$ and $B$ be as in
Proposition~\ref{prop:model-critical}, and write $B=B_++B_-$ where
$B_+$ is the reduced inverse image of the numerators and $B_-$ that of
the denominators, so $\operatorname{div}R=B_+-B_-$.  Put
\[
  \mathcal E=\Omega^1_Y(\log B),\qquad
  \mathcal L=\mathcal O_Y(-B_-),\qquad \eta=d\log R\in H^0(Y,\mathcal E).
\]

\begin{definition}[Exponent family]\label{def:model-family}
On $Y\times\mathbb P^1$, with homogeneous coordinates $[a:c]$ on
$\mathbb P^1$, consider the complex
\begin{equation}\label{eq:model-complex}
  \mathcal K^p=(\wedge^p\mathcal E\otimes\mathcal L)\boxtimes
               \mathcal O_{\mathbb P^1}(p),\qquad
  \partial=a\,d+c\,\eta\wedge ,
\end{equation}
with the Hodge filtration $F^p$ by form degree $\ge p$.  Let
$\mathcal V=R^{d}\mathrm{pr}_*\mathcal K^\bullet$ and
$\mathcal U=\mathcal V(-B_0)$.  We use the exponent $z=c/a$ and
$\epsilon=1/z$ near $z=\infty$.  The fibre $\mathcal U_z$ at finite $z$
is the hypercohomology of $(\wedge^\bullet\mathcal E\otimes\mathcal L,
d+z\eta\wedge)$, and the fibre at $\infty$ is that of the Koszul
complex $(\wedge^\bullet\mathcal E\otimes\mathcal L,\eta\wedge)$.  We call
$\mathcal U_\infty$ the \emph{Koszul fibre}.
\end{definition}

The twist by $\mathcal O(-B_0)$ makes $\operatorname{gr}^{B_0}_F\mathcal U$
a trivial bundle; in the chart at infinity a class of form degree $p$
is multiplied by $\epsilon^{p-B_0}$.

\begin{proposition}[Lattice and fibres]\label{prop:model-lattice}
Assume the weights generic.
\begin{enumerate}
\item $R^k\mathrm{pr}_*\mathcal K^\bullet=0$ for $k\neq d$, and
  \[
  \operatorname{gr}^p_F\mathcal V=H^{d-p}(Y,\wedge^p\mathcal E\otimes
  \mathcal L)\otimes\mathcal O(p),\qquad
  \mathcal U\simeq\bigoplus_{p=0}^{d}\mathcal O(p-B_0)^{h_p},
  \]
  with $h_p$ the Hodge numbers of Proposition~\ref{prop:model-hodge}.
  The filtration $F$ is the Harder--Narasimhan filtration.  Every
  summand $\mathcal O(k)$ of $\mathcal U$ has $|k|\le B_0$, and the
  degrees add up to $\sum_ph_p(p-B_0)=0$ by the symmetry $h_p=h_{d-p}$.
\item For $z\notin\mathbb Z$, $\mathcal U_z=H^d(U,\mathbb L_z)$, where
  $\mathbb L_z$ is the local system of horizontal sections $R^{-z}$ of
  $d+z\,d\log R$.  The groups $H^k(U,\mathbb L_z)$ vanish for $k\neq d$,
  $H^d$ has dimension $N_q(G)$, and $H^d_c(U,\mathbb L_z)\to
  H^d(U,\mathbb L_z)$ is an isomorphism.  For rational $0<z<1$, $F$ is
  the Hodge filtration.
\item $\mathcal U_0=H^d(Y\setminus B_+,B_-\setminus B_+;\mathbb C)$ and
  $\mathcal U_1\simeq H^d(Y\setminus B_-,B_+\setminus B_-;\mathbb C)$.
\item Evaluation at the roots identifies the Koszul fibre with the
  functions on the roots,
  \[
  \mathcal U_\infty\xrightarrow{\ \sim\ }\mathbb C^{\mathcal P},\qquad
  [\omega]\longmapsto\bigl(\omega(p)/\Omega(p)\bigr)_{p\in\mathcal P}.
  \]
  The Koszul complex is exact away from $\mathcal P$, so a top form
  that is regular near $\mathcal P$, possibly with poles along $B$,
  defines a class in the same fibre.  The class of $R^j\Omega$ goes to
  $(c_p^j)_p$, and the classes $[R^j\Omega]$, $0\le j<N_q(G)$, form a
  basis of $\mathcal U_\infty$.
\end{enumerate}
\end{proposition}

This Koszul complex of $\eta$ is not the Koszul complex of the universal
edge-incidence ring of~\cite{Degree}.  The induced filtration on
$\mathbb C^{\mathcal P}$ does not assign Hodge types to individual roots.

\paragraph{Pairing and beliefs.}
For finite $z$ define
\begin{equation}\label{eq:model-pairing}
  \mathcal B_z\colon\mathcal U_{1-z}\otimes\mathcal U_z\to\mathbb C,\qquad
  \mathcal B_z(\xi,\zeta)=\operatorname{Tr}_Y(R\,\xi\wedge\zeta),
\end{equation}
using the total exterior product in hypercohomology and the Serre trace
in total degree $2d$.  Let $J_p$ be the Jacobian of the simultaneous
projective BP update at $p$ and $\Delta_p=\det(I-J_p)$.  The
\emph{Bethe pairing} on $\mathbb C^{\mathcal P}$ is
\begin{equation}\label{eq:model-bethe-pairing}
  \langle f,g\rangle=\sum_{p\in\mathcal P}\frac{c_p}{\Delta_p}f(p)g(p).
\end{equation}

\begin{proposition}[Duality and beliefs]\label{prop:model-duality}
For generic weights:
\begin{enumerate}
\item $\mathcal B_z$ is regular for finite $z$ and compatible
  with the Gauss--Manin connections $\nabla^{z}$ in the weight
  directions:
  $\partial\mathcal B_z(\xi,\zeta)=\mathcal B_z(\nabla^{1-z}_\partial\xi,\zeta)
  +\mathcal B_z(\xi,\nabla^z_\partial\zeta)$.  It is compatible with the
  shifts of Proposition~\ref{prop:model-shift}:
  \begin{equation}\label{eq:model-pairing-shift}
    \mathcal B_z(x,S_zy)=\mathcal B_{z+1}(S_{-z}x,y)\qquad
    (x\in\mathcal U_{1-z},\ y\in\mathcal U_{z+1}).
  \end{equation}
  As a pairing $\iota^*\mathcal U\otimes\mathcal U\to\mathcal O$ with
  $\iota(z)=1-z$, it is perfect at every point of $\mathbb P^1$.
\item $\mathcal B_z$ extends holomorphically to $z=\infty$, and under the
  identification of Proposition~\ref{prop:model-lattice}(4) its value
  there is a nonzero constant multiple, independent of $p$, of
  $\langle\ ,\ \rangle$.  In coordinates in which each edge has dual
  bases with both messages at the root equal to the last basis vector,
  $\det\operatorname{Hess}\log R(p)=(-1)^{B_0}\Delta_p$.  The Bethe
  pairing is nondegenerate and $(F^i)^\perp=F^{d+1-i}$.  In particular,
  for connected $G$ with $\nu\ge2$ and $H_j=F^{B_0+s-j}$, one has
  $H_j^\perp=H_{2s-1-j}$.
\item Multiplication by any entry $\beta_\vartheta$ of the normalized
  beliefs satisfies $\beta_\vartheta F^i\subseteq F^{i-1}$ on
  $\mathbb C^{\mathcal P}$.  It is the value at $\epsilon=0$ of
  $\epsilon\nabla^{1/\epsilon}_{\partial_\vartheta}$.
\end{enumerate}
\end{proposition}

\paragraph{Shifts.}
Multiplication by $R$ maps the complex at $z+1$ to the complex at $z$,
since $(d+z\eta)(R\alpha)=R(d+(z+1)\eta)\alpha$.

\begin{proposition}[Shift]\label{prop:model-shift}
Multiplication by $R$ defines a rational isomorphism
$S_z\colon\mathcal U_{z+1}\to\mathcal U_z$ commuting with the weight
connections.  It is regular and invertible for every finite $z\neq0$,
and also at $z=\infty$, where $S_\infty$ is multiplication by $c_p$ on
$\mathbb C^{\mathcal P}$.
\end{proposition}

The relation with the generating function is a Mellin correspondence.
On $\widetilde U=\{(s,u):s\in U,\ u\neq0,\ 1-uR(s)\neq0\}$ with the
twisting factor $u^{-z}$ one has, for $z\notin\mathbb Z$,
\begin{equation}\label{eq:model-mellin}
  H^{d+1}(\widetilde U;u^{z})\simeq H^d(U;\mathbb L_z),\qquad
  \Bigl[\frac{\Omega\wedge du/u}{1-uR}\Bigr]\longmapsto[\Omega],
\end{equation}
under which $\theta$ becomes multiplication by $z$ and $u^{-1}$ becomes
multiplication by $R$ (Appendix~\ref{subsec:model-A-family}); this
concerns cohomology, not the minimal equation of a particular period.

\subsection{Marked classes and shifts}\label{subsec:model-marked}

The two ends of the exponent line are linked by one class coming from
the denominators.  For an edge $e$ let $\xi_i,\xi_j$ be the
hyperplane classes of its two legs.  The class
$\gamma_e=\sum_{k=0}^n(-1)^k\xi_i^{n-k}\xi_j^k$ vanishes on the
divisor $D_e=\{L_e=0\}$ and lifts uniquely to
$\alpha_e\in H^n(X_e,\Omega^n_{X_e}(\log D_e)(-D_e))$.  The product
$\alpha_X=\bigwedge_e\alpha_e$ pulls back to a class
$e_0\in F^{B_0}\mathcal U_0$ whose image $\alpha$ in the middle graded
piece $\operatorname{gr}^{B_0}_F\mathcal U$ is constant in $z$.

\begin{proposition}[The denominator class]\label{prop:model-denominator}
For generic weights:
\begin{enumerate}
\item $\operatorname{Tr}_Y(R\,\alpha\wedge\alpha)=(-1)^{B_0}Z_G$, and
  $\alpha$ is killed by the multiplication by every belief on the
  graded pieces.
\item $e_0$ is horizontal in the weight directions.
\item There are global sections $e(z)$ of $F^{B_0}\mathcal U$ with image
  $\alpha$ in $\operatorname{gr}^{B_0}_F$, with $e(0)=e_0$, and with any
  prescribed lift of $\alpha$ at $z=\infty$.  For each of them
  $\mathcal B_z(e(1-z),e(z))=(-1)^{B_0}Z_G$.
\end{enumerate}
\end{proposition}

\begin{definition}[Readings and marked classes]\label{def:model-marked}
For a positive integer $M$ define linear forms
$\ell_M\colon\mathcal U_M\to\mathbb C$ by
\begin{equation}\label{eq:model-reading}
  \ell_1(t)=(-1)^{B_0}\mathcal B_1(e_0,t),\qquad
  \ell_M(t)=\ell_1(S_1S_2\cdots S_{M-1}t).
\end{equation}
We call $\ell_M$ the \emph{reading} at $M$.  For $j\in\mathbb Z$ let
\begin{equation}\label{eq:model-marked}
  E_j(z)=\Pi(z+j)^{b}\,[R^j\Omega],
\end{equation}
the rational section of $\mathcal U$ defined by the class of
$\Pi(z+j)^bR^j\Omega$ at nonintegral $z$.  When $E_j$ is regular at
$z=M$, its value $E_j(M)\in\mathcal U_M$ is the \emph{marked class}
of index $j$ at $M$.
\end{definition}

\begin{proposition}[Reading the cover averages]\label{prop:model-reading}
For generic weights:
\begin{enumerate}
\item Each $\ell_M$ is horizontal for the weight connection.
\item For $j\ge0$ and $M\ge1$ the section $E_j$ is regular at $z=M$, and
  \begin{equation}\label{eq:model-read-identity}
    \ell_M\bigl(E_j(M)\bigr)=A_{M+j}.
  \end{equation}
\item $\ell_1(e(1))=Z_G$ for every section $e$ as in
  Proposition~\ref{prop:model-denominator}(3).  More generally,
  $\ell_1(g(1))=Z_G$ for every global section $g$ of $\mathcal U$ with
  $g(0)=e_0$.
\end{enumerate}
\end{proposition}

\begin{proposition}[Marked classes and the connection at infinity]\label{prop:model-infinity}
For generic weights and $j\ge0$:
\begin{enumerate}
\item The section $E_j$ is regular at $z=\infty$.  Its finite poles lie
  in $\{0,-1,\ldots,-j\}$, each of order at most $b$.
\item Under the identification $\mathcal U_\infty\simeq\mathbb C^{\mathcal
  P}$ of Proposition~\ref{prop:model-lattice}(4),
  \[
    E_j(\infty)=(\gamma_p\,c_p^{\,j})_{p\in\mathcal P},\qquad
    \gamma_p=(n!)^{-b}\quad\text{for every }p .
  \]
  In particular $E_0(\infty),\ldots,E_{N-1}(\infty)$ form a basis of
  $\mathcal U_\infty$, $N=N_q(G)$.
\item In a local frame of $\mathcal U$ near $z=\infty$ (and near a fixed
  generic weight) whose value at $\infty$ is the basis of indicator
  functions of the roots, the weight connection has the form
  \[
    \nabla^z_\partial=\partial+z\,\operatorname{diag}\bigl(\partial\log c_p
    \bigr)_{p\in\mathcal P}+O(1),
  \]
  where $O(1)$ is holomorphic in $\epsilon=1/z$ at $\epsilon=0$.  By
  Proposition~\ref{prop:model-critical}(5) the diagonal entries are the
  beliefs $\beta_\vartheta(p)$ when $\partial=\partial_\vartheta$.
\end{enumerate}
\end{proposition}

At $M=1$ the marked classes $E_{m-1}(1)$ are read as the $m$-sheeted
averages; Section~\ref{sec:resonance} keeps the exponent $1$ and varies
only the index.  The integer $M$ is a value of the exponent, not a
number of sheets.

The same classes give the Koszul relation of
Proposition~\ref{prop:model-lattice}(4) a cover interpretation.  Write
$N=N_q(G)$ and
\[
  \chi_G(\lambda)=\prod_{p\in\mathcal P}(\lambda-c_p).
\]

\begin{proposition}[Recurrence of the cover averages]\label{prop:model-recurrence}
For generic weights there are functions $\kappa_0(\epsilon),\ldots,
\kappa_{N}(\epsilon)$, rational and regular at $\epsilon=0$, with
$\kappa_N=1$ and $\sum_j\kappa_j(0)\lambda^j=\chi_G(\lambda)$, such that
$\sum_{j=0}^{N}\kappa_j(\epsilon)[R^j\Omega]=0$ in the degree-$d$
hypercohomology of $(\Omega^\bullet_Y(\log B)(kB),\ \epsilon\,d+\eta\wedge)$
over the local ring of $\epsilon=0$, for $k$ large, and
\begin{equation}\label{eq:model-recurrence}
  \sum_{j=0}^{N}\kappa_j(1/M)
     \Bigl(\frac{\Pi(M)}{\Pi(M+j)}\Bigr)^{b}A_{M+j}=0
\end{equation}
for all sufficiently large integers $M$.  After clearing denominators
the coefficients are polynomials in $M$, and the characteristic
polynomial formed by their leading coefficients is a constant multiple
of $\chi_G$.  If \eqref{eq:model-recurrence} holds for $M\ge m_0$,
multiplying all coefficients by $\prod_{k<m_0}(M-k)$ gives a recurrence
with polynomial coefficients valid for every integer $M\ge0$.
\end{proposition}

The minimal width is exactly $N$ (Appendix~\ref{app:periods}).  The
formal solutions are the local periods at the roots.  Choose holomorphic Morse
coordinates $\log(R/c_p)=-\sum_{\alpha=1}^{d}y_\alpha^2/2$ near $p$
and a small real ball $D_p$ with a fixed orientation.

\begin{proposition}[Local periods]\label{prop:model-periods}
For generic weights and $p\in\mathcal P$,
\[
  F_p(M)=\Pi(M)^b\int_{D_p}R^M\Omega\ \sim\
  c_p^M\,C_p\Bigl(1+\frac{c_{p1}}M+\frac{c_{p2}}{M^2}+\cdots\Bigr),
  \qquad C_p\neq0,
\]
as $M\to\infty$.  Each of these series is a formal solution of
\eqref{eq:model-recurrence}.  Up to the factor $C_p$ it is the unique
formal solution of the form $c_p^MM^{\alpha}(1+O(M^{-1}))$, which forces
$\alpha=0$, and the $N$ series together form a formal fundamental
system.
\end{proposition}

This does not assert that the actual sequence $A_m$ involves every
$c_p$ with a nonzero coefficient.

\subsection{Leaves and subdivisions}\label{subsec:model-leaves}

Two reductions of the graph preserve every cover average; they are
identities of finite sums over wirings.

\begin{lemma}[Finite wiring identities]\label{lem:model-wiring}
\begin{enumerate}
\item Let $u$ be a vertex of degree one, joined by $e=vu$ to $v\neq u$.
  Let $G'=G-u$ with $\phi'_v(a)=\phi_v(a)\sum_cW_e(a,c)\phi_u(c)$ and
  all other weights unchanged.  Then $A_m(G)=A_m(G')$ for all $m\ge0$.
\item Let $u$ be a vertex of degree two with edges $e_1=vu$ and
  $e_2=uw$, where $v\neq w$.  Let $G'$ be obtained by replacing the path
  $vuw$ by one edge $e=vw$ with
  $W_e=W_{e_1}\operatorname{diag}(\phi_u)W_{e_2}$.  Then
  $A_m(G)=A_m(G')$ for all $m\ge0$.  If $G'$ acquires parallel edges
  they are kept as distinct edges.
\end{enumerate}
In both cases the map from weights of $G$ to weights of $G'$ is
dominant, and $N_q(G)=N_q(G')$.  For generic weights of $G$, forgetting
the messages on the removed legs and keeping the others defines a
bijection $\mathcal P(G)\to\mathcal P(G')$ that preserves the Bethe
values $c_p$.
\end{lemma}

\begin{proof}
In case~1 each lift $(u,k)$ is a leaf attached to $(v,\pi_e^{-1}(k))$;
summing its state gives the factor $\sum_cW_e(a,c)\phi_u(c)$ there, and
the result is a cover of $G'$ independent of $\pi_e$.  In case~2,
summing the state at $(u,\pi_{e_1}(k))$ gives the matrix
$W_{e_1}\operatorname{diag}(\phi_u)W_{e_2}$ between $(v,k)$ and
$(w,\pi_{e_2}\pi_{e_1}(k))$, and for independent uniform
$\pi_{e_1},\pi_{e_2}$ the product $\pi_{e_2}\pi_{e_1}$ is uniform and
independent of the other permutations.  Dominance holds because the
neighbouring weight of a leaf is arbitrary in case~1, and in case~2 one
may fix $W_{e_2}$ generic and obtain any $W_e$ from $W_{e_1}$.  The
equality of $N_q$ is Proposition~\ref{prop:model-degree}(2).

For the roots, recall that $c_p$ does not depend on the representatives.
In case~1 the BP equation forces the message arriving at $v$ along $e$
to be $W_e\phi_u$, where $\phi_u$ is viewed as a vector; with it, $f_v$
on $G$ equals $f_v$ on $G'$, and all other equations of $G$ are those of
$G'$.  The message arriving at $u$ is then determined by
$s_{(u,e)}\parallel W_e^{\mathsf T}g_{(v,e)}$.  In
\eqref{eq:model-bethe} the edge factor is
$g_{(v,e)}^{\mathsf T}W_e\phi_u=f_v$, $u$ contributes $f_u^0=1$, and the
exponent of $f_v$ drops by one, so $c_p$ is unchanged.  In case~2 one
may take $s_{(u,e_1)}=W_{e_1}^{\mathsf T}g_{(v,e_1)}$ and
$s_{(u,e_2)}=W_{e_2}g_{(w,e_2)}$; then the message arriving at $w$ is
parallel to $W_e^{\mathsf T}g_{(v,e_1)}$, and symmetrically at $v$, which
are the equations of $G'$.  The three numbers $f_u$,
$g^{\mathsf T}W_{e_1}g$ and $g^{\mathsf T}W_{e_2}g$ entering
\eqref{eq:model-bethe} all equal
$g_{(v,e_1)}^{\mathsf T}W_eg_{(w,e_2)}$, and $f_u$ has exponent $-1$, so
again $c_p$ is unchanged.  Thus a root of $G$ maps injectively to a root
of $G'$ with the same value, and the image consists of the roots of
$G'$ at which the finitely many additional normalizations are nonzero.
For generic weights both sides have $N_q(G)=N_q(G')$ roots, so the map is
a bijection.
\end{proof}

If the two neighbours of a vertex of degree two coincide, the reduction
would create a self-loop; we do not perform it.  The lemma concerns
sequences and root sets only.  The comparison of the bundles, pairings,
classes $e_0$ and readings along these reductions uses the minimal width
and is given in Appendix~\ref{app:periods}; Section~\ref{sec:resonance}
uses it to identify a presentation with two marked leaves with $H$.

\begin{remark}[Disjoint unions]\label{rem:model-disconnected}
If $G=G_1\sqcup G_2$, then $X=X_1\times X_2$, $R=R_1R_2$,
$\Omega=\Omega_1\wedge\Omega_2$, $\Gamma=\Gamma_1\times\Gamma_2$, and
$d\log R$ is the sum of the two pullbacks, so
$\mathcal P(G)=\mathcal P(G_1)\times\mathcal P(G_2)$ with
$c_{(p_1,p_2)}=c_{p_1}c_{p_2}$.  We define the bundle, pairing,
denominator class and readings of $G$ as the exterior tensor products
of those of $G_1$ and $G_2$.  This agrees with the direct construction
by the K\"unneth formula, and \eqref{eq:model-read-identity} for $G$
follows from the identities for $G_1$ and $G_2$ and
$A_m(G)=A_m(G_1)A_m(G_2)$.  The sections $e(z)$ and their normalization
are always chosen componentwise.
\end{remark}

\section{Rank-one degeneration and resonance}\label{sec:resonance}

\emph{Content.}  Degenerate one interaction of $G$ to rank one.  At every
positive integer exponent $M$ the first obstruction to continuing the
vanishing classes horizontally lands in the fibre of the surviving model
$H$; for a non-bridge its image is the kernel of the reading $\ell^H_M$
(Theorem~\ref{thm:resonance}), and the quotient line returns the ratios
$r_m=A_m(H)/Z_H$ (Corollary~\ref{cor:res-ratios}).  Subsection~\ref{sec:gap}
applies the same quotients to real Ising models.  \emph{Proofs.}
Appendix~\ref{app:resonance}; for the application, Appendix~\ref{app:gap}.
\emph{Input.}  Section~\ref{sec:model}.

\subsection{The degeneration and the vanishing space}\label{sec:res-setup}

Throughout this section $G$ is a finite connected loopless multigraph whose
parallel edges are distinct factors, every vertex carries $q\ge2$ states,
and $n=q-1$.  Fix an edge $e=uv$ and write its interaction as
\begin{equation}\label{eq:res-deg}
  W_e(t)=a_e b_e^{\mathsf T}+tB_e ,
\end{equation}
where $a_e,b_e\in\mathbb C^q$ have nonzero entries and $B_e$ is a
$q\times q$ matrix.  At $t=0$ the edge contributes the product
$a_e(\sigma_u)b_e(\sigma_v)$, which we absorb into the vertex weights of
$u$ and $v$.  The resulting model on $H=G-e$ is the model observed in
Sections~\ref{sec:recovery}--\ref{sec:spectrum}.  It is connected when $e$
is not a bridge; when $e$ is a bridge we write $H=H_1\sqcup H_2$ with
$u\in H_1$, $v\in H_2$.  No self-loop is created and no parallel edge is
merged.

\emph{Generic} means: the vertex weights, the matrices of the edges of $H$,
and the data $a_e,b_e,B_e$ are independent and lie in a nonempty Zariski
open subset of their parameter space.  The constructions are carried out
over the function field, in the local ring of $t=0$, and statements about
ranks and images are statements about minors, so they hold on a nonempty
Zariski open set.  In particular the absorbed weights of $H$ are generic
and $Z_H\ne0$.

Write $G_t$ for the model on $G$ with the interaction \eqref{eq:res-deg}
and, for generic $t\ne0$, $\mathcal U_z(G_t)$ and $\nabla^z$ for its
exponent family and weight connection
(Definition~\ref{def:model-family},
Proposition~\ref{prop:model-duality}).  We write $L_z$ for the family
$t\mapsto\mathcal U_z(G_t)$ over a punctured neighbourhood of $t=0$, together
with its extension over $t=0$ constructed in Appendix~\ref{app:resonance}, and
we put $Q_{H,z}=\mathcal U_z(H)$, the fibre at $z$ of the exponent family of
the absorbed model $H$.  For a disconnected $H$ the family is the exterior
tensor product of those of its components
(Remark~\ref{rem:model-disconnected}), so
$Q_{H,z}=Q_{H_1,z}\otimes Q_{H_2,z}$ in the bridge case.

\begin{proposition}[Deletion lattice]\label{prop:res-lattice}
For generic data the following hold.
\begin{enumerate}
\item The lattice $L_z$ extends to a locally free module over the local ring
  of $t=0$, the connection extends with a logarithmic pole in
  $t\partial_t$, and there is an exact sequence
  \begin{equation}\label{eq:res-cut}
    0\longrightarrow K_{e,z}\longrightarrow L_z|_{t=0}
     \xrightarrow{\ \pi_z\ }Q_{H,z}\longrightarrow0 ,
  \end{equation}
  and the identification of the quotient with $Q_{H,z}=\mathcal U_z(H)$ is
  compatible with the connection in the weights of $H$, with the pairing
  $\mathcal B_z$ up to a nonzero common factor, with the shifts and with
  the denominator class.
\item $\dim K_{e,z}=N_q(G)-N_q(H)$.  As $t\to0$, each generic admissible
  root of $G$ either converges to an admissible root of $H$ or to the
  nodal locus where both endpoint factors vanish; there are exactly
  $N_q(G)-N_q(H)$ roots $p_t$ of the second kind, and for them the Bethe
  value satisfies $c_{p_t}/t\to$ a nonzero limit.
\item The residue $\Lambda_e(z)=\nabla^z_{t\partial_t}|_{t=0}$ satisfies
  \[
     \pi_z\Lambda_e(z)=0,\qquad \Lambda_e(z)|_{K_{e,z}}=z,\qquad
     \Lambda_e(z)^2=z\,\Lambda_e(z).
  \]
\item For every positive integer $M$ the reading $\ell^G_M$ is regular on
  $L_M$, horizontal for $\nabla^M_{t\partial_t}$, and
  $\ell^G_M|_{t=0}=\ell^H_M\circ\pi_M$.
\end{enumerate}
\end{proposition}

The kernel $K_{e,z}$ counts the roots that disappear, but no class is
attached to an individual root at finite $z$.  Fix a positive integer $M$
and put $\mathscr D_t=\nabla^M_{t\partial_t}$.  Its residue has
eigenvalue $M$ on $K_{e,M}$ and $0$ on the quotient; the coincidence of
this eigenvalue with the order $M$ in $t$ is the source of the resonance.

\begin{definition}[Resonance map]\label{def:res-map}
For $k\in K_{e,M}$ choose $\tilde k\in L_M$ with $\tilde k|_{t=0}=k$ and
$(\mathscr D_t-M)\tilde k\equiv0\bmod t^M$.  Such a lift exists and is
unique modulo $t^ML_M$ (Lemma~\ref{lem:res-lift}).  Define
\begin{equation}\label{eq:res-map}
  \mathcal R_{e,M}:K_{e,M}\longrightarrow Q_{H,M},\qquad
  k\longmapsto \pi_M\Big(\big(t^{-M}(\mathscr D_t-M)\tilde k\big)
  \big|_{t=0}\Big).
\end{equation}
\end{definition}

Changing $\tilde k$ by $t^Mw$ changes the bracket by $\Lambda_e(M)w(0)$,
which $\pi_M$ kills, so $\mathcal R_{e,M}$ is well defined.  Replacing $t$
by $ct$ multiplies $\mathcal R_{e,M}$ by $c^{-M}$; the image does not
depend on the normal coordinate.  The vanishing class $k$ extends to a
formal solution of $(\mathscr D_t-M)\tilde k=0$ exactly when
$\mathcal R_{e,M}k=0$.

\begin{theorem}[Resonance image]\label{thm:resonance}
Let $G$ be a finite connected loopless multigraph with $q\ge2$ states,
$e=uv$ an edge degenerated as in \eqref{eq:res-deg}, and $H$ the absorbed
model on $G-e$.  For generic data and every positive integer $M$:
\begin{enumerate}
\item The rank of $\mathcal R_{e,M}$ does not depend on $M$.  It equals the
  rank of the map $\mathcal N_e:Q_{H,0}\to K_{e,0}$ induced by the residue
  $\Lambda_e(0)$.  At every $M$, $\mathcal R_{e,M}$ is the negative
  transpose of $\mathcal N_e$ under the perfect pairings of
  Lemmas~\ref{lem:res-dual-lattice} and~\ref{lem:res-transpose}.
\item If $e$ is not a bridge, then
  \[
     \operatorname{im}\mathcal R_{e,M}=\ker\ell^H_M,\qquad
     \operatorname{rank}\mathcal R_{e,M}=N_q(H)-1 .
  \]
\item If $e$ is a bridge and $H=H_1\sqcup H_2$, then
  \[
     \operatorname{im}\mathcal R_{e,M}
       =\ker\ell^{H_1}_M\otimes\ker\ell^{H_2}_M
       \subseteq Q_{H_1,M}\otimes Q_{H_2,M},\qquad
     \operatorname{rank}\mathcal R_{e,M}
       =\big(N_q(H_1)-1\big)\big(N_q(H_2)-1\big).
  \]
\end{enumerate}
\end{theorem}

The reading is nonzero at $M=1$ since $\ell^H_1(E_0(1))=Z_H\ne0$.
It stays nonzero at every $M$ by the invertible shifts in
\eqref{eq:model-reading}.  In
the bridge case the image is a tensor product of hyperplanes, and it is
zero as soon as one side is a tree.

\paragraph{Proof path.}
Appendix~\ref{app:resonance} proceeds in four steps.  (1)~Near the node,
where both endpoint factors vanish, the numerator of the weak edge is
$\xi\eta+th$; for $q>2$ the zero set of $h$ is a further divisor, and the
relative logarithmic forms including it give \eqref{eq:res-cut}
(Lemma~\ref{lem:res-node}).  (2)~The residue eigenvalues $0$ and $M$ allow
lifts to order $M-1$, and the obstruction at order $M$ is independent of
the lift (Lemma~\ref{lem:res-lift}); a horizontal reading annihilates it,
so $\operatorname{im}\mathcal R_{e,M}\subseteq\ker\ell^H_M$.
(3)~In the dual of the completed lattice at zero, $L_M$ consists of
the forms vanishing to order at least $M$ on horizontal lifts of
$K_{e,0}$.  Taking the coefficient of $t^M$ gives the transposition
formula (Lemmas~\ref{lem:res-dual-lattice} and~\ref{lem:res-transpose}).
(4)~A double residue at the two leaves left by the cut determines
$\ker\mathcal N_e$.  The first residue in each component kills exactly
the denominator line and a second residue there is injective
(Lemma~\ref{lem:res-marked}).  Taking the annihilator gives the stated
images (Appendix~\ref{app:res-proof}).

\begin{corollary}\label{cor:res-state-sum}
For generic data,
\[
   \operatorname{rank}\mathcal R_{e,M}
   =\sum_{\substack{r:E(H)\to\{0,\ldots,q-1\}\\
         r|_{E(J)}\not\equiv0\ \text{for each component $J$ of $H$}}}
     \ \prod_{w\in V(H)}\mu_q\bigl(r_{e(i)}:i\in I_w\bigr),
\]
where $\mu_q$ is the local weight \eqref{eq:model-local} of the state sum
of Proposition~\ref{prop:model-degree}.  In particular $\mathcal R_{e,M}\ne0$ if and only
if $G$ has cycle rank at least $2$ and $e$ lies in the $2$-core of $G$.
In the binary case the condition on $r$ says that the selected edge set
meets every component of $H$.
\end{corollary}

The number of vanishing roots and the rank are different invariants: if
$G$ is a single cycle, $q-1$ roots vanish and $\mathcal R_{e,M}=0$; for
$G=K_4$ and $e=13$, $40$ of the $48$ binary roots vanish and the rank is
$7$ (for $q=3$: $6456$ and $86$).

\begin{example}[A chord of a cycle]\label{ex:res-chord}
Suppose $H$ is a single cycle, possibly with trees attached, and $e$ is not
a bridge of $G$.  Let $\lambda_1,\ldots,\lambda_q$ be the eigenvalues of
the transfer matrix of the cycle after the trees are absorbed.  In the frame
of $Q_{H,1}$ indexed by the roots of $H$ and normalized so that the
denominator class is $(1,\ldots,1)$, the reading is
$\ell^H_1(x)=\sum_j\lambda_jx_j$, and Theorem~\ref{thm:resonance} gives
$\operatorname{im}\mathcal R_{e,1}=\{x:\sum_j\lambda_jx_j=0\}$, of rank
$q-1$.  The normalized annihilator has entries $\lambda_j/Z_H$.
\end{example}

\begin{remark}[Ising edges]\label{rem:res-ising}
For $q=2$ the theorem also holds for the Ising degeneration
$W_e=\begin{pmatrix}1+t&1\\1&1+t\end{pmatrix}$ with the remaining couplings
and fields generic.  The direction $B_e=I$ is not generic, but on the node
it takes the nonzero value $2$, so no extra divisor appears; see the end of
Appendix~\ref{app:resonance}.  We do not claim the statement on the
subfamily with all fields equal to zero.
\end{remark}

\subsection{Reading the quotient line}\label{sec:res-quotient}

Let $e$ be a non-bridge and $M=1$.  By Theorem~\ref{thm:resonance},
$\operatorname{im}\mathcal R_{e,1}$ is a hyperplane of $Q_{H,1}$; write
\[
   p:Q_{H,1}\longrightarrow Q_{H,1}/\operatorname{im}\mathcal R_{e,1}
\]
for the quotient onto a line.  We use the marked classes
$E_j(1)=\Pi(1+j)^b[R^j\Omega]\in Q_{H,1}$ of
Definition~\ref{def:model-marked},
$j\ge0$, where $b=|E(H)|$ and $\ell^H_1(E_j(1))=A_{j+1}(H)$ by
Proposition~\ref{prop:model-reading}.

\begin{corollary}[Cover ratios from the quotient]\label{cor:res-ratios}
Let $e$ be a non-bridge and the data generic.  Then $pE_0(1)\ne0$ and for
every $m\ge1$
\begin{equation}\label{eq:res-ratio}
  r_m=\frac{pE_{m-1}(1)}{pE_0(1)}=\frac{A_m(H)}{Z_H}.
\end{equation}
If $e$ is a bridge and both $H_1$ and $H_2$ contain a cycle, the same holds
with $p=p_1\otimes p_2$, where $p_i$ is the quotient of $Q_{H_i,1}$ by the
span of all partial contractions of $\operatorname{im}\mathcal R_{e,1}$
with linear forms on the other side.
\end{corollary}

The proof is in Appendix~\ref{app:res-quotient}.  The left side of
\eqref{eq:res-ratio} compares two vectors in a line; the linear form
$\ell^H_1$ is not an input.  In coordinates, choose a nonzero row vector
$\lambda$ annihilating a basis of $\operatorname{im}\mathcal R_{e,1}$ and
evaluate $\lambda E_{m-1}(1)/\lambda E_0(1)$.  The rank alone does not
suffice, since it depends only on the graph
(Corollary~\ref{cor:res-state-sum}).  The identity holds at every generic
point, so if all sheets share a common multiplier $x$ of the vertex
states, \eqref{eq:res-ratio} holds as an identity of functions $r_m(x)$.

\paragraph{Why the scale is lost.}
The vector $\lambda$ is determined only up to a factor, and the normal
coordinate $t$ rescales $\mathcal R_{e,1}$ without changing its image.
Hence the image determines the ratios \eqref{eq:res-ratio}, but not
$Z_H=\ell^H_1(E_0(1))$; when only a subspace $I\subseteq\ker\ell^H_1$ of
codimension at least two in $Q_{H,1}$ is known, the linear condition
determines the normalized reading only of classes in $I+\mathbb CE_0(1)$
(Appendix~\ref{app:res-quotient}).  One more class restores the scale:
for the normalized period-one class $C_1=[\Omega/R]\in Q_{H,1}$ of
Lemma~\ref{lem:res-class}, with $\ell^H_1(C_1)=1$,
\begin{equation}\label{eq:res-scale}
   \frac{pE_0(1)}{pC_1}=Z_H .
\end{equation}
If $H$ contains a cycle, $C_1$ and $E_0(1)$ are linearly independent for
generic data, so $C_1$ is genuinely additional.  Section~\ref{sec:recovery}
uses $C_1$ in the proof but needs no measurement of $pC_1$.  It
recovers the scale from finitely many ratios at one point.  If $H$ is a tree, $Q_{H,1}$ is a line and $r_2=Z_H$.

\subsection{Application to real Ising models}\label{sec:gap}

\emph{Content.}  Inserting endpoint indicators into the quotient line of
Theorem~\ref{thm:resonance} gives four further classes whose ratios are the
endpoint table of the deleted model.  Along a sequence of deletions these
tables split the Bethe error of a real Ising model into explicit terms
(the \hyperref[applic:gap]{Application}), with consequences for signed
couplings and parallel factors.  \emph{Proofs.}  Appendix~\ref{app:gap},
by finite real sums.  \emph{Input.}  Theorem~\ref{thm:resonance} at $M=1$,
only to read the tables.  The later sections do not use this subsection,
and the data $\rho$ of Section~\ref{sec:recovery} do not contain the
endpoint classes.

\paragraph{Setting.}
Let $q=2$ with spins $s\in\{-1,+1\}$.  Let $G=(V,E)$ be a finite loopless
multigraph, with parallel edges as separate factors, and fix finite real
couplings $J_e$ and fields $h_i$.  The weight of $\sigma\in\{\pm1\}^V$ is
$\exp(\sum_ih_i\sigma_i+\sum_{e=ij}J_e\sigma_i\sigma_j)$ and $Z$ is their sum.
Let $G_{\ne}$ be the spanning subgraph of edges with $J_e\ne0$.  Cycles of
length two count as cycles.  The model is \emph{balanced} if
$\prod_{e\in C}\operatorname{sgn}J_e=1$ for every cycle $C$ of $G_{\ne}$.
Equivalently there are $\tau_i\in\{\pm1\}$ with $\tau_i\tau_jJ_e>0$ on
$G_{\ne}$~\cite{Harary}\cite[Sec.~2.5]{W15}.  The fields play no role in this
condition and attractive models ($J_e\ge0$) are balanced.

Let $\mathbb L$ be the local polytope of vertex tables $\beta_i$ and edge
tables $\beta_e$ with matching marginals.  With
$I(\beta_e)=\operatorname{KL}(\beta_e\,\|\,\beta_i\otimes\beta_j)$ and
$\operatorname{KL}(P\,\|\,Q)=\sum P\log(P/Q)$ we write
\[
  -F_B(\beta)=\sum_i\bigl(\mathbb E_{\beta_i}[h_i\sigma_i]+H(\beta_i)\bigr)
     +\sum_{e}\bigl(\mathbb E_{\beta_e}[J_e\sigma_i\sigma_j]-I(\beta_e)\bigr),
  \qquad Z_B^*=\max_{\beta\in\mathbb L}e^{-F_B(\beta)} .
\]
For a positive $2\times2$ table $P$ let
$\operatorname{cr}(P)=P(-,-)P(+,+)/(P(-,+)P(+,-))$.  This cross ratio is unchanged by
positive row and column scalings, and $\operatorname{cr}(e^{J_est})=e^{4J_e}=:\operatorname{cr}_e$.

\paragraph{The adjusted deletion sequence.}
Fix $\beta\in\mathbb L$ whose vertex marginals $\mu_i=\beta_i$ are positive.  For
$e=ij$ let $\bar\beta_e$ be the unique positive table with marginals
$\mu_i,\mu_j$ and cross ratio $\operatorname{cr}_e$~\cite[Lemma~1]{WT}, and put
$\mathsf L_e=\bar\beta_e/(\mu_i\otimes\mu_j)$ entrywise.  For a spanning subgraph
$G'\subseteq G_{\ne}$ and functions $y_i$ with
$\sum_s\mu_i(s)y_i(s)=0$ put
\[
  S_{G'}(y)=\sum_\sigma\prod_i\mu_i(\sigma_i)e^{y_i(\sigma_i)}
            \prod_{e\in G'}\mathsf L_e(\sigma_i,\sigma_j).
\]
The Ising weight equals $\prod_i\mu_i\prod_{e\in G_{\ne}}\mathsf L_e$ times
$e^{c+\sum_iy^0_i(\sigma_i)}$ for a unique constant $c$ and unique such
$y^0$, and then $S_{G_{\ne}}(y^{0})=Z\,e^{F_B(\mu,\bar\beta)}$.
Choose a spanning forest $T$ of $G_{\ne}$ and order the
$k=\nu(G_{\ne})$ edges outside $T$ as $e_1,\dots,e_k$.  Put
$G_0=G_{\ne}$, $G_l=G_{l-1}-e_l$ and $y^{(0)}=y^0$.  Step $l$ does the
following, with $e_l=ij$.

\begin{enumerate}
\item Let $U_l$ be the normalized table of $(\sigma_i,\sigma_j)$ under
  $S_{G_{l-1}}(y^{(l-1)})$.  Let $P_l$ be the table with marginals
  $\mu_i,\mu_j$ and $\operatorname{cr}(P_l)=\operatorname{cr}(U_l)$.  This is the information
  projection of $U_l$ onto the tables with these margins, and
  $\log(P_l/U_l)$ splits as $\alpha(s)+\beta(t)$~\cite[Thm.~3.2 and
  Eq.~(4.4)]{CSi}.  Adding $\alpha$ and $\beta$, centred, to $y_i$ and $y_j$
  gives $y^{(l)}$.  Then $S^\circ_l=S_{G_{l-1}}(y^{(l)})
  =S_{G_{l-1}}(y^{(l-1)})e^{-\operatorname{KL}(P_l\|U_l)}$.
\item Let $S'_l=S_{G_l}(y^{(l)})$, $d_l=P_l(+,+)-\bar\beta_{e_l}(+,+)$, and let
  $S^\times_l$ be the partition function of the two-sheeted cover of
  $(G_{l-1},y^{(l)})$ in which only $e_l$ is crossed.  Put
  $\pi_l=\bigl(1-S^\times_l/(S^\circ_l)^2\bigr)/2$.
\end{enumerate}
Finally let $Q_T(\sigma)=\prod_i\mu_i(\sigma_i)\prod_{e\in T}
\mathsf L_e(\sigma_i,\sigma_j)$, a probability with marginals $\mu_i$, and let
$Q'_T$ be $Q_T$ tilted by $e^{\sum_iy^{(k)}_i(\sigma_i)}$ and normalized.

\begin{application}[Endpoint corrections to the Bethe value]\label{applic:gap}
In the setting above the following hold.
\begin{enumerate}
\item \textup{(Gap identity.)} For all finite real couplings and fields,
  $S'_l/S^\circ_l=1-\pi_l-4\sinh^2(2J_{e_l})\,d_l^2>0$ and
  \begin{multline*}
    \log Z+F_B(\beta)=\sum_{e\in E}\operatorname{KL}(\beta_e\,\|\,\bar\beta_e)
     +\operatorname{KL}(Q_T\,\|\,Q'_T)\\
     +\sum_{l=1}^k\Bigl(\operatorname{KL}(P_l\,\|\,U_l)
       -\log\bigl(1-\pi_l-4\sinh^2(2J_{e_l})\,d_l^2\bigr)\Bigr).
  \end{multline*}
\item \textup{(Signs.)} If the model is balanced, every term is
  nonnegative.  In the attractive gauge, $\pi_l$ is the probability that
  $e_l$ lies in a random even subgraph supported on the disagreement set of
  two sheets.  Since $T\subseteq G_l$, the edge $e_l$ lies on a cycle of
  $G_{l-1}$, so $\pi_l>0$ and every deletion term is positive.
  Conversely, if the model is not balanced, then for every choice of fields,
  of $\beta$, of $T$ and of the order, some deletion term
  $-\log(1-\pi_l-4\sinh^2(2J_{e_l})d_l^2)$ is negative.
\item \textup{(The optimum.)} Every maximizer of $-F_B$ on $\mathbb L$ has
  positive vertex marginals, so the identity applies at the variational
  optimum.  For a balanced model, $Z\ge Z_B^*$ with equality if and only if
  $G_{\ne}$ is a forest.  In the forest case the identity is zero at every
  positive BP fixed point.
\end{enumerate}
\end{application}

The inequality $Z\ge Z_B^*$ for attractive models is due to
Ruozzi~\cite[Cor.~4.2]{Ruo} and passes to balanced models by spin
flips~\cite[Sec.~2.5]{W15}; the proof in Appendix~\ref{app:gap} uses
neither it nor any limit over the number of sheets.

\paragraph{Proof path.}
(1)~$\bar\beta_e$ differs from $e^{J_est}$ by a rank-one positive factor,
which gives $F_B(\beta)-F_B(\mu,\bar\beta)=\sum_e\operatorname{KL}(\beta_e\|\bar\beta_e)$
and the initial value $y^0$ (Lemma~\ref{lem:gap-reference}).  (2)~The
endpoint adjustment costs exactly $\operatorname{KL}(P_l\|U_l)$
(Lemma~\ref{lem:gap-adjust}).  (3)~The two wirings of the single edge
$e_l$ differ by $2\det\mathsf L_{e_l}$ times the determinant of the
unnormalized endpoint table after deletion (Lemma~\ref{lem:gap-swap});
with $P_l=\bar\beta_{e_l}+d_l\epsilon$, $\epsilon(s,t)=st$, the linear term
in $d_l$ is the deletion loss and the quadratic term is
$-4\sinh^2(2J_{e_l})d_l^2$ (Proposition~\ref{prop:gap-step}).  (4)~The sum
telescopes to the forest (Proposition~\ref{prop:gap-identity}); the signs
come from an expansion over even subgraphs (Lemma~\ref{lem:gap-even}).

\paragraph{Where the endpoint tables come from.}
Every quantity of step $l$ is a function of the normalized endpoint table
of the deleted model $(G_l,y^{(l-1)})$, of $\mathsf L_{e_l}$ and of
$\mu_i,\mu_j$; no global scale and no new BP solution is needed.  Since
$e_l$ is a non-bridge of $G_{l-1}$, this table is the ratio of the images
of four indicator classes and $E_0(1)$ in the quotient line of
Theorem~\ref{thm:resonance}, at weights where that theorem holds
(Proposition~\ref{prop:gap-readout}); elsewhere it is a finite sum with
positive denominator.  The signs never come from this identity over
$\mathbb C$.  The crossed double cover swaps only $e_l$, so $1-\pi_l$ is
not $A_2/Z^2$, which averages the wirings of all edges.  We do not assume
that endpoint tables are cheap to obtain.

Without the adjustment a step can go the wrong way.  Sudderth, Wainwright
and Willsky~\cite[Thm.~1 and the discussion after its proof]{SWW} prove
monotone addition of reparameterized attractive edges when all singleton
probabilities lie on one side of one half.  Example~\ref{ex:gap-unadjusted}
joins two triangles by two edges into an attractive simple graph on six
vertices: both the model and the model with one joining edge removed have
a unique positive BP fixed point, $Z_B^*=1$ and equal vertex tables, yet
removing that non-bridge with $y=0$ \emph{raises} the normalized sum by the
factor $(1-1/12544)^{-1}$.  Weller and Jebara~\cite[Thms.~5 and~7]{WJ14}
obtain a monotone sequence by clamping, and exact contractions are
monotone under bi-stability~\cite[Thm.~VII.2]{CCM}.  The identity adds an
explicit pair of terms for each edge outside the forest, for an arbitrary
local table and arbitrary real fields.

\paragraph{All fields and a fixed field.}
For signed couplings the two quantifiers behave differently.  The proofs
are in Appendix~\ref{app:gap}.

\begin{proposition}\label{prop:gap-fields}
Keep the setting above.
\begin{enumerate}
\item If $G_{\ne}$ is a simple graph and its couplings are fixed, then
  $Z\ge Z_B^*$ holds for every choice of finite real fields if and only if
  the model is balanced.
\item Fix the fields.  Let $E'\subseteq E$ be such that $H=G-E'$ is
  balanced, and put $\varkappa=\sum_{e\in E'}|J_e|$.  For every two-sheeted
  cover $\widetilde H$ of $H$,
  \[
    \frac{Z_G}{Z_B^*(G)}\ \ge\
    \frac{e^{-\varkappa}Z_G/Z_H}{\sqrt{Z_{\widetilde H}/Z_H^2}}\ \ge\
    \frac{e^{-2\varkappa}}{\sqrt{Z_{\widetilde H}/Z_H^2}} .
  \]
  In particular $Z_G\ge Z_B^*(G)$ if $Z_{\widetilde H}\le e^{-4\varkappa}Z_H^2$.
\end{enumerate}
\end{proposition}

The reverse bound on a frustrated single cycle is due to
Weller~\cite[Sec.~6.3]{W15}.  Part~(1) follows by pinning the exterior of a
shortest negative cycle, which is induced in a simple graph, with a large
finite field.  When $\widetilde H$ crosses a single edge $f$ of $H$,
$Z_{\widetilde H}/Z_H^2=1-2\pi^0_f$ with $\pi^0_f$ computed from the
unadjusted endpoint table of $f$ in $H$, and the test reads
$\varkappa\le-\frac14\log(1-2\pi^0_f)$.  On the running example $K_4-13$
with a negative diagonal, this test gives $Z>Z_B^*$ at zero field, while
pinning the negative triangle $234$ gives $Z<Z_B^*$ for other fields and
the same couplings (Section~\ref{subsec:intro-example} and
Example~\ref{ex:gap-square}).

\paragraph{Parallel factors.}
Merging a bundle of parallel edges into one edge with the summed coupling
preserves $Z$ but changes $Z_B^*$.  For a bundle between two vertices orient
the second endpoint so that the total coupling is nonnegative.  Put
$\omega_e=\pm4J_e$ accordingly and $\omega=\sum_e\omega_e$.  Merging never
lowers the edge-optimized Bethe functional at fixed positive endpoint
marginals if and only if
\[
  D_*=e^{-\omega}-1-\sum_e\bigl(e^{-\omega_e}-1\bigr)\ \ge\ 0 .
\]
Each bundle must satisfy this when $Z\ge Z_B^*$ is required for all fields;
if the merged couplings are balanced, the condition on every bundle is also
sufficient, with equality only when $G_{\ne}$ is a forest
(Proposition~\ref{prop:gap-merged}).  This allows negative cycles of length
two before merging.  Merged models that remain unbalanced are not settled
by these conditions.

\paragraph{One cover ratio.}
Averaging over all two-sheeted wirings in a balanced model gives
$Z_B^*\le\sqrt{A_2}\le Z$; the non-strict form also follows
from~\cite[Thm.~4.1 and Cor.~4.2]{Ruo}.  With $r_2=A_2/Z$ this reads
$\log(Z/Z_B^*)\ge|\log(r_2/Z_B^*)|$ (Corollary~\ref{cor:gap-r2}): $r_2$
at one field and $Z_B^*$ bound the logarithmic gap without recovering $Z$.

\section{Finite recovery at fixed weights}\label{sec:recovery}

\emph{Content.}  The quotient of Section~\ref{sec:resonance} returns only
the ratios $r_m=A_m/Z_H$.  A fixed finite prefix of them, observed at one
point of the weights, determines $Z_H$ and every cover average
(Theorem~\ref{thm:recovery}), with one open set for all $m$
(Corollary~\ref{cor:rec-common-open}).  \emph{Proofs.}
Appendix~\ref{subsec:per-finite}.  \emph{Input.}  The logarithmic
resolution and generic degree from Appendix~\ref{app:foundations} and
the wiring identities of Lemma~\ref{lem:model-wiring}.  The proof
requires neither the resonance map nor Hodge theory.

\paragraph{Setting.}  In this section $H$ is a finite connected loopless
multigraph, parallel edges are distinct factors, every vertex has $q\ge2$
states, and the vertex weights and edge matrices are independent
coordinates on an affine space $\mathcal W_H$.  We write $\mathbb
C(\mathcal W_H)$ for its function field.  Each $A_m=A_m(H)$ is a polynomial
in the weights, $A_0=1$, $A_1=Z_H$, and $r_m=A_m/Z_H\in\mathbb C(\mathcal
W_H)$.  We put
\[
  N=N_q(H),\qquad b=|E(H)|,\qquad \nu=b-|V(H)|+1,\qquad
  L=2N+bN(2N-1),
\]
and call $\rho=(r_2,\dots,r_L)$ the \emph{ratio prefix}.  The first ratio
$r_1=1$ carries no information, and the value $r_0=1/Z_H$ is not observed.
We write $F_{\rm cov}=\mathbb C(A_m:m\ge1)\subset\mathbb C(\mathcal W_H)$.
\emph{Generic} means: on a nonempty Zariski open subset of $\mathcal W_H$.

\begin{theorem}[Recovery from a block]\label{thm:recovery}
Let $H$, $N$, $b$ and $L$ be as above.
\begin{enumerate}
\item[(a)] There is a rational function $\Phi\in\mathbb C(X_2,\dots,X_L)$,
depending only on $H$ and $q$, such that
\[
  Z_H=\Phi(r_2,\dots,r_L)\quad\text{in }\mathbb C(\mathcal W_H).
\]
In particular, for all weights in a nonempty Zariski open set, the
denominator of $\Phi$ does not vanish at $\rho(w)$ and
$Z_H(w)=\Phi(\rho(w))$.
\item[(b)] $\mathbb C(r_2,\dots,r_L)=F_{\rm cov}$.
\end{enumerate}
More generally, for every fixed integer $a\ge1$,
\[
  \mathbb C(A_{a+i}/A_a:1\le i<L)=F_{\rm cov}.
\]
If $H$ is a tree, then $r_2=Z_H$.  If $\nu\ge2$, all statements remain
true with $L$ replaced by $L_*=2N+b_*N(2N-1)$, where $b_*\le4\nu-3$ is the
number of edges of the graph obtained by deleting leaves repeatedly and
replacing each maximal chain of degree-two vertices by one edge if its ends
are distinct and by two edges if it returns to the same vertex
(Lemma~\ref{lem:model-wiring}).
\end{theorem}

For $a=1$ only the ratios $r_m$ are observed.  For later blocks the
data are again projective, with no observations before sheet $a$.
The proof uses the class $C_1=[\Omega/R]$ internally without observing its image.
The rational function $\Phi$ is universal for $H$
and $q$ and is evaluated at the observed prefix.  Part (b) gives rational
expressions $A_m=\Psi_m(\rho)$ whose denominators depend on $m$; since an
infinite intersection of open sets need not be open, the following
corollary supplies a single open set.

\begin{corollary}[One open set for all sheet numbers]\label{cor:rec-common-open}
Let $Y$ be the Zariski closure of the image of $\rho$, and let $g$ be any
nonzero polynomial on $\mathcal W_H$.  There are a polynomial $a$ in
$X_2,\dots,X_L$, not vanishing identically on $Y$, polynomials $P_m$ and
integers $j_m\ge0$ such that
\[
  A_m=\frac{P_m(\rho)}{a(\rho)^{j_m}}\qquad\text{for all }m\ge1
\]
for all $w$ with $g(w)Z_H(w)\ne0$ and $a(\rho(w))\ne0$.
Every point of $Y\cap\{a\ne0\}$ is the ratio prefix of
some weight with $gZ_H\ne0$.  Consequently, on the open set
$Y\cap\{a\ne0\}$ the observation $\rho$ determines the whole sequence
$(A_m)_{m\ge1}$, and every such observation is realized.
\end{corollary}

The polynomial $g$ allows further generic conditions, as in
Section~\ref{sec:spectrum}.  No fast procedure to compute $P_m$ is
claimed.

\subsection{Proof path}

The proof in Appendix~\ref{subsec:per-finite} has three steps.

\emph{Construct the columns.}  The Koszul fibre has rank $N$.
An exceptional finite exponent would have infinitely many exceptional
integer translates.  This gives constant rank, and Serre duality gives
total degree zero.  Lemma~\ref{lem:per-zero} constructs polynomial
columns starting at $E_{-1}$, whose reading at exponent one is $A_0=1$.
Proportionality extending to this column must have factor one.

\emph{Span the missing column.}  Pair the columns of two models.
The first $s$ columns, where $s$ is the rank over the rational function
field, have a nonzero
minor of degree at most $D=bN(2N-1)$.  Among $D+1$ successive integers
starting at $a$, at least one preserves this independence.  Transport
back to exponent one then gives $s\le2N$ consecutive columns in the
observed block spanning every column, including the one for zero sheets
(Proposition~\ref{prop:per-finite}).  All transports use positive
exponents.

\emph{Rationality.}  Thus the fibres of $\rho$ lie in level sets of $Z_H$
and of every $A_m$; in characteristic zero this makes them rational in
$\rho$.  For $L_*$ one passes to the reduced graph, whose weight map is
dominant and preserves every $A_m$ and $N_q$
(Lemmas~\ref{lem:model-wiring} and~\ref{lem:per-reduced-size}).  The
corollary follows from Lemma~\ref{lem:per-lifting}: after inverting one
element $a$ of $\mathbb C[\rho]$, the coordinate ring of $\{gZ_H\ne0\}$ is
free over $\mathbb C[\rho][1/a]$ with a basis containing $1$.

\subsection{Scope and examples}

\paragraph{Sharper counts.}  For a tree $A_m=Z_H^m$.  When the 2-core is
a single cycle, ratios through $q+2$ sheets suffice and this is sharp
(Section~\ref{sec:thresholds}).  For a block starting at any $a\ge1$,
$2q$ slots suffice in the unicyclic case.  Indeed each average sequence
obeys the order-$q$ transfer recurrence of
Proposition~\ref{prop:thr-unicyclic}(1), reversible since the transfer
matrix is generically invertible.  The product of two such recurrence
operators kills any linear combination of the two sequences, so
proportionality on $2q$ slots propagates to every index including zero.
The fibre argument above then applies.

For $H=K_4-13$ one has $b_*=3$, and
$N_2(K_4-13)=8$, $N_3(K_4-13)=87$ give $L_*=376$ and $45327$, while for
$q=2$ the ratios up to $m=8$ already determine $Z_H$
(Section~\ref{sec:thresholds}).  The block has $L-1$ observed ratios.

\paragraph{Reading the prefix from a degeneration.}  If $H=G-e$ for a
non-bridge $e$, the ratios are $r_m=pE_{m-1}(1)/pE_0(1)$ in one quotient
line (Corollary~\ref{cor:res-ratios}).  Hence finitely many marked classes
in that line determine $Z_H$ and every $A_m(H)$ of the absorbed model at
generic weights.  We do not claim that this input recovers the deleted
interaction, the endpoint joint law needed to restore $e$, or the
resonance map.

\paragraph{What is not used.}  Theorem~\ref{thm:recovery} does not use
the minimality of the recurrence for $(A_m)$; the reduced bound uses only
the wiring identities and preservation of the generic degree in
Lemma~\ref{lem:model-wiring}.  Minimality (Appendix~\ref{app:periods}) is used
in Section~\ref{sec:resonance} and in Section~\ref{sec:spectrum}.

\section{Field derivatives of the two-sheet ratio}\label{sec:jets}

\emph{Content.}  The number of sheets is fixed at two and the vertex
fields vary: the derivatives of $r_2=A_2/Z$ of order three (simple graphs)
or four (in general) at one point determine every absolute configuration
weight (Theorem~\ref{thm:jets}); single-site and joint marginals have
closed formulas (Proposition~\ref{prop:jets-local}).  \emph{Proofs.}
Appendix~\ref{app:jets}.  \emph{Input.}  Only the definition of $A_2$;
BP roots are not used, and the link with Section~\ref{sec:resonance} is
that $r_2$ is read from the quotient line.

\subsection{Multipliers and jets}\label{sec:jets-setup}

Let $H$ be a finite loopless graph, possibly with parallel edges and
possibly disconnected, with a $q$-state pair model as in
Definition~\ref{def:model-pair}.  Write $V=V(H)$, $E=E(H)$, $b=|E|$ and
$n=q-1$.  For a configuration $\sigma\colon V\to\{1,\ldots,q\}$ put
\[
  w_\sigma=\prod_v\phi_v(\sigma_v)\prod_{e=vw}W_e(\sigma_v,\sigma_w),
\]
the \emph{absolute configuration weight}, so $Z=\sum_\sigma w_\sigma$.
These weights are invariant under the gauge transformations that move a
row or column factor of $W_e$ into the vertex weight at the
corresponding endpoint.  They are the only data recovered below; the
individual factors $\phi_v$, $W_e$ are not, and neither are the
individual matrices of a bundle of parallel edges.

A \emph{multiplier} is a vector $x=(x_{v,a})_{v\in V,\,1\le a\le q}$ of
complex numbers.  It replaces $\phi_v(a)$ by $\phi_v(a)x_{v,a}$ on every
vertex of every cover, that is, the same multiplier is shared by all
sheets.  Write $Z(x)$ and $A_2(x)$ for the resulting partition function
and two-sheet average \eqref{eq:model-Am}, and
\[
  r_2(x)=\frac{A_2(x)}{Z(x)} .
\]
The \emph{unit multiplier} is $\mathbf 1=(1,\ldots,1)$, where $r_2(\mathbf
1)=r_2$.  For an index $i=(v,a)$ write $\partial_i=\partial/\partial x_i$
for the ordinary partial derivative.  For $k\ge0$ the \emph{$k$-jet}
$J_kr_2$ is the list of all values $\partial^\alpha r_2(\mathbf 1)$ with
$|\alpha|\le k$, where $\alpha$ runs over multi-indices in all the
$q|V|$ variables; it contains the value $r_2(\mathbf 1)$.  The
\emph{normalized $k$-jet} is the same list for $r_2/r_2(\mathbf 1)$ with
$1\le|\alpha|\le k$.

For each vertex $v$, $Z$ and $A_2$ are homogeneous of degrees $1$ and $2$
in $(x_{v,a})_a$, so $r_2$ is homogeneous of degree~$1$.  The Euler
identity $\sum_ax_{v,a}\partial_{v,a}r_2=r_2$ and its derivatives
express every derivative involving $x_{v,1}$ through derivatives of the
same or lower order not involving it.  Fixing the reference multipliers
$x_{v,1}=1$ therefore changes neither the field generated by $J_kr_2$ nor
the field generated by the normalized jet.

\paragraph{Reading $r_2$ along multipliers.}
Let $H=G-e$ for a non-bridge $e$, with the endpoint factors absorbed.  A
multiplier changes only vertex weights of $H$, and the ratio of the images
of $E_1(1)$ and $E_0(1)$ (Definition~\ref{def:model-marked}) in the
quotient line equals $r_2$ at every generic point
(Corollary~\ref{cor:res-ratios}).  Hence $x\mapsto r_2(x)$ and its jets
are read from the quotient and the two marked classes, transported along
the multipliers; neither the rank of the resonance map nor one image at a
single field gives this input.

\subsection{Main result}\label{sec:jets-main}

\begin{theorem}[Recovery of configuration weights]\label{thm:jets}
Let $H$ be a finite loopless graph with a $q$-state pair model, $q\ge2$,
and generic weights.  Put $k=3$ if $H$ has no parallel edges and $k=4$ in
general.
\begin{enumerate}
\item[(a)] For every pair of configurations $\sigma,\tau$, the ratio
$w_\sigma/w_\tau$ is a rational function of the normalized $k$-jet of
$r_2$ at $\mathbf 1$.
\item[(b)] Every absolute configuration weight $w_\sigma$ is a rational
function of $J_kr_2$.  Consequently $Z_H=\sum_\sigma w_\sigma$ and the
functions $Z(x)$, $A_2(x)=r_2(x)Z(x)$ are determined by $J_kr_2$.
\end{enumerate}
Precisely, there are rational functions $\Psi_\sigma$ in the
coordinates of the jet with $w_\sigma=\Psi_\sigma(J_kr_2)$ as rational
functions of the weights.  Hence on a nonempty Zariski open subset of the
weight space $\mathcal T_H$, two models with the same $J_kr_2$ have the
same configuration weights.  The proof is in Appendix~\ref{app:jets}.
\end{theorem}

Forests are included: there $A_2=Z^2$ and $r_2(x)=Z(x)$.  On a forest
order two already suffices, because the configuration weights of a tree
are rational functions of $Z$ and of the single-site and edge marginals,
and these are read from the normalized second-order jet of $Z$.  For a
non-bridge deletion the theorem applies to the function read in
Section~\ref{sec:jets-setup}.  The orders $3$ and $4$ are sufficient,
uniformly in the size of $H$; we make no claim that they are necessary at
generic points, nor about the number of derivatives or the size of the
rational expressions.

\subsection{Single sites and joint recovery}\label{sec:jets-local}

Differentiating a known multilinear network polynomial in indicator
variables gives marginals~\cite[Thms.~1--3]{Dar}.  For a pair model the
same holds for $Z$: if $i_1=(v_1,a_1),\ldots,i_k=(v_k,a_k)$ lie at
distinct vertices, then
$\partial_{i_1}\cdots\partial_{i_k}Z(\mathbf 1)/Z(\mathbf 1)
=\Pr_H(\sigma_{v_1}=a_1,\ldots,\sigma_{v_k}=a_k)$.  In our problem $Z$ is
not observed; only the ratio $r_2$ is.  Along one multiplier, however,
the unknown denominator can be removed by an elementary computation.

\begin{proposition}[Local marginals]\label{prop:jets-local}
Let $H$ and the weights be as in Theorem~\ref{thm:jets}, and let
$i=(v,a)$.
\begin{enumerate}
\item[(a)] If the connected component of $v$ is a tree, then
$\Pr_H(\sigma_v=a)=\partial_ir_2(\mathbf 1)/r_2(\mathbf 1)$.
\item[(b)] If the component of $v$ contains a cycle (a pair of parallel
edges counts as a cycle), then generically $\partial_i^2r_2(\mathbf
1)\neq0$ and
\begin{equation}\label{eq:jets-single}
  \Pr_H(\sigma_v=a)=-\left.\frac{\partial_i^3r_2}{3\,\partial_i^2r_2}\right|_{x=\mathbf 1}.
\end{equation}
\item[(c)] For distinct vertices $v_1,\ldots,v_k$, the joint marginal table
of $(\sigma_{v_1},\ldots,\sigma_{v_k})$ is, generically, a rational
function of the derivatives of $r_2$ at $\mathbf 1$ of order at most $k+2$
in the multipliers of $v_1,\ldots,v_k$ alone.
\end{enumerate}
\end{proposition}

The identity \eqref{eq:jets-single} follows by differentiating $r_2Z=A_2$
three times along $x_i$, where $Z$ is affine and $A_2$ at most quadratic.
To see the generic nonvanishing in~(b), take the identity matrix on a
spanning tree of the cyclic component and one extra edge, and the
all-ones matrix on all other edges.  With unit vertex weights in the
component and all other vertices pinned, the extra edge joins the two
lifted trees with probability $1/2$.  This gives $Z(\mathbf 1)=q$ and
$\partial_i^2r_2(\mathbf 1)=(q-1)/q^2$.  On a tree component the second
derivative vanishes identically.  Part~(c) iterates the derivative
of a quotient.  The proofs are in Appendix~\ref{app:jets-one-site}.

The proposition gives closed formulas site by site, in particular all one-
and two-site marginals, but for a generic complex model no
maximum-entropy argument turns marginals into the Gibbs law, and they
carry no information on the scale.  The theorem identifies all
configurations at once, with an order that does not grow with the number
of sites, and returns the scale.

\begin{remark}[Restoring the deleted edge]\label{rem:jets-restore}
Let $H=G-e$ with $e=uv$ a non-bridge and $W_e(t)=a_eb_e^{\mathsf T}+tB_e$
as in Section~\ref{sec:resonance}, and suppose the matrix $W_e$ of the
original model and the absorbed vectors $a_e,b_e$ are known, with nonzero
entries.  Put $C_e(c,d)=W_e(c,d)/(a_e(c)b_e(d))$.  Then
\[
  \frac{Z_G}{Z_H}=\sum_{c,d}C_e(c,d)\,\Pr_H(\sigma_u=c,\sigma_v=d),
\]
and by Proposition~\ref{prop:jets-local}(c) the right side is read from
the derivatives of $r_2$ of order at most four in the multipliers of $u$
and $v$.  This is conditioning on the endpoints of the deleted edge, and
it uses the joint endpoint law; a single value of $Z_H$ does not give it.
\end{remark}

\subsection{Outline of the proof}\label{sec:jets-outline}

The proof in Appendix~\ref{app:jets} is an argument in the function field
of the weights, not a formula for each weight.  It starts from the
expansions of $Z(x)$ and $A_2(x)$ in monomials of $x$, in which the
monomial of two equal sheets $\sigma,\sigma$ has coefficient $w_\sigma^2$,
and from $r_2(e_\sigma)=w_\sigma$ at the indicator multiplier $e_\sigma$
(Lemma~\ref{lem:jets-multiplier}).  (1)~\emph{Finiteness.}  In log-linear
coordinates of the normalized Gibbs law, the first- and second-order
normalized derivatives have a covariance matrix as Jacobian at a positive
independent model, so the normalized weights are finite over the field of
these derivatives (Lemma~\ref{lem:jets-finite}).  (2)~\emph{Separation of
conjugates.}  On simple graphs a fixed weighted sum $\mathsf d$ of the
field derivations preserves the field generated by second-order data and
their $\mathsf d$-derivatives, and a Kronecker substitution recovers
$r_2(x)/r_2(\mathbf 1)$ (Proposition~\ref{prop:jets-simple}).  With
parallel edges the field of the normalized base and two-sheet tables
is finite over the field generated by the normalized fourth-order data
(Lemma~\ref{lem:jets-torus}).  Symmetry of the fifth derivatives then
separates the conjugates (Lemma~\ref{lem:jets-top}).
(3)~\emph{Scale.}  Evaluating $r_2(x)/r_2(\mathbf 1)$ at the indicator
multipliers gives $w_\sigma/r_2(\mathbf 1)$, and $r_2(\mathbf 1)$
restores the absolute weights.

\subsection{An open question}\label{sec:jets-question}

For simple graphs, do the value and the derivatives of order at most two
suffice?  That is, for every finite loopless simple graph $H$, every
$q\ge2$ and generic weights, is every $w_\sigma$ a rational function of
$J_2r_2$?  Lemma~\ref{lem:jets-finite} shows that $J_2r_2$ determines the
normalized weights up to finitely many candidates, so the question is
whether these candidates coincide.
Appendix~\ref{app:jets-two} proves that the answer is yes for
triangle-free graphs.  In general it suffices to supplement the $2$-jet
by the mixed third derivatives on triangles.  Whether these additional
entries are needed on simple graphs remains open.

Both restrictions in the question matter.  On two three-state vertices
joined by at least three parallel edges, even the full $2$-jet leaves a
positive-dimensional family of base distributions at generic weights.
On a simple binary cycle there are exceptional positive models with the
same full $3$-jet and different distributions.

\section{Sharp sheet thresholds}\label{sec:thresholds}

\emph{Content.}  We compare the shortest prefixes $r_2,\ldots,r_m$ at
one field that recover $Z_H$ and the whole cover sequence, respectively.
We give sharp thresholds for trees, unicyclic graphs
(Proposition~\ref{prop:thr-unicyclic}), binary
models of cycle rank two (Proposition~\ref{prop:thr-bicyclic}) and binary
bouquets of three to five cycles (Proposition~\ref{prop:thr-flowers}),
with a general lower bound (Proposition~\ref{prop:thr-lower}).  On these
classes the two numbers coincide.  \emph{Proofs.}
Appendix~\ref{app:thresholds}, partly computer-assisted.  \emph{Input.}
Theorem~\ref{thm:recovery}, Corollary~\ref{cor:rec-common-open} and
Lemma~\ref{lem:model-wiring}.  Neither the scale $A_1$ nor field
derivatives nor a second degeneration are observed.

\subsection{Two thresholds}\label{sec:thr-def}

Throughout, $H$ is a finite connected loopless multigraph whose parallel
edges are distinct factors, every vertex carries $q\ge2$ states, and the
vertex weights and the cells of the edge matrices are independent
indeterminates; all fields below are subfields of the rational function
field in them.  \emph{Generic} refers to a nonempty Zariski open subset of
the weight space, shrunk finitely many times.  With $A_m$ as in
Definition~\ref{def:model-cover}, $Z=Z_H=A_1\ne0$ and $r_m=A_m/Z$, put
\[
  K_m=\mathbb C(r_2,\ldots,r_m)\quad(K_1=\mathbb C),\qquad
  F_{\rm cov}=\mathbb C(A_m:m\ge1).
\]
Then $K_m\subseteq K_m(Z)=\mathbb C(A_1,\ldots,A_m)\subseteq F_{\rm cov}$.

\begin{definition}\label{def:thr-thresholds}
Let $m_Z$ be the least $m$ with $Z\in K_m$, let $m_{\rm all}$ be the least
$m$ with $K_m=F_{\rm cov}$, and let $m_{\rm abs}$ be the least $m$ with
$K_m(Z)=F_{\rm cov}$.
\end{definition}

By Theorem~\ref{thm:recovery} all three numbers are at most
$L=2N+bN(2N-1)$ with $N=N_q(H)$ and $b=|E(H)|$.  The number $m_{\rm abs}$
refers to an experiment that also records the scale; it enters only
through the following comparison.

\begin{proposition}\label{prop:thr-compare}
\begin{enumerate}
\item $m_{\rm all}=\max(m_Z,m_{\rm abs})$.
\item If $F_{\rm cov}/K_m$ is finite, then
  \[
    [F_{\rm cov}:K_m]=[K_m(Z):K_m]\,[F_{\rm cov}:K_m(Z)] .
  \]
  For generic ratios $r_2,\ldots,r_m$ the left side is the number of
  distinct entire sequences $(A_i)_{i\ge1}$ of generic models with these
  ratios, the first factor is the number of distinct values of $Z_H$ among
  them, and the second factor is the number of sequences sharing one value
  of $Z_H$.
\item If $Z\notin K_j$ and $F_{\rm cov}=K_j(Z)$ for some $j$, then
  $m_Z=m_{\rm all}$, and $m_Z$ is the first number of sheets at which the
  additional ratios separate all conjugates of $Z$ over $K_j$.
\end{enumerate}
\end{proposition}

In (2) we count values of the observed functions, not weight vectors;
that the candidates are realized by generic models uses
Corollary~\ref{cor:rec-common-open} and Lemma~\ref{lem:per-lifting}
(Appendix~\ref{app:thr-compare}).  Part~(3) applies, for example, when
$F_{\rm cov}/K_j$ is finite of prime degree and $Z\notin K_j$.

\subsection{Trees and unicyclic graphs}\label{sec:thr-unicyclic}

If $H$ is a tree, every cover is a disjoint union of $m$ copies of $H$,
so $A_m=Z^m$ and $r_m=Z^{m-1}$.  Hence $m_Z=m_{\rm all}=2$, while with
$m=1$ nothing is observed and $Z$ is transcendental over $K_1=\mathbb C$.

Let $H$ be connected with exactly one cycle; a cycle of two parallel edges
is allowed.  Absorb the attached trees into the vertex weights of the cycle
and let $T$ be the resulting $q\times q$ transfer matrix once around the
cycle.  Write $P_T(u)=\det(I-uT)=1+d_1u+\cdots+d_qu^q$, so that
$Z=\operatorname{tr}T=-d_1$.

\begin{proposition}[Unicyclic graphs]\label{prop:thr-unicyclic}
For generic weights on a connected unicyclic $H$ and any $q\ge2$:
\begin{enumerate}
\item For all $m\ge1$,
  \begin{equation}\label{eq:thr-unicyclic}
    A_m=h_m(\operatorname{eig}T)=\operatorname{tr}\operatorname{Sym}^mT,
    \qquad
    1+Z\sum_{m\ge1}r_mu^m=P_T(u)^{-1},
  \end{equation}
  where $h_m$ is the complete homogeneous symmetric polynomial of degree
  $m$ in the eigenvalues of $T$.  The coefficients $d_1,\ldots,d_q$ are
  algebraically independent, and $F_{\rm cov}=\mathbb C(d_1,\ldots,d_q)$.
\item The ratios $r_2,\ldots,r_{q+1}$ are algebraically independent, and
  $[K_{q+1}(Z):K_{q+1}]=q$.  For generic $r_2,\ldots,r_{q+1}$ there are
  exactly $q$ distinct possible values of $Z_H$, each realized by a generic
  model, and each determines a different polynomial $P_T$.
\item $Z\in K_{q+2}$ and $K_{q+2}=F_{\rm cov}$.  The row vector
  $(1,Z,\ldots,Z^{2q})$ spans the left kernel of a $(2q+1)$-square
  matrix with entries polynomial in $r_2,\ldots,r_{q+2}$ (Appendix~\ref{app:thr-unicyclic}).
\end{enumerate}
In particular $m_Z=m_{\rm all}=q+2=N_q(H)+2$.
\end{proposition}

The forward identity~\eqref{eq:thr-unicyclic} is known in closely related
forms: for even cycles with a common nonnegative matrix the cover average
is $\operatorname{tr}(T^{\otimes m}P_m)$ with $P_m$ the symmetrizer
\cite[proof of Thm.~IV.3]{SRC19}, \cite[proof of Prop.~A.2]{CRS}, the
generating function of the $h_m$ is classical \cite[Ch.~I, (2.5)]{Mac},
and a determinant of the same MacMahon type appears
in~\cite[Lemma~3]{WuV}.  What is new is the inverse problem without the
scale: $r_2,\ldots,r_{q+1}$ leave exactly $q$ scales, and $r_{q+2}$
separates them.

\subsection{Binary models of cycle rank two}\label{sec:thr-bicyclic}

Let $q=2$ and let $H$ have cycle rank two.  Attached trees and vertices of
degree two can be absorbed (Lemma~\ref{lem:model-wiring}); no self-loop is
created.  In the resulting core $\sum_v(\deg v-2)=2$, so there are three
types:
\begin{itemize}
\item the \emph{figure eight}: one branch vertex of degree four with two
  returning paths;
\item the \emph{theta}: two branch vertices of degree three joined by three
  paths;
\item the \emph{dumbbell}: two branch vertices of degree three, each with a
  returning path, joined by one path.
\end{itemize}
Every returning path has length at least two, and subdivisions, attached
trees and parallel edges are allowed in all three types.

\begin{proposition}[Binary bicyclic graphs]\label{prop:thr-bicyclic}
Let $q=2$, let $H$ have cycle rank two, and let the weights be generic.
With $N=N_2(H)$ the following table holds.
\begin{center}
\begin{tabular}{lcccc}
  type & $N$ & $\operatorname{trdeg}F_{\rm cov}$ &
  $[K_{N-1}(Z):K_{N-1}]$ & $m_Z=m_{\rm all}$\\ \hline
  figure eight & 6 & 4 & 4 & 6\\
  theta & 8 & 6 & 6 & 8\\
  dumbbell & 8 & 6 & 18 & 8
\end{tabular}
\end{center}
More precisely, in each case $r_2,\ldots,r_{N-1}$ are algebraically
independent; for generic $r_2,\ldots,r_{N-1}$ the number of distinct
possible values of $Z_H$ is the entry in the fourth column, and each of them
is realized by a generic model.  Moreover
\[
  K_N=F_{\rm cov},
\]
and this field is purely transcendental over $\mathbb C$: it is generated
by $Z,r_2,r_3,r_4$ for the figure eight, by $Z,r_2,\ldots,r_6$ for the
theta, and by $Z,r_2,\ldots,r_5$ together with one further coordinate $G$
for the dumbbell.
\end{proposition}

The column $\operatorname{trdeg}F_{\rm cov}$ equals $1+h+l$, where $h$ is
the number of branch vertices and $l$ the number of maximal paths between
them, returning paths included.  For the figure eight and the theta the
proof eliminates all coordinates but $Z$ from the first $\tau=1+h+l$ ratios and
arrives at
\[
  r_{\tau+1}=f(Z),\qquad r_{\tau+2}=Q(Z)/Z,\qquad
  f,Q\in K_\tau[X],\quad \deg f=\tau,\quad Q(0)\ne0 ,
\]
from which the count $\tau$ and the separation by $\gcd$ follow
(Lemma~\ref{lem:thr-gcd}).  For the dumbbell one coordinate $G$ remains
after five ratios, and the scale is found from two resultants in $G$: the
first has $18$ simple roots, and the second meets it only at $Z$.  The
ratios through eight sheets leave a cubic equation for the parameters, but
every normalized average $A_m/Z^m$ is a rational function of five
coefficients read from $r_2,\ldots,r_5$ and $G$
(Appendix~\ref{app:thr-dumbbell-sequence}).  By
Section~\ref{sec:spectrum}, in all three types $K_N$ also equals the field
of the unlabelled Bethe values.

Computer algebra is used for explicit polynomial identities with rational
coefficients: the expansions of the first $N$ averages, the coefficients
of $f$ and $Q$, and for the dumbbell the degrees, leading coefficients and
resultants at one rational point.  The reductions to generic statements
and the list of computational steps are in Appendix~\ref{app:thresholds}.

\subsection{Larger cycle rank}\label{sec:thr-lower}

\begin{proposition}[A lower bound]\label{prop:thr-lower}
Let $H$ have cycle rank $\nu\ge2$, and let the weights be generic.
\begin{enumerate}
\item If $q\ge3$, then $A_1,\ldots,A_{2q+1}$ are algebraically
  independent; in particular $Z$ is transcendental over $K_{2q+1}$.
\item For every $q\ge2$,
  \[
    m_{\rm all}\ \ge\ m_Z\ \ge\ \max(2q+2,\ \nu+4).
  \]
\end{enumerate}
\end{proposition}

No condition on the degrees of the 2-core is required.  For $\nu=2$ and
$q\ge3$ the bound exceeds the unicyclic threshold $q+2$ by $q$; for the
three-state model on $K_4-13$ it gives $m_Z\ge8$, and seven sheets leave
infinitely many values of $Z_H$.  The proof specializes to a single
cycle, to two independent cycles on one spanning tree, and to a bouquet of
$\nu$ binary cycles; specialization gives only lower bounds.

\begin{proposition}[Binary cycles through one vertex]\label{prop:thr-flowers}
Let $q=2$ and suppose that after removing attached trees the graph $H$ is
the union of $\ell$ cycles of length at least two that pairwise meet only
in one common vertex.  Let the weights be generic.
\begin{enumerate}
\item If $\ell\ge4$, then $r_2,\ldots,r_{\ell+3}$ are algebraically
  independent and $Z$ is algebraic of degree at least two over
  $K_{\ell+3}$.
\item If $\ell\in\{3,4,5\}$, then
  $[F_{\rm cov}:K_{\ell+3}]=[K_{\ell+3}(Z):K_{\ell+3}]=20,\ 68,\ 284$
  respectively, and $K_{\ell+4}=F_{\rm cov}$.  Thus
  $m_Z=m_{\rm all}=\ell+4$.
\end{enumerate}
\end{proposition}

Part~(2) reduces to the nonvanishing of explicit rational minors,
certified by exact rank computations modulo the prime $10007$
(Appendix~\ref{app:thr-flowers}).  By Proposition~\ref{prop:thr-compare}(2)
its first equality says that one sheet earlier the candidate sequences are
already distinguished by $Z_H$.  Genericity cannot be dropped: on a
positive family of three-state triangles with $e_2(\operatorname{eig}T)=0$
one has $r_2=Z$ while $A_3=Z^3+e_3$ is not determined by $Z$, so two sheets
determine $Z$ but three are needed for the sequence
(Remark~\ref{rem:thr-special}).

Figure~\ref{fig:intro-thresholds} collects the exact thresholds for trees,
unicyclic graphs and the three binary bicyclic types.  In addition
$m_Z=m_{\rm all}=\ell+4$ for binary bouquets of $\ell\in\{3,4,5\}$ cycles,
with $20$, $68$ and $284$ values of $Z_H$ one sheet earlier, and
$m_{\rm all}\ge m_Z\ge\max(2q+2,\nu+4)$ whenever $\nu\ge2$.

\paragraph{Problem B.}
Does every connected $H$ satisfy
\[
  Z_H\in\mathbb C\big(r_2,\ldots,r_{N_q(H)+2}\big),
  \qquad\text{that is,}\qquad m_Z\le N_q(H)+2\,?
\]
We do not know.  The unicyclic case shows that the shift $+2$ cannot be
lowered uniformly; trees and binary graphs of cycle rank two satisfy the
inequality, the latter with $m_Z=N$.  The general upper bound is the
quadratic one of Theorem~\ref{thm:recovery}.  The averages satisfy a
recurrence of minimal width $N_q(H)$
(Proposition~\ref{prop:model-recurrence},
Appendix~\ref{subsec:per-transport}), but its coefficients are unknown
polynomials in $M$.  To see the limitation of width alone, consider
the auxiliary sequence $b_m=N^{-1}\sum_{i=1}^N i^m$.  Multiplying its
first $L$ positive-index terms by a common factor $t>0$, $t\ne1$, keeps $b_0=1$
and all ratios $b_m/b_1$ through $L$, while changing $b_1$.  The minimal
eventual width remains $N$: the exponentials $i^m$ are independent over
$\mathbb C(m)$ by successive comparison of growth rates, so every
recurrence polynomial in the shift vanishes at all $N$ bases.
These sequences illustrate the limitation of the recurrence argument
alone.  They are not asserted to be cover averages.
Problem~B concerns $Z_H$ only.

A separate question is whether $m_Z=m_{\rm all}$ for every connected $H$,
every $q\ge2$ and independent generic weights; by
Proposition~\ref{prop:thr-compare}(1) this is equivalent to
$m_{\rm abs}\le m_Z$.  It holds in all cases of
Propositions~\ref{prop:thr-unicyclic}--\ref{prop:thr-flowers} in which
$m_Z$ is known, fails on special subfamilies as noted above, and is
independent of the bound $N_q(H)+2$.  For unicyclic graphs, for the three
binary bicyclic types and for $\ell=3,4,5$ binary cycles through one vertex
we have $m_Z=\tau+2$ with $\tau=\operatorname{trdeg}F_{\rm cov}$, the common
dimension of the two images of Section~\ref{sec:spectrum}; for trees
$m_Z=\tau+1=2$.  We do not claim that the dimension determines the threshold in
general.

\section{Unlabelled Bethe values and cover averages}\label{sec:spectrum}

\emph{Content.}  We observe $H$ itself through the unordered list of the
Bethe values of all admissible complex BP roots, with their absolute scale,
and no labels, beliefs, messages or derivatives.  Under a one-vertex
condition on the $2$-core this list determines every cover average
(Theorem~\ref{thm:spectral}); the comparison theorem relates it to the
ratio prefix of Theorem~\ref{thm:recovery}.  \emph{Proofs.}  In this
section for Corollary~\ref{cor:spec-incl}, Theorem~\ref{thm:spectral} and
the comparison theorem; the propositions of
Sections~\ref{sec:spec-scale}--\ref{sec:spec-node} in
Appendix~\ref{app:spectrum}.  \emph{Input.}  Section~\ref{sec:model},
the minimal width and comparison in families of Appendix~\ref{app:periods},
the node lemmas of Appendix~\ref{app:resonance}, and
Proposition~\ref{prop:thr-unicyclic}; Theorem~\ref{thm:recovery} only in
the comparison theorem.

\paragraph{Setting.}
Throughout, $H$ is a fixed finite connected loopless multigraph whose
parallel edges are distinct factors, every vertex carries $q\ge2$ states,
and all cells of the vertex weights and edge matrices are independent
complex variables $w$.  We write $K=\mathbb C(w)$, $n=q-1$,
$b=|E(H)|$, $B_0=nb$, $\nu=b-|V(H)|+1$ and $s=n(\nu-1)$.
\emph{Generic} means: on a nonempty Zariski open subset of the weight
space; only finitely many such conditions are imposed.  The generic model
has $N=N_q(H)$ simple admissible roots $p\in\mathcal P$ with nonzero,
pairwise distinct Bethe values $c_p=Z_B(p)$, and $Z_H\ne0$
(Section~\ref{sec:model}).  The update determinant
$\Delta_p=\det(I-J_p)$ of Section~\ref{subsec:model-family}, with $J_p$ the
Jacobian of the simultaneous BP update at $p$, is nonzero.  Put
\[
 \chi(X)=\prod_{p\in\mathcal P}(X-c_p)\in K[X],\qquad
 F=\mathbb C(\operatorname{coeff}\chi),\qquad
 F_{\rm cov}=\mathbb C(A_m:m\ge1),
\]
both subfields of $K$.  Let $\mathcal D=F[X]/(\chi)$ and let $c\in\mathcal D$
be the class of $X$.  A function $x=(x_p)_{p\in\mathcal P}$ on the roots,
with values in an extension of $K$, \emph{descends} if $x_p=P(c_p)$ for
all $p$ with one polynomial $P\in F[X]$; since the $c_p$ are distinct,
$P$ is then unique modulo $\chi$.  Everything that is computed from $\chi$
alone descends.

The $2$-core $C$ of a graph with $\nu\ge2$ is obtained by repeatedly
deleting vertices of degree one; it keeps vertices of degree two, so it may
contain parallel edges and returning paths, but no loops.  Summing pendant
trees into the weights of their attachment points preserves the cover
averages and genericity (Lemma~\ref{lem:model-wiring}), the roots, Bethe
values and update determinants (Lemma~\ref{lem:spec-reductions}).  We
write $\delta$ for the maximum degree of $C$.

\begin{theorem}[Spectral recovery]\label{thm:spectral}
Let $H$ be as above, with generic weights.
\begin{enumerate}
\item[(a)] If $H$ is a tree or has exactly one cycle, then $F=F_{\rm cov}$.
\item[(b)] Suppose $\nu\ge2$ and let $C$ be the $2$-core of $H$.
Assume that for every vertex $v$ of $C$ with $\deg_C v\ge5$ the graph
$C-v$ has at most one connected component that is a tree, an isolated
vertex being counted as a tree.  Then $F=F_{\rm cov}$, for every $q\ge2$.
\item[(c)] The hypothesis of (b) holds whenever $C$ is two-vertex-connected
or $\delta\le4$.  In particular the conclusion holds for all graphs
of cycle rank two.
\end{enumerate}
In each of these cases $Z_H$ and every $A_m$ $(m\ge1)$ are rational
functions of the coefficients of $\chi$.
\end{theorem}

The degree threshold in (b) allows one exceptional configuration.
If removing a degree-four vertex leaves at least two tree components,
the core is a figure eight. We handle it separately in
Proposition~\ref{prop:spec-eight}.

\paragraph{Proof path.}  The proof does not use Theorem~\ref{thm:recovery}
or the resonance maps.  Part (a) is proved in Section~\ref{sec:spec-width}
from the minimal width.  For (b), $F_{\rm cov}/F$ is finite and
$F=F_{\rm cov}$ reduces to the descent of the coefficients of the
stationary expansions at the roots
(Sections~\ref{sec:spec-scale}--\ref{sec:spec-series}); differential
equations satisfied by all $A_m$ leave only the first $\max(0,\delta-3)$
coefficients (Section~\ref{sec:spec-finite}); a duality test at a nodal
degeneration removes them except on the figure eight (Section~\ref{sec:spec-node}).  That test
degenerates the inverse matrices $W_e^{-1}$ of some edges at one vertex to
rank one; it is an auxiliary family inside the proof, not an observation,
and differs from the degeneration of Section~\ref{sec:resonance}.
For the figure eight we use a curve of roots for two states and a
linear test on six products of cavity ratios for all $q\ge3$
(Appendix~\ref{sec:spec-app-eight}).
Section~\ref{sec:spec-comparison} combines Theorems~\ref{thm:recovery}
and~\ref{thm:spectral}.

\subsection{Minimal width}\label{sec:spec-width}

Put $A_0=1$.  A \emph{recurrence of width $r$} for $(A_M)_{M\ge0}$ is a
tuple $(g_0,\ldots,g_r)\in K[M]^{r+1}$ with $g_0,g_r\ne0$ and
$\sum_{j=0}^rg_j(M)A_{M+j}=0$ for all $M\ge0$.  A relation valid only for
$M\ge m_0$ becomes one valid for all $M\ge0$ after multiplying every
coefficient by $\prod_{k<m_0}(M-k)$; this does not change the
characteristic polynomial defined next.  If $a=\max_j\deg g_j$,
its \emph{characteristic polynomial} is $\sum_j[M^a]g_j\,X^j$.

\begin{proposition}\label{prop:spec-width}
For generic weights, $(A_M)$ has a recurrence of width $N$, and no
recurrence of smaller width holds for all large $M$.  The characteristic
polynomial of every recurrence of width $N$ is a nonzero constant multiple
of $\chi$.
\end{proposition}

Existence, with characteristic polynomial a constant multiple of $\chi$,
is Proposition~\ref{prop:model-recurrence}, and the absence of shorter
relations is the minimal-width theorem of Appendix~\ref{app:periods}, both
at a fixed generic weight.  The Koszul relation of Appendix~\ref{subsec:model-A-recurrence}
can be formed over the generic point, which puts the coefficients
$\kappa_j$ of Proposition~\ref{prop:model-recurrence} in $K(\epsilon)$
and a threshold $m_0$ uniform on an open set, hence a recurrence with
coefficients in $K[M]$.  Conversely, a relation in $K[M]$ of width $r$
valid for $M\ge m_0$ specializes, on the open set where its coefficients
are defined and $g_0,g_r$ do not vanish identically in $M$, to a relation
of width $r$ at a generic weight, so $r\ge N$.  For an arbitrary recurrence $g'$ of width $N$,
the proof of Corollary~\ref{cor:spec-incl} below gives $g'=\varrho g$ with
$\varrho\in K(M)$; the leading coefficients of numerator and denominator
of $\varrho$ only rescale the characteristic polynomial.  The content of
minimality is that $\sum_MA_Mu^M$ has a genuine singularity at every
$u=1/c_p$ along some branch, with coefficient $\pm\Delta_p^{-1/2}$.

\begin{corollary}\label{cor:spec-incl}
$F\subseteq F_{\rm cov}$.  More precisely
$F\subseteq\mathbb C(r_m:m\ge2)\subseteq F_{\rm cov}$, where $r_m=A_m/Z_H$.
\end{corollary}

\begin{proof}
Call $g=(g_0,\ldots,g_N)\in K[M]^{N+1}$ an \emph{eventual relation} if
$\sum_jg_j(M)A_{M+j}=0$ for all sufficiently large $M$.  The eventual
relations form a $K[M]$-module $\mathcal R$.  Let $g\in\mathcal R$ be
nonzero and let $j_0\le j_1$ be the least and the largest index with
$g_j\ne0$.  Replacing $M$ by $M-j_0$ gives a recurrence of width
$j_1-j_0$ valid for all large $M$, so $j_1-j_0=N$ by
Proposition~\ref{prop:spec-width}; thus $g_0\ne0$ and $g_N\ne0$.  If
$g,g'\in\mathcal R$, then $g'_Ng-g_Ng'\in\mathcal R$ has vanishing last
entry and is therefore zero.  So $g'=\varrho g$ with $\varrho\in K(M)$
whenever $g\ne0$.

Let $a$ be the least degree $\max_j\deg g_j$ of a nonzero element of
$\mathcal R$, fix such an element $g$, and let $\mathcal R_a$ be the
$K$-space of elements of degree at most $a$.  For $g'\in\mathcal R_a$
write $g'=(\alpha/\beta)g$ in lowest terms.  Then $\beta$ divides every
$g_j$, and $g/\beta$ is again an eventual relation, of degree
$a-\deg\beta$; by minimality $\beta$ is constant, and then
$\deg g'\le a$ forces $\alpha$ constant.  Thus $\dim_K\mathcal R_a=1$.

For $m_0\ge0$ let $\mathcal R_a^{(m_0)}\subseteq\mathcal R_a$ consist of
the tuples whose relation holds for all $M\ge m_0$.  These spaces
increase with $m_0$ and their union is the line $\mathcal R_a$, so
$\mathcal R_a=\mathcal R_a^{(m_0)}$ for some $m_0$.  The space
$\mathcal R_a^{(m_0)}$ is the set of solutions, in the finitely many
unknowns $x_{ij}=[M^i]g_j$, of the linear equations
$\sum_{i,j}M^iA_{M+j}\,x_{ij}=0$ $(M\ge m_0)$, whose coefficients lie in
$F_{\rm cov}$.  The solution space over $K$ of a linear system with
coefficients in a subfield is spanned by its solutions over that
subfield.  Hence $\mathcal R_a$ contains a nonzero tuple with coefficients
in $F_{\rm cov}$.  After multiplication by $\prod_{k<m_0}(M-k)$ it is a
recurrence of width $N$ with coefficients in $F_{\rm cov}[M]$, and its
characteristic polynomial is a nonzero constant multiple of $\chi$ by
Proposition~\ref{prop:spec-width}.  Dividing by its leading coefficient,
which lies in $F_{\rm cov}$, shows that $\chi$ has coefficients in
$F_{\rm cov}$.

For the second statement take $m_0\ge1$ and divide the equations by
$Z_H$.  They become $\sum_{i,j}M^ir_{M+j}\,x_{ij}=0$ $(M\ge m_0)$, with
the same solutions and with coefficients in $\mathbb C(r_m:m\ge2)$, since
$r_1=1$.  The same argument gives
$\chi\in\mathbb C(r_m:m\ge2)[X]$.
\end{proof}

\begin{proof}[Proof of Theorem~\ref{thm:spectral}(a)]
For a tree there is a single root, $c=Z_H$ and $A_m=Z_H^m$.  For a graph
with one cycle, absorb the trees and let $T$ be the transfer matrix once
around the cycle; for generic weights its eigenvalues are nonzero and
distinct.  The $q$ admissible roots correspond to the pairs of left and
right eigenvectors of $T$ with a common eigenvalue, and the Bethe value of
such a root is that eigenvalue (Lemma~\ref{lem:spec-cycle-value}).  Thus
$F$ is generated by the elementary symmetric functions of the
eigenvalues.  By
Section~\ref{sec:thresholds}, $A_m=\operatorname{tr}\operatorname{Sym}^mT$
is the complete homogeneous symmetric function $h_m$ of the eigenvalues.
Hence $F_{\rm cov}\subseteq F$, and Corollary~\ref{cor:spec-incl} gives
equality.
\end{proof}

\subsection{Common scale}\label{sec:spec-scale}

From now on $\nu\ge2$.  The constructions of Section~\ref{sec:model} give a
vector bundle $\mathcal U$ on the exponent line $\mathbb P^1_z$ whose
fibre at $z=\infty$ is the Koszul fibre, canonically the space
$\mathbb C^{\mathcal P}$ of functions on the roots, together with its
filtration by form degree.  For $1\le j\le q$ let $f_j$ be the top
section of Lemma~\ref{lem:spec-sections}.  Its value at infinity is
$f_{j,\infty}=a_j c^{-j}$, where $a_j$ is a nonzero constant independent
of the weights and $c^{-j}(p)=c_p^{-j}$.  For $0\le j\le 2s$ let
$\mathcal V_j=f_{q,\infty}^{-1}H_j\subseteq\mathbb C^{\mathcal P}$, where
$H_j=F^{B_0+s-j}$ is the step of the filtration of
Proposition~\ref{prop:model-duality}.  Let
$\mathcal T_j$ be the span of the evaluations on $\mathcal P$ of all
polynomials of total degree at most $j$ in the vertex and edge belief
cells, constants included.  Negative indices denote $0$.

The space $\mathcal T_1$ is the logarithmic tangent space of the spectrum:
$d\log c_p=\sum_i\beta_i(p)\,d\log w_i$ at every root
(Lemma~\ref{lem:spec-tangent}).  Consequently $\mathcal T_1$, and with it
every $\mathcal T_j$, is spanned by functions that descend.  The same holds
for the $\mathcal V_j$ by the next proposition.

\begin{proposition}\label{prop:spec-graded}
Assume $\nu\ge2$ and generic weights.
\begin{enumerate}
\item[(i)] $\mathcal V_D=\sum_{a=0}^nc^a\,\mathcal T_{D-a(\nu-1)}$ for
$0\le D\le2s$, $\mathcal V_i\mathcal V_j\subseteq\mathcal V_{i+j}$, and
$\mathcal V_{2s}=\mathbb C^{\mathcal P}$.
\item[(ii)] With $\lambda_p=(c_p^{2q-1}\Delta_p)^{-1}$ and the pairing
$(x,y)_\lambda=\sum_p\lambda_px_py_p$ one has
$\mathcal V_i^{\perp}=\mathcal V_{2s-1-i}$.
\item[(iii)] $\mathcal V_s=\mathcal T_s\oplus\mathbb Cc^n$ and
$\mathcal V_{s-1}\subseteq\mathcal T_s$.  The pairing restricted to
$\mathcal T_s/\mathcal V_{s-1}$ is nondegenerate.
\end{enumerate}
\end{proposition}

All three statements are proved in Appendix~\ref{sec:spec-app-graded}.
By (ii), $\lambda$ spans the orthogonal
complement of the hyperplane $\mathcal V_{2s-1}$ for the plain pairing
$\sum_px_py_p$.  Since that hyperplane descends, the line of $\lambda$
descends.  Let $u\in\mathcal V_s$ be $c^n$ minus its orthogonal projection
onto $\mathcal T_s$ modulo $\mathcal V_{s-1}$, computed in
$\mathcal V_s/\mathcal V_{s-1}$ with $(\ ,\ )_\lambda$.  This projection
depends only on the line of $\lambda$, so $u$ descends.

\begin{proposition}\label{prop:spec-scale}
Assume $\nu\ge2$ and generic weights.
\begin{enumerate}
\item[(i)] The function $(\Delta_p/Z_H)_p$ descends.  Hence
$Z_H\in F$ if and only if $(\Delta_p)_p$ descends.
\item[(ii)] There is a one-form $\omega\in\Omega^1_{F/\mathbb C}$ whose
image in $\Omega^1_{K/\mathbb C}$ is $d\log Z_H$.  The degree
$k=[F(Z_H):F]$ is finite and $Z_H^k\in F$; the conjugates of $Z_H$ over
$F$ differ from $Z_H$ by $k$th roots of unity.
\item[(iii)] Two models with generic positive weights and the same
unordered list of Bethe values have the same partition function.
\end{enumerate}
\end{proposition}

The proofs of (i) and (ii) are in Appendix~\ref{sec:spec-app-scale}.  For
(i), the Serre pairing of a section $e$ as in
Proposition~\ref{prop:model-denominator}(3) with itself and with the top
section $f_1$ gives $(-1)^{B_0}Z_H$ and $(-1)^{B_0}$.  At infinity the
value of $e$ is orthogonal to the beliefs of degree $s$, hence
proportional to $f_{q,\infty}u$ modulo lower steps, and comparing the two
pairings gives $\mathfrak{b}\,(a_1/a_q)^2\sum_p\lambda_pu_p^2=(-1)^{B_0}/Z_H$ with a constant
$\mathfrak{b}\ne0$ independent of the weights, so $Z_H\lambda$ descends.  For
(ii), by the insertion property of the middle class
(Lemma~\ref{lem:model-insertion}) and
Proposition~\ref{prop:spec-graded}(ii)--(iii), for every $s\ge1$ the true
marginals are the affine combination
\[
 w_i\,\frac{\partial\log Z_H}{\partial w_i}
 =\frac{\sum_p\lambda_pu_p^2\,\beta_i(p)}{\sum_p\lambda_pu_p^2}
\]
of the root beliefs, with descending coefficients
(Lemma~\ref{lem:spec-marginals}); this defines the form $\omega$.
Statement (iii) follows from (ii): on the open set where the rational
function $Z_H^k$ of $\chi$ is defined, two positive values of $Z_H$ with
equal $k$th powers coincide.  For general complex weights (ii) leaves a
finite cyclic ambiguity, the subject of Conjecture~A below.
For instance, in $\mathbb C(t)/\mathbb C(t^k)$ with $k>1$ the form
$d\log t=k^{-1}d\log(t^k)$ descends and $t^k$ determines a positive
$t$ uniquely, but $t$ does not descend.  Ruling this out for the BP
spectrum requires more information about the model.

\subsection{Comparison of stationary expansions}\label{sec:spec-series}

Let $E_j(z)=\Pi(z+j)^b[R^j\Omega]$ be the marked classes of
Section~\ref{sec:model}, with $\Pi(x)=\binom{x+n}n$, so that
$\ell_M(E_j(M))=A_{M+j}$ for $M\ge1$, $j\ge0$.  At each root $p$, the formal stationary-phase
expansion of a section at $z=\infty$ is obtained by Gaussian moments in
Morse coordinates.  After removing the common factor
$c_p^z/\sqrt{\Delta_p}$ and normalizing the leading term of $E_0$, write
\[
 D_p(z)=1+\sum_{k\ge1}d_{p,k}z^{-k}
\]
for the resulting formal series of $E_0$.  We do not assume that any
actual integral realizes these coefficients, nor that the series
terminates.  Let $P_k\in K[X]$ be the polynomial of degree less than $N$
with $P_k(c_p)=d_{p,k}$ for all $p$.

\begin{proposition}\label{prop:spec-series}
Assume $\nu\ge2$ and generic weights.  Let
$S_z:\mathcal U_{z+1}\to\mathcal U_z$ be multiplication by $R$, and
$\nabla$ the connection in the weight directions.  For every derivation
$\partial$ of $K$ in the weights and every section $t$,
\begin{gather*}
 \Phi_p(E_j)=c_p^jD_p(z+j),\qquad
 \Phi_p\bigl(S_z\,t(z+1)\bigr)=c_p\,\Phi_p(t)(z+1),\\
 \Phi_p(\nabla_{\partial}t)=
 \bigl(\partial+z\,\partial\log c_p-\tfrac12\partial\log\Delta_p\bigr)
 \Phi_p(t),
\end{gather*}
where $\Phi_p$ denotes the normalized expansion at $p$.  The relation
$\sum_{j=0}^Ng_j(z)E_j=0$ normalized by $g_N=1$ has coefficients
$g_j\in F_{\rm cov}(z)$ and $\sum_jg_j(\infty)X^j=\chi(X)$.  It determines
each $D_p$ uniquely; in particular $d_{p,k}\in F_{\rm cov}(c_p)$ and
$P_k\in F_{\rm cov}[X]$.
\end{proposition}

\begin{proposition}\label{prop:spec-descent}
Assume $\nu\ge2$ and generic weights.  Then $[F_{\rm cov}:F]<\infty$ and
\[
 F=F_{\rm cov}\iff P_k\in F[X]\ \text{for every }k\ge1 .
\]
\end{proposition}

Both propositions are proved in Appendix~\ref{sec:spec-app-series}.
Finiteness counts parameters: after absorbing trees and two-valent chains
the cover averages depend on $1+nh+n^2l$ gauge-invariant parameters, where
$h$ is the number of vertices of degree at least three in the $2$-core and
$l$ the number of maximal paths between them with two-valent interiors,
returning paths included; this number equals
$\dim\mathcal T_1=\operatorname{trdeg}_{\mathbb C}F$
(Lemmas~\ref{lem:spec-tangent} and~\ref{lem:spec-linear-rank}).  For the
equivalence, if all $d_{p,k}$ descend, the stationary expansions identify
the bundles of two conjugate models over $F$ with their shifts and
connections, and the top sections $f_j$ ($1\le j\le q$) identify the readings
$\ell_1E_j(1)=A_{1+j}$; the scale is fixed by $A_0=1$, not assumed.

\subsection{A finite test}\label{sec:spec-finite}

The cover averages satisfy explicit differential equations in the weights
(Lemma~\ref{lem:spec-diffeq}): for an edge $e$,
$(\partial_{W_{e,ab}}\partial_{W_{e,cd}}-\partial_{W_{e,ad}}\partial_{W_{e,cb}})A_M=0$,
and for a vertex $v$ of degree $d\ge2$ in the $2$-core, two states $a\ne b$
and a nonempty proper set $S$ of legs at $v$, an operator of order $d-1$
built from $\theta_a=\phi_{va}\partial_{\phi_{va}}$ and
$Y_i^{ab}=\sum_tW_{i,bt}\partial_{W_{i,at}}$ annihilates every $A_M$.
Applied to the stationary expansions, they constrain the first coefficient
that does not descend.

\begin{proposition}\label{prop:spec-finite}
Assume $\nu\ge2$ and generic weights, and let $\delta$ be the maximum degree
of the $2$-core.  Then
\[
 F_{\rm cov}=F\bigl(\operatorname{coeff}P_k:1\le k\le\max(0,\delta-3)\bigr).
\]
In particular $F=F_{\rm cov}$ when $\delta\le3$.  More precisely, suppose
$F\ne F_{\rm cov}$ and let $k$ be the least index with $P_k\notin F[X]$.
Then there is a nonconstant rational function $h$ of the vertex beliefs
$(\beta_v)_{v\in C}$ on the $2$-core $C$ such that for every vertex
$v\in C$ of degree $d$ in $C$, every pair of
states $a\ne b$ and every nonempty proper set $S$ of legs at $v$,
\[
 \bigl(L_S\,\partial_{v,a-b}h\bigr)(\beta(p))_{p}\in\mathcal V_{d-2-k},
 \qquad
 L_S=\beta_{vb}^{d-1}\prod_{i\in S}\frac{g_{ia}}{g_{ib}},
\]
where $g_i$ is the cavity vector of leg $i$ and $\partial_{v,a-b}$ moves
mass from state $b$ to state $a$ at $v$.  When $d-2-k\le0$ the left side
vanishes and $\partial_{v,a-b}h=0$.
\end{proposition}

Here $\beta_v(p)$ is the vertex belief at the root $p$.  The function $h$
is $d_{p,k}$ minus its normalized trace over $F(c_p)$; the edge equations
make it a function of the vertex beliefs, and the vertex equations place
$L_S\partial_{v,a-b}h$ in $\mathcal V_{d-2-k}$, so every vertex with
$d\le k+2$ gives $\partial_{v,a-b}h=0$.  The same argument over the field
generated by the first $\max(0,\delta-3)$ interpolating polynomials gives
the displayed equality.  This bounds the number of coefficients needed; it
does not say that higher coefficients vanish.  The proof is in
Appendix~\ref{sec:spec-app-finite}.

In the running example of Section~\ref{sec:introduction}, $K_4$ and
$K_4-13$ have $\delta=3$, so no correction coefficient is needed.

\subsection{Vertex deletion and descent}\label{sec:spec-node}

It remains to treat vertices of degree at least four.  Fix such a vertex
$v$ and a set $D$ of $d-2$ edges at $v$.  We degenerate the inverses of the
edge matrices in $D$ to rank one along independent generic directions,
$s_j^{\mathsf T}W_e^{-1}s_i=x_ey_e+t_e\Xi_e$ for $e\in D$.  The generic
fibre is the original generic model.  At $t_e=0$ each root tends either to
a cut branch, where $e$ is separated, or to a node of $e$.  We use the dual
side of the Koszul duality, on which this is a degeneration of the
numerator.

\begin{proposition}[Dual node test]\label{prop:spec-node}
Let $C$ be a connected $2$-core with $\nu\ge2$, and let $D$ be a set of
edges such that every connected component of $C-D$ contains a cycle.
Let $w\in\mathcal V_j$ with $j<|D|$ be a function on the roots that
extends regularly to every branch of the degeneration above and, for each
$e\in D$, is divisible by $t_e$ on the branches where $e$ is not a node.
Then $w$ vanishes at every root of the central fibre at which all edges of
$D$ are nodes.  Such roots exist.
\end{proposition}

The proof, in Appendix~\ref{sec:spec-app-node}, places the part of the dual
lattice supported at all nodes, by the cycle condition, in a Hodge step
that pairs to zero with $f_{q,\infty}\mathcal V_j$ for $j<|D|$; each nodal
edge contributes one factor $t_e$ to the local residue.  An isolated vertex
of $C-D$ has no cycle, so the condition fails for it.

Removing the common vertex of two cycles meeting in one vertex leaves
two paths.  We treat this case in Appendix~\ref{sec:spec-app-eight}.

\begin{proposition}\label{prop:spec-eight}
Let $q\ge2$ and let the $2$-core of $H$ consist of two cycles of length at
least two with exactly one common vertex.  Then, for generic weights,
$F=F_{\rm cov}$.
\end{proposition}

\begin{proof}[Proof of Theorem~\ref{thm:spectral}(b),(c)]
First suppose a vertex $v$ of degree four has at least two tree
components in $C-v$.  Each such tree $T$ has at least
$2|V(T)|-2|E(T)|=2$ edges to $v$ by the minimum degree of $C$.
Two trees use all four legs, leaving no other component by connectedness.
Equality forces every vertex of both trees to have degree two in $C$.
Thus each is a path, possibly a single vertex, closing up to a cycle
through $v$.  Proposition~\ref{prop:spec-eight} proves (b) in this case.

Otherwise the vertex condition in (b) holds also at degree four.
Suppose $F\ne F_{\rm cov}$ and let $k\ge1$ and $h$ be as in
Proposition~\ref{prop:spec-finite}.  Vertices of degree at most three
already give $\partial_{v,a-b}h=0$.  Let $v$ have degree $d\ge4$, and
suppose $C-v$ has at most one tree component.  Keep two legs $i_0,i_1$ at
$v$ and let $D$ be the other $d-2$ edges at $v$.  If $C-v$ has a tree
component, choose $i_0,i_1$ to be two edges joining $v$ to it; there are
at least two, since every vertex of that tree has degree at least two in
$C$.  Then every component of $C-D$ contains a cycle.  (Two kept edges
cannot supply cycles to two tree components, which is why the hypothesis
is needed.)

Take $S=\{i_0\}\cup T$ with $T\subseteq D$ in
Proposition~\ref{prop:spec-finite} and combine linearly with coefficients
$\prod_{i\in D\setminus T}(-\kappa_i)$, where $\kappa_i$ is the ratio of
the $a$- and $b$-components of the degeneration direction of leg $i$.  We
obtain
\[
 w=\beta_{vb}^{d-1}\,\frac{g_{i_0a}}{g_{i_0b}}
   \prod_{i\in D}\Bigl(\frac{g_{ia}}{g_{ib}}-\kappa_i\Bigr)\,
   \partial_{v,a-b}h\ \in\ \mathcal V_{d-2-k}.
\]
On a branch where $e\in D$ is cut, the cavity vector of its leg at $v$ is
proportional to the degeneration direction, so the corresponding factor is
zero along the entire face $t_e=0$, hence divisible by $t_e$.
At a node $\eta_i^{\mathsf T}s_i=0$ whereas $g_i^{\mathsf T}s_i=f_v\ne0$.
For $q=2$ this already separates the two ratios.  For $q>2$ the
projection of $s_i^\perp$ to coordinates $a,b$ is surjective, since a
third coordinate of $s_i$ is nonzero.  A generic $\eta_i$ in that
hyperplane therefore also separates them.  Since $k\ge1$, we have
$d-2-k<|D|$, and Proposition~\ref{prop:spec-node} gives $w=0$ at the nodal
roots.  There the other factors are nonzero and the vertex beliefs are
generic, so $\partial_{v,a-b}h=0$ as a rational identity.  Thus all partial
derivatives of $h$ vanish and $h$ is constant, a contradiction.  Hence
$F=F_{\rm cov}$, and $Z_H\in F$.

For (c), if $\delta\le4$ there is nothing to check.  If $C$ is
two-vertex-connected, then $C-v$ is connected and has at most one
component.  Finally $\sum_{v\in C}(\deg_C v-2)=2\nu-2$ gives
$\delta\le4$ for $\nu=2$.
\end{proof}

\begin{remark}
The same argument shows the following without the hypothesis of (b): the
trace-zero part $h$ of the first non-descending coefficient depends only on the beliefs of the
vertices $v$ of degree at least four for which $C-v$ has at least two tree
components.  A further sufficient case is a $2$-core which, after
contracting two-valent paths, has neither parallel edges nor returning
paths.  Removing one vertex then leaves every branch vertex with degree at
least two, and no tree component appears.
\end{remark}

\subsection{Comparing the two observations}\label{sec:spec-comparison}

Let $L$ be the bound of Theorem~\ref{thm:recovery}, so that
$\mathbb C(r_2,\ldots,r_L)=F_{\rm cov}$.  Write
$\rho=(r_2,\ldots,r_L)$ and $\sigma=\operatorname{coeff}\chi$, both
regarded as maps on a nonempty open subset of the weight space, and let
$Y$ and $S$ be the Zariski closures of their images.  Thus
$\mathbb C(Y)=F_{\rm cov}$ and $\mathbb C(S)=F$.

\begin{comparison}\label{thm:comparison}
Let $H$ be any finite connected loopless multigraph with a $q$-state
pair model, $q\ge2$, and generic weights.
\begin{enumerate}
\item[(i)] There is a dominant rational map $\pi:Y\dashrightarrow S$ with
$\sigma=\pi(\rho)$, and
$F\subseteq F(Z_H)\subseteq F_{\rm cov}$.
\item[(ii)] The degree $\deg\pi=[F_{\rm cov}:F]$ is finite.  Over a
nonempty open subset of $S$, the generic models with spectrum $\sigma$
realize exactly $\deg\pi$ distinct ratio vectors $\rho$; each of them determines a full
sequence $(A_m)_{m\ge1}$, and distinct $\rho$ give distinct sequences.
The number of distinct values of $Z_H$ over such a $\sigma$ is
$[F(Z_H):F]$.
\item[(iii)] $\dim Y=\dim S=\tau$, where $\tau=1$ for trees, $\tau=q$ for
graphs with one cycle, and $\tau=1+nh+n^2l\le N$ for $\nu\ge2$, with $h$ and $l$ as
in Section~\ref{sec:spec-series}.
\item[(iv)] Under the hypotheses of Theorem~\ref{thm:spectral}, $\pi$ is
birational.  Moreover there are a nonzero polynomial $a(\sigma)$,
polynomials $P_m$ and integers $j_m\ge0$ such that
$A_m=P_m(\sigma)/a(\sigma)^{j_m}$ for all $m\ge1$ on the single open set
$a\ne0$.
\item[(v)] If $q=2$ and $\nu=2$, then with $N=N_2(H)$,
\[
 \mathbb C(r_2,\ldots,r_N)=F_{\rm cov}=F .
\]
This field is purely transcendental over $\mathbb C$, of transcendence
degree $4$ when the $2$-core is a figure eight and $6$ in the other two
types.
\end{enumerate}
\end{comparison}

\begin{proof}
(i) By Corollary~\ref{cor:spec-incl}, $F\subseteq F_{\rm cov}$, and by
Theorem~\ref{thm:recovery}(b) the latter field is $\mathbb C(\rho)$.  So
$\sigma$ is a rational function of $\rho$.  The inclusion
$F(Z_H)\subseteq F_{\rm cov}$ holds since $Z_H=A_1$.

(ii) Finiteness is Theorem~\ref{thm:spectral}(a) for $\nu\le1$ and
Proposition~\ref{prop:spec-descent} for $\nu\ge2$.  Choose a primitive
element $\alpha$ of $F_{\rm cov}/F$ with monic minimal polynomial
$\mathfrak p$ over $F$.  Each coordinate of $\rho$ is a polynomial in
$\alpha$ of degree less than $\deg\pi$ with coefficients in $F$, and $\alpha$ is
a rational function of $\rho$.  These two changes of variables, the
finitely many equations of $Y$, the formula for $\pi$, and the common
denominator $a$ of Appendix~\ref{app:periods} (for which
$A_m=P_m(\rho)/a(\rho)^{j_m}$ for all $m$) all hold modulo $\mathfrak p$.
Remove from $S$ the zeros of the denominators of the coefficients, of the
discriminant of $\mathfrak p$, and of the norms of the finitely many
elements required to be nonzero.  Over the remaining open set
$\mathfrak p$ has $\deg\pi$ distinct roots, and each root yields a point of $Y$
in the open set $a\ne0$ mapping to $\sigma$.  By the lifting lemma of
Appendix~\ref{app:periods} every such point is the ratio vector of a model
with generic weights.  The part of $Y$ where the inverse change of
variables is undefined has image of dimension less than $\dim S=\dim Y$ and
can be removed.  Since $A_1\ne0$, the sequence determines $\rho$ back.
Applying the same argument to $F(Z_H)/F$ counts the values of $Z_H$.

(iii) The dimension of $S$ is $\operatorname{trdeg}F$, which equals
$\dim\mathcal T_1$ by Lemma~\ref{lem:spec-tangent}.  For $\nu\ge2$,
Lemma~\ref{lem:spec-linear-rank} gives $\dim\mathcal T_1=1+nh+n^2l$.  For
trees and single cycles one has $1$ and $q$ directly.  The bound $\tau\le N$
holds because $\mathcal T_1$ is a space of functions on $N$ points.  By
(ii), $\dim Y=\dim S$.

(iv) Theorem~\ref{thm:spectral} gives $\deg\pi=1$.  Apply the lifting lemma of
Appendix~\ref{app:periods} to the ring $\mathbb C[\sigma]$ in place of
$\mathbb C[\rho]$.

(v) The first equality and the purity statement are proved in
Section~\ref{sec:thresholds} and Appendix~\ref{app:thresholds}, using
cover ratios only.  For the second equality, $F\subseteq F_{\rm cov}$ by
Corollary~\ref{cor:spec-incl}.  For the theta and dumbbell types the
$2$-core has maximum degree three, so Proposition~\ref{prop:spec-finite}
applies.  For the figure eight we use Proposition~\ref{prop:spec-eight}.
\end{proof}

The birational map inverts the finite list of ratios of marked classes; it
does not recover the resonance map, the interaction matrices, or the
deleted edge.  For a non-bridge deletion $H=G-e$ one obtains $\rho$ from
Theorem~\ref{thm:resonance} and applies $\pi$; when $\sigma$ is observed
directly, no degeneration is needed.

For the relation between $\tau$ and the thresholds $m_Z$ see the end of
Section~\ref{sec:thresholds}.  By (v), in the binary bicyclic case the shortest prefix that determines
$Z_H$ is equivalent to the unordered Bethe values, and one sheet fewer
determines neither.  We do not claim that $m_Z$ or $m_{\rm all}$ is
determined by $\tau$ in general.

\paragraph{Conjectures A and A$^+$.}
For an arbitrary connected loopless multigraph, any $q\ge2$ and generic weights,
Conjecture~A asks whether $Z_H\in F$, that is, whether the cyclic
ambiguity of Proposition~\ref{prop:spec-scale}(ii) is trivial; by
Proposition~\ref{prop:spec-scale}(i) this is the descent of
$(\Delta_p)_p$.  Conjecture~A$^+$ asks whether $F=F_{\rm cov}$, that is,
whether $\pi$ is birational.  It implies Conjecture~A.  For a fixed graph
and state count it is open whether $Z_H\in F$ forces $F_{\rm cov}=F$.
Both conclusions hold in Theorem~\ref{thm:spectral}.  For general graphs
Proposition~\ref{prop:spec-scale}(iii) gives uniqueness of $Z_H$ among
generic positive models.  It leaves open rational recovery over the
complex weights.  By Proposition~\ref{prop:spec-finite}, for $\nu\ge2$
Conjecture~A$^+$ is equivalent to the descent of the polynomials $P_k$
with $k\le\delta-3$.  A sufficient residue condition on rational functions
of the vertex beliefs is recorded in Appendix~\ref{sec:spec-app-eight};
a nonconstant solution of it would not by itself contradict Conjecture~A.
The remaining cases require a vertex of degree at least five whose
removal from the core leaves at least two tree components.  For example,
one can attach a returning cycle at a degree-three vertex of
the theta graph.  The six-product test of Appendix~\ref{sec:spec-app-eight}
uses the fact that the relevant functions lie in $\mathcal V_1$;
at degree five the first obstruction can already lie in $\mathcal V_2$.

\section*{Use of AI tools}
Large language models assisted in developing and checking proofs,
drafting and revising the text, preparing the computational checks
in Appendix~\ref{app:thresholds} and formalizing results in Lean.
\clearpage
\appendix
\section{Critical points, degree and the exponent family}\label{app:foundations}

This appendix proves the statements of Section~\ref{sec:model}.  We use
the notation of that section: $G$ is a graph with $b$ edges, $q\ge2$,
$n=q-1$, $B_0=nb$, $d=2B_0=\dim X$.  Subsections
\ref{subsec:model-A-critical}--\ref{subsec:model-A-edges} prove
Propositions~\ref{prop:model-critical} and~\ref{prop:model-degree} by
intersection theory on a log resolution.  The only external inputs there
are generic smoothness in characteristic
zero~\cite[Cor.~III.10.7]{Hartshorne}, the blow-up of smooth
centres, the Chern class of a logarithmic cotangent bundle, and the
formula for the top Chern class of a vector bundle with a section having
finitely many simple zeros~\cite[Tags~0FA8, 062D]{Stacks}.
Subsection~\ref{subsec:model-A-hodge} computes Hodge numbers.  For the
rank-one local systems that occur there we use the degeneration of the
logarithmic Hodge--de Rham spectral sequence for unitary local systems
whose residues lie in $(0,1)$, due to
Timmerscheidt~\cite{Tim} in the form of~\cite[Thm.~13.5(a)]{EV}, and the
computation of $\operatorname{Gr}_F$ by logarithmic forms twisted by the
canonical extension~\cite[Lemma~8.1 and proof of Thm.~1.4]{Budur}.  For
ordinary coefficients the corresponding degeneration is
Deligne's~\cite[Cor.~3.2.13(ii)]{Deligne}.  Subsections
\ref{subsec:model-A-integral}--\ref{subsec:model-A-recurrence} treat the
exponent family.  They use the unitary case only at the single exponent
$z=\tfrac12$, to fix the shape of the lattice; the duality and the shift
arguments are coherent-sheaf computations together with Serre duality,
the Koszul resolution of a regular section and base change for
cohomology~\cite[Tags~062D, 0B91, 0BEC]{Stacks}.

\subsection{Admissible roots and the logarithmic differential}\label{subsec:model-A-critical}

We prove parts 1, 3, 4 and 5 of Proposition~\ref{prop:model-critical};
part 2 is proved in Subsection~\ref{subsec:model-A-resolution}.

\paragraph{The zero scheme.}
Let $i=(v,e)$ be a leg of $e=vw$ and $j=(w,e)$.  With
$g_i=\partial_{s_i}f_v$, the $s_i$-component of $d\log R$ in a fixed
choice of representatives is
\begin{equation}\label{eq:model-A-dlog}
  \partial_{s_i}\log R=\frac{g_i}{f_v}-\frac{W_e^{-\mathsf T}s_j}{L_e}.
\end{equation}
By Euler's identity $s_i^{\mathsf T}g_i=f_v$ and
$s_i^{\mathsf T}W_e^{-\mathsf T}s_j=L_e$, so \eqref{eq:model-A-dlog}
annihilates $s_i$ and defines a cotangent vector of $\mathbb P^n$ at
$[s_i]$.  On $U$ we have $f_v\neq0$, hence $g_i\neq0$, and $L_e\neq0$.
The map
\[
  \mathbb C^q/\mathbb C\,W_e^{-\mathsf T}s_j\longrightarrow s_i^{\perp},\qquad
  [y]\longmapsto y-\frac{s_i^{\mathsf T}y}{L_e}\,W_e^{-\mathsf T}s_j,
\]
is an isomorphism: it fixes $s_i^\perp$ pointwise and its kernel is
spanned by $W_e^{-\mathsf T}s_j$.  The vector \eqref{eq:model-A-dlog} is
the image of $[g_i]/f_v$.  Hence its vanishing is equivalent to
$g_i\parallel W_e^{-\mathsf T}s_j$, that is to
$s_j\parallel W_e^{\mathsf T}g_i$.  Doing this at every leg and
reordering the legs, the vanishing of $d\log R$ and the equations
\eqref{eq:model-bp} differ by a locally invertible matrix, so their zero
schemes on $U$ coincide.  This is part~1.

At a root write $s_i=\lambda W_eg_j$ and $s_j=\mu W_e^{\mathsf T}g_i$.
Then $f_v=s_i^{\mathsf T}g_i=\lambda\,g_i^{\mathsf T}W_eg_j$,
$f_w=\mu\,g_i^{\mathsf T}W_eg_j$ and
$L_e=\lambda\mu\,g_i^{\mathsf T}W_eg_j$, which gives
\eqref{eq:model-bethe}.

\paragraph{The incidence variety.}
Let $K_e=W_e^{-1}$ and fix the vertex weights.  Let
$X'=\{s\in X:f_v(s)\neq0\ \text{for all }v\}$, and let
$\mathcal I\subset X'\times\prod_eGL_q$ be the subscheme of $(s,(K_e))$ with
$L_e(s)\neq0$ defined by the equations $d\log R(s)=0$.  Fix $s\in X'$ and an edge $e$.
Choose bases of the two copies of $\mathbb C^q$ at the legs $i,j$ in
which $s_i$ and $s_j$ are the first basis vector; this replaces $K_e$
by $P_j^{\mathsf T}K_eP_i$.  Then $L_e=K_e(1,1)=:c$, and the two
critical conditions say that the first column of $K_e$ is parallel to
$g_j$ and the first row is parallel to $g_i$.  Since the first entries of
$g_j$ and $g_i$ are $f_w\neq0$ and $f_v\neq0$, these conditions fix the
$2n$ off-diagonal entries of the first row and column as multiples of
$c$.  The remaining $n^2$ entries are restricted only by the open
condition $\det K_e\neq0$; indeed the Schur complement of $c$ can be any
invertible matrix.  For fixed $s$ the $2n$ conditions are linear and
independent in the entries of $K_e$, so their differential in the
$K_e$-directions is surjective and the description holds
scheme-theoretically.  Hence $\mathcal I\to X'$ is an open subset of a
vector bundle, so $\mathcal I$ is smooth and irreducible as a scheme, and
\[
  \dim\mathcal I=\dim X+\dim\prod_eGL_q-2nb=\dim\prod_eGL_q .
\]
The projection $\mathcal I\to\prod_eGL_q$ is dominant.  Indeed,
otherwise $d\log R$ would have no zeros for generic weights, and the
logarithmic Chern number of Subsections~\ref{subsec:model-A-chern}
and~\ref{subsec:model-A-edges}, which is computed from Chern classes
alone, would vanish; but every term of \eqref{eq:model-Nq} is
nonnegative and the labelling $r=0$ contributes $1$.  By
generic smoothness its general fibre is finite and reduced, which is the
simplicity of the roots.  If $Z\subset X$ is a fixed proper closed
subset, the part of $\mathcal I$ over $Z$ has smaller dimension, so its
image is not dense and general roots avoid $Z$.  Over a nonempty open
set of weights the projection is finite \'etale, and irreducibility of
$\mathcal I$ makes the monodromy transitive.  This gives parts~3 and~4
except for the statements on values.  The same argument holds with the
vertex weights varied as well.

\paragraph{Distinct values.}
At a critical point, the derivative of $\log c_p$ in the parameters is
the partial derivative of $\log R$ at fixed $s$.  As $R$ depends on
$K_e$ only through $L_e=s_j^{\mathsf T}K_es_i$,
\begin{equation}\label{eq:model-A-envelope}
  \frac{\partial\log c_p}{\partial K_e}=-\frac{s_js_i^{\mathsf T}}{L_e}.
\end{equation}
If two local branches $p\neq p'$ had identically equal values near a
parameter point, \eqref{eq:model-A-envelope} would give equal projective
points $[s_i],[s_j]$ on every edge, hence $p=p'$.  Thus on each
component of the fibre product of the root cover with itself, minus the
diagonal, $c_p-c_{p'}$ is not identically zero, and removing its zero
locus (whose image is a proper closed subset) makes all values distinct.
They are nonzero on $U$.  Finally $Z_G$ is a polynomial that is positive
at positive weights, hence nonzero for generic weights.

\paragraph{Special fibres.}
Even when the admissible roots form a positive-dimensional family,
they take only finitely many Bethe values at any fixed complex weights.
Indeed, pass to the function field of an irreducible component of the
reduced critical locus. Every derivation over $\mathbb C$ kills $R$
there by the critical equations. If $R$ were transcendental, one could
include it in a transcendence basis and extend differentiation with
respect to it across the separable algebraic extension. Thus $R$ is
constant on each component, and there are only finitely many components.
For example, a cycle with identity transfer has a family of admissible
left and right eigenlines with nonzero pairing, all of value one.

\paragraph{An algebraic check of generic simplicity.}
Here is a direct argument behind the Lean formalization.
Work over the algebraic closure $k$ of the field of rational functions
in the weights. Fix one coordinate of each message to one and invert
all $f_v,L_e$. Take the critical equations of $R$ in this chart,
without passing to the radical. The omitted partial derivative on
each leg vanishes by homogeneity.
At a point over $k[\epsilon]/(\epsilon^2)$, put $c=R(s)$.
The derivation fixing $k$ and sending $\epsilon$ to $\epsilon$
kills $c$ by the chain rule, so $c\in k$. Now differentiate the
weights, fixing $\epsilon$. The entries of the inverse matrices $K_e$
are independent parameters, and their partial derivatives extend to
$k$ by separability. Equation~\eqref{eq:model-A-envelope} still holds
over the dual numbers, since the terms differentiating the messages
vanish by the critical equations. Thus every entry of
$s_js_i^{\mathsf T}/L_e$ lies in $k$ and is determined by $c$.
The entry at the two fixed coordinates is the unit $1/L_e$.
Dividing its row and column by this entry recovers both messages.
Every infinitesimal displacement is therefore zero, and the value
separates the points.

Indeed, for each maximal ideal $\mathfrak m$ of the chart algebra,
the tangent space is dual to $\mathfrak m/\mathfrak m^2$.
Nakayama's lemma gives $\mathfrak m_{\mathfrak m}=0$,
so each localization at a maximal ideal is a field. The algebra is
Noetherian, reduced and zero-dimensional, hence a finite product of
copies of $k$. Interpolation shows that $R$ generates it. This
argument gives no count of the factors.

\paragraph{Derivatives of Bethe values.}
By the same envelope argument, $\partial_\vartheta\log c_p$ is
$\partial_\vartheta\log R$ at fixed $s$.  For $\vartheta=\phi_v(a)$ this
is $\phi_v(a)\prod_{i\in I_v}s_{ia}/f_v$, the normalized vertex belief.
For $\vartheta=W_e(a,a')$,
\[
  -\partial_\vartheta\log L_e
   =W_e(a,a')\frac{(W_e^{-\mathsf T}s_j)_a(W_e^{-1}s_i)_{a'}}{L_e}
   =\frac{W_e(a,a')\,g_{i,a}\,g_{j,a'}}{g_i^{\mathsf T}W_eg_j},
\]
where the second equality uses $W_e^{-\mathsf T}s_j\parallel g_i$ and
$W_e^{-1}s_i\parallel g_j$ at the root.  This is the normalized edge
belief.  Part~5 follows.

\subsection{Resolution of the numerators}\label{subsec:model-A-resolution}

Resolve each vertex separately.  Let $v$ have positive degree and
$X_v=\prod_{i\in I_v}\mathbb P^n$.  The coordinate divisors
$D_{ia}=\{s_{ia}=0\}$ are coloured by $a\in\{1,\ldots,q\}$.  For every
choice of one coordinate divisor of each colour, blow up, once each and
in any order, the intersection of the strict transforms of the $q$
chosen divisors, skipping empty intersections.  Let $Y_v\to X_v$ be the
result.
\begin{enumerate}
\item The coordinate divisors and exceptional divisors stay simple
  normal crossing.  If the centre is $z_1=\cdots=z_q=0$ in local
  coordinates, the charts keep one $z_b$ and replace the others by
  $z_a/z_b$.  An intersection that has been blown up is empty afterwards.
\item After removing the common exceptional factor, the zero divisor of
  the $a$-th monomial of $f_v$ is a sum of strict transforms of colour
  $a$ with multiplicity one.  Each centre lies in $\{f_v=0\}$, each term
  of $f_v$ contains the corresponding $z_a$, and no other coordinate or
  earlier exceptional divisor contains a component of the centre.  At a
  general point of the centre the linear part of $f_v$ is a sum of the
  distinct $z_a$ with nonzero coefficients, so the new exceptional
  divisor occurs in $\operatorname{div}f_v$ with multiplicity one.
\item At the end the terms have no common zero.  Where their sum
  vanishes at least two terms are nonzero.  Scaling one coordinate of
  one leg preserves all centres, lifts to $Y_v$, preserves the
  exceptional divisors and their intersections, and changes the ratio of
  the term of that colour to the others.  Hence the strict transform of
  $\{f_v=0\}$ is smooth and transverse to every exceptional stratum.
\end{enumerate}
Thus $Y_v\to X_v$ is an isomorphism over $\{f_v\neq0\}$, and the reduced
total transform $B_v$ of $\{f_v=0\}$ is a simple normal crossing divisor
along each of whose components $f_v$ vanishes to order one.  On
$Y=\prod_vY_v$ add the pullbacks of the denominators $\{L_e=0\}$.  The
centres of the blow-ups do not depend on the weights, and for generic
$K_e$ none of them lies in $\{L_e=0\}$, so the pullback of $\{L_e=0\}$
contains no exceptional divisor.  On
each stratum of the numerator boundary the value of $L_e$ imposes one
linear condition on $K_e$, independent for distinct edges, so by
generic smoothness the total boundary $B=B_++B_-$ is simple normal
crossing for generic weights and each $\{L_e=0\}$ pulls back to a single
reduced component.  Every component of $B$ thus has
$\operatorname{ord}R=\pm1$.

Near a point of $B$ with local equations $z_1,\ldots,z_k$ write
$R=g\prod_jz_j^{\epsilon_j}$ with $g$ a unit and $\epsilon_j=\pm1$.  Then
\[
  d\log R=\frac{dg}{g}+\sum_j\epsilon_j\frac{dz_j}{z_j}
\]
is a section of $\Omega^1_Y(\log B)$ whose coefficient of $dz_j/z_j$ on
$\{z_j=0\}$ is $\epsilon_j\neq0$.  Hence it has no zero on $B$, which
proves part~2 of Proposition~\ref{prop:model-critical}.

\subsection{The degree as a logarithmic Chern number}\label{subsec:model-A-chern}

Let $\xi_i$ be the pullback of the hyperplane class of the leg $i$.  The
residue sequence $0\to\Omega^1_Y\to\Omega^1_Y(\log B)\to\bigoplus_D
\mathcal O_D\to0$ gives
$c(\Omega^1_Y(\log B))=c(\Omega^1_Y)\prod_D(1-[D])^{-1}$, the product
over the components $D$ of $B$.  The section $d\log R$ of this rank-$d$
bundle has, for generic weights, finitely many zeros, all simple and
all in $U$ (Subsections~\ref{subsec:model-A-critical}
and~\ref{subsec:model-A-resolution}).  Since $Y$ is proper, their number
is $\int_Yc_d(\Omega^1_Y(\log B))$; more generally this integral counts
the zeros with multiplicity whenever they are finite in number.  The
integral depends only on Chern classes.  Subsection~\ref{subsec:model-A-edges}
evaluates it as the state sum \eqref{eq:model-Nq}; in anticipation we
denote it by $N_q(G)$ in \eqref{eq:model-A-chern} and there, and the
identification is complete when $\mu'=\mu_q$ is shown.  Since $d$ is even, this equals $\int_Y
c_d(T_Y(-\log B))$, which is $\chi(U)=\chi_c(U)$; the last identity
follows from adjunction and inclusion--exclusion over the boundary
strata.  Separating the denominators, whose classes are
$[D_e]=\xi_i+\xi_j$, and using $Y=\prod_vY_v$,
\begin{equation}\label{eq:model-A-chern}
  N_q(G)=\int_Y\prod_vc\bigl(T_{Y_v}(-\log B_v)\bigr)
          \prod_{e=ij}\frac1{1+\xi_i+\xi_j}.
\end{equation}

\subsection{Separation of the edges}\label{subsec:model-A-edges}

\paragraph{Slicing the legs.}
Insert the identity
\[
  \frac1{1+x+y}=\sum_{a\ge0}\frac{x^a}{(1+x)^{a+1}}\frac{y^a}{(1+y)^{a+1}}
\]
into \eqref{eq:model-A-chern} for each edge, with $a=n-r_e$; terms with
$a>n$ vanish since $\xi_i^{q}=0$.  The integrand becomes a product of
vertex factors, so
\[
  N_q(G)=\sum_{r}\prod_v\int_{Y_v}c\bigl(T_{Y_v}(-\log B_v)\bigr)
     \prod_{i\in I_v}\frac{\xi_i^{\,n-r_i}}{(1+\xi_i)^{n-r_i+1}},
\]
where $r_i=r_{e(i)}$.  On the leg $i$, $\xi_i^{n-r_i}/(1+\xi_i)^{n-r_i}$
is a generic linear section of codimension $n-r_i$ together with the
adjunction correction, and the last factor $1/(1+\xi_i)$ adds one more
generic hyperplane to the boundary.  These sections are base point free
and can be chosen transverse to all boundary strata.  Normalizing
representatives by the value $1$ of the removed hyperplane, the vertex
factor is the Euler characteristic of
\begin{equation}\label{eq:model-A-Vr}
  V_r=\Bigl\{(s_i)\in\prod_{i\in I}H_i:\ \sum_{a=1}^q\phi(a)\prod_is_{ia}
          \neq0\Bigr\},
\end{equation}
with independent generic affine $r_i$-planes $H_i\subset\mathbb C^q$.
Define $\mu'(r)=(-1)^{\sum_ir_i}\chi_c(V_r)$.  The total sign
$\prod_v(-1)^{\sum_{i\in I_v}r_i}=(-1)^{2\sum_er_e}$ is $1$, so
$N_q(G)=\sum_r\prod_v\mu'_v(r)$.  It remains to show $\mu'=\mu_q$.

\paragraph{Strata of supports.}
Let $I\neq\varnothing$, $b_i=q-r_i\ge1$, let $S_i\subseteq\{1,\ldots,q\}$
be the set of nonzero coordinates of $s_i$, $p_i=|S_i|$,
$C=\bigcap_iS_i$ and $t=|C|$.  A stratum with $p_i<b_i$ for some $i$ is
empty, and one with $t=0$ lies in $\{f=0\}$.  Otherwise the stratum is
the set of points of the torus $\prod_i(\mathbb C^*)^{p_i}$ satisfying
$b_i$ generic affine equations on each factor, with
$\sum_{a\in C}\phi(a)\prod_is_{ia}=0$ removed.  Compactify each factor
to $\mathbb P^{p_i}$ with all coordinate hyperplanes, including the one
at infinity, as boundary.  Resolve the monomial map
\[
  (s_i)\longmapsto\Bigl[\prod_is_{ia}\Bigr]_{a\in C}\in\mathbb P^{t-1}
\]
by the colour blow-ups of Subsection~\ref{subsec:model-A-resolution}
(nothing is needed when $t=1$).  The logarithmic tangent bundle with
respect to all coordinate and exceptional divisors is trivial, since the
logarithmic differentials of the torus coordinates form a frame and each
blow-up changes the frame by an invertible integer matrix.  The
coefficients $\phi(a)\neq0$ can be absorbed by scaling coordinates,
which preserves the genericity of the affine equations, so the removed
hypersurface is the pullback of the fixed hyperplane
$\{\sum_{a\in C}y_a=0\}$.  This hyperplane is transverse to the coordinate
strata of $\mathbb P^{t-1}$, and the resolved monomial map is torus
equivariant, so its pullback is transverse to all boundary strata.
Translating by a general element of the torus amounts to rescaling the
coordinates, which keeps the affine equations generic; by transversality
under this transitive action on each stratum the pullback is also
transverse to the generic linear sections.  Let $H'_i$ be the
hyperplane class of $\mathbb P^{p_i}$ and $D$ the pullback of the
hyperplane class of $\mathbb P^{t-1}$.  By adjunction and
inclusion--exclusion the Euler characteristic of the stratum is
$\int(1+D)^{-1}\prod_i\bigl(H'_i/(1+H'_i)\bigr)^{b_i}$.  For
$0\le u_i\le p_i-b_i$ and $\ell=\sum_iu_i$,
\[
  \int D^\ell\prod_i(H'_i)^{p_i-u_i}=
  \begin{cases}\ell!/\prod_iu_i!,&\ell<t,\\ 0,&\ell\ge t.\end{cases}
\]
The second case holds because $D$ comes from $\mathbb P^{t-1}$.  In the
first case restrict to a generic $\prod_i\mathbb P^{u_i}$: to make all
common colours vanish one must kill each colour on some leg, and a leg
can kill at most $u_i$ colours there, so the map has no base points and
$D=\sum_iH'_i$.  Expanding the two series, the contribution of the
stratum to $\mu'$ is
\begin{equation}\label{eq:model-A-stratum}
  (-1)^{\sum_i(q-p_i)}
  \sum_{\substack{0\le u_i\le p_i-b_i\\ \ell=\sum u_i<t}}
     \frac{\ell!}{\prod_iu_i!}\prod_i\binom{p_i-u_i-1}{b_i-1};
\end{equation}
the sign is the product of $(-1)^{\sum_i(p_i-b_i)}$ from the expansion
and $(-1)^{\sum_ir_i}$ from the definition of $\mu'$.

\paragraph{Summation.}
Fix $u$ with $0\le u_i\le r_i$ and $\ell=\sum u_i$.  Binomial inversion
gives $\mathbf 1_{t>\ell}=\sum_{j=\ell+1}^{q}(-1)^{j-1-\ell}\binom{j-1}{\ell}
\binom tj$.  Choosing the $j$ common colours first ($\binom qj$ ways),
the sum over the remaining supports factorizes over the legs, and
\[
  \sum_{p=j}^{q}(-1)^{q-p}\binom{q-j}{p-j}\binom{p-u_i-1}{b_i-1}
  =\binom{j-1-u_i}{r_i-u_i},
\]
the coefficient of $z^{b_i-1}$ in $(1+z)^{j-1-u_i}z^{q-j}$.  Since
$j>\ell\ge u_i$ the upper entry is nonnegative, and the terms with
$p<b_i+u_i$ vanish automatically.  Multiplying by $x^r$, summing over
$r$ and using the multinomial theorem,
\[
  \begin{aligned}
  \sum_r\mu'(r)x^r
  &=\sum_{j=1}^{q}\binom qj(-1)^{j-1}
    \Bigl[\prod_{i\in I}(1+x_i)\Bigl(1-\sum_{i\in I}\frac{x_i}{1+x_i}
    \Bigr)\Bigr]^{j-1}\\
  &=\sum_{j=1}^{q}\binom qj(-1)^{j-1}(1-F_I)^{j-1}
  =\sum_{l=0}^{q-1}F_I^{\,l}.
  \end{aligned}
\]
In the first step one chooses $u_i$ factors $-x_i/(1+x_i)$, the
remaining factor on the leg $i$ being
$\sum_{r_i}\binom{j-1-u_i}{r_i-u_i}x_i^{r_i}=x_i^{u_i}(1+x_i)^{j-1-u_i}$.
The second step is $\prod_i(1+x_i)-\sum_ix_i\prod_{k\neq i}(1+x_k)
=\sum_A(1-|A|)x^A=1-F_I$.  Hence $\mu'=\mu_q$, which proves
\eqref{eq:model-Nq}.

\paragraph{Special cases.}
For one leg $F_I=0$, so only $r=0$ contributes.  For two legs
$\sum_lF_I^l=\sum_{a=0}^{q-1}(x_1x_2)^a$.  Since $F_I|_{x_i=0}=
F_{I\setminus\{i\}}$, a leg with label $0$ may be deleted.  This gives
Proposition~\ref{prop:model-degree}(2): a tree has $N_q=1$, a connected
unicyclic graph has $N_q=q$.  The latter agrees with pairing the left
and right eigenlines of the transfer matrix around the cycle with the
same eigenvalue; pairing distinct eigenvalues gives a zero denominator
and lies outside $U$.  For $q=2$, $1+F_I$ has coefficient $|A|-1$ at
$x^A$, which gives part~(1), and~\cite[Thm.~1.1]{Degree} states the same
count in Ising coordinates; the passage between the two coordinate
systems is a diagonal change of the legs, which preserves admissibility
and simplicity.  Multiplicativity is clear from \eqref{eq:model-Nq}.
For $K_4$ the state sum gives the numbers of Example~\ref{ex:model-k4}.

\subsection{Hodge numbers}\label{subsec:model-A-hodge}

We prove Proposition~\ref{prop:model-hodge}.  Let $B_+'\subset Y$ be the
reduced inverse image of the numerators and use the Grothendieck ring
of vector bundles on smooth projective varieties, with
$\Lambda_{-t}\mathcal F=\sum_k(-t)^k[\wedge^k\mathcal F]$.  Let
$a_i=[\mathcal O(-1)_i]$ be the pullback from the leg $i$ and
\[
  C(a)=\frac{(1-t)a}{1-ta},\qquad Q(a)=\frac{1-a}{1-ta}=1-C(a).
\]

\paragraph{Concentration, purity and the global formula.}
The $\chi$-part of $H^*(U^{(l)})$ is the cohomology of the rank-one
local system with horizontal section $R^{-\alpha}$, $0<\alpha<1$.  All
orders of $R$ along $B$ are $\pm1$, so the monodromy about every
boundary component is nontrivial, and concentration in degree $d$ with
$H_c\simeq H$ follows as in Subsection~\ref{subsec:model-A-family}.
Hence the weights are $\le d$ and $\ge d$, and the structure is pure.
The canonical extension with residues in $[0,1)$ is the line bundle
$\mathcal O_Y(-B_-)$: along a denominator the residue $-\alpha$ is moved
to $1-\alpha$ by multiplying the generator by a local equation.  All
residues then lie in $(0,1)$, and by~\cite[Thm.~13.5(a)]{EV}
and~\cite[Lemma~8.1]{Budur},
$\operatorname{Gr}^p_FH^d=H^{d-p}(Y,\Omega^p_Y(\log B)(-B_-))$, the other
groups being zero.  Adding a denominator $D_e$ to the logarithmic
boundary multiplies $\Lambda_{-t}$ by $(1-t)/(1-ta_ia_j)$, and the
extension contributes $a_ia_j$.  Since $(-1)^d=1$,
\begin{equation}\label{eq:model-A-hodge-global}
  \mathcal H_{G,q}(t)=\chi_Y\Bigl(\Lambda_{-t}\Omega^1_Y(\log B'_+)
     \prod_{e=ij}C(a_ia_j)\Bigr).
\end{equation}

\paragraph{Edges.}
From $(1-a_i)^q=0$ and
$(1-ta)(1-ta')-t(1-a)(1-a')=(1-t)(1-taa')$,
\begin{equation}\label{eq:model-A-hodge-edge}
  C(a_ia_j)=C(a_i)C(a_j)\sum_{k=0}^{n}t^kQ(a_i)^kQ(a_j)^k .
\end{equation}
Multiplication by $Q(a_i)$ is restriction to a generic hyperplane
section: its structure sheaf has class $1-a_i$, and the conormal bundle
contributes $1-ta_i$.  Multiplication by $C(a_i)$ adds a generic
hyperplane as a denominator with its extension twist.  The sections are
transverse to all boundary strata.  Taking $k=n-r_i$ on every leg, the
vertex factor is the $\chi$-part of the cover $y^l=f$ of $V_r$ in
\eqref{eq:model-A-Vr}; as $V_r$ is smooth affine and all boundary
monodromies are nontrivial, this part is concentrated in degree
$R_r=\sum_ir_i$ and pure.  Let $\mu_q(r;t)$ temporarily denote its Hodge
polynomial; its signed contribution is $(-1)^{R_r}\mu_q(r;t)$, and the
signs cancel over all vertices as before.  It remains to compute this
local polynomial.

\paragraph{Local strata.}
Let $V^{\mathrm{pr}}_r$ be the product of generic projective
$r_i$-sections with only $\{f=0\}$ removed, and $M(r)=E(V^{\mathrm{pr}}_r;
t,1)$, the Hodge polynomial with signs given by cohomological degree.
Writing $C=1-Q$ on every leg,
\begin{equation}\label{eq:model-A-hodge-M}
  (-1)^{R_r}\mu_q(r;t)=\sum_{J\subseteq I}(-1)^{|J|}M(r-\mathbf1_J),
\end{equation}
with $M=0$ when a coordinate is negative.  Stratify by supports as in
Subsection~\ref{subsec:model-A-edges}, now in $\mathbb P^{n}$: with
$p_i=|S_i|$, $t_C=|\bigcap_iS_i|\ge1$, $D=\sum_i(p_i-1)$ and
$k_i=n-r_i$, the stratum lies in the torus of
$P=\prod_i\mathbb P^{p_i-1}$, cut by $k_i$ generic hyperplanes on each
factor, with the common-colour sum removed.  For smooth $Z$ one has
$E(Z;t,1)=t^{\dim Z}E_c(Z;t^{-1},1)$, and $E_c$ is additive; the shift
$R_r-\dim$ equals $\sum_i(q-p_i)$ on every stratum and is the same for
all terms of \eqref{eq:model-A-hodge-M}.  Resolving the monomial map
$\pi\colon\widetilde P\to P$ as before, with $c$ the pullback of
$\mathcal O_{\mathbb P^{t_C-1}}(-1)$, one obtains
\begin{equation}\label{eq:model-A-hodge-local}
  (-1)^{R_r}\mu_q(r;t)=\sum_{S:\,t_C\ge1}t^{\sum_i(q-p_i)}(1-t)^{D}
  \chi_{\widetilde P}\Bigl(\frac{1-t}{1-tc}\prod_iQ(a_i)^{k_i}C(a_i)\Bigr);
\end{equation}
the factor $(1-t)^D$ is $\Lambda_{-t}$ of the trivial logarithmic
cotangent bundle, and terms with $k_i\ge p_i$ vanish because
$Q(a_i)^{p_i}=0$.

\paragraph{Push-forward.}
Let $A=\prod_ia_i$.  Then $(1-c)^{t_C}=0$ and
\begin{equation}\label{eq:model-A-push}
  \pi_*c^u=A^u\qquad(0\le u<t_C)
\end{equation}
in $K$-theory.  For $t_C=1$ only $u=0$ occurs.  Otherwise each blow-up
has a centre of codimension $t_C$, the new exceptional divisor $E$
occurs once in every remaining monomial, and the new $c$ is the
pullback of the old one twisted by $\mathcal O(E)$.  For one blow-up
$\rho$, $R\rho_*\mathcal O(uE)=\mathcal O$ when $0\le u<t_C$: for $u=0$
this is the cohomology of the total space of $\mathcal O_{\mathbb
P^{t_C-1}}(-1)$, and for $1\le u<t_C$ the successive quotients are
$\mathcal O(-u)$ on the fibres of $E$, which have no cohomology.  The
projection formula gives \eqref{eq:model-A-push}.

\paragraph{Closed form.}
With $y=t/(1-t)$, expand $(1-t)/(1-tc)=\sum_{u=0}^{t_C-1}(-y)^u(1-c)^u$
and push forward:
\[
  \sum_{u=0}^{t_C-1}(-y)^u(1-A)^u
  =\sum_{j=1}^{t_C}(-1)^{j-1}\binom{t_C}{j}
       \Bigl(\frac{1-tA}{1-t}\Bigr)^{j-1}.
\]
As before choose the $j$ common colours first and expand
$(1-tA)^{j-1}=\sum_u\binom{j-1}u(-t)^uA^u$.  Multiplying
\eqref{eq:model-A-hodge-local} by $\prod_i(-z_i)^{r_i}$ and summing over
$r$, each leg contributes
\[
  T_{ju}(z)=\sum_{p=j}^{q}\binom{q-j}{p-j}t^{q-p}(1-t)^{p-1}
     \sum_{r=0}^{n}(-z)^r\chi_{\mathbb P^{p-1}}\bigl(a^uC(a)Q(a)^{n-r}\bigr).
\]
With $h=1-a$ one has $\chi_{\mathbb P^{p-1}}(g(h))=[h^{p-1}]\bigl(g(h)/
(1-h)\bigr)$.  Summing over $p$ gives $(1-t)^{j-1}(1-t+th)^{q-j}$, so
\[
  [z^r]\,T_{ju}(-z)=(1-t)^j[h^r]\,(1-h)^u(1-t+th)^{r-j}
   =[w^r]\,(1-w)^u(1-tw)^{j-1-u},
\]
by the substitution $w=h/(1-t+th)$, for which $h=(1-t)w/(1-tw)$ and
$dh/h=(dw/w)/(1-tw)$.  The last polynomial has degree at most $j-1\le n$,
so $T_{ju}(z)=(1+z)^u(1+tz)^{j-1-u}$.  Summing over $u$,
\[
  \sum_{0\le r_i\le n}\mu_q(r;t)z^r
  =\sum_{j=1}^{q}(-1)^{j-1}\binom qj
   \Bigl(\frac{\prod_i(1+tz_i)-t\prod_i(1+z_i)}{1-t}\Bigr)^{j-1}
  =\sum_{k=0}^{n}F_I(z;t)^k,
\]
since the coefficient of $z^A$ in the bracket is $(t^{|A|}-t)/(1-t)$.
The divisions by $1-t$ are identities of rational functions, and the
result is a polynomial identity, which may be specialized to $t=1$.
This proves \eqref{eq:model-hodge}.

\paragraph{Symmetry and width.}
A term of the local polynomial is an ordered sequence of subsets
$A_1,\ldots,A_h$ of the legs, each of size at least two, in which the
leg $i$ occurs $r_i$ times, weighted by $\prod_k(t+\cdots+t^{|A_k|-1})$.
Each factor is symmetric and unimodal about the centre of its range, and
so is their product; with the factor $t^{\sum_e(n-r_e)}$ every term of
\eqref{eq:model-hodge} is symmetric and unimodal about $B_0$.  This gives
$\mathcal H(t)=t^d\mathcal H(t^{-1})$.  A choice of sequences of lengths
$h_v$ contributes in degrees from $B_0-P$ to $B_0+P$ with
\[
  P=\sum_er_e-\sum_vh_v\le\sum_{k=1}^{n}\bigl(|S_k|-|V(S_k)|\bigr),
  \qquad S_k=\{e:r_e\ge k\},
\]
since $h_v\ge\max_{e\ni v}r_e$; here $V(S_k)$ is the set of endpoints of
$S_k$.  Every active vertex of $S_1$ has at least two chosen legs, so all
$S_k$ lie in the $2$-core.  Work componentwise.  On a tree only the empty
sequence occurs.  On a unicyclic component the $2$-core is a cycle, each
label $0,\ldots,n$ on the cycle gives one sequence, and each contributes
$1$ at the centre.  If $\nu(C)\ge2$, the $2$-core $K$ is connected with
$|E(K)|-|V(K)|=\nu(C)-1>0$.  For $S\subseteq E(K)$ missing $a$ vertices,
minimal degree two forces at least $a$ missing edges, with equality only
if every missing edge has both ends among the missing vertices, all of
degree two; by connectedness and $\nu(C)\ge2$ this forces $a=0$ and
$S=E(K)$.  The maximum is attained exactly by the labelling $n$ on $K$
and $0$ elsewhere, with the unique sequence at each core vertex
repeating all its core legs $n$ times; its extreme coefficients are
$1$.  Multiplying over components gives \eqref{eq:model-width}.

\subsection{The integral representation}\label{subsec:model-A-integral}

We prove Proposition~\ref{prop:model-integral}.  In the coordinates
$s_i=W_ev_e$, $s_j=w_e$ one has $L_e=w_e^{\mathsf T}v_e$.  The
substitutions $v\mapsto gv$, $w\mapsto g^{-\mathsf T}w$ preserve
$w^{\mathsf T}v$, and in each affine chart the two Jacobian factors of a
projective change of coordinates cancel against the denominator of
$\Omega$; hence $\Omega$ is a well-defined nowhere vanishing holomorphic
top form on $X^\circ$.  On $\Gamma_e=\{[w_e]=[\overline{v_e}]\}$ one has
$L_e=|v_e|^2>0$ for unit representatives, and $\Omega|_{\Gamma_e}$ is
the unitarily invariant probability measure on $\mathbb P^n$.

Expand $f_v^m$ over states $\sigma_{v,k}$ for $k=1,\ldots,m$.  Each leg
then carries a product of $m$ coordinates.  For the edge $e=vw$ the
integral over $\Gamma_e$ is
\[
  \sum_{c,c'}\prod_kW_e(\sigma_{v,k},c_k)\,
  \mathbb E\Bigl[\prod_k\frac{v_{c_k}\overline{v}_{c'_k}}{|v|^2}\Bigr]
  \prod_k\mathbf 1[c'_k=\sigma_{w,k}],
\]
with $v$ uniform on the unit sphere.  The one-edge identity
\cite[Prop.~6]{Harrow}, \cite[Eqs.~(5.49)--(5.50)]{Wood} says that
$\mathbb E[(vv^*)^{\otimes m}]$ is the symmetric projector
$(m!)^{-1}\sum_{\pi\in S_m}P_\pi$ divided by its rank $\Pi(m)$.  Hence the
edge contributes $\Pi(m)^{-1}(m!)^{-1}\sum_{\pi_e}\prod_k
W_e(\sigma_{v,k},\sigma_{w,\pi_e(k)})$, up to relabelling $\pi_e$ by its
inverse, which does not change the uniform average.  Multiplying over
edges and summing over $\sigma$ gives
$\Pi(m)^{-b}(m!)^{-b}\sum_\pi Z_{G,\pi}$, which is
\eqref{eq:model-integral}.  This is the computation
of~\cite[Prop.~90]{HuangThesis} and~\cite[Thm.~42]{HV} for the factor
graph of a pair model, with $W_e$ absorbed into one endpoint; it uses
no positivity and holds as an identity of polynomials in the weights.
The zeros of $R$ on $\Gamma$ cause no difficulty because the integrand
is a polynomial times a positive function.  The generating function
identity is obtained term by term.

\subsection{The exponent family}\label{subsec:model-A-family}

\paragraph{Nonintegral exponents.}
Let $z\notin\mathbb Z$ and $j\colon U\to Y$.  Every boundary component
has $\operatorname{ord}R=\pm1$, so $\mathbb L_z$ has monodromy
$e^{\mp2\pi iz}\neq1$ around it, and on punctured polydiscs the local
cohomology vanishes; hence $j_!\mathbb L_z\to Rj_*\mathbb L_z$ is an
isomorphism and $H^*_c(U,\mathbb L_z)\simeq H^*(U,\mathbb L_z)$.  The
divisor $X\setminus U$ has multidegree $(2,\ldots,2)$, since each leg
occurs in one $f_v$ and one $L_e$; it is ample and $U$ is affine.
By the Andreotti--Frankel theorem~\cite{AF} in the CW form of
Milnor~\cite[Thm.~7.2]{Milnor}, $U$ has the homotopy type of a CW
complex of dimension at most $d$.  Thus cohomology with any local
system vanishes above $d$.  Duality and the compact-support comparison
above give vanishing below $d$ for $\mathbb L_z$, and the
Euler characteristic of a rank-one local system is $\chi(U)=N_q(G)$.
The logarithmic complex $(\wedge^\bullet\mathcal E\otimes\mathcal L,
d+z\eta\wedge)$ computes $Rj_*\mathbb L_z$: in the interior this is the
Poincar\'e lemma, and near the boundary one removes unit factors and
observes that in one logarithmic direction $z_i\partial_{z_i}\pm z-k$ is
invertible on convergent power series for every integer $k$, so the
quotients obtained by changing the pole order are contractible.  By
the comparison of analytic and algebraic coherent
cohomology~\cite[Sec.~12, Thm.~1]{GAGA} on the projective $Y$, applied termwise, this gives
Proposition~\ref{prop:model-lattice}(2).

\paragraph{The Mellin correspondence.}
On $\widetilde U=\{(s,u):s\in U,\ u\neq0,\ 1-uR\neq0\}$ put
$\zeta=uR$.  Then $\widetilde U\simeq U\times(\mathbb C^*\setminus\{1\})$
and $u^{-z}=R^z\zeta^{-z}$, so the twisted connection on $\widetilde U$ is
the exterior product of the connection of $\mathbb L_z$ (up to the sign
convention for $R^{\pm z}$) with $d-z\,d\log\zeta$.  On
$\mathbb C^*\setminus\{1\}$ the latter has cohomology only in degree
one, of dimension one, generated by $d\zeta/(\zeta(1-\zeta))$, whose
integral over a small circle around $1$ is nonzero.  The K\"unneth formula
gives \eqref{eq:model-mellin}; since $du/u=d\zeta/\zeta-d\log R$ and
$d\log R\wedge\Omega=0$, the class $[\Omega\wedge du/u/(1-uR)]$ is
$[\Omega]\otimes[d\zeta/(\zeta(1-\zeta))]$.  Applying $\theta$ to the
kernel changes it by a twisted exact form in the $u$-direction plus $z$
times itself.  The isomorphism from exponent $z+1$ to $z$ is
multiplication by $u^{-1}=R/\zeta$; the factor $\zeta^{-1}$ preserves
the generator on the second factor, so on $U$ it is multiplication by
$R$, in agreement with $D_z(R\alpha)=RD_{z+1}\alpha$.  These
identifications are compatible with parallel transport in the weights
on any open set over which the family is locally trivial.

\paragraph{The lattice.}
At $z=\tfrac12$ all residues of $(\wedge^\bullet\mathcal E\otimes
\mathcal L,d+\tfrac12\eta)$ equal $\tfrac12$, and the local system is
the $\chi$-part of the double cover $y^2=R$.  By the concentration
proved in the first paragraph, \cite[Thm.~13.5(a)]{EV} and
\cite[Lemma~8.1]{Budur},
\begin{equation}\label{eq:model-A-termwise}
  H^k(Y,\wedge^p\mathcal E\otimes\mathcal L)=0\quad(k+p\neq d),\qquad
  \dim H^{d-p}(Y,\wedge^p\mathcal E\otimes\mathcal L)=h_p .
\end{equation}
This vanishing concerns the individual terms of \eqref{eq:model-complex}.
Computing $R\mathrm{pr}_*$ by a relative \v{C}ech complex for an affine
cover of $Y$, the terms are locally free and commute with restriction
to points, and $R^k\mathrm{pr}_*\mathcal K^p=H^k(Y,\wedge^p\mathcal E
\otimes\mathcal L)\otimes\mathcal O(p)$.  The spectral sequence of the
filtration by form degree is therefore concentrated on one antidiagonal,
which gives $R^k\mathrm{pr}_*\mathcal K^\bullet=0$ for $k\neq d$ and
$\operatorname{gr}^p_F\mathcal V=H^{d-p}(Y,\wedge^p\mathcal E\otimes
\mathcal L)\otimes\mathcal O(p)$.  The extensions split because
$H^1(\mathbb P^1,\mathcal O(p'-p))=0$ for $p'>p$, and any change of
splitting preserves the higher-degree summands.  This is
Proposition~\ref{prop:model-lattice}(1); the statement about rational
$0<z<1$ in part~(2) is the same argument at that exponent.

\paragraph{The fibres at $0$, $1$ and $\infty$.}
At $z=0$ the differential is $d$.  In a direction normal to $B_-$ the
local differential on $\mathcal L=\mathcal O(-B_-)$ is
$z_i\partial_{z_i}+1$, which is contractible; along $B_+$ the complex is
the ordinary logarithmic complex.  Hence the complex computes the
extension by zero along $B_-$ followed by the ordinary direct image
along $B_+$, that is $H^d(Y\setminus B_+,B_-\setminus B_+;\mathbb C)$.
Multiplication by $R$ exchanges the roles of numerators and
denominators and gives the statement at $z=1$.  At $z=\infty$ the
complex is the Koszul complex of $\eta$, which has no zeros on $B$
(Subsection~\ref{subsec:model-A-resolution}) and simple zeros at the
roots.  It is therefore exact except in degree $d$, where its cokernel
is $\bigoplus_p(\wedge^d\mathcal E\otimes\mathcal L)_p=\bigoplus_p
\omega_{Y,p}$, a skyscraper sheaf.  The same holds after twisting by
$\mathcal O(kB)$, and the inclusions induce isomorphisms of the degree-$d$
groups.  Dividing by $\Omega(p)$ gives $\mathcal U_\infty\simeq\mathbb
C^{\mathcal P}$, and $R^j\Omega$ maps to $(c_p^j)_p$.  The Bethe values
are distinct, so the Vandermonde matrix $(c_p^j)_{p,\,0\le j<N}$ is
invertible.  This proves Proposition~\ref{prop:model-lattice}(3)--(4).

\subsection{Duality and beliefs}\label{subsec:model-A-duality}

\paragraph{The pairing at finite exponent.}
The exterior product maps the complexes at $1-z$ and $z$ to
$(\wedge^\bullet\mathcal E\otimes\mathcal L^2,d+\eta\wedge)$.  Since
$\wedge^d\mathcal E\otimes\mathcal L^2=\omega_Y(B_+-B_-)$, multiplication
by $R$ maps the top term into $\omega_Y$; on the whole complex it removes
all logarithmic poles and satisfies $R(d+\eta)\alpha=d(R\alpha)$.  Hence
\eqref{eq:model-pairing}, computed with Dolbeault representatives and
integrated in total degree $2d$, is defined.  The same reasoning in the
directions of the weights, applied to the absolute logarithmic complex
$d+z\,d\log R$ on the family, gives the Leibniz rule of
Proposition~\ref{prop:model-duality}(1).  Here $\nabla^z$ is obtained,
on an open set of weights over which $B$ is a relative simple normal
crossing divisor, by keeping one base one-form; concretely, choose local
logarithmic lifts $D_k$ of a weight vector field tangent to all
components of $B$, let them act by $\mathcal L_{D_k}+z\,D_k\log R$, and
correct on overlaps of \v{C}ech degree $l$ by $(-1)^l\iota_{D_k-D_j}$.  Triple
overlaps need no further terms since the differences add up to zero.

\paragraph{The pairing at infinity.}
Near $z=\infty$ the coordinate for the first factor is
$\epsilon'=1/(1-z)=\epsilon/(\epsilon-1)$.  If the two factors are
written in their charts at infinity with form degrees $p'$ and
$p=d-p'$, the factor that converts their product back to the finite
chart is $(\epsilon')^{B_0-p'}\epsilon^{B_0-p}=(\epsilon-1)^{p'-B_0}$,
which is regular at $\epsilon=0$ with value $(-1)^{p'-B_0}$.  The
direct images are locally free in the weights and the exponent, so the
pairing extends.  At $\epsilon=0$ it pairs the Koszul complexes of
$-\eta$ and $\eta$; the two are isomorphic via $(-1)^i$ in degree $i$,
and the top degree is unchanged since $d$ is even.  We compute this
pairing locally.  Near a simple zero $p$ take a frame $e_k$ of
$\mathcal E$ with $\eta=\sum_kz_ke_k$ and holomorphic coordinates $z_k$,
and cut-off functions $\chi_k$ equal to $1$ near $0$ and to $0$ near the
boundary of a small disc.  A Dolbeault representative of the top
generator of the Koszul complex is $\prod_k(\chi_ke_k+\bar\partial
\chi_k/z_k)$ times a local frame of $\mathcal L$; it is closed for the
total differential and supported in the polydisc.  Choosing a slightly
larger cut-off for the second factor, only form degree zero of the first
representative survives.  Integrating by the Cauchy formula in each
variable, the pairing is, up to a sign and normalization common to all
roots, the product of the top coefficients divided by $\det(\partial
\eta_k/\partial x_l)$, where $x_l$ are the original coordinates and
$e_k=dx_k$.  Disjoint coordinate balls give no cross terms.  Insert
$\Omega f$, $\Omega g$ and the factor $R$.  In coordinates in which each
edge has dual bases with both messages at a root equal to
$(0,\ldots,0,1)$, the coefficient of $\Omega$ is the same constant at
all roots, and $\operatorname{Hess}\log R=\mathcal J(J_p-I)$, where
$\mathcal J$ exchanges the $b$ pairs of blocks of size $n$; hence
$\det\operatorname{Hess}\log R=(-1)^{B_0}\Delta_p$.  This gives the
Bethe pairing \eqref{eq:model-bethe-pairing} up to a nonzero constant.
It is nondegenerate because $\Delta_p\neq0$ at simple roots.  Classes
whose form degrees add up to more than $d$ have product zero, so
$F^i\perp F^{d+1-i}$; since $h_i=h_{d-i}$, the dimensions agree and
$(F^i)^\perp=F^{d+1-i}$.

\paragraph{Shifts and perfectness.}
Both sides of \eqref{eq:model-pairing-shift} equal
$\operatorname{Tr}_Y(R\,x\wedge Ry)$: at a general exponent one may
compute in lattices with one more order of vanishing along the
denominators for both inputs, which does not change the cohomology by
the normal-contraction argument of Subsection~\ref{subsec:model-A-readings},
and it does not matter on which factor the multiplication by $R$ is
placed.  Hence \eqref{eq:model-pairing-shift} is a rational identity
and holds wherever both sides are defined.  For perfectness, the
pairing is a global homomorphism $\iota^*\mathcal U\otimes\mathcal U\to
\mathcal O$ that is perfect at $z=\infty$ by the computation above.  By
Proposition~\ref{prop:model-lattice}(1) and $h_p=h_{d-p}$ the bundle
$\mathcal U$ has degree $\sum_ph_p(p-B_0)=0$, and so does
$\iota^*\mathcal U$.  The determinant of the pairing is therefore a
section of a degree-zero line bundle on $\mathbb P^1$ that is nonzero at
$\infty$, hence nowhere zero, and the pairing is perfect at every point.

\paragraph{Multiplication by beliefs.}
Let $\vartheta$ be a weight entry and enlarge the parameter space if
necessary so that $\vartheta$ varies freely.  The centres of
Subsection~\ref{subsec:model-A-resolution} do not depend on the weights,
and on a small base the boundary is relatively simple normal crossing.
On an affine cover choose lifts $D_k$ of $\partial_\vartheta$ tangent
to all components, that is, differentiating each local equation into a
multiple of itself.  Then
\[
  g_k=D_kR/R\ \text{is regular},\qquad
  A_{kl}=D_l-D_k\in\mathcal E^\vee,\qquad g_l-g_k=\eta(A_{kl})
\]
on each fibre, and $g_k(p)=\partial_\vartheta\log c_p=\beta_\vartheta(p)$
at every root by Proposition~\ref{prop:model-critical}(5).  On the
\v{C}ech--Koszul complex with total differential $\check\delta+(-1)^k\eta
\wedge$ in \v{C}ech degree $k$, put
\[
  (M_0\alpha)_{k_0\cdots k_m}=g_{k_0}\alpha_{k_0\cdots k_m},\qquad
  (M_1\alpha)_{k_0\cdots k_{m+1}}=(-1)^m\iota_{A_{k_0k_1}}
      \alpha_{k_1\cdots k_{m+1}} .
\]
Then $M_0+M_1$ is a chain map of degree zero: the term $g_{k_1}-g_{k_0}$
of $[\check\delta,M_0]$ cancels $-\eta(A_{k_0k_1})$ from the
anticommutator of exterior product and contraction, and
$[\check\delta,M_1]=0$ because $A_{kl}+A_{lm}=A_{km}$.  Restricted to the
roots in top degree only $M_0$ contributes, so the induced map is
multiplication by $\beta_\vartheta$.  Since $M_1$ lowers the form
degree by one, $\beta_\vartheta F^i\subseteq F^{i-1}$.  In the chart at
infinity, $\epsilon\nabla^{1/\epsilon}_{\partial_\vartheta}$ multiplies
the Lie derivative by $\epsilon$ and keeps multiplication by functions
and contractions with coefficient one; at $\epsilon=0$ it is exactly
$M_0+M_1$.  This proves Proposition~\ref{prop:model-duality}(3).

\subsection{The denominator class}\label{subsec:model-A-denominator}

\paragraph{One edge.}
Let $X_e=\mathbb P^n_i\times\mathbb P^n_j$, $K_e=W_e^{-1}$ and
$D_e=\{L_e=0\}$.  The divisor $D_e$ is smooth and, via the first
projection, a $\mathbb P^{n-1}$-bundle.  The sequence
\[
  0\to\Omega^n_{X_e}(\log D_e)(-D_e)\to\Omega^n_{X_e}\to\Omega^n_{D_e}\to0
\]
is exact, as one sees from local generators near $z=0$.  The odd
cohomology of the projective bundle $D_e$ vanishes, so
$H^{n-1}(D_e,\Omega^n_{D_e})=0$.  On the first factor let $\mathcal K$ be
the kernel of $\mathcal O^q\to\mathcal O_i(1)$, $s_j\mapsto
s_j^{\mathsf T}K_es_i$.  On $D_e$ one has $\mathcal O_j(-1)\subset
\mathcal K$, and the quotient of rank $n-1$ has total Chern class
$(1+\xi_i)^{-1}(1-\xi_j)^{-1}$; its vanishing $n$-th Chern class is
$(-1)^n\gamma_e$.  Hence $\gamma_e|_{D_e}=0$, and $\gamma_e$ lifts to a
unique $\alpha_e\in H^n(X_e,\Omega^n_{X_e}(\log D_e)(-D_e))$.

The product of two such classes lies in $\omega_{X_e}(-D_e)$.  For a
$q\times q$ matrix $\mathsf B$,
\begin{equation}\label{eq:model-A-edge-trace}
  \operatorname{Tr}_{X_e}\Bigl(\frac{s_j^{\mathsf T}\mathsf Bs_i}{L_e}\,
     \alpha_e\wedge\alpha_e\Bigr)=(-1)^n\operatorname{tr}(W_e\mathsf B).
\end{equation}
Indeed, put $x=K_es_i$, $y=s_j$; the denominator becomes $y^{\mathsf
T}x$ and the numerator matrix $\mathsf BK_e^{-1}$.  The substitutions
$x\mapsto gx$, $y\mapsto g^{-\mathsf T}y$ preserve the denominator and,
by uniqueness of the lift, the class; so the left side is a
conjugation-invariant linear function of $\mathsf BK_e^{-1}$, hence a
multiple of the trace.  For $\mathsf B=K_e$ it is
$\int_{X_e}\gamma_e^2=(-1)^n(n+1)$, which fixes the constant.

\paragraph{All edges.}
Let $\alpha_X=\bigwedge_e\alpha_e\in H^{B_0}(X,\Omega^{B_0}_X(\log D)
(-D))$ with $D=\sum_eD_e$.  Each centre of the resolution lies over the
vertices and is not contained in any generic denominator, so
$\pi^*D=B_-$, and pulling back gives a class $\alpha$ in
$\operatorname{gr}^{B_0}_F\mathcal U_\infty=H^{B_0}(Y,\wedge^{B_0}
\mathcal E\otimes\mathcal L)$.  The coefficient sheaf of
$\alpha_X\wedge\alpha_X$ is $\omega_X(-D)$; since $\prod_vf_v$ is linear
in every leg, multiplication by $R$ maps it into $\omega_X$, and on $Y$
this agrees with the Serre pairing used in \eqref{eq:model-pairing}.
The resolution has degree one, so integrals may be computed on $X$.
Expanding the numerator over configurations $\sigma$, the factor of
the edge $e=vw$ is $s_{i,\sigma_v}s_{j,\sigma_w}$, and
\eqref{eq:model-A-edge-trace} returns $(-1)^nW_e(\sigma_v,\sigma_w)$.
Each $\alpha_e$ has total degree $2n$, so no reordering signs occur, and
\[
  \operatorname{Tr}_Y(R\,\alpha\wedge\alpha)=\sum_\sigma\prod_v\phi_v(\sigma_v)
  \prod_{e=vw}(-1)^nW_e(\sigma_v,\sigma_w)=(-1)^{B_0}Z_G .
\]
Isolated vertices contribute the sums of their weights.

\paragraph{Beliefs kill $\alpha$.}
On the graded pieces, multiplication by $\beta_\vartheta$ is, up to
sign, cup product with the \v{C}ech class $(A_{kl})$ of
Subsection~\ref{subsec:model-A-duality} followed by contraction, since
$M_0$ preserves the form degree.  On $(X,D)$ the weight derivative lifts
globally to a vector field $D_X$, obtained by keeping $x_e=K_es_i$ and
$y_e=s_j$ fixed.  Put $U_k=d\pi(D_k)-\pi^*D_X\in\pi^*T_X(-\log D)$; the
base directions cancel, and the derivatives of the equations of $D_e$
are multiples of their pullbacks.  Then $d\pi(A_{kl})=U_l-U_k$ is a
coboundary in this bundle, and contraction with the pullback of
$\alpha_X$ factors through $d\pi$.  Hence the cup product with $\alpha$
vanishes in cohomology, which proves
Proposition~\ref{prop:model-denominator}(1).

\paragraph{The class at $z=0$ and global sections.}
In the coordinates $x_e=K_es_i$, $y_e=s_j$ the pair $(X,D)$ does not
depend on the weights.  For each edge the groups $H^k(\Omega^p)$ of
$X_e$ and of $D_e$ are concentrated in $k=p$, and restriction is
surjective, the two hyperplane classes restricting to the base and the
relative hyperplane class of the projective bundle.  Counting bases
$\xi_i^a\xi_j^{p-a}$, the dimensions differ by $1$ for $n\le p\le2n$
and by $0$ otherwise.  Hence the relative groups are diagonal, and in
the product over all edges the lowest form degree is $B_0$.  The
spectral sequence of the complex $(\Omega^\bullet_X(\log D)(-D),d)$ has
no nonzero differentials, and total degree $2B_0$ receives only the
$(B_0,B_0)$ part, which is spanned by $\alpha_X$.  Since $\pi^*D=B_-$,
pullback is a map to the complex at $z=0$, logarithmic poles along $B_+$
being allowed; let $e_0\in F^{B_0}\mathcal U_0$ be the image.  Its image
in the middle graded piece is $\alpha$.  Pullback from a constant pair is
also a map of absolute logarithmic complexes, compatible with the
connecting homomorphism that defines the Gauss--Manin connection, so
$e_0$ is horizontal.  This is
Proposition~\ref{prop:model-denominator}(2).

By Proposition~\ref{prop:model-lattice}(1), $F^{B_0+1}\mathcal U\simeq
\bigoplus_{p>B_0}\mathcal O(p-B_0)^{h_p}$ has summands of degree at
least one, so $H^1(\mathbb P^1,F^{B_0+1}\mathcal U(-2))=0$.  Lift the
constant section $\alpha$ of $\operatorname{gr}^{B_0}_F\mathcal U$ to a
section of $F^{B_0}\mathcal U$; its values at $0$ and $\infty$ differ
from $e_0$ and from the prescribed lift by elements of
$F^{B_0+1}\mathcal U$, and the vanishing allows us to correct both at
once.  The same vanishing and base change give such sections locally
in the weights.  Uniqueness is not claimed.  Finally both $e(1-z)$ and
$e(z)$ have form degree at least $B_0$, so only the middle graded pieces
contribute to $\mathcal B_z(e(1-z),e(z))$, which therefore equals
$\operatorname{Tr}_Y(R\,\alpha\wedge\alpha)=(-1)^{B_0}Z_G$.  This proves
Proposition~\ref{prop:model-denominator}(3).

\paragraph{Insertion of a belief into the middle class.}
Let $G$ be connected with $\nu\ge2$, put $s=n(\nu-1)$ and
$H_j=F^{B_0+s-j}\subseteq\mathbb C^{\mathcal P}$, so that
$H_j^\perp=H_{2s-1-j}$ for the Bethe pairing and
$\alpha\in H_s/H_{s-1}=\operatorname{gr}^{B_0}_F$.  For a weight entry
$\vartheta$ let $g_\vartheta=\partial_\vartheta\log Z_G$, with the Euler derivative
$\partial_\vartheta=\vartheta\,\partial/\partial\vartheta$ of
Section~\ref{sec:model}; it is the
exact marginal of the corresponding cell (for positive weights, the
Gibbs marginal).

\begin{lemma}[Belief insertion]\label{lem:model-insertion}
For generic weights and any lift $a\in H_s$ of $\alpha$,
\[
  \beta_\vartheta a\in H_s,\qquad \langle a,a\rangle\neq0,\qquad
  \langle a,\beta_\vartheta a\rangle=g_\vartheta\,\langle a,a\rangle .
\]
Both sides of the last identity are independent of the lift.
\end{lemma}

\begin{proof}
By Proposition~\ref{prop:model-duality}(3), $\beta_\vartheta H_s\subseteq
H_{s+1}$, and by Proposition~\ref{prop:model-denominator}(1) the image of
$\beta_\vartheta a$ in $H_{s+1}/H_s$ is $\theta_\vartheta\alpha=0$, so
$\beta_\vartheta a\in H_s$.  The self-pairing of $a$ depends only on
$\alpha$, because $H_{s-1}\perp H_s$, and it is a nonzero multiple of
$\operatorname{Tr}_Y(R\,\alpha\wedge\alpha)=(-1)^{B_0}Z_G\neq0$.  The
same orthogonality and the symmetry of multiplication by $\beta_\vartheta$
for the Bethe pairing show that $\langle a,\beta_\vartheta a\rangle$ does
not depend on the lift.

For the identity we compute with Dolbeault representatives and
differentiate only the numerator in coordinates that fix the
denominators.  Write $\mathcal D_\pm=\bar\partial\pm\eta\wedge$.  The class
$a$ has a $\mathcal D_+$-closed representative $A$ of form degree $\ge
B_0$ whose lowest component is $A_{B_0}=\pi^*\alpha_X$, with $\alpha_X$ a
smooth representative of the denominator class; differences in the
lowest component are $\bar\partial$-exact and can be removed by
subtracting $\mathcal D_+$ of a primitive of the same form degree.  The
form $A^-$ obtained by multiplying the component of form degree $j$ by
$(-1)^j$ is $\mathcal D_-$-closed.  Lift $\partial_\vartheta$ to a smooth
vector field $V$ of type $(1,0)$ tangent to all components of the
relative boundary, by gluing local holomorphic logarithmic lifts with a
partition of unity; $\bar\partial V$ takes values in the fibrewise
logarithmic tangent bundle.  Multiplication by the belief is represented
by the chain map $M=V\mathcal R/\mathcal R+\iota_{\bar\partial V}$,
where $\mathcal R=R$ and $\iota_{\bar\partial V}=\sum_kd\bar z_k\wedge
\iota_{\partial_{\bar z_k}V}$.  Indeed
$\bar\partial(V\log R)=\eta(\bar\partial V)$ on the open part, so
$[\mathcal D_+,M]=0$, and at a simple zero, where $V$ may be chosen
holomorphic, only $V\log R=\beta_\vartheta$ survives in top degree.

Let $V_X$ be the lift on $X$ that fixes $x_e=W_e^{-1}s_i$ and $y_e=s_j$
on every edge; the denominators $y_e^{\mathsf T}x_e$ and $\alpha_X$ are
then fixed.  Put $U=V-V_X$ off the boundary.  Then
$M=V_XR/R+\mathcal D_+\iota_U+\iota_U\mathcal D_+$, and in bidegree
$(d,d)$
\[
  [R\,(MA)\wedge A^-]_{d,d}=(-1)^{B_0}(V_XR)\,A_{B_0}\wedge A_{B_0}
  +\bar\partial\,[R\,(\iota_UA)\wedge A^-]_{d,d-1}.
\]
Here $\bar\partial R=0$, and since $\iota_UA$ has odd total degree $d-1$,
substituting $\bar\partial A^-=\eta\wedge A^-$ produces
$+\eta\wedge(\iota_UA)\wedge A^-$.  In the first term only the lowest
components contribute.  As in Subsection~\ref{subsec:model-A-denominator},
$d\pi(V)-\pi^*V_X$ extends smoothly as a section of
$\pi^*T_X(-\log D)$, so $\iota_UA_{B_0}$ extends smoothly.  In the
primitive only the pairs of form degrees $(B_0,B_0+1)$ and
$(B_0+1,B_0)$ occur; in the second, $A_{B_0+1}\wedge A_{B_0}=0$ allows
the contraction to be moved onto $A_{B_0}$.  Multiplication by $R$ maps
$\det\mathcal E\otimes\mathcal L^2$ into $\omega_Y$, so the primitive
extends to a smooth global $(d,d-1)$-form and its integral vanishes by
Stokes' theorem.  The first term is a derivative of the numerator with
the denominators fixed, so by Subsection~\ref{subsec:model-A-denominator}
\[
  \int_X(V_XR)\,\alpha_X\wedge\alpha_X
  =\partial_\vartheta\int_XR\,\alpha_X\wedge\alpha_X
  =(-1)^{B_0}\partial_\vartheta Z_G .
\]
Comparing with $\operatorname{Tr}_Y(R\,\alpha\wedge\alpha)=(-1)^{B_0}Z_G$,
the common factor relating the Koszul pairing to the Bethe pairing and
the sign in the display cancel in the ratio, which gives
$\langle a,\beta_\vartheta a\rangle/\langle a,a\rangle=
\partial_\vartheta Z_G/Z_G=g_\vartheta$.
\end{proof}

\subsection{Shifts and readings}\label{subsec:model-A-readings}

\paragraph{The shift.}
Multiplication by $R$ sends the complex at $z+1$, with coefficients
$\mathcal O(-B_-)$, to the complex at $z$ with coefficients
$\mathcal O(-B_+)$.  Put both into the untwisted logarithmic complex.
On each successive quotient along a boundary component, the
anticommutator of the differential with the normal contraction is $z$ or
$-z$; here the normal contraction along $\{y=0\}$ is the contraction
with $y\partial_y$ restricted to the divisor, which is independent of
the choice of coordinates and of unit multiples of $y$.  For $z\neq0$
these quotients are contractible, so $S_z$ is regular and invertible.
It commutes with the weight connections because
$D_zR=RD_{z+1}$ also holds for the absolute differential.  At infinity
put both complexes into a complex with fixed large poles and use
$\epsilon=1/z$: the normal coefficients that make the quotients
contractible are $\pm1+O(\epsilon)$, the change of chart from
$1/(z+1)$ contributes factors tending to $1$, and on the zero set only
multiplication by the function $R$ remains.  Hence $S_\infty$ is
multiplication by $c_p$.  This proves Proposition~\ref{prop:model-shift}.

\paragraph{The readings.}
The form $\ell_M$ is horizontal because $e_0$ is horizontal, the pairing
satisfies the Leibniz rule, and $S_z$ commutes with the connections.
This is Proposition~\ref{prop:model-reading}(1).  The first statement of
part~(3) is the identity $\mathcal B_1(e(0),e(1))=(-1)^{B_0}Z_G$ of
Proposition~\ref{prop:model-denominator}(3).  For the second
statement let $g$ be a global section of $\mathcal U$ with $g(0)=e_0$
and $e$ a section as in Proposition~\ref{prop:model-denominator}(3).
The image of $g-e$ in $\mathcal U/F^{B_0+1}\mathcal U\simeq\bigoplus_{p\le
B_0}\mathcal O(p-B_0)^{h_p}$ is a section of a sum of line bundles of
degree $\le0$ vanishing at $0$, hence zero.  So $(g-e)(1)\in
F^{B_0+1}\mathcal U_1$, and $\mathcal B_1(e_0,\cdot)$ vanishes there
because $e_0\in F^{B_0}$ and classes whose form degrees add up to more
than $d$ have product zero.  Thus $\ell_1(g(1))=\ell_1(e(1))=Z_G$.

For part~(2) let $j\ge0$ and $M\ge1$.  In a complex at exponent $M$
that allows arbitrary poles along $B_-$, raising the pole order along a
component of $B_-$ by one has coefficient $-M-k$ with $k\ge0$, which is
nonzero, so such poles do not change the cohomology; poles along $B_+$
need not be raised, because the pullback of $\Omega$ is regular along
the exceptional and numerator components.  Hence $E_j$ is regular at
$z=M$.  Moving to exponent $1$ by $S_1\cdots S_{M-1}$ and then
multiplying by $R$ produces $\Pi(M+j)^bR^{M+j}\Omega$, which is regular
away from the denominators.  It remains to evaluate the pairing with
$e_0$.  For one edge, with $\Gamma_e=\{([x],[\bar x])\}$,
\[
  \int_{\Gamma_e}\xi_i^k\xi_j^{n-k}=(-1)^{n-k},\qquad
  \int_{X_e}\gamma_e\,\xi_i^k\xi_j^{n-k}=(-1)^k .
\]
The map from the middle relative group of $(X_e,D_e)$ to the ordinary
group is injective by the exact sequence above and the vanishing of the
odd cohomology of the projective bundle.  Hence the relative class
$\alpha_e$ is $(-1)^n$ times the Poincar\'e dual of $\Gamma_e$, which does
not meet $D_e$.  Taking the product over edges, choosing a smooth
representative supported away from the denominators, and pulling back
(the relative de Rham product is insensitive to the poles outside the
support, and $\pi$ has degree one), the pairing with $e_0$ becomes
$(-1)^{B_0}$ times integration over $\Gamma$.  With the sign in
\eqref{eq:model-reading} and Proposition~\ref{prop:model-integral},
\[
  \ell_M\bigl(E_j(M)\bigr)=\Pi(M+j)^b\int_\Gamma R^{M+j}\Omega=A_{M+j}.
\]
The cycle $\Gamma$ need not avoid the zeros of $R$.

\subsection{Marked classes and the connection at infinity}\label{subsec:model-A-infinity}

We prove Proposition~\ref{prop:model-infinity}.  First let $j=0$, so
$E_0=\Pi(z)^b[\Omega]$.  The form $\Omega$ has no extra poles along the
numerator components.  Along each denominator it has an ordinary pole
of order $q$, and it lies in the lattice obtained from
$\Omega^\bullet_Y(\log B)(-B_-)$ by allowing $q$ further orders of pole
along the denominators.  The successive quotients for these enlargements
have normal-contraction coefficients $-z-i$, $i=0,\ldots,q-1$; by the
same hypercohomology argument as in
Subsection~\ref{subsec:model-A-readings}, multiplying by
$\prod_{i=0}^{q-1}(z+i)^b$ makes the class regular at finite $z$.  The
factor $\Pi(z)^b$ already cancels the factors with $i>0$, so the only
possible finite pole of $E_0$ is at $z=0$, of order at most $b$.  The
shift $S_z$ has at most a pole of order $b$ at $z=0$: embed the lattice
multiplied by $R$ into the untwisted logarithmic lattice and restore the
vanishing along the denominators one edge at a time; every quotient is
killed by $-z$.  Since $E_j(z)=S_z\cdots S_{z+j-1}E_0(z+j)$, the poles of
the factors occur at distinct points, which gives the finite part of~(1).

At infinity use the chart of Definition~\ref{def:model-family}: a class
of form degree $p$ is multiplied by $\epsilon^{p-B_0}$.  The top form
$R^j\Omega$ therefore acquires the factor $\epsilon^{B_0}$, and
\[
  \epsilon^{B_0}\Pi(1/\epsilon+j)^b\longrightarrow(n!)^{-b}
  \qquad(\epsilon\to0),
\]
because $\Pi(z+j)=(z+j+1)\cdots(z+j+n)/n!$.  At $\epsilon=0$ the class of
$R^j\Omega$ in the Koszul fibre is $(c_p^j)_p$ by
Proposition~\ref{prop:model-lattice}(4).  Hence $E_j$ is regular at
$\infty$ with value $((n!)^{-b}c_p^j)_p$, which proves~(1) at infinity
and~(2); the basis statement is the Vandermonde argument with distinct
$c_p$.

For~(3), Subsection~\ref{subsec:model-A-duality} shows that
$\epsilon\nabla^{1/\epsilon}_\partial$ extends holomorphically to
$\epsilon=0$ in a local frame of $\mathcal U$ and that its value there
is the chain map $M_0+M_1$, which induces multiplication by $\partial
\log c_p=\beta_\vartheta(p)$ on $\mathbb C^{\mathcal P}$.  In a frame
whose value at $\infty$ is the basis of indicator functions of the
roots, $\epsilon\nabla^{1/\epsilon}_\partial=\epsilon\,\partial+
\operatorname{diag}(\partial\log c_p)+O(\epsilon)$, and dividing by
$\epsilon$ gives the stated form.

\subsection{Recurrence and local periods}\label{subsec:model-A-recurrence}

\paragraph{The Koszul relation.}
Let $\mathcal O_0$ be the local ring of the $\epsilon$-line at $0$ and
choose $k$ so large that every $R^j\Omega$, $0\le j\le N$, lies in the top
term of
\[
  \mathcal K_\epsilon^\bullet=\bigl(\Omega^\bullet_Y(\log B)(kB)\otimes
  \mathcal O_0,\ \epsilon\,d+\eta\wedge\bigr).
\]
The differential is $\mathcal O_0$-linear and the hypercohomology is
finitely generated, by the spectral sequence whose first page is the
termwise cohomology.  At $\epsilon=0$ the complex is the Koszul complex
of $\eta$, so its cohomology is $\bigoplus_p\mathbb C$ in degree $d$ and
zero elsewhere.  The long exact sequence for multiplication by
$\epsilon$ and Nakayama's lemma show that the hypercohomology vanishes
outside degree $d$ and is free of rank $N$ in degree $d$.  For
$\epsilon\neq0$ with $1/\epsilon\notin\mathbb Z$ the same complex computes
$H^d(U,\mathbb L_{1/\epsilon})$, by the local contractibility used in
Subsection~\ref{subsec:model-A-family}.  The classes $[R^j\Omega]$,
$0\le j<N$, give the Vandermonde matrix at $\epsilon=0$, hence form a
basis over $\mathcal O_0$, and there is a unique monic relation
$\sum_{j=0}^{N}\kappa_j(\epsilon)[R^j\Omega]=0$.  At $\epsilon=0$ it reads
$\sum_j\kappa_j(0)c_p^j=0$ for all $p$, so
$\sum_j\kappa_j(0)\lambda^j=\chi_G(\lambda)$.

\paragraph{The recurrence.}
The terms are acyclic on the affine $U$, so on $U$
\[
  \sum_{j=0}^{N}\kappa_j(\epsilon)R^j\Omega=(\epsilon\,d+\eta\wedge)
  \xi(\epsilon),\qquad \xi(\epsilon)\in\Omega^{d-1}(U)\otimes\mathcal O_0 .
\]
Put $\epsilon=1/M$ and multiply by $R^M$; since
$d(R^M\xi)=R^M(d\xi+M\eta\wedge\xi)$, the right side becomes
$M^{-1}d\bigl(R^M\xi(1/M)\bigr)$.  For all sufficiently large $M$ the
form $R^M\xi(1/M)$ is regular on $X^\circ$: the finitely many rational
forms involved have poles in $X^\circ$ only along $\{R=0\}$, and a large
power of $R$ cancels them on the smooth variety.  Stokes' theorem on
$\Gamma\subset X^\circ$ gives $\sum_j\kappa_j(1/M)\int_\Gamma
R^{M+j}\Omega=0$, which is \eqref{eq:model-recurrence} by
Proposition~\ref{prop:model-integral}.  As $M\to\infty$ each ratio
$\Pi(M)/\Pi(M+j)$ tends to $1$, so the characteristic polynomial of the
leading coefficients is a constant multiple of $\chi_G$, with nonzero
first and last coefficients.  No constancy of the dimension of the
twisted cohomology at integers is used.  If $G$ has no edges then
$R=Z$ and $A_m=Z^m$, and the statements are immediate.

\paragraph{Local periods.}
Near $p$ take holomorphic Morse coordinates with
$\log(R/c_p)=-\sum_{\alpha=1}^{d}y_\alpha^2/2$, a small real ball $D_p$
and a fixed orientation.  Expanding the coefficient of $\Omega$ in a
Taylor series and substituting $y\mapsto M^{-1/2}y$, the odd terms
vanish and the leading term is nonzero; the remainder is controlled by
Gaussian integrals to every order.  The power $M^{-d/2}=M^{-B_0}$
cancels $\Pi(M)^b\sim M^{B_0}/(n!)^b$.  This gives the expansion of
Proposition~\ref{prop:model-periods} with $C_p\neq0$.  Integrating the
relation of the previous paragraph over $D_p$, the boundary term is
exponentially smaller than $|c_p|^M$, because $|R/c_p|<1$ uniformly on
$\partial D_p$, also after clearing denominators.  Hence each expansion
is a formal solution of \eqref{eq:model-recurrence}.

Each $c_p$ is a nonzero simple root of $\chi_G$.  For a formal solution
$c_p^MM^{\alpha}(1+\cdots)$ the first determining equation has
coefficient of $\alpha$ equal to $c_p\chi_G'(c_p)\neq0$, so $\alpha=0$
is the only possibility, consistent with the expansion just obtained.
If two solutions with the same leading term first differ at order
$M^{-k}$, the same computation gives $-k\,c_p\chi_G'(c_p)=0$, a
contradiction; so the series is unique up to the factor $C_p$.  The
matrix of $N$ consecutive shifts of the $N$ series is, after removing
the exponential factors, a Vandermonde matrix at leading order, hence
invertible, and the series form a formal fundamental system.

\section{The local lattice and the resonance map}\label{app:resonance}

This appendix proves Proposition~\ref{prop:res-lattice},
Theorem~\ref{thm:resonance} and the statements of
Section~\ref{sec:res-quotient}.  The notation of
Section~\ref{sec:res-setup} is in force: $G$ is a finite connected loopless
multigraph with distinct parallel edges, $q\ge2$, $n=q-1$, the edge
$e=uv$ carries $W_e(t)=a_eb_e^{\mathsf T}+tB_e$, and all data are generic.
Subsection~\ref{app:res-leaves} is stated for arbitrary finite loopless
multigraphs, connected or not.

Three inputs are used from elsewhere.  From Appendix~\ref{app:foundations}
we use the termwise concentration \eqref{eq:model-A-termwise} in the
following form: if $Y$ is smooth projective of dimension $d$, the boundary
of a rational function $F$ is a reduced simple normal crossings divisor
whose components have order $\pm1$, and the complement of the boundary is
affine, then the hypercohomology of the complex of logarithmic forms with
the denominator part twisted negatively, with differential
$\mathrm d+z\,\mathrm d\log F\wedge$, vanishes outside degree $d$,
termwise for each form degree; at $z=0$ it computes the cohomology of the
complement of the numerator divisor relative to the denominator divisor,
as in Proposition~\ref{prop:model-lattice}(3).  From
Section~\ref{sec:model} we use the exponent family
(Definition~\ref{def:model-family}, Proposition~\ref{prop:model-lattice}),
the pairing $\mathcal B_z$ and the weight connection
(Proposition~\ref{prop:model-duality}), the shifts
(Proposition~\ref{prop:model-shift}), the denominator class $e_0$
(Proposition~\ref{prop:model-denominator}), and the readings $\ell_M$ and
marked classes $E_j$ (Definition~\ref{def:model-marked},
Proposition~\ref{prop:model-reading}).  From Appendix~\ref{app:periods} we
use Proposition~\ref{prop:per-family-comparison}: leaf absorption and the
suppression of a bivalent vertex induce, on a nonempty Zariski open set of
weights at which all weights are independent and generic, isomorphisms of
exponent families compatible with the connection, the shifts, the pairing
up to a nonzero constant, the class $e_0$, the readings $\ell_M$ and the
classes $E_j$.  For a disconnected graph it is applied to each component.

\subsection{The presentation and generic points}\label{app:res-generic}

We work with a presentation in which every edge carries one bivalent
vertex.  For an edge $f$ with legs $i,j$ at its endpoints we place a
vertex-side leg $s_i\in\mathbb P^n$ and an edge-side leg $y_i\in\mathbb
P^n$, with denominator $s_i^{\mathsf T}y_i$, and similarly for $j$; the
edge numerator is $P_f=y_i^{\mathsf T}W_fy_j$, and each vertex $w$ carries
the copy polynomial $f_w=\sum_{\sigma}\phi_w(\sigma)\prod_{i\in I_w}
s_i(\sigma)$.  After the resolution of the vertex numerators of
Appendix~\ref{subsec:model-A-resolution} we obtain a smooth projective
variety $Y$ of dimension $d$, the denominator divisor $B_-$, the numerator
divisor $B_+$ and the rational function $R$, the product of all numerators
divided by the product of all denominators.  Over the $t$-disc we keep $Y$
fixed and let only $P_e$ vary.  At $t=0$ the cut leaves at $u$ and $v$ an
edge-side variable $y_i$ (resp.\ $y_j$) with denominator
$s_i^{\mathsf T}y_i$ and the linear numerator $a_e^{\mathsf T}y_i$
(resp.\ $b_e^{\mathsf T}y_j$).

This presentation sits at special values of the weights of a larger graph:
the denominators use the identity matrix, and the leaves have identity
edge matrices.  Proposition~\ref{prop:per-family-comparison} is a statement
at points where all weights are independent and generic, so we first move
to such points by changes of the variables $y$.

\emph{Interior edges.}  The presentation above is the presentation of
Definition~\ref{def:model-admissible} for the subdivided graph $G^{\rm s}$,
in which $f$ is replaced by a path $w$--$x_f$--$w'$ through a new vertex
$x_f$, with legs $y_i,y_j$ at $x_f$.  Choose generic invertible $D_i,D_j$
and a nonzero diagonal $\Phi_f$ with $W_f=D_i^{-\mathsf T}\Phi_fD_j^{-1}$,
and put $y_i=D_iz_i$, $y_j=D_jz_j$.  The edge numerator becomes the copy
polynomial $z_i^{\mathsf T}\Phi_fz_j$ of $x_f$ with weight $\Phi_f$, and
the two denominators become $s_i^{\mathsf T}D_iz_i$ and
$s_j^{\mathsf T}D_jz_j$, which are the pairings $L$ of the two new edges
with generic matrices $D_i^{-\mathsf T}$ and $D_j^{-1}$.  The map
$(D_i,D_j,\Phi_f)\mapsto W_f$ is dominant, the choices are independent for
different edges, and the change of variables is an isomorphism of the
ambient spaces carrying $R$ to $R$.  Hence generic data for $G$ correspond
to generic data for $G^{\rm s}$, and the suppression of the vertices $x_f$
(Proposition~\ref{prop:per-family-comparison}) identifies the exponent
family of this presentation with that of $G$, at $t\ne0$.

\emph{Cut leaves.}  A leaf with variable $y$, denominator $s^{\mathsf T}y$
and numerator $a^{\mathsf T}y$ is the presentation of
Definition~\ref{def:model-admissible} of a pendant edge from $u$ to a new
vertex $u'$ of degree one with weight $\phi_{u'}=a$ and edge matrix $I$:
the leg at $u'$ is $y$, the pairing is $L=y^{\mathsf T}s$, and the
numerator of $u'$ is $a^{\mathsf T}y$.  For a pendant edge with generic
matrix $W$ and generic weight $\phi_{u'}$ the pairing is
$y^{\mathsf T}W^{-1}s$, and the change $y=W^{\mathsf T}y'$ turns it into
$y'^{\mathsf T}s$ with numerator $(W\phi_{u'})^{\mathsf T}y'$.  The map
$(W,\phi_{u'})\mapsto W\phi_{u'}$ is dominant, so the cut leaves with
generic $a_e,b_e$ are the presentation of the graph $H^+$, obtained from $H$
by attaching pendant vertices $u'$ at $u$ and $v'$ at $v$, at generic
weights after a change of the leaf variables.  Absorbing $u'$ and $v'$
(Proposition~\ref{prop:per-family-comparison}, leaf absorption) multiplies
the weights of $u$ and $v$ by $W\phi_{u'}=a_e$ and $W\phi_{v'}=b_e$, which
is the absorption of Section~\ref{sec:res-setup}.  When $e$ is a bridge,
$H^+$ has two components and the proposition is applied to each.  The
same changes of variables act on the subdivided interior edges of $H^+$.

The changes of variables do not touch the variables $y_i,y_j$ of the weak
edge except by a linear change on each, which preserves the form
\eqref{eq:res-deg} with new generic data, and they commute with residues
along the leaf hyperplanes.  In what follows we keep the notation of the
presentation above and use these identifications without comment; all
statements are for generic data in this sense.

\subsection{The node}\label{app:res-node}

\paragraph{Coordinates at the node.}
At the weak edge put
\[
   \xi=y_i^{\mathsf T}a_e,\qquad \eta=b_e^{\mathsf T}y_j,\qquad
   h=y_i^{\mathsf T}B_ey_j,\qquad P_e=\xi\eta+t h ,
\]
and let $\Sigma=\{\xi=\eta=0\}$ be the node and
$\Xi=\{h|_\Sigma=0\}\subset\Sigma$.  On $\Sigma$ the two legs lie in
hyperplanes $\mathbb P^{n-1}$, and for $q>2$ the divisor $\Xi$ is a
generic bilinear divisor on their product; for $q=2$ it is empty.  The
fixed boundary of $Y$ is a simple normal crossings divisor, and the linear
systems of $\xi$, $\eta$ and the bilinear system of $h$ are base-point
free.  Taking generic members successively on all finitely many strata,
we may assume that $\xi,\eta,h$ meet every stratum transversally.  Hence
near $\Xi$ the functions $\xi,\eta,h$ are part of a system of relative
coordinates, and where $h$ is a unit we may replace $\xi$ by $\xi/h$ and
write $P_e=h\,((\xi/h)\eta+t)$.

\paragraph{Relative forms.}
Write $\mathrm d$ for the differential relative to the $t$-disc.  Away from
$P_e$ we use logarithmic forms along the boundary, twisted by
$\mathcal O(-B_-)$ along the denominators, as in
Definition~\ref{def:model-family}.  Along $P_e$ we use
\begin{equation}\label{eq:res-M}
  \mathcal M^p=\{\omega/P_e:\ \mathrm dP_e\wedge\omega\equiv0\bmod P_e\},
\end{equation}
where $\omega$ is a regular relative form.  This condition does not depend
on the local equation, and it is stable under $\mathrm d$ and under
$\mathrm d\log R\wedge$: if $\mathrm dP_e\wedge\omega=P_e\gamma$, then
$\mathrm dP_e\wedge\gamma=0$, and differentiating the identity shows that
$P_e$ divides $\mathrm dP_e\wedge\mathrm d\omega$.  The twisted complex
with these terms and differential $\mathrm d+z\,\mathrm d\log R\wedge$,
with the form-degree-$p$ term twisted by $\mathcal O(p-d/2)$ on the
exponent line as in \eqref{eq:model-complex}, is the complex whose
degree-$d$ hypercohomology defines $L_z$.

At $t=0$ let $\mathcal F^\bullet_{\rm cut}$ be the complex in which the
numerator $P_e$ is replaced by the two numerators $\xi$ and $\eta$, with
function $R_{\rm cut}=R|_{t=0}$, and let $\mathcal F^\bullet_\Sigma$ be the
complex on $\Sigma$ in which all other boundary components are restricted
to $\Sigma$, the numerators $\xi,\eta$ are replaced by $h|_\Sigma$, and
logarithmic poles along $\Xi$ are allowed.  Its function is
$R_\Sigma=(R/P_e)|_{t=0,\Sigma}\cdot h|_\Sigma$, which is globally defined
because the numerator is removed before restriction.  Put
$U=\mathrm d\log\xi$ and $V=\mathrm d\log\eta$.

\begin{lemma}[The node with the extra divisor]\label{lem:res-node}
With $\iota:\Sigma\hookrightarrow Y$ there is an exact sequence
\begin{equation}\label{eq:res-node}
  0\longrightarrow\mathcal M^p|_{t=0}\longrightarrow
  \mathcal F^p_{\rm cut}\xrightarrow{\ \varpi\ }
  \iota_*\mathcal F^{p-1}_\Sigma\longrightarrow0 ,
\end{equation}
where, with the normal factors written on the left and the tangential
factors restricted to $\Sigma$,
\begin{equation}\label{eq:res-rho}
  \varpi(1)=0,\qquad\varpi(U\wedge\alpha)=\alpha|_\Sigma,\qquad
  \varpi(V\wedge\alpha)=-\alpha|_\Sigma,\qquad
  \varpi(U\wedge V\wedge\alpha)=\mathrm d\log(h|_\Sigma)\wedge\alpha|_\Sigma
\end{equation}
for tangential $\alpha$.  Moreover
$\varpi\circ(\mathrm d+z\,\mathrm d\log R_{\rm cut}\wedge)
 =-(\mathrm d_\Sigma+z\,\mathrm d\log R_\Sigma\wedge)\circ\varpi$.
\end{lemma}

The term $\mathrm d\log(h|_\Sigma)$ in \eqref{eq:res-rho} cannot be
dropped when $\Xi\ne\varnothing$.  Under a change of frame
$\xi'=\alpha\xi$, $\eta'=\gamma\eta$, $h'=\alpha\gamma h$ with units
$\alpha,\gamma$, both sides of the last rule change by
$\mathrm d\log(\alpha\gamma)|_\Sigma$, so the rules are consistent.
Regular forms contribute nothing, since $\mathrm d\xi=\xi U$ and
$\mathrm d\eta=\eta V$ vanish on $\Sigma$.

\begin{proof}
The numerators of $\mathcal M^p$ form a module saturated in $t$: in the
local ring $P_e$ and $t$ have no common factor, so if $P_e$ divides
$t\,\mathrm dP_e\wedge\omega$ it divides $\mathrm dP_e\wedge\omega$.
Hence restriction to $t=0$ is injective.  The remaining claims are local.
We suppress tangential coordinates, which enter by exterior product.

Where $h$ is a unit, write $x=\xi/h$, $y=\eta$, so $P_e=h(xy+t)$.  In
degree $1$ the module $\mathcal M^1|_{t=0}$ is generated by regular forms
and by $\mathrm d\log P_e|_{t=0}=\mathrm d\log x+\mathrm d\log y$, and in
degree $2$ by $\mathrm dx\wedge\mathrm dy/(xy)$.  The cokernel in
$\mathcal F_{\rm cut}$ is therefore generated in degree $1$ by
$\mathrm d\log x\equiv-\mathrm d\log y$, which is killed by $x$ and $y$,
and vanishes in degree $2$.  Translating back,
$\mathrm d\log x=U-\mathrm d\log h$; since $\mathrm d\log x\wedge V$ lies
in the image, $\varpi(U\wedge V)=\varpi(\mathrm d\log h\wedge V)
=-\varpi(V\wedge\mathrm d\log h)=\mathrm d\log h|_\Sigma$.

Near $\Xi$ use the three coordinates $x=\xi,\ y=\eta,\ h$ and
$P_e=xy+th$.  In the local ring of the total space, the three coefficients
$y,x,t$ of $\mathrm dP_e$ (with respect to $\mathrm dx,\mathrm dy,
\mathrm dh$) form a regular sequence, so the Koszul complex of
$\mathrm dP_e\wedge$ has cohomology only in degree $3$, equal to
$\mathcal O/(x,y,t)$.  From multiplication by $P_e$ one finds that the
Koszul complex modulo $P_e$ has the same module in degrees $2$ and $3$.
Consequently $\mathcal M^\bullet$ is generated in degree $1$ by regular
forms and $\mathrm d\log P_e$, in degree $2$ by regular forms,
$\mathrm d\log P_e$ times regular $1$-forms, and
\[
   \psi=\frac{x\,\mathrm dy\wedge\mathrm dh+h\,\mathrm dx\wedge\mathrm dy}
             {P_e},
\]
and in degree $3$ by $\mathrm dx\wedge\mathrm dy\wedge\mathrm dh/P_e$.
Indeed $\mathrm dP_e\wedge(x\,\mathrm dy\wedge\mathrm dh
+h\,\mathrm dx\wedge\mathrm dy)=P_e\,\mathrm dx\wedge\mathrm dy\wedge
\mathrm dh$, so the numerator of $\psi$ maps to the generator under the
connecting map.  At $t=0$ the cokernel in degree $1$ is generated by
$U\equiv-V$ and killed by $x,y$.  In degree $2$ we have $(U+V)\wedge
\mathrm dh=0$ and $\psi|_{t=0}=V\wedge\mathrm dh+h\,U\wedge V$, so
$V\wedge\mathrm dh\equiv-h\,U\wedge V$; thus $U\wedge V$ generates the
cokernel and is sent isomorphically to $\mathrm dh/h$.  The cokernels in
degrees $0$ and $3$ vanish.  Restoring the tangential factors gives
\eqref{eq:res-node} and \eqref{eq:res-rho}.

For the last identity, the normal part of $\mathrm d\log R_{\rm cut}$ is
$U+V$ and the rest is the restriction of $\mathrm d\log(R/P_e)$; checking
on the generators $U\wedge\alpha$, $V\wedge\alpha$, $U\wedge V\wedge\alpha$
with \eqref{eq:res-rho} gives the formula.  The sign arises because $\varpi$
removes one normal factor.  The same computation holds for the complex at
$z=\infty$ obtained after multiplying the differential by $1/z$.
\end{proof}

\subsection{The deletion lattice and the vanishing roots}
\label{app:res-lattice}

\begin{proof}[Proof of Proposition~\ref{prop:res-lattice}\textup{(1)--(2)}]
\emph{Concentration.}  On $Y$ at $t=0$ with the numerators $\xi,\eta$,
and on $\Sigma$ with the numerator $h|_\Sigma$, the boundaries are reduced
simple normal crossings divisors whose components have order $\pm1$.  The
complements are affine: they are the complements, in products of projective
spaces or hyperplanes in them, of the zero set of a product of all boundary
equations, which has positive degree in every positive-dimensional factor,
and the centres of the resolution lie in the removed set.  By the
termwise concentration \eqref{eq:model-A-termwise}, the
hypercohomology of $\mathcal F_{\rm cut}^\bullet$ is concentrated in degree
$d$ and that of $\mathcal F_\Sigma^\bullet$ in degree $d-2$.  The long
exact sequence of \eqref{eq:res-node}, in which $\varpi$ lowers the degree by
one, gives that the hypercohomology of $\mathcal M^\bullet|_{t=0}$ is
concentrated in degree $d$, and that
\begin{equation}\label{eq:res-K}
 0\longrightarrow
 \mathbb H^{d-2}(\mathcal F^\bullet_\Sigma)\xrightarrow{\ \delta_\Sigma\ }
 \mathbb H^d(\mathcal M^\bullet|_{t=0})\longrightarrow
 \mathbb H^d(\mathcal F^\bullet_{\rm cut})\longrightarrow0
\end{equation}
is exact.  The same holds termwise for each form degree and for every
truncation of the filtration by form degree; on $\Sigma$ the twist in form
degree $p-1$ is $(p-1)-(d-2)/2=p-d/2$, so no extra twist appears.

\emph{Flatness.}  Each term $\mathcal M^p$ is torsion free over the
$t$-disc, hence flat.  The family is projective, so by cohomology and base
change the direct images in the only degree that can be nonzero are
locally free and commute with base change.  This defines the extension of
$L_z$ over $t=0$ and identifies its fibre with the middle term of
\eqref{eq:res-K}.  We set $K_{e,z}=\mathbb H^{d-2}(\mathcal F_\Sigma^
\bullet)$ via $\delta_\Sigma$ and $Q_{H,z}=\mathbb H^d(\mathcal
F^\bullet_{\rm cut})$.  The latter is the fibre of the cut model with two
leaves attached at $u$ and $v$, whose leaf numerators are $\xi$ and
$\eta$; absorbing the leaves into the weights of $u$ and $v$ identifies it
with the exponent-$z$ fibre of $H$
(Subsection~\ref{app:res-generic} and
Proposition~\ref{prop:per-family-comparison}).  This
gives \eqref{eq:res-cut}.  The ranks are $N_q(G)$ for the generic fibre
(Propositions~\ref{prop:model-lattice} and~\ref{prop:model-degree}) and $N_q(H)$ for $Q_{H,z}$, so
$\dim K_{e,z}=N_q(G)-N_q(H)$.

\emph{Roots.}  Consider the zero scheme of $\mathrm d\log R$ over the
$t$-disc, on a resolution adapted to the node.  A limit point of
critical points as $t\to0$ cannot lie on a boundary component other than
the node: in boundary coordinates taken together with the nodal coordinates
the logarithmic derivative in the normal direction of such a component
tends to $\pm1$.  It cannot lie on $\Xi$ either.  Otherwise, taking
$\xi,\eta,h$ as coordinates and removing units, the stationarity equations
give $\xi=O(P_e)$, $\eta=O(P_e)$ and $t/P_e=O(1)$, while
$1=\xi\eta/P_e+(t/P_e)h$ and the right side tends to $0$.

At a limit point on $\Sigma\setminus\Xi$ replace $\xi$ by $\xi/h$ and
write locally $R=g\,(\xi\eta+t)$ with $g$ a unit whose restriction to
$\Sigma$ at $t=0$ is $R_\Sigma$.  With $Q=\xi\eta+t$ and the remaining
coordinates $w$ the equations are
\[
  \eta+Q\,\partial_\xi\log g=0,\qquad
  \xi+Q\,\partial_\eta\log g=0,\qquad
  \partial_w\log g=0 .
\]
The normal Jacobian of the first two equations at the origin is the exchange
matrix, so the local length of the special fibre equals that of
$\mathrm d\log R_\Sigma$.  Moreover
$Q=t/(1-Q\,\partial_\xi\log g\,\partial_\eta\log g)$, so for $t\ne0$ there
are no extraneous roots from clearing denominators, and
\begin{equation}\label{eq:res-ZB}
   c_{p_t}/t\longrightarrow R_\Sigma(p)\ne0
\end{equation}
for the roots $p_t$ of $G_t$ converging to each such limit point $p$.
At limit points off $\Sigma$, the critical
points are those of $R_{\rm cut}$, which correspond to the admissible roots
of $H$ after the two leaves are absorbed: on a leaf with numerator
$y_i^{\mathsf T}a_e$ the stationarity conditions force $s_i\parallel a_e$
and determine $y_i$ uniquely, with nonzero normalizing pairing.

Near an isolated zero the local algebra is finite over the parameter ring
by the Weierstrass preparation theorem; the $d$ equations together with $t$
form a system of parameters of a regular local ring, hence a regular
sequence, so the local algebra is free over the disc.  Since the generic
roots are simple, the number of roots of $G$ converging to a point equals
the local length there.  The total length is $N_q(G)$, and the roots of
$H$ are simple, so exactly $N_q(G)-N_q(H)$ roots converge to the node.
We do not claim that individual branches are unramified.
\end{proof}

\subsection{The normal residue and the readings}\label{app:res-residue}

\begin{proof}[Proof of Proposition~\ref{prop:res-lattice}\textup{(3)--(4)}]
Lift the remaining weight directions by fixing the coordinates over each
node, and lift the normal direction by $t\partial_t+\xi\partial_\xi$; near
$\Xi$ we keep $h$ fixed, in the unit chart we use the coordinate $Q$ of
the previous proof, and elsewhere a lift preserving the relative normal
crossings.  Each lift preserves the ideal of $P_e$, and the relative Lie
derivative, the derivative of $z\log R$ and the contraction with the
difference of lifts on overlaps preserve \eqref{eq:res-M}; this follows by
differentiating or contracting $\mathrm dP_e\wedge\omega\equiv0\bmod P_e$.
The \v{C}ech representatives of the connection of
Appendix~\ref{subsec:model-A-duality} therefore apply, so $\nabla^z$ is regular
in $t\partial_t$ and in the remaining weights, and specialization to $t=0$
commutes with the connection in the weights of $H$.

On the cut side the lift becomes vertical and preserves both numerators;
its twisted Lie derivative is the anticommutator of the twisted
differential and the contraction, and the differences of contractions on
overlaps are a \v{C}ech coboundary of this local homotopy.  Hence
$\pi_z\Lambda_e(z)=0$.  On $K_{e,z}$, read through $\varpi$, the coefficients
in \eqref{eq:res-rho} are constant along the vector field, the Lie
derivatives of $U$ and $V$ vanish, and the weight $1$ of $P_e$ contributes
the factor $z$.  The differences of lifts between charts vanish on the
tangent directions of $\Sigma$ and contract $U,V$ to zero after
restriction.  Thus $\Lambda_e(z)|_{K_{e,z}}=z$.  Since the image of
$\Lambda_e(z)$ lies in $K_{e,z}$, $\Lambda_e(z)^2=z\Lambda_e(z)$.

The pairing $\mathcal B_z(\xi,\zeta)=\operatorname{Tr}_Y(R\,\xi\wedge
\zeta)$ of \eqref{eq:model-pairing}, between $L_{1-z}$ and $L_z$, extends
regularly: at a general point of $P_e$ both factors are ordinary
logarithmic forms, multiplication by $P_e$ removes the pole, and there is
no other polar divisor because the denominators are already twisted.  At
$t=0$ it is the pullback along $\pi$ of the pairing of the cut model.  The
denominator class $e_0$ comes from the fixed denominator pair and is
regular, with $\pi_0e_0(0)$ the denominator class of the cut.  For $M\ge1$,
multiplying by $R^M$ and reading outside the denominators removes every
pole along $P_e$, which commutes with the cut.  Hence $\ell^G_M$ is
regular on $L_M$, horizontal, and restricts to the reading of the cut
model composed with $\pi_M$; by
Proposition~\ref{prop:per-family-comparison}(b) that reading is $\ell^H_M$.  As a check, at
$t=0$ every cover of $G$ is a cover of $H$ with the same partition function,
so $A_M(G)|_{t=0}=A_M(H)$.
\end{proof}

\begin{remark}[Independence of the presentation]\label{rem:res-presentation}
Let two presentations of $G$ be given whose extensions over $t=0$ both
have residue eigenvalues in $\{0,z\}$, and let $\Phi$ be a horizontal
rational isomorphism between them that is defined at generic $t$.  If
$t^l F$, $F\ne0$, is its leading term along $t=0$ and $\Lambda_1$,
$\Lambda_2$ are the residues of the source and target, horizontality gives
$lF+\Lambda_2F-F\Lambda_1=0$, so $l\in\{0,z,-z\}\cap\mathbb Z$, and $l=0$
for generic $z$.  Applying this to $\Phi^{-1}$ as well shows that $\Phi$
extends to an isomorphism of lattices over $t=0$.  Since
$\ker\pi_z=\operatorname{im}\Lambda_e(z)$ for generic $z$, it respects the
exact sequences \eqref{eq:res-cut}.  Hence the extension does not depend
on the presentation.  This is a statement about the family with independent
generic direction $B_e$; we do not treat special directions for which $H$
itself becomes singular, except the Ising direction of
Remark~\ref{rem:res-ising}.
\end{remark}

\subsection{Lifts and the obstruction}\label{app:res-obstruction}

From now on $M$ is a positive integer, $\mathscr D=\mathscr D_t
=\nabla^M_{t\partial_t}$, $\theta=t\partial_t$, and in a local frame
$\mathscr D=\theta+C(t)$ with $C(0)=\Lambda_e(M)$.  Write $K=K_{e,M}$,
$Q=Q_{H,M}$ and $\pi=\pi_M$.

\begin{lemma}\label{lem:res-lift}
Every $k\in K$ has a lift $\tilde k$ with $\tilde k|_{t=0}=k$ and
$(\mathscr D-M)\tilde k\equiv0\bmod t^M$, unique modulo $t^M L_M$.  The
vanishing class $k$ extends to a formal solution of $(\mathscr D-M)\tilde
k=0$ if and only if $\mathcal R_{e,M}k=0$.
\end{lemma}

\begin{proof}
On the graded piece of $t$-adic degree $a$ the operator $\mathscr D-M$ acts
by $a-M+\Lambda_e(M)$, whose eigenvalues are $a-M$ and $a$.  For
$1\le a\le M-1$ both are nonzero, so the coefficients of a lift can be
solved uniquely order by order up to degree $M-1$; in degree $0$ the
condition is $\Lambda_e(M)k=Mk$, which holds on $K$.  In degree $M$ the
operator $\Lambda_e(M)$ is not invertible; its image is $K$, and
correcting the lift is possible exactly when the degree-$M$ residual lies
in $K$, that is, when its image in $Q$ vanishes.  For $a>M$ the operator
$a-M+\Lambda_e(M)$ is again invertible.
\end{proof}

A \emph{formal horizontal reading} is an $F[[t]]$-linear map
$l:L_M\to F[[t]]$, where $F$ is the function field of the parameters,
with $\theta\,l(x)=l(\mathscr Dx)$.  Its constant term vanishes on $K$,
since $\theta$ has no constant term and $\mathscr D$ acts on $K$ by $M$,
so it factors as $\lambda\circ\pi$ with $\lambda\in Q^\vee$.

\begin{lemma}[Dual obstruction]\label{lem:res-dual}
A functional $\lambda\in Q^\vee$ is the constant term of a formal horizontal
reading if and only if $\lambda\,\mathcal R_{e,M}=0$.  In particular
$\ell^H_M\circ\mathcal R_{e,M}=0$, so
$\operatorname{im}\mathcal R_{e,M}\subseteq\ker\ell^H_M$.
\end{lemma}

\begin{proof}
Necessity: apply $l$ to $(\mathscr D-M)\tilde k$; this equals
$(\theta-M)\,l(\tilde k)$, whose coefficient of $t^M$ vanishes, while the
coefficient of $t^M$ of the left side is $\lambda\mathcal R_{e,M}k$.
Sufficiency: write $l$ as a row vector with $l(0)=\lambda\pi$ and solve
$\theta l=lC$.  In degree $a$ the unknown row is multiplied on the right by
$a-\Lambda_e(M)$, which is invertible for $a>0$ except at $a=M$.  Having
solved up to degree $M-1$,
\[
   (\theta-M)(l\tilde k)=(\theta l-lC)\tilde k+l(\mathscr D-M)\tilde k ,
\]
and the degree-$M$ coefficient shows that the residual of the equation in
degree $M$, restricted to $K$, is $-\lambda\mathcal R_{e,M}$.  Right
multiplication by $M-\Lambda_e(M)$ has as image exactly the functionals
vanishing on $K$, so the degree-$M$ equation is solvable if and only if
this restriction vanishes, and the remaining degrees are solved
uniquely.  The last statement follows from
Proposition~\ref{prop:res-lattice}(4).
\end{proof}

The coefficient $[t^M]\,\ell^G_M(\tilde k)$ is not an invariant: replacing
$\tilde k$ by $\tilde k+t^Mw$ changes it by $\ell^H_M(\pi w(0))$.  The
resonance map, not this coefficient, is intrinsic.

\subsection{Transposition and shifts}\label{app:res-transpose}

Let $\mathcal N_e:Q_{H,0}\to K_{e,0}$ be the map induced by
$\Lambda_e(0)$.  It is well defined because $\Lambda_e(0)$ vanishes on
$K_{e,0}$ (eigenvalue $0$) and its image lies in $K_{e,0}$
($\pi_0\Lambda_e(0)=0$).  Let $r=\dim K_{e,z}=N_q(G)-N_q(H)$.

\begin{lemma}[First-order pairing]\label{lem:res-pairing}
The pairing $\mathcal B_z$ on $L_{1-z}\times L_z$ restricts at
$t=0$ to the pullback of a perfect pairing
$\mathcal B^Q_z$ on $Q_{H,1-z}\times Q_{H,z}$, and
\[
  \mathcal B^K_z(u,k)=[t]\,\mathcal B_z(\tilde u,\tilde k) ,
  \qquad (u,k)\in K_{e,1-z}\times K_{e,z},
\]
with arbitrary lifts, is a well-defined perfect pairing.
\end{lemma}

\begin{proof}
The pairing of the cut model is perfect: it is given by exterior product
followed by multiplication by $R$, which cancels each logarithmic pole of
numerators and denominators once, so termwise it is a Serre duality
between form degrees $p$ and $d-p$, and the terms are concentrated as in
Subsection~\ref{app:res-lattice}.  By horizontality, applying $\theta$ to the
Gram matrix multiplies it by the two connection matrices, one transposed;
the constant term of $\theta\log\det$ is
$\operatorname{tr}\Lambda_e(1-z)+\operatorname{tr}\Lambda_e(z)
=(1-z)r+zr=r$, so $\operatorname{ord}_t\det\mathcal B_z=r$.
Choose frames whose last $r$ vectors lift bases of the kernels.  Since the
pairing at $t=0$ factors through the quotients, the last $r$ columns are
divisible by $t$; after dividing them by $t$ the matrix at $t=0$ is block
upper triangular with diagonal blocks $\mathcal B^Q_z$ and
$\mathcal B^K_z$, and its determinant is a unit.  Both blocks are
therefore perfect.  A change of lift changes $\mathcal B_z(\tilde u,\tilde
k)$ by terms whose coefficient of $t$ is a pairing at $t=0$ with an
element of the kernel, which vanishes.
\end{proof}

For $j\ge1$ let $S_j:L_{j+1}\to L_j$ be the shift of
Proposition~\ref{prop:model-shift}, given by multiplication by $R$.  It is regular on
the lattice: from the exponent-$(j+1)$ complex, multiplication by $R$ lands
in the exponent-$j$ complex with the negative twist along the denominators
removed; the nodal condition \eqref{eq:res-M} is preserved by multiplication
by regular functions, and the denominators are in coordinates separate from
the node.  The twist is restored by inverting the inclusion that removes
it, which is a quasi-isomorphism because on each graded piece the
anticommutator of the normal logarithmic contraction and the differential
is $-j\ne0$.  These operations commute with the inclusion into the cut, so
$S_j$ induces the invertible shift $S^Q_j$ of the cut model, which is the
shift of $H$ (Proposition~\ref{prop:per-family-comparison}(a)).

We now compute the obstruction at every $M$ directly from the lattice at
zero.  Work over $O=F[[t]]$, writing $L_z$ also for its completion.
Put $D_i=\nabla^i_\theta$ and
\[
 B_M(x,y)=\mathcal B_1(x,S_1\cdots S_{M-1}y),\qquad
 I_M(y)=B_M(-,y)\in L_0^\vee .
\]
The empty product is the identity.  This pairs $L_0$ with $L_M$, whereas
$\mathcal B_M$ pairs $L_{1-M}$ with $L_M$.  By Propositions~\ref{prop:model-duality} and~\ref{prop:model-shift},
$B_M$ is horizontal and perfect after inverting $t$.  It is regular
and by Lemma~\ref{lem:res-pairing} its constant term comes from
the perfect pairing
$P_M(u,v)=\mathcal B^Q_1(u,S^Q_1\cdots S^Q_{M-1}v)$ of the quotients.

\begin{lemma}[The lattice in the dual at zero]\label{lem:res-dual-lattice}
Each $w\in K_{e,0}$ has a unique horizontal lift $h_w\in L_0$.  Then
\begin{equation}\label{eq:res-dual-lattice}
 I_M(L_M)=\{\varphi\in L_0^\vee:\ \varphi(h_w)\in t^M O
                   \text{ for all }w\in K_{e,0}\}.
\end{equation}
For $k\in K_{e,M}$ and any lift $y$ of $k$, the coefficient
$P_M^K(w,k)=[t^M]B_M(h_w,y)$ gives a perfect pairing of the kernels.
Under the inclusions \eqref{eq:res-dual-lattice} the shifts $S_j$ are
the inclusions of successive sublattices.
\end{lemma}

\begin{proof}
The equations $D_0h_w=0$ and $h_w(0)=w$ are compatible since
$\Lambda_e(0)w=0$.  In each degree $a>0$ the matrix $a+\Lambda_e(0)$
is invertible since $\Lambda_e(0)^2=0$.  In a frame with
$D_M=\theta+C_M(t)$ the row $f=B_M(h_w,-)$ satisfies
$\theta f=fC_M(t)$ and $f(0)=0$.  For $w\ne0$ this row is nonzero by
perfectness over $F((t))$.  Its first nonzero coefficient $f_a$ satisfies
$a f_a=f_a\Lambda_e(M)$.  Thus $a=M$, and $f_M$ is nonzero on
$K_{e,M}$ since $\Lambda_e(M)$ takes values there.  This proves
divisibility, independence of the lift $y$, and injectivity on the left
of $P_M^K$.  Both kernels have dimension $r$.

Complete horizontal lifts of a basis of $K_{e,0}$ to a frame of $L_0$
by placing lifts of a quotient basis first.  In the corresponding matrix
of $B_M$, divide the last $r$ rows by $t^M$ and use a frame of $L_M$
adapted to its quotient and kernel.  The constant matrix is block lower
triangular with diagonal blocks $P_M$ and $P_M^K$.  It is invertible,
so every functional satisfying the divisibilities occurs.
Finally $I_jS_j=I_{j+1}$ by definition.
\end{proof}

\begin{lemma}[Transposition at every positive integer]\label{lem:res-transpose}
For $u\in Q_{H,0}$ and $k\in K_{e,M}$,
\[
 P_M(u,\mathcal R_{e,M}k)=-P_M^K(\mathcal N_eu,k).
\]
In particular $\operatorname{im}\mathcal R_{e,M}$ is the annihilator of
$\ker\mathcal N_e$ under $P_M$.
\end{lemma}

\begin{proof}
Lift $u$ to $x\in L_0$ with $D_0x=h_{\mathcal N_eu}$.  Any lift of $u$
has the required constant term of $D_0x$, and the higher coefficients
are solved as in Lemma~\ref{lem:res-dual-lattice}.  Choose $\tilde k$
as in Lemma~\ref{lem:res-lift}, so $(D_M-M)\tilde k=t^M y$ with
$\pi_M y(0)=\mathcal R_{e,M}k$.  Horizontality gives
\[
 (\theta-M)B_M(x,\tilde k)=B_M(h_{\mathcal N_eu},\tilde k)
                                  +t^M B_M(x,y).
\]
The coefficient of $t^M$ on the left is zero.  On the right it is the
sum of the two pairings in the assertion, which are perfect by
Lemma~\ref{lem:res-dual-lattice} and the construction of $P_M$.
\end{proof}

\begin{corollary}[Shift of the obstruction]\label{lem:res-shift}
At $t=0$ the shift $S_j$ kills $K_{e,j+1}$.  For any lift $\tilde k$
of $k\in K_{e,j+1}$ the map
\[
 U_jk=\frac{\Lambda_e(j)}{j}\big(t^{-1}S_j\tilde k\big)\big|_{t=0}
\]
is a well-defined isomorphism onto $K_{e,j}$ and satisfies
$\mathcal R_{e,j}U_j=S^Q_j\mathcal R_{e,j+1}$.
\end{corollary}

\begin{proof}
The shift intertwines the residues, so it kills the $(j+1)$-eigenspace
at zero and has image in the zero eigenspace.  The projection
$\Lambda_e(j)/j$ thus removes the ambiguity from changing the lift by
$t$ times a section.  For the lift of Lemma~\ref{lem:res-lift},
$x=t^{-1}S_j\tilde k$ satisfies
\[
 (D_j-j)x=t^{-1}S_j(D_{j+1}-j-1)\tilde k\in t^j L_j.
\]
Thus $x(0)=U_jk$, and taking the quotient in degree $j$ gives the stated
identity.  Finally $B_j(h_w,x)=t^{-1}B_{j+1}(h_w,\tilde k)$ gives
$P_j^K(w,U_jk)=P_{j+1}^K(w,k)$, proving invertibility.
\end{proof}

\paragraph{The residue as a double residue.}
Let $\operatorname{Res}_{\xi,\eta}$ take a form on the cut, written with
$U\wedge V$ on the left, to the restriction of its coefficient to $\Sigma$.
Its values a priori have no pole along $\Xi$ and are then included into
$\mathcal F_\Sigma^\bullet$.  A unit change of the normal frame does not
change the restricted coefficient, and at $z=0$ the map commutes with the
ordinary differential.

\begin{lemma}\label{lem:res-double}
With $\delta_\Sigma$ the connecting isomorphism of \eqref{eq:res-K} at
$z=0$, $\mathcal N_e=-\delta_\Sigma\circ\operatorname{Res}_{\xi,\eta}$.
\end{lemma}

\begin{proof}
In \v{C}ech degree $l$ take the total differential
$\partial=\delta_{\check{\rm C}}+(-1)^l\mathrm d$ and the degree-lowering
map $\varpi_{\rm tot}=(-1)^l\varpi$, which anticommutes with $\partial$;
$\delta_\Sigma$ sends the class of $\varpi_{\rm tot}c$ to the class of
$\partial c$.  Let $v_i$ be the vertical vector fields obtained by
restricting the lifts of Subsection~\ref{app:res-residue} to the cut, and
define on the total cut complex
$(H_0\omega)_{i_0\cdots i_l}=(-1)^l\iota_{v_{i_0}}\omega_{i_0\cdots i_l}$.
Then $\partial H_0+H_0\partial$ is the sum of the Lie derivatives in each
chart and of $(-1)^l\iota_{v_{i_1}-v_{i_0}}$ on overlaps, which is the
difference of the two terms of the \v{C}ech differential dropping the first
index.  Restricted to the left term of \eqref{eq:res-node} this represents
the residue of the exponent-zero connection; $H_0$ itself need not preserve
that term.  On $\Sigma$ the fields $v_i$ have weights $1,0$ on the two
normal logarithmic coordinates and no other components, so
$\varpi_{\rm tot}H_0$ contracts $U\wedge V$ to $V$ and then sends it to $-1$,
and kills the other components; the two signs $(-1)^l$ cancel, and the
computation is the same at points of $\Xi$ and in every chart.  For a
closed element $c$ of the left term, $\Lambda_e(0)c$ is represented by
$\partial H_0c$ and $\varpi_{\rm tot}H_0c=-\operatorname{Res}_{\xi,\eta}c$.
Since the cut cohomology is a quotient of the left term, the formula
follows.
\end{proof}

\subsection{Marked leaves}\label{app:res-leaves}

In this subsection $J$ is a finite loopless multigraph, all data are generic,
and all cohomology is at exponent zero with complex coefficients.  Each leg
$i$ at a vertex $w$ carries $s_i\in\mathbb P^n$, and $w$ carries the copy
polynomial $f_w$; an isolated vertex without legs carries the nonzero sum
of its weights.  An ordinary edge $f=ij$ carries the denominator
$s_j^{\mathsf T}W_f^{-1}s_i$ with $W_f$ a generic invertible matrix.  A
\emph{leaf} at $w$ consists of a leg $s_i$ at $w$, a variable $y_i\in
L_i\subseteq\mathbb P^n$, the denominator $s_i^{\mathsf T}y_i$ and the
linear numerator $a_i^{\mathsf T}y_i$.  It is \emph{ordinary} if
$L_i=\mathbb P^n$ and a \emph{mark} if $L_i$ is a generic proper linear
subspace; on a point the linear numerator is a nonzero constant and has no
zero divisor.  Let $d$ be the dimension of the product of all projective
factors, $X$ the complement of all numerator zero sets, and $B_-$ the union of
the denominator zero sets in $X$.  In this subsection $X$ and its open
subsets $Y$ are local notation, not the spaces of
Section~\ref{subsec:model-admissible} or the resolution.  For an open set
$Y\subseteq X$ we write
$\mathrm H^k(Y)$ for $\mathrm H^k(Y,Y\cap B_-;\mathbb C)$; we use the same
convention on larger open sets obtained by not removing some numerator.
By Proposition~\ref{prop:model-lattice}(3) these groups are computed by the
logarithmic complexes of the previous subsections at $z=0$.

\emph{Applicability to the cut.}  After the changes of variables of
Subsection~\ref{app:res-generic}, the presentation of the cut model is of this
form for the graph $(H^+)^{\rm s}$ at generic weights: the vertices $x_f$
and $u',v'$ are ordinary vertices, the new edges carry generic matrices, and
the cut leaves are the leaves of this subsection with generic vectors
$a_e,b_e$.  The changes of variables commute with residues along the leaf
hyperplanes.

\paragraph{Concentration, extra poles and covers.}
With one linear numerator on each leaf, $\mathrm H^k(X)=0$ for $k\ne d$,
and the same holds after restricting any $L_i$ to a further generic linear
subspace.  Indeed, after the resolution of Appendix~\ref{subsec:model-A-resolution}
and generic coordinate changes of the $y_i$, all boundaries are transverse,
the orders are $\pm1$ and the complement is affine.  Next, keep one linear
numerator on a leaf and add finitely many generic hyperplanes $\Xi'$ in
the same $y_i$.  The logarithmic residue sequence
\begin{equation}\label{eq:res-extra}
  \mathrm H^{k-2}(X\cap\Xi')\longrightarrow\mathrm H^k(X)
  \longrightarrow\mathrm H^k(X\setminus\Xi')\longrightarrow
  \mathrm H^{k-1}(X\cap\Xi')
\end{equation}
and induction on the number of hyperplanes show that concentration in
degree $d$ persists and that restriction $\mathrm H^d(X)\to\mathrm
H^d(X\setminus\Xi')$ is injective, because $X\cap\Xi'$ is a model of
the same kind of dimension $d-1$.  Finally, if a pair is covered by
finitely many open sets $Y_\sigma$ such that all nonempty finite
intersections have relative cohomology concentrated in degree $d$, the
relative Mayer--Vietoris spectral sequence has one row and
\begin{equation}\label{eq:res-MV}
 \mathrm H^d\Big(\bigcup_\sigma Y_\sigma\Big)\simeq
 \ker\Big(\bigoplus_\sigma\mathrm H^d(Y_\sigma)\longrightarrow
 \bigoplus_{\sigma<\tau}\mathrm H^d(Y_\sigma\cap Y_\tau)\Big).
\end{equation}
If moreover every restriction from some $Y_\sigma$ to the total intersection
is injective, the left side injects into each single $\mathrm H^d(Y_\sigma)$.

\paragraph{One residue.}
Fix an ordinary leaf with variable $y$ and numerator $a^{\mathsf T}y$.  Let
$X_*$ be the space in which this numerator is not removed,
$H_a=\{a^{\mathsf T}y=0\}$, $X_a=X_*\setminus H_a$, and for a generic
linear form $c$ let $X_c=X_*\setminus H_c$.  Define
\[
  r_a:\mathrm H^d(X_a)\to\mathrm H^{d-1}(X_*\cap H_a),\qquad
  r_{a;c}:\mathrm H^d(X_a)\xrightarrow{r_a}\mathrm H^{d-1}(X_*\cap H_a)
     \to\mathrm H^{d-1}(X_c\cap H_a).
\]
The target of $r_{a;c}$ is the cohomology of the model in which the leaf
becomes a mark with $L_i=H_a$ and numerator $c^{\mathsf T}y$.

\begin{lemma}\label{lem:res-one-residue}
For generic $a,c$,
$\ker r_{a;c}=\ker r_a=\operatorname{im}\big(\mathrm H^d(X_*)\to
\mathrm H^d(X_a)\big)$.
\end{lemma}

\begin{proof}
The second equality is the residue sequence of $H_a$.  By the same sequence
on $X_c$, an element $x$ lies in $\ker r_{a;c}$ if and only if
$x|_{X_a\cap X_c}$ also comes from $\mathrm H^d(X_c)$.  Let
$c_1=a,c_2,\ldots,c_q$ be generic independent linear forms and let $x$ satisfy
$r_{a;c_j}x=0$ for all $j>1$.  Choose elements of $\mathrm H^d(X_{c_j})$
agreeing with $x$ on $X_a\cap X_{c_j}$.  They agree on the total
intersection, hence on each pairwise intersection, because restriction from
pairwise to total intersections is injective by the extra-pole statement.
The forms $c_j$ span the dual space, so the $X_{c_j}$ cover $X_*$, and by
\eqref{eq:res-MV} $x$ comes from $\mathrm H^d(X_*)$.  Hence
$\bigcap_{j\ge2}\ker r_{a;c_j}=\ker r_a$.  Finally, with $a$ and all other
data fixed, $r_{a;c}$ is a horizontal family of maps out of the fixed space
$\mathrm H^d(X_a)$ as $c$ varies: on a generic open set the resolved
boundary is relative normal crossings, and the inclusions exist for the
absolute logarithmic complexes and are compatible with the connection.  The
kernel is therefore the same subspace for all generic $c$, and taking
$c=c_2,\ldots,c_q$ shows that it equals $\ker r_a$.
\end{proof}

\paragraph{Absorbing an ordinary leaf.}
Let an ordinary leaf with legs $s,y$ and denominator $s^{\mathsf T}y$ sit at
the vertex $w$.  Let $P$ be the product of the other projective factors
with the numerators other than $f_w$ removed, $B_-^P$ the remaining
denominators, $s_l$ the other legs at $w$, and
$g_\sigma=\phi_w(\sigma)\prod_{l}s_l(\sigma)$, so $f_w=\sum_\sigma
s(\sigma)g_\sigma$.  With cohomology of $P$ always taken relative to $B_-^P$,
\begin{equation}\label{eq:res-absorb}
  \mathrm H^k(X_a)\simeq\mathrm H^{k-2n}\{p\in P:a^{\mathsf T}g(p)\ne0\},
  \qquad
  \mathrm H^k(X_*)\simeq\mathrm H^{k-2n}\{p\in P:g(p)\ne0\}.
\end{equation}
The first isomorphism absorbs the leaf, multiplying the weights of $w$ by
$a$.  For it, let $\widetilde P=\{(p,s):f_w\ne0\}\subseteq P\times\mathbb P^n$ and
$Z=\widetilde P\cap\{s=[a]\}$.  With $a^{\mathsf T}y=1$ the projection $X_a\to\widetilde P$ is
an $\mathbb A^n$-bundle, and the denominator $s^{\mathsf T}y=0$ is an
$\mathbb A^{n-1}$-bundle over $\widetilde P\setminus Z$ with empty fibres over $Z$;
the same holds over the other denominators.  Hence the relative group is the
shifted cone of the restriction from $(\widetilde P,B_-^{\widetilde P})$ to
$(\widetilde P\setminus Z,B_-^{\widetilde P}\setminus Z)$, and the relative Thom isomorphism for the codimension-$n$
locus $Z$, along whose normal neighbourhood the other denominators are
pulled back from the base, gives $\mathrm H^{k-2n}(Z,Z\cap B_-^{\widetilde P})$.  For the
second, over $\widetilde P$ the pair is a $(\mathbb P^n,\mathbb P^{n-1})$-bundle whose
relative fibre cohomology is one-dimensional in degree $2n$ with trivial
monodromy, so relative Leray gives $\mathrm H^{k-2n}(\widetilde P,B_-^{\widetilde P})$, and $\widetilde P$ is
an $\mathbb A^n$-bundle over $\{g\ne0\}$ and empty over $\{g=0\}$.  Both
comparisons commute with removing further numerators.

\paragraph{The marked-leaf lemma.}

\begin{lemma}\label{lem:res-marked}
Let $J$ be connected, carrying an arbitrary set of marks at arbitrary
vertices and one specified ordinary leaf $a$; other ordinary leaves are
absorbed first by \eqref{eq:res-absorb}.  Then
\[
  \ker r_a=\ker r_{a;c}=\begin{cases}
     \mathbb C e_0 & \text{if $J$ carries no mark},\\
     0 & \text{if $J$ carries at least one mark},
  \end{cases}
\]
where $e_0$ is the denominator class.
\end{lemma}

\begin{proof}
Without marks the specified leaf is an ordinary univalent vertex, and the
denominator class $e_0$ has a representative without pole along the leaf
numerator, so $r_ae_0=0$; it is nonzero for generic weights by
Proposition~\ref{prop:model-denominator}, since $Z_J\ne0$.  By Lemma~\ref{lem:res-one-residue} and
\eqref{eq:res-absorb} it remains to bound $\delta=d-2n$ and
\[
  \mathrm H^\delta(Y),\qquad Y=\{g\ne0\}=\bigcup_{\sigma=1}^qY_\sigma,
  \qquad Y_\sigma=\{g_\sigma\ne0\}\subseteq P,
\]
by one dimension without marks and by zero with marks, where $w$ is the
vertex of the specified leaf.  On $Y_\sigma$ all remaining legs at $w$
satisfy $s_l(\sigma)\ne0$.  Each ordinary edge $l$ at $w$ becomes a new
ordinary leaf at its other endpoint $w'$, which exists because there are
no self-loops: orienting $l$ with $w$ on the row side and writing
$s_l=W_ly_l$, the denominator becomes $s_{w',l}^{\mathsf T}y_l$ and the new
numerator $a_{l,\sigma}^{\mathsf T}y_l$, where $a_{l,\sigma}^{\mathsf T}$
is the $\sigma$-th row of $W_l$.  Different edges are independent, the $q$
rows of each $W_l$ form a generic ordered basis, and new leaves at the same
vertex of $J-w$ are kept distinct.

\emph{A mark at $w$.}  On one colour, the mark contributes the conditions
$s_l(\sigma)\ne0$, $y_l\in L_l$, $a_l^{\mathsf T}y_l\ne0$ and the
denominator $\{s_l^{\mathsf T}y_l=0\}$.  A generic proper subspace $L_l$
does not contain the coordinate point $[e_\sigma]$, so projecting to $y_l$
the relative fibre is $(\mathbb A^n,\mathbb A^{n-1})$, locally trivial,
and all relative groups vanish: $\mathrm H^*(Y_\sigma)=0$.  On the
intersection of several colours, the mark is a separate one-edge pair with
linear numerators $s_l(\sigma)$ on one side and $a_l^{\mathsf T}y_l$ on the
other; keeping one $s_l(\sigma)$ as numerator and treating the others as
extra poles, which after dual changes of basis of $s_l$ and $y_l$ are
generic hyperplanes, the concentration and \eqref{eq:res-extra} apply.  So
every intersection is concentrated in degree $\delta$, every single colour
vanishes, and \eqref{eq:res-MV} gives $\mathrm H^\delta(Y)=0$.

\emph{No mark at $w$.}  If $J$ is a single vertex, $P$ is a point and
$\mathrm H^\delta(Y)$ is one-dimensional.  Otherwise induct on the number of
vertices.  All intersections are concentrated in degree $\delta$, being
exterior products of models of $J-w$ with new ordinary leaves, and adding a
colour is injective in degree $\delta$ by \eqref{eq:res-extra}.  Hence
$\mathrm H^\delta(Y)$ injects into $\mathrm H^\delta(Y_1)$; let $x_1$ be the
image of an element and $x_\sigma$ its component on $Y_\sigma$.  Fix a new
leaf $l$ and put $a'=a_{l,1}$, $c'=a_{l,\sigma}$ for $\sigma>1$.  We claim
$r_{a';c'}x_1=0$, computed with only colour $1$ allowed at the other new
leaves.  After allowing colour $\sigma$ as an extra pole at all other new
leaves, $x_1$ and $x_\sigma$ agree on the common intersection; $x_\sigma$
uses only the colour-$\sigma$ numerator at $l$ and has no pole along
$H_{a'}$, so its residue along $H_{a'}$ vanishes, and restriction to extra
poles commutes with residues.  The target of $r_{a';c'}$ is the
degree-$(\delta-1)$ group of a model in which $l$ is a mark, and adding the
colour-$\sigma$ poles at the other new leaves is injective there by
\eqref{eq:res-extra}; so the claim holds before adding them.  As the $q$
forms $a_{l,\sigma}$ form a basis, the proof of
Lemma~\ref{lem:res-one-residue} gives $r_{a'}x_1=0$.

Since $J$ is connected, each component of $J-w$ receives at least one new
leaf; specify one in each.  $\mathrm H^\delta(Y_1)$ is the tensor product
of the middle groups of the components, and the residue at a specified leaf
is the residue of its component tensored with the identity.  Hence $x_1$
lies in the tensor product of the kernels at the specified leaves.  After
absorbing the unspecified new leaves by \eqref{eq:res-absorb}, the induction
hypothesis applies to each component: a component carrying a mark
contributes $0$, and one without marks contributes a line.  If $J$ carries
a mark not at $w$, some component carries it.  This gives the required
bound.
\end{proof}

\subsection{Iterated residues on the cut and the node}\label{app:res-iterated}

Return to the cut of $e$.  It leaves an ordinary leaf at $u$ with numerator
$a_e^{\mathsf T}y_i=\xi$ and one at $v$ with numerator $b_e^{\mathsf T}y_j
=\eta$; write $r_a,r_b$ for the single residues along $\xi=0$ and
$\eta=0$.  Let $\mathcal T$ be the set of components of $H$ containing $u$
or $v$; since $G$ is connected these are all components of $H$.  For a
component $J$ let $e_{J,0}$ be its denominator class, so
$Q_{H,0}=\bigotimes_JQ_{J,0}$ and $\dim Q_{J,0}=N_q(J)$.

\begin{lemma}[Iterated residues]\label{lem:res-iterated}
Take, in each component, residues at any number of distinct leaves in
succession, allowing at each step a further generic linear pole on the
hyperplane, as in $r_{a;c}$.  Let $\mathcal T'$ be the set of components
in which at least one residue is taken.  The composite factors as
\[
  Q_{H,0}\longrightarrow\bigotimes_{J\in\mathcal T'}
     \big(Q_{J,0}/\mathbb Ce_{J,0}\big)\otimes
     \bigotimes_{J\notin\mathcal T'}Q_{J,0}
  \lhook\joinrel\longrightarrow(\text{target}),
\]
the first arrow being the natural quotient and the second injective.
\end{lemma}

\begin{proof}
In each component the first residue is at an unmarked leaf, so its kernel is
the line of the denominator class by Lemma~\ref{lem:res-marked}.  Its
target restricts the leaf to a proper hyperplane carrying a linear
numerator, that is, a mark; all later residues in the same component are
injective by the marked case of the same lemma, whether or not the leaves
share a vertex, and for $q=2$ the mark is a point.  Each stage is
concentrated in the middle degree, and the residues in different components
act on different tensor factors, up to sign.
\end{proof}

Let $T=r^{(a;c)}_{b;f}\,r_{a;c}$, where $r_{b;f}^{(a;c)}$ takes the residue
along $\eta=0$ on the target of $r_{a;c}$ and allows a further generic pole
$f^{\mathsf T}y_j=0$.

\begin{lemma}[Squeezing the kernel]\label{lem:res-squeeze}
$\ker r_a+\ker r_b\subseteq\ker\mathcal N_e\subseteq\ker T$.
\end{lemma}

\begin{proof}
By Lemma~\ref{lem:res-double} and since $\delta_\Sigma$ is an isomorphism,
$\ker\mathcal N_e=\ker R_{B}$, where $R_B$ is the double residue followed by
the inclusion allowing poles along $\Xi$.  The double residue is, up to
sign, the residue along $\eta=0$ after the residue along $\xi=0$, and also
the residue along $\xi=0$ after the one along $\eta=0$.  Hence it kills
$\ker r_a$ and $\ker r_b$.

For the second inclusion, first vary only $B_e$.  The space $Q_{H,0}$ does
not depend on $B_e$, and the inclusion allowing poles along $\Xi$ is
horizontal at exponent zero, so $\ker R_B$ is a constant subspace on a
connected open set of generic $B_e$.  Next, on $\Sigma$ consider the
one-parameter family of numerators
\[
   h_s=(c^{\mathsf T}y_i)(f^{\mathsf T}y_j)+s\,y_i^{\mathsf T}B'y_j
\]
with $c,f,B'$ generic.  The construction of
Subsections~\ref{app:res-node}--\ref{app:res-lattice} applies on $\Sigma$ to
this family: the legs are restricted to hyperplanes, the two linear systems
and the bilinear system are base-point free and transverse to all strata,
the orders are $\pm1$, the complements are affine, and the local
computation of Lemma~\ref{lem:res-node} does not depend on the dimension
of the legs.  Hence the exponent-zero cohomology is locally free over the
$s$-line up to $s=0$, where it has a quotient onto the model in which $h_0$
is cut into the two linear numerators $c^{\mathsf T}y_i$ and
$f^{\mathsf T}y_j$.  Double residues have no pole along the moving
numerator, so pulled back constantly in $s$ they lie in this lattice and
commute with the exponent-zero differential.  For $x\in\ker R_B$ the
resulting section vanishes at generic $s\ne0$, where $h_s$ is a generic
bilinear form, hence vanishes identically by local freeness.  At $s=0$ its
image in the cut quotient is $\pm Tx$.  Thus $Tx=0$.
\end{proof}

For $q=2$ both inclusions in Lemma~\ref{lem:res-squeeze} can be checked
directly since $\Xi=\varnothing$; the multi-state case needs the constancy
of $\ker R_B$ in $B_e$, not only a comparison of ranks.

\subsection{Proof of Theorem~\ref{thm:resonance}}\label{app:res-proof}

\paragraph{The kernel of the exponent-zero residue.}
Apply Lemma~\ref{lem:res-iterated} to the composite $T$.  If $e$ is not a
bridge, both leaves lie in the connected graph $H$; the first residue kills
exactly $\mathbb Ce_{H,0}$, and after it $H$ carries a mark, so the second
residue is injective.  Thus $\ker T=\mathbb Ce_{H,0}$.  This line lies in
$\ker r_a$, because the denominator class has a representative without pole
along the leaf numerator.  By Lemma~\ref{lem:res-squeeze},
\[
   \ker\mathcal N_e=\mathbb Ce_{H,0},\qquad
   \operatorname{rank}\mathcal N_e=N_q(H)-1 .
\]
If $e$ is a bridge, each of $H_1,H_2$ carries one unmarked leaf, and
Lemma~\ref{lem:res-iterated} gives
$\ker T=\mathbb Ce_{H_1,0}\otimes Q_{H_2,0}+Q_{H_1,0}\otimes\mathbb
Ce_{H_2,0}$.  The first summand lies in $\ker r_a$ and the second in
$\ker r_b$, so Lemma~\ref{lem:res-squeeze} again gives equality, and
\[
  \operatorname{rank}\mathcal N_e=N_q(H_1)N_q(H_2)-N_q(H_1)-N_q(H_2)+1
  =\big(N_q(H_1)-1\big)\big(N_q(H_2)-1\big),
\]
the one-dimensional overlap of the two summands being counted once.
Lemma~\ref{lem:res-transpose} now gives part (1) and both ranks.

\paragraph{The image at every positive integer.}
By Lemma~\ref{lem:res-transpose} the image is the annihilator of
$\ker\mathcal N_e$ under $P_M$.  Pairing with $e_{H,0}$ gives a nonzero
multiple of $\ell^H_M$ by \eqref{eq:model-reading} and the comparison
of the cut with $H$ (Proposition~\ref{prop:per-family-comparison}).
Thus the annihilator for a non-bridge is $\ker\ell^H_M$.  For a bridge
both the pairing and the shifts factor over the two components, up to
a common sign for the pairing.  Annihilating the first summand imposes
the kernel condition on the first factor and annihilating the second
imposes it on the second factor.  Their intersection is
$\ker\ell^{H_1}_M\otimes\ker\ell^{H_2}_M$, as required.

\paragraph{The bridge case.}
For a bridge the inclusion of Lemma~\ref{lem:res-dual} only says
$\operatorname{im}\mathcal R_{e,M}\subseteq\ker(\ell^{H_1}_M\otimes
\ell^{H_2}_M)$, which is weaker than part (3); the tensor statement needs
the two summands of $\ker\mathcal N_e$ separately.  If both $H_1$ and $H_2$
contain a cycle, both kernels are nonzero, and the span of the partial
contractions $(\mathrm{id}\otimes\lambda)(\operatorname{im}\mathcal
R_{e,M})$ over $\lambda\in Q_{H_2,M}^\vee$ is $\ker\ell^{H_1}_M$, and
symmetrically.  If one side is a tree, its fibre is a line, its kernel is
zero and the image vanishes; the partial contraction then recovers nothing
about the other side, and we make no claim about it.

\begin{proof}[Proof of Corollary~\ref{cor:res-state-sum}]
By Proposition~\ref{prop:model-degree},
$N_q(J)=\sum_r\prod_w\mu_q(r_{e(i)}:i\in I_w)$ over labellings
$r:E(J)\to\{0,\ldots,q-1\}$, with $\mu_q$ and $F_I$ as in
\eqref{eq:model-local}.  The
all-zero labelling contributes $1$.  Hence $N_q(J)-1$ is the sum over
labellings not identically zero on $J$, the sum over $H$ factors over
components, and Theorem~\ref{thm:resonance} gives the formula.  An isolated
vertex admits no such labelling, consistent with $N_q=1$.

Every monomial of $F_I^l$ with $l\ge1$ involves at least two distinct
variables.  In a tree, a nonzero labelling has a vertex incident to exactly
one positively labelled edge, where the weight vanishes; so $N_q(J)=1$.  If
$J$ contains a cycle, the labellings equal to a constant $j\ge1$ on the
cycle and $0$ elsewhere have weight $1$, so $N_q(J)\ge q$.  Therefore, for a
non-bridge, $\mathcal R_{e,M}\ne0$ if and only if $H$ contains a cycle,
that is, $\nu(G)\ge2$; for a bridge, if and only if both sides contain a
cycle.  In both cases this is equivalent to $\nu(G)\ge2$ and
$e\in\operatorname{core}_2(G)$: a non-bridge lies on a cycle, and a bridge
survives in the $2$-core exactly when both sides contain cycles.  For
$q=2$, $\mu_2$ at $w$ is $d_S(w)-1$ for the set $S$ of selected edges when
$d_S(w)>0$, and $1$ otherwise.
\end{proof}

\begin{example}[Two cycles joined by a bridge]\label{ex:res-bridge}
Let $H_1,H_2$ be vertex-disjoint cycles, two parallel edges allowed, and
let $e$ join a vertex of each.  In the root frames of the two sides,
normalized so that the denominator classes are $\mathbf1_i=(1,\ldots,1)$,
the reading of side $i$ is $x\mapsto\sum_j\lambda_{i,j}x_j$, where
$\lambda_{i,j}$ are the eigenvalues of the transfer matrix of $H_i$.
Theorem~\ref{thm:resonance}(3) gives
$\operatorname{im}\mathcal R_{e,1}=W_1\otimes W_2$ with
$W_i=\{x:\sum_j\lambda_{i,j}x_j=0\}$, of rank $(q-1)^2$.  The partial
contractions recover each $W_i$, and the annihilator of $W_i$ normalized on
$\mathbf1_i$ has entries $\lambda_{i,j}/Z_{H_i}$.  For $q=2$ the rank is
$1$.
\end{example}

\begin{proof}[Proof of Remark~\ref{rem:res-ising}]
For $q=2$ every generic invertible matrix of a remaining edge is of Ising
form up to diagonal multipliers on both sides, which are absorbed into
vertex weights; the cross-ratio $W_{11}W_{22}/(W_{12}W_{21})$ is the
square of the ratio of diagonal to off-diagonal entries.  The endpoint
vectors of the weak edge are made $(1,1)$ by diagonal gauges; in the
subdivided presentation a diagonal change of $y$ paired with the inverse
change of $s$ preserves the denominators.  With independent fields this
covers a generic cut.  On the binary node both leaf variables are the point
$[1:-1]$, where $B_e=I$ takes the value $2$.  Hence $\Xi=\varnothing$,
we are in the unit chart of Lemma~\ref{lem:res-node}, and the local
computation, the concentration and the comparison of generic fibres apply
because $t$ is an independent Ising parameter.  The double residue and the
connecting isomorphism of Lemma~\ref{lem:res-double} are unchanged, and the
proof above goes through.
\end{proof}

\subsection{The quotient line and the normalized class}
\label{app:res-quotient}

\begin{proof}[Proof of Corollary~\ref{cor:res-ratios}]
Let $e$ be a non-bridge and $I=\operatorname{im}\mathcal R_{e,1}$.  By
Theorem~\ref{thm:resonance}, $I=\ker\ell^H_1$, so $\ell^H_1=\bar\ell\circ p$
for an isomorphism $\bar\ell$ of the line $Q_{H,1}/I$ with $\mathbb C$.  By
Proposition~\ref{prop:model-reading}, $\ell^H_1(E_j(1))=A_{j+1}(H)$.  Since
$Z_H=A_1(H)\ne0$, $pE_0(1)\ne0$, and
\[
  \frac{pE_j(1)}{pE_0(1)}=\frac{\bar\ell(pE_j(1))}{\bar\ell(pE_0(1))}
  =\frac{A_{j+1}(H)}{Z_H}.
\]
For a bridge with cycles on both sides, $Q_{H,1}=Q_{H_1,1}\otimes
Q_{H_2,1}$ and $I=\ker\ell^{H_1}_1\otimes\ker\ell^{H_2}_1$.  The span of
the partial contractions of $I$ with all linear forms on the opposite side
is $\ker\ell^{H_i}_1$, because the other kernel is nonzero; so each side
satisfies the non-bridge argument.  With $p=p_1\otimes p_2$, the kernel of
$p$ is $\ker\ell^{H_1}_1\otimes Q_{H_2,1}+Q_{H_1,1}\otimes\ker\ell^{H_2}_1$.
The function $R$ and the form $\Omega$ of $H$ are products, so $E_j(1)$ is
the exterior product of the classes of the two sides up to sign, and the
cover averages of a disjoint union are products.  This gives
\eqref{eq:res-ratio}.  If one side is a tree, the image is zero and
$Q_{H,1}/I$ is not a line; the construction does not apply.

For the limitation stated in Section~\ref{sec:res-quotient}, suppose only
$I\subseteq\ker\ell^H_1$ and $\ell^H_1(E_0(1))\ne0$ are imposed with
$\dim Q_{H,1}/I\ge2$.  The normalized readings compatible with these
conditions form an affine space of dimension $\dim(Q_{H,1}/I)-1$, so the
ratio of a class is determined by the linear condition only if the class
lies in $I+\mathbb CE_0(1)$.  If $H$ is connected, sufficiently many
consecutive classes $E_j(1)$ span $Q_{H,1}$ (Lemma~\ref{lem:per-lattice}),
so not all ratios can be determined in this way.  This does not exclude
recovery that uses further structure of the model.
\end{proof}

\paragraph{The normalized class.}
Let $X^\circ=\{\prod_fL_f\ne0\}$ be as in Section~\ref{subsec:model-covers}:
the product of the message spaces of $H$ before resolution with only the
denominators removed, where on each edge $s_i=W_fv_f$, $s_j=w_f$ and
$L_f=w_f^{\mathsf T}v_f$.

\begin{lemma}[Classes of regular functions]\label{lem:res-class}
Let $H$ be a model with generic weights and $g$ a regular function on
$X^\circ$.  The form $g\,\Omega/R$ defines a class
$C_g=[g\,\Omega/R]\in\mathcal U_1(H)=Q_{H,1}$, linear in $g$, with
\[
   \ell^H_1(C_g)=\int_\Gamma g\,\Omega .
\]
In particular $\ell^H_1(C_1)=1$ and $E_j(1)=\Pi(1+j)^bC_{R^{1+j}}$ for
$j\ge0$.  If $H=G-e$ for a non-bridge $e$ and $p$ is the quotient of
Section~\ref{sec:res-quotient}, then $pC_g/pC_1=\int_\Gamma g\,\Omega$.
\end{lemma}

\begin{proof}
Consider the exponent-one logarithmic complex on the resolution in which
arbitrary poles along the denominators are allowed.  It computes the same
hypercohomology as the complex of Definition~\ref{def:model-family} at
$z=1$: when the negative twist is removed and further poles are added one
step at a time, the normal contraction that kills the quotient has
coefficient $-1-i\ne0$, $i\ge0$.  The form $g\,\Omega$ is a regular
top-degree form outside the denominators, and the numerators, including
the exceptional divisors, are reduced normal crossings, so $g\,\Omega/R$
has at most logarithmic poles along the numerators.  It is therefore a
closed top-degree element and defines $C_g$.  Multiplying by $R$ at
exponent one and reading outside the denominators returns the pullback of
$g\,\Omega$.  The comparison of the relative class of the denominators
with the cycle $\Gamma$ of Proposition~\ref{prop:model-integral}, which
gives $\ell_M$ in Appendix~\ref{subsec:model-A-readings}, then gives
$\ell^H_1(C_g)=\int_\Gamma g\,\Omega$, and for products of components the
same holds for finite sums of pure tensors.  Since $\Pi(0)=1$ and
$R^{j}\Omega=R^{1+j}\Omega/R$, the formula for $E_j(1)$ follows from
\eqref{eq:model-marked}.  The last statement follows because $\ell^H_1$
factors through $p$ by Theorem~\ref{thm:resonance}.
\end{proof}

With $g=R$ we have $E_0(1)=\Pi(1)^bC_R$ and
$\Pi(1)^b\int_\Gamma R\,\Omega=Z_H$ (Proposition~\ref{prop:model-integral}),
which gives \eqref{eq:res-scale}.

\paragraph{A presentation of the reading by polynomials.}
For connected $H$ put $V=X^\circ$, $A=\Gamma(V,\mathcal O_V)$,
$F=\prod_v f_v$, $D=\prod_e L_e$ and $D^\vee=\prod_{e=ij}s_i^{\mathsf T}W_es_j$,
with $i,j$ the two legs in edge order.  Write $g\in A$ as $P/D^j$ by
clearing poles, so $P$ has degree $j$ in each leg.  For $M\ge1$ put
$\Phi_M(g)=[g\Omega]\in\mathcal U_M$.  As in Lemma~\ref{lem:res-class}
we may allow arbitrary denominator poles.  Shifting to exponent one
gives $C_{R^M g}$.  Thus with $m=M+j$,
\[
 \ell_M\Phi_M(g)=\int_\Gamma R^M g\,\Omega
 =\frac{\langle F^M P,(D^\vee)^m\rangle_{\rm ap}}
 {(m!)^{2b}\Pi(m)^b},\qquad
 \langle P,Q\rangle_{\rm ap}=\sum_\alpha\alpha!\,P_\alpha Q_\alpha ,
\]
where subscripts denote monomial coefficients.  Indeed, in each pair
of dual coordinates the sphere moment of $v^\alpha\bar v^\beta$ for
$|\alpha|=|\beta|=m$ is $\delta_{\alpha\beta}\alpha!/(m!\Pi(m))$ by
the symmetric projector in the proof of Proposition~\ref{prop:model-integral}.
The multinomial expansion gives the formula for identity matrices;
substituting $s_i=W_ev$ transposes this linear substitution in the
apolar pairing by the chain rule.  In particular the factor $\Pi(m)^b$
must be divided out for the unscaled class, even though it cancels for
the marked classes.

Suppose the numerator divisor already has simple normal crossings
on the original product $X$ and is reduced.  This holds for cycles by
nondegeneracy of the vertex bilinear forms, and for the binary graph
with three parallel edges: a singular point of a binary trivalent
vertex divisor would require two vanishing coordinates of each colour
on three legs.  Generic denominators are transverse to every stratum.
Thus Appendix~\ref{subsec:model-A-family} applies on $X$ itself,
giving fibres of dimension $N_q(H)$, since the open complement and
its simple critical points are unchanged.  Pullback to the resolution
is an isomorphism at $M\ge1$: its image contains all the marked classes
$E_j(M)$ for $j\ge0$ (allow arbitrary denominator poles on both sides),
which span by Lemma~\ref{lem:per-lattice}.  This also identifies
$\mathcal U_M$ with $H^d(V,Z_+)$ for $Z_+=\{R=0\}\subset V$.
Then $\Phi_M$ induces
the vector space isomorphism
\[
 A\big/\{\operatorname{div}_\Omega\xi+M\,\xi(R)/R:
        \xi\in\operatorname{Der}_{\mathbb C}(A),\ \xi(R)\in RA\}
 \ \simeq\ \mathcal U_M .
\]
Indeed, on $V$ the complex with logarithmic poles along $Z_+$ and
differential $d+(M+1)d\log R\wedge$ maps by multiplication by
$R^{M+1}$ to $\Omega^\bullet_V(\log Z_+)(-Z_+)$.
This is a quasi-isomorphism: along each component the quotients for
successive orders $k=1,\ldots,M$ contract with coefficient $k$.
The relative complex computes the indicated pair, as at exponent one
in Appendix~\ref{subsec:model-A-family} (equivalently, compactify by
the original product, where the generic denominators are transverse,
and allow arbitrary denominator poles).
By affineness, global sections suffice.  The last two spaces of
global forms in the twisted complex consist of
$\iota_\xi(\Omega/R)$ for these tangent fields and $g\Omega/R$ for
$g\in A$.  The twisted differential gives exactly the displayed
relations, and $R^{M+1}(g\Omega/R)=R^M g\Omega$ as required.

Under the relative comparison with $H^d(V,Z_+)$ the reading forgets
the boundary and integrates over $\Gamma$.  Each edge factor of $V$
is an affine-space bundle over $\mathbb P^n$ with the corresponding
factor of $\Gamma$ as a continuous section.  Hence $H^d(V)$ is a line
detected by $\Gamma$.  The exact sequence of the pair identifies
$\ker\ell_M$ with the image of $H^{d-1}(Z_+)$ under the connecting
map.  In the non-bridge case this is precisely the resonance image
by Theorem~\ref{thm:resonance}.  Quotienting by all ordinary exact
forms on $V$ would lose this image.

\paragraph{Independence of $C_1$ and $E_0(1)$.}
Suppose first that $H$ is unicyclic.  Write
$\det(I-uT)=\sum_{i=0}^q d_i u^i$, so $d_0=1$ and $d_q\ne0$.
By~\eqref{eq:thr-unicyclic} the averages satisfy the resulting
constant-coefficient recurrence.  Lemma~\ref{lem:per-separation}
therefore gives $\sum_{i=0}^q d_i E_{j+q-i}=0$ as rational sections
for every $j\ge0$.  Shifting by the generically invertible $S_{z-1}$
gives the relation for $j=-1$ as well.  At $M\ge1$ all these sections
are regular, including $E_{-1}$ by the denominator-pole argument of
Lemma~\ref{lem:res-class}.  Any $q$ consecutive classes starting at
$j\ge-1$ span all later classes, hence form a basis by
Lemma~\ref{lem:per-lattice} and $N_q(H)=q$.  This proves independence
of $C_1=E_{-1}(1)$ and $E_0(1)$, and of $E_0(1)$ and $E_1(1)$.
In particular, for a binary two-edge cycle obtained by cutting the
third edge of a theta graph, the resonance image is the line spanned by
$A_{M+1}E_0(M)-A_M E_1(M)$.

For a general connected $H$ with a cycle, keep a spanning
subgraph with exactly one cycle and degenerate the other edges to rank one
in the subdivided presentation.  For $j=-1,0,1$ the forms $R^j\Omega$
lie in the relative lattice \eqref{eq:res-M}: for $j=0,1$ they have no
poles other than the denominators, and for $j=-1$ each nodal block has the
local numerator once in the denominator, where the exterior condition in
\eqref{eq:res-M} holds automatically in top degree.  The comparison of
poles along the denominators is in coordinates separate from the nodes and
commutes with the cut.  Specializing and passing to the quotient gives the
same classes for the cut model with leaves, and absorbing the leaves gives
the single-cycle case, where the classes are independent; hence they are
independent at generic points.  If $H$ is a tree, $Q_{H,1}$ is a line and
no resonance is needed to read ratios.

\section{Scalar periods and normalization}\label{app:periods}

Throughout this appendix $H$ is a finite connected loopless multigraph,
parallel edges are distinct factors, and every vertex carries the same
number $q\ge2$ of states.  We write $n=q-1$, $b=|E(H)|$, $B_0=nb$ and
$d=2B_0$.  The weights (vertex weights and edge matrices) are independent
coordinates on an affine space $\mathcal W=\mathcal W_H$, and $K=\mathbb
C(\mathcal W)$ is its function field.  For $m\ge0$ let $A_m$ be the average
partition function of labelled $m$-sheeted covers with independent uniform
permutations on the edges, so that $A_0=1$ and $A_1=Z=Z_H$, and let
$A(u)=\sum_{m\ge0}A_mu^m$.  Put $\Pi(z)=\binom{z+n}{n}$.
If $b=0$, then $H$ is a single vertex, $X$ is a point, $A_m=Z^m$ and
every statement below is trivial; we therefore assume $b\ge1$, so that
$B_0\ge1$.

\paragraph{Input from Section~\ref{sec:model}.}  We use the following
statements, proved in Appendix~\ref{app:foundations}, for weights in a
nonempty Zariski open set $\mathcal W^{\rm gen}\subset\mathcal W$.
\begin{itemize}
\item The integral representation
\eqref{eq:model-integral} of Proposition~\ref{prop:model-integral}, with
the product $X$ of projective spaces, the function $R$ of
\eqref{eq:model-R}, the form $\Omega$ and the cycle $\Gamma\subset
X^\circ=\{\prod_eL_e\ne0\}$ of \eqref{eq:model-Omega}.  For integers
$m\ge0$ it is the representation of~\cite[Prop.~90]{HuangThesis}
and~\cite[Thm.~42]{HV}.
\item Proposition~\ref{prop:model-critical}: the admissible roots are the
critical points of $R$ on $U$, they are simple, their Bethe values $c_p$
are nonzero and distinct, and the incidence variety is irreducible; the
resolution $\pi:Y\to X$, an isomorphism over $U$, with simple normal
crossing boundary $B=B_++B_-$ ($B_+$ over the numerators, $B_-$ over the
denominators) and local form $R=g\prod_iz_i^{\pm1}$
(Appendix~\ref{subsec:model-A-resolution}).  The centres of the
resolution do not depend on the weights, and the boundary is simple normal
crossing in families over $\mathcal W^{\rm gen}$.  We put
$Y^\circ=Y\setminus B_-=\pi^{-1}(X^\circ)$; on it $R$ is regular and
$\Omega$ is a regular $d$-form.  The number of roots is $N=N_q(H)$
(Proposition~\ref{prop:model-degree}).
\item The bundle $\mathcal U$ of rank $N$ on $\mathbb P^1_z$ and its
splitting $\mathcal U\simeq\bigoplus_i\mathcal O(k_i)$ with $|k_i|\le
B_0$, $\sum_ik_i=0$, and the Koszul fibre
$\mathcal U_\infty\simeq\mathbb C^{\mathcal P}$
(Proposition~\ref{prop:model-lattice}).  The filtration $F$ is by
subbundles, and $F^{B_0+j}\mathcal U$ is the sum of the summands of degree
at least $j$, that is, the subbundle generated by the global sections of
$\mathcal U(-j)$; the quotient $\operatorname{gr}^{B_0}_F\mathcal U$ is a
trivial bundle.
\item The pairing $\mathcal B$ of \eqref{eq:model-pairing}, a perfect
pairing $\iota^*\mathcal U\otimes\mathcal U\to\mathcal O$ at every point of
$\mathbb P^1_z$ with $\iota(z)=1-z$, horizontal for the weight connection
$\nabla$ and compatible with the shift, \eqref{eq:model-pairing-shift}; and
the identity
$\det\operatorname{Hess}\log R(p)=(-1)^{B_0}\Delta_p$
(Proposition~\ref{prop:model-duality}).
\item The shift $S_z:\mathcal U_{z+1}\to\mathcal U_z$, regular and
invertible at every finite $z\ne0$ and at $\infty$ with
$S_\infty=\operatorname{diag}(c_p)$, commuting with $\nabla$
(Proposition~\ref{prop:model-shift}); the marked sections
$E_j(z)=\Pi(z+j)^b[R^j\Omega]$, $j\in\mathbb Z$, with
$E_{j+1}(z)=S_zE_j(z+1)$.
\item The denominator class $e_0\in F^{B_0}\mathcal U_0$, horizontal, and
the global sections $e$ of $F^{B_0}\mathcal U$ with $e(0)=e_0$ and image
$\alpha$ in $\operatorname{gr}^{B_0}_F$
(Proposition~\ref{prop:model-denominator}).
\item The readings $\ell_M=\ell_1\circ S_1\cdots S_{M-1}$,
$\ell_1=(-1)^{B_0}\mathcal B_1(e_0,-)$, which are horizontal and satisfy
\begin{equation}\label{eq:per-reading}
  \ell_M\big(E_j(M)\big)=A_{M+j}\qquad(j\ge0,\ M\ge1),
\end{equation}
and $\ell_1(e(1))=Z$ for every $e$ as above
(Proposition~\ref{prop:model-reading}).
\item For $j\ge0$: the section $E_j$ is regular at $z=\infty$, its finite
poles lie in $\{0,-1,\dots,-j\}$ with order at most $b$, its value at
$\infty$ is $(\gamma_pc_p^j)_p$ with $\gamma_p=(n!)^{-b}$, and on a
finite \'etale cover labelling the roots the connection is
$\nabla=d_w+z\operatorname{diag}(d_w\log c_p)+O(1)$
(Proposition~\ref{prop:model-infinity}).
\item A recurrence of width $N$ whose characteristic polynomial is a
constant multiple of $\chi_H(\lambda)=\prod_p(\lambda-c_p)$
(Proposition~\ref{prop:model-recurrence}), and the local periods
(Proposition~\ref{prop:model-periods}).
\item The finite wiring identities, Lemma~\ref{lem:model-wiring}.
\end{itemize}
A \emph{recurrence of width $r$} is a relation
$\sum_{j=0}^rp_j(m)A_{m+j}=0$ for all large $m$, with polynomial
coefficients and $p_0p_r\ne0$.  If $\deg p_j\le a$ for all $j$ with
equality for some $j$, its characteristic polynomial is
$\chi(X)=\sum_j[m^a]p_j\,X^j$.

\subsection{Transport and minimal width}\label{subsec:per-transport}

This subsection proves that every Bethe value is visible as a singularity
of the cover generating function, and that the width of
Proposition~\ref{prop:model-recurrence} is minimal.

\begin{proposition}\label{prop:per-visibility}
Let $w\in\mathcal W^{\rm gen}$.
\begin{enumerate}
\item[(a)] Continue the germ of $A(u)$ at $u=0$ along any path in
$\mathbb C$ avoiding $0$ and the points $1/c_p$ in its interior.  The
finite nonzero points at which some continuation is singular are exactly
the $N$ distinct points $1/c_p$.  Along each path ending near $1/c_p$
\begin{equation}\label{eq:per-local-form}
  A(u)=\frac{k\,C_p}{1-uc_p}+H_1(u)\log(1-uc_p)+H_0(u),
  \qquad k\in\mathbb Z,\quad C_p^2=\frac1{\Delta_p},
\end{equation}
with $H_0,H_1$ holomorphic near $1/c_p$.  The integer $k$ and the
sign of $C_p$ depend on the path.  For each $p$ there is a path with
$|k|=1$.
\item[(b)] The minimal width of a recurrence for $(A_m)$ with polynomial
coefficients is $N$.  A minimal recurrence is unique up to shifts and
multiplication by rational functions of $m$, and its characteristic
polynomial is a constant multiple of $\chi_H$.
\item[(c)] If $w$ is moreover positive real, then there is a unique root
$p_*$ with $c_{p_*}=\max_pc_p>0$ among the positive roots, it is the unique
maximizer of the Bethe free energy on the local polytope, and
\begin{equation}\label{eq:per-positive}
  A_m=c_{p_*}^m\,\Delta_{p_*}^{-1/2}\big(1+O(m^{-1})\big),
\end{equation}
with the positive square root.
\end{enumerate}
\end{proposition}

The proof occupies the rest of this subsection.  The topological input is
the local triviality of $R$ away from its critical values, Poincar\'e--Lefschetz
duality~\cite[Thm.~3.43]{Hatcher}, the Morse lemma~\cite[\S2.2]{Nicolaescu},
and semialgebraic chains~\cite[Prop.~2.3]{HLTV}.

\begin{lemma}[Transport of fibres]\label{lem:per-transport}
Let $w\in\mathcal W^{\rm gen}$ and let $\gamma:[0,1]\to\mathbb
C\setminus(\{0\}\cup\{c_p\})$ be a path.  There is an isotopy $\phi_\tau$ of
$X^\circ$ with $\phi_\tau(R^{-1}(\gamma(0)))=R^{-1}(\gamma(\tau))$, supported in
an arbitrarily small neighbourhood of $\bigcup_\tau R^{-1}(\gamma(\tau))$.  The
same holds for a path of pairs $(w_\tau,t_\tau)$ with $w_\tau\in\mathcal W^{\rm
gen}$ and $t_\tau\notin\{0\}\cup\{c_p(w_\tau)\}$, the isotopy now acting on the
family of spaces $X^\circ$ over the path.  If $t_\tau$ stays near one value
$c_p(w_\tau)$, the isotopy can be chosen to preserve a small Morse ball around
$p$ and to be tangent to its boundary sphere.
\end{lemma}

\begin{proof}
Work on $Y^\circ$; over $U$ the morphism $\pi$ is an isomorphism, so an
isotopy of $Y^\circ$ preserving the fibres of $R$ near $R=t_\tau$ and equal
to the identity near $R=0$ descends.  We build a vector field $V$ with
$dR(V)=\dot t_\tau$ on a neighbourhood of $R^{-1}(t_\tau)$.  In the interior of
$Y^\circ$ away from critical points, $R$ is a submersion and $V$ is a
horizontal lift.  Near a boundary point use the local form of
Proposition~\ref{prop:model-critical}: $R=g\prod_ix_i^{\epsilon_i}$
with $\epsilon_i=\pm1$, so $x_1\partial_{x_1}\log R=\epsilon_1+O(x_1)$.  The
vector field $\epsilon_1(\dot t_\tau/t_\tau)\,x_1\partial_{x_1}$, read as a real
vector field, has $d\log R(V)=\dot t_\tau/t_\tau+O(x_1)$, and the error is
removed by a bounded correction in the same logarithmic direction.  Its
coefficients in logarithmic coordinates are bounded on compact annuli of
values.  Gluing by a partition of unity gives $V$ with $d\log|x_i|(V)$
bounded for every boundary equation $x_i$, so the flow exists for all
$\tau\in[0,1]$ and does not reach $B$ in finite time.  Multiplying
$V$ by a cut-off equal to $1$ near $R=t_\tau$ gives the support statement.
Near a critical point we use the Morse coordinates $\log(R/c_p)=-\sum
y_i^2/2$~\cite[\S2.2]{Nicolaescu}; small coordinate spheres are transverse
to the nearby fibres, and on the sphere we lift with a field tangent to the
sphere.

When the weights move, first absorb the change of each colour weight into
an inverse rescaling of one leg, so that every vertex numerator $f_v$ is
fixed.  On each stratum given by vanishing of coordinates $s_{ia}$ and by
$f_v=0$ or $f_v\ne0$, the rescalings of homogeneous coordinates that keep
$f_v$ constant span the tangent space of the stratum: if $f_v\ne0$ the
rescalings are free; if $f_v=0$ and some monomial survives, one rescaling
has nonzero derivative of $f_v$ and corrects the others; if all monomials
vanish, pair the rescaling of a nonzero component with the inverse
rescaling of a zero component of the same colour.  Since the denominators
are transverse to every stratum on $\mathcal W^{\rm gen}$, these fields
compensate the motion of all local equations of $B_-$ at the given point.
Each of these fields is a combination, with smooth complex coefficients,
of the holomorphic fields generated by rescaling single coordinates; these
preserve all centres of the resolution and lift to $Y$
(Appendix~\ref{subsec:model-A-resolution}, item~3), so the combinations
lift with the pulled-back coefficients.  They are glued by a partition of unity into a field preserving the whole
boundary with bounded logarithmic velocities, and the vertical field of the
first paragraph is added near $R=t_\tau$.  Over $U$ the resolution is an
isomorphism and near $R=0$ in $X^\circ$ the vertical correction vanishes.
\end{proof}

Consequently, for $|t|$ larger than $\max_\Gamma|R|$ the class of $\Gamma$
in $H_d(X^\circ\setminus R^{-1}(t))$ can be transported along any path of
regular values, and $t=1/u$ gives the continuation
\[
  A(u)=\Pi(\theta)^b\int_{\Gamma_t}\frac{\Omega}{1-uR},\qquad
  \theta=u\partial_u,
\]
where $\Gamma_t$ is the transported cycle; the integrand is a closed
holomorphic $d$-form, so the integral depends only on the class.  In
particular every finite nonzero singularity of every branch lies in
$\{1/c_p\}$.

\begin{lemma}[Local integer]\label{lem:per-local}
Let $c=c_p$, let $Q_p$ be a small closed Morse ball with
$R=c\exp(-\sum y_i^2/2)$, and let $t_0$ be close to $c$ with $t_0/c>1$
real.  Then
\[
 H_d\big(Q_p\setminus R^{-1}(t_0),\,\partial Q_p\setminus R^{-1}(t_0);\mathbb Z\big)
 \simeq H^d\big(Q_p,Q_p\cap R^{-1}(t_0);\mathbb Z\big)\simeq\mathbb Z,
\]
generated by the real disc $D_p=Q_p\cap\mathbb R^d$.  Any cycle obtained by
transport to $t_0$ is homologous in $X^\circ\setminus R^{-1}(t_0)$ to
$kD_p$ plus a chain supported outside $Q_p$, with $k\in\mathbb
Z$, and the continuation of $A$ along the extended path has the form
\eqref{eq:per-local-form} with this $k$ and
$C_p=(2\pi)^{B_0}g(0)/(n!)^b$, where $\Omega=g(y)\,dy_1\wedge\cdots\wedge
dy_d$.  If $k=0$ the branch is holomorphic at $1/c$.
\end{lemma}

\begin{proof}
The first isomorphism is Poincar\'e--Lefschetz
duality~\cite[Thm.~3.43]{Hatcher} after removing a thin tube around the
fibre and retracting the tube onto it.  For the second, the nonzero
fibre of the quadratic form retracts onto a real sphere $S^{d-1}$: writing
$y=a+\mathrm ib'$ the fibre is $a\perp b'$, $|b'|^2-|a|^2=2\log(t_0/c)>0$,
and $a$ contracts to $0$.  The disc in the imaginary plane bounding that
sphere generates $H_d(Q_p,Q_p\cap R^{-1}(t_0))$ and meets $D_p$ transversally
in the single point $0$, so $D_p$ generates.  Represent the transported
cycle by a semialgebraic chain transverse to $\partial
Q_p$~\cite[Prop.~2.3]{HLTV}; its part in $Q_p$ is a relative cycle,
hence homologous to $kD_p$, and the difference of relative
boundaries is absorbed in the outer chain.  The boundary of $D_p$ on the
sphere meets no fibre over a small disc around $c$, so by
Lemma~\ref{lem:per-transport}, applied with the identity near
$\partial D_p$, the outer chain can be moved from $t_0$ to $c$ while
avoiding $R^{-1}(c)$.  Its contribution is therefore holomorphic near
$u=1/c$, and the singular part comes from $k\int_{D_p}$.

Put $z=1-uc$.  Averaging over spheres kills the odd part of $g$, and with
$x=1-\exp(-|y|^2/2)$,
\[
 \int_{D_p}\frac{\Omega}{1-uR}=\int_0^{x_0}
 \frac{x^{B_0-1}h(x)}{z+(1-z)x}\,dx,\qquad
 h(0)=\frac{(2\pi)^{B_0}}{(B_0-1)!}\,g(0),
\]
with $h$ holomorphic.  Subtracting the value of the numerator at
$x=-z/(1-z)$ shows that the singular part is
$-(-z)^{B_0-1}(1-z)^{-B_0}h(-z/(1-z))\log z$ plus a holomorphic function.
The operator $\Pi(\theta)^b$ has leading term $(n!)^{-b}\theta^{B_0}$ with
$\theta=-(1-z)\partial_z$, and
$\theta^{B_0}=(-1)^{B_0}(1-z)^{B_0}\partial_z^{B_0}$ plus terms with at most
$B_0-1$ derivatives.  Applied to $F(z)z^{B_0-1}\log z$ with $F$
holomorphic, a pole arises only from $\partial_z^{B_0}$ falling entirely on
$z^{B_0-1}\log z$, which gives $(B_0-1)!\,F(0)/z$; every other term is a
holomorphic function times $\log z$ plus a holomorphic function.  The
singular part above has $F(0)=(-1)^{B_0}h(0)$, so the two signs
$(-1)^{B_0}$ cancel and the pole is $C_p/z=C_p/(1-uc)$ with
$C_p=(2\pi)^{B_0}g(0)/(n!)^b$, together with a logarithmic term and a
holomorphic remainder.  Writing $\log(uc-1)$ instead of $\log z$ changes
$H_0$ only, and the coefficient $H_1$ of the logarithm is not used below.
This is also the constant of Proposition~\ref{prop:model-periods}:
$\Pi(M)^b=M^{B_0}(n!)^{-b}(1+O(M^{-1}))$ and
$\int_{\mathbb R^d}e^{-M|y|^2/2}dy=(2\pi/M)^{B_0}$, so Laplace's method gives
$\Pi(M)^b\int_{D_p}R^M\Omega=c^MC_p(1+O(M^{-1}))$.  Finally, in Morse
coordinates $\operatorname{Hess}\log R=-I$ and $d=2B_0$ is even, so
$g(0)^2=\omega^2/\det\operatorname{Hess}\log R$ where $\omega$ is the
coefficient of $\Omega$ in the coordinates of
Proposition~\ref{prop:model-duality}(2), centred at $p$.  By
\eqref{eq:model-Omega}, $\omega=\pm(n!/(2\pi\mathrm i)^n)^b$ there (the sign
depends on the order of the coordinates), so
$(2\pi)^{2B_0}\omega^2/(n!)^{2b}=(\mathrm i^{2})^{-B_0}=(-1)^{B_0}$, and
with $\det\operatorname{Hess}\log R=(-1)^{B_0}\Delta_p$ this gives
$C_p^2=(-1)^{B_0}/\det\operatorname{Hess}\log R=1/\Delta_p$.
\end{proof}

\begin{lemma}[Positive weights]\label{lem:per-positive}
Let $w\in\mathcal W^{\rm gen}$ be positive real.  Then all maximizers of the
Bethe free energy $\Phi$ on the local polytope $\mathcal L$ lie in the
interior, there is exactly one maximizer, it is a positive BP fixed point
$p_*$ with $e^{\Phi(p_*)}=c_{p_*}$, and \eqref{eq:per-positive} holds.
\end{lemma}

\begin{proof}
Write the local polytope in the coordinates consisting of the first $n$
probabilities at each vertex and the upper-left $n\times n$ cells at each
edge; it has nonempty interior in $\mathbb R^{D_0}$, $D_0=n|V(H)|+n^2b$.
The types of an $m$-sheeted configuration are exactly the points of
$m^{-1}\mathbb Z^{D_0}\cap\mathcal L$, because for consistent integer tables
a matching of endpoint sheets exists edge by edge.  Counting the
configurations of each type and the matchings producing it, the
contribution of a type with count tables $n_v,n_e$ to $A_m$ is the
Boltzmann monomial times
\[
 \prod_v\frac{m!}{\prod_an_{v,a}!}\prod_{e=vw}
 \frac{\prod_an_{v,a}!\prod_{a'}n_{w,a'}!}{m!\prod_{a,a'}n_{e,aa'}!},
\]
whose logarithm is $m\Phi+O(\log(m+1))$ uniformly.

\emph{Interior maxima.}  If a vertex marginal has a zero entry, replace
each spin independently by a uniform state with probability $\epsilon$,
applied consistently to vertex and edge tables.  Vertex entropies do not
decrease and the one with a zero entry increases by at least
$c\epsilon\log(1/\epsilon)-O(\epsilon)$; edge mutual informations do not
increase by data processing; energies change by $O(\epsilon)$.  If all
vertex marginals are positive but an edge table has a zero cell, mix only
that table with the product of its marginals.  Hence all maximizers lie in
a compact subset of the interior.

\emph{Stationarity.}  At an interior maximizer, Lagrange multipliers for
the marginal constraints give $b_e(a,a')\propto W_e(a,a')g_i(a)g_j(a')$ and
$\prod_{i\in I_v}g_i\propto\phi_vb_v^{d_v-1}$, whence
$b_v\propto\phi_v\prod_is_i$ with $g_is_i\propto b_v$; these are the BP
equations, and substituting gives $e^\Phi=R$.  Since the values $c_p$ are
distinct and all maximizers have the same value, the maximizer $p_*$ is
unique.

\emph{Nondegeneracy.}  Let $C_v$ be the covariance of the first $n$
indicator functions at $v$, $C_e$ the joint covariance of the indicators
at both ends of $e$, $D_e=\operatorname{diag}(C_v,C_w)$,
$\widehat C_e=D_e^{-1/2}C_eD_e^{-1/2}$, $\widehat C=\bigoplus_e\widehat C_e$,
$D_V=\bigoplus_vC_v$, and let $A_0$ copy vertex vectors to the legs.  Let
$H_\Phi$ be the Schur complement of the negative Hessian of $\Phi$
obtained by eliminating the free edge cells.  The Hessian of an edge
negative entropy in these coordinates is the inverse covariance, so
$D_V^{1/2}H_\Phi D_V^{1/2}=I-A_0^{\mathsf T}A_0+A_0^{\mathsf
T}\widehat C^{-1}A_0$.  In log-ratio coordinates scaled by $C_v^{1/2}$ the
BP Jacobian is $J_p=(\widehat C-I)(A_0A_0^{\mathsf T}-I)$, and the matrix
determinant lemma gives
\begin{equation}\label{eq:per-hessian}
 \Delta_p=\det\widehat C\,\det\big(D_V^{1/2}H_\Phi D_V^{1/2}\big)
 =\det H_\Phi\,\frac{\prod_e\det C_e}{\prod_v(\det C_v)^{d_v-1}} .
\end{equation}
Since $\Delta_{p_*}\ne0$ by Proposition~\ref{prop:model-duality}, the negative Hessian at the maximizer is
positive definite.

\emph{Asymptotics.}  Take a smooth cut-off equal to $1$ near $p_*$ and
supported in a compact subset of the interior.  Outside, the types
contribute $O(e^{m(\Phi(p_*)-\eta)})$ for some $\eta>0$, since there are
$O((m+1)^{D_0})$ types.  Inside, Stirling's formula applies uniformly and
gives amplitudes $m^{-D_0/2}e^{-mf}(g_0+m^{-1}g_1+\cdots)$ with
$f=\Phi(p_*)-\Phi\ge0$.  By Poisson summation the lattice sum of a smooth
compactly supported amplitude differs from $m^{D_0}$ times its integral by
$O(m^{-k})$ for every $k$.  Indeed, $|\nabla f|\le C\sqrt f$ near
the maximizer, so the $L^1$ norm of a derivative of order $j$ of each
cut-off term is $O(m^{-D_0+j/2})$ by Gaussian scaling.  Integrating by
parts $j$ times at frequency $m\xi$, $\xi\ne0$, gives a contribution
$O(m^{-j/2}|\xi|^{-j})$ including the factor $m^{D_0}$.  Take
$j>\max(D_0,2k)$ and sum.  Stirling's
formula $k!=\sqrt{2\pi k}\,(k/e)^k(1+O(k^{-1}))$ gives
\[
 g_0(p_*)=(2\pi)^{-D_0/2}\Big(\prod_v(\det C_v)^{d_v-1}\Big/
 \prod_e\prod_{a,a'}b_e(a,a')\Big)^{1/2},
\]
where $d_v$ is the degree of $v$ (parallel edges counted separately) and
$\det C_v=\prod_ab_v(a)$; each vertex contributes $(2\pi m)^{-n/2}$ and each
edge $(2\pi m)^{-n^2/2}$.  Laplace's method at the nondegenerate maximum in
the coordinates above, which identify the types with the full lattice
$m^{-1}\mathbb Z^{D_0}$, multiplies by
$m^{D_0}(2\pi/m)^{D_0/2}\det(\text{full Hessian})^{-1/2}$, where the
Hessian is that of $-\Phi$.  The powers of $m$ and $2\pi$ cancel, and
$A_mc_{p_*}^{-m}=a_*(1+O(m^{-1}))$ with
$a_*^2=\prod_v(\det C_v)^{d_v-1}\big/\big(\prod_e\prod_{a,a'}b_e(a,a')\cdot
\det(\text{full Hessian})\big)$.  The principal minor of the eliminated
free cells is $\det C_e/\prod_{a,a'}b_e(a,a')$, so by
\eqref{eq:per-hessian} $a_*^2=1/\Delta_{p_*}$ and $a_*>0$.
\end{proof}

\begin{proof}[Proof of Proposition~\ref{prop:per-visibility}]
(c) is Lemma~\ref{lem:per-positive}; the largest positive value is
$c_{p_*}$ because $\Phi(p_*)$ is the global maximum.

(a) By Lemma~\ref{lem:per-transport}, finite nonzero singularities lie in
$\{1/c_p\}$, and Lemma~\ref{lem:per-local} gives the local form.  It
remains to find, for each $p$, a path with $|k|=1$.  First take
positive generic weights $w_+$ (the set $\mathcal W^{\rm gen}$ is Zariski
dense, hence meets the positive orthant).  By \eqref{eq:per-positive} the
series has radius $1/c_{p_*}$, and as $u\uparrow1/c_{p_*}$ along the real
axis $(1-uc_{p_*})A(u)\to\Delta_{p_*}^{-1/2}>0$, the weighted mean of a
convergent sequence.  If some other point $1/c_p$ lies on the segment
$(0,1/c_{p_*})$, the path detours around it inside the disc
$|u|<1/c_{p_*}$, where the principal branch is holomorphic; this does not
change the branch.  Comparing with \eqref{eq:per-local-form}, where
$(1-uc)H_1\log(1-uc)\to0$, gives $kC_{p_*}=\Delta_{p_*}^{-1/2}$ and
hence $|k|=1$ on this path.

Now let $(w,p)$ be arbitrary with $w\in\mathcal W^{\rm gen}$.  The
incidence variety of Proposition~\ref{prop:model-critical} is irreducible, so its
part over $\mathcal W^{\rm gen}$, a nonempty Zariski open subset, is
path-connected in the complex topology; choose a path from $(w_+,p_*)$ to
$(w,p)$ inside it.  Along this compact path the values $|c_{p'}(w_\tau)|$
of all roots are bounded, and so is $\max_\Gamma|R|$.  Move the
plane of values $t=1/u$ along it: keep $0$ and a neighbourhood of
$\infty$ fixed, chosen to contain no critical value $c_{p'}(w_\tau)$ for
any $\tau$, move each distinct critical value by a field supported in
small discs, and end with a short segment with $t/c_p>1$.  The starting
point $t$ is taken in that neighbourhood with $|t|$ larger than
$\max_\Gamma|R|$ along the whole path.  By
the parametric case of Lemma~\ref{lem:per-transport}, the classes on the
moving paths are carried continuously from $[\Gamma]$; pulled back to the
rectangle of (path parameter, weight parameter) the local system is
trivial.  The restriction to the relative group of
Lemma~\ref{lem:per-local} is compatible with this transport by excision,
since the isotopy preserves the Morse ball.  Hence $k$ is constant up
to the sign of the generator, and every $p$ has a path with $|k|=1$.
The resulting path lies in the value plane of the final model $w$; moving
the weights only proves its existence.

(b) Let $\sum_{j=0}^rp_j(m)A_{m+j}=0$ for $m\ge m_0$, with $\deg p_j\le a$
and characteristic polynomial $\chi\ne0$.  Multiplying by $u^{m+r}$ and
summing turns $m$ into the Euler operator $\theta$, so $A$ satisfies a
linear differential equation with polynomial inhomogeneity whose leading
coefficient is $u^{a+r}\chi(1/u)$.  Away from the zeros of this
coefficient every branch is holomorphic.  By (a) every $c_p$ is a root of
$\chi$, so $r\ge\deg\chi\ge N$.  The bound $N$ is attained by Proposition~\ref{prop:model-recurrence},
and then $\chi$ is a constant multiple of $\chi_H$.  Two minimal relations,
after shifting to the same range, can be combined to eliminate the top
shift; the result is a shorter relation, hence zero, so they are
proportional over $\mathbb C(m)$.
\end{proof}

\begin{remark}
On the generic open set every Bethe value appears as a singularity of
some branch, but not necessarily on the principal branch or with the
same integer on all branches.  Only the product $kC_p$ is intrinsic:
reversing the orientation of $D_p$ changes the signs of $k$ and of
$C_p$ together, and the sign of the generator in
Lemma~\ref{lem:per-local} is a matter of convention.  Part~(b), the
separation lemma below and the bound $L$ of
Proposition~\ref{prop:per-finite} use only that $k\ne0$ on some branch,
the orders of the poles of the marked classes and the splitting degrees;
they do not depend on these signs, on the branch of $\Delta_p^{1/2}$ or on
the coefficient $H_1$ of the logarithm.  Only part~(c) fixes a sign, by
positivity.  We make no statement about coalescence of
values, nonadmissible points or cancellations of connection coefficients at
special weights.
\end{remark}

\subsection{Comparison in families}\label{subsec:per-families}

Here the weights are indeterminates.  Sequences are compared after
forgetting finitely many initial terms, $z$ acts on a sequence as
multiplication by $m$, and $E$ is the forward shift.  The aim is
Proposition~\ref{prop:per-family-comparison}: the bundle, shifts,
connection, filtration, readings, pairing class and denominator class are
recovered from the family of cover averages and are therefore preserved by
reductions that preserve that family.

\begin{lemma}[Separation]\label{lem:per-separation}
Let $w\in\mathcal W^{\rm gen}$.  Every rational section $t$ of $\mathcal U$
can be written, outside finitely many $z$, as
$t(z)=\sum_{j=0}^{N-1}r_j(z)E_j(z)$ with $r_j\in\mathbb C(z)$, and then
\[
 b_M(t):=\ell_M\big(t(M)\big)=\sum_{j=0}^{N-1}r_j(M)A_{M+j}
\]
for all large $M$.  If $b_M(t)=0$ for all large $M$, then $t=0$.  The
sequence $b_M(t)$ satisfies a recurrence of finite width with polynomial
coefficients, and its ordinary generating function is D-finite.
\end{lemma}

\begin{proof}
At $\infty$ the values $E_j(\infty)=(\gamma_pc_p^j)_p$, $0\le j<N$, form an
invertible Vandermonde matrix times $\operatorname{diag}(\gamma_p)$ by
Proposition~\ref{prop:model-infinity},
so $E_0,\dots,E_{N-1}$ is a frame of $\mathcal U$ at the generic point of
$\mathbb P^1_z$.  The formula for $b_M(t)$ follows from
\eqref{eq:per-reading}.  If $b_M(t)=0$ for all large $M$ and $t\ne0$, the
coefficients give a relation of width at most $N-1$ with rational
coefficients; clearing denominators contradicts
Proposition~\ref{prop:per-visibility}(b).  The $N+1$ shifts $b_{M+k}(t)$,
$0\le k\le N$, are combinations of $A_{M},\dots,A_{M+2N-1}$ which, by the
recurrence of width $N$, reduce to $N$ consecutive terms, so they are
linearly dependent over $\mathbb C(M)$.  Multiplying such a recurrence by
$u^{M+r}$, summing and turning $M$ into $\theta$ gives a linear
differential equation up to a polynomial, which is removed by further
differentiation.
\end{proof}

Let $V$ be the $K(z)$-span of the shifts $E^ja$ of the sequence $a=(A_m)$.
By Lemma~\ref{lem:per-separation} applied at the generic point, the map
$E_j\mapsto E^ja$ extends to an isomorphism of $K(z)$-vector spaces from the
generic fibre of $\mathcal U$ onto $V$; for negative $j$ use the rational
isomorphisms $S_z$.  Thus the relations among the $E_j$ over $K(z)$ are
exactly the relations among the shifted sequences.

\begin{lemma}[Lattices from consecutive frames]\label{lem:per-lattice}
Over $\mathcal W^{\rm gen}$ the stalk of $\mathcal U$ at a point $t$ of
$\mathbb P^1_z$ is the free module spanned by
\begin{itemize}
\item $E_0,\dots,E_{N-1}$ if $t=\infty$;
\item $E_J,\dots,E_{J+N-1}$ for every sufficiently large $J$ if $t$ is
finite and not a nonpositive integer;
\item $E_J,\dots,E_{J+N-1}$ for every sufficiently negative $J$ if $t\in\{0,-1,-2,\dots\}$.
\end{itemize}
In particular $\mathcal U$, as a subsheaf of the constant sheaf $V$, is
determined by the sequence $(A_m)$ as a function of the weights, and so is
each subbundle $F^{B_0+j}\mathcal U$.
\end{lemma}

\begin{proof}
At $\infty$ this was shown in the proof of
Lemma~\ref{lem:per-separation}.  Let $T\subset\mathbb C$ be the finite set
where $E_0,\dots,E_{N-1}$ fail to be a frame.  If $t$ is not a
nonpositive integer and $J\ge0$ satisfies $t+J\notin T$, then
$E_{J+i}(t)=S_tS_{t+1}\cdots S_{t+J-1}E_i(t+J)$, and each $S_{t+k}$ is
regular and invertible because $t+k\ne0$.  If $t\le0$ is an integer and
$J<0$, then $E_{J+i}(t)=S_{t-1}^{-1}\cdots S_{t+J}^{-1}E_i(t+J)$, and the
indices $t-1,\dots,t+J$ are nonzero.  Since $T$ is finite, all
sufficiently large (resp.\ negative) $J$ qualify.  A rational section is
regular at every point if and only if it lies in each of these stalks, and
the global sections of $\mathcal U(-j)$ are obtained by imposing bounds on
poles at finite points and the order at $\infty$; they generate
$F^{B_0+j}\mathcal U$ by Proposition~\ref{prop:model-lattice}.
\end{proof}

\begin{lemma}[Connection]\label{lem:per-connection}
For a weight coordinate $w_i$ and $j\in\mathbb Z$, $\nabla_{\partial_i}E_j$
is the unique rational section whose readings are
$\ell_M((\nabla_{\partial_i}E_j)(M))=\partial_iA_{M+j}$ for all large $M$.
\end{lemma}

\begin{proof}
$\nabla_{\partial_i}E_j$ is a rational section, regular at large positive
integers, and $\ell_M$ is horizontal, so
$\ell_M((\nabla_{\partial_i}E_j)(M))=\partial_i\ell_M(E_j(M))=\partial_iA_{M+j}$
for large $M$.  Uniqueness is Lemma~\ref{lem:per-separation}, applied at a
generic point after clearing denominators.
\end{proof}

By Proposition~\ref{prop:model-duality}(1) the pairing $\mathcal B_z\colon
\mathcal U_{1-z}\otimes\mathcal U_z\to\mathbb C$ is perfect at every point of
$\mathbb P^1_z$, in particular at $z=0$, $z=1$ and at the positive integers,
and by \eqref{eq:model-pairing-shift}
\begin{equation}\label{eq:per-pairing-shift}
  \mathcal B_z(x,S_zy)=\mathcal B_{z+1}(S_{-z}x,y)
\end{equation}
wherever both sides are defined.  Perfectness at $z=1$ is used in
Lemma~\ref{lem:per-e0}; the uniqueness below needs only nondegeneracy at
the generic point.

\begin{lemma}[Uniqueness of the pairing]\label{lem:per-pairing}
Let $\mathcal B'$ be a pairing $\iota^*\mathcal U\otimes\mathcal U\to\mathcal
O$ over a nonempty open set of weights, regular on $\mathbb P^1_z$ and
nondegenerate at the generic point, horizontal for $\nabla$ and satisfying
\eqref{eq:per-pairing-shift}.  Then $\mathcal B'=\tau\mathcal B$ for a
constant $\tau\in\mathbb C^*$.
\end{lemma}

\begin{proof}
Since $\mathcal B$ is nondegenerate over $K(z)$, we may write
$\mathcal B'_z(x,y)=\mathcal B_z(x,T(z)y)$ with $T$ a rational endomorphism;
nondegeneracy of $\mathcal B'$ is only used to know $T\ne0$.  Then $T$ is
horizontal and $T(z)S_z=S_zT(z+1)$.  Expand at $\infty$ in $\epsilon=1/z$:
$T=\epsilon^l(T_0+\epsilon T_1+\cdots)$ with $T_0\ne0$.  In the frame
labelled by the roots, $S_\infty=\operatorname{diag}(c_p)$ has simple
spectrum, so $T_0$ is diagonal.  Since $1/(z+1)=\epsilon(1-\epsilon+\cdots)$,
the diagonal entries of the next order of the commutation relation give
$l\,c_p(T_0)_{pp}=0$ for all $p$, hence $l=0$.  By
Proposition~\ref{prop:model-infinity} the connection is
$d_w+z\operatorname{diag}(d_w\log c_p)+O(1)$, and the diagonal of the
constant term of $\nabla T=T\nabla$ gives $d_w(T_0)_{pp}=0$.  The entries
$(T_0)_{pp}$ form one rational function on the incidence variety, which is
irreducible (Proposition~\ref{prop:model-critical}), so they all equal one
constant $\tau$.  Then $T-\tau I$ is horizontal and commutes with the shift,
and its expansion starts at a positive power of $\epsilon$; by what we
proved it is zero.  The identity $\mathcal B'=\tau\mathcal B$ of rational
pairings then holds everywhere by continuity.
\end{proof}

\begin{lemma}[Denominator class]\label{lem:per-e0}
Given $\mathcal U$ with its filtration, $\ell_1$, $Z$ and the pairing
$\mathcal B$ up to a nonzero constant factor, the class $e_0$ is
determined: if $v\in\mathcal U_0$ solves $\mathcal B_1(v,-)=\ell_1$ on
$\mathcal U_1$ and $g$ is a global section of $F^{B_0}\mathcal U$ with
$g(0)=v$, then $e_0=(Z/\ell_1(g(1)))\,v$.
\end{lemma}

\begin{proof}
By Proposition~\ref{prop:model-duality}(1), $\mathcal B_1$ is perfect, so $v$ exists and
is unique.  For the true pairing $v=(-1)^{B_0}e_0$ by \eqref{eq:model-reading};
replacing $\mathcal B$ by $\tau\mathcal B$ replaces $v$ by $v/\tau$.  In
either case $e_0=\lambda v$ with $\lambda\ne0$.  Let $g$ be as in the
statement; such sections exist because the sections $e$ of
Proposition~\ref{prop:model-denominator}(3) pass through $e_0$.  Then
$\lambda g$ is a global section of $\mathcal U$ through $e_0$, so
$\ell_1(\lambda g(1))=Z$ by Proposition~\ref{prop:model-reading}(3).
\end{proof}

\paragraph{Reductions.}  Let $H'$ be obtained from $H$ by one of the two
operations of Lemma~\ref{lem:model-wiring}: absorbing a leaf into its
neighbour, or replacing a path $vuw$ through a vertex $u$ of degree two with
$v\ne w$ by one edge with matrix $W_{e_1}\operatorname{diag}(\phi_u)W_{e_2}$,
parallel edges being kept as distinct factors.  Let
$\varphi:\mathcal W_H\to\mathcal W_{H'}$ be the induced polynomial map.
By Lemma~\ref{lem:model-wiring}, $\varphi$ is dominant,
$A_m(H;w)=A_m(H';\varphi(w))$ for all $m\ge0$, and $N_q(H)=N_q(H')$.

\begin{proposition}[Comparison in families]\label{prop:per-family-comparison}
Let $H'$ be obtained from the connected graph $H$ by one of the reductions
of Lemma~\ref{lem:model-wiring}, and let $\varphi$ be as above.  Put
$\mathcal W^\circ=\mathcal W^{\rm gen}_H\cap\varphi^{-1}(\mathcal W^{\rm
gen}_{H'})$, a nonempty Zariski open set.  There is an isomorphism of
vector bundles $\Psi:\mathcal U_H\to\varphi^*\mathcal U_{H'}$ on
$\mathbb P^1_z\times\mathcal W^\circ$ such that
\begin{enumerate}
\item[(a)] $\Psi E_j^H=E_j^{H'}$ for all $j\in\mathbb Z$, and $\Psi
S^H_z=S^{H'}_z\Psi$;
\item[(b)] $\ell^{H'}_M\circ\Psi=\ell^H_M$ for every integer $M\ge1$;
\item[(c)] $\Psi$ intertwines the connections by the chain rule,
$\Psi\nabla^H_{\partial_i}=\sum_k(\partial_i\varphi_k)
\,(\varphi^*\nabla^{H'}_{\partial_k})\Psi$;
\item[(d)] $\Psi F^{B_0(H)+j}\mathcal U_H=\varphi^*F^{B_0(H')+j}\mathcal
U_{H'}$ for every $j\in\mathbb Z$;
\item[(e)] $\mathcal B^{H'}(\Psi x,\Psi y)=\tau\,\mathcal B^H(x,y)$ for a
constant $\tau\in\mathbb C^*$, and $\Psi e^H_0=e^{H'}_0$.
\end{enumerate}
At every point of $\mathbb P^1_z\times\mathcal W^\circ$, in particular at
$z=0,1$ and at the positive integers, both pairings are perfect
(Proposition~\ref{prop:model-duality}(1)), and $\Psi$ is an isomorphism
of fibres.
\end{proposition}

\begin{proof}
There are weights $w$ generic for $H$ with $\varphi(w)$ generic for $H'$,
and the two numerical sequences coincide there.  Both generic fibres are
identified with the $K(z)$-span $V$ of the shifts of the same sequence (the
field of $H'$ is embedded in $K=\mathbb C(\mathcal W_H)$ by $\varphi^*$, and
linear independence is unchanged by extension of the field).  Let $\Psi$ be
the resulting isomorphism with $\Psi E^H_j=E^{H'}_j$.  It commutes with the
shifts because $E_{j+1}(z)=S_zE_j(z+1)$ on both sides.  By
Lemma~\ref{lem:per-lattice} the stalks of both bundles are spanned by
corresponding consecutive frames.  At a point $(t,w)$ choose $J$ such that
$t+J$ avoids the finite exceptional sets of both sides at $w$; then $\Psi$
maps a frame of $\mathcal U_H$ near $(t,w)$ to a frame of
$\varphi^*\mathcal U_{H'}$, so it is an isomorphism of bundles on
$\mathbb P^1_z\times\mathcal W^\circ$.  This gives (a) and (d), the latter
because $F^{B_0+j}$ is the subbundle generated by global sections of
$\mathcal U(-j)$ on both sides.  For (b), use frames $E_{J+i}$ with $J\ge0$
at $M$ and \eqref{eq:per-reading}.  For (c), Lemma~\ref{lem:per-connection}
identifies $\nabla_{\partial_i}E_j$ by the derivatives of the readings, and
$\partial_i\bigl(A_{M+j}(H')\circ\varphi\bigr)=\sum_k\partial_i\varphi_k\,
(\partial_kA_{M+j}(H'))\circ\varphi$.

For (e), the pull-back of $\mathcal B^{H'}$ by $\Psi$ is a pairing on
$\mathcal U_H$, regular and perfect everywhere by
Proposition~\ref{prop:model-duality}(1) for $H'$, horizontal by (c) and satisfying
\eqref{eq:per-pairing-shift} by (a), so Lemma~\ref{lem:per-pairing} gives
the constant $\tau$.  The data of Lemma~\ref{lem:per-e0} ($\ell_1$, $Z=A_1$,
the filtration, the pairing up to a constant) correspond under $\Psi$ by
(b), (d) and the first part of (e), hence $\Psi e^H_0=e^{H'}_0$.
\end{proof}

\begin{remark}
The proposition compares families in which all weights vary.  It does not
identify the volume forms or the numbers $B_0$ of the two graphs, which
differ, and it does not cover special weights at which a reduced weight
leaves $\mathcal W^{\rm gen}_{H'}$.  For a disconnected graph one applies
it to each component (Remark~\ref{rem:model-disconnected}).  The finite
recovery below uses only Lemma~\ref{lem:model-wiring}, not this
proposition.
\end{remark}

\subsection{Finite determination and a common open}\label{subsec:per-finite}

We first give a construction for a single model.  The splitting
multiplicities in Proposition~\ref{prop:model-lattice} are unnecessary
here.  We recover the rank by translation in the exponent, and the total
degree by Serre duality.  This makes the proof of finite recovery
independent of both Hodge degeneration and analytic continuation.

\begin{lemma}[Polynomial presentation of a single model]\label{lem:per-zero}
For generic weights set $N=N_q(H)$ and $t=z-1$.  There are integers
$k_1,\ldots,k_N$ of sum zero, a polynomial vector $v_0(t)$, a polynomial
matrix $M(t)$ of size $N$ and a linear form $\lambda$ such that
\[
 \deg(v_0)_i\le k_i,\qquad \deg M_{ir}\le b+k_i-k_r,\qquad
 \det M(t)=c(t+1)^{bN}\quad(c\ne0).
\]
A negative bound forces a zero entry.  Set $v_{j+1}(t)=M(t)v_j(t+1)$.
Then
\[
 \deg(v_j)_i\le bj+k_i,\qquad \lambda(v_j(0))=(j!)^b A_j
 \quad(j\ge0).
\]
The first $N$ columns are independent over $\mathbb C(t)$.
In particular $k_i\ge-b(N-1)$ for every $i$.
\end{lemma}

\begin{proof}
\emph{Rank.}  Use the resolution and the count in
Subsections~\ref{subsec:model-A-critical}--\ref{subsec:model-A-edges}.
Take the derived direct image in Definition~\ref{def:model-family},
twisted by $\mathcal O(-B_0)$.  This complex on the exponent line is
perfect and commutes with taking derived fibres.  Indeed the differential
is linear over the base, and the finite filtration by form degree has
pieces given, up to shifts, by
\[
 R\Gamma(Y,F_p)\otimes\mathcal O(p-B_0),\qquad
 F_p=\wedge^p\mathcal E\otimes\mathcal L .
\]
One can use a finite affine \v{C}ech cover of $Y$ here.  Each piece has
finite-dimensional cohomology on $Y$, and the assertion follows by
successive extensions.

At infinity the differential is the Koszul differential of $\eta$, with
$N$ simple zeros off the boundary and none on it.  Thus the fibre has
dimension $N$ in degree $d$ and vanishes elsewhere.  By semicontinuity
and constancy of the Euler characteristic this holds off a finite set.
For $z\ne0$, multiplication by $R$ identifies the fibres at $z+1$ and
$z$ in all degrees.  Indeed it changes the twist from $-B_-$ to $-B_+$,
and the inclusions into the untwisted logarithmic complex are
quasi-isomorphisms by the normal contractions with coefficients $\pm z$
in Subsection~\ref{subsec:model-A-readings}.  A bad finite exponent
would therefore give infinitely many bad translates.  From a nonpositive
integer translate downwards, and from any other point translate upwards.
Thus there are no exceptions.  Locally cancelling invertible entries
of a finite free complex leaves just a vector bundle $\mathcal U$ of
rank $N$ in degree $d$.

\emph{Degree.}  In the Grothendieck group of the exponent line,
the term $H^j(Y,F_p)\otimes\mathcal O(p-B_0)$ contributes with sign
$(-1)^{p+j}$ from its total degree. Since the only cohomology bundle
is $\mathcal U$ in degree $d=2B_0$, additivity gives
\[
 [\mathcal U]=\sum_{p=0}^d(-1)^p\chi(Y,F_p)[\mathcal O(p-B_0)],
 \qquad
 \deg\mathcal U=\sum_{p=0}^d(-1)^p\chi(Y,F_p)(p-B_0).
\]
Now $\det\mathcal E=\omega_Y(B_++B_-)$ and
$\mathcal L=\mathcal O_Y(-B_-)$, so the exterior product gives
\[
 F_p^\vee\otimes\omega_Y
 \simeq\wedge^{d-p}\mathcal E\otimes\mathcal O_Y(-B_+)
 \simeq F_{d-p},
\]
where the last isomorphism uses $B_+-B_-=\operatorname{div}R$.
Serre duality gives $\chi(Y,F_p)=(-1)^d\chi(Y,F_{d-p})$.
The terms at $p$ and $d-p$ therefore have the same signed Euler
characteristic and opposite degree factors. The middle factor is zero,
so $\deg\mathcal U=0$.
Split $\mathcal U$ on $\mathbb P^1$ as $\bigoplus_i\mathcal O(k_i)$.
For clarity, take a maximal $k$ with a nonzero section of
$\mathcal U(-k)$, which exists by clearing poles in rational frames of
the bundle and its dual.  Such a section has no zero by maximality.
Split the quotient by $\mathcal O(k)$ by induction.  All its summands
have degree at most $k$, since sections after twisting by $-k-1$ lift
by $H^1(\mathcal O(-1))=0$.  Thus the extension splits as well.

\emph{One step and the initial column.}  In the affine splitting frame put
\[
 M(t)=(t+1)^bS_{t+1},\qquad v_0(t)=E_{-1}(t+1)=\Pi(t)^b[\Omega/R].
\]
The pole of $S_z$ at zero has order at most $b$.  Restoring the
denominator vanishing one component at a time gives $b$ quotients
killed in cohomology by $z$ by the same contractions.  At infinity
the shift is regular with invertible value $\operatorname{diag}(c_p)$
on the Koszul fibre, by the local computation in
Subsection~\ref{subsec:model-A-readings}.  Consequently $M_{ir}$ is
polynomial of degree at most $b+k_i-k_r$.  Its matrix determinant has
degree exactly $bN$ by invertibility at infinity before clearing, and
can vanish only at $-1$.

The section $E_{-1}(z)=S_{z-1}^{-1}E_0(z-1)$ is regular away from $1$,
including at infinity, by the pole computation for $E_0$ in
Subsection~\ref{subsec:model-A-infinity}.  At $1$ the form $\Omega/R$
has at most logarithmic poles along the reduced numerator components.
Allow the finitely many extra denominator poles needed for this form.
The normal coefficients $-z-i$, $i\ge0$, are units in the local ring
at $1$, so the class is regular there as well.  This gives the seed
bound.  Iteration gives the other bounds and
\[
 v_j(t)=\prod_{h=1}^j(t+h)^b\,E_{j-1}(t+1).
\]
At infinity the uncleared sections have values
$((n!)^{-b}c_p^{j-1})_p$, by the top-form chart change and the shift.
For $0\le j<N$ these form a basis by distinctness and nonvanishing of
the $c_p$.  Thus the first $N$ polynomial columns are independent.
Every row occurs in at least one of them, giving the asserted lower
bound on $k_i$.

\emph{Algebraic reading.}  Write $V=X^\circ$ and $A=\mathcal O(V)$.
For integers $t\ge0$ define $P_t(g)=[g\Omega/R]\in\mathcal U_{t+1}$ for
$g\in A$ by the same denominator enlargement.  We have
\[
 v_0(t)=\Pi(t)^b P_t(1),\quad
 M(t)P_{t+1}(g)=(t+1)^b P_t(Rg),\quad
 v_j(0)=(j!)^b\Pi(j)^b P_0(R^j).
\]
If $P_0(g)=0$, multiply by $R$ and restrict to $\pi^{-1}V$.
This maps the twisted complex into ordinary forms, since $R$ cancels
the numerator poles.  The pullback of $g\Omega$ is exact in algebraic
de Rham cohomology.  The pullback is injective by the splitting for
blow-ups along smooth nowhere dense centres~\cite[Tag~0FUW]{Stacks},
applied at each step over $V$.  Thus $g\Omega$ is exact on $V$.  Since
$V$ is affine and $\Omega$ trivializes its canonical bundle,
$g=\operatorname{div}_\Omega\xi$ for a regular vector field $\xi$.

Here is a coefficient description of the functional that kills these
divergences.  Write $g=P/(\prod_e L_e)^m$ with $P$ of degree $m$ on
each leg.  In the coordinates $v_e,w_e$ of \eqref{eq:model-Omega},
contract the two degree-$m$ factors on each edge by
\[
 v_e^\alpha w_e^\beta\longmapsto
 \mathbf 1_{\alpha=\beta}\frac{\alpha!}{m!\,\Pi(m)}.
\]
Multiplication by $w_e^{\mathsf T}v_e$ preserves this rule at the next
degree since $\sum_i(\alpha_i+1)=m+q$.  The resulting functional $I$
is invariant under $(v,w)\mapsto(hv,h^{-\mathsf T}w)$ on each edge,
being normalized contraction on symmetric powers.  These actions
preserve $\Omega$ and act transitively on $V$, so their infinitesimal
fields generate the tangent bundle and, by affineness, its global
sections over $A$.  For each generator $D$ one has
$\operatorname{div}_\Omega(fD)=Df$ and $I(Df)=0$ by invariance.
Thus $I$ kills $\ker P_0$ and defines a linear form on the image of
$P_0$, which we extend to $\lambda$ on the whole fibre.
For $R^j$ this contraction is the symmetric projector divided by
$\Pi(j)$ per edge.  Expanding the projector as the average over
permutations gives $\Pi(j)^b I(R^j)=A_j$, including $j=0$, as in
Subsection~\ref{subsec:model-A-integral}.  This proves the reading.
\end{proof}

\begin{proposition}[Finite determination from a block]\label{prop:per-finite}
Let $N=N_q(H)$ and $L=2N+bN(2N-1)$.  Let $w,w'\in\mathcal W^{\rm gen}$
be two weight points with $Z(w)Z(w')\ne0$.  Suppose that for some
integer $a\ge1$ and some $c\in\mathbb C$,
\[
 A_j(w)=c A_j(w')\qquad (a\le j<a+L).
\]
Then $c=1$ and $A_j(w)=A_j(w')$ for every $j\ge0$.
In particular no such block vanishes identically (take $w'=w$, $c=0$).
\end{proposition}

\begin{proof}
For a tree this follows from two successive powers of $Z$.  Otherwise
apply Lemma~\ref{lem:per-zero} to both models.  Use $v_j$ for the paired
columns and $M_w\oplus M_{w'}$ for the block diagonal step, so
\begin{equation}\label{eq:per-cleared}
 v_{j+1}(t)=(M_w(t)\oplus M_{w'}(t))v_j(t+1),\quad
 (\lambda_w,-c\lambda_{w'})(v_j(0))=(j!)^b(A_j(w)-cA_j(w')).
\end{equation}
Row $i$ of the $j$-th column has degree at most $bj+k_i$.

Let $s\le2N$ be the dimension of the span of all columns over
$\mathbb C(t)$.  The first $s$ are independent.  Indeed the first
dependence expresses one column in terms of the preceding ones, and
shifting that identity by \eqref{eq:per-cleared} places every subsequent
column in the same span.  Choose a nonzero minor $\mu(t)$ of these $s$
columns on a row set $I$.  The splitting has $\sum_i k_i=0$ and
$k_i\ge-b(N-1)$, so
\[
 \deg\mu\le\frac{bs(s-1)}2-\sum_{i\notin I}k_i
 \le\frac{bs(s-1)}2+b(N-1)(2N-s)\le bN(2N-1)=:D.
\]
The slack in the last inequality is $b(2N-s)(s+1)/2$.

Choose $M\in\{a,\ldots,a+D\}$ with $\mu(M)\ne0$.  Thus
$v_0(M),\ldots,v_{s-1}(M)$ are independent.  Applying the shift identity
$M$ times gives independence of $v_M(0),\ldots,v_{M+s-1}(0)$, since
both step matrices are invertible at $0,\ldots,M-1$.  The rank of
all columns at zero is at most $s$ because every larger minor vanishes
identically.  The selected columns therefore span all of them at zero.
Their indices belong to the observed block since $D+2N=L$.  The form
in \eqref{eq:per-cleared} vanishes on this basis, hence on every column.
At $j=0$ this gives $1-c=0$, and at all other indices it gives the desired
equalities.
\end{proof}

\paragraph{Reduced graphs.}  Suppose $\nu(H)\ge2$.  Delete leaves
repeatedly, then replace every maximal chain of degree-two vertices between
two vertices of degree at least three by one edge if its ends are distinct
and by two edges (through one remaining vertex of degree two) if it
returns to the same vertex, so that no loop is created.  Each step is one
of the reductions of Lemma~\ref{lem:model-wiring}, so the reduced graph
$H_*$ satisfies $A_m(H;w)=A_m(H_*;\varphi(w))$ with $\varphi$ dominant, and
$N_q(H_*)=N_q(H)$.

\begin{lemma}\label{lem:per-reduced-size}
If $\nu(H)\ge2$, the reduced graph has $b_*\le4\nu(H)-3$ edges.
\end{lemma}

\begin{proof}
Put $c=b-|V(H)|=\nu-1\ge1$; it is unchanged by the reductions.  After the
leaves are removed, let $h$ be the number of vertices of degree at least
three.  The sum of (degree $-2$) over all vertices is $2c$, so $h\le2c$, and
the number of maximal chains is half the degree sum over branch vertices,
$h+c\le3c$.  Chains returning to their starting vertex form pairwise
edge-disjoint cycles that are independent in the cycle space, so there
are at most $c+1$ of them.  Each contributes one extra edge, so
$b_*\le3c+(c+1)=4c+1=4\nu-3$.
\end{proof}

\begin{proof}[Proof of Theorem~\ref{thm:recovery}]
If $H$ is a tree, every cover is trivial, $A_m=Z^m$, $r_2=Z$, and both
statements hold for any $L\ge2$.  Assume $\nu(H)\ge1$, and let $\mathcal
W^\circ\subset\mathcal W^{\rm gen}$ be a nonempty affine open set on which
$Z$ is invertible.

\emph{Equal prefixes give equal partition functions.}  Let $w,w'\in\mathcal
W^\circ$ with $r_m(w)=r_m(w')$ for $2\le m\le L$.  By
Proposition~\ref{prop:per-finite} with $a=1$ and $c=Z(w)/Z(w')$, we get
$c=1$ and equality of all averages.  In particular $Z$ and every $A_m$
are constant on the fibres of
$\rho=(r_2,\dots,r_L):\mathcal W^\circ\to\mathbb C^{L-1}$.

\emph{Birationality.}  Let $Y$ be the Zariski closure of
$\rho(\mathcal W^\circ)$ and $Y'\subset Y\times\mathbb A^1$ the closure of the
image of $(\rho,Z)$; the projection $Y'\to Y$ is dominant and its fibres
lie in lines.  The image of $\mathcal W^\circ$ in $Y'$ is constructible and
dense, so it contains a dense open subset $V'$.  If the generic fibre of
$Y'\to Y$ were positive dimensional, or finite of degree at least two, then
over a generic point of $Y$ the fibre would contain two distinct points of
$V'$, that is, two points of $\mathcal W^\circ$ with the same $\rho$ and
different $Z$; this is excluded.  In characteristic zero a dominant
generically injective morphism of varieties is birational, so
$\mathbb C(Y')=\mathbb C(Y)$ and $Z\in\mathbb C(r_2,\dots,r_L)$.  This is (a).
The same argument applied to $A_m$ in place of $Z$ gives $A_m\in\mathbb
C(r_2,\dots,r_L)$ for every $m$; conversely $r_m=A_m/A_1$.  This is (b).

\emph{Other blocks.}  For a fixed $a\ge1$ the polynomial $A_a$ is
nonzero, as seen at positive weights.  On the further open $A_a\ne0$
use $c=A_a(w)/A_a(w')$ in Proposition~\ref{prop:per-finite}.  The same
fibre argument applies to the ratios $A_{a+i}/A_a$, $1\le i<L$, and
each such ratio already lies in $F_{\rm cov}$.

\emph{Reduced bound.}  If $\nu\ge2$, apply the above to the reduced graph
$H_*$, with $b$ replaced by $b_*$ and the same $N$.  Since $\varphi$ is
dominant and preserves all $A_m$, $\varphi^*$ embeds the function field of
$H_*$ into $K$ and carries the identities $Z=\Phi(r_2,\dots,r_{L_*})$ and
$\mathbb C(r_2,\dots,r_{L_*})=\mathbb C(A_m:m\ge1)$ to $H$, and likewise for every fixed block.  The size of
$b_*$ is Lemma~\ref{lem:per-reduced-size}.
\end{proof}

The proof also gives an effective, if impractical, procedure: increase the
number of ratios together with the degrees of numerator and denominator,
and compare coefficients as identities in the weights; it stops by the
theorem.  Candidates whose denominator vanishes identically on the image are
discarded.  We do not estimate the cost.

\begin{lemma}\label{lem:per-lifting}
Let $\Lambda\subset\Lambda'$ be finitely generated complex domains and $K_\Lambda=\operatorname{Frac}\Lambda$.
There is $0\ne a\in\Lambda$ with
\[
  \Lambda'\cap K_\Lambda\subset\Lambda[1/a],
\]
and every complex point of $\operatorname{Spec}\Lambda$ with $a\ne0$ lifts to a
complex point of $\operatorname{Spec}\Lambda'$.
\end{lemma}

\begin{proof}
Write $\Lambda'=\Lambda[X_1,\dots,X_k]/I$.  Fix a monomial order and choose finitely many
monomials generating the initial ideal of the extension $I_{K_\Lambda}$ in
$K_\Lambda[X]$; choose monic $g_i\in I_{K_\Lambda}$ with these leading monomials, and
clear finitely many denominators at once, so that each $g_i$ lies in
$I[1/a]$, including its expression as a combination of elements of $I$.
If there are no such monomials take $a=1$.  The monomials not divisible by
any leading monomial form a basis of $\Lambda'[1/a]$ over $\Lambda[1/a]$: they span by
monic division, and a relation would contradict the leading monomials over
$K_\Lambda$.  Since $I_{K_\Lambda}\ne(1)$, the monomial $1$ is among them.  An element of
$\Lambda'\cap K_\Lambda$ has, in the $K_\Lambda$-basis, only a constant coefficient, so it lies
in $\Lambda[1/a]$.  Specializing to a complex point with $a\ne0$ keeps the free
basis, so the fibre ring is a nonzero finitely generated complex algebra and
has a complex point by the weak Nullstellensatz.
\end{proof}

\begin{proof}[Proof of Corollary~\ref{cor:rec-common-open}]
Let $g$ be a nonzero polynomial on $\mathcal W$, and let $\mathcal W^\circ$
be the principal open set $\{gZ\ne0\}$, with coordinate ring $\Lambda'$.  Let
$\Lambda=\mathbb C[r_2,\dots,r_L]\subset\Lambda'$, so that $\operatorname{Spec}\Lambda=Y$.
Each $A_m$ is a polynomial in the weights, hence lies in $\Lambda'$, and lies in
$K_\Lambda=\mathbb C(r_2,\dots,r_L)$ by Theorem~\ref{thm:recovery}(b).
Lemma~\ref{lem:per-lifting} gives one $a$ with $A_m\in\Lambda[1/a]$ for all $m$,
that is $A_m=P_m(\rho)/a(\rho)^{j_m}$, and shows that every point of
$Y\cap\{a\ne0\}$ is $\rho(w)$ for some $w\in\mathcal W^\circ$.  The formula
and the exponent $j_m$ depend on $m$; the open set does not.  No infinite
intersection of open sets is used.
\end{proof}

\section{Mixed derivatives and identifiability}\label{app:jets}

This appendix proves Theorem~\ref{thm:jets} and
Proposition~\ref{prop:jets-local}.  The notation of
Section~\ref{sec:jets-setup} is in force: $H$ is a finite loopless graph,
possibly with parallel edges and possibly disconnected, with a $q$-state
pair model, $n=q-1$, and $x$ is a multiplier shared by all sheets.  We fix
the reference state $1$ at every vertex, write
$I_0=\{(v,a):v\in V,\ 2\le a\le q\}$ for the non-reference indices and
$|I_0|=n|V|$.  For $i\in I_0$ let $D_i=x_i\partial_i$ be the Euler
derivative.  At $x=\mathbf 1$ the Euler and ordinary derivatives of a
fixed order differ by derivatives of lower order, so the fields
generated by the two kinds of jets agree.

\paragraph{Genericity.}
We regard the entries $\phi_v(c)$ and $W_e(c,d)$ as independent
indeterminates and work in the function field $\mathbb C(\mathcal T_H)$.
Every jet coordinate $\partial^\alpha r_2(\mathbf 1)$ is an element of
this field.  ``$f$ is a rational function of the data $g_1,\ldots,g_s$''
means $f\in\mathbb C(g_1,\ldots,g_s)\subseteq\mathbb C(\mathcal T_H)$.
Then $f=\Psi(g)$ for a rational function $\Psi$, and on the nonempty
Zariski open set where the $g_j$ are regular and the denominator of
$\Psi$ does not vanish at $g$, the value of $f$ is determined by the
values of the $g_j$.  Finitely many such open sets have a nonempty
intersection.  We assume throughout that all $w_\sigma$, $Z(\mathbf 1)$
and $A_2(\mathbf 1)$ are nonzero, which holds generically.

\subsection{Multiplier identities}\label{app:jets-identities}

For a configuration $\sigma$ put $x^\sigma=\prod_vx_{v,\sigma_v}$.  Let
$\mathcal S$ be the set of multisets $\{c,c'\}$ of size two in
$\{1,\ldots,q\}$.  For $h=(h_v)_v\in\mathcal S^V$ put
$x^h=\prod_vx_{v,c_v}x_{v,c'_v}$ when $h_v=\{c_v,c'_v\}$, and let $h(\sigma)$
be the tuple with $h(\sigma)_v=\{\sigma_v,\sigma_v\}$.  The indicator
multiplier $e_\sigma$ has entries $x_{v,a}=1$ if $a=\sigma_v$ and $0$
otherwise.

\begin{lemma}[Multiplier identities]\label{lem:jets-multiplier}
\begin{enumerate}
\item[(a)] $Z(x)=\sum_\sigma w_\sigma x^\sigma$.  If $i_1=(v_1,a_1),
\ldots,i_k=(v_k,a_k)$ lie at distinct vertices, then
$\partial_{i_1}\cdots\partial_{i_k}Z(\mathbf 1)/Z(\mathbf 1)
=\Pr_H(\sigma_{v_1}=a_1,\ldots,\sigma_{v_k}=a_k)$.
\item[(b)] $A_2(x)=\sum_{h\in\mathcal S^V}a_hx^h$ with
\begin{equation}\label{eq:jets-colour}
\begin{gathered}
  a_h=\prod_v\psi_v(h_v)\prod_{e=vw}\overline W_e(h_v,h_w),\\
  \overline W_e(\{c,c'\},\{d,d'\})
   =\tfrac12\bigl(W_e(c,d)W_e(c',d')+W_e(c,d')W_e(c',d)\bigr),
\end{gathered}
\end{equation}
where $\psi_v(\{c,c'\})=2\phi_v(c)\phi_v(c')$ if $c\neq c'$ and
$\psi_v(\{c,c\})=\phi_v(c)^2$.  Distinct $h$ give distinct monomials, and
$a_{h(\sigma)}=w_\sigma^2$.
\item[(c)] For each $v$, $Z$, $A_2$ and $r_2$ are homogeneous in
$(x_{v,a})_a$ of degrees $1$, $2$ and $1$.
\item[(d)] $Z(e_\sigma)=w_\sigma$, $A_2(e_\sigma)=w_\sigma^2$ and
$r_2(e_\sigma)=w_\sigma$.
\item[(e)] Let $\lambda\colon\{1,\ldots,q\}\to\mathbb C^*$ and let $e=vw$.
Replacing $\phi_v(c)$ by $\lambda(c)\phi_v(c)$ and $W_e(c,d)$ by
$W_e(c,d)/\lambda(c)$ leaves every cover partition function, as a
function of $x$, unchanged; the same holds at the endpoint $w$ with
columns.  Multiplying $W_e$ by a constant $\mu$ multiplies $Z(x)$ by $\mu$
and $A_2(x)$ by $\mu^2$.
\item[(f)] $Z$ and $A_2$ are multiplicative over connected components.
If $H$ is a forest, then $A_2(x)=Z(x)^2$ and $r_2(x)=Z(x)$.
\end{enumerate}
\end{lemma}

\begin{proof}
(a) is the definition of $Z$ with $\phi_v(a)$ replaced by
$\phi_v(a)x_{v,a}$; since $Z$ is affine in each $x_{v,a}$ and no monomial
contains two variables of the same vertex, the derivative selects the
configurations with $\sigma_{v_j}=a_j$.  This is the pair-model form of
the indicator calculus of~\cite[Thms.~1--3]{Dar}.

(b) For a wiring $\pi=(\pi_e)\in S_2^E$ and a two-sheet configuration
$\tau\colon V\times\{1,2\}\to\{1,\ldots,q\}$ the cover weight is
$\prod_{v,s}\phi_v(\tau_{v,s})x_{v,\tau_{v,s}}
\prod_{e=vw}\prod_sW_e(\tau_{v,s},\tau_{w,\pi_e(s)})$.  The multiplier
part depends only on the multisets $h_v=\{\tau_{v,1},\tau_{v,2}\}$.
Because the $\pi_e$ are independent and uniform, the average over $\pi$
of the edge part is the product over $e$ of
$\frac12\sum_{\pi_e\in S_2}\prod_sW_e(\tau_{v,s},\tau_{w,\pi_e(s)})
=\overline W_e(h_v,h_w)$, which is symmetric in the two sheets at each
endpoint.  For fixed $h$ there are $\prod_v|\{\tau_v\}|$ orderings, two
at a vertex with $c_v\neq c'_v$ and one otherwise; this factor is
absorbed in $\psi_v$.  The monomial $x^h$ determines every $h_v$, and for
$h=h(\sigma)$ each factor of \eqref{eq:jets-colour} is a square.

(c) follows from (a) and (b).  (d) At $e_\sigma$ only $x^\sigma$ and
$x^{h(\sigma)}$ survive.  (e) In every cover each lift $(v,s)$ of $v$ is an
endpoint of exactly one lift of $e$, so the factor $\lambda$ cancels
there; the lifts of $e$ number $1$ in the base and $2$ in a two-sheet
cover.  (f) The wirings of different components are independent.  If
$H$ is a forest, every two-sheet cover is isomorphic, by exchanging the
sheets at suitable vertices, to the trivial cover, and the isomorphism
preserves the weights because both sheets carry the same weights.
\end{proof}

\subsection{One site}\label{app:jets-one-site}

\begin{proof}[Proof of Proposition~\ref{prop:jets-local}]
Let $J$ be the component of $v$.  By Lemma~\ref{lem:jets-multiplier}(f),
$r_2=r_{2,J}\,r_2'$ where $r_2'$ does not depend on $x_i$.

(a) If $J$ is a tree, $r_{2,J}=Z_J$ and $\partial_i\log r_2=\partial_i\log
Z_J=\partial_i\log Z$; evaluate with Lemma~\ref{lem:jets-multiplier}(a).

(b) Along $x_i$ the polynomial $Z$ is affine and $A_2$ has degree at most
two, so differentiating $r_2Z=A_2$ three times gives the identity of
rational functions $Z\,\partial_i^3r_2+3\,\partial_iZ\,\partial_i^2r_2=0$.
It suffices to exhibit one specialization with $Z(\mathbf 1)\ne0$
and $\partial_i^2 r_2(\mathbf 1)\ne0$, since these are rational
expressions in the weights.  Choose a spanning tree of $J$ and one
additional edge.  On these edges take the identity matrix, imposing
equality of the endpoint states.  On every other edge take the all-ones
matrix.  Set the vertex weights on $J$ to one and pin all vertices
outside $J$ to one state.  Let only $x_i=t$ vary and put $s=q-1$.

In every two-sheet cover the lifted tree consists of two copies of the
tree.  Conditional on all tree wirings, the extra edge either preserves
these copies or joins them, with equal probability.  In the first case
each copy chooses a state independently, and in the second both copies
must choose the same state.  This also works when the extra edge is
parallel to a tree edge.  Consequently
\[
 Z(t)=t+s,\qquad A_2(t)=\tfrac12\big((t+s)^2+t^2+s\big),\qquad
 r_2(t)=t+\frac{s(s+1)}{2(t+s)}.
\]
Thus $Z(1)=q$ and $r_2''(1)=(q-1)/q^2\ne0$.  Zero weights in this test
are harmless since the only denominator is a power of $Z(1)$.

(c) Put $g_i=\partial_i\log Z$, a rational function of $x$ which by (a)
and (b) equals $\partial_ir_2/r_2$ or $-\partial_i^3r_2/(3\partial_i^2r_2)$.
For a set $I$ of indices at distinct vertices put
$M_I=(\prod_{j\in I}\partial_j)Z/Z$, $M_\varnothing=1$.  For $i$ at a new
vertex,
\begin{equation}\label{eq:jets-recursion}
  M_{I\cup\{i\}}=\partial_iM_I+g_iM_I .
\end{equation}
By induction $M_I$ is a polynomial in the derivatives of the $g_j$, $j\in
I$, of order at most $|I|-1$ in the variables of $I$.  Each such
derivative at $\mathbf 1$ is a polynomial in derivatives of $r_2$ of
order at most $|I|+2$ in these variables, divided by a power of
$\partial_j^2r_2(\mathbf 1)$ or of $r_2(\mathbf 1)$, which are nonzero.  By
Lemma~\ref{lem:jets-multiplier}(a), $M_I(\mathbf 1)$ is the joint
marginal.  Running over all states at $v_1,\ldots,v_k$ gives the table.
\end{proof}

\subsection{Simple graphs: order three}\label{app:jets-simple}

In this subsection $H$ has no parallel edges.  Let $\mathcal P$ be the set
of pairs $\{i,j\}$ with $i=(v,a)$, $j=(w,c)$ in $I_0$ and $vw\in E$, and
$\mathcal A=I_0\cup\mathcal P$.  Put $T_i(\sigma)=[\sigma_v=a]$ and
$T_{ij}=T_iT_j$, and let $\sigma^0$ be the configuration with all states
equal to $1$.

\begin{lemma}[Log-linear coordinates]\label{lem:jets-loglinear}
There are unique $\theta_\alpha\in\mathbb C(\mathcal T_H)$, $\alpha\in
\mathcal A$, with $w_\sigma/w_{\sigma^0}=\prod_\alpha
\theta_\alpha^{T_\alpha(\sigma)}$ for all $\sigma$.  They are algebraically
independent, and $\mathcal K:=\mathbb C(\theta_\alpha:\alpha\in\mathcal A)$
equals the field generated by all ratios $w_\sigma/w_\tau$.  There are
polynomials $P,Q\in\mathbb C[\theta_\alpha]$ such that, with the reference
multipliers equal to $1$,
\[
  Z(x)=w_{\sigma^0}\,Q(\theta\odot x),\qquad
  A_2(x)=w_{\sigma^0}^2\,P(\theta\odot x),
\]
where $\theta\odot x$ multiplies $\theta_i$ by $x_i$ for $i\in I_0$ and
fixes $\theta_{ij}$.
\end{lemma}

\begin{proof}
For $e=vw$ write $W_e(c,d)=W_e(1,1)\rho_e(c)\gamma_e(d)\kappa_e(c,d)$
with $\rho_e(c)=W_e(c,1)/W_e(1,1)$, $\gamma_e(d)=W_e(1,d)/W_e(1,1)$, so that
$\kappa_e$ equals $1$ on the reference row and column.  By
Lemma~\ref{lem:jets-multiplier}(e) we may move $\rho_e$ into $\phi_v$,
$\gamma_e$ into $\phi_w$ and pull out the scalar $W_e(1,1)$, without
changing $Z(x)$ or $A_2(x)$ beyond the factors $w_{\sigma^0}$ and
$w_{\sigma^0}^2$.  Let $\phi'_v$ be the new vertex weights and put
$\theta_{(v,a)}=\phi'_v(a)/\phi'_v(1)$ and $\theta_{ij}=\kappa_e(a,c)$
for $i=(v,a)$, $j=(w,c)$; since $H$ is simple, $e$ is determined by
$\{v,w\}$.  This gives the product formula and the polynomials $P,Q$.
Uniqueness follows by evaluating on configurations that differ from
$\sigma^0$ at one vertex or at two adjacent vertices.  Every point of the
torus $(\mathbb C^*)^{\mathcal A}$ with invertible associated matrices is
attained, by $\phi_v(1)=1$, $\phi_v(a)=\theta_{(v,a)}$ and
$W_e=\kappa_e$, so the $\theta_\alpha$ are algebraically independent.
\end{proof}

Hence $\hat r(x):=r_2(x)/r_2(\mathbf 1)$ lies in $\mathcal K(x)$, and with
$\tilde r=P/Q\in\mathcal K$ we have $(D^\alpha r_2)(\mathbf 1)/r_2(\mathbf 1)
=(D_\theta^\alpha\tilde r)/\tilde r$, where $D_\theta$ applies
$\theta_i\partial/\partial\theta_i$ for $i\in I_0$.  These derivations
of $\mathcal K$ are again written $D_i$.  Put
\[
  \beta_i=\frac{D_ir_2(\mathbf 1)}{r_2(\mathbf 1)}\ (i\in I_0),\qquad
  \beta_{ij}=\frac{D_iD_jr_2(\mathbf 1)}{r_2(\mathbf 1)}\ (\{i,j\}\in\mathcal P),
  \qquad \mathcal B=\mathbb C(\beta_\alpha:\alpha\in\mathcal A)\subseteq\mathcal K .
\]

\begin{lemma}[Generic finiteness]\label{lem:jets-finite}
The $\beta_\alpha$ are algebraically independent, and $\mathcal K/\mathcal
B$ is a finite separable extension.
\end{lemma}

\begin{proof}
Let $\theta^*$ be the point with $\theta_{ij}=1$ for all pairs and
$\theta_{(v,a)}=p_v(a)/p_v(1)$ for strictly positive probability vectors
$p_v$.  It is an independent model.  Along each coordinate line through
$\theta^*$, moving one $\theta_\alpha$, at most one edge carries a
nontrivial matrix, and then every two-sheet cover splits as two copies of
the base: the two lifts of that edge join disjoint pairs of vertex
copies and all other factors are constant.  Thus $P=Q^2$ on each line,
hence $\tilde r=Q$ there.  Consequently the derivatives of $\beta_\alpha$
with respect to $\log\theta_{\alpha'}$ at $\theta^*$ equal those of
$\mu_\alpha=\mathbb E[T_\alpha]$, the moments of the normalized law
$w_\sigma/Z$; for $\beta_{ij}$ this uses that $i$ and $j$ lie at distinct
vertices.  These derivatives form the covariance matrix
$\operatorname{Cov}(T_\alpha,T_{\alpha'})$ at a strictly positive law.  The
functions $1$ and $T_\alpha$, $\alpha\in\mathcal A$, are linearly
independent, by evaluation on the configurations used for uniqueness in
Lemma~\ref{lem:jets-loglinear}, so the matrix is positive definite.  By
the Jacobian criterion the $|\mathcal A|$ elements $\beta_\alpha$ are
algebraically independent, so $\mathcal B$ and $\mathcal K$ have the same
transcendence degree.  As $\mathcal K$ is finitely generated over $\mathcal
B$, the extension is finite, and separable in characteristic zero.
\end{proof}

\begin{lemma}[Prolongation]\label{lem:jets-closure}
Let $g\in\mathbb C^{I_0}$, $\mathsf d=\sum_ig_iD_i$ and $\mathcal L=\mathcal
B(\mathsf d\beta_\alpha:\alpha\in\mathcal A)$.  Then $\mathsf d\mathcal L
\subseteq\mathcal L$, and $\mathcal L$ is contained in the field
generated by the normalized $3$-jet.
\end{lemma}

\begin{proof}
$\mathsf d$ is a derivation of $\mathcal K$ and $\mathsf d\mathcal B\subseteq
\mathcal L$.  Let $y\in\mathcal L$ and let $F$ be its minimal polynomial
over $\mathcal B$.  Applying $\mathsf d$ to $F(y)=0$ gives
$(F^{\mathsf d})(y)+F'(y)\,\mathsf d y=0$, where $F^{\mathsf d}$ has the
$\mathsf d$-derivatives of the coefficients of $F$ as coefficients and so
lies in $\mathcal L[T]$.  By separability $F'(y)\neq0$, so $\mathsf d y\in
\mathcal L$.  Finally
$\mathsf d\beta_\alpha=(\mathsf d D^\alpha r_2)(\mathbf 1)/r_2(\mathbf 1)
-\beta_\alpha(\mathsf d r_2)(\mathbf 1)/r_2(\mathbf 1)$ involves Euler
derivatives of order at most three.
\end{proof}

\begin{proposition}\label{prop:jets-simple}
Enumerate $I_0=\{i_0,\ldots,i_{n|V|-1}\}$, put $g_{i_s}=4^s$ and form
$\mathcal L$ as in Lemma~\ref{lem:jets-closure}.  Then
$w_\sigma/r_2(\mathbf 1)\in\mathcal L$ for every configuration $\sigma$,
and $\mathcal K=\mathcal L$.
\end{proposition}

\begin{proof}
\emph{The $\mathsf d$-jet.}  Put $\varrho_j=(\mathsf d^j\tilde r)/\tilde r\in
\mathcal K$.  Then $\varrho_0=1$, $\varrho_1=\sum_ig_i\beta_i$ and
$\varrho_{j+1}=\mathsf d\varrho_j+\varrho_1\varrho_j$, so every $\varrho_j$ lies
in $\mathcal L$ by Lemma~\ref{lem:jets-closure}.

\emph{Kronecker substitution.}  With reference multipliers $1$ write
$\hat r=\mathsf P/\mathsf Q$, where $\mathsf P=A_2(x)/A_2(\mathbf 1)$ and
$\mathsf Q=Z(x)/Z(\mathbf 1)$ lie in $\mathcal K[x_i:i\in I_0]$ by
Lemma~\ref{lem:jets-loglinear}, have degree at most $2$ and $1$ in each
variable, and satisfy $\mathsf Q(\mathbf 1)=1$.  Substitute
$x_{i_s}=t^{4^s}$ and write $\mathsf D_t=t\,d/dt$.  Since
$\mathsf D_t\bigl(f(t^{g})\bigr)=(\mathsf d f)(t^g)$, we have
$\mathsf D_t^j\hat r(t^g)|_{t=1}=\varrho_j$.  Let $G=\sum_sg_{i_s}$ and
consider the linear system in the coefficients of polynomials $\mathsf
P',\mathsf Q'$ with the same degree bounds:
\[
  \mathsf Q'(\mathbf 1)=1,\qquad
  \mathsf D_t^j\bigl(\mathsf P'(t^g)\bigr)\big|_{t=1}
   =\sum_{l=0}^{j}\binom jl\,
    \mathsf D_t^l\bigl(\mathsf Q'(t^g)\bigr)\big|_{t=1}\,\varrho_{j-l}
   \qquad(0\le j\le 3G).
\]
Its coefficients lie in $\mathcal L$, and $(\mathsf P,\mathsf Q)$ is a
solution over $\mathcal K$, so there is a solution over $\mathcal L$.  For
any solution, $\mathsf P'(t^g)\mathsf Q(t^g)-\mathsf P(t^g)\mathsf
Q'(t^g)$ is a polynomial of degree at most $3G$ in $t$ whose
$\mathsf D_t$-derivatives of order at most $3G$ vanish at $t=1$, hence it
vanishes to order $3G+1$ and is zero.  Before substitution the
cross-difference $\mathsf P'\mathsf Q-\mathsf P\mathsf Q'$ has degree at most
$3$ in each variable, and the exponents $\sum_se_s4^s$ with $0\le e_s\le3$
are distinct; so the cross-difference is zero and $\hat r=\mathsf
P'/\mathsf Q'\in\mathcal L(x_i:i\in I_0)$.

\emph{Evaluation.}  By homogeneity, Lemma~\ref{lem:jets-multiplier}(c),
the function $r_2(x)/r_2(\mathbf 1)$ of all multipliers equals
$\prod_vx_{v,1}\cdot\hat r(x_{v,a}/x_{v,1})$ and lies in $\mathcal L(x)$.
Write it as $\mathsf P''/\mathsf Q''$ with $\mathsf P'',\mathsf Q''\in\mathcal L[x]$
coprime.  Coprimality persists over $\mathbb C(\mathcal T_H)$, and
$\mathsf P''\,r_2(\mathbf 1)Z=\mathsf Q''A_2$ there, so $\mathsf Q''$
divides $Z$.  As $Z(e_\sigma)=w_\sigma\neq0$, also
$\mathsf Q''(e_\sigma)\neq0$, and by Lemma~\ref{lem:jets-multiplier}(d)
\[
  \frac{\mathsf P''(e_\sigma)}{\mathsf Q''(e_\sigma)}
  =\frac{A_2(e_\sigma)}{r_2(\mathbf 1)Z(e_\sigma)}
  =\frac{w_\sigma}{r_2(\mathbf 1)}\in\mathcal L .
\]
Every $\theta_\alpha$ is a ratio of two weights, so $\mathcal K\subseteq
\mathcal L\subseteq\mathcal K$.
\end{proof}

The choice $g_{i_s}=4^s$ only serves the injectivity of the substitution.
The $\varrho_j$ with $j>3$ are not observed; they are elements of the
field $\mathcal L$, obtained from finitely many generators by the rules of
differentiation.

\subsection{Parallel edges: order four}\label{app:jets-multigraph}

Now $H$ may have parallel edges.  The configuration weights then depend
on each bundle only through the entrywise product of its matrices, while
by \eqref{eq:jets-colour} the coefficients $a_h$ depend on the matrices
individually, so $\hat r$ need not lie in $\mathcal K(x)$.  We therefore
enlarge the field.

Let $\bar H$ be the simple graph with the same adjacency.  By
Lemma~\ref{lem:jets-multiplier}(b), $(a_h)_h$ is the table of a pair model
on $H$ with state set $\mathcal S$, reference state $\{1,1\}$, vertex
weights $\psi_v$ and edge matrices $\overline W_e$.  Multiplying the
matrices of each bundle, both tables are tables of pair models on $\bar
H$, and the uniqueness part of Lemma~\ref{lem:jets-loglinear}, which uses
only the adjacency, gives log-linear coordinates $\theta_\alpha$
($\alpha\in\mathcal A$) of $(w_\sigma)$ and $\eta_\gamma$ ($\gamma$ in the
analogous set $\mathcal A'$ for the state set $\mathcal S$) of $(a_h)$.
Replacing each state $c$ by $\{c,c\}$ maps $\mathcal A$ injectively into
$\mathcal A'$; write $\alpha\mapsto\alpha^{\Delta}$.  Evaluating the
product formula for $a_{h(\sigma)}=w_\sigma^2$ and using uniqueness gives
$\eta_{\alpha^\Delta}=\theta_\alpha^2$.

Let $X$ be the torus with coordinates $\theta_\alpha$ ($\alpha\in\mathcal
A$) and $\eta_\gamma$ ($\gamma\notin\mathcal A^\Delta$).  A point of $X$ is a
pair of normalized tables of the above log-linear form satisfying
$\tilde a_{h(\sigma)}=\tilde w_\sigma^2$.  Let $Y\subseteq X$ be the
closure of the image of $\mathcal T_H$; it is irreducible, and its
function field $\mathcal K'=\mathbb C(Y)$ is the subfield of $\mathbb
C(\mathcal T_H)$ generated by all $w_\sigma/w_\tau$ and $a_h/a_{h'}$.  On $X$
put
\[
  \hat r_X(x)=\frac{\sum_h\tilde a_hx^h\big/\sum_h\tilde a_h}
                   {\sum_\sigma\tilde w_\sigma x^\sigma\big/\sum_\sigma\tilde w_\sigma},
  \qquad
  y_\alpha=\bigl(D^\alpha\log\hat r_X\bigr)(\mathbf 1)\quad(1\le|\alpha|),
\]
with $\alpha$ a multi-index over $I_0$.  On the image $\hat r_X=\hat r$.
Let $\mathcal B_l=\mathbb C(y_\alpha:1\le|\alpha|\le l)\subseteq\mathcal
K'$; it is the field generated by the normalized $l$-jet.  The multipliers
act on $X$ by $\theta_i\mapsto x_i\theta_i$ and $\eta_{(v,\{c,c'\})}\mapsto
x_{v,c}x_{v,c'}\eta_{(v,\{c,c'\})}$ (with $x_{v,1}=1$), this action
preserves $Y$, and the induced derivations $D_i$ of $\mathcal K'$ satisfy
$D_iy_\alpha=y_{\alpha+e_i}$, where $e_i$ is the unit multi-index.

The \emph{independent point} $\xi_0\in X$ has all edge matrices equal to the
all-ones matrix and vertex weights given by strictly positive probability
vectors $p_v$.  It lies in $Y$, since the tables are polynomial in the
weights and invertible matrices are dense.  At $\xi_0$ the base law is
$\bigotimes_vp_v$, and the law $\propto\tilde a_h$ is that of $h_v=\{$two
independent draws from $p_v\}$, independently over $v$.

\begin{lemma}[Finiteness at order four]\label{lem:jets-torus}
The differential of $(y_\alpha)_{1\le|\alpha|\le4}$ is injective on
$T_{\xi_0}X$.  Consequently $\mathcal K'/\mathcal B_4$ is finite and
separable.
\end{lemma}

\begin{proof}
A tangent vector $\zeta$ at $\xi_0$ is recorded by the pair $(f,g)$ with $f(\sigma)=\partial_\zeta\log\tilde
w_\sigma$ and $g(h)=\partial_\zeta\log\tilde a_h$.  Each is a sum of functions of
one vertex state and of the states at two adjacent vertices, vanishing at
the reference configuration, and $g(h(\sigma))=2f(\sigma)$.  For a
multiplier $x$ let $p^x_v(c)=p_v(c)x_{v,c}/\sum_{c'}p_v(c')x_{v,c'}$.  The
first variation of the logarithms of the two normalized generating
functions at $\xi_0$ gives
\begin{equation}\label{eq:jets-variation}
  \partial_\zeta\log\hat r_X(x)=\Upsilon(p^x)-\Upsilon(p),\qquad
  \Upsilon(p')=\mathbb E_{(p')^{\otimes2}}[g(h)]-\mathbb E_{p'}[f(\sigma)],
\end{equation}
where $(p')^{\otimes2}$ denotes the law of $h$ built from two independent
draws at each vertex.  On the product of the affine hyperplanes
$\sum_cp'_v(c)=1$, $\Upsilon$ is a polynomial of total degree at most four and
of degree at most two in each vertex block: each summand of $g$ involves
at most two adjacent vertices, and $f$ contributes degree at most one per
vertex.  Near $x=\mathbf 1$, with $x_{v,1}=1$, the map $x\mapsto p^x$ is a
product over vertices of local charts of these hyperplanes.

Suppose all $dy_\alpha(f,g)$ vanish for $1\le|\alpha|\le4$.  Then
$\Upsilon-\Upsilon(p)$ vanishes to order five at $p$, so $\Upsilon$ is constant.  For
$p'_v$ concentrated at $\sigma_v$, $\Upsilon=g(h(\sigma))-f(\sigma)=f(\sigma)$,
so $f$ is constant, hence $0$.  Then $\mathbb E_{(p')^{\otimes2}}[g]$ is
constant; homogenizing, $\sum_hg(h)\prod_v\mathrm{mult}(h_v)\prod_c
p'_v(c)^{n_c(h_v)}=g(h^0)\prod_v(\sum_cp'_v(c))^2$, where $n_c(h_v)$ is the
multiplicity of $c$ in $h_v$ and $\mathrm{mult}(h_v)\in\{1,2\}$.  Distinct
$h$ give distinct monomials, so $g$ is constant, hence $0$.

Injectivity of the differential on $T_xX$ is an open condition and holds
at $\xi_0\in Y$, so it holds on a dense open subset of the smooth locus of
$Y$.  There the map $y$ restricted to $Y$ has injective differential, so
the closure of its image has dimension $\dim Y$, and $\mathcal B_4$ and
$\mathcal K'$ have the same transcendence degree.
\end{proof}

\begin{lemma}[Separation of conjugates]\label{lem:jets-top}
$y_\beta\in\mathcal B_4$ for every multi-index $\beta$ with $|\beta|=5$.
Hence $D_i\mathcal B_4\subseteq\mathcal B_4$ for all $i\in I_0$.
\end{lemma}

\begin{proof}
Consider the linear system, at a point of $X$, in unknown tangent vectors
$\zeta_i$ ($i\in I_0$) and an unknown symmetric tensor $U$ of order five:
\begin{equation}\label{eq:jets-system}
  dy_\alpha(\zeta_i)=0\quad(1\le|\alpha|\le3),\qquad
  dy_\alpha(\zeta_i)=U_{\alpha+e_i}\quad(|\alpha|=4).
\end{equation}

\emph{Step 1: at $\xi_0$ only the zero solution.}  Fix $i$.  The first
three conditions say that $\partial_{\zeta_i}\log\hat r_X$ vanishes to order
four at $\mathbf 1$; by \eqref{eq:jets-variation}, applied to $\zeta_i$, the polynomial
$\Upsilon_i-\Upsilon_i(p)$ vanishes to order four at $p$, so it is homogeneous of
degree four in $u=p'-p$.  A monomial of degree four in $\Upsilon_i$ has degree
two in the block of each of two adjacent vertices and degree zero
elsewhere; call such index multisets of type $(2,2)$.  Because the lower
terms vanish, the fourth-order Taylor tensor in the coordinates $x$ is the
pullback of this form by the differential of $x\mapsto p^x$ at
$\mathbf 1$, which is block diagonal over the vertices.  Hence it is again
supported on type $(2,2)$.  Therefore $U_\beta\neq0$ forces
$\beta-e_i$ to be of type $(2,2)$ for every index $i$ occurring in
$\beta$.  Let $i$ occur in $\beta$ and let $\beta-e_i$ have two indices
at each of $s$ and $t$.  If $i$ sits at $s$, removing an index at $t$
leaves three indices at $s$ and one at $t$.  If $i$ sits at a third vertex,
removing an index at $s$ leaves three vertices.  Both are excluded, so
$U=0$, then $dy_\alpha(\zeta_i)=0$ for $|\alpha|\le4$, and $\zeta_i=0$ by
Lemma~\ref{lem:jets-torus}.

\emph{Step 2: the generic point.}  The coefficients of
\eqref{eq:jets-system} are rational functions on $X$.  A maximal minor
that is nonzero at $\xi_0$ is nonzero on a dense open subset of $Y$, so the
system has only the zero solution at the generic point of $Y$, also after
extending scalars.

\emph{Step 3: conjugates.}  Let $\overline{\mathcal K'}$ be an algebraic
closure and $\iota\colon\mathcal K'\to\overline{\mathcal K'}$ an embedding
over $\mathcal B_4$.  Put $U_\beta=\iota(y_\beta)-y_\beta$ for
$|\beta|=5$; it is a symmetric tensor because
$D_iy_\alpha=y_{\alpha+e_i}$.  Let $\mathfrak r(Y_\alpha)$ be a polynomial with
$\mathfrak r(y)=0$.  Applying $D_i$ gives $\sum_\alpha
\partial_{Y_\alpha}\mathfrak r(y)\,y_{\alpha+e_i}=0$.  Its coefficients lie in
$\mathcal B_4$, so applying $\iota$ and subtracting shows that
$\Delta_i=(\iota(y_{\alpha+e_i})-y_{\alpha+e_i})_{|\alpha|\le4}$ is annihilated
by the differentials of all relations among the $y_\alpha$.  Thus
$\Delta_i$ is tangent, at the generic point, to the closure of the image
of $y$.  By Lemma~\ref{lem:jets-torus} this tangent space is the
injective image under $dy$ of the tangent space of $Y$, so
$\Delta_i=dy(\zeta_i)$ for some $\zeta_i$ tangent to $Y\subseteq X$.  For
$|\alpha|\le3$, $y_{\alpha+e_i}\in\mathcal B_4$ and the component vanishes;
for $|\alpha|=4$ it equals $U_{\alpha+e_i}$.  So $(\zeta_i,U)$ solves
\eqref{eq:jets-system} at the generic point, and $U=0$ by Step~2.  Every
embedding over $\mathcal B_4$ fixes $y_\beta$, and $\mathcal K'/\mathcal
B_4$ is finite separable, so $y_\beta\in\mathcal B_4$.  Since
$D_iy_\alpha=y_{\alpha+e_i}$, the derivations preserve $\mathcal B_4$.
\end{proof}

\begin{proposition}\label{prop:jets-multi}
$w_\sigma/r_2(\mathbf 1)\in\mathcal B_4$ for every configuration $\sigma$.
\end{proposition}

\begin{proof}
By Lemma~\ref{lem:jets-top} all Euler derivatives of $\log\hat r$ at
$\mathbf 1$ lie in $\mathcal B_4$, hence so do all Taylor coefficients of
$\hat r$ in the variables $x_i$, $i\in I_0$.  As in
Proposition~\ref{prop:jets-simple} write $\hat r=\mathsf P/\mathsf Q$
with $\mathsf P,\mathsf Q\in\mathcal K'[x_i:i\in I_0]$ of degree at most
$2$ and $1$ in each variable and $\mathsf Q(\mathbf 1)=1$.  The linear
system asking that $\mathsf Q'(\mathbf 1)=1$ and that $\mathsf P'-\mathsf
Q'\hat r$ vanish to order $3n|V|+1$ at $\mathbf 1$ has coefficients in
$\mathcal B_4$ and a solution over $\mathcal K'$, hence one over $\mathcal
B_4$.  For any solution the cross-difference $\mathsf P'\mathsf
Q-\mathsf P\mathsf Q'$ has total degree at most $3n|V|$ and vanishes to
order $3n|V|+1$, so it is zero.  The evaluation step of
Proposition~\ref{prop:jets-simple} applies verbatim.
\end{proof}

\subsection{Proof of Theorem~\ref{thm:jets}}\label{app:jets-proof}

Let $k=3$ for simple $H$ and $k=4$ in general, and let $\mathcal M$ be
$\mathcal L$ of Proposition~\ref{prop:jets-simple} or $\mathcal B_4$
of Proposition~\ref{prop:jets-multi}.  In both cases $\mathcal M$ is
contained in the field generated by the normalized $k$-jet
(Lemma~\ref{lem:jets-closure} and the definition of $\mathcal B_4$), and
$w_\sigma/r_2(\mathbf 1)\in\mathcal M$.

(a) $w_\sigma/w_\tau$ is the quotient of two elements of $\mathcal M$.

(b) The entries of the normalized jet are entries of $J_kr_2$ divided by
$r_2(\mathbf 1)$, which is itself an entry of $J_kr_2$.  Hence
$w_\sigma=r_2(\mathbf 1)\cdot w_\sigma/r_2(\mathbf 1)$ is a rational
function of $J_kr_2$, and so is $Z_H=\sum_\sigma w_\sigma$.  The
polynomial $Z(x)=\sum_\sigma w_\sigma x^\sigma$ has coefficients in this
field, and $A_2(x)=r_2(\mathbf 1)\hat r(x)Z(x)$ with $\hat r$ recovered in
the proofs above.  The pointwise statement follows from the convention
on genericity at the beginning of this appendix.  \qed

\paragraph{What the argument uses.}
Simplicity enters only through Lemma~\ref{lem:jets-loglinear}: it makes
the two-sheet coefficients functions of the normalized base law, so that
one field carries both the finiteness and the prolongation.  With parallel
edges the colour table is an independent coordinate, and one more order
is used to separate conjugates.  Neither argument bounds the degree of
$\mathcal K/\mathcal B$ or $\mathcal K'/\mathcal B_4$, the number of
derivatives involved, or the size of the rational expressions.

\subsection{What the second jet determines}\label{app:jets-two}

We prove the three assertions in Section~\ref{sec:jets-question}.

\paragraph{Simple graphs.}
Use the notation of Appendix~\ref{app:jets-simple}.  Put
$B_{jk}=D_jD_k\log r_2$ and $T_{ijk}=D_i B_{jk}$ at the unit multiplier,
allowing repeated indices in $I_0$.  The field of the normalized $2$-jet
is $\mathcal L_2=\mathbb C(\beta_i,B_{jk}:i,j,k\in I_0)$.  Replacing
$\beta_{ab}$ by $B_{ab}=\beta_{ab}-\beta_a\beta_b$ on $\mathcal P$ gives
coordinates $y=(\beta_l,B_{ab}:\{a,b\}\in\mathcal P)$ for $\mathcal B$.
By Lemma~\ref{lem:jets-finite} the coordinate derivations in $y$ extend
uniquely to $\mathcal K$ and preserve $\mathcal L_2$, since both fields
are finite separable over $\mathcal B$.  The chain rule gives a linear
system over $\mathcal L_2$ for the symmetric tensor $T$:
\[
 T_{ijk}=\sum_{l\in I_0}(\partial_{\beta_l}B_{jk})B_{il}
 +\sum_{\{a,b\}\in\mathcal P}(\partial_{B_{ab}}B_{jk})T_{iab}.
\]
Indeed the derivations on the two sides agree on the coordinates $y$
and hence on $\mathcal K$.

At the independent model $\theta^*$ the Jacobian of $y$ is invertible by
the proof of Lemma~\ref{lem:jets-finite}, so these coefficients are
regular there.  If $j,k$ are at distinct nonadjacent vertices, $B_{jk}$
vanishes along every parameter coordinate line through $\theta^*$:
$r_2=Z$ along that line and at most one edge interacts.  At the same
vertex the identity along each such line is
$B_{jk}=\delta_{jk}\beta_j-\beta_j\beta_k$.  Thus in both cases
$\partial_{B_{ab}}B_{jk}=0$ at $\theta^*$ for every edge coordinate.
By symmetry a solution of the homogeneous system at this point can be
supported only on triples of vertices forming triangles.  Prescribing
those entries makes the system injective there and hence generically,
by a nonzero minor.  Those entries are read from the ordinary mixed
third derivatives on triangles and the normalized second jet after
dividing the derivatives by $r_2(\mathbf 1)$.  The system now gives
every $D_i\beta_\alpha$ rationally, so Proposition~\ref{prop:jets-simple}
recovers $w_\sigma/r_2(\mathbf 1)$.  In particular no third derivatives
are needed on a triangle-free graph.

\paragraph{Parallel edges.}
For two three-state vertices and $L\ge3$ parallel edges absorb the
vertex weights into the first matrix.  Write $M_e$ for the matrices,
$W$ for their entrywise product and $Z=x^{\mathsf T}Wy$ for the base
polynomial.  For pairs $I=\{a,b\}$, $J=\{c,d\}$ put
$P_{IJ}(M)=(M_{ac}M_{bd}+M_{ad}M_{bc})/2$.  By
Lemma~\ref{lem:jets-multiplier},
\[
 A_2-Z^2=\sum_{I,J}C_{IJ}x_ax_by_cy_d,\qquad
 C_{IJ}=4\left(\prod_e P_{IJ}(M_e)-P_{IJ}(W)\right).
\]
The image of $(W,C)$ has dimension at least $9+8$.  Indeed $W$ is
free.  At fixed $W$ vary the first two matrices, compensating in the
last.  Evaluate at matrices with entries one except for the upper left
$2\times2$ blocks of the first two, whose entries in row order are
powers of $t>1$ with respective exponents
$A=(5,3,2,1)$ and $B=(1,2,2,-1)$.  For a rectangle let
$\chi_e=(M_e)_{ac}(M_e)_{bd}/((M_e)_{ad}(M_e)_{bc})$.  Since
$\prod_e P_{IJ}(M_e)=2^{-L}W_{ad}W_{bc}\prod_e(1+\chi_e)$, its
logarithmic differential at this point is
\[
 \sum_{e=1,2}\left(\frac{\chi_e}{1+\chi_e}-\frac12\right)d\log\chi_e .
\]
Here the last matrix is all ones.  In the four log coordinates
$u,v,w,z$ of each block the nine log cross ratios are, up to sign,
the forms
\[
 l\in\{u,v,w,z,u-v,w-z,u-w,v-z,u-v-w+z\}.
\]
All $l(A)>0$, so as $t\to\infty$ the doubled rows tend to
$(l,\operatorname{sgn}(l(B))l)$.  Both sign groups span four dimensions:
the positive group consists of $u,v,w,w-z,v-z$ and the negative group
of the remaining four forms.  Adding and subtracting the two blocks
gives rank eight, hence a nonzero minor at finite $t$.  This rank test
for the coefficient map is valid even at singular matrices.

The full $2$-jet has at most $1+4+10=15$ independent entries after
fixing the reference multipliers.  Its generic fibre in the image of
$(W,C)$ therefore has dimension at least two.  Given $W$ and this jet,
the matrix of mixed $x,y$ derivatives of $Z(r_2-Z)$ at one is known.
It equals $UCU^{\mathsf T}$, where $U_{aI}=[a\in I]$ is invertible
for three states.  Thus $W$ determines $C$ on the fibre, and normalizing
$W$ loses at most one dimension.

\paragraph{Exceptional positive weights.}
On a simple binary cycle of length $k\ge3$ take unit vertex weights and
edge factors $1+t_e\sigma_v\sigma_w$, with spins $\pm1$, $|t_e|<1$ and
$\tau=\prod_e t_e=(-3+\sqrt5)/2$.  Write the multipliers locally as
$x_{v,\pm}=s_v\exp(\pm h_v)$ and first set $s_v=1$.  At $h=0$ the
one-turn transfer matrix has eigenvalues $2^k,2^k\tau$, so its trace
is $Z_0=2^k(1+\tau)$ and its determinant is $D=4^k\tau=-Z_0^2$.
The determinant is unchanged by $h$.  The two possible monodromies
give $A_2=\tfrac12\big(Z(h)^2+(Z(h)^2-2D)\big)$, hence
\[
 r_2(h)-2Z_0=\frac{(Z(h)-Z_0)^2}{Z(h)}=O(\|h\|^4)
\]
by spin reversal.  Restoring the factor $\prod_v s_v$ gives identical
full $3$-jets throughout this family.  The distributions vary because
the coefficient of $\sigma_v\sigma_w$ in the log probability is
$\operatorname{arctanh}(t_e)$ on each edge.

\clearpage
\section{Transfer matrices and binary bicyclic models}\label{app:thresholds}

This appendix proves the propositions of Section~\ref{sec:thresholds}.
The arguments use three ingredients only: the cycle index of the uniform
permutations that glue the sheets, elimination in a small number of
coordinates, and elementary facts on gcds and resultants over function
fields.

The unicyclic components that appear after cutting a basis of the
bicircular matroid are the components of the cycle-rooted spanning forests
that index those bases \cite[Sec.~2]{GJ}, and such forests, weighted by
the monodromy of a connection around each cycle, are the terms of the
determinant formulas for bundle Laplacians of Forman and
Kenyon~\cite{Forman}, \cite[Thm.~1 and Sec.~4.2]{Ken}.  In those formulas the
connection is given and the output is a determinant.  Here no connection,
matroid basis or monodromy is supplied: the transfer matrix around a
cycle is unknown, and only the ratios $A_m/A_1$ at one external field are
observed.  The multidegree conventions of~\cite{KM} used in earlier work on
the incidence ring play no role.

\paragraph{Computer algebra.}
Some steps are identities between explicit polynomials with rational
coefficients, or the evaluation of explicit polynomials at one rational
point, or a rank computation modulo a prime.  These steps are marked
\emph{(computation)} below and are collected in
Appendix~\ref{app:thr-computations}.  Each was carried out in exact
arithmetic, without floating point or random choices.  All other steps,
in particular every passage from one point or one identity to a generic
statement, are proved in the text.

\subsection{Reductions and generic tools}\label{app:thr-tools}

The setting is that of Section~\ref{sec:thr-def}.  A \emph{returning path}
at a vertex $v$ is a path of length at least two whose two ends are $v$
and whose interior vertices have degree two; two parallel edges form a
returning path of length two.

Leaves and vertices of degree two whose neighbours are distinct are removed
by Lemma~\ref{lem:model-wiring}, which preserves every $A_m$, the degree
$N_q$, and the Bethe values, and maps generic weights dominantly to generic
weights.  We add the case that the lemma excludes.

\begin{lemma}[Returning paths]\label{lem:thr-wiring}
\begin{enumerate}
\item Let $P$ be a returning path at $v$ with product matrix $T$, interior
  vertex weights included, taken in a fixed direction along $P$.  In an
  $m$-sheeted cover the path contributes, after summing over its interior
  vertices, $\prod_{k=1}^mT_{x_kx_{\pi(k)}}$, where $x_k$ is the state of
  the sheet $k$ of $v$ and $\pi$ is the product of the permutations along
  $P$, a uniform permutation independent of all other edges.
\item If one edge matrix on $P$ is varied while the others are fixed and
  invertible, $T$ ranges over all matrices.  Hence after the reductions the
  matrices of the returning paths, the vertex weights at the branch
  vertices, and the matrices of the remaining edges are again independent
  and generic.
\end{enumerate}
\end{lemma}

\begin{proof}
(1) is the computation in the proof of Lemma~\ref{lem:model-wiring}(2),
applied successively along $P$, with both ends at $v$.  (2) is clear.
\end{proof}

No self-loop is introduced: a returning path is kept as a path, and only
the formula in~(1) is used.

\begin{lemma}[Realization]\label{lem:thr-realize}
Let $c_1,\ldots,c_n$ be algebraically independent functions of the weights,
regular on a nonempty open set $U_0$ of weight space.  For every nonempty
open $U\subseteq U_0$ there is a proper Zariski closed $E\subset\mathbb C^n$
with $\mathbb C^n\setminus E\subseteq c(U)$.  Consequently, let
$\Psi:\mathbb C^n\dashrightarrow\mathbb C^n$ be a dominant rational map,
regular off a proper closed set.  For generic $y$ every point of
$\Psi^{-1}(y)$ is $c(w)$ for some $w\in U$.
\end{lemma}

\begin{proof}
By Chevalley's theorem~\cite[Tag~054K]{Stacks} $c(U)$ is constructible, and it is dense because
the $c_i$ are independent; hence it contains a dense open set.  The
closure of $\Psi(E)$ and of the image of the indeterminacy locus have
dimension less than $n$, so a generic $y$ avoids them.
\end{proof}

This lemma is how all candidate scales below are shown to be realized by
generic models: the candidates are points of a fibre of an explicit map
$\Psi$, expressed in independent coordinates of the model.

\begin{lemma}[Specialization]\label{lem:thr-special}
Substitute for the weights of $H$ functions of new parameters, so that
$Z\ne0$ after the substitution and the substituted $r_2,\ldots,r_j$ are
algebraically independent.  Then $r_2,\ldots,r_j$ are algebraically
independent for $H$, and the degree of $Z$ over $K_j$ is at least the
degree of the substituted $Z$ over the substituted $K_j$ (both may be
infinite).
\end{lemma}

\begin{proof}
A polynomial relation among the ratios becomes, after clearing
denominators, a polynomial identity in the weights, which survives the
substitution.  If $\sum_{i\le D}c_i(r)Z^i=0$ with polynomial coefficients and
$c_D\ne0$, then $c_D$ stays nonzero after substitution because the
substituted ratios are independent, so the substituted $Z$ has degree at
most $D$.
\end{proof}

The specializations used are:
\begin{enumerate}
\item[(S1)] setting the vertex weights of some states to zero, which yields
  a model with fewer states and generic restricted matrices;
\item[(S2)] giving an edge the all-ones matrix, which removes it from every
  cover;
\item[(S3)] giving the edges of a spanning tree the identity matrix.  Then
  the states along the tree agree; relabelling the sheets successively from
  a root makes all tree permutations the identity while the others stay
  independent and uniform.  The $\nu$ remaining edges become returning
  paths at one effective vertex, as for $\nu$ cycles sharing one vertex
  with all but one edge of each cycle equal to the identity.
\end{enumerate}

\begin{lemma}\label{lem:thr-gcd}
Let $K$ be a field of characteristic zero, $Z$ transcendental over $K$, and
$f,Q\in K[\gamma]$ with $\deg f=\tau\ge1$ and $Q(0)\ne0$.  Put
$\mathsf r=f(Z)$ and $\mathsf r'=Q(Z)/Z$.
\begin{enumerate}
\item $f(\gamma)-\mathsf r$ is irreducible over $K(\mathsf r)$ with $\tau$ distinct
  roots; thus $[K(\mathsf r,Z):K(\mathsf r)]=\tau$.
\item In $K(Z)[\gamma]$ the monic gcd of $f(\gamma)-\mathsf r$ and $Q(\gamma)-\gamma\mathsf r'$ is
  $\gamma-Z$.  In particular $Z\in K(\mathsf r,\mathsf r')$.
\end{enumerate}
\end{lemma}

\begin{proof}
(1) As a polynomial in $\mathsf r$ with coefficients in $K[\gamma]$, $f(\gamma)-\mathsf r$
has degree one and content one, so it is irreducible in $K[\mathsf r,\gamma]$, and
in $K(\mathsf r)[\gamma]$ by Gauss's lemma; it is separable in characteristic
zero.

(2) The ring $R=K[Z][\gamma]/(f(\gamma)-f(Z))$ is free of rank $\tau$ over $K[Z]$
because the leading coefficient of $f$ lies in $K^\times$.  Let
$g=ZQ(\gamma)-\gamma Q(Z)=Z(Q(\gamma)-\gamma\mathsf r')$.  Over $K(Z)$ the corank of
multiplication by $g$ on $R\otimes K(Z)$ is the degree of
$\gcd(f(\gamma)-f(Z),g)$.  At $Z=0$ multiplication by $g=-\gamma Q(0)$ on
$K[\gamma]/(f(\gamma)-f(0))$ has corank one, since $\gamma$ divides $f(\gamma)-f(0)$ and the
kernel of multiplication by $\gamma$ is spanned by the class of
$(f(\gamma)-f(0))/\gamma$.  Corank can only drop under generization, so the gcd has
degree at most one; it contains $\gamma-Z$.  Since the two polynomials have
coefficients in $K(\mathsf r,\mathsf r')$ and gcds do not change under field
extension, $\gamma-Z$ has coefficients in $K(\mathsf r,\mathsf r')$.
\end{proof}

The formal value $Z=0$ in the proof is a specialization of an
indeterminate; no model with vanishing partition function is used.

\subsection{Comparison of the thresholds}\label{app:thr-compare}

\begin{proof}[Proof of Proposition~\ref{prop:thr-compare}]
(1) $K_m=F_{\rm cov}$ holds if and only if both $K_m=K_m(Z)$, i.e.\
$Z\in K_m$, and $K_m(Z)=F_{\rm cov}$.  Both conditions are monotone in $m$.

(2) The degree formula is multiplicativity of degrees.  For the counting
statement let $L$ be as in Theorem~\ref{thm:recovery}, so that
$F_{\rm cov}=K_L$, and by
Corollary~\ref{cor:rec-common-open} every $A_i$ is given on one nonempty open set of
weights by a fixed rational expression in $r_2,\ldots,r_L$.  Hence the
entire sequence of a generic model is determined by its prefix through
$L$.  Let $Y_j$ be the closure of the image of $(r_2,\ldots,r_j)$.  The
projection $Y_L\to Y_m$ is dominant and generically finite of degree
$e=[K_L:K_m]$.  Choose a primitive element $\alpha$ of $K_L/K_m$ with
minimal polynomial $p$; off the zeros of its discriminant and of the
denominators of its coefficients, $p$ has $e$ distinct roots, and the
coordinates of $Y_L$ are polynomials in $\alpha$ over $K_m$ while $\alpha$
is a rational function on $Y_L$.  Removing finitely many further proper
closed sets, where these identities or the equations of $Y_L$ acquire
poles, every root gives a distinct point of $Y_L$ over the given point of
$Y_m$.  The images in $Y_m$ of proper closed subsets of $Y_L$ that are not
realized by generic weights have dimension less than $\dim Y_m$ by
Lemma~\ref{lem:thr-realize}, so for generic $r_2,\ldots,r_m$ all $e$
points are realized.  The same argument for the intermediate field
$K_m(Z)$ counts the values of $Z_H$, and the quotient counts the
sequences sharing a value.

(3) Let $j$ be as stated.  For $m<j$, $Z\notin K_m\subseteq K_j$.  If
$m\ge j$ and $Z\in K_m$, then $K_m\supseteq K_j(Z)=F_{\rm cov}$; hence
$m_{\rm all}\le m_Z$, and $m_Z\le m_{\rm all}$ always.  Over $K_j$ the
element $Z$ generates $F_{\rm cov}$, so $Z\in K_m$ exactly when the
ratios $r_{j+1},\ldots,r_m$ take distinct values on the conjugates of $Z$.
\end{proof}

\begin{remark}[A finite test]\label{rem:thr-test}
For a fixed graph and $q$ the numbers $m_Z$ and $m_{\rm all}$ can be
decided by ideal membership.  Let $w$ be the weights and $w'$ a second
copy, $Z'=A_1(w')$, $k=\mathbb Q(w)$, and
\[
  I_m=\big\langle ZA_i(w')-A_i(w)Z':2\le i\le m\big\rangle
  \subseteq k[w',1/Z'] .
\]
Then $m_Z$ is the least $m$ with $Z'-Z\in I_m$, and $m_{\rm all}$ is the
least $m$ with $A_i(w')-A_i(w)\in I_m$ for $1\le i\le L$.  Indeed, with
$A=\mathbb C[r_2,\ldots,r_m]$ and $B=\mathbb C[w',1/Z']$ the quotient is
$k\otimes_AB=k\otimes_{K_m}\big((A\setminus\{0\})^{-1}B\big)$; the second
factor is a domain, so multiplication by a nonzero weight polynomial stays
injective and no further localization is needed.  For $f\in k$ one has
$f\otimes1=1\otimes f$ in $k\otimes_{K_m}k$ if and only if $f\in K_m$.
No complexity bound is claimed.
\end{remark}

\begin{remark}[A special family]\label{rem:thr-special}
On the triangle with three states let the transfer matrix around the cycle
have eigenvalues $\gamma,\ \gamma a,\ \gamma b$ with $b=-a/(1+a)$.  Such models exist with
all cells positive for $\gamma>0$ and small $a>0$: fix a real orthogonal matrix
whose first column is $\mathbf 1/\sqrt3$, put on each edge the matrix with
the same eigenvectors and real cube roots of the eigenvalues, and take
vertex weights one; as $a\to0^+$ the edge matrices tend to a positive
constant matrix.  Then $e_2(\operatorname{eig}T)=0$, so by
\eqref{eq:thr-unicyclic}
\[
  A_2=Z^2,\qquad A_3=Z^3+e_3,\qquad
  \sum_{m\ge0}A_mu^m=(1-Zu-e_3u^3)^{-1},
\]
and $e_3/Z^3=ab/(1+a+b)^3$ is not constant in $a$.  Within this family
$r_2=Z$, while $r_3$ is needed for the sequence.  The family is not
generic, and a recovery procedure restricted to it may use $e_2=0$.
\end{remark}

\subsection{Unicyclic graphs}\label{app:thr-unicyclic}

\begin{proof}[Proof of Proposition~\ref{prop:thr-unicyclic}(1)]
By Lemmas~\ref{lem:model-wiring} and~\ref{lem:thr-wiring} the trees are absorbed and the cycle becomes
one returning path with matrix $T$ (for a cycle of two parallel edges,
directly).  In an $m$-sheeted cover the uniform permutation $\pi$ around
the cycle contributes $\operatorname{tr}T^d$ for each of its cycles of
length $d$.  The probability of the cycle type with $n_d$ cycles of length
$d$ is $\prod_d(d^{n_d}n_d!)^{-1}$, hence
\[
  \sum_{m\ge0}A_mu^m=\exp\Big(\sum_{d\ge1}\frac{u^d}{d}\operatorname{tr}T^d\Big)
  =\det(I-uT)^{-1}=\sum_{m\ge0}h_m(\operatorname{eig}T)u^m .
\]
Subtracting the constant term and dividing by $Z$ gives
\eqref{eq:thr-unicyclic}.  By Lemma~\ref{lem:thr-wiring}(2) $T$ is a
generic matrix, and diagonal matrices already give arbitrary
characteristic polynomials, so $d_1,\ldots,d_q$ are independent.  The
$A_m$ are polynomials in the $d_k$, and conversely $d_1,\ldots,d_q$ are
determined triangularly by $A_1,\ldots,A_q$; hence
$F_{\rm cov}=\mathbb C(d_1,\ldots,d_q)$.
\end{proof}

Put $\mathcal Y(u)=\sum_{m\ge1}r_mu^m$ with $r_1=1$.  For $\gamma\ne0$ define
\begin{equation}\label{eq:thr-fk}
  f_k(\gamma)=\frac1\gamma[u^k]\frac1{1+\gamma\mathcal Y(u)}
  =\sum_{j=1}^k(-1)^j\gamma^{j-1}[u^k]\mathcal Y(u)^j,\qquad
  D_\gamma(u)=1+\gamma\sum_{k=1}^qf_k(\gamma)u^k .
\end{equation}
The polynomial $f_k$ involves $r_2,\ldots,r_k$ only, has degree $k-1$ in
$\gamma$ with leading coefficient $(-1)^k$, and constant term $-r_k$; in
particular $f_1=-1$.  Since $(1+Z\mathcal Y)^{-1}=P_T$, a value $\gamma\ne0$ is
compatible with \eqref{eq:thr-unicyclic} through $u^{q+1}$, for some
polynomial of degree at most $q$ with constant term one, if and only if
$f_{q+1}(\gamma)=0$, and then that polynomial is $D_\gamma$.  The condition
$-[u]D_\gamma=\gamma$ is automatic.

\begin{proof}[Proof of Proposition~\ref{prop:thr-unicyclic}(2)]
Let $V=\{(\gamma,r_2,\ldots,r_{q+1}):\gamma\ne0,\ f_{q+1}(\gamma)=0\}$.  The maps
\[
  (d_1,\ldots,d_q)\longmapsto
  \big(\gamma=-d_1,\ r_k=[u^k](P^{-1}-1)/\gamma\big),\qquad
  (\gamma,r)\longmapsto d_k=\gamma f_k(\gamma),
\]
with $P=1+\sum d_ku^k$, are inverse isomorphisms between $\{d_1\ne0\}$
and $V$.  The projection $V\to\mathbb C^q$, $(\gamma,r)\mapsto r$, is finite
because $f_{q+1}$ has constant leading coefficient in $\gamma$, and it is
dominant.  Hence $r_2,\ldots,r_{q+1}$ are independent.  As a polynomial in
$r_{q+1}$, $f_{q+1}$ has degree one with coefficient $-1$, so it is
irreducible over $K_{q+1}$ in $\gamma$ and has $q$ distinct nonzero roots for
generic $r$; $Z$ is one of them, so $[K_{q+1}(Z):K_{q+1}]=q$.  Distinct
roots $\gamma$ give distinct $D_\gamma$.  By Lemma~\ref{lem:thr-realize} applied to
the coordinates $d_1,\ldots,d_q$ and to $\Psi=$ projection, for generic
$r$ every point of $V$ over $r$ is realized by a generic model.
\end{proof}

\begin{proof}[Proof of Proposition~\ref{prop:thr-unicyclic}(3)]
We show that, generically,
\begin{equation}\label{eq:thr-gcd-unicyclic}
  \gcd(f_{q+1},f_{q+2})=\gamma-Z .
\end{equation}
Both polynomials vanish at $Z$.  Put $v=\gamma/Z-1$ and $B=P_T-1$.  From
$1+\gamma\mathcal Y=(1-vB)/(1+B)$ we get
$(1+\gamma\mathcal Y)^{-1}=1+(\gamma/Z)B/(1-vB)$, hence
\[
  Zf_k(\gamma)=[u^k]\sum_{j\ge1}v^{j-1}B^j .
\]
Specialize $B=au+bu^q$ with $ab\ne0$, a point of the coefficient space with
$d_1=a\ne0$.  Then
\[
  Zf_{q+1}=v^qa^{q+1}+2vab,\qquad
  Zf_{q+2}=v^{q+1}a^{q+2}+3v^2a^2b+\mathbf 1_{q=2}\,vb^2 .
\]
The root $v=0$ of the first is simple.  At any other root, subtracting
$va$ times the first from the second leaves $v^2a^2b+\mathbf1_{q=2}vb^2$,
which is nonzero for $q>2$, and for $q=2$ equals $vb(va^2+b)=-vb^2\ne0$
because $va^2=-2b$.  The degrees $q$ and $q+1$ of the two polynomials do
not drop, since their leading coefficients are constants.  Hence at this
point the gcd is linear, and by semicontinuity of the corank of the
matrix below the gcd is linear at the generic point, which
gives~\eqref{eq:thr-gcd-unicyclic}.

For the computation put $f=f_{q+1}$, $g=f_{q+2}$, and let $S$ be the square
matrix of size $2q+1$ whose columns are the coefficient vectors, in the
basis $1,\gamma,\ldots,\gamma^{2q}$, of $\gamma^jf$ for $0\le j\le q$ and of $\gamma^jg$ for
$0\le j<q$.  The column space is $\{\mathsf Af+\mathsf Bg:\deg\mathsf
A\le q,\ \deg\mathsf B<q\}$, and the space of pairs $(\mathsf A,\mathsf
B)$ with $\mathsf Af+\mathsf Bg=0$ has dimension equal to the degree of the
gcd.  Thus $S$ has rank $2q$, and its left kernel is spanned by
$(1,Z,\ldots,Z^{2q})$, i.e.\ by evaluation at the common root.  The entries
of $S$ are polynomials in $r_2,\ldots,r_{q+2}$, so $Z$ is the quotient of
two entries of a kernel vector.  Then $P_T=D_Z$ by \eqref{eq:thr-fk}, and
$F_{\rm cov}=\mathbb C(d_1,\ldots,d_q)\subseteq K_{q+2}$.  Finally
$\operatorname{tr}T^d=[u^d](-uP_T'/P_T)$, so the contribution of every
cycle type of the permutation is determined as well.
\end{proof}

When the input is a jet of finite order of the ratios instead of their
values, the same minor of $S$ is a unit at a generic point, and the same
computation returns the jets of $Z$ and of all $A_m$ to that order.

\subsection{The figure eight}\label{app:thr-eight}

Let $v$ be the branch vertex and $T^{(1)},T^{(2)}$ the matrices of the two
returning paths.  If $k$ sheets of $v$ carry state $1$, then in
Lemma~\ref{lem:thr-wiring}(1) the number $J$ of sheets sent from state $1$
to state $0$ equals the number sent from $0$ to $1$, so the path contributes
\[
  (T_{00})^{m-k}(T_{11})^k(1+\varkappa_1)^J,\qquad
  \varkappa_1=\frac{T_{01}T_{10}}{T_{00}T_{11}}-1 .
\]
Absorb the diagonal factors into the weights $U,V$ of the states $0,1$ of
$v$, and let $\varkappa_1,\varkappa_2$ be the parameters of the two paths.  Counting
the $i$-subsets of the state-$1$ sheets that are all sent to state $0$,
\begin{equation}\label{eq:thr-Lm}
  \mathbb E(1+\varkappa_1)^J=L_m(k;\varkappa_1)
  =\sum_{i=0}^{\min(k,m-k)}
     \frac{\binom ki\binom{m-k}i}{\binom mi}\varkappa_1^i ,
\end{equation}
and therefore
\begin{equation}\label{eq:thr-eight}
  A_m=\sum_{k=0}^m\binom mkU^{m-k}V^kL_m(k;\varkappa_1)L_m(k;\varkappa_2).
\end{equation}

\begin{proof}[Proof of Proposition~\ref{prop:thr-bicyclic}, figure eight]
Put $w=UV$, $\phi=w(\varkappa_1+\varkappa_2)$ and $\psi=w\varkappa_1\varkappa_2$.  The four
functions $Z=U+V$, $w$, $\phi$, $\psi$ are independent: $U,V$ and
$\varkappa_1,\varkappa_2$ are recovered from quadratic equations, and by
Lemma~\ref{lem:thr-wiring}(2) $U,V,\varkappa_1,\varkappa_2$ are independent.  Pair the
terms $k$ and $m-k$ of~\eqref{eq:thr-eight} with $k\le m/2$; their sum is
$w^k(U^{m-2k}+V^{m-2k})$ times a symmetric polynomial in $\varkappa_1,\varkappa_2$,
counted once if $m=2k$.  For indices $i\ge j$ with $i\le k$,
\[
  w^k(\varkappa_1^i\varkappa_2^j+\varkappa_1^j\varkappa_2^i)
   =w^{k-i}\psi^j\big((w\varkappa_1)^{i-j}+(w\varkappa_2)^{i-j}\big),
\]
and $w\varkappa_1,w\varkappa_2$ have elementary symmetric functions $\phi$ and
$w\psi$.  Hence every $A_m$ is a polynomial in $Z,w,\phi,\psi$, and
$F_{\rm cov}=\mathbb C(Z,w,\phi,\psi)$.  From~\eqref{eq:thr-Lm} and
\eqref{eq:thr-eight}, $A_2=Z^2+\phi+\psi/2$ and
$A_3=Z^3+2\phi Z+4\psi Z/3$, so
\[
  \phi=4r_2Z-\tfrac32r_3-\tfrac52Z^2,\qquad \psi=3(r_3-2r_2Z+Z^2),
\]
and \emph{(computation)}
\[
  A_4=\phi^2+\phi\psi+3\phi Z^2+\psi^2/6-\psi w/2+9\psi Z^2/4+Z^4 ,
\]
which is linear in $w$ with coefficient $-\psi/2\ne0$.  Hence
$\mathbb C(Z,w,\phi,\psi)=\mathbb C(Z,r_2,r_3,r_4)$ and
$Z,r_2,r_3,r_4$ are independent.  Substituting into $A_5/Z$ and $A_6$ gives
\emph{(computation)}
\[
  r_5=f(Z),\qquad r_6=Q(Z)/Z,\qquad f,Q\in K_4[\gamma],\quad
  [\gamma^4]f=-\tfrac34,\quad Q(0)=\tfrac9{20}r_3^3\ne0 .
\]
Lemma~\ref{lem:thr-gcd} with $K=K_4$, $d=4$ gives
$[K_5(Z):K_5]=4$ and $Z\in K_6$, so $F_{\rm cov}=K_6$.  The candidates
are the roots of $f(\gamma)=r_5$; with the independent coordinates
$Z,r_2,r_3,r_4$ and $\Psi(\gamma,r_2,r_3,r_4)=(r_2,r_3,r_4,f(\gamma))$,
Lemma~\ref{lem:thr-realize} shows that all four are realized.
\end{proof}

\subsection{The theta graph}\label{app:thr-theta}

Let the three paths join $v_1$ to $v_2$ with product matrices $T_1,T_2,T_3$,
and let $\omega_{00},\omega_{01},\omega_{10},\omega_{11}$ be the weight of
one sheet with the indicated states at $(v_1,v_2)$, products of the three
path entries and the two vertex weights.  Put
$t_i=T_{i,00}T_{i,11}/(T_{i,01}T_{i,10})$ and
\[
  p=\omega_{00}+\omega_{11},\quad p'=\omega_{01}+\omega_{10},\quad
  X=\omega_{00}\omega_{11},\quad Y=\omega_{01}\omega_{10},\quad
  S_1=Y\textstyle\sum_it_i,\quad S_2=Y\sum_{i<j}t_it_j .
\]
Then $Y\prod_it_i=X$.  The six functions $p,p',X,Y,S_1,S_2$ are
independent: two quadratics recover the $\omega$'s, a cubic recovers the
$t_i$, and a prescribed generic tuple is realized by choosing two path
matrices with prescribed cross ratios and determining the third cellwise.

\paragraph{The finite sum.}
In an $m$-sheeted cover the three $2\times2$ tables of state pairs along the
three paths have the same row sums and the same column sums.  Writing the
smallest $00$ entry as $n_{00}$, they are, in some order,
\[
  \begin{pmatrix} n_{00}+j & n_{01}+\ell-j\\ n_{10}+\ell-j & n_{11}+j
  \end{pmatrix},\qquad j\in\{0,j_0,\ell\},\quad 0\le j_0\le\ell,
\]
with $n_{00}+n_{01}+n_{10}+n_{11}=m-2\ell$, uniquely.  Counting state
assignments at $v_1,v_2$ and the probability of each table for a uniform
permutation, the contribution is
\begin{multline}\label{eq:thr-theta-sum}
  \frac{\big((n_{00}+n_{01}+\ell)!(n_{10}+n_{11}+\ell)!
             (n_{00}+n_{10}+\ell)!(n_{01}+n_{11}+\ell)!\big)^2}
       {m!\prod_{j}(n_{00}+j)!(n_{01}+\ell-j)!(n_{10}+\ell-j)!(n_{11}+j)!}\\
  \times\omega_{00}^{n_{00}}\omega_{01}^{n_{01}}\omega_{10}^{n_{10}}
   \omega_{11}^{n_{11}}\,Y^\ell\!\!\sum_{(j_1,j_2,j_3)}\prod_{i=1}^3t_i^{j_i},
\end{multline}
where the product in the denominator runs over the three values of $j$
with multiplicity and the last sum is over the distinct orderings of
$(0,j_0,\ell)$.  The coefficient is invariant under exchanging
$n_{00}\leftrightarrow n_{11}$ and $n_{01}\leftrightarrow n_{10}$, so the
$\omega$-monomials combine into power sums of two roots.  With
$P_i=\sum_j(Yt_j)^i$ and $Q_i=\sum_j(X/t_j)^i$, $P_0=Q_0=3$, the last factor
of~\eqref{eq:thr-theta-sum} is $1$ if $\ell=0$, $P_\ell$ if $j_0=0<\ell$,
$Q_\ell$ if $j_0=\ell>0$, and for $0<j_0<\ell$
\[
  P_{\ell-j_0}Q_{j_0}-(XY)^{\min(j_0,\ell-j_0)}
  \begin{cases}P_{\ell-2j_0},&\ell\ge2j_0,\\ Q_{2j_0-\ell},&\ell<2j_0 .\end{cases}
\]
The elementary symmetric functions of $Yt_j$ and of $X/t_j$ are
$(S_1,YS_2,XY^2)$ and $(S_2,XS_1,X^2Y)$.  Thus every $A_m$ is a polynomial
in $p,p',X,Y,S_1,S_2$.

\begin{proof}[Proof of Proposition~\ref{prop:thr-bicyclic}, theta]
Introduce
\begin{gather*}
  Z=p+p',\quad \theta_1=S_1+S_2-3(X+Y),\quad v=S_1-S_2+X-Y,\\
  \theta_2=(p-p')v,\quad \theta_3=v^2,\quad \theta_4=(X-Y)v,\quad
  \theta_5=\theta_3(X+Y).
\end{gather*}
If $\theta_3\ne0$, a choice of $v=\pm\sqrt{\theta_3}$ recovers
$p,p',X,Y,S_1,S_2$, so $Z,\theta_1,\ldots,\theta_5$ are independent.  The
two choices differ by
$(p,p',X,Y,S_1,S_2)\leftrightarrow(p',p,Y,X,S_2,S_1)$, which is induced by
exchanging the two states at $v_2$ (it replaces $t_i$ by $1/t_i$).  This
exchange preserves every $A_m$, and the map from weights to the six
coordinates is dominant, so every $A_m$ lies in the fixed field
$\mathbb C(Z,\theta_1,\ldots,\theta_5)$.  From~\eqref{eq:thr-theta-sum},
\emph{(computation)}
\[
\begin{aligned}
  A_2&=Z^2+\theta_1/2,\\
  A_3&=Z^3+\theta_1Z+\theta_2/3,\\
  A_4&=Z^4+\tfrac32\theta_1Z^2+\tfrac14\theta_1^2+\tfrac34\theta_2Z
       -\tfrac1{12}\theta_3-\tfrac12\theta_4,\\
  A_5&=Z^5+2\theta_1Z^3+\tfrac34\theta_1^2Z+\tfrac65\theta_2Z^2
       +\tfrac3{10}\theta_1\theta_2-\tfrac3{20}\theta_3Z-\tfrac65\theta_4Z,
\end{aligned}
\]
and $A_6$ is $-\theta_5/10$ plus a polynomial in $Z,\theta_1,\ldots,\theta_4$.
The determinant of the coefficients of $\theta_3,\theta_4$ in $A_4,A_5$ is
$Z/40$.  Hence, from $A_i=Zr_i$ for $2\le i\le6$, the coordinates
$\theta_1,\ldots,\theta_5$ are recovered successively, $Z,r_2,\ldots,r_6$
are independent, and $F_{\rm cov}=\mathbb C(Z,r_2,\ldots,r_6)$.
Substituting into $A_7/Z$ and $A_8$ gives \emph{(computation)}
\[
  r_7=f(Z),\qquad r_8=Q(Z)/Z,\qquad f,Q\in K_6[\gamma],\quad
  [\gamma^6]f=-\tfrac{81}{70},\quad Q(0)=\tfrac{20}{21}r_5^2\ne0 ,
\]
and no denominator involving $v$ or $\theta_3$ remains.  Lemmas
\ref{lem:thr-gcd} and~\ref{lem:thr-realize} conclude as for the figure
eight: six realized candidates at seven sheets, $Z\in K_8$ and
$F_{\rm cov}=K_8$.
\end{proof}

\subsection{The dumbbell: the scale}\label{app:thr-dumbbell}

Let $v_1,v_2$ be the branch vertices.  Absorb the diagonals of the two
returning paths as for the figure eight, with parameters $\varkappa_1$ at $v_1$
and $\varkappa_2$ at $v_2$.  By Lemma~\ref{lem:model-wiring} the connecting path
is one edge; let $\Omega$ be its matrix multiplied by the two vertex
weights and divided by its total sum $Z$.  Relabelling the sheets of $v_2$
makes the bridge permutation the identity, and the two returning
permutations stay independent and uniform.  Let $\xi,\eta$ be the row and
column sums of $\Omega$ and $e=(1,-1)^{\mathsf T}$; then
\[
  \Omega=\xi\eta^{\mathsf T}+\varepsilon\,ee^{\mathsf T},\qquad
  \varepsilon=\det\Omega ,
\]
since $\xi_0+\xi_1=\eta_0+\eta_1=1$.  The six functions
$Z,\xi_0,\eta_0,\varepsilon,\varkappa_1,\varkappa_2$ are independent.

\paragraph{The normalized averages.}
Let $B_m=A_m/Z^m$ and $F_m(U)=\sum_{i\le m/2}\binom{m-i}iU^i$.  For
$X_0+X_1=1$ one has
\[
  \sum_k\binom mkX_0^{m-k}X_1^kL_m(k;\varkappa_1)=F_m(\varkappa_1 X_0X_1),
\]
because the coefficient of $\varkappa_1^i$ is
$\sum_k\binom{m-i}i\binom{m-2i}{k-i}(X_0X_1)^i$.  Put
\[
  p_1=\varkappa_1\xi_0\xi_1,\quad \alpha=\varkappa_1(\xi_1-\xi_0),\qquad
  p_2=\varkappa_2\eta_0\eta_1,\quad \beta=\varkappa_2(\eta_1-\eta_0),
\]
\[
  L_j=[h^j]F_m(p_1+\alpha h-\varkappa_1 h^2),\qquad
  R_j=[h^j]F_m(p_2+\beta h-\varkappa_2 h^2).
\]
Expanding $\prod_i\Omega_{x_iy_i}$ and choosing the $j$ sheets on which the
term $\varepsilon ee^{\mathsf T}$ is used, symmetry gives the value
$L_j/\binom mj$ on the left for each such set, and likewise on the right, so
\begin{equation}\label{eq:thr-dumbbell-sum}
  B_m=\sum_{j=0}^m\varepsilon^j\,L_jR_j\Big/\binom mj .
\end{equation}
Now put
\[
\begin{aligned}
  t&=\varepsilon\alpha\beta,& w&=\varepsilon^2\varkappa_1\varkappa_2,&
  c_1&=\varepsilon^2\varkappa_2\alpha^2,& c_2&=\varepsilon^2\varkappa_1\beta^2,\\
  x&=p_1+p_2,& y&=p_1p_2,& k_1&=c_1+c_2,& k_2&=p_2c_1+p_1c_2 .
\end{aligned}
\]
Since $c_1c_2=wt^2$,
\begin{equation}\label{eq:thr-dumbbell-rel}
  k_2^2-xk_1k_2+yk_1^2+(x^2-4y)wt^2=0 .
\end{equation}
The field $\mathbb C(Z,x,y,t,w,k_1,k_2)$ has transcendence degree $6$:
$p_1,p_2$ come from a quadratic, $c_1,c_2$ are then determined when
$p_1\ne p_2$, and for $w\ne0$ the relations $\varkappa_1=c_1/w+4p_1$,
$\varkappa_2=c_2/w+4p_2$ leave finitely many choices of $\xi,\eta,\varepsilon$.
Choosing $i$ and $k$ quadratic terms on the two sides
of~\eqref{eq:thr-dumbbell-sum}, the product is, up to integers, signs and
powers of $p_1,p_2$,
\[
  w^{\min(i,k)}t^{j-2\max(i,k)}\cdot
  \begin{cases}c_1^{k-i},&k\ge i,\\ c_2^{i-k},&k<i .\end{cases}
\]
Writing a polynomial $P(p_1,p_2)$ as $P_0(x,y)+p_2P_1(x,y)$ and using that
$c_1^i+c_2^i$ and $p_2c_1^i+p_1c_2^i$ satisfy
$a_{i+2}=k_1a_{i+1}-wt^2a_i$ with initial values $(2,k_1)$ and $(x,k_2)$,
every $B_m$ becomes a polynomial in $x,y,t,w,k_1,k_2$.  For instance
\[
  B_2=1+x+y+t/2+w,\qquad B_3=1+2x+4y+\tfrac43(t+w).
\]
In $B_4$ and $B_5$ the variables $k_1,k_2$ enter linearly as
$-k_1/2-k_2/3$ and $-\frac65k_1-\frac95k_2$, the rest being polynomials in
$x,y,t,w$; this matrix has determinant $1/2$.  Put $g=t+4w$, substitute
$t=g-4w$, and $G=Z^2g$.

\begin{lemma}\label{lem:thr-dumbbell-elim}
\begin{enumerate}
\item \emph{(computation)} After solving $B_2,B_3$ for $x,y$ and $B_4,B_5$
  for $k_1,k_2$, the left side of~\eqref{eq:thr-dumbbell-rel} becomes a
  monic cubic in $w$ over $\mathbb C(B_2,\ldots,B_5,g)$.  Hence
  $Z,B_2,\ldots,B_5,g$ are independent, and so are $Z,r_2,\ldots,r_5,G$.
\item \emph{(computation)} For $m=6,7,8$ the remainder $\widetilde B_m$ of
  $B_m$ modulo this cubic in $w$ does not contain $w$.
\item \emph{(computation)} With a candidate scale $\gamma$ and a variable $G$,
  the expressions
  \begin{equation}\label{eq:thr-Phi}
    \Phi_m(\gamma,G)=\gamma^{\,m-\mathbf1_{m=7}}\Big[\widetilde B_m\Big(
      \frac{r_2}{\gamma},\frac{r_3}{\gamma^2},\frac{r_4}{\gamma^3},\frac{r_5}{\gamma^4},
      \frac{G}{\gamma^2}\Big)-\frac{r_m}{\gamma^{m-1}}\Big],\qquad m=6,7,8,
  \end{equation}
  are polynomials, every monomial $\gamma^aG^b$ in them has $a+2b\le
  m-\mathbf1_{m=7}$, their degrees in $G$ are $3,3,4$, and their leading
  coefficients in $G$ are $-4/675,\ -64/4725,\ -4/2625$.
\end{enumerate}
\end{lemma}

Here $\widetilde B_m$ is expressed in $B_2,\ldots,B_5,g$, and
$B_i=r_i/Z^{i-1}$, $g=G/Z^2$; thus $\Phi_m(Z,G)=0$ for the true model, and
the cubic ambiguity in $w$ never has to be resolved.  Let
\[
  R_j(\gamma)=\operatorname{Res}_G(\Phi_6,\Phi_j),\qquad j=7,8 .
\]
Their degrees in $\gamma$ are at most $18$ and $24$: a term of the resultant of
two polynomials of $G$-degrees $3$ and $n$ uses $n$ coefficients of the
first and $3$ of the second, with $G$-indices adding up to $3n$, so the
weight bound in Lemma~\ref{lem:thr-dumbbell-elim}(3) gives
$6n+3(2n)-2(3n)=6n$.

\paragraph{A rational point.}
For $(r_2,\ldots,r_5)=(1,2,3,5)$ and $\gamma=G=1$, the equations $\Phi_m=0$
give $(r_6,r_7,r_8)=(8639/1080,\ 11968/945,\ 102817/5040)$.  At this point
\emph{(computation)}
\[
\begin{gathered}
  \relax[\gamma^{18}]R_7=\tfrac{104891}{1447031250000},\qquad
  [\gamma^{24}]R_8=-\tfrac{5842073}{2572500000000000},\qquad
  R_7(0)=\tfrac{47162177357824}{259541460404296875},\\
  \gcd(R_7,R_7')=1,\qquad \gcd(R_7,R_8)=\gamma-1,
\end{gathered}
\]
with the resultants taken in the order of~\eqref{eq:thr-Phi}.

\begin{proof}[Proof of Proposition~\ref{prop:thr-bicyclic}, dumbbell, the scale]
\emph{Seven sheets.}  Regard $r_2,\ldots,r_7$ as independent variables.
The leading coefficient, the discriminant and the constant term of $R_7$
are polynomials in them that are nonzero at the rational point, so for
generic values $R_7$ has $18$ distinct nonzero roots.  Since the leading
coefficients of $\Phi_6,\Phi_7$ in $G$ are constants, every root $\gamma$ has
a common finite $G$.  The incidence set $\{\gamma\ne0,\ \Phi_6=\Phi_7=0\}$ is
parametrized by $(\gamma,G,r_2,\ldots,r_5)$, solving for $r_6,r_7$; its
projection to $(r_2,\ldots,r_7)$ has finite fibres and is therefore
dominant.  By Lemma~\ref{lem:thr-dumbbell-elim}(1) the coordinates
$Z,r_2,\ldots,r_5,G$ of the model are independent, so
Lemma~\ref{lem:thr-realize} shows that for generic $r_2,\ldots,r_7$ every
point of the fibre is a generic model with $Z=\gamma$.  Thus there are exactly
$18$ candidate values of $Z$, all realized, and there are no others since
every candidate is a root of $R_7$.  In particular $r_2,\ldots,r_7$ are
independent.

\emph{Eight sheets.}  Now regard $r_6,r_7,r_8$ as the functions of
$(\gamma,G,r_2,\ldots,r_5)$ defined by $\Phi_m=0$; the rational point lies on
this parametrization.  There both resultants have their maximal degrees and
their gcd is linear, so a Sylvester minor of $(R_7,R_8)$ is nonzero, and at
the generic point the gcd has degree at most one.  The true $Z$ is a common
root, so the monic gcd is $\gamma-Z$, computed over $K_8$.  Hence $Z\in K_8$.
The argument does not assume that the values of $G$ attached to the
candidates by the two resultants agree.
\end{proof}

\subsection{The dumbbell: the entire sequence}\label{app:thr-dumbbell-sequence}

We show that every $B_m$ is a rational function of five coefficients that
are already determined by $B_2,\ldots,B_5$ and $g$.

\paragraph{A Gaussian representation.}
Let $\mathbf a=(a_0,a_1)$ and $\mathbf a'=(a'_0,a'_1)$ be formal variables,
\[
  f_{\varkappa_1}(\mathbf a)=\frac1{1-a_0-a_1-\varkappa_1 a_0a_1},\qquad
  \mathcal W_\zeta f=\exp\Big(\zeta\sum_{i,j}\Omega_{ij}
    \partial_{a_i}\partial_{a'_j}\Big)f\Big|_{\mathbf a=\mathbf a'=0}.
\]
The coefficient of $a_0^{m-k}a_1^k$ in $f_{\varkappa_1}$ is
$\sum_i\frac{(m-i)!}{i!(k-i)!(m-k-i)!}\varkappa_1^i=\binom mkL_m(k;\varkappa_1)$.
Differentiating $m$ times and setting the variables to zero pairs the
sheets of the two sides through $\Omega$, so
\begin{equation}\label{eq:thr-W}
  \mathcal W_\zeta\big(f_{\varkappa_1}(\mathbf a)f_{\varkappa_2}(\mathbf a')\big)
  =\sum_{m\ge0}m!\,B_m\zeta^m .
\end{equation}
Let $\mathcal L$ be the linear functional $\mathcal L(\lambda_1^i\lambda_2^j)=i!\,j!$.
Then $f_{\varkappa_1} f_{\varkappa_2}=\mathcal L\exp[\lambda_1(a_0+a_1+\varkappa_1 a_0a_1)
+\lambda_2(a'_0+a'_1+\varkappa_2 a'_0a'_1)]$.  With $\mathbf x=(\mathbf a,\mathbf
a')$,
\[
  \widehat\Omega=\begin{pmatrix}0&\Omega\\ \Omega^{\mathsf T}&0\end{pmatrix},
  \quad J_2=\begin{pmatrix}0&1\\1&0\end{pmatrix},\quad
  \mathsf L=\operatorname{diag}(\lambda_1\varkappa_1 J_2,\lambda_2\varkappa_2 J_2),\quad
  \mathbf v=(\lambda_1,\lambda_1,\lambda_2,\lambda_2)^{\mathsf T},
\]
we have, as formal power series in $\zeta$,
\begin{equation}\label{eq:thr-gauss}
  \mathcal W_\zeta\exp\big(\mathbf v^{\mathsf T}\mathbf x
     +\tfrac12\mathbf x^{\mathsf T}\mathsf L\mathbf x\big)
  =\det(I-\zeta\widehat\Omega\mathsf L)^{-1/2}
   \exp\Big(\tfrac12\zeta\,\mathbf v^{\mathsf T}
      (I-\zeta\widehat\Omega\mathsf L)^{-1}\widehat\Omega\mathbf v\Big).
\end{equation}
Indeed $\partial_\zeta F=\frac12\partial_{\mathbf x}^{\mathsf
T}\widehat\Omega\partial_{\mathbf x}F$ for the operator before evaluation;
for $F=\exp(c+\mathbf r^{\mathsf T}\mathbf x+\frac12\mathbf x^{\mathsf
T}\mathsf H\mathbf x)$ this is
$\mathsf H'=\mathsf H\widehat\Omega\mathsf H$,
$\mathbf r'=\mathsf H\widehat\Omega\mathbf r$,
$2c'=\operatorname{tr}(\widehat\Omega\mathsf H)+\mathbf r^{\mathsf
T}\widehat\Omega\mathbf r$, solved by
$\mathsf H=\mathsf L(I-\zeta\widehat\Omega\mathsf L)^{-1}$,
$\mathbf r=(I-\zeta\mathsf L\widehat\Omega)^{-1}\mathbf v$ and the
logarithm of the right side; uniqueness of formal solutions
gives~\eqref{eq:thr-gauss}.

\paragraph{Five coefficients.}
Put $\mu_i=\zeta\lambda_i$, $\omega=\mu_1\mu_2$, $\mathbf y=\zeta\mathbf v$
and $\mathcal Q=\widehat\Omega^{-1}-\operatorname{diag}(\mu_1\varkappa_1 J_2,\mu_2\varkappa_2
J_2)$; a generic $\Omega$ is invertible.  Then
\[
  \mathcal A(\omega):=\frac{\det\mathcal Q}{\det\widehat\Omega^{-1}}
  =\det(I-\zeta\widehat\Omega\mathsf L)
  =1+\mathfrak a_1\omega+\mathfrak a_2\omega^2,
\]
and since $\mathcal Q^{-1}=(I-\zeta\widehat\Omega\mathsf L)^{-1}\widehat\Omega$
the exponent in~\eqref{eq:thr-gauss} is $\mathcal S/\zeta$ with
$\mathcal S=\frac12\mathbf y^{\mathsf T}\mathcal Q^{-1}\mathbf y$.  Writing
$\mathcal Q^{-1}$ through the adjugate,
\begin{equation}\label{eq:thr-AS}
  \mathcal A\mathcal S=\mu_1U_1(\omega)+\mu_2U_2(\omega)+\omega P(\omega),
  \qquad P(\omega)=1+\mathfrak c\,\omega ,
\end{equation}
where $U_1,U_2$ have no constant term and degree at most two: the left side
is a polynomial of total degree at most five in $\mu_1,\mu_2$; in the
expansion $\mathcal Q^{-1}=\sum_j(\zeta\widehat\Omega\mathsf L)^j\widehat\Omega$
the two blocks alternate, so the exponents of $\mu_1$ and $\mu_2$ differ by
at most one in each monomial; and the lowest term is $\omega$ because the
entries of $\Omega$ sum to one.  Moreover
\begin{equation}\label{eq:thr-D}
  \mathcal D(\omega)
  =\frac{(\mathcal A-U_1)(\mathcal A-U_2)-\omega P^2/4}{\mathcal A}
  =1+\mathfrak d_1\omega+\mathfrak d_2\omega^2
\end{equation}
is a polynomial.  Indeed
$\mathfrak a_1=-2\varkappa_1\varkappa_2(\Omega_{00}\Omega_{11}+\Omega_{01}\Omega_{10})$
and $\mathfrak a_2=\varkappa_1^2\varkappa_2^2\varepsilon^2$, so $\mathcal A$ has two
distinct nonzero roots for generic data.  Fix one root $\omega_0$ and set
$\mu_2=\omega_0/\mu_1$.  With $E=\operatorname{diag}(I_2,\mu_1^{-1}I_2)$ one
has $\mathcal Q(\mu_1,\omega_0/\mu_1)=\mu_1E\mathcal Q(1,\omega_0)E$, so
$\mu_1\mathcal A\mathcal S$ is the quadratic form of
$\operatorname{adj}\mathcal Q(1,\omega_0)$ on the vector
$(\mu_1\mathbf 1,\omega_0\mathbf 1)$, divided by $2\det\widehat\Omega^{-1}$;
this adjugate identity holds also where $\mathcal Q$ is singular, and the
adjugate of a singular matrix of corank one has rank at most one.  Hence
the discriminant $\omega_0^2P^2-4\omega_0U_1U_2$ of the quadratic in $\mu_1$
obtained from~\eqref{eq:thr-AS} vanishes at $\omega_0$, which is the
divisibility in~\eqref{eq:thr-D}.

\begin{lemma}\label{lem:thr-dumbbell-series}
For all $m\ge0$,
\begin{equation}\label{eq:thr-Bm}
  B_m=\sum_{0\le j\le m/2}\frac{((m-j)!)^2}{m!\,(m-2j)!}\,[\omega^j]\,
  \frac{\mathcal A^{m+3/2}P^{m-2j}}
       {(\mathcal A\mathcal D+\omega P^2/4)^{m-j+1}},
\end{equation}
with the branch of $\mathcal A^{1/2}$ having constant term one.  The five
coefficients $\mathfrak a_1,\mathfrak a_2,\mathfrak c,\mathfrak d_1,
\mathfrak d_2$ are rational in $B_2,\ldots,B_5,g$.  Hence every $B_m$ is.
\end{lemma}

\begin{proof}
Split the exponent as $\lambda_1U_1/\mathcal A+\lambda_2U_2/\mathcal
A+\omega P/(\zeta\mathcal A)$ and use the last term $h$ times.  A term
$\omega^n\zeta^{-h}$ contributes to $\zeta^m$ exactly when $2n-h=m$, so
$h=m-2j$ and $n=m-j$.  Restoring $\omega^n=\zeta^{2n}\lambda_1^n\lambda_2^n$ and
applying $\mathcal L(\lambda^ne^{\lambda U/\mathcal A})=n!(1-U/\mathcal A)^{-n-1}$
on each side, multiplying by $\mathcal A^{-1/2}$ and $(P/\mathcal
A)^h/h!$, and using $(\mathcal A-U_1)(\mathcal A-U_2)=\mathcal A\mathcal
D+\omega P^2/4$, gives~\eqref{eq:thr-Bm} after division by $m!$.

From $\Omega=\xi\eta^{\mathsf T}+\varepsilon ee^{\mathsf T}$ and the
formulas for $B_2,B_3$,
\[
  \mathfrak a_1=-4y-2t-4w=-2(B_3-2B_2+1)-\tfrac43g .
\]
The cases $m=2,3$ of~\eqref{eq:thr-Bm} read
$B_2=\frac34+\frac34\mathfrak a_1-\mathfrak d_1$ and
$B_3=\frac12+\mathfrak a_1+\frac23\mathfrak c-2\mathfrak d_1$, which give
$\mathfrak d_1$ and $\mathfrak c$.  In $m=4,5$ the coefficients
$\mathfrak a_2,\mathfrak d_2$ first appear, through $j=2$, as
$\frac16(\frac52\mathfrak a_2-3\mathfrak d_2)$ and
$\frac3{10}(\frac52\mathfrak a_2-4\mathfrak d_2)$; these two rows are
independent.
\end{proof}

\begin{proof}[Proof of Proposition~\ref{prop:thr-bicyclic}, dumbbell, the sequence]
By Appendix~\ref{app:thr-dumbbell}, $Z\in K_8$.  The polynomials
$\Phi_6(Z,G)$ and $\Phi_7(Z,G)$ are cubics in $G$ with constant leading
coefficients and coefficients in $K_7(Z)\subseteq K_8$.  Since $R_7$ has a
simple zero at $\gamma=Z$, their gcd in $G$ is linear: if it had degree at
least two, the Sylvester matrix would have corank at least two at $\gamma=Z$,
all its maximal minors of the next size would vanish, and by Jacobi's
formula $R_7'(Z)=0$.  Hence $G\in K_8$, and $g=G/Z^2\in K_8$.  By
Lemma~\ref{lem:thr-dumbbell-series},
$F_{\rm cov}=\mathbb C(Z,B_2,\ldots,B_5,g)=K_8$, and these six generators
are independent by Lemma~\ref{lem:thr-dumbbell-elim}(1).
\end{proof}

The ratios through eight sheets determine the entire sequence, but not the
model: $w$ remains a root of the cubic of
Lemma~\ref{lem:thr-dumbbell-elim}(1).

\subsection{Lower bounds in larger cycle rank}\label{app:thr-lower}

\paragraph{Binary cycles through one vertex.}
After removing attached trees let $H$ consist of $\ell$ cycles of length at
least two meeting only at a vertex $v$; by Lemmas~\ref{lem:model-wiring} and~\ref{lem:thr-wiring} they
are $\ell$ returning paths with matrices $T_i$.  Absorb the diagonals into
the weights $U,V$ of $v$, define $\varkappa_i$ as for the figure eight, and put
\[
  z=Z=U+V,\qquad x=UV,\qquad
  f(\lambda)=x\prod_{i=1}^\ell(1+\varkappa_i\lambda)=x+\sum_{j=1}^\ell g_j\lambda^j .
\]
The functions $z,x,g_1,\ldots,g_\ell$ are independent.  For $0\le k\le m/2$
let
\[
  p_{m,k}(\lambda)=\sum_{i=0}^k(-1)^i
    \frac{\binom ki\binom{m-k}i}{\binom mi}\lambda^{k-i},
\]
$P_0=1$ and $P_a=U^a+V^a$ for $a>0$.  Since
$L_m(k;\varkappa_i)=\prod_{p_{m,k}(\lambda)=0}(1+\varkappa_i\lambda)$ with roots
counted with multiplicity, pairing $k$ with $m-k$ in the analogue
of~\eqref{eq:thr-eight} gives
\begin{equation}\label{eq:thr-flower}
  A_m=\sum_{k\le m/2}\binom mkP_{m-2k}
      \prod_{p_{m,k}(\lambda)=0}f(\lambda),
\end{equation}
a polynomial with rational coefficients, weighted homogeneous of degree $m$
for $\operatorname{wt}z=1$, $\operatorname{wt}x=\operatorname{wt}g_j=2$.

\begin{proof}[Proof of Proposition~\ref{prop:thr-flowers}(1)]
Let $\ell\ge4$ and $\Phi=(r_m)_{m=2}^{\ell+3}$, a map in the $\ell+2$
variables $z,x,g_1,\ldots,g_\ell$.  Divide the $m$-th row of its Jacobian
matrix by $m$ and put $y=1-1/m$.  Use the columns
$\partial_{g_1},\ldots,\partial_{g_\ell}$, $\mathsf B=\partial_x$ and
$\mathsf C=\partial_z-\partial_{g_1}$, and compute at $z=1$, $x=0$, $g$
near $0$.  At $g=0$ the first $\ell$ columns are $y,\ldots,y^\ell$ (the
only contribution is $k=1$, whose root is $y$) and the last two vanish.  To
first order in $g$ the last two columns are $\sum_jg_j\mathsf B_j$ and
$\sum_jg_j\mathsf C_j$ with
\[
  \mathsf B_j=\frac{-(2y-1)y^j+(y/2)\pi_j}{1-y},\qquad
  \mathsf C_j=\frac{(3y-2)y^j-(y/2)\Pi\,\pi_{j-1}}{1-y},
\]
where $\pi_i$ is the $i$-th power sum of the two roots of $p_{m,2}$, so
$\pi_0=2$, $\pi_1=\Sigma$, $\pi_i=\Sigma\pi_{i-1}-\Pi\pi_{i-2}$ with
$\Sigma=4y-2$ and $\Pi=(2y-1)(3y-2)/y$.  (The first terms come from
$P_{m-2}$ and $z^{m-3}$, the second from the two roots for $k=2$; $k\ge3$
does not contribute, and the formulas also hold for $m=2,3$.)  Modulo the
span of $y,\ldots,y^\ell$, evaluated at the $\ell+2$ distinct nonzero
points $y$, the functions $1,y^{-1}$ form a basis of the quotient, by a
Vandermonde argument.  The residues of $\mathsf B_j,\mathsf C_j$ in this
basis for $j\le4$ are
\[
  \begin{array}{c|rr|rr}
    j&\multicolumn{2}{c|}{\mathsf B_j}&\multicolumn{2}{c}{\mathsf C_j}\\
     &1&y^{-1}&1&y^{-1}\\ \hline
    1&0&0&-2&0\\ 2&-2&0&2&0\\ 3&6&0&-28&4\\ 4&-40&4&104&-12
  \end{array}
\]
For $g=\epsilon(a,0,3,1,0,\ldots,0)$ the last two columns have residues
$\epsilon(-22,4)$ and $\epsilon(20-2a,0)$ to first order, so the Jacobian
determinant is $\mathcal J=c_0\epsilon^2(8a-80)+O(\epsilon^3)$ with
$c_0\ne0$.  Hence $\Phi$ is dominant: $r_2,\ldots,r_{\ell+3}$ are
independent and $Z$ is algebraic over $K_{\ell+3}$, both fields lying in
$\mathbb C(z,x,g)$ of transcendence degree $\ell+2$.

Solving $\mathcal J/\epsilon^2=0$ gives an analytic $a(\epsilon)=10+O(\epsilon)$.
For small $\epsilon\ne0$ the Jacobian has corank one there, with kernel
vector $\mathsf v=\mathsf C+O(\epsilon)\mathsf B+\sum_jO(\epsilon)
\partial_{g_j}$, so $dz(\mathsf v)=1$, and
$\mathsf v\mathcal J=-8c_0\epsilon+O(\epsilon^2)\ne0$: indeed
$\partial_{g_1}\mathcal J=8c_0\epsilon+O(\epsilon^2)$, the other
$\partial_{g_j}\mathcal J$ are $O(\epsilon)$, $\partial_x\mathcal
J=O(\epsilon)$, and $\partial_z\mathcal J=O(\epsilon^2)$ because at $x=0$
the column $\partial_z-z\partial_{g_1}$, which gives the same determinant,
vanishes for all $z\ne0$ when $g=0$.  Thus in local coordinates given by
$\ell+1$ independent outputs and $z$, the last output has vanishing first
and nonvanishing second derivative in $z$: the map is locally a fold, and
there are two analytic branches with the same ratios and different $z$
over an open set.  The open set can be moved into any prescribed nonempty
Zariski open set, so these are generic models, and $Z\notin K_{\ell+3}$.
\end{proof}

\begin{proof}[Proof of Proposition~\ref{prop:thr-lower}(2), assuming (1)]
Apply Lemma~\ref{lem:thr-special}.  Using (S2) on all but one edge outside a
spanning tree leaves a unicyclic graph with $q$ states, where
$r_2,\ldots,r_{q+1}$ are independent and $Z$ has degree $q$
(Proposition~\ref{prop:thr-unicyclic}); hence $m_Z\ge q+2$, and $m_Z\ge
2q+2$ for $q\ge3$ by~(1).  For $q=2$, $2q+2=6\le\nu+4$.  Using (S1) to
reach two states and (S3) leaves $\nu$ binary returning paths at one
vertex with generic matrices and generic center weights.  For $\nu=2$ the
figure eight has $r_2,\ldots,r_5$ independent and $Z$ of degree $4$ over
$K_5$ (Appendix~\ref{app:thr-eight}); for $\nu=3$ use
Proposition~\ref{prop:thr-flowers}(2), and for $\nu\ge4$
Proposition~\ref{prop:thr-flowers}(1).  Hence $Z\notin K_{\nu+3}$ and
$m_Z\ge\nu+4$.  Finally $m_{\rm all}\ge m_Z$ by definition.
\end{proof}

The same specializations show that for $\nu=2,3,4,5$ and any $q$ the
degree of $Z$ over $K_{\nu+3}$ is at least $4,20,68,284$.  They give lower
bounds only: a recovery formula for the specialized family does not extend
to $H$.

\begin{proof}[Proof of Proposition~\ref{prop:thr-lower}(1)]
Let $q\ge3$.  By Lemma~\ref{lem:thr-special} it suffices to prove the
independence of $A_1,\ldots,A_{2q+1}$ after (S3), with all vertex weights
one, two edges outside the tree kept and the others given the all-ones
matrix by (S2).  Then two independent uniform permutations glue $m$ sheets
of one effective vertex to themselves, through matrices $T$ and $T'$.

\emph{Step 1: colour counts.}  Mark the number $n_i$ of sheets in state
$i$ by $\mathbf z^{\mathbf n}$.  If $T'$ is the all-ones matrix, the cycle
index gives the generating function $\det(I-\operatorname{diag}(\mathbf
z)T)^{-1}$ over all $m$.  Marking colour $1$ by $u_1$ and the other colours
by $u_2$,
\[
  \det(I-\operatorname{diag}(u_1,u_2,\ldots,u_2)T)=\delta(u_2)-u_1\eta(u_2),
  \qquad D(\lambda)=\delta(\lambda)-\lambda\eta(\lambda)=\det(I-\lambda T),
\]
with $D(0)=\delta(0)=1$, $\deg D\le q$, $\deg\delta,\deg\eta\le q-1$.  The
free coefficients are $D_1,\ldots,D_q$ and $\eta_0,\ldots,\eta_{q-2}$, the
subscript being the degree; $\eta_{q-1}=-D_q$.

\emph{Step 2: first-order response.}  Give $T'$ the cells
$1+\upsilon_1\mathbf 1_{i=1,j\ne1}$, and let $X$ be the number of sheets of
colour $1$ sent to another colour; given $k=n_1$, $\mathbb
EX=k(m-k)/m$.  Then
\[
  \sum_{m\ge1}mA_m\lambda^m=-\frac{\lambda D'}{D^2}+\upsilon_1\frac{\mathcal
  S}{D^3}+O(\upsilon_1^2),\qquad
  \mathcal S=\lambda^2\big(\eta'D-2\eta(D'+\eta)\big),
\]
the linear term being $(u_1\partial_{u_1})(u_2\partial_{u_2})(\delta(u_2)
-u_1\eta(u_2))^{-1}$ at $u_1=u_2=\lambda$.  Take the variations
$-\partial_{D_j}$ ($1\le j\le q$), $\partial_{\eta_{j-1}}$ ($1\le j<q$)
divided by $\upsilon_1$, and $\partial_{\upsilon_1}$, and multiply each output
column by $D^3$ (an invertible triangular operation on prefixes).  As
$\upsilon_1\to0$ the columns are
\[
  \mathsf U_j=\lambda^j(jD-2\lambda D')\ (1\le j\le q),\qquad
  \mathsf U_j-\mathsf V_j\ (1\le j<q),\qquad \mathcal S,\qquad
  \mathsf V_j=\lambda^j(D+4\lambda\eta),
\]
all without constant term and of degree at most $2q$.  Take
\[
  D=1-b\lambda-\lambda^q,\qquad \eta=1+\lambda^{q-1}.
\]
At $b=0$, $\mathsf U_j=j\lambda^j+(2q-j)\lambda^{q+j}$, so the quotient by
the $\mathsf U_j$ is measured by
$R_j(F)=[\lambda^{q+j}]F-\frac{2q-j}{j}[\lambda^j]F$, $1\le j\le q$.  The
image of $\mathsf V_j$ has entry $4-2q/j$ in row $j$, entry
$-4(2q-j-1)/(j+1)$ in row $j+1$, and zeros elsewhere.  Since
$\mathcal S=(q-1)(\lambda^q+\lambda^{2q})+2(q-2)\lambda^{q+1}-2\lambda^2$,
the image of $\mathcal S+\mathsf V_1$ is $-2(q-1)$ in row $2$ only.  With
the nonzero entry of $\mathsf V_1$ in row $1$ (here $q\ge3$) and the last
nonzero rows of $\mathsf V_2,\ldots,\mathsf V_{q-1}$, the $2q$ columns are
independent in the first $2q$ rows, also for small $b$.

\emph{Step 3: realization.}  Let the nonzero cells of $T$ be
\[
  T_{11}=1,\quad T_{22}=b-1,\quad T_{21}=b-1,\quad
  T_{i,i+1}=1\ (1\le i<q),\quad T_{q1}=1 .
\]
Expanding over permutations, the two-cycle on $\{1,2\}$ cancels the product
of the two diagonal terms and
\begin{equation}\label{eq:thr-det-special}
  \det(I-\operatorname{diag}(\mathbf z)T)=1-z_1-(b-1)z_2-z_1\cdots z_q,
\end{equation}
which gives the $D,\eta$ above.  The block $T^\circ$ without colour $1$ is
upper bidiagonal with ones above the diagonal; varying its last row moves
every non-leading coefficient of $\det(\lambda I-T^\circ)$ independently,
since the cofactors along that row have distinct degrees.  This moves
$\delta$.  Varying $T_{11}$ and $c=(T_{21},\ldots,T_{q1})^{\mathsf T}$ in
$\eta(\lambda)=T_{11}\delta(\lambda)+\lambda e_1^{\mathsf
T}\operatorname{adj}(I-\lambda T^\circ)c$ gives independent variations:
the coefficient of $T_{11}$ is $\delta$, with constant term one, and
the coefficients of the entries of $c$ are $\lambda,\ldots,\lambda^{q-1}$
by the bidiagonal form.  Hence all free coefficients of $\delta,\eta$
move independently.

\emph{Step 4: a mixed response.}  Let $b\ne1$, fix
$\mathsf d=(1,-1/(b-1),-1+1/(b-1),0,\ldots,0)$ and give $T'$ the cells
$(1+\upsilon_1\mathbf1_{i=1,j\ne1})(1+\upsilon_2\mathsf d_i\mathbf 1_{j=3})$.
Let $Y$ be the sum of $\mathsf d_i\mathbf 1_{j=3}$ along the gluing,
$\kappa_{\mathsf d}=\sum_i\mathsf d_in_i$ and $n=n_3$.  Averaging over the second
permutation with the colour counts fixed,
\[
  \mathbb EY=\kappa_{\mathsf d}n/m,\qquad
  m\,\mathbb E(XY)=\frac n{m-1}\big(k^2+(k(m-1)-k^2)\kappa_{\mathsf d}\big)\quad(m\ge2):
\]
pairs from the same sheet contribute $kn$ after multiplication by $m$, and
pairs from different sheets $k(\kappa_{\mathsf d}-1)(m-k-1)n/(m-1)$.  Expanding the
inverse of~\eqref{eq:thr-det-special}, $m=qn+r$ with $n$ all-colour terms
and $r$ one-colour terms, $j$ of which have colour $1$; then $k=n+j$,
$\kappa_{\mathsf d}=j-(r-j)/(b-1)$, and the weight is $\binom{n+r}r\binom
rj(b-1)^{r-j}$.  For fixed $n,r$ the weighted sum of $\kappa_{\mathsf d}$ vanishes, so
the $\partial_{\upsilon_2}$ column vanishes at $\upsilon_1=0$; let $\mathsf G$ be
its limit after division by $\upsilon_1$, with coefficients
$\mathsf G_m$ the weighted sums of the second formula.  Then
\begin{equation}\label{eq:thr-mixed}
  [\lambda^{2q+1}]D^3\mathsf G=\frac{6b}{q(q-1)(2q-1)}+O(b^2).
\end{equation}
Indeed $n=0$ does not contribute; the cases $r=0,1$ contribute
$n^3/(qn-1)$ at $m=qn$ and $n(n+1)(1+bn/q)$ at $m=qn+1$ ($n\ge1$), the
latter summing $j=0,1$; and the sum over $j$ for $r\ge2$ is $O(b^{r-2})$,
since $\kappa_{\mathsf d}=(bj-r)/(b-1)$, the numerator is cubic in $j$ with cubic
coefficient $O(b)$, and binomial sums of falling factorials
$j^{\underline h}$ give $r^{\underline h}b^{r-h}$.  Using
$\mathsf G_0=\mathsf G_1=0$,
\[
  [\lambda^{2q+1}]D^3\mathsf G
  =\mathsf G_{2q+1}-3\mathsf G_{q+1}-3b(\mathsf G_{2q}-2\mathsf G_q)+O(b^2)
  =b\Big(\frac6q-\frac{24}{2q-1}+\frac6{q-1}\Big)+O(b^2),
\]
which is~\eqref{eq:thr-mixed}.

\emph{Step 5: conclusion.}  For small generic $b\ne0$ the $2q$ columns of
Step~2 are independent in the first $2q$ rows and vanish in row $2q+1$
after the operation $D^3$, while the column of Step~4 is nonzero in that row
by~\eqref{eq:thr-mixed}.  So at small $\upsilon_1\ne0$, $\upsilon_2=0$, the
differential of $(A_1,\ldots,A_{2q+1})$ is surjective, the image contains
an open set, and the $A_i$ are independent.  Since $Z\ne0$ generically,
$(A_1,\ldots,A_{2q+1})$ and $(Z,r_2,\ldots,r_{2q+1})$ are birational, and
$Z$ is transcendental over $K_{2q+1}$.
\end{proof}

The argument does not use any division by $Z$ before the last line, and it
says nothing about whether adjoining $Z$ to a later $K_m$ recovers the
whole sequence.

\subsection{Three, four and five cycles through one vertex}\label{app:thr-flowers}

Let $\ell\in\{3,4,5\}$, $L_\ell=\mathbb C(z,x,g_1,\ldots,g_\ell)$,
and first regard $r_2,\ldots,r_{\ell+3}$ as independent letters,
$k=\mathbb C(r_2,\ldots,r_{\ell+3})$.  Put
\[
  F_m=\frac{A_m-zr_m}{z^{m\bmod2}},\qquad w_m=2\lfloor m/2\rfloor ,
\]
with $A_m$ from~\eqref{eq:thr-flower}.  The equations $F_2=F_3=0$ are
linear in $g_1,g_2$ with coefficient rows $(1,\frac12)$ and $(2,\frac43)$
and determinant $\frac13$; substitute the solution.  Then
$F_4,\ldots,F_{\ell+3}$ are polynomials in the $\ell$ variables
$z,x,g_3,\ldots,g_\ell$ of weights $1,2,\ldots,2$ and weighted degree at
most $w_m$.  Let $V_n$ be the space of polynomials of weighted degree at
most $n$, and $I_n\subseteq V_n$ the span of the products of $F_m$ with
monomials of degree at most $n-w_m$.  Put
\[
  n_0=\sum_{m=4}^{\ell+3}w_m-2\ell+5,\qquad
  T_*=2^{1-\ell}\prod_{m=4}^{\ell+3}w_m ,
\]
so $(n_0,T_*)=(13,24),(17,72),(23,288)$.

\begin{lemma}\label{lem:thr-koszul}
For $n\ge n_0-4$, $\dim V_n/I_n\ge T_*$.
\end{lemma}

\begin{proof}
Homogenize with a variable of weight one.  The rank of each graded map of
the Koszul complex of the $F_m$ is bounded above by its value for generic
coefficients, which is at least the value for pure powers of distinct
variables; for pure powers the complex is exact in positive degrees, being
a tensor product of injective two-term complexes, so the first map attains
the maximal rank permitted by the next one.  The cokernel in degree $n$ then
has dimension
$[u^n]\frac{1+u+\cdots+u^{w_4-1}}{1-u}\prod_{m=5}^{\ell+3}(1+u^2+\cdots+u^{w_m-2})
=T_*$ once $n$ exceeds the degree $n_0-4$ of the numerator.  The argument
works over any field.
\end{proof}

\paragraph{Four solutions at infinity.}
At $n=n_0$ (odd) send the homogenized monomials to
$k[z,\mathsf t]/(z^2-2r_2z\mathsf t+r_3\mathsf t^2,(z,\mathsf t)^4)$ by
$x=1$, $g_3=\cdots=g_\ell=0$.  This kills $I_n$: there
$g_2=3(z^2-2r_2z\mathsf t+r_3\mathsf t^2)=0$, $g_1$ is quadratic in
$z,\mathsf t$, and with $g_2=\cdots=g_\ell=0$ each $A_m$ is a weighted
homogeneous polynomial in $z,g_1$ independent of $x$ (one returning path
with $\varkappa_1\ne0$ and trace $z$, determinant $-g_1$, as in
Proposition~\ref{prop:thr-unicyclic}), so every homogenized $F_m$ has
degree $w_m\ge4$ in $z,\mathsf t$.  Elements of degree at most $n-4$ are
divisible by $\mathsf t^4$ and also map to zero.  The four monomials
$T_{n}=\{z^{j\bmod2}x^{\lfloor j/2\rfloor}:n-3\le j\le n\}$ map to
$\mathsf t^3,z\mathsf t^2,\mathsf t,z$, which are independent because the
quadratic is monic in $z$.

\paragraph{The computation.}
\emph{(computation)} Modulo the prime $10007$, at the point
$(z,x,g_1,\ldots,g_5)=(3,1,7,5,13,11,17)$ truncated to the needed length,
with $r_m$ computed from~\eqref{eq:thr-flower}, the matrix of $I_{n_0}$
(columns ordered by weight, then by the negative exponent of $x$, then by
the negative exponent of $z$, then the remaining exponents, eliminating the
largest columns first) has the following size and rank.
\[
\begin{array}{cccccc}
  \ell&n_0&\text{rows}&\text{columns}&\text{rank}&T_*\\ \hline
  3&13&180&168&144&24\\
  4&17&1344&990&918&72\\
  5&23&14740&8736&8448&288
\end{array}
\]
In each case $T_{n_0}$ consists of non-pivot columns; the remaining set
$\mathcal B$ of non-pivot columns contains $1$, has $|\mathcal B|=T_*-4$,
and its maximal weight is $7,11,17$ respectively.

\begin{proof}[Proof of Proposition~\ref{prop:thr-flowers}(2)]
The pivot minor is a polynomial with rational coefficients that is nonzero
modulo $10007$, hence nonzero over $k$.  By Lemma~\ref{lem:thr-koszul} the
rank cannot be larger, so $\mathcal B\cup T_{n_0}$ is a basis of
$V_{n_0}/I_{n_0}$ over $k$.  The previous paragraph shows that elements of
weight at most $n_0-4$ are reduced without $T_{n_0}$; in particular the
products of elements of $\mathcal B$ with a variable reduce into the span of
$\mathcal B$.  By induction on odd $n=n_0+2i$, $\mathcal B\cup x^iT_{n_0}$
is a basis of $V_n/I_n$: a monomial of weight $n+2$ is a monomial of
weight $n$ times one of weight at most two; products with $\mathcal B$ are
reduced as above, and the others are divisible by $x$, with quotient of
weight at most $n$.  Lemma~\ref{lem:thr-koszul} gives independence.  Hence
\[
  R=k[z,x,g_3,\ldots,g_\ell]/(F_4,\ldots,F_{\ell+3})
\]
has basis $\mathcal B$: it is spanned because $\mathcal B$ contains $1$ and
is closed under multiplication by the variables, and a relation would have
a representation of finite degree contradicting the bases above.  This is
the point at which truncation of the matrices is justified.

\emph{(computation)} At the same point the multiplication by $z$ on
$\mathcal B$ has rank $D=T_*-4=20,68,284$, so $z$ is a unit in $R$.  Then
$R=R[1/z]$, in which $g_1,g_2$ and the $r_m=A_m/z$ can be eliminated: $R$
is the localization of $\mathbb C[z,1/z,x,g_1,\ldots,g_\ell]$ at the
images of the nonzero polynomials in the letters $r_m$.
Since $\dim_k R=D>0$, none of these images is zero. Thus
$r_2,\ldots,r_{\ell+3}$ are algebraically independent and this
localization of a domain is a domain. Multiplication by any nonzero
element of $R$ is injective, hence surjective by finite dimensionality
over $k$. Therefore $R$ is a field and equals its fraction field $L_\ell$.
Thus $[L_\ell:K_{\ell+3}]=D$.

\emph{(computation)} At the same point the powers $z^0,\ldots,z^{D-1}$ and
the powers of $A_{\ell+4}/z$ (shifted by a constant) of the same exponents
have rank $D$ in $R$.  All divisions used are possible over $k$, so the
corresponding determinants are nonzero over $k$, and both $z$ and
$r_{\ell+4}$ are primitive elements of $L_\ell/K_{\ell+3}$.  Hence the
$D$ conjugates of $Z$ are distinct, $K_{\ell+3}(Z)=L_\ell$, and
$K_{\ell+4}=L_\ell$.  Since $F_{\rm cov}\subseteq L_\ell$ and $A_m\in
F_{\rm cov}$ generate the $r_m$ and $Z$, $F_{\rm cov}=L_\ell=K_{\ell+4}$.
Proposition~\ref{prop:thr-compare}(3) gives $m_Z=m_{\rm all}=\ell+4$, and
the realization of all candidates follows from
Proposition~\ref{prop:thr-compare}(2).
\end{proof}

\subsection{The computational steps}\label{app:thr-computations}

The following steps are machine computations in exact arithmetic; everything
else in this appendix is proved by hand.
\begin{enumerate}
\item Figure eight: the expression of $A_4$ and the substitution of
  $A_5/Z$, $A_6$, giving $f,Q$ with $[\gamma^4]f=-3/4$ and $Q(0)=9r_3^3/20$.
  Rational polynomial arithmetic, from~\eqref{eq:thr-eight}.
\item Theta: the expressions of $A_2,\ldots,A_6$ in
  $Z,\theta_1,\ldots,\theta_5$ and the substitution of $A_7/Z$, $A_8$,
  giving $[\gamma^6]f=-81/70$ and $Q(0)=20r_5^2/21$, including the absence of
  denominators in $v$ or $\theta_3$.  Rational polynomial arithmetic,
  from~\eqref{eq:thr-theta-sum}.
\item Dumbbell: Lemma~\ref{lem:thr-dumbbell-elim}(1)--(3), and the
  degrees, constant term, squarefreeness and gcd of $R_7,R_8$ at the
  rational point.  Rational polynomial arithmetic, from
  \eqref{eq:thr-dumbbell-sum}.
\item Three, four and five cycles: the ranks and pivot sets of the matrices
  of $I_{n_0}$, the rank of multiplication by $z$, and the ranks of the two
  power bases, all modulo $10007$.  Rows are packed in arbitrary-precision
  integers with a $48$-bit block per coefficient.  Each elimination step
  cancels the current leading column, so each block accumulates at most
  one product of reduced residues per column.  Even for the largest
  matrix, $(8736+1)10007^2<2^{48}$, so there is no carry between blocks.
\end{enumerate}
As independent checks, not used in the proofs, the ratios of the three
binary bicyclic types were compared with averages computed directly from
hypergeometric counts of the gluings at rational weights, and
formula~\eqref{eq:thr-Bm} was compared with direct sums over the bridge
tables for $0\le m\le13$ at two rational points.

The ancillary files include the programs and their expected outputs.
From the directory containing the accompanying \texttt{README.md},
with Python 3.12 and SymPy 1.14.0, run
\texttt{python3 bicyclic/run.py -{}-check} for items 1--3 and the direct
ratio checks, \texttt{python3 bridge/run.py -{}-check} for the bridge
tables and \texttt{python3 flowers/run.py -{}-check} for item 4.
Each program recomputes its results and compares them with the adjacent
\texttt{result.json}.  No project checkout is required.

\section{Evaluation spaces and stationary expansions}\label{app:spectrum}

This appendix proves the statements of Section~\ref{sec:spectrum} that
concern a single graph $H$ with $\nu\ge2$.  The setting and notation are
those of that section: generic complex weights, the $N$ admissible roots
$p\in\mathcal P$, $c_p=Z_B(p)$, $\Delta_p=\det(I-J_p)$, $n=q-1$,
$b=|E(H)|$, $B_0=nb$ and $s=n(\nu-1)$.  Trees are absorbed and we work on
the $2$-core $C$, keeping two-valent vertices.  Lemma~\ref{lem:spec-reductions}
below shows that this preserves the roots, their Bethe values, the update
determinants and the cover averages; the bundles are compared by
Appendix~\ref{app:periods}.  We use the following objects from
Section~\ref{sec:model} and Appendix~\ref{app:foundations}.
\begin{itemize}
\item The function $R$ on the product of message spaces, the numerators
$f_v=\sum_a\phi_{va}\prod_{i\in I_v}s_{ia}$ and denominators
$L_e=s_j^{\mathsf T}W_e^{-1}s_i$, with $R=\prod_vf_v/\prod_eL_e$.  Here
$I_v$ is the set of legs at $v$, $s_i$ the input of leg $i$, and
$g_i=\partial_{s_i}f_v$ its cavity vector.  The admissible roots are the
critical points of $\log R$ away from the boundary; they are simple, and
the variety of pairs (weights, marked root) is irreducible.
\item The local lemmas at a node of Appendix~\ref{app:resonance} (relative
forms and the exact sequences comparing the whole lattice with the cut and
the nodal parts), and the separation lemma and the comparison in families
of Appendix~\ref{app:periods}.
\item The bundle $\mathcal U$ on $\mathbb P^1_z$ obtained from the
twisted logarithmic de~Rham complexes, its fibre at $z=\infty$ (the Koszul
fibre, identified with $\mathbb C^{\mathcal P}$) and the decreasing
filtration $F^\bullet$ of that fibre by form degree.
\item The Serre pairing $\mathcal B_z:\mathcal U_{1-z}\otimes\mathcal
U_z\to\mathbb C$ of Proposition~\ref{prop:model-duality}.  At infinity it
is a nonzero constant multiple, independent of the weights, of the Bethe
pairing $\langle x,y\rangle=\sum_pc_p\Delta_p^{-1}x_py_p$, and the steps
$H_j=F^{B_0+s-j}$ satisfy $H_j^\perp=H_{2s-1-j}$.  The step $H_{2s}$ is the
whole fibre and $H_{-1}=0$.
\item The marked classes $E_j(z)=\Pi(z+j)^b[R^j\Omega]$, the readings
$\ell_M$ with $\ell_M(E_j(M))=A_{M+j}$ for $M\ge1$, $j\ge0$, and their horizontality, the
denominator class $e_0$ and the sections $e(z)$ of
Proposition~\ref{prop:model-denominator}, with
$\mathcal B_z(e(1-z),e(z))=(-1)^{B_0}Z_H$ and
$\ell_1=(-1)^{B_0}\mathcal B_1(e_0,\cdot\,)$, and the shift $S_z:\mathcal U_{z+1}\to\mathcal U_z$
given by multiplication by $R$, regular and invertible for finite $z\ne0$.
At infinity $S_\infty$ multiplies the value at each root by $c_p$.
\item The middle class $\alpha$ of the denominator: every belief cell
$\beta_i$ annihilates it in the associated graded, its self-pairing is
$(-1)^{B_0}Z_H\ne0$, and inserting a belief cell gives the true marginal
$\hat\beta_i=w_i\,\partial\log Z_H/\partial w_i$ (Lemma~\ref{lem:model-insertion}).
\end{itemize}
Recall $\mathcal T_j\subseteq\mathbb C^{\mathcal P}$, the span of
belief polynomials of total degree at most $j$, and
$\mathcal V_j=f_{q,\infty}^{-1}H_j$.

\paragraph{Leaves and two-valent vertices.}
Lemma~\ref{lem:model-wiring} compares the cover averages, the admissible
roots and the Bethe values along the two reductions.  We add the update
determinants.  Recall that the variables of the update are the arriving
messages $s_i$, one for each leg, and that the update replaces $s_i$ by
$W_eg_j$ for $e=vw$, $i=(v,e)$, $j=(w,e)$, where the cavity vector $g_j$
depends only on the legs at $w$ other than $j$.

\begin{lemma}\label{lem:spec-reductions}
Let $H'$ be obtained from $H$ by one of the two reductions of
Lemma~\ref{lem:model-wiring}.  For generic weights the bijection
$p\mapsto p'$ of that lemma between the admissible roots of $H$ and of
$H'$, which forgets the messages on the removed legs, satisfies
$c_p=c_{p'}$ and $\Delta_p=\Delta_{p'}$.
\end{lemma}

\begin{proof}
The bijection and the equality $c_p=c_{p'}$ are part of
Lemma~\ref{lem:model-wiring}.  We compare the Jacobians of the updates.

\emph{A leaf.}  Let $u$ be a leaf on $e=vu$.  The cavity vector at $u$
is the constant $\phi_u$, so the update of $s_{(v,e)}$ is the constant
$W_e\phi_u$.  No cavity vector involves $s_{(u,e)}$, since $u$ has no
other leg.  Order the legs as $(v,e)$, the legs of $H'$, $(u,e)$.  Then
the row of $J_p$ at $(v,e)$ and its column at $(u,e)$ vanish, and the
block of $J_p$ on the legs of $H'$ is the Jacobian of the update with
$s_{(v,e)}$ held at $W_e\phi_u$.  That update is the update of $H'$
with $\phi'_v$, so the block is $J_{p'}$.  Expanding $\det(I-J_p)$ first
along the row of $(v,e)$ and then along the column of $(u,e)$ gives
$\Delta_p=\Delta_{p'}$.

\emph{A two-valent vertex.}  Let $u$ have edges $e_1=vu$, $e_2=uw$ with
$v\ne w$, and let $e=vw$ be the new edge with
$W_e=W_{e_1}\operatorname{diag}(\phi_u)W_{e_2}$.  Identify the legs
$(v,e_1)$ and $(w,e_2)$ of $H$ with the legs $(v,e)$ and $(w,e)$ of
$H'$, and call the two legs at $u$ interior and all other legs
exterior.  The update of $s_{(u,e_1)}$ is $W_{e_1}^{\mathsf T}g_{(v,e_1)}$
and that of $s_{(u,e_2)}$ is $W_{e_2}g_{(w,e_2)}$; both depend on
exterior legs only, so the interior block of $J_p$ is zero.  The update
of $s_{(v,e_1)}$ is
$W_{e_1}\operatorname{diag}(\phi_u)s_{(u,e_2)}$, and substituting the
update of $s_{(u,e_2)}$ gives $W_eg_{(w,e)}$, the update of $H'$;
the same holds at $w$.  The updates of the other exterior legs do not
involve the interior legs and agree with those of $H'$.  By the chain
rule, $J_{p'}=J_{EE}+J_{EI}J_{IE}$ in the block decomposition of $J_p$
into exterior and interior legs, where the two interior messages are
evaluated at $p$.  Since $J_{II}=0$, the Schur complement of the
interior block of $I-J_p$ is $I-J_{EE}-J_{EI}J_{IE}=I-J_{p'}$, and
$\Delta_p=\Delta_{p'}$.  The maps involved are compositions of
projective linear maps and cavity products, so the computation may be
done in any affine charts around $p$.
\end{proof}

Iterating, the roots of $H$ and of its $2$-core $C$ (with absorbed weights)
correspond with the same Bethe values and determinants, and the same
holds after contracting two-valent vertices of $C$ whose two neighbours
are distinct.  The
beliefs on the removed parts are linear in the remaining beliefs through
conditional distributions (Lemma~\ref{lem:spec-linear-rank}(i)).

\subsection{Graded evaluation spaces and the pairing}\label{sec:spec-app-graded}

\paragraph{Sections that start at a prescribed sheet.}
In this subsection $G$ denotes the connected loopless graph that carries
the model; in this appendix it is the $2$-core, and we write $b=|E(G)|$,
$v=|V(G)|$ and $\nu=b-v+1$.  We use the resolution $\pi\colon Y\to X$, the
boundary $B=B_++B_-$ with $\operatorname{div}R=B_+-B_-$, the form
$\eta=d\log R$ and $d=\dim Y=2B_0$ of Section~\ref{sec:model}.  For
$1\le l\le q$ put
\[
 Q_l(z)=\binom{z-1}{l-1},\qquad
 \widetilde Q_l(z)=\binom{z+q-l-1}{q-l}.
\]
Both sides of
\begin{equation}\label{eq:spec-sec-QQ}
 Q_l(z)\,\widetilde Q_l(z)=\binom{n}{l-1}\,\Pi(z-l)
\end{equation}
equal $(z-l+1)(z-l+2)\cdots(z-l+n)/\bigl((l-1)!\,(q-l)!\bigr)$.  Put $f_l=E_{-l}/Q_l^{\nu-1}$.  Then
\[
 f_l(z)=\Pi(z-l)^b\,Q_l(z)^{1-\nu}\,[R^{-l}\Omega]
 =\binom{n}{l-1}^{-b}Q_l(z)^{v}\,\widetilde Q_l(z)^{b}\,[R^{-l}\Omega],
\]
the last form by \eqref{eq:spec-sec-QQ} and $b-v=\nu-1$.  These are identities
of rational sections of $\mathcal U$; no integer is substituted into
$Q_l^{1-\nu}$.  For $l=1$ one has $Q_1=1$ and $f_1=E_{-1}$; for $l=q$ one
has $\widetilde Q_q=1$.

\emph{Conventions.}  A section $t$ of $\mathcal U(-k)$ near $z=\infty$ is a
section of $\mathcal U$ such that $\epsilon^{-k}t$, $\epsilon=1/z$, is
regular in a local frame of $\mathcal U$ at $\epsilon=0$; its \emph{value
at infinity} is $(\epsilon^{-k}t)(0)\in\mathcal U_\infty=\mathbb
C^{\mathcal P}$.  Hypercohomology is computed with \v{C}ech cochains of a
fixed finite affine open cover, the internal differential being multiplied
by $(-1)^c$ in \v{C}ech degree $c$.  A sheaf homotopy of degree $-1$
acts on the total complex with the same sign $(-1)^c$, so it
anticommutes with the \v{C}ech differential.  \emph{Over $\mathbb C[z]$}
means that $z$ is a variable.  The terms are sheaves of
$\mathcal O[z]$-modules, but the differentials involving exterior
differentiation are only $\mathbb C[z]$-linear.  By
Proposition~\ref{prop:model-lattice}(1) the degree-$d$ hypercohomology of
$(\Omega^\bullet_Y(\log B)(-B_-)[z],d+z\eta)$ is the module
$H^0(\mathbb A^1_z,\mathcal U)$ of sections regular at every finite $z$,
and it specializes to $\mathcal U_{z_0}$ at each $z_0$.

\paragraph{Changing the order of poles.}
For a divisor $E$ on $Y$ supported on $B$ put
\[
 \mathcal K_z(E)=\bigl(\Omega^\bullet_Y(\log B)\otimes\mathcal O_Y(E-B_-),\
 d+z\eta\bigr).
\]
The differential preserves these sheaves, since
$d(x^{-m}\alpha)=x^{-m}(d\alpha-m\,\tfrac{dx}{x}\wedge\alpha)$, and
$\mathcal K_z(0)$ is the complex of Definition~\ref{def:model-family} at
the exponent $z$.  In the chart at infinity the same sheaves carry the
differential $\epsilon d+\eta$.

Let $\Delta\subseteq B$ be a smooth divisor, a union of components of $B$
along which $\operatorname{ord}R$ takes a single value
$\sigma_\Delta\in\{\pm1\}$ and the coefficient $m$ of $E-B_-$ is constant.
Near a point of $\Delta$ choose coordinates adapted to $B$ with
$\Delta=\{x=0\}$, and let $N=x\partial_x\in T_Y(-\log B)$.  Another choice
of coordinates or of the equation $x$ changes $N$ by a section of
$x\,T_Y(-\log B)$.

\begin{lemma}\label{lem:spec-sec-poles}
Let $E$ and $\Delta$ be as above, and let
$\mathcal Q_z=\mathcal K_z(E)/\mathcal K_z(E-\Delta)$.
\begin{enumerate}
\item[(a)] Contraction with $N$ induces a well-defined
$\mathcal O$-linear map $\iota_\Delta$ of $\mathcal Q_z$, and
\[
 (d+z\eta)\iota_\Delta+\iota_\Delta(d+z\eta)=(\sigma_\Delta z-m)\cdot
 \mathrm{id}\qquad\text{on }\mathcal Q_z .
\]
In the chart at infinity the anticommutator with $\epsilon d+\eta$ is
$(\sigma_\Delta-m\epsilon)\cdot\mathrm{id}$.
\item[(b)] If $t$ is a class in $H^d(Y,\mathcal K(E))$ over $\mathbb C[z]$,
then $(\sigma_\Delta z-m)\,t$ lies in the image of
$H^d(Y,\mathcal K(E-\Delta))$ over $\mathbb C[z]$.
\item[(c)] If $\sigma_\Delta z_0\ne m$, the inclusion
$\mathcal K(E-\Delta)\subseteq\mathcal K(E)$ induces isomorphisms of
hypercohomology at $z=z_0$ and over the local ring of $z_0$.  Near
$z=\infty$ it induces isomorphisms over the local ring of $\epsilon=0$.
\end{enumerate}
\end{lemma}

\begin{proof}
(a) Locally, up to unit generators of the twists along the other
components, $\mathcal Q_z=x^{-m}\Omega^\bullet_Y(\log B)/x^{-m+1}
\Omega^\bullet_Y(\log B)$, a complex supported on $\Delta$.  Changing $N$
by $xV$ changes the contraction by $x\iota_V$, which is zero on
$\mathcal Q_z$, so $\iota_\Delta$ is well defined and glues.  By Cartan's
formula the anticommutator is $L_N+z\,\iota_N\eta$.  The field $N$ kills
$dx/x$, $dy/y$ and $dy$ for the other coordinates, as well as the
generators $y^{a}$ of the twists along the other components, and
$N(g)\in x\mathcal O$ for every function $g$.  Hence
$L_N(x^{-m}\alpha)\equiv-m\,x^{-m}\alpha$ modulo $x^{-m+1}\Omega^\bullet_Y
(\log B)$.  Writing $R=x^{\sigma_\Delta}u\prod_ky_k^{\pm1}$ with a unit
$u$, one has $\iota_N\eta=N\log R=\sigma_\Delta+N\log u$, and
$N\log u\in x\mathcal O$.  This gives $\sigma_\Delta z-m$.  In the chart at
infinity the anticommutator is $\epsilon L_N+\iota_N\eta$, which gives
$\sigma_\Delta-m\epsilon$.

(b) By (a), multiplication by $\sigma_\Delta z-m$ is null-homotopic on the
\v{C}ech complex of $\mathcal Q$, so it annihilates the hypercohomology of
$\mathcal Q$ over $\mathbb C[z]$.  The image of $(\sigma_\Delta z-m)t$ in
$H^d(\mathcal Q)$ is therefore zero, and the long exact sequence gives the
claim.

(c) If $\sigma_\Delta z_0\ne m$, then $\sigma_\Delta z-m$ is a unit of the
local ring of $z_0$ and is nonzero at $z_0$, so the hypercohomology of
$\mathcal Q$ vanishes there; the long exact sequence gives the claim.  At
infinity $\sigma_\Delta-m\epsilon$ is a unit of the local ring of
$\epsilon=0$.
\end{proof}

Let $E\ge0$ be supported on $B$.  Building $\mathcal K(E)$ from
$\mathcal K(0)$ by adding one order of pole along one component at a time,
part~(c) shows that $\mathcal K_z(0)\subseteq\mathcal K_z(E)$ is a
quasi-isomorphism except at finitely many $z$, and also near $z=\infty$.  A
class of $H^d(\mathcal K(E))$ over $\mathbb C[z]$, for instance a top form
$\omega$ that is a global section of the last term of $\mathcal K(E)$,
therefore defines a rational section $[\omega]$ of $\mathcal U$; for
$\omega=\Pi(z+j)^bR^j\Omega$ this is the section $E_j$ of
Definition~\ref{def:model-marked}.

\paragraph{Readings of forms with poles.}

\begin{lemma}\label{lem:spec-sec-readings}
Let $M\ge1$ and let $E$ be a divisor supported on $B$ whose coefficients
are at most $M-1$ on the components of $B_+$ and nonnegative on those of
$B_-$.  Let $E^+$ be obtained from $E$ by replacing its negative
coefficients by $0$.
\begin{enumerate}
\item[(a)] The inclusions $\mathcal K_M(0)\subseteq\mathcal
K_M(E^+)\supseteq\mathcal K_M(E)$ induce isomorphisms on $H^d$.  Write
$[y]_M\in\mathcal U_M$ for the class of a cocycle $y$ of $\mathcal
K_M(E)$.  If $y=y(z)$ is a cocycle over
$\mathbb C[z]$, the rational section it defines is regular at $z=M$ with
value $[y(M)]_M$.
\item[(b)] Multiplication by $R^M$ maps $\mathcal K_M(E)$ to the complex
$\Omega^\bullet_Y(*B_-)$ of forms regular on $Y\setminus B_-$ with poles
along $B_-$ and the differential $d$, and
\[
 \ell_M\bigl([y]_M\bigr)=(-1)^{B_0}\bigl\langle e_0,[R^My]\bigr\rangle ,
\]
where $[R^My]\in H^d(Y\setminus B_-;\mathbb C)$ is the image of the
hypercohomology class under the map induced by the analytic de~Rham
complex and the Poincar\'e lemma (an isomorphism by Grothendieck's
comparison theorem~\cite[comparison after (5)]{GrDR}, which is not needed here), and
$\langle\ ,\ \rangle$ is the Poincar\'e--Lefschetz pairing of
$H^d(Y,B_-)$ with $H^d(Y\setminus B_-)$, $e_0$ being the pull-back of the
relative class $\alpha_X$ of Subsection~\ref{subsec:model-A-denominator}.
\item[(c)] For a holomorphic top form $\psi$ on
$X^\circ=\{\prod_eL_e\ne0\}$ one has
$(-1)^{B_0}\langle e_0,[\pi^*\psi]\rangle=\int_\Gamma\psi$.  In particular,
if $\omega$ is a rational top form on $X$ such that $\pi^*\omega$ is a
section of the last term of $\mathcal K(E)$ and $R^M\omega$ is holomorphic
on $X^\circ$, then $\ell_M([\pi^*\omega]_M)=\int_\Gamma R^M\omega$.
\end{enumerate}
\end{lemma}

\begin{proof}
(a) Pass from $\mathcal K(0)$, and from $\mathcal K(E)$, to
$\mathcal K(E^+)$ one order at a time and apply
Lemma~\ref{lem:spec-sec-poles}(c) at $z_0=M$.  Along a component of
$B_+$ ($\sigma=1$) with coefficient $a\ge1$ the steps from $0$ to $a$ have
$m=1,\ldots,a$ and constants $M-m\ne0$, because $a\le M-1$; if $a<0$ the
steps from $a$ to $0$ have $m=a+1,\ldots,0$ and constants $M-m>0$.  Along a component of $B_-$
($\sigma=-1$) with coefficient $a\ge0$ the steps have $m=0,\ldots,a-1$ and
constants $-M-m\ne0$.  The statement about $y(z)$ is
Lemma~\ref{lem:spec-sec-poles}(c) over the local ring of $M$.

(b) For $1\le k\le M$ let $E_k=E-(M-k)(B_+-B_-)$; its coefficients are at
most $k-1$ on $B_+$ and nonnegative on $B_-$.  By (a) with $M$ replaced
by $k$, both inclusions $\mathcal K_k(E_k)\subseteq\mathcal
K_k(E_k^+)\supseteq\mathcal K_k(0)$ induce isomorphisms on $H^d$.
Multiplication by $R$ maps $\mathcal K_{k+1}(E_{k+1})$ into
$\mathcal K_k(E_k)$, because $R\cdot\mathcal O(E_{k+1}-B_-)=
\mathcal O(E_k-B_-)$ and $(d+k\eta)R=R\,(d+(k+1)\eta)$, and it commutes
with the inclusions; by Proposition~\ref{prop:model-shift} it therefore
induces $S_k$.  Hence $S_1\cdots S_{M-1}[y]_M$ is represented by
$R^{M-1}y$ in $\mathcal K_1(E_1^+)$.  Choose a cocycle $y_1$ of
$\mathcal K_1(0)$ cohomologous to $R^{M-1}y$ there.  By
\eqref{eq:model-reading} and \eqref{eq:model-pairing},
$\ell_M([y]_M)=(-1)^{B_0}\operatorname{Tr}_Y(e_0\wedge Ry_1)$.  Since
$E_1^+$ has coefficient $0$ on $B_+$, multiplication by $R$ maps
$\mathcal K_1(E_1^+)$ into $\Omega^\bullet_Y(\log B)(-B_+)(*B_-)$ with
the differential $d$, and these forms are holomorphic along $B_+$.  So
$Ry_1$ and $R^My$ define the same class in $H^d(Y\setminus B_-)$.  The
class $e_0$ is represented by $\pi^*\alpha_X$, which has no poles along
$B_+$ and vanishes along $B_-$, and the trace of a product of a relative
class of $(Y,B_-)$ with a class of $Y\setminus B_-$ is their
Poincar\'e--Lefschetz pairing (compute both with smooth representatives;
the trace is integration over $Y$).  This gives (b).  For $M\ge1$ and
the coefficient bound on $E$, the forms $R^My$ are indeed holomorphic
along $B_+$: the coefficients of $E-M(B_+-B_-)$ on $B_+$ are at most
$-1$.

(c) The first statement is the computation at the end of the proof of
Proposition~\ref{prop:model-reading}(2) in
Subsection~\ref{subsec:model-A-readings}: $\alpha_X$ is $(-1)^{B_0}$ times
the class Poincar\'e dual to $\Gamma$ relative to the denominators, and
$\pi$ has degree one.  For the second apply (b) with $y=\pi^*\omega$, so
that $R^My=\pi^*(R^M\omega)$.
\end{proof}

\paragraph{The subdivided model.}
Let $\widehat G$ be obtained from $G$ by inserting a vertex $u_e$ of degree
two on every edge $e=vw$, with edges $e_1=vu_e$ and $e_2=u_ew$.  It is
connected and loopless, with $2b$ edges, $v+b$ vertices and the same
$\nu$.  Its weights are the $\phi_v$ for $v\in V(G)$ and
$\phi_{u_e},W_{e_1},W_{e_2}$; contracting every $u_e$
(Lemma~\ref{lem:model-wiring}(2)) gives $G$ with
$W_e=W_{e_1}\operatorname{diag}(\phi_{u_e})W_{e_2}$, and we write
$\varphi$ for this dominant polynomial map of weights.  For $e=vw$ with
legs $i=(v,e)$ and $j=(w,e)$ of $G$, the legs $(v,e_1)$ and $(w,e_2)$ of
$\widehat G$ carry $s_i$ and $s_j$, and the two legs of $u_e$ carry $y_i$
(along $e_1$) and $y_j$ (along $e_2$).  In the coordinates
$\hat y_i=W_{e_1}^{-\mathsf T}y_i$ and $\hat y_j=W_{e_2}^{-1}y_j$ the
functions of \eqref{eq:model-R} for $\widehat G$ become
\[
 f_{u_e}=\hat y_i^{\mathsf T}W_e\hat y_j=:F_e,\qquad
 L_{e_1}=s_i^{\mathsf T}\hat y_i,\qquad L_{e_2}=s_j^{\mathsf T}\hat y_j,
 \qquad
 \widehat R=\rho\prod_{e\in E(G)}F_e,\quad
 \rho=\frac{\prod_{v\in V(G)}f_v}{\prod_is_i^{\mathsf T}\hat y_i},
\]
the last product running over the $2b$ legs of $G$.  We write
$\widehat\Omega,\widehat\Gamma,\widehat{\mathcal U},\widehat\ell_M,
\widehat e_0,\widehat E_j,\widehat f_l$ for the objects of
Section~\ref{sec:model} and of the definition above formed for
$\widehat G$; note $\widehat B_0=2nb$.

Let $\widetilde X=Y\times\prod_i\mathbb P^n_{\hat y_i}$, where $Y$ is the
resolution for $G$, so that only the vertices of $G$ are resolved; put
$\tilde d=\dim\widetilde X=4nb$.  On $\widetilde X$ let $B_{\rm v}$ be the
pull-back of $B_+$ (the reduced total transform of the $f_v$), $\Sigma_v$
the pull-back of the strict transform of $\{f_v=0\}$ and
$\Sigma=\sum_v\Sigma_v$, $D_i=\{s_i^{\mathsf T}\hat y_i=0\}$ and
$B_{\rm d}=\sum_iD_i$, $\mathcal M_e=\mathcal O(1,1)$ on
$\mathbb P^n_{\hat y_i}\times\mathbb P^n_{\hat y_j}$ (pulled back), so
that $F_e\in H^0(\widetilde X,\mathcal M_e)$, and
$\widetilde B=B_{\rm v}+B_{\rm d}+\sum_e\{F_e=0\}$.  Then $\rho$ is a
rational section of $\bigotimes_e\mathcal M_e^{-1}$ with
$\operatorname{div}\rho=B_{\rm v}-B_{\rm d}$, and
$\operatorname{div}\widehat R=B_{\rm v}+\sum_e\{F_e=0\}-B_{\rm d}$.

For weights of $\widehat G$ in a nonempty Zariski open set the following
hold.  (1) $\widetilde B$ is a simple normal crossing divisor along each
of whose components $\widehat R$ has order $\pm1$.  Indeed, $B_{\rm v}$ is
simple normal crossing on $Y$ and $f_v$ vanishes to order one along each
of its components (Subsection~\ref{subsec:model-A-resolution}); each $D_i$
is, over every point of $Y$, a hyperplane in the factor
$\mathbb P^n_{\hat y_i}$, so $B_{\rm v}+B_{\rm d}$ is simple normal
crossing, and in the coordinates $(s,\hat y)$ it depends only on the vertex
weights of $G$.  The sections $\hat y_i^{\mathsf T}W\hat y_j$, $W\in
GL_q$, form a dense open subset of the base-point-free complete linear
system $|\mathcal M_e|$, so by Bertini's
theorem~\cite[Cor.~III.10.9 and Remark~III.10.9.2]{Hartshorne}, applied edge by edge, a
general choice of the $W_e$ makes $\widetilde B$ simple normal crossing;
since $\varphi$ is dominant this holds on a nonempty open set of weights of
$\widehat G$.  (2) The resolution $\widehat Y$ of
Subsection~\ref{subsec:model-A-resolution} for $\widehat G$ is
$Y\times\prod_eY_{u_e}$, and the map $\varpi\colon\widehat Y\to\widetilde X$
is a composition of blow-ups along smooth centres contained in
$\bigcup_e\{F_e=0\}$ and not contained in $B_{\rm d}$.  Hence
$\varpi^{-1}(\widetilde B)\subseteq\widehat B$, $\varpi^*B_{\rm d}$ is
the reduced divisor $\widehat B_-$, and $\varpi^*\widehat R=\widehat R$.
(3) The weights of $\widehat G$ lie in the generic set of
Proposition~\ref{prop:model-lattice} and Lemma~\ref{lem:per-separation},
their images under $\varphi$ in that of $G$, and the $b$ successive
contractions of the $u_e$ satisfy the hypotheses of
Proposition~\ref{prop:per-family-comparison}.

Put $\widetilde{\mathcal K}_z=(\Omega^\bullet_{\widetilde X}(\log
\widetilde B)(-B_{\rm d}),d+z\,d\log\widehat R)$.  By (2), pull-back is a
map of complexes $\widetilde{\mathcal K}_z\to\varpi_*\widehat{\mathcal
K}_z$, which gives
$\varpi^*\colon H^{\tilde d}(\widetilde X,\widetilde{\mathcal K})\to
H^0(\mathbb A^1_z,\widehat{\mathcal U})$ over $\mathbb C[z]$.  For
$z\notin\mathbb Z$ both sides compute the twisted cohomology of
$\widetilde X\setminus\widetilde B=\widehat Y\setminus\widehat B$ by the
argument of Subsection~\ref{subsec:model-A-family}, which uses only (1);
so $\varpi^*$ is an isomorphism there and respects classes of forms.
Finally $\widehat e_0=\varpi^*\tilde e_0$, where $\tilde e_0\in
H^{\tilde d}(\widetilde X,B_{\rm d})$ is the pull-back of the class
$\alpha$ of the product of the edge spaces of $\widehat G$.

\paragraph{The polynomial resolution.}
From here to the end of the proof of Lemma~\ref{lem:spec-sections} the
letters $\mathcal A$, $\mathcal C$, $\mathcal H$, $\mathsf g$, $\mathsf G$,
$\mathsf L$ have the local meaning defined here.
Let $T_0=T_{\widetilde X}(-\log(B_{\rm v}+B_{\rm d}))$, which does not
contain the divisors $\{F_e=0\}$ in its boundary.  Let $\mathcal A$ be the
sheaf of tuples $A=(\xi_A,(D_{A,e})_e)$ with $\xi_A\in T_0$ and
$D_{A,e}$ a differential operator of order at most one on $\mathcal M_e$
with symbol $\xi_A$.  In local frames of the $\mathcal M_e$,
$D_{A,e}=\xi_A+\lambda_{A,e}$ with functions $\lambda_{A,e}$.  Thus
$0\to\mathcal O^{b}\to\mathcal A\to T_0\to0$, $\mathcal A$ is locally free
of rank $\tilde d+b$, and it carries the bracket
$[A,A']=([\xi_A,\xi_{A'}],([D_{A,e},D_{A',e}])_e)$.  Let
$\mathcal L=\bigoplus_e\mathcal M_e$ and
\[
 \mathsf g\colon\mathcal A\to\mathcal L,\qquad
 \mathsf g(A)=(D_{A,e}F_e)_e .
\]
Put $\mathcal H=K_{\widetilde X}(B_{\rm v})\otimes\bigotimes_e\mathcal
M_e$.  For a multi-index $j=(j_e)\in\mathbb Z_{\ge0}^{E(G)}$ let
$|j|=\sum_ej_e$ and $\mathcal M^j=\bigotimes_e\mathcal M_e^{j_e}$; for
integers $k\ge|j|$ put
\[
 \mathcal C^{k,j}=\mathcal H\otimes\mathcal M^j\otimes\wedge^{k-|j|}
 \mathcal A,\quad\text{placed in degree }\tilde d-(k-|j|) .
\]
A section $\mu$ of $\mathcal H\otimes\mathcal M^j=K_{\widetilde X}(B_{\rm
v})\otimes\bigotimes_e\mathcal M_e^{1+j_e}$ is a top form with
logarithmic poles along $B_{\rm v}$ and values in a line bundle.  For
$A\in\mathcal A$ define
\[
 \mathsf G^e_A\mu=(D_{A,e}F_e)\,\mu\in\mathcal H\otimes\mathcal
 M^{j+\mathbf e_e},\qquad
 \mathsf L_{A,z}\mu=D_A\mu+z\,\frac{D_A\rho}{\rho}\,\mu
 \in\mathcal H\otimes\mathcal M^{j},
\]
where $\mathbf e_e$ is the unit multi-index, $D_A$ is the first-order
operator with symbol $\xi_A$ induced on $K_{\widetilde X}(B_{\rm
v})\otimes\bigotimes_e\mathcal M_e^{1+j_e}$ by the Lie derivative
$L_{\xi_A}$ on the first factor and by the $D_{A,e}$ on the others, and
$D_A\rho/\rho$ is computed with the operator induced on
$\bigotimes_e\mathcal M_e^{-1}$.  This quotient is a regular function,
because $\operatorname{div}\rho=B_{\rm v}-B_{\rm d}$ and $\xi_A$ is
tangent to $B_{\rm v}+B_{\rm d}$.  In local frames
\begin{equation}\label{eq:spec-sec-L}
 \mathsf L_{A,z}\mu=L_{\xi_A}\mu+\Bigl(z\,\xi_A\log\rho
   +\sum_e(1+j_e-z)\lambda_{A,e}\Bigr)\mu ,
\end{equation}
where $\rho$ and $\mu$ are written in the frames.  Define on
$\mu\otimes A_1\wedge\cdots\wedge A_r$, $r=k-|j|$,
\[
\begin{aligned}
 \partial(\mu\otimes A_1\wedge\cdots\wedge A_r)&=
   \sum_{i=1}^r(-1)^{i-1}\sum_e\mathsf G^e_{A_i}\mu\otimes
   A_1\wedge\cdots\widehat{A_i}\cdots\wedge A_r ,\\
 d'_z(\mu\otimes A_1\wedge\cdots\wedge A_r)&=
   \sum_{i=1}^r(-1)^{i-1}\mathsf L_{A_i,z}\mu\otimes
   A_1\wedge\cdots\widehat{A_i}\cdots\wedge A_r\\
 &\quad+\sum_{i<i'}(-1)^{i+i'-1}\mu\otimes[A_i,A_{i'}]\wedge
   A_1\wedge\cdots\widehat{A_i}\cdots\widehat{A_{i'}}\cdots\wedge A_r .
\end{aligned}
\]
Thus $\partial$ maps $\mathcal C^{k,j}$ to $\bigoplus_e\mathcal
C^{k,j+\mathbf e_e}$, multiplying by $D_{A,e}F_e$ and raising $j_e$, and
$d'_z$ maps $\mathcal C^{k,j}$ to $\mathcal C^{k-1,j}$; both raise the
degree by one, $\partial$ does not depend on $z$ and $d'_z$ is affine in
$z$.  For top forms $L_{h\xi}\mu=hL_\xi\mu+\xi(h)\mu$, hence
$\mathsf L_{hA,z}=h\mathsf L_{A,z}+\xi_A(h)$, and
$[A,hA']=h[A,A']+\xi_A(h)A'$; the two extra terms cancel in $d'_z$, so
$d'_z$ is well defined on the tensor products over $\mathcal O$.  Let
\[
 \mathcal C_z=\Bigl(\bigoplus_{k\ge|j|}\mathcal C^{k,j},\ \partial+d'_z\Bigr),
\]
a direct sum with finitely many terms for each $k$ and infinitely many in
each degree (degrees run from $-b$ to $\tilde d$).  For $a\ge0$ let
$\mathcal C^{\ge a}_z\subseteq\mathcal C_z$ be the sum of the terms with
$j_e\ge a$ for every $e$, and for a divisor $E$ supported on $B_{\rm
v}+B_{\rm d}$ let $\mathcal C_z(E)$ and $\mathcal C^{\ge a}_z(E)$ be the
twists by $\mathcal O(E)$.  The operators extend to the twists, since the
$\xi_A$ are tangent to $B_{\rm v}+B_{\rm d}$.

For an integer $M\ge1$ define $I_M$ on $\mathcal C^{k,j}_M$ by
\[
 I_M(\mu\otimes A_1\wedge\cdots\wedge A_r)
 =\prod_e(M-1)^{\underline{j_e}}\cdot
   \iota_{\xi_{A_1}}\cdots\iota_{\xi_{A_r}}
   \Bigl(\rho^M\prod_eF_e^{M-1-j_e}\mu\Bigr),
\]
with the falling factorial $(M-1)^{\underline{j}}=(M-1)(M-2)\cdots(M-j)$;
the term is defined to be zero when some $j_e\ge M$, which is exactly when
the falling factorial vanishes.  The line bundles cancel, so
$\rho^M\prod_eF_e^{M-1-j_e}\mu$ is a rational top form.  It is holomorphic
off $B_{\rm d}$: along $B_{\rm v}$, $\rho^M$ vanishes to order $M\ge1$ and
$\mu$ has logarithmic poles, and along $\{F_e=0\}$ the exponent
$M-1-j_e$ is nonnegative.

\begin{lemma}\label{lem:spec-sec-resolution}
For weights of $\widehat G$ in the open set above:
\begin{enumerate}
\item[(a)] $\partial^2=0$, $(d'_z)^2=0$ and $\partial d'_z+d'_z\partial=0$,
so $\mathcal C_z$, $\mathcal C_z^{\ge a}$, $\mathcal C_z(E)$ and
$\mathcal C_z^{\ge a}(E)$ are complexes.
\item[(b)] $\mathsf g$ is surjective, $A\mapsto\xi_A$ identifies
$\ker\mathsf g$ with $T_{\widetilde X}(-\log\widetilde B)$, and
\[
 \kappa\colon\mathcal H\otimes\wedge^k\ker\mathsf g\to
 \Omega^{\tilde d-k}_{\widetilde X}(\log\widetilde B)(-B_{\rm d}),\qquad
 \mu\otimes A_1\wedge\cdots\wedge A_k\mapsto
 \iota_{\xi_{A_1}}\cdots\iota_{\xi_{A_k}}\Bigl(\mu\Big/\prod_eF_e\Bigr),
\]
is an isomorphism.  Through $\kappa^{-1}$, $\widetilde{\mathcal K}_z$ is
a subcomplex of the terms with $j=0$ of $\mathcal C_z$, and the inclusion
$\widetilde{\mathcal K}_z\to\mathcal C_z$ is a quasi-isomorphism for every
$z$ and over $\mathbb C[z]$.
\item[(c)] For every integer $M\ge1$, $I_M$ is a map of complexes from
$\mathcal C_M$ to $\Omega^\bullet_{\widetilde X}(*B_{\rm d})$ with the
differential $d$, and $I_M\circ\kappa^{-1}$ is multiplication by
$\widehat R^M$ on $\widetilde{\mathcal K}_M$.  The same formula defines a
map of complexes on $\mathcal C_M(E)$ whenever the coefficients of $E$ on
the components of $\Sigma$ are at most $M-1$ and $E$ has no other
components in $B_{\rm v}$.
\item[(d)] Let $\Delta$ be one $\Sigma_v$ or one $D_i$, let $E$ be supported
on $B_{\rm v}+B_{\rm d}$, $\sigma_\Delta=\operatorname{ord}_\Delta\rho$,
and $m$ the coefficient of $\Delta$ in $E-B_{\rm d}$.  On the quotient
$\mathcal Q=\mathcal C(E)/\mathcal C(E-\Delta)$ there is an
$\mathcal O$-linear map $\iota_\Delta$, preserving each $\mathcal C^{\ge
a}$, with
\[
 (\partial+d'_z)\iota_\Delta+\iota_\Delta(\partial+d'_z)
 =(\sigma_\Delta z-m)\cdot\mathrm{id}.
\]
Consequently parts (b) and (c) of Lemma~\ref{lem:spec-sec-poles} hold for
$\mathcal C^{\ge a}(E-\Delta)\subseteq\mathcal C^{\ge a}(E)$ in degree
$\tilde d$.
\end{enumerate}
\end{lemma}

\begin{proof}
(a) The operators $\mathsf G^e_A$ are multiplications and commute, which
gives $\partial^2=0$ by the usual Koszul sign argument.  From
\eqref{eq:spec-sec-L}, the Leibniz rule for $L_\xi$ and
$[L_\xi,L_{\xi'}]=L_{[\xi,\xi']}$ one gets
$[\mathsf L_{A,z},\mathsf L_{A',z}]=\mathsf L_{[A,A'],z}$, the
$\lambda$-terms producing $\xi_A\lambda_{A',e}-\xi_{A'}\lambda_{A,e}$.
With the Jacobi identity this is the identity behind the
Chevalley--Eilenberg differential, and it gives $(d'_z)^2=0$.  For the
mixed terms, $\mathsf L_{A,z}$ acting on the component $j+\mathbf e_e$
carries the coefficient $2+j_e-z$ of $\lambda_{A,e}$, one more than on the
component $j$; hence
\[
 \mathsf L_{A,z}\mathsf G^e_{A'}-\mathsf G^e_{A'}\mathsf L_{A,z}
 =\bigl(\xi_A(D_{A',e}F_e)+\lambda_{A,e}D_{A',e}F_e\bigr)
 =(D_{A,e}D_{A',e}F_e)\cdot ,
\]
and therefore $[\mathsf L_{A,z},\mathsf G^e_{A'}]-[\mathsf
L_{A',z},\mathsf G^e_A]=\mathsf G^e_{[A,A']}$.  Expanding
$\partial d'_z+d'_z\partial$ on $\mu\otimes A_1\wedge\cdots\wedge A_r$, the
terms in which $\mathsf L$ and $\mathsf G$ act with two different indices
$i<i'$ combine to this expression and cancel the terms in which
$\mathsf G$ acts through the bracket $[A_i,A_{i'}]$; the remaining terms
cancel in pairs by the signs.

(b) Let $o\in\widetilde X$ and work in local frames near $o$.  For the
$e$ with $F_e(o)\ne0$ the elements $(0,\lambda\,\delta_{e})$, $\lambda$ a
function, map onto the $e$-th summand.  By the simple normal crossing
property, the $F_e$ vanishing at $o$ are part of a system of coordinates
in which $B_{\rm v}+B_{\rm d}$ is a union of coordinate hyperplanes, so
there are fields $\xi\in T_0$ with $\xi(F_{e'})$ equal to $1$ for one
such $e'$ and to $0$ for the others; the corresponding elements
$(\xi,0)$ have $\mathsf g$-image with $e'$-component $1$ and the other
components in the span of the elements just described.  Hence $\mathsf g$
is surjective.  An element of $\ker\mathsf g$
has $\lambda_{A,e}=-\xi_A\log F_e$ off $\{F_e=0\}$, which is regular if
and only if $\xi_A$ is tangent to $\{F_e=0\}$; so $A\mapsto\xi_A$
identifies $\ker\mathsf g$ with $T_{\widetilde X}(-\log\widetilde B)$.
Division by $\prod_eF_e$ identifies $\mathcal H$ with
$K_{\widetilde X}(\widetilde B-B_{\rm d})=\Omega^{\tilde d}_{\widetilde
X}(\log\widetilde B)(-B_{\rm d})$, and contraction with $k$ logarithmic
fields is the perfect duality of logarithmic bundles, so $\kappa$ is an
isomorphism.

For a top form $\omega$, fields $\xi_1,\ldots,\xi_r$ and a $1$-form
$\eta'$ one has
\[
\begin{aligned}
 d\,\iota_{\xi_1}\cdots\iota_{\xi_r}\omega&=
 \sum_i(-1)^{i-1}\iota_{\xi_1}\cdots\widehat{\iota_{\xi_i}}\cdots
   \iota_{\xi_r}L_{\xi_i}\omega
 +\sum_{i<i'}(-1)^{i+i'-1}\iota_{[\xi_i,\xi_{i'}]}\iota_{\xi_1}\cdots
   \widehat{\iota_{\xi_i}}\cdots\widehat{\iota_{\xi_{i'}}}\cdots
   \iota_{\xi_r}\omega,\\
 \eta'\wedge\iota_{\xi_1}\cdots\iota_{\xi_r}\omega&=
 \sum_i(-1)^{i-1}(\iota_{\xi_i}\eta')\,\iota_{\xi_1}\cdots
   \widehat{\iota_{\xi_i}}\cdots\iota_{\xi_r}\omega .
\end{aligned}
\]
The first follows by induction on $r$ from $L_\xi=d\iota_\xi+\iota_\xi d$,
$d\omega=0$ and $[L_\xi,\iota_{\xi'}]=\iota_{[\xi,\xi']}$; the second
because $\iota$ is an antiderivation and $\eta'\wedge\omega=0$.  On
$\ker\mathsf g$, substituting $\lambda_{A,e}=-\xi_A\log F_e$ and $j=0$ in
\eqref{eq:spec-sec-L} gives $\mathsf L_{A,z}\mu=\prod_eF_e\cdot\bigl(L_{\xi_A}
+z\,\xi_A\log\widehat R\bigr)(\mu/\prod_eF_e)$, and brackets of elements
of $\ker\mathsf g$ lie in $\ker\mathsf g$ with symbol the bracket of
symbols.  With the two identities (for $\eta'=d\log\widehat R$),
$\kappa\circ d'_z=(d+z\,d\log\widehat R)\circ\kappa$ on
$\mathcal H\otimes\wedge^\bullet\ker\mathsf g$, and $\partial$ vanishes
there.

The terms of fixed $k$ form, with $\partial$ alone, the complex $\mathcal
H\otimes\bigl(\wedge^k\mathcal A\to\mathcal L\otimes\wedge^{k-1}\mathcal
A\to\operatorname{Sym}^2\mathcal L\otimes\wedge^{k-2}\mathcal A\to\cdots\bigr)$,
since $\bigoplus_{|j|=t}\mathcal M^j=\operatorname{Sym}^t\mathcal L$; it
is the Koszul complex of the surjection $\mathsf g$.  Splitting
$\mathcal A=\ker\mathsf g\oplus\mathcal L$ locally, it is the sum over
$t$ of $\wedge^t\ker\mathsf g$ tensored with the Koszul complex of the
identity of $\mathcal L$ in degree $k-t$.  For $k-t\ge1$ the latter is
exact (an Euler-type homotopy has anticommutator $k-t$), so the
complex of fixed $k$ is a resolution of $\mathcal H\otimes\wedge^k\ker
\mathsf g$, and it is exact for $k>\tilde d$, where $\wedge^k\ker\mathsf
g=0$.  The terms with $k\le K$ form a subcomplex $\mathcal C_{\le K}$,
because $d'_z$ lowers $k$; its successive quotients are these complexes.
Hence $\widetilde{\mathcal K}_z\to\mathcal C_{\le\tilde d}$ is a
quasi-isomorphism, and so is $\mathcal C_{\le\tilde d}\to\mathcal C_{\le
K}$ for every $K\ge\tilde d$.  Taking the filtered union preserves
exactness on stalks, so $\widetilde{\mathcal K}_z\to\mathcal C_z$ is a
quasi-isomorphism.  The same union commutes with the finite affine
\v{C}ech computation.  None of this depends on $z$.

(c) Write $c_j=\prod_e(M-1)^{\underline{j_e}}$ and
$\Phi_j=\rho^M\prod_eF_e^{M-1-j_e}$, so that $I_M(\mu\otimes A)=c_j\,
\iota_A(\Phi_j\mu)$ with $\iota_A=\iota_{\xi_{A_1}}\cdots\iota_{\xi_{A_r}}$.
By the first identity in (b), $d\,I_M(\mu\otimes A)$ is the sum of the
bracket terms and of the terms $(-1)^{i-1}c_j\,\iota_{A\setminus
i}L_{\xi_i}(\Phi_j\mu)$, and
\[
 L_{\xi_i}(\Phi_j\mu)=\Phi_j\Bigl(L_{\xi_i}\mu+\bigl(M\xi_i\log\rho+
 \sum_e(M-1-j_e)\,\xi_i\log F_e\bigr)\mu\Bigr).
\]
On the other side, $I_M(d'_M(\mu\otimes A))$ has the same bracket terms and
the terms with $L_{\xi_i}\mu+(M\xi_i\log\rho+\sum_e(1+j_e-M)\lambda_{i,e})\mu$,
by \eqref{eq:spec-sec-L}.  In $I_M(\partial(\mu\otimes A))$ one uses
$c_{j+\mathbf e_e}\Phi_{j+\mathbf e_e}F_e=(M-1-j_e)\,c_j\Phi_j$ and
$D_{A_i,e}F_e=F_e(\xi_i\log F_e+\lambda_{i,e})$; this produces
$\sum_e(M-1-j_e)(\xi_i\log F_e+\lambda_{i,e})\mu$.  The coefficients of
$\lambda_{i,e}$ add up to $(1+j_e-M)+(M-1-j_e)=0$, and the rest agrees with
$d\,I_M(\mu\otimes A)$.  When $j_e=M-1$ the factor $M-1-j_e=0$ shows that
the image of the vertical step vanishes, consistently with the convention,
and both sides vanish when some $j_e\ge M$.  On $\mathcal H\otimes
\wedge^k\ker\mathsf g$ one has $j=0$, $c_0=1$ and
$\Phi_0\mu=\widehat R^M(\mu/\prod_eF_e)$, so $I_M\circ\kappa^{-1}=\widehat
R^M$.  The computation is local and unchanged on $\mathcal C_M(E)$, and the
forms remain holomorphic off $B_{\rm d}$: along $\Sigma$ a section has a
pole of order at most $1+(M-1)$, which $\rho^M$ cancels.

(d) Near a point of $\Delta=\{x=0\}$ choose coordinates in which
$B_{\rm v}+B_{\rm d}$ is a union of coordinate hyperplanes, put
$N=x\partial_x$ and $\widetilde N=(N,(N)_e)$, that is $\lambda_{\widetilde
N,e}=0$ in local frames, and $\iota_\Delta(\mu\otimes A_1\wedge\cdots
\wedge A_r)=\mu\otimes\widetilde N\wedge A_1\wedge\cdots\wedge A_r$.
Another choice of coordinates, of $x$ or of the frames changes
$\widetilde N$ by an element of $x\mathcal A$, which acts as zero on the
quotient, so $\iota_\Delta$ glues.  It does not change $j$.  By the
formulas for $\partial$ and $d'_z$,
\[
 \partial\iota_\Delta+\iota_\Delta\partial=\sum_e\mathsf G^e_{\widetilde N},
 \qquad
 d'_z\iota_\Delta+\iota_\Delta d'_z=\mathsf L_{\widetilde N,z}\otimes1+
 \sum_{i}\,\mathrm{id}\otimes(A_1\wedge\cdots\wedge[\widetilde N,A_i]
 \wedge\cdots\wedge A_r),
\]
the terms with one $\mathsf L_{A_i,z}$ and the terms with a bracket
$[A_i,A_{i'}]$ cancelling in pairs.  The first is multiplication by the
functions $NF_e=x\partial_xF_e$, which vanish on $\Delta$.  For the second
write sections in the local frame of $\mathcal A$ formed by $x\partial_x$,
by $y\partial_y$ or $\partial_y$ for the other coordinates, and by the
unit elements $(0,\delta_e)$; all of these commute with $\widetilde N$, so
the second term is $\mathsf L_{\widetilde N,z}$ acting on the coefficient
$\mu$.  On the quotient a local generator of the coefficient sheaf is
$x^{-a}\,\frac{dx}{x}\wedge\cdots$ if $\Delta=\Sigma_v$ and
$x^{-a}dx\wedge\cdots=x^{-(a-1)}\frac{dx}{x}\wedge\cdots$ if
$\Delta=D_i$, where $a$ is the coefficient of $\Delta$ in $E$; in both
cases the exponent of $x$ in front of the logarithmic generator is $-m$.
As in Lemma~\ref{lem:spec-sec-poles}, $L_N$ acts on the quotient as $-m$
and $N\log\rho\equiv\sigma_\Delta$.  This gives
$\sigma_\Delta z-m$.  At infinity use
$\partial+\epsilon d'_{1/\epsilon}$, obtained on the overlap by
multiplying the component of index $k$ by $\epsilon^{-k}$, up to a
common power of $\epsilon$.  Indeed, $\partial$ preserves $k$ and
$d'_z$ lowers it by one.  The anticommutator on the quotient is then
$\sigma_\Delta-m\epsilon$, a unit at $\epsilon=0$.  The long exact
sequences now give the consequences as in Lemma~\ref{lem:spec-sec-poles}.
\end{proof}

\begin{lemma}\label{lem:spec-sections}
For generic weights and $1\le l\le q$:
\begin{enumerate}
\item[(i)] $f_l$ is a global section of $\mathcal U(-(l-1)(\nu-1))$ on
$\mathbb P^1_z$;
\item[(ii)] its value at infinity is $f_{l,\infty}=a_lc^{-l}$ with
$a_l=((l-1)!)^{\nu-1}/(n!)^b$;
\item[(iii)] $\ell_M(f_l(M))=0$ for $1\le M<l$ and
$\ell_M(f_l(M))=A_{M-l}/Q_l(M)^{\nu-1}$ for $M\ge l$.  In particular
$\ell_l(f_l(l))=1$, and $\ell_M(\nabla_If_l(M))=0$ for $M<l$ and every
iterated weight derivative $\nabla_I$.
\end{enumerate}
\end{lemma}

\begin{proof}
Throughout, $\Sigma\subseteq B_+$ denotes the sum of the strict transforms
$\Sigma_v$ of the vertex numerators $\{f_v=0\}$ on $Y$; each $\Sigma_v$ is
smooth (Subsection~\ref{subsec:model-A-resolution}).  Put
$E^{(l)}=(l-1)\Sigma+(q-l)B_-$ and $s_l=(l-1)(\nu-1)$.

\emph{The poles of $R^{-l}\Omega$.}  On $X$ the form $\Omega$ is holomorphic
off the denominators and has a pole of order exactly $q$ along each of
them.  Each blow-up of the resolution has a smooth centre of codimension
$q$ not contained in any earlier exceptional divisor, so $\pi^*\Omega$
vanishes to order $q-1$ along every exceptional divisor; $f_v$ vanishes to
order one along every component of $B_+$ lying over $v$, and the
denominators do not vanish along exceptional divisors
(Subsection~\ref{subsec:model-A-resolution}).  Hence $R^{-l}\Omega$ has
order $-(q-l)$ along each component of $B_-$, order $-l$ along each
$\Sigma_v$, and order $q-1-l\ge-1$ along each exceptional divisor.  The
last term of $\mathcal K(0)$ is $\omega_Y(B_+)$, which allows a pole of
order one along $B_+$ and none along $B_-$.  Thus $R^{-l}\Omega$ is a
global section of the last term of $\mathcal K(E^{(l)})$, a cocycle for
every $z$, and its class over $\mathbb C[z]$ defines the rational section
$[R^{-l}\Omega]$.

(i) \emph{Finite $z$.}  Descend from $\mathcal K(E^{(l)})$ to
$\mathcal K(0)$ one order at a time and apply
Lemma~\ref{lem:spec-sec-poles}(b).  Along $\Sigma_v$ ($\sigma=1$) the
steps have $m=a$ for $a=l-1,\ldots,1$ and constants $z-a$; along each of
the $b$ components of $B_-$ ($\sigma=-1$) they have $m=a-1$ for
$a=q-l,\ldots,1$ and constants $1-a-z$.  Since
\[
 \prod_{a=1}^{l-1}(z-a)=(l-1)!\,Q_l(z),\qquad
 \prod_{a=1}^{q-l}(1-a-z)=(-1)^{q-l}(q-l)!\,\widetilde Q_l(z),
\]
the class $Q_l^v\widetilde Q_l^b[R^{-l}\Omega]$ lies in the image of
$H^d(\mathcal K(0))$ over $\mathbb C[z]$, that is, in
$H^0(\mathbb A^1_z,\mathcal U)$.  At nonintegral $z$ all constants are
nonzero and the comparison is an isomorphism, so this regular section is
the rational section $Q_l^v\widetilde Q_l^b[R^{-l}\Omega]$, and $f_l$ is
regular at every finite $z$.

\emph{Infinity, and (ii).}  A class of form degree $p$ at the exponent $z$
corresponds in the chart at infinity to $\epsilon^{p-B_0}$ times its class
for $\epsilon d+\eta$ (Definition~\ref{def:model-family}); for the top
form $R^{-l}\Omega$ the factor is $\epsilon^{d-B_0}=\epsilon^{B_0}$.  By
Lemma~\ref{lem:spec-sec-poles}(c) the inclusion $\mathcal K(0)\subseteq
\mathcal K(E^{(l)})$ is an isomorphism over the local ring of
$\epsilon=0$, so $R^{-l}\Omega$ defines there a regular section
$\tau(\epsilon)$ in the frame at infinity, whose value $\tau(0)$ is the
class of $R^{-l}\Omega$ in the Koszul fibre; by
Proposition~\ref{prop:model-lattice}(4), which allows poles along $B$,
$\tau(0)=(c_p^{-l})_p$.  Let
$P_l(z)=\binom{n}{l-1}^{-b}Q_l(z)^v\widetilde Q_l(z)^b$.  Its degree is
$(l-1)v+(q-l)b=B_0-s_l$, and its leading coefficient is
\[
 \binom{n}{l-1}^{-b}\frac1{((l-1)!)^v((q-l)!)^b}
 =\frac{((l-1)!)^{b-v}}{(n!)^b}=a_l .
\]
In the frame of $\mathcal U(-s_l)$ at infinity, $f_l=P_l[R^{-l}\Omega]$ is
\[
 \epsilon^{-s_l}\epsilon^{B_0}P_l(1/\epsilon)\,\tau(\epsilon)
 =\bigl(\epsilon^{\deg P_l}P_l(1/\epsilon)\bigr)\tau(\epsilon),
\]
which is regular at $\epsilon=0$ with value $a_l\tau(0)=a_lc^{-l}$.  With
the finite part this proves (i) and (ii).

(iii) for $M\ge l$.  The divisor $E^{(l)}$ satisfies the hypothesis of
Lemma~\ref{lem:spec-sec-readings} because $l-1\le M-1$.  By part (a) of
that lemma $[R^{-l}\Omega]$ is regular at $M$ with value
$[R^{-l}\Omega]_M$, so $f_l(M)=P_l(M)[R^{-l}\Omega]_M$, and by part (c),
with $R^M\cdot R^{-l}\Omega=R^{M-l}\Omega$ holomorphic on $X^\circ$, and
Proposition~\ref{prop:model-integral},
\[
 \ell_M(f_l(M))=P_l(M)\int_\Gamma R^{M-l}\Omega
 =P_l(M)\frac{A_{M-l}}{\Pi(M-l)^b}
 =\frac{A_{M-l}}{Q_l(M)^{\nu-1}},
\]
the last step by \eqref{eq:spec-sec-QQ}, since $P_l=\Pi(z-l)^bQ_l^{1-\nu}$.
For $M=l$ this is $A_0/Q_l(l)^{\nu-1}=1$.  Nothing here used special
properties of $G$ beyond those of Section~\ref{sec:model}, so the same
holds for $\widehat G$:
\begin{equation}\label{eq:spec-sec-hatread}
 \widehat\ell_M(\widehat f_l(M))=\frac{A_{M-l}(\widehat G)}{Q_l(M)^{\nu-1}}
 =\frac{A_{M-l}(G)}{Q_l(M)^{\nu-1}}\qquad(M\ge l),
\end{equation}
using $\nu(\widehat G)=\nu$ and $A_m(\widehat G)=A_m(G)$
(Lemma~\ref{lem:model-wiring}).

(iii) for $1\le M<l$.  Let $l\ge2$ and work with $\widehat G$, $\widetilde
X$ and Lemma~\ref{lem:spec-sec-resolution}, for weights of $\widehat G$ in the
open set fixed above.

\emph{The cocycle.}  Let $j^{(l)}$ be the multi-index with all entries
$l-1$ and
\[
 \mu=((l-1)!)^{-b}\rho^{-l}\,\widehat\Omega
 \qquad\text{in the term }\mathcal C^{k,j^{(l)}},\ k=|j^{(l)}|=b(l-1),
 \ \text{so }r=0,
\]
where $\widehat\Omega$ is pulled back to $\widetilde X$.  The factor
$\rho^{-l}$ is a rational section of $\bigotimes_e\mathcal M_e^{l}=
\bigotimes_e\mathcal M_e^{1+j_e}$.  As above, $\widehat\Omega$ has a pole
of order $q$ along each $D_i$ and vanishes to order $q-1$ along the
exceptional components of $B_{\rm v}$, and $\rho^{-l}$ has a pole of order
$l$ along each component of $B_{\rm v}$ and a zero of order $l$ along each
$D_i$.  So $\mu$ has, beyond the logarithmic poles allowed in $\mathcal
H$, exactly $l-1$ extra orders along each $\Sigma_v$ and $q-l$ along each
$D_i$, and none elsewhere (none along $\{F_e=0\}$).  Thus $\mu$ is a
global section of $\mathcal C^{\ge l-1}(E)$, $E=(l-1)\Sigma+(q-l)B_{\rm
d}$, in degree $\tilde d$.  This is the top degree, so $\mu$ is a cocycle
for every $z$.

\emph{The lift.}  Descend from $\mathcal C^{\ge l-1}(E)$ to $\mathcal
C^{\ge l-1}$ one order at a time and apply
Lemma~\ref{lem:spec-sec-resolution}(d): along $\Sigma_v$ ($\sigma=1$) the
constants are $z-a$, $a=l-1,\ldots,1$; along each of the $2b$ divisors
$D_i$ ($\sigma=-1$) they are $1-a-z$, $a=q-l,\ldots,1$.  Their product is
$((l-1)!)^v((q-l)!)^{2b}Q_l^v\widetilde Q_l^{2b}$, the signs cancelling
because there are $2b$ denominators.  Hence there is a class $\mathbf x$ in
$H^{\tilde d}(\mathcal C^{\ge l-1})$ over $\mathbb C[z]$ whose image in
$H^{\tilde d}(\mathcal C^{\ge l-1}(E))$ is $P(z)[\mu]$, where
\[
 P(z)=\binom{n}{l-1}^{-2b}Q_l(z)^v\,\widetilde Q_l(z)^{2b}.
\]
Let $w$ be its image in $H^{\tilde d}(\mathcal C)\simeq H^{\tilde
d}(\widetilde{\mathcal K})$ over $\mathbb C[z]$
(Lemma~\ref{lem:spec-sec-resolution}(b)), and $\hat w=\varpi^*w\in
H^0(\mathbb A^1_z,\widehat{\mathcal U})$, a section regular at every finite
$z$.  Let $\mathbf s$ be a \v{C}ech cocycle of $\mathcal C^{\ge l-1}$ over
$\mathbb C[z]$ representing $\mathbf x$.

\emph{Readings of $\hat w$.}  Let $M\ge1$.  The class $w(M)$ has a
representative $y$ in $\widetilde{\mathcal K}_M$ with $\kappa^{-1}(y)$
cohomologous to $\mathbf s(M)$ in $\mathcal C_M$.  By
Lemma~\ref{lem:spec-sec-readings}(b) for $\widehat G$ (with $E=0$),
\[
 \widehat\ell_M(\hat w(M))=(-1)^{\widehat B_0}\bigl\langle\widehat e_0,
 [\widehat R^M\varpi^*y]\bigr\rangle_{\widehat Y}
 =(-1)^{\widehat B_0}\bigl\langle\tilde e_0,[\widehat R^My]
 \bigr\rangle_{\widetilde X}
 =(-1)^{\widehat B_0}\bigl\langle\tilde e_0,[I_M(\mathbf s(M))]
 \bigr\rangle_{\widetilde X},
\]
where the second equality is the projection formula for the map
$\varpi$ of degree one with $\varpi^{-1}(B_{\rm d})=\widehat B_-$, and the
third holds because $\widehat R^My=I_M(\kappa^{-1}y)$ and $I_M$ is a map
of complexes (Lemma~\ref{lem:spec-sec-resolution}(c)).

If $M\ge l$, write $\mathbf s=P(z)\mu+\mathbf D\beta$ in
$\mathcal C^{\ge l-1}(E)$ over $\mathbb C[z]$, with $\mathbf D$ the total
\v{C}ech differential.  Since $E$ has coefficient $l-1\le M-1$ on $\Sigma$,
Lemma~\ref{lem:spec-sec-resolution}(c) applies to $\mathcal C_M(E)$, and
$[I_M(\mathbf s(M))]=P(M)[I_M(\mu)]$.  As $r=0$ and $j_e=l-1$ for all
$e$,
\[
 I_M(\mu)=\bigl((M-1)^{\underline{l-1}}\bigr)^b((l-1)!)^{-b}
 \rho^{M-l}\prod_eF_e^{M-l}\,\widehat\Omega
 =Q_l(M)^b\,\widehat R^{M-l}\widehat\Omega .
\]
By Lemma~\ref{lem:spec-sec-readings}(c) for $\widehat G$ and
Proposition~\ref{prop:model-integral} for the $2b$ edges of $\widehat G$,
\[
 \widehat\ell_M(\hat w(M))=P(M)\,Q_l(M)^b\,\frac{A_{M-l}(\widehat G)}
 {\Pi(M-l)^{2b}}
 =\frac{A_{M-l}(G)}{Q_l(M)^{\nu-1}},
\]
by \eqref{eq:spec-sec-QQ} and $b-v=\nu-1$.  This agrees with
\eqref{eq:spec-sec-hatread} for all $M\ge l$.  By the separation lemma
(Lemma~\ref{lem:per-separation}) applied to $\hat w-\widehat f_l$, the two
rational sections coincide: $\hat w=\widehat f_l$.

If $1\le M<l$, every term of $\mathcal C^{\ge l-1}$ has $j_e\ge l-1\ge M$
for every edge $e$, and $G$ has at least one edge, so $I_M$ vanishes
identically on $\mathcal C^{\ge l-1}_M$ and $I_M(\mathbf s(M))=0$.  Since
$\hat w=\widehat f_l$ and both are regular at $M$,
\[
 \widehat\ell_M(\widehat f_l(M))=\widehat\ell_M(\hat w(M))=0
 \qquad(1\le M<l).
\]

\emph{Back to $G$.}  Apply Proposition~\ref{prop:per-family-comparison} to
the $b$ successive contractions of the vertices $u_e$; each has distinct
neighbours because $G$ is loopless, and all intermediate graphs are
connected.  The composed isomorphism $\Psi\colon\widehat{\mathcal U}\to
\varphi^*\mathcal U$ satisfies $\Psi\widehat E_j=E_j$ for all
$j\in\mathbb Z$ and $\ell_M\circ\Psi=\widehat\ell_M$.  Since $\widehat f_l
=\widehat E_{-l}/Q_l^{\nu-1}$ and $f_l=E_{-l}/Q_l^{\nu-1}$ with the same
$\nu$, $\Psi\widehat f_l=\varphi^*f_l$, and hence $\ell_M(f_l(M))=0$ at
the weights $\varphi(\vartheta)$ for $\vartheta$ in the open set of
weights of $\widehat G$ fixed above.  By
Chevalley's theorem~\cite[Tag~054K]{Stacks} the image of this open set under the dominant map
$\varphi$ contains a nonempty Zariski open set of weights of $G$.

Finally, $\ell_M$ is horizontal (Proposition~\ref{prop:model-reading}(1))
and $f_l$ is regular at $z=M$ for all weights in an open set, so
$\ell_M((\nabla_\partial f_l)(M))=\partial\,\ell_M(f_l(M))$ for every
logarithmic weight derivative $\partial$.  Iterating gives
$\ell_M(\nabla_If_l(M))=\partial_I\,\ell_M(f_l(M))=0$ for $M<l$.
\end{proof}

\begin{remark}\label{rem:spec-sec-prefactors}
The factor $P(z)=\binom{n}{l-1}^{-2b}Q_l^v\widetilde Q_l^{2b}$ that lifts
$[\mu]$ in the subdivided model is not the prefactor
$P_l=\binom{n}{l-1}^{-b}Q_l^v\widetilde Q_l^{b}$ of $f_l$ on $G$; their
ratio is $(\widetilde Q_l/\binom{n}{l-1})^b$, for instance $(z/2)^b$ when
$q=3$ and $l=2$.  The prefactor of $\widehat f_l$ on $\widehat G$, which
has $2b$ edges and $v+b$ vertices, is
$\binom{n}{l-1}^{-2b}Q_l^{v+b}\widetilde Q_l^{2b}=Q_l^b\,P$.  The
$b$ numerators $F_e$ are not resolved by pole orders but carried by the
multi-index $j=j^{(l)}$; the missing factor $Q_l^b$ appears in the
evaluation, as the falling factorials $((M-1)^{\underline{l-1}}/(l-1)!)^b$.
Accordingly, the identity $\hat w=\widehat f_l$ shows that at nonintegral
$z$ the class of $\mu$ corresponds to $Q_l(z)^b[\widehat R^{-l}\widehat
\Omega]$ under Lemma~\ref{lem:spec-sec-resolution}(b).
\end{remark}

Put $\mathcal W_i=H^0(\mathbb P^1,\mathcal U(i-s))$ for $-1\le i\le 2s$.
By the splitting of $\mathcal U$ into line bundles compatible with
$F^\bullet$ (Appendix~\ref{app:foundations}), evaluation at infinity maps
$\mathcal W_i$ onto $f_{q,\infty}\mathcal V_i$ with kernel
$\mathcal W_{i-1}$, the inclusion being multiplication by a section
vanishing only at infinity, and $\mathcal W_{-1}=0$.  Each covariant
derivative $\nabla_\partial$ along a logarithmic weight derivative raises
the pole order at infinity by at most one and multiplies the leading value
by the corresponding belief cell: in the frame of
Proposition~\ref{prop:model-infinity}(3),
$\nabla_\partial(\epsilon^kg)=\epsilon^{k-1}(\operatorname{diag}(\beta_\partial)
g+O(\epsilon))$.

\begin{lemma}\label{lem:spec-W-generation}
For $0\le i\le 2s$, $\mathcal W_i$ is spanned by the sections
$z^d\nabla_If_{q-u}$ with $0\le u\le n$ and $0\le d\le i-u(\nu-1)-|I|$.
\end{lemma}

\begin{proof}
By Lemma~\ref{lem:spec-sections}(i), $f_{q-u}\in H^0(\mathcal
U(-(q-u-1)(\nu-1)))=\mathcal W_{u(\nu-1)}$, since
$s-(q-u-1)(\nu-1)=u(\nu-1)$.  By the preceding paragraph,
$z^d\nabla_If_{q-u}\in\mathcal W_{u(\nu-1)+|I|+d}$, and for
$d=i-u(\nu-1)-|I|$ its value at infinity in $\mathcal W_i$ is
$\beta_If_{q-u,\infty}=(a_{q-u}/a_q)\,c^u\beta_If_{q,\infty}$ by
Lemma~\ref{lem:spec-sections}(ii), with $a_{q-u}/a_q\ne0$; for smaller $d$
the section lies in $\mathcal W_{i-1}$.  By
Lemma~\ref{lem:spec-generation} below, the values $c^u\beta_I$ with
$u(\nu-1)+|I|\le i$ span $\mathcal V_i$, so the sections with
$d=i-u(\nu-1)-|I|$ map onto $f_{q,\infty}\mathcal V_i$.  Subtracting a
combination of them reduces any element of $\mathcal W_i$ to
$\mathcal W_{i-1}$; induct on $i$, starting from $\mathcal W_{-1}=0$.
\end{proof}

\begin{lemma}\label{lem:spec-generation}
For $0\le D\le2s$,
\[
 \mathcal V_D=\operatorname{span}\{c^a\beta_I:0\le a\le n,\
 a(\nu-1)+|I|\le D\},
\]
where $\beta_I$ runs over monomials in the belief cells.  Moreover
$c^a\mathcal T_j\subseteq\mathcal T_{a(\nu-1)+j}$ for $j\ge1$ and
$c^a\in\mathcal T_{a(\nu-1)+1}$ for $a\ge0$.  Hence
$\mathcal V_D=\sum_{a=0}^nc^a\mathcal T_{D-a(\nu-1)}$, and
$\mathcal V_D=\mathcal T_D$ unless $D=a(\nu-1)$ with $1\le a\le n$, in which
case $\mathcal V_D=\mathcal T_D+\mathbb Cc^a$.
\end{lemma}

\paragraph{The mechanism.}
The lemma says that the filtration of the Koszul fibre, transported to
functions on the roots, is the filtration by total degree in the beliefs,
with the additional generator $c$ of weight $\nu-1$.  Powers up to $c^n$
suffice for the spanning set.  The inclusion $\supseteq$ is easy
(Lemma~\ref{lem:spec-sections}).  For $\subseteq$ we compute generators of
every graded piece and evaluate them at the roots.  Three features make
this possible.  First, after every edge is subdivided, its weight enters
only through a moving numerator $P_e=y_i^{\mathsf T}W_ey_j$, while all
fixed boundary divisors are products over the vertices.  A Koszul
resolution in the powers of the $P_e$
(Lemma~\ref{lem:spec-resolution}) then writes each graded piece as a
quotient of a sum of tensor products of local groups, one for each
vertex.  Second, at a vertex of degree $d_v$ the local group lies only on
the diagonals $r=n+(d_v-1)t$, $0\le t\le n$, and on such a diagonal it is
one class $\kappa_t$ times polynomials in the edge-side variables
(Lemmas~\ref{lem:spec-vertex-diagonal} and~\ref{lem:spec-vertex-doubled}).
The class $\kappa_t$ is the reduction of the form
$R_v^{-(q-t)}\Omega_v$, which has $n-t$ superfluous poles along the
numerator and $t$ along each denominator; it is nonzero because
$R_v^{q-t}$ times this form is the volume form
(Lemma~\ref{lem:spec-vertex-generator}).  Third, at $z=\infty$ the
removal of one superfluous pole costs one step of the filtration, so the
product of the local forms is the leading term of a global class
(Lemma~\ref{lem:spec-lift}).  Its value at a root is
$\prod_vf_v^{t_v}\prod_eL_e^{-b_e}$ times cavity factors.  We sort this
monomial into the layers $\{v:t_v\ge\ell\}$.  A full layer is
$c=\prod_vf_v/\prod_eL_e$ and costs $\nu-1$ steps; a proper layer is
eliminated vertex by vertex into as many beliefs as it costs steps
(Lemmas~\ref{lem:spec-elimination} and~\ref{lem:spec-peeling}).  With the
self-duality of the filtration
(Proposition~\ref{prop:spec-graded}(ii)) this makes
$\operatorname{gr}\mathcal V$ a graded Artinian Gorenstein ring generated
by the beliefs in degree one and by $c$ in degree $\nu-1$.

\paragraph{The doubled presentation.}
We work on the $2$-core $C$, which is connected and loopless, with all
degrees $d_v\ge2$ and $\nu\ge2$; put $b_C=|E(C)|$.  For every leg
$i=(v,e)$ we use a vertex-side variable $s_i\in\mathbb P^n$ and an
edge-side variable $y_i\in\mathbb P^n$, and put $\sigma_i=s_i^{\mathsf
T}y_i$ and $\Sigma_i=\{\sigma_i=0\}$.  For $e=vw$ with legs $i=(v,e)$,
$j=(w,e)$ put $P_e=y_i^{\mathsf T}W_ey_j$.  Let $Y_v$ be the resolution of
$\prod_{i\in I_v}\mathbb P^n_{s_i}$ of
Appendix~\ref{subsec:model-A-resolution}, $B_v\subset Y_v$ the reduced
total transform of $\{f_v=0\}$ and $B_v'\subseteq B_v$ the strict
transform, a smooth divisor.  Put
\[
 X_v=Y_v\times\prod_{i\in I_v}\mathbb P^n_{y_i},\qquad X=\prod_vX_v,\qquad
 R_v=\frac{f_v}{\prod_{i\in I_v}\sigma_i},\qquad
 R=\prod_vR_v\prod_eP_e ,
\]
let $\Sigma=\sum_i\Sigma_i$, $B^+=\sum_vB_v$, and
$B=B^++\Sigma+\sum_e\{P_e=0\}$.  Then $d_X=\dim X=4nb_C$; we write
$B_0^X=2nb_C$.  For a leg $i$ let $\omega_i$ be the form
\eqref{eq:model-Omega} of one edge with identity matrix in the pair
$(s_i,y_i)$, with pole of order $q$ along $\Sigma_i$, and put
$\Omega_v=\bigwedge_{i\in I_v}\omega_i$ and
$\Omega_X=\bigwedge_v\Omega_v$.  By
Proposition~\ref{prop:model-integral} for $m=0$,
$\int_{\Gamma_i}\omega_i=1$ on the cycle $\Gamma_i=\{[y_i]=[\bar s_i]\}$,
which avoids $\Sigma_i$.

\begin{lemma}\label{lem:spec-doubled}
For generic weights:
\begin{enumerate}
\item[(i)] $B$ is a simple normal crossing divisor, $R$ has order $\pm1$
along each of its components, and $X\setminus B$ is affine.  The critical
points of $\log R$ on $X\setminus B$ are simple and correspond bijectively
to the admissible roots $p$ of $C$, with the same $s$-components.  At
them $R=c_p$ and
\begin{equation}\label{eq:spec-doubled-root}
 \frac{y_i}{\sigma_i}=\frac{g_i}{f_v},\qquad
 \frac{s_i}{\sigma_i}=\frac{W_ey_j}{P_e},\qquad
 L_e=\frac{\sigma_i\sigma_j}{P_e}\qquad(e=vw,\ i=(v,e),\ j=(w,e)).
\end{equation}
\item[(ii)] The Koszul complex $(\Omega^\bullet_X(\log B)(-\Sigma),\eta\wedge)$,
$\eta=d\log R$, has hypercohomology only in degree $d_X$, and
$[\omega]\mapsto(\omega(p)/\Omega_X(p))_p$ identifies it with
$\mathbb C^{\mathcal P}$.  Let $F_X^\bullet$ be the filtration by form
degree.  Then, as subspaces of $\mathbb C^{\mathcal P}$,
\[
 \mathcal V_D=c^q\,F_X^{B_0^X+s-D}\qquad(0\le D\le2s).
\]
\end{enumerate}
\end{lemma}

\begin{proof}
(i) The divisors $B^+$ and $\Sigma_i$ are a simple normal crossing
divisor: $\Sigma_i$ is a relative hyperplane over $Y$ in its own factor
$\mathbb P^n_{y_i}$, hence smooth over $Y$ and transverse to every
pullback from $Y$ and to the other $\Sigma_k$.  The sections $P_e$ are
general members of the base-point-free linear systems of
$\mathcal O_{y_i}(1)\boxtimes\mathcal O_{y_j}(1)$, so by Bertini's
theorem~\cite[Cor.~III.10.9 and Remark~III.10.9.2]{Hartshorne},
applied successively on each smooth stratum, they meet every stratum
transversally.  The orders of $R$ are $+1$ along the
components of $B^+$ (Appendix~\ref{subsec:model-A-resolution}) and along
$\{P_e=0\}$, and $-1$ along $\Sigma_i$.  The complement of $B^+$ in $Y$ is
isomorphic to the complement of the ample divisor $\{\prod_vf_v=0\}$ in
$\prod_i\mathbb P^n_{s_i}$, hence affine; over it,
$X\setminus(B^++\Sigma)$ is a bundle of affine spaces
$\mathbb P^n\setminus\Sigma_i$, hence affine, and removing the divisors
$\{P_e=0\}$ keeps it affine.  On $X\setminus B$,
\[
 \partial_{y_i}\log R=-\frac{s_i}{\sigma_i}+\frac{W_ey_j}{P_e},\qquad
 \partial_{s_i}\log R=\frac{g_i}{f_v}-\frac{y_i}{\sigma_i};
\]
both annihilate the respective variable by Euler's identity, so a
critical point is exactly a solution of the first two equations of
\eqref{eq:spec-doubled-root}.  Eliminating $y$ gives $s_i\parallel
W_eg_j$, the BP equations.  Conversely, at a root put $y_i=g_i$; then
$\sigma_i=f_v$ and, writing $s_i=\kappa W_eg_j$, one gets
$f_v=\kappa\,g_i^{\mathsf T}W_eg_j$ and both equations hold.  The third
identity follows from the second by applying $s_j^{\mathsf T}W_e^{-1}$, and
then $R=\prod_vf_v/\prod_eL_e=c_p$.  The values $\sigma_i=f_v$ and
$P_e=g_i^{\mathsf T}W_eg_j=f_v/\kappa$ are nonzero, so these points lie
in $X\setminus B$.  Simplicity follows from (ii) below, which identifies
$X\setminus B$ with the open set of the subdivided graph, whose roots are
simple (Proposition~\ref{prop:model-critical}).

(ii) Let $C^{\rm s}$ be the graph obtained from $C$ by subdividing every
edge once.  As at the beginning of Appendix~\ref{app:resonance}, a linear
change of each $y_i$ turns $P_e$ into the copy polynomial of the new
vertex with generic weights and $\sigma_i$ into the pairing of the new
edge with a generic matrix; it carries $R$ to $R$ and generic data to
generic data.  Thus $X\setminus B$ is the open set $U$ of $C^{\rm s}$,
and $X$ is the model of $C^{\rm s}$ in which the new two-valent vertices
are not resolved.  Their resolution $\pi\colon Y^{\rm s}\to X$ is an
isomorphism over $U$, and $\pi^*\Sigma$ is the reduced denominator divisor
$B_-$ of $C^{\rm s}$.  The proofs of
Proposition~\ref{prop:model-lattice}(1) and~(4) in
Appendix~\ref{subsec:model-A-family} use only that the boundary is simple
normal crossing with orders $\pm1$, that its complement is affine and
that the roots are simple; they apply verbatim to $(X,B)$ and give a
bundle $\mathcal U_X$ on $\mathbb P^1_z$ with the asserted Koszul fibre,
split as in Proposition~\ref{prop:model-lattice}(1) with $F_X$ as its
Harder--Narasimhan filtration.  To compute its degree directly, put
$\mathcal A^p=\Omega_X^p(\log B)(-\Sigma)$.  Wedge product followed by
multiplication by $R$ identifies $\mathcal A^{d_X-p}$ with the Serre
dual sheaf $(\mathcal A^p)^\vee\otimes\omega_X$: indeed
$\operatorname{div}R=B-2\Sigma$, so multiplication by $R$ carries
$\omega_X(B-2\Sigma)$ isomorphically to $\omega_X$.  Hence
$h^{d_X-p}(X,\mathcal A^p)=h^p(X,\mathcal A^{d_X-p})$.
The corresponding summands of $\mathcal U_X$ have opposite degrees
$p-B_0^X$ and $B_0^X-p$, so $\deg\mathcal U_X=0$.
Pullback of logarithmic forms is a map of
complexes and gives a map $\mathcal U_X\to\mathcal U_{C^{\rm s}}$, which
is an isomorphism at nonintegral $z$, where both fibres are
$H^{d_X}(U,\mathbb L_z)$.  Its determinant is a section of a line bundle
of degree $0$ that is not identically zero, so the map is an isomorphism
of bundles.  On both sides $F^{B_0^X+j}$ is the Harder--Narasimhan step,
the subbundle generated by the global sections of the twist by
$\mathcal O(-j)$ (Proposition~\ref{prop:model-lattice}(1) and
Lemma~\ref{lem:per-lattice}), so the filtrations correspond.  At infinity the map sends the
class of a form $\omega$ to the class of $\pi^*\omega$, and $\pi^*\Omega_X$
is a constant multiple of the form $\Omega$ of $C^{\rm s}$, the linear
changes of variables multiplying each pair form by a constant.  Hence the
two identifications with $\mathbb C^{\mathcal P}$ differ by a nonzero
scalar.  Finally Proposition~\ref{prop:per-family-comparison}, applied to
the $b_C$ contractions of the new vertices (each has two distinct
neighbours since $C$ is loopless), gives an isomorphism $\Psi$ from
$\mathcal U_{C^{\rm s}}$ to $\mathcal U_C$ with $\Psi E_j=E_j$ for all $j$
and $\Psi F^{B_0(C^{\rm s})+j}=F^{B_0(C)+j}$.  Since $E_j(\infty)$ is,
on both sides, the vector $(c_p^j)_p$ times a constant independent of
$j$, and these vectors span, $\Psi_\infty$ is a scalar on
$\mathbb C^{\mathcal P}$.  The number $s$ is the same for $C$, $C^{\rm s}$
and $X$, so $H_D$ corresponds to $F_X^{B_0^X+s-D}$.  By
Lemma~\ref{lem:spec-sections}(ii), $f_{q,\infty}$ is a nonzero constant
multiple of $c^{-q}$, which gives the last formula.
\end{proof}

\paragraph{One vertex.}
Fix a vertex $v$ with $d=d_v\ge2$ legs, write $Y=Y_v$, $N=nd=\dim Y$, and
let $\mathcal O_i(1)$ be the pullback of $\mathcal O(1)$ from
$\mathbb P^n_{s_i}$ and
$\mathcal Q_i=\ker(\mathcal O^{q}\xrightarrow{s_i^{\mathsf T}}\mathcal
O_i(1))$, the pullback of $\Omega^1_{\mathbb P^n}(1)$.  Thus
$\det\mathcal Q_i=\mathcal O_i(-1)$, and $\operatorname{div}f_v=B_v$ by
Appendix~\ref{subsec:model-A-resolution}, so
$\mathcal O_Y(B_v)=\bigotimes_i\mathcal O_i(1)$.

\begin{lemma}\label{lem:spec-vertex-vanishing}
For $a_i\ge0$ and $0\le l_i\le n$,
\begin{align*}
 H^u\Bigl(Y,\Omega^p_Y(\log B_v)\otimes\bigotimes_i\mathcal O_i(a_i)\Bigr)
 &=0\qquad(u>N-p),\\
 H^u\Bigl(Y,\Omega^p_Y(\log B_v)\otimes\bigotimes_i\wedge^{l_i}\mathcal
 Q_i\Bigr)&=0\qquad\Bigl(u>N-p+\sum_il_i\Bigr).
\end{align*}
\end{lemma}

\begin{proof}
Consider the pairs $(Y',B')$ obtained from $(Y,B_v)$ by intersecting with
general members of the linear systems $|\mathcal O_i(1)|$, any number on
each leg; we twist only by legs that are not yet points.  General members
are transverse to all strata of $B_v$
(Bertini~\cite[Cor.~III.10.9]{Hartshorne}), so $B'$ is simple normal crossing,
and $Y'\setminus B'$ is the complement of the zero set of $f_v$ in a
product of linear subspaces, a complement of an ample divisor, hence
affine of dimension $\dim Y'$.  For $a=0$ Deligne's degeneration
\cite[Cor.~3.2.13(ii)]{Deligne} gives
$H^u(Y',\Omega^p(\log B'))=\operatorname{Gr}^p_FH^{p+u}(Y'\setminus
B')$, which vanishes for $p+u>\dim Y'$ by the CW dimension
bound~\cite[Thm.~7.2]{Milnor}.  For the twisted
statement induct on $(\sum_ia_i,\dim Y')$ lexicographically.  If
$a_{i_0}\ge1$, take a general $H\in|\mathcal O_{i_0}(1)|$ and the sequence
$0\to\mathcal F(-H)\to\mathcal F\to\mathcal F|_H\to0$ for
$\mathcal F=\Omega^p(\log B')(a)$.  The first term has smaller total twist.
By the conormal sequence $0\to\Omega^{p-1}_H(\log B'_H)(-H)\to
\Omega^p_{Y'}(\log B')|_H\to\Omega^p_H(\log B'_H)\to0$, the last term is an
extension of $\Omega^{p-1}_H(\log B'_H)(a-e_{i_0})$ and
$\Omega^p_H(\log B'_H)(a)$ on the smaller $H$, whose cohomology vanishes
for $u>(\dim Y'-1)-(p-1)$ and $u>\dim Y'-1-p$ respectively.  Hence all
three vanish for $u>\dim Y'-p$.

For the second statement, the exact sequence $0\to\mathcal Q_i\to
\mathcal O^q\to\mathcal O_i(1)\to0$ gives the exact resolution
$0\to\wedge^{l}\mathcal Q_i\to\wedge^{l}\mathbb C^q\otimes\mathcal O\to
\wedge^{l-1}\mathbb C^q\otimes\mathcal O_i(1)\to\cdots\to\mathcal O_i(l)
\to0$.  Tensoring these over the legs resolves the coefficient sheaf by
sums of $\Omega^p(\log B_v)(c)$ with $0\le c_i\le l_i$ in position
$\sum_ic_i$.  By the first statement $H^{u-\sum c_i}$ of such a term
vanishes when $u-\sum_ic_i>N-p$, in particular when
$u>N-p+\sum_il_i$.
\end{proof}

\begin{lemma}[Local diagonal]\label{lem:spec-vertex-diagonal}
For $0\le h\le N$ and $0\le l_i\le n$ the group
\[
 H^{h+\sum_il_i}\Bigl(Y,\Omega^{N-h}_Y(\log B_v)\otimes\bigotimes_i
 \wedge^{l_i}\mathcal Q_i\Bigr)
\]
vanishes unless $l_i=n-h$ for every leg $i$, and then it has dimension at
most one.
\end{lemma}

\begin{proof}
Put $r_i=n-l_i$ and $R_0=\sum_ir_i$.  Since
$(\wedge^{l}\mathcal Q_i)^\vee\simeq\wedge^{n-l}\mathcal Q_i\otimes
\mathcal O_i(1)$, $\Omega^{N-h}(\log B_v)^\vee\otimes K_Y\simeq
\Omega^h(\log B_v)(-B_v)$ and $\mathcal O(B_v)=\bigotimes_i\mathcal
O_i(1)$, Serre duality identifies the dual of the group with
\begin{equation}\label{eq:spec-vertex-dual}
 H^{R_0-h}\Bigl(Y,\Omega^h_Y(\log B_v)\otimes\mathcal V\Bigr),\qquad
 \mathcal V=\bigotimes_i\wedge^{r_i}\mathcal Q_i .
\end{equation}
We show that this group vanishes unless $r_i=h$ for all $i$ and is then
at most one-dimensional, by bounding it with two resolutions.

\emph{Residues.}  The variety $Y$ is a smooth projective toric variety,
and its toric boundary consists of the exceptional divisors, which lie in
$B_v$, and the strict transforms $D'_{ia}$ of the coordinate divisors
$\{s_{ia}=0\}$.  Let $\widetilde B=B_v+\sum_{i,a}D'_{ia}$; it is simple
normal crossing, since $B'_v$ is transverse to every torus orbit
(Appendix~\ref{subsec:model-A-resolution}, item~3).  For a set $K$ of
added divisors $D'_{ia}$ let $\Xi_K$ be their intersection and
$\widetilde B_K$ the restriction to $\Xi_K$ of the other components of
$\widetilde B$.  The residue maps give an exact complex
\[
 0\to\Omega^h_Y(\log B_v)\to\Omega^h_Y(\log\widetilde B)\to
 \bigoplus_{|K|=1}\Omega^{h-1}_{\Xi_K}(\log\widetilde B_K)\to
 \bigoplus_{|K|=2}\Omega^{h-2}_{\Xi_K}(\log\widetilde B_K)\to\cdots;
\]
locally it is the tensor product, over the added coordinates $x$, of the
exact sequences $0\to\Omega(\text{regular in }x)\to\Omega(\log x)\to
\Omega_{\{x=0\}}\to0$.  Hence \eqref{eq:spec-vertex-dual} is bounded by
the sum over nonempty $\Xi_K$, with $p=|K|$, of
$H^{R_0-h-p}(\Xi_K,\Omega^{h-p}_{\Xi_K}(\log\widetilde B_K)\otimes\mathcal
V)$.

\emph{Strata.}  Fix $K$ with $\Xi=\Xi_K\ne\varnothing$ ($K=\varnothing$
gives $\Xi=Y$).  Let $K_i$ be the set of colours $a$ with
$D'_{ia}\in K$, $p_i=q-|K_i|$, and let $\tau$ be the number of colours not
in any $K_i$ (the common colours).  Then $\tau\ge1$: if every colour lay
in some $K_{i_a}$, then $\Xi$ would lie in the intersection of the strict
transforms of the divisors $\{s_{i_aa}=0\}$, one of each colour, which is
empty after the blow-up of that centre.  The
variety $\Xi$ is the strict transform of the coordinate stratum
$\prod_i\mathbb P^{p_i-1}=:P_K$, and $\pi\colon\Xi\to P_K$ is the composite
of the blow-ups of the restrictions of the centres.  No centre contains
$\Xi$, since $\tau\ge1$; a centre meeting $\Xi$ is cut out on $\Xi$ by the
chosen divisors not containing $\Xi$, which include the $\tau$ divisors
of the common colours, so its codimension in $\Xi$ is at least $\tau$.

On $Y$ the monomials of $f_v$ divided by the common exceptional factor
have no common zero (Appendix~\ref{subsec:model-A-resolution}, item~3);
on $\Xi$ those of non-common colours vanish, so the $\tau$ remaining ones
define a morphism $\varphi\colon\Xi\to\mathbb P^{\tau-1}$, a monomial map
of tori, and $B_v'\cap\Xi=\varphi^{-1}(H)$ for the hyperplane
$H=\{\sum_a\phi_v(a)x_a=0\}$, all of whose coefficients are nonzero.  Put
$c_\Xi=\varphi^*\mathcal O(-1)$.  Then
\begin{equation}\label{eq:spec-vertex-push}
 R\pi_*c_\Xi^u=\boxtimes_i\mathcal O_{\mathbb P^{p_i-1}}(-u)\qquad
 (0\le u\le\tau-1).
\end{equation}
Indeed, on $P_K$ the map is given by the monomials $m_a=\prod_is_{ia}$
of the common colours, sections of $\boxtimes_i\mathcal O(1)$.  Each
blow-up $\rho$ meeting $\Xi$ has a centre on which every $m_a$ vanishes to
order exactly one (the chosen divisor of colour $a$ is one factor of
$m_a$), so the line bundle after the blow-up is
$\rho^*(\text{previous})\otimes\mathcal O(E)$.  For a centre of
codimension $\ge\tau>u$ one has $R\rho_*\mathcal O(uE)=\mathcal O$: this
holds for $u=0$ since the base is normal and the higher direct images
vanish for this projective birational morphism between smooth varieties
over $\mathbb C$~\cite[arXiv v2, Thm.~1.1]{CR}.  The
successive quotients $\mathcal O_E(kE)$, $1\le k\le u$, restrict to
$\mathcal O(-k)$ on the fibres $\mathbb P^{\rm codim-1}$ of the projective
bundle $E$, which have no cohomology in this range~\cite[Tag~01XT]{Stacks},
so their direct images vanish.  The projection
formula and induction give \eqref{eq:spec-vertex-push}.

\emph{Logarithmic forms on a stratum.}  The logarithmic forms of the
torus give the equality
$\Omega^1_\Xi(\log\text{toric boundary})=M\otimes\mathcal O$, with $M$ the space of characters.  The characters $m_a/m_b$ of common
colours span a subspace $M_\varphi$ of dimension $\tau-1$; choose a
complement $M'$.  Then
\[
 \Omega^1_\Xi(\log\widetilde B_K)\simeq(M'\otimes\mathcal O)\oplus
 \varphi^*\Omega^1_{\mathbb P^{\tau-1}}(\log(\text{coordinate
 hyperplanes}+H)).
\]
The map from the right side is surjective: locally, where the term of
colour $b$ does not vanish, $\Omega^1_\Xi(\log\widetilde B_K)$ is
generated by $M\otimes\mathcal O$ and $d\log g$ with
$g=\varphi^*(\sum_a\phi_v(a)x_a/x_b)$, and both $M_\varphi$ and $d\log g$
are pulled back.  The two sides have the same rank, so it is an
isomorphism.  On $\mathbb P^{\tau-1}$ the forms $d\log(x_a/L)$,
$L=\sum_a\phi_v(a)x_a$, generate the logarithmic cotangent bundle with the
single relation $\sum_a\phi_v(a)x_a\,d\log(x_a/L)=0$, whose coefficients
have no common zero, so $0\to\mathcal O(-1)\to\mathcal O^\tau\to
\Omega^1_{\mathbb P^{\tau-1}}(\log)\to0$ is exact.  Pulling back and
taking exterior powers,
$\Omega^{h-p}_\Xi(\log\widetilde B_K)$ is the sum over $0\le e\le
\min(h-p,\tau-1)$ of $\wedge^{h-p-e}M'\otimes\wedge^eQ$, where $Q$ is the
pullback of the logarithmic cotangent bundle of $\mathbb P^{\tau-1}$,
and $\wedge^eQ$ has the exact left resolution with
$c_\Xi^u\otimes\wedge^{e-u}\mathbb C^\tau$ in degree $-u$, $0\le u\le e$.
If $h-p\le\tau-1$, the term with $u=e=h-p$ occurs once.

\emph{The coefficients.}  On $\Xi$ the coordinates of colours in $K_i$
vanish, so $\mathcal Q_i|_\Xi=\mathbb C^{K_i}\otimes\mathcal O\oplus
\pi^*\Omega^1_{\mathbb P^{p_i-1}}(1)$ and $\wedge^{r_i}\mathcal Q_i|_\Xi$ is
the sum over $b_i$ with $r_i-(q-p_i)\le b_i\le r_i$ of
$\wedge^{r_i-b_i}\mathbb C^{K_i}\otimes\pi^*\Omega^{b_i}(b_i)$.  By
\eqref{eq:spec-vertex-push}, the projection formula and the K\"unneth
formula \cite[Tag~0BEC]{Stacks},
\[
 H^m\bigl(\Xi,c_\Xi^u\otimes\textstyle\bigotimes_i\pi^*\Omega^{b_i}(b_i)\bigr)
 =\bigoplus_{\sum m_i=m}\bigotimes_iH^{m_i}\bigl(\mathbb P^{p_i-1},
 \Omega^{b_i}(b_i-u)\bigr).
\]
For $0\le u\le k$, $H^m(\mathbb P^k,\Omega^b(b-u))$ is $\mathbb C$ if
$m=b=u$ and $0$ otherwise.  Indeed the exterior powers of the Euler
sequence resolve $\Omega^b(b-u)$ by the sheaves
$\wedge^{b-c}\mathbb C^{k+1}\otimes\mathcal O(c-u)$, $0\le c\le b$, which
have no higher cohomology since $c-u\ge-k$; the complex of global sections
is the strand of degree $b-u$ of the Koszul complex of the coordinates,
exact if $b-u>0$, zero if $b-u<0$, and equal to $\mathbb C$ in position
$b$ if $b=u$.  Since $u\le\tau-1\le p_i-1$, a nonzero contribution needs
$b_i=u$ for every leg and lies in degree $m=du$.

\emph{Counting.}  A term of the stratum $\Xi_K$ and of the resolution
degree $-u$ contributes to \eqref{eq:spec-vertex-dual} only if
$R_0-h-p+u=du$, that is $R_0=h+p+(d-1)u$.  The bound $r_i\le b_i+q-p_i$
gives $R_0\le du+p$, hence $h\le u$; on the other hand $u\le e\le h-p$.
Therefore $p=0$, $u=e=h$, and $r_i\ge b_i=h$ together with $R_0=dh$ gives
$r_i=h$ for all $i$.  For $p=0$ we have $\Xi=Y$ and the only contributing
term is the one of multiplicity one, with all $b_i=h$ and one-dimensional
cohomology on each leg.  This bounds \eqref{eq:spec-vertex-dual} as
claimed; no degeneration of the spectral sequences is used.
\end{proof}

For $J=(J_i)_{i\in I_v}$ with $J_i\ge0$ and $0\le r\le2N$ put
\[
 \mathcal B_r(J)=\Omega^{2N-r}_{X_v}(\log(B_v+\Sigma_v))(-\Sigma_v)
 \otimes\bigotimes_{i\in I_v}\mathcal O_{y_i}(1+J_i),\qquad
 \Sigma_v=\sum_{i\in I_v}\Sigma_i .
\]
For $0\le t\le n$ write $r_t=n+(d-1)t$ and $\mathbf 1$ for the constant
multi-index $1$.  Multiplication by a polynomial $\mathfrak m$ in the $y_i$ of
multidegree $J'$ maps $\mathcal B_r(J)$ to $\mathcal B_r(J+J')$.

\begin{lemma}\label{lem:spec-vertex-doubled}
\begin{enumerate}
\item[(i)] $H^l(X_v,\mathcal B_r(J))=0$ for $l>r$.
\item[(ii)] $H^r(X_v,\mathcal B_r(J))=0$ unless $r=r_t$ for some
$0\le t\le n$ with $J_i\ge n-t$ for every leg; $t$ is then unique.
\item[(iii)] In that case $\dim H^{r_t}(X_v,\mathcal
B_{r_t}((n-t)\mathbf 1))\le1$, and multiplication by polynomials gives a
surjection
\[
 H^{r_t}\bigl(X_v,\mathcal B_{r_t}((n-t)\mathbf 1)\bigr)\otimes
 \bigotimes_{i}\mathbb C[y_i]_{J_i-n+t}\longrightarrow
 H^{r_t}\bigl(X_v,\mathcal B_{r_t}(J)\bigr).
\]
\end{enumerate}
\end{lemma}

\begin{proof}
Let $T_0=T_{X_v}(-\log(B_v+\Sigma_v))$.  The projection to $Y$ gives an
exact sequence
\[
 0\to\bigoplus_{i\in I_v}\mathcal O_{y_i}(1)\otimes\mathcal Q_i\to T_0\to
 T_Y(-\log B_v)\to0 .
\]
Surjectivity: a logarithmic field $\xi$ on $Y$ lifts to a field tangent
to $\Sigma_i$ by adding a vertical field $\zeta$ in $y_i$ with
$s_i^{\mathsf T}\zeta=-\xi(s_i)^{\mathsf T}y_i$.  The kernel is the
relative logarithmic tangent bundle of the hyperplane $\Sigma_i$ in
$\mathbb P^n_{y_i}$, and $(\lambda,w)\mapsto\lambda(y_i)\partial_w$ maps
$\mathcal O_{y_i}(1)\otimes\mathcal Q_i$ onto it: in the chart $y_k\ne0$
with $s_i=e_0$, the fields $y_k\partial_{y_m}$ ($m\neq0$) give the
coordinate fields $\partial_{u_m}$, $m\ne0,k$, and the Euler-type field
$-\sum_mu_m\partial_{u_m}$, which together generate the fields tangent
to $\{u_0=0\}$; in the chart $y_0\neq0$ they give all coordinate fields.
Equal ranks make it an isomorphism.

Since $\mathcal B_r(J)\simeq\wedge^rT_0\otimes K_{X_v}(B_v)\otimes
\bigotimes_i\mathcal O_{y_i}(1+J_i)$ and $K_{X_v}=K_Y\boxtimes
\bigotimes_i\mathcal O_{y_i}(-q)$, the induced filtration of
$\mathcal B_r(J)$ has the graded pieces
\[
 G_{h,l}=\Bigl(\Omega^{N-h}_Y(\log B_v)\otimes\bigotimes_i\wedge^{l_i}
 \mathcal Q_i\Bigr)\boxtimes\bigotimes_i\mathcal O_{y_i}(J_i+l_i-n),
 \qquad h+\sum_il_i=r .
\]
As $J_i+l_i-n\ge-n$, the factors on $\mathbb P^n_{y_i}$ have only
$H^0=\mathbb C[y_i]_{J_i+l_i-n}$, and by the K\"unneth formula and
Lemma~\ref{lem:spec-vertex-vanishing}, $H^l(G_{h,l})=0$ for $l>r$.  This
gives (i).  By Lemma~\ref{lem:spec-vertex-diagonal}, $H^r(G_{h,l})=0$
unless $l_i=n-h$ for all $i$; then $r=h+d(n-h)=r_t$ with $t=n-h$, unique
because $d\ge2$, and the $y$-factors are nonzero only if $J_i\ge n-t$.  So
at most one graded piece $G^*=G_{n-t,(t,\ldots,t)}$ has $H^r\neq0$, and
all pieces have $H^{r+1}=0$.  If $\mathcal F'\subset\mathcal F''$ are the
members of the filtration with $\mathcal F''/\mathcal F'=G^*$, then
$H^r(\mathcal F')=H^{r+1}(\mathcal F')=0$ and
$H^r(\mathcal B_r(J)/\mathcal F'')=0$, so
\[
 H^r(G^*)\twoheadrightarrow H^r(\mathcal B_r(J)/\mathcal F')
 \xleftarrow{\ \sim\ }H^r(\mathcal B_r(J)).
\]
This gives (ii).  For (iii), $H^r(G^*)=H^r(Y,\Omega^{N-n+t}(\log
B_v)\otimes\bigotimes_i\wedge^t\mathcal Q_i)\otimes\bigotimes_i
\mathbb C[y_i]_{J_i-n+t}$, whose first factor has dimension at most one by
Lemma~\ref{lem:spec-vertex-diagonal}.  For $J=(n-t)\mathbf 1$ this bounds
the dimension, and the surjection above is natural for multiplication by
polynomials, which preserves the filtration and acts on $G^*$ by
multiplication of the $y$-factors.
\end{proof}

\paragraph{The local generator.}
Fix $0\le t\le n$, put $M=q-t$, and consider
\[
 \omega_{v,t}=R_v^{-M}\,\Omega_v .
\]
In $y_i$ it has weight $M=1+(n-t)$, so it is a rational section of the top
term $\mathcal B_0((n-t)\mathbf 1)=K_{X_v}(B_v)\otimes\bigotimes_i
\mathcal O_{y_i}(1+n-t)$.  Its only poles beyond those allowed there are
$n-t$ extra orders along $B'_v$ (it has order $M$ there, where $\log$
allows one) and $t$ extra orders along each $\Sigma_i$ (the pole of
$\omega_i$ has order $q$ and $R_v^{-M}$ removes $M$).  Along an
exceptional divisor $E$ of $Y_v$ the pullback of
$\Omega_v$ vanishes to order $q-1$, because the centres
have codimension $q$ and are not contained in earlier exceptional
divisors, while $f_v$ vanishes to order one; so $\omega_{v,t}$ has at most
a logarithmic pole there since $M-(q-1)\le1$.  In total there are
$(n-t)+dt=r_t$ extra orders.

Let $\mathcal B^{\rm ex}_\bullet$ be the complex $\mathcal B_\bullet(
(n-t)\mathbf 1)$ with these extra poles allowed, with the differential
$\nabla=R_v^{-M}\circ d\circ R_v^M$, which raises the form degree, and
with the \v{C}ech total differential $\check\delta+(-1)^l\nabla$ in
\v{C}ech degree $l$ for a fixed finite affine cover.  We remove the extra
poles one order at a time, in a fixed order of the divisors $B'_v$ and
$\Sigma_i$ and from the top order down.  Let $Z$ be the divisor and $k$ the
order removed at a given step, and $\mathcal Q$ the quotient of the current complex by the
next one.  Its terms are $\mathcal O_Z$-modules and its differential
is $\mathbb C$-linear.  In local coordinates
in which the components of $B_v+\Sigma_v$ are coordinate hyperplanes and
$Z=\{x=0\}$, the field $x\partial_x$ modulo $x\,T_0$ does not depend on
the coordinates, so the contraction $\iota_{x\partial_x}$ is a well
defined endomorphism of $\mathcal Q$.  On $\mathcal Q$,
\begin{equation}\label{eq:spec-vertex-anti}
 \nabla\iota_{x\partial_x}+\iota_{x\partial_x}\nabla
 =\mathcal L_{x\partial_x}+M\,x\partial_x\log R_v
 =\begin{cases}M-k&Z=B'_v,\ 1\le k\le n-t,\\
 1-k-M&Z=\Sigma_i,\ 1\le k\le t,\end{cases}
\end{equation}
because $\mathcal L_{x\partial_x}$ acts by $-k$ on forms with pole order
$k$ beyond the logarithmic lattice along $B'_v$ modulo extra order
$k-1$, by $-(k-1)$ on the corresponding quotient along $\Sigma_i$ (where the
lattice has a zero of order one), and $\operatorname{ord}_ZR_v=\pm1$.
Both constants are nonzero, as $M-k\ge(q-t)-(n-t)=1$ and
$1-k-M\le-M<0$.  Hence
$h=\iota_{x\partial_x}/(\text{constant})$ satisfies $Dh+hD=1$ on
$\mathcal Q$ (with the sign $(-1)^l$ in \v{C}ech degree $l$), every
quotient is acyclic, and the inclusion
$\mathcal B_\bullet((n-t)\mathbf 1)\subset\mathcal B^{\rm ex}_\bullet$ is a
quasi-isomorphism.

\emph{Reduction.}  Let $x^{(0)}=\omega_{v,t}$, a cocycle of total degree
$2N$ in \v{C}ech degree $0$.  If $x^{(m)}$ is a cocycle of the current
complex, its image $\bar x$ in $\mathcal Q$ is a cocycle, so
$\bar x=D(h\bar x)$; choose a \v{C}ech cochain $\theta$ lifting $h\bar x$
(possible on affine opens) and put $x^{(m+1)}=x^{(m)}-D\theta$, a cocycle
of the next complex.  Since $h$ lowers the form degree by one, the
minimal form degree drops by at most one per step.  After $r_t$ steps we
obtain a cocycle $x$ of $\mathcal B_\bullet((n-t)\mathbf 1)$ representing
$[\omega_{v,t}]$, with components only in the terms $\mathcal B_r$,
$r\le r_t$, and in \v{C}ech degree $r$.  Its component in $\mathcal
B_{r_t}$ arises only by choosing $\check\delta$ at every step, so it is
\v{C}ech closed, and its class is the image of $[\omega_{v,t}]\in
H^0(X_v,\mathcal B^{\rm ex}_0)$ under the composite of the maps
\begin{equation}\label{eq:spec-vertex-composite}
 H^m(\mathcal S_m)\to H^m(\mathcal Q_m)\xrightarrow{\ h\ }
 H^m(\mathcal Q_m')\xrightarrow{\ -\delta\ }H^{m+1}(\mathcal S_{m+1}),
\end{equation}
where $\mathcal S_m$ is the term in form degree $2N-m$ after $m$ steps,
$\mathcal Q_m,\mathcal Q'_m$ the quotients in form degrees $2N-m$ and
$2N-m-1$, and $\delta$ the connecting homomorphism of
$0\to\mathcal S_{m+1}\to(\text{previous term in form degree }2N-m-1)\to
\mathcal Q'_m\to0$.  Indeed, at each step the new lowest component is
$-\check\delta$ of a lift of $h$ applied to the previous one.  We call
this class $\kappa_t\in H^{r_t}(X_v,\mathcal B_{r_t}((n-t)\mathbf 1))$.
It does not depend on the lifts, since all maps in
\eqref{eq:spec-vertex-composite} are canonical.

\begin{lemma}[Nonvanishing of the local generator]\label{lem:spec-vertex-generator}
$\kappa_t\neq0$.  Hence $H^{r_t}(X_v,\mathcal B_{r_t}((n-t)\mathbf 1))=
\mathbb C\kappa_t$, and for $J_i\ge n-t$ the group
$H^{r_t}(X_v,\mathcal B_{r_t}(J))$ is spanned by the classes
$\mathfrak m\,\kappa_t$ with $\mathfrak m$ a monomial in the $y_i$ of multidegree
$(J_i-n+t)_i$.  The class $\mathfrak m\kappa_t$ is the image of $[\mathfrak m\,\omega_{v,t}]$
under the composite \eqref{eq:spec-vertex-composite} for the multi-index
$J$.
\end{lemma}

\begin{proof}
Multiplication by $R_v^M$ maps $\mathcal B^{\rm ex}_\bullet$, with
differential $\nabla$, to the complex $\Omega^\bullet_{X_v}(*\Sigma_v)$
of forms with arbitrary poles along $\Sigma_v$ and the differential $d$:
$R_v^M$ vanishes to order $M$ along $B'_v$ and to order at least one along
the exceptional divisors, which removes the poles there.  Restricting to
the analytic de~Rham complex of $X_v\setminus\Sigma_v$ on the same cover
and using the holomorphic Poincar\'e lemma gives a map from the
hypercohomology of the latter complex to $H^\bullet(X_v\setminus\Sigma_v,
\mathbb C)$; it sends the class of a closed global form to its de~Rham
class.  (By Grothendieck's comparison theorem~\cite[comparison after (5)]{GrDR} this map is an isomorphism;
only its existence is used.)  The cycle
$\Gamma_v$ in $X_v$ is the graph over $Y_v$ of the map sending a
point above $(s_i)_i$ to $(\bar s_i)_i$.  It avoids $\Sigma_v$ and
maps with degree one to $\prod_{i\in I_v}\Gamma_i$.  Thus
$\int_{\Gamma_v}R_v^M\omega_{v,t}=
\int_{\Gamma_v}\Omega_v=\prod_i\int_{\Gamma_i}\omega_i=1$.  Hence $[\omega_{v,t}]\neq0$ in
$H^{2N}(X_v,\mathcal B^{\rm ex}_\bullet)=H^{2N}(X_v,\mathcal
B_\bullet((n-t)\mathbf 1))$.

Let $x$ be the reduced representative.  By
Lemma~\ref{lem:spec-vertex-doubled}(ii), $H^r(X_v,\mathcal B_r(
(n-t)\mathbf 1))=0$ for every $r<r_t$: a nonzero group needs $r=r_{t'}$
with $n-t\ge n-t'$, so $t'\ge t$ and $r\ge r_t$.  The terms $\mathcal B_r$
with $r<r_t$ form a subcomplex whose hypercohomology in degree $2N$
therefore vanishes.  If $\kappa_t=0$, the lowest component of $x$ is
$\check\delta\chi$ and $x-D\chi$ is a cohomologous cocycle in that
subcomplex, so $[\omega_{v,t}]=0$, a contradiction.  The remaining
statements follow from Lemma~\ref{lem:spec-vertex-doubled}(iii), and
from the fact that multiplication by $\mathfrak m$ commutes with all maps in
\eqref{eq:spec-vertex-composite}.
\end{proof}

\paragraph{The resolution at infinity.}
We return to the whole graph.  For an edge $e=vw$ with legs $i,j$ let
$\mathcal N_e=\mathcal O_{y_i}(1)\boxtimes\mathcal O_{y_j}(1)$, so that
$P_e\in H^0(X,\mathcal N_e)$, and let $T_0=T_X(-\log(B^++\Sigma))$.  Let
$\mathcal A$ be the sheaf of tuples $A=(\xi,(D_e)_e)$ with $\xi\in T_0$
and $D_e$ a first-order differential operator on $\mathcal N_e$ with
symbol $\xi$; in a local frame $D_e=\xi+\lambda_e$ with a function
$\lambda_e$, and there is an exact sequence $0\to\mathcal O^{E}\to
\mathcal A\to T_0\to0$.  Put
\[
 g(A)=(D_eP_e)_e\in\bigoplus_e\mathcal N_e,\qquad
 \psi(A)=\xi\Bigl(\log\prod_vR_v\Bigr)-\sum_e\lambda_e .
\]
Changing the frame of $\mathcal N_e$ by a unit $u$ adds $\xi\log u$ to
$\lambda_e$ and to $\xi\log\prod_vR_v$ (whose coefficient in the frames
changes by $u$), so $\psi$ is well defined; it is regular because $\xi$ is
tangent to the divisor $B^+-\Sigma$ of $\prod_vR_v$.  Let
$\mathcal M=K_X(B^+)\otimes\bigotimes_e\mathcal N_e$ and, for
$\mathbf j=(j_e)\in\mathbb Z_{\ge0}^E$, $\mathcal N^{\mathbf
j}=\bigotimes_e\mathcal N_e^{j_e}$.  Put
\[
 \mathcal G^r_{\mathbf j}=\mathcal M\otimes\mathcal N^{\mathbf j}\otimes
 \wedge^r\mathcal A,\qquad k=r+|\mathbf j|,
\]
in cohomological degree $d_X-r$, with the two differentials $\partial$,
contraction with $g$ (into $\bigoplus_e\mathcal G^{r-1}_{\mathbf j+\mathbf
e}$), and $\iota_\psi$, contraction with $\psi$ (into $\mathcal
G^{r-1}_{\mathbf j}$).  Both are contractions, so they square to zero and
anticommute.  We write $\mathcal G$ for this complex and use \v{C}ech
total complexes with the sign $(-1)^l$ on $\partial+\iota_\psi$ in
\v{C}ech degree $l$.  The differential $\partial$ preserves $k$ and
$\iota_\psi$ lowers it by one, so $\mathcal G_{\le k}=\bigoplus_{k'\le
k}\mathcal G$ is a subcomplex.

\begin{lemma}\label{lem:spec-resolution}
For generic weights:
\begin{enumerate}
\item[(i)] $g$ is surjective, and $A\mapsto\xi$ maps $\ker g$
isomorphically onto $T_X(-\log B)$.  Under the contraction isomorphism
$\mathcal M\otimes\wedge^kT_X(-\log B)\simeq\Omega^{d_X-k}_X(\log
B)(-\Sigma)$, the inclusion of $\mathcal M\otimes\wedge^k\ker g$ into
$\mathcal G^k_{\mathbf 0}$ embeds the Koszul complex
$(\Omega^\bullet_X(\log B)(-\Sigma),\eta\wedge)$, up to signs, as a
subcomplex of $\mathcal G$.  The inclusion is a quasi-isomorphism on each
graded piece of the filtrations by $k$ and by form degree $d_X-k$;
hence $F_X^{d_X-k}$ is the image of the hypercohomology of
$\mathcal G_{\le k}$, and
$F_X^{d_X-k}/F_X^{d_X-k+1}\simeq H^{d_X}(X,\operatorname{gr}_k\mathcal
G)$, where $\operatorname{gr}_k\mathcal G$ is the complex
$\bigoplus_{|\mathbf j|\le k}\mathcal G^{k-|\mathbf j|}_{\mathbf j}$ with
the differential $\partial$.
\item[(ii)] $H^l(X,\mathcal G^r_{\mathbf j})=0$ for $l>r$.
\item[(iii)] The projection $\wedge^r\mathcal A\to\wedge^rT_0$ induces an
isomorphism
\[
 H^r(X,\mathcal G^r_{\mathbf j})\simeq\bigoplus_{\sum_vr_v=r}\
 \bigotimes_vH^{r_v}\bigl(X_v,\mathcal B^v_{r_v}(J^v)\bigr),\qquad
 J^v_i=j_{e(i)}\ (i\in I_v),
\]
with $\mathcal B^v$ the sheaves of the vertex $v$ defined above.
\end{enumerate}
\end{lemma}

\begin{proof}
(i) Near a point where $P_e\ne0$, the operators $(0,\lambda_e)$ map onto
$\mathcal N_e$.  Where $P_e=0$, $P_e$ is a coordinate transverse to
$B^++\Sigma$, and a field in $T_0$ normal to $\{P_e=0\}$ maps onto
$\mathcal N_e$.  So $g$ is surjective.  If $g(A)=0$, then
$\lambda_e=-\xi\log P_e$ must be regular, so $\xi$ is tangent to every
$\{P_e=0\}$, and conversely; this identifies $\ker g$ with
$T_X(-\log B)$.  On $\ker g$,
$\psi(A)=\xi\log\prod_vR_v+\sum_e\xi\log P_e=\eta(\xi)$, so $\iota_\psi$
restricts to the contraction with $\eta$, which corresponds to $\eta\wedge$
on forms; and $\partial$ vanishes on $\wedge^k\ker g$.  Finally
$\mathcal M=K_X(B)(-\Sigma)$, since $\mathcal O(\{P_e=0\})=\mathcal N_e$.
For fixed $k$, the complex $0\to\wedge^k\ker g\to\wedge^k\mathcal A\to
\wedge^{k-1}\mathcal A\otimes\bigoplus_e\mathcal N_e\to\wedge^{k-2}\mathcal
A\otimes\operatorname{Sym}^2(\bigoplus_e\mathcal N_e)\to\cdots$, the Koszul
complex of the surjection $g$, is exact (it is locally split), and
$\operatorname{Sym}^m(\bigoplus_e\mathcal N_e)=\bigoplus_{|\mathbf
j|=m}\mathcal N^{\mathbf j}$.  Tensored with $\mathcal M$ it is the
graded piece $\operatorname{gr}_k\mathcal G$ augmented by
$\Omega^{d_X-k}_X(\log B)(-\Sigma)$.  So the inclusion is a filtered
quasi-isomorphism on every finite truncation $\mathcal G_{\le K}$.
For $k>d_X$ the graded complexes are exact because
$\wedge^k\ker g=0$.  Hence one may truncate at $K=d_X$ without
changing cohomology, even in the full direct sum, by exactness of
filtered unions.  The spectral sequences of the finite filtrations
agree from $E_1$ on.  By Lemma~\ref{lem:spec-doubled}(ii) and
Proposition~\ref{prop:model-lattice}(1) for $(X,B)$, the Koszul side
degenerates at $E_1$, with $\operatorname{gr}^{d_X-k}_F=H^k(X,
\Omega^{d_X-k}_X(\log B)(-\Sigma))$; this gives the last statements.

(ii) The bundle $\wedge^r\mathcal A$ has a filtration with graded pieces
$\wedge^{r'}T_0\otimes\wedge^{r-r'}\mathbb C^E$, and $T_0$ is the sum of
the pullbacks of the bundles $T_0$ of the factors $X_v$.  Moreover
$\mathcal M\otimes\mathcal N^{\mathbf j}=\boxtimes_v\bigl(K_{Y_v}(B_v)
\boxtimes\bigotimes_{i\in I_v}\mathcal O_{y_i}(j_{e(i)}-n)\bigr)$, because
$\mathcal N_e$ splits between the two endpoints.  Hence every graded piece
of $\mathcal G^r_{\mathbf j}$ is a sum of external products over $v$ of
sheaves $\mathcal B^v_{r'_v}(J^v)$ with $\sum_vr'_v=r'\le r$, and
Lemma~\ref{lem:spec-vertex-doubled}(i) and the K\"unneth formula give the
vanishing.

(iii) The kernel of $\wedge^r\mathcal A\to\wedge^rT_0$ has graded pieces
with $r'\le r-1$, so by the proof of (ii) its $H^r$ and $H^{r+1}$ vanish.
The K\"unneth formula for the pieces with $r'=r$ and the vanishing of
$H^{l_v}(\mathcal B^v_{r_v})$ for $l_v>r_v$ leave only $l_v=r_v$.
\end{proof}

\paragraph{Lifting the local generators.}
A \emph{datum} $\gamma$ consists of integers $0\le t_v\le n$ for the
vertices, integers $j_e\ge0$ for the edges with
\[
 b_e:=n-j_e\le\min(t_v,t_w)\qquad(e=vw),
\]
and for each leg $i=(v,e)$ a monomial $\mathfrak m_i$ in $y_i$ of degree
$t_v-b_e=j_e-(n-t_v)$.  Put
\[
 r_\gamma=\sum_v\bigl(n+(d_v-1)t_v\bigr),\qquad k_\gamma=r_\gamma+|\mathbf
 j|,\qquad D_\gamma=\sum_v(d_v-1)t_v-\sum_eb_e,
\]
\[
 \Phi_\gamma=\prod_vf_v^{t_v}\prod_eL_e^{-b_e}\prod_i\mathfrak m_i\Bigl(
 \frac{g_i}{f_{v(i)}}\Bigr),
\]
a function on the roots: it is homogeneous of degree $0$ in every $s_i$.
A direct count gives $k_\gamma=B_0^X-s+D_\gamma$: indeed
$\sum_vd_v=2b_C$, $s=n(b_C-|V|)$ and $|\mathbf j|=nb_C-\sum_eb_e$.

\begin{lemma}[Global lift]\label{lem:spec-lift}
For every datum $\gamma$ there is a cocycle $x_\gamma$ of total degree
$d_X$ in the \v{C}ech complex of $\mathcal G$ with the following
properties.
\begin{enumerate}
\item[(i)] Its components lie in bidegrees $(k,\mathbf j')$ with $k\le
k_\gamma$ and $\mathbf j'\ge\mathbf j$ componentwise.
\item[(ii)] The $(k_\gamma,\mathbf j)$ component is a \v{C}ech cocycle.
Under Lemma~\ref{lem:spec-resolution}(iii) its class is a nonzero
constant times
$\bigotimes_v\mathfrak m_v\kappa_{t_v}$, where $\mathfrak m_v=\prod_{i\in I_v}\mathfrak m_i$ and
$\kappa_{t_v}$ is the class of Lemma~\ref{lem:spec-vertex-generator} at
$v$.
\item[(iii)] Its class in the Koszul fibre has the value
$c_p^{-q}\Phi_\gamma(p)$ at every root $p$.
\end{enumerate}
\end{lemma}

\begin{proof}
Put $\omega_\gamma=\prod_vR_v^{-(q-t_v)}\Omega_v\prod_i\mathfrak m_i(y_i)$.  In
$y_i$, $i\in I_v$, it has weight $(q-t_v)+(j_e-n+t_v)=1+j_e$, so it is a
rational section of $\mathcal G^0_{\mathbf j}=K_X(B^+)\otimes\mathcal
N^{\mathbf j+\mathbf 1}$.  As in the local case its extra poles are $n-t_v$
orders along $B'_v$ and $t_v$ along each $\Sigma_i$, $i\in I_v$, in total
$r_\gamma$ orders.  Let $\mathcal G^{\rm ex}$ be $\mathcal G$ with these
poles allowed; $\partial$ and $\iota_\psi$ are $\mathcal O$-linear and
extend.  As a global section in exterior degree $0$, $\omega_\gamma$ is a
cocycle of $\mathcal G^{\rm ex}$.

\emph{Removing a pole at infinity.}  Let $Z$ be one of the smooth divisors
$B'_v$ or $\Sigma_i$ and $\mathcal Q$ the quotient of two consecutive pole orders
along $Z$.  In adapted coordinates with $Z=\{x=0\}$ let
$N=(x\partial_x,\lambda=0)\in\mathcal A$.  Changing the coordinates or the
frames changes $N$ by an element of $x\mathcal A$, so $\varepsilon_N$,
the exterior product with $N$, is a well defined endomorphism of
$\mathcal Q$.  On $\mathcal Q$, $\partial\varepsilon_N+\varepsilon_N
\partial=g(N)=(x\partial_xP_e)_e\equiv0$ and $\iota_\psi\varepsilon_N+
\varepsilon_N\iota_\psi=\psi(N)\equiv\operatorname{ord}_Z\prod_vR_v=\pm1$
modulo $x$.  Thus $h=\pm\varepsilon_N$, with the sign $(-1)^l$ in \v{C}ech
degree $l$, satisfies $Dh+hD=1$ on $\mathcal Q$.  Unlike the finite
exponent of the local computation, no Lie derivative occurs at infinity,
and the constant is $\pm1$ for every pole order.

\emph{Reduction.}  Remove the $r_\gamma$ extra orders one at a time as in
the local case: $x^{(m+1)}=x^{(m)}-D\theta$ with $\theta$ a lift of
$h$ applied to the image of $x^{(m)}$.  The lift $\theta$ has the indices
of $x^{(m)}$ and one more exterior degree, so $k$ increases by one, and in
$D\theta$ the term $\check\delta\theta$ keeps $(k,\mathbf j)$, the term
$\partial\theta$ keeps $k$ and raises $\mathbf j$, and the term
$\iota_\psi\theta$ lowers $k$ back.  By induction, after $m$ steps all
components lie in $k\le|\mathbf j|+m$ with indices $\ge\mathbf j$, and the
component in $(|\mathbf j|+m,\mathbf j)$ arises only by choosing
$\check\delta$ at every step.  Let $x_\gamma=x^{(r_\gamma)}$, a cocycle of
$\mathcal G$.  This proves (i), and shows that the component in
$(k_\gamma,\mathbf j)$ is \v{C}ech closed with class equal to the image
of $[\omega_\gamma]$ under the composite of the maps
\eqref{eq:spec-vertex-composite}, now formed with the sheaves
$\mathcal G^m_{\mathbf j}$ and with $\varepsilon_N$ in place of the
contraction.

\emph{The symbol.}  The projection $\wedge\mathcal A\to\wedge T_0$ maps
these short exact sequences to the corresponding ones with $T_0$, and
$\varepsilon_N$ to the exterior product with $x\partial_x$, which under
$\wedge^rT_0\otimes K_X(B^++\Sigma)\simeq\Omega^{d_X-r}(\log(B^++\Sigma))$
is the contraction $\iota_{x\partial_x}$ up to sign.  Order the steps
vertex by vertex.  The sheaves with $T_0$ are external products over the
vertices, each step acts on one factor only, and $\omega_\gamma$ is the
external product of the forms $\mathfrak m_v\omega_{v,t_v}$.  The K\"unneth
isomorphism $R\Gamma(\mathcal F\boxtimes\mathcal F')\simeq
R\Gamma(\mathcal F)\otimes R\Gamma(\mathcal F')$~\cite[Tag~0BEC]{Stacks}
is functorial in each factor, and tensoring with a fixed complex carries
distinguished triangles to distinguished triangles; hence it is compatible,
up to sign, with connecting homomorphisms in one factor.  Hence the symbol of the class is, up to
sign, the external product over $v$ of the local composites applied to
$[\mathfrak m_v\omega_{v,t_v}]$, in which each step at infinity differs from the
corresponding step at the finite exponent $M=q-t_v$ only by the nonzero
constant \eqref{eq:spec-vertex-anti}.  By
Lemma~\ref{lem:spec-vertex-generator} these are nonzero multiples of
$\mathfrak m_v\kappa_{t_v}$, which proves (ii).

\emph{Values.}  For a root $p$ and a cochain $x$ of total degree $d_X$ let
\[
 \operatorname{ev}_p(x)=\sum_{\mathbf j'}\frac{x_{0,\mathbf j'}(p)}
 {\prod_eP_e(p)^{1+j'_e}\,\Omega_X(p)},
\]
where $x_{0,\mathbf j'}$ is the component of exterior degree $0$ and
\v{C}ech degree $0$ on an open set containing $p$; it is defined also on
$\mathcal G^{\rm ex}$ since $p\notin B$.  If $y$ has total degree
$d_X-1$, the components of $Dy$ in exterior and \v{C}ech degree $0$ come
from the components $m\otimes A$ of $y$ in exterior degree one through
$\partial$ and $\iota_\psi$, and contribute
\[
 \frac{m}{\prod_eP_e^{1+j'_e}\Omega_X}\Bigl(\sum_e\frac{D_{A,e}P_e}{P_e}
 +\psi(A)\Bigr)=\frac{m}{\prod_eP_e^{1+j'_e}\Omega_X}\,\xi(\log R),
\]
which vanishes at $p$ because $d\log R(p)=0$.  Hence $\operatorname{ev}_p$
vanishes on coboundaries; on the Koszul subcomplex it is the
identification of Lemma~\ref{lem:spec-doubled}(ii), since a top form
$\omega$ corresponds to $\omega\prod_eP_e\in\mathcal G^0_{\mathbf 0}$.  By
Lemma~\ref{lem:spec-resolution}(i), $\operatorname{ev}_p$ computes the
value of the class of every cocycle of $\mathcal G$.  Since $x_\gamma$
differs from $\omega_\gamma$ by coboundaries in $\mathcal G^{\rm ex}$,
\[
 \operatorname{ev}_p(x_\gamma)=\Bigl(\prod_vR_v^{-(q-t_v)}\prod_e
 P_e^{-(1+j_e)}\prod_i\mathfrak m_i(y_i)\Bigr)(p)
 =c_p^{-q}\Bigl(\prod_vR_v^{t_v}\prod_eP_e^{b_e}\prod_i\mathfrak m_i(y_i)
 \Bigr)(p),
\]
using $c_p=R(p)=\prod_vR_v\prod_eP_e$ at $p$.  Writing
$\mathfrak m_i(y_i)=\sigma_i^{t_v-b_e}\mathfrak m_i(y_i/\sigma_i)$ and
$R_v^{t_v}=f_v^{t_v}\prod_{i\in I_v}\sigma_i^{-t_v}$, the bracket becomes
$\prod_vf_v^{t_v}\prod_e(P_e/\sigma_i\sigma_j)^{b_e}\prod_i\mathfrak m_i(y_i/
\sigma_i)$, which is $\Phi_\gamma$ by \eqref{eq:spec-doubled-root}.
\end{proof}

\paragraph{Elimination of vertices.}
The following identities hold at every root, for an edge $e=vw$ with legs
$i=(v,e)$, $j=(w,e)$, states $a$ at $v$ and $b$ at $w$, and with the
normalized edge belief $\beta_e(a,b)=W_e(a,b)g_i(a)g_j(b)/g_i^{\mathsf
T}W_eg_j$:
\begin{equation}\label{eq:spec-elim-identities}
\begin{gathered}
 \frac{\beta_e(a,b)}{W_e(a,b)}=\frac{g_i(a)}{f_v}\frac{g_j(b)}{f_w}\,L_e,
 \qquad
 \frac{s_i(a)}{L_e}=\sum_{b'}W_e(a,b')\frac{g_j(b')}{f_w},\\
 \frac{s_i(a)g_i(a')}{f_v}=\sum_{b'}W_e(a,b')\frac{\beta_e(a',b')}
 {W_e(a',b')} .
\end{gathered}
\end{equation}
Indeed, at a root $s_i=\lambda W_eg_j$ with
$f_v=\lambda\,g_i^{\mathsf T}W_eg_j$, $f_w=\mu\,g_i^{\mathsf T}W_eg_j$ and
$L_e=\lambda\mu\,g_i^{\mathsf T}W_eg_j$
(Appendix~\ref{subsec:model-A-critical}), so $f_vf_w/L_e=g_i^{\mathsf
T}W_eg_j$ and $s_i=(L_e/f_w)W_eg_j$; the third identity is the second
multiplied by $g_i(a')L_e/f_v$ and rewritten with the first.  Also
$g_i(a)=\phi_v(a)\prod_{k\in I_v\setminus\{i\}}s_k(a)$.

\begin{lemma}\label{lem:spec-elimination}
Let $T\subseteq V$ be nonempty, $E'$ a set of edges with both ends in
$T$, and $\Lambda$ a set of legs at vertices of $T$, each with a state
$a_k$, such that every leg of every $v\in T$ lies in exactly one of
$E'$ (as a leg of an edge) and $\Lambda$, and every connected component
of the graph $(T,E')$ carries a leg of $\Lambda$.  Then
\[
 \Phi=\prod_{v\in T}f_v\prod_{e\in E'}L_e^{-1}\prod_{k\in\Lambda}
 \frac{g_k(a_k)}{f_{v(k)}}
\]
is a linear combination of products of exactly $|E'|+|\Lambda|-|T|$
edge beliefs.  The coefficients are polynomial in the vertex weights
and Laurent polynomial in the edge entries.
\end{lemma}

\begin{proof}
The hypothesis on the legs makes $\Phi$ homogeneous of degree $0$ in
every $s_k$, so it is a function on the roots.  Induct on $|T|$.  Choose
$v\in T$ carrying a leg $i\in\Lambda$, and let $m\ge1$ be the number of
legs of $\Lambda$ at $v$.  Then $f_v\,g_i(a_i)/f_v=\phi_v(a_i)
\prod_{k\ne i}s_k(a_i)$, the product over the other legs of $v$.  For a
leg $k\ne i$ in $\Lambda$, its factor $g_k(a_k)/f_v$ combines with
$s_k(a_i)$ into a linear combination of single edge beliefs by the
third identity of \eqref{eq:spec-elim-identities}.  Its coefficients
are ratios of entries in the same column of the edge matrix, oriented
away from $v$.  These divisions are allowed for generic weights.  For a leg $k$ of an edge
$e'=vw\in E'$, $s_k(a_i)/L_{e'}=\sum_bW_{e'}(a_i,b)g_{k'}(b)/f_w$ by the
second identity, where $k'$ is the leg of $e'$ at $w$; this removes $e'$
from $E'$ and adds $k'$ to $\Lambda$ with the state $b$.  The result is a
combination of $m-1$ edge beliefs times expressions of the same form for
$T'=T\setminus\{v\}$; the graph is loopless, so $w\ne v$.  The hypotheses
persist: the legs at $w$ are redistributed, and a component of
$(T',E'')$ either was a component of $(T,E')$ not containing $v$, or was
joined to $v$ by an edge of $E'$, whose leg at $w$ is now in $\Lambda$.
If $v$ has $p$ legs in $E'$, the quantity $|E'|+|\Lambda|-|T|$ changes by
$-p-m+p+1=-(m-1)$, the number of beliefs produced.  For $T=\varnothing$
the expression is a constant and the quantity is $0$.
\end{proof}

\begin{lemma}[Peeling]\label{lem:spec-peeling}
For every datum $\gamma$, $\Phi_\gamma\in c^{a}\,\mathcal
T_{D_\gamma-a(\nu-1)}$ with $a=\min_vt_v\le n$.  In particular
$\Phi_\gamma$ lies in the span of the $c^{a'}\beta_I$ with $a'\le n$ and
$a'(\nu-1)+|I|\le D_\gamma$.
\end{lemma}

\begin{proof}
\emph{Pairing.}  If $b_e<\min(t_v,t_w)$ for $e=vw$ with legs $i,j$, the
monomials $\mathfrak m_i$, $\mathfrak m_j$ have positive degrees.  Take one factor
$g_i(a)/f_v$ of $\mathfrak m_i$ and one factor $g_j(b)/f_w$ of $\mathfrak m_j$; by the
first identity of \eqref{eq:spec-elim-identities} their product equals
$L_e^{-1}\beta_e(a,b)/W_e(a,b)$.  So $\Phi_\gamma$ is a belief, divided
by a weight, times $\Phi_{\gamma'}$, where $\gamma'$ has $b_e+1$ in place
of $b_e$ and the two monomials shortened; $D_{\gamma'}=D_\gamma-1$.
Repeating, we may assume $b_e=\min(t_v,t_w)\ge0$ for every edge.

\emph{Layers.}  For $1\le\ell\le n$ let $T_\ell=\{v:t_v\ge\ell\}$.  Then
$t_v=\#\{\ell:v\in T_\ell\}$, $b_e=\#\{\ell:e\in E(T_\ell)\}$, and the
degree $t_v-b_e$ of $\mathfrak m_i$ is the number of $\ell$ for which $e$ leaves
$T_\ell$ at $v$.  Assign the factors of $\mathfrak m_i$ to these layers, one each.
Then $\Phi_\gamma=\prod_\ell\Phi_{T_\ell}$ with
\[
 \Phi_T=\prod_{v\in T}f_v\prod_{e\in E(T)}L_e^{-1}\prod_{k}
 \frac{g_k(a_k)}{f_{v(k)}},
\]
the last product over the legs at vertices of $T$ whose edges leave $T$.
Since $\sum_{v\in T}d_v=2|E(T)|+|\partial T|$,
\[
 D_\gamma=\sum_\ell\bigl(|E(T_\ell)|+|\partial T_\ell|-|T_\ell|\bigr).
\]
For $T=V$ the term is $\nu-1$ and $\Phi_V=\prod_vf_v/\prod_eL_e=c$.  For
$T=\varnothing$ both are trivial.  For a proper nonempty $T$, every
component of $T$ has an edge leaving it because $C$ is connected, so
Lemma~\ref{lem:spec-elimination} applies with $E'=E(T)$ and $\Lambda$ the
leaving legs, and $\Phi_T$ is a combination of products of exactly
$|E(T)|+|\partial T|-|T|$ beliefs.  The layers equal to $V$ are those
with $\ell\le\min_vt_v=a$.  Multiplying gives the claim, together with the
beliefs produced in the pairing step.
\end{proof}

\begin{proof}[Proof of Lemma~\ref{lem:spec-generation}]
Let $\mathcal S_D$ denote the span on the right of the first formula.  By
Lemma~\ref{lem:spec-doubled}(ii), $\mathcal V_D=c^qF_X^{B_0^X+s-D}$.

\emph{The inclusion $\supseteq$.}  For $0\le a\le n$ the section
$f_{q-a}$ of Lemma~\ref{lem:spec-sections} is a global section of
$\mathcal U(a(\nu-1)-s)$; by the splitting of $\mathcal U$ compatible with
$F$ (Proposition~\ref{prop:model-lattice}(1)) its value at infinity lies
in $F^{B_0+s-a(\nu-1)}=H_{a(\nu-1)}$, and it equals
$a_{q-a}c^{-(q-a)}=(a_{q-a}/a_q)\,c^af_{q,\infty}$.  Hence
$c^a\in\mathcal V_{a(\nu-1)}$.  By
Proposition~\ref{prop:model-duality}(3), multiplication by a belief cell
maps $H_j$ into $H_{j+1}$, hence $\mathcal V_j$ into $\mathcal V_{j+1}$.
Therefore $c^a\beta_I\in\mathcal V_{a(\nu-1)+|I|}\subseteq\mathcal V_D$.

\emph{The inclusion $\subseteq$.}  We show $\mathcal V_D\subseteq\mathcal
S_D$ by induction on $D$, starting from $\mathcal V_{-1}=0$.  Put
$k=B_0^X-s+D$, so that $F_X^{d_X-k}$ corresponds to $\mathcal V_D$.  By
Lemma~\ref{lem:spec-resolution}(i) the quotient
$F_X^{d_X-k}/F_X^{d_X-k+1}$ is $H^{d_X}(X,\operatorname{gr}_k\mathcal G)$,
and a class of $F_X^{d_X-k}$ represented by a cocycle $x$ of
$\mathcal G_{\le k}$ maps to the class of its part in $\operatorname{gr}_k$.
We claim that the parts in $\operatorname{gr}_k$ of the cocycles
$x_\gamma$ with $k_\gamma=k$ span $H^{d_X}(X,\operatorname{gr}_k\mathcal
G)$.  Let $\zeta$ be a cocycle of $\operatorname{gr}_k\mathcal G$ of total
degree $d_X$; its component of index $\mathbf j'$ lies in \v{C}ech degree
$k-|\mathbf j'|$.  Let $m$ be the least $|\mathbf j'|$ that occurs.  The
components with $|\mathbf j'|=m$ are \v{C}ech closed, since no
differential enters them.  By Lemma~\ref{lem:spec-resolution}(iii),
Lemma~\ref{lem:spec-vertex-doubled}(ii) and
Lemma~\ref{lem:spec-vertex-generator}, their classes are combinations of
the classes $\bigotimes_v\mathfrak m_v\kappa_{t_v}$ of data $\gamma$ with
$\mathbf j=\mathbf j'$ and $r_\gamma=k-m$; such data satisfy
$k_\gamma=k$.  By Lemma~\ref{lem:spec-lift}(i)--(ii), subtracting the same
combination of the parts of the $x_\gamma$ in $\operatorname{gr}_k$ makes
these components \v{C}ech exact without creating components with
$|\mathbf j'|<m$, or with $|\mathbf j'|=m$ and another index.  Subtracting
$D$ of a \v{C}ech primitive removes them and only changes components with
larger $|\mathbf j'|$.  Since $|\mathbf j'|\le k$, the process ends with a
coboundary.  This proves the claim.

Consequently $F_X^{d_X-k}$ is spanned by $F_X^{d_X-k+1}$ and the classes
of the $x_\gamma$ with $k_\gamma=k$, that is $D_\gamma=D$.  By
Lemma~\ref{lem:spec-lift}(iii) the function $c^q[x_\gamma]$ is
$\Phi_\gamma$, which lies in $\mathcal S_D$ by
Lemma~\ref{lem:spec-peeling}.  With the induction hypothesis
$c^qF_X^{d_X-k+1}=\mathcal V_{D-1}\subseteq\mathcal S_{D-1}\subseteq
\mathcal S_D$ this gives $\mathcal V_D\subseteq\mathcal S_D$.

\emph{Products with $c$.}  By the first identity of
\eqref{eq:spec-elim-identities},
\[
 c\,\beta_e(a,b)=W_e(a,b)\prod_vf_v\prod_{e'\ne e}L_{e'}^{-1}
 \frac{g_i(a)}{f_v}\frac{g_j(b)}{f_w}\qquad(e=vw).
\]
This is the expression of Lemma~\ref{lem:spec-elimination} with $T=V$,
$E'=E\setminus\{e\}$ and $\Lambda$ the two legs of $e$; every component
of $C-e$ contains an end of $e$.  So $c\,\beta_e$ is a combination of
products of exactly $|E|-1+2-|V|=\nu$ edge beliefs.  Vertex beliefs are
sums of edge beliefs of any incident edge, and $1=\sum_{a,b}\beta_e(a,b)$,
so for $j\ge1$ the space $\mathcal T_j$ is spanned by products of between
$1$ and $j$ edge beliefs.  Hence $c\,\mathcal T_j\subseteq\mathcal
T_{(\nu-1)+j}$ for $j\ge1$, and by iteration
$c^a\mathcal T_j\subseteq\mathcal T_{a(\nu-1)+j}$; with $1\in\mathcal T_1$
this gives $c^a\in\mathcal T_{a(\nu-1)+1}$.

\emph{Consequences.}  In $\mathcal S_D$, an element $c^a\beta_I$ with
$|I|\ge1$ lies in $c^a\mathcal T_{|I|}\subseteq\mathcal
T_{a(\nu-1)+|I|}\subseteq\mathcal T_D$, and $c^a$ with $a(\nu-1)<D$ lies in
$\mathcal T_{a(\nu-1)+1}\subseteq\mathcal T_D$.  Since $\nu\ge2$, at most
one $a$ satisfies $a(\nu-1)=D$, and $c^0=1\in\mathcal T_0$.  This gives
$\mathcal V_D=\sum_{a=0}^nc^a\mathcal T_{D-a(\nu-1)}$ and the last
statement.
\end{proof}

\begin{lemma}\label{lem:spec-extra}
For $1\le a\le n$ and $j=a(\nu-1)$, $c^a\notin\mathcal V_{j-1}+\mathcal T_j$.
\end{lemma}

\begin{proof}
Let $l=q-a$, so $1\le l<q$, and note $0\le j-1<j\le s$.  By
Lemma~\ref{lem:spec-W-generation} the space $\mathcal W_{j-1}$ is spanned
by sections $z^d\nabla_If_{q-u}$ with $u(\nu-1)\le j-1$, hence $u<a$, that
is $q-u>l$.  By Lemma~\ref{lem:spec-sections}(iii) their readings at
$M=l$ vanish.  Since evaluation at infinity maps $\mathcal W_j$ onto
$f_{q,\infty}\mathcal V_j$ with kernel $\mathcal W_{j-1}$, the functional
$x\mapsto\ell_l(\tilde x(l))$, where $\tilde x\in\mathcal W_j$ is any
section with value $f_{q,\infty}x$ at infinity, is well defined on
$\mathcal V_j$.  Each $x\in\mathcal V_{j-1}$ has a lift $y\in\mathcal W_{j-1}$ with
value $f_{q,\infty}x$ at infinity.  The section $zy\in\mathcal W_j$
has the same value in its twisted frame and reads $l\,\ell_l(y(l))=0$.  An element of
$\mathcal T_j$ lifts to a combination of the sections
$z^{j-|I|}\nabla_If_q\in\mathcal W_j$, whose values at infinity are
constant multiples of $f_{q,\infty}\beta_I$; these read zero at $M=l<q$.
But $c^a$ lifts to a nonzero constant multiple of $f_l\in\mathcal W_j$,
since $f_l$ is a section of $\mathcal U(-(l-1)(\nu-1))=\mathcal
U(j-s)$ with $f_{l,\infty}=(a_l/a_q)c^af_{q,\infty}$, and
$\ell_l(f_l(l))=1$.
\end{proof}

\begin{proof}[Proof of Proposition~\ref{prop:spec-graded}]
(ii) For $x,y\in\mathcal V_j=f_{q,\infty}^{-1}H_j$ the Bethe pairing of
$f_{q,\infty}x$ and $f_{q,\infty}y$ has the weights
$c_p\Delta_p^{-1}f_{q,\infty}(p)^2$.  Since $f_{q,\infty}$ is a constant
multiple of $c^{-q}$, these are a constant multiple of $\lambda_p$, and
$H_j^\perp=H_{2s-1-j}$ becomes $\mathcal V_j^\perp=\mathcal V_{2s-1-j}$.

(i) The first formula is Lemma~\ref{lem:spec-generation}.  For products
we also need $c^a\in\mathcal V_{a(\nu-1)}$ for $n<a<2n$.  Put
$t=2s-a(\nu-1)-1$; since $a\le2n-1$, $t\ge\nu-2\ge0$, and by (ii) it
suffices to show that $c^a$ is orthogonal to $\mathcal V_t$.  By
Lemma~\ref{lem:spec-generation}, $\mathcal V_t$ is spanned by
$\mathcal T_t$ and possibly one $c^{a'}$ with $a'(\nu-1)=t$, $1\le
a'\le n$.  If $t\ge1$ then $c^a\mathcal T_t\subseteq\mathcal
T_{2s-1}\subseteq\mathcal V_{2s-1}$, which is orthogonal to
$1\in\mathcal V_0$.  The remaining pairings, of $c^a$ with $1$ (when
$t=0$) and with $c^{a'}$, are values $\lambda(c^h)=\sum_p\lambda_pc_p^h$
with $h\in\{a,a+a'\}$, $h\le2n-1$ and $h(\nu-1)\le2s-1$.  Write $h=h_1+h_2$
with $0\le h_1,h_2\le n$.  Then $c^{h_1}\in\mathcal V_{h_1(\nu-1)}$ and
$c^{h_2}\in\mathcal V_{h_2(\nu-1)}$ by Lemma~\ref{lem:spec-generation},
and $h_2(\nu-1)\le2s-1-h_1(\nu-1)$, so by (ii)
$\lambda(c^h)=(c^{h_1},c^{h_2})_\lambda=0$.  Together with
$\mathcal V_{2s}=\mathbb C^{\mathcal P}$ for $a=2n$ and the belief
multiplication $\mathcal T_1\mathcal V_j\subseteq\mathcal V_{j+1}$, this
gives $\mathcal V_D=\sum_{a\ge0}c^a\mathcal T_{D-a(\nu-1)}$ and
$\mathcal V_i\mathcal V_j\subseteq\mathcal V_{i+j}$ for $i+j\le2s$.
Finally $\mathcal V_{2s}=f_{q,\infty}^{-1}H_{2s}=\mathbb C^{\mathcal P}$.

(iii) Since $s=n(\nu-1)$, Lemma~\ref{lem:spec-generation} gives
$\mathcal V_s=\mathcal T_s+\mathbb Cc^n$, the sum being direct by
Lemma~\ref{lem:spec-extra}, and $\mathcal V_{s-1}\subseteq\mathcal T_s$
since $c^a\in\mathcal T_{a(\nu-1)+1}$.  By (ii) the pairing on
$L_s=\mathcal V_s/\mathcal V_{s-1}$ is perfect.  Let $\alpha'\in L_s$ be
the image of the middle class divided by $f_{q,\infty}$, and $a'$ a lift
in $\mathcal V_s$.  For a belief cell $\beta$ and $y\in\mathcal T_{s-1}$,
$(a',\beta y)_\lambda=(\beta a',y)_\lambda=0$, because $\beta a'\in\mathcal
V_s$ by Lemma~\ref{lem:model-insertion} and $\mathcal V_s\perp\mathcal
V_{s-1}$.  Since $\mathcal T_s/\mathcal V_{s-1}$ is spanned by such
products, it lies in $\alpha'^\perp$; both are hyperplanes of $L_s$
($\alpha'\ne0$ because its self-pairing is a nonzero multiple of
$(-1)^{B_0}Z_H$), so they coincide.  As $(\alpha',\alpha')\ne0$, the
restriction of a perfect pairing to the orthogonal of an anisotropic
vector is nondegenerate.
\end{proof}

The proof also yields the graded dimensions.  Writing $h_C(x)$ for
the state-sum polynomial of the Hodge numbers of
Proposition~\ref{prop:model-hodge} for the $2$-core $C$, and using that
$\dim\mathcal V_j/\mathcal V_{j-1}$ is the Hodge number
$h_{nb_C+s-j}=h_{nb_C-s+j}$ of $C$,
\[
 \sum_{j\ge0}\dim(\mathcal T_j/\mathcal T_{j-1})x^j
 =x^{-(nb_C-s)}h_C(x)+(x-1)\sum_{a=1}^{n}x^{a(\nu-1)} ,
\]
since $\dim\mathcal T_j=\dim\mathcal V_j-1$ exactly when $j=a(\nu-1)$ with
$1\le a\le n$.  By Proposition~\ref{prop:spec-graded},
$\operatorname{gr}\mathcal V$ is generated by the belief cells in degree
one and the class of $c$ in degree $\nu-1$, its degree-$0$ and
degree-$2s$ parts are one-dimensional, and $(x,y)\mapsto(x,y)_\lambda$
induces perfect pairings $\operatorname{gr}_i\times
\operatorname{gr}_{2s-i}\to\mathbb C$ that factor through the product into
$\operatorname{gr}_{2s}$, since $\mathcal V_{i-1}\perp\mathcal V_{2s-i}$
and $\mathcal V_{2s-1}=\mathcal V_0^\perp$.  So
$\operatorname{gr}\mathcal V$ is an Artinian Gorenstein algebra of socle
degree $2s$.

\begin{remark}
For $i=2s-1$, Proposition~\ref{prop:spec-graded}(ii) says that
\[
 \sum_{p\in\mathcal P}\frac{x_p}{c_p^{2q-1}\Delta_p}=0\qquad
 (x\in\mathcal V_{2s-1}),
\]
a weighted Euler--Jacobi vanishing.  Soprunov proves an analogous
vanishing for toric complete intersections: the sum over the common zeros
of a Laurent polynomial supported in the interior of the Minkowski sum of
the Newton polytopes, divided by the toric Jacobian, is zero, under
nondegeneracy assumptions~\cite[Thm.~2.4, Cor.~2.5]{Sop}.  Here the BP
variables are normalized rational functions, the degree is the total
degree in the belief cells together with weight $\nu-1$ for $c$, and the
weight $c_p^{1-2q}\Delta_p^{-1}$ comes from the Koszul duality rather than a
toric residue.  We do not identify the two notions of degree.
\end{remark}

\subsection{Degree one and the common scale}\label{sec:spec-app-scale}

\begin{lemma}\label{lem:spec-cycle-value}
Let $H$ have exactly one cycle, with trees absorbed, diagonal matrices
$\Psi_j$ of vertex weights and edge matrices $W_j$ around the cycle, and let
$T=\prod_j\Psi_jW_j$ be the transfer matrix.  For generic weights the
admissible roots correspond to the $q$ eigenvalues $\Lambda$ of $T$, the
messages determining the corresponding left and right eigenlines, and
the Bethe value of the root is $\Lambda$.
\end{lemma}

\begin{proof}
Write $u_j,v_j$ for representatives of the messages arriving at $j$
from $j+1,j-1$ along the cyclically ordered edges.  The BP equations are
\[
 W_j\Psi_{j+1}u_{j+1}=\gamma_ju_j,\qquad
 W_j^{\mathsf T}\Psi_jv_j=\gamma'_jv_{j+1}.
\]
Thus $\Psi_j u_j$ and $v_j^{\mathsf T}$ are right and left eigenvectors
of the product starting at $\Psi_j W_j$, with eigenvalues
$\prod_i\gamma_i$ and $\prod_i\gamma'_i$.  Their pairing is
$f_j=v_j^{\mathsf T}\Psi_j u_j$, which must be nonzero, so the eigenvalues
agree.  Conversely, for a simple eigenvalue $\Lambda$ the paired
eigenlines propagate uniquely around the cycle, since all factors are
invertible.  Their pairing is nonzero at each vertex.  The denominator
$v_{j+1}^{\mathsf T}W_j^{-1}u_j=f_{j+1}/\gamma_j$ is nonzero as well.
Consequently the root is admissible and
$c_p=\prod_j f_j/\prod_j(f_{j+1}/\gamma_j)=\prod_j\gamma_j=\Lambda$.
\end{proof}

\begin{lemma}\label{lem:spec-tangent}
At every root, $d\log c_p=\sum_i\beta_i(p)\,d\log w_i$, the sum running
over all weight cells $w_i$ and $\beta_i$ denoting the corresponding vertex
or edge belief.  Consequently, with $F'=\mathbb C(c_p:p\in\mathcal P)$
and $L$ a splitting field of the roots over $K$,
\[
 \mathcal T_1\otimes L
 =\operatorname{span}_L\bigl\{(\partial c_p/c_p)_p:\partial\in
 \operatorname{Der}_{\mathbb C}(F',L)\bigr\}
 =\Bigl\{-\frac{(\partial\chi)(c)}{c\,\chi'(c)}:\partial\in
 \operatorname{Der}_{\mathbb C}(F)\Bigr\}\otimes L,
\]
where $\partial\chi$ differentiates the coefficients.  In particular
$\mathcal T_1$ and every $\mathcal T_j$ are spanned by functions that
descend, and $\dim\mathcal T_1=\operatorname{trdeg}_{\mathbb C}F$.
\end{lemma}

\begin{proof}
At a critical point the variation of $R$ through the messages vanishes, so
only the explicit weight dependence contributes.  For a vertex cell it is
the derivative of $f_v$, which gives the vertex belief.  For an edge cell,
$dW_e^{-1}=-W_e^{-1}(dW_e)W_e^{-1}$ and the BP equations at the two ends
turn the two vectors into cavity vectors, giving the normalized edge
belief.  The vertex beliefs sum to $1$, so the constants are included.
In characteristic zero the Euler derivations of $K$ extend uniquely to $L$
and span $\operatorname{Der}_{\mathbb C}(L)$, and restriction to $F'$ is
onto $\operatorname{Der}_{\mathbb C}(F',L)$.  This proves the first
equality.  For the second, differentiate $\chi(c_p)=0$; as $F'/F$ is finite
and separable, derivations of $F$ extend uniquely to $F'$, and
$c\chi'(c)$ is a unit of $\mathcal D$.  The dimension of the logarithmic
tangent space is $\operatorname{trdeg}F'=\operatorname{trdeg}F$.
\end{proof}

\begin{lemma}\label{lem:spec-hodge-coefficient}
Let $H$ be connected with $\nu\ge2$ and let $C$ be its $2$-core.  Let $h$
be the number of vertices of degree at least three in $C$, and $l$ the
number of maximal paths of $C$ between such vertices whose interior
vertices are two-valent, paths returning to their initial vertex
included.  Put $\varepsilon_\nu=1$ if $\nu=2$ and $\varepsilon_\nu=0$ if
$\nu\ge3$.  Then the polynomial of Proposition~\ref{prop:model-hodge}
satisfies
\[
 [t^{B_0-s}]\mathcal H_{H,q}=1,\qquad
 [t^{B_0-s+1}]\mathcal H_{H,q}=[t^{B_0+s-1}]\mathcal H_{H,q}
 =nh+n^2l+\varepsilon_\nu .
\]
\end{lemma}

\begin{proof}
We use the state sum~\eqref{eq:model-hodge}, in which the leg $i$ of a
vertex carries the label $r_i=r_{e(i)}$ of its edge.  For a vertex with
leg set $I$ and labels $r=(r_i)_{i\in I}$, $[x^r]F_I(x;t)^a$ is the sum,
over the sequences $(A_1,\ldots,A_a)$ of subsets of $I$ of size at least
two in which each leg $i$ lies in exactly $r_i$ members, of
$\prod_m(t+\cdots+t^{|A_m|-1})$.  We call these sequences
\emph{$r$-sequences of length $a$}.

\emph{Reduction to $C$.}  At a vertex of degree one $F_I=0$, so only the
label $0$ contributes, with factor $1$.  A leg with label $0$ lies in no
member of an $r$-sequence and can be deleted from $I$ without changing
$\mu_q$.  Removing leaves one at a time gives
$\mathcal H_{H,q}=t^{n(b-b_C)}\mathcal H_{C,q}$ with $b_C=|E(C)|$, and
$B_0-nb_C=n(b-b_C)$.  So we may assume $H=C$.

\emph{Paths.}  At a two-valent vertex $F_I=t\,x_1x_2$, so the vertex
factor is $t^{r_1}$ if $r_1=r_2$ and $0$ otherwise.  Only labellings that
are constant along each maximal path $P$ contribute; write $r_P$ for the
label.  If $P$ has $k_P$ edges, its edges and interior vertices
contribute $t^{k_P(n-r_P)+(k_P-1)r_P}=t^{k_Pn-r_P}$.  Let $\mathcal B$ be
the set of the $h$ vertices of degree at least three and $k_v\ge3$ the
degree of $v\in\mathcal B$.  Each path has two end legs at vertices of
$\mathcal B$, distinct even for a returning path, so
$\sum_{v\in\mathcal B}k_v=2l$; and $l-h=\nu-1$, so $n(l-h)=s$.  Hence
$\mathcal H_{C,q}$ is the sum, over the labellings $(r_P)$ of the paths
and over the choices of an $r$-sequence $\sigma_v$ of some length
$a_v\le n$ at each $v\in\mathcal B$, of
\[
 t^{B_0-\sum_Pr_P}\prod_{v\in\mathcal B}\prod_{A\in\sigma_v}
 (t+\cdots+t^{|A|-1}).
\]
Put $u_P=n-r_P\ge0$ and $d_v=n-a_v\ge0$.  The term of a choice is
$t^{B_0-s+D}(1+\gamma t+\cdots)$, where $D=\sum_Pu_P-\sum_vd_v$ and
$\gamma$ is the number of members of size at least three in all the
$\sigma_v$.  A leg $i$ at $v$, lying on the path $P(i)$, belongs to at
most all $a_v$ members, so $r_{P(i)}\le a_v$, that is
$u_{P(i)}\ge d_v$.  Summing over the $2l$ end legs,
\begin{equation}\label{eq:spec-hodge-D}
 D=\frac12\sum_{v\in\mathcal B}\sum_{i\in I_v}u_{P(i)}-\sum_{v\in\mathcal B}d_v
 \ \ge\ \sum_{v\in\mathcal B}\Bigl(\frac{k_v}2-1\Bigr)d_v\ \ge\ 0 .
\end{equation}
So $[t^{B_0-s}]\mathcal H$ is the number of choices with $D=0$, and
$[t^{B_0-s+1}]\mathcal H$ is the sum of $\gamma$ over the choices with
$D=0$ plus the number of choices with $D=1$.

\emph{$D=0$.}  By~\eqref{eq:spec-hodge-D} all $d_v=0$, and then all
$u_P=0$.  Every leg lies in all $n$ members, so $\sigma_v=(I_v,\ldots,I_v)$
is unique.  This gives $[t^{B_0-s}]\mathcal H=1$, and since all members
have size $k_v\ge3$, $\gamma=nh$.

\emph{$D=1$.}  By~\eqref{eq:spec-hodge-D},
$\sum_v(k_v/2-1)d_v\le1$, and a nonzero term is at least $\frac12$, with
equality only if $k_v=3$ and $d_v=1$.  So exactly one of the following
holds.
\begin{enumerate}
\item[(a)] All $d_v=0$.  Then one path $P$ has $u_P=1$ and all others
$u=0$.  All $a_v=n$; the legs not on $P$ lie in every member and each end
leg of $P$ in all but one.  If the ends of $P$ are distinct, the omitted
member is chosen independently at both ends, and every member keeps size
at least $k_v-1\ge2$: $n^2$ choices.  If $P$ returns to $v$, its two
legs are omitted from members $m,m'$; for $m=m'$ that member has size
$k_v-2$, allowed if and only if $k_v\ge4$.  This gives $n^2-n$ choices if
$k_v=3$ and $n^2$ otherwise.
\item[(b)] One vertex $v$ has $d_v=1$ and $k_v\in\{3,4\}$, and all other
$d_w=0$.  Then $\sum_Pu_P=2$, and every leg at $v$ lies on a path with
$u\ge1$.  These $k_v\ge3$ legs lie on at most two paths, each meeting $v$
in at most two legs, so a path returns to $v$.  If $k_v=3$, there are a
path $P_0$ returning to $v$ and the path $P_1$ of the third leg, ending at
some $w\ne v$, with $u_{P_0}=u_{P_1}=1$ and all other $u=0$.  At $v$ all
$n-1$ members contain the three legs; at $w$ the leg of $P_1$ is omitted
from one of the $n$ members; elsewhere $\sigma$ is unique.  This gives
$n$ choices for each path returning to a vertex of degree three.  If
$k_v=4$, both paths at $v$ return to $v$; as $C$ is connected it consists
of $v$ and these two paths, so $\nu=2$, and there is one choice.
\item[(c)] One vertex $v$ has $k_v=3$, $d_v=2$, and all other $d_w=0$.
Then $\sum_Pu_P=3$, while the three legs at $v$ lie on at least two
distinct paths with $u\ge2$.  This is impossible.
\item[(d)] Two vertices $v,w$ have $k=3$ and $d=1$, and all other $d=0$.
Then equality holds in~\eqref{eq:spec-hodge-D}, so $u_{P(i)}=d_{v(i)}$
for every end leg $i$ at its vertex $v(i)$.  The paths at $v$ and $w$ have $u=1$
and the others $u=0$, so no path joins $\{v,w\}$ to another vertex.  By
connectedness $C$ consists of $v$, $w$ and three paths, $\nu=2$, and there
is one choice.
\end{enumerate}
The terms $-n$ in (a) and $+n$ in (b) for the paths returning to vertices
of degree three cancel.  The last cases of (b) and (d) need $\nu=2$.
Conversely, if $\nu=2$ then $\sum_v(k_v-2)=2(l-h)=2$, so $C$ has either
one vertex of degree four, with both paths returning to it, or two
vertices of degree three and three paths with ends among them; in the
first case the last case of (b) occurs exactly once and (d) does not, and
in the second case (d) occurs exactly once and the last case of (b) does
not.  Hence $[t^{B_0-s+1}]\mathcal H=nh+n^2l+\varepsilon_\nu$.
The last equality is the symmetry
$\mathcal H_{H,q}(t)=t^{2B_0}\mathcal H_{H,q}(t^{-1})$.
\end{proof}

\begin{lemma}\label{lem:spec-linear-rank}
Let $H$, $C$, $h$ and $l$ be as in Lemma~\ref{lem:spec-hodge-coefficient},
with generic weights.
\begin{enumerate}
\item[(i)] Let $S$ be a pendant tree of $H$ attached to $C$ at $v$.  For
every belief cell $\beta_i$ on $S$ there are $\kappa_{i,a}\in K$ with
$\beta_i=\sum_a\kappa_{i,a}\beta_{v,a}$ at every root, $\beta_v$ being the
vertex belief at $v$.  Let $P$ be a path of $C$ whose interior vertices
are two-valent.  At every root the belief cells of the edges and interior
vertices of $P$ are linear combinations, with coefficients in $K$
independent of the root, of the cells of the belief of any single edge of
$P$.  If the ends of $P$ are distinct, the same holds for the belief of
the edge obtained by contracting $P$ as in Lemma~\ref{lem:model-wiring},
and conversely.  In particular $H$, $C$ and the graph obtained from $C$
by these contractions have the same spaces $\mathcal T_j$.
\item[(ii)] $\dim\mathcal T_1=1+nh+n^2l$.
\end{enumerate}
\end{lemma}

\begin{proof}
(i) On a tree, the BP messages are partial partition functions up to
scalar factors.  Let $\rho(a)$ be $\phi_v(a)$ times the product of the
messages arriving at $v$ along edges not in $S$, let $Z_S(a)$ be the sum
of the products of the weights of $S$ other than $\phi_v$ over the
configurations of $S$ with state $a$ at $v$, and $Z_{S,i}(a)$ the part of
this sum in which the cell $i$ is used.  Then $\beta_{v,a}$ and $\beta_i$
are $\rho(a)Z_S(a)$ and $\sum_a\rho(a)Z_{S,i}(a)$ divided by the same
normalizer $\sum_a\rho(a)Z_S(a)$, so
$\kappa_{i,a}=Z_{S,i}(a)/Z_S(a)$, which is defined for generic weights.

Let $P$ have vertices $v_0,\ldots,v_k$ and edges $e_j=v_{j-1}v_j$, where
$v_0=v_k$ is allowed, and put $\Psi_j=\operatorname{diag}(\phi_{v_j})$ for
$0<j<k$.  Let $g$ and $g'$ be the cavity vectors of the end legs
$(v_0,e_1)$ and $(v_k,e_k)$.  Along the two-valent interior the cavity
vectors are propagated by $\Psi_jW_{e_j}^{\mathsf T}$ in one direction
and by $\Psi_jW_{e_{j+1}}$ in the other, up to scalars.  With
$P_j=W_{e_1}\Psi_1\cdots W_{e_{j-1}}\Psi_{j-1}$,
$Q_j=\Psi_jW_{e_{j+1}}\cdots\Psi_{k-1}W_{e_k}$ and
$T_P=P_jW_{e_j}Q_j$, which does not depend on $j$, the belief of $e_j$
is therefore
\[
 \beta_{e_j}(a,b)=W_{e_j}(a,b)\,\bigl(P_j^{\mathsf T}X_PQ_j^{\mathsf T}\bigr)(a,b),
 \qquad X_P=\frac{g\,g'^{\mathsf T}}{g^{\mathsf T}T_Pg'} .
\]
Thus every $\beta_{e_j}$ is linear in $X_P$, and conversely
$X_P=(P_j^{\mathsf T})^{-1}\bigl(\beta_{e_j}/W_{e_j}\bigr)(Q_j^{\mathsf T})^{-1}$,
the division being cellwise; for generic weights the cells of $W_{e_j}$
are nonzero and $P_j,Q_j$ are invertible.  The interior vertex beliefs
are marginals of adjacent edge beliefs.  If $v_0\ne v_k$, the contracted
edge has matrix $T_P$, its two cavity vectors are $g$ and $g'$, and its
belief is $T_P(a,b)X_P(a,b)$.  The last statement follows because the
spans of the belief cells, constants included, coincide, and
$\mathcal T_j$ is spanned by the products of at most $j$ elements of that
span.

(ii) By (i) we may replace $H$ by $C$ with absorbed weights; these are
again generic by Lemma~\ref{lem:model-wiring}, and $h$, $l$ and
$\mathcal T_1$ do not change.  Since $f_{q,\infty}$ has no zero on $\mathcal P$,
$\dim\mathcal V_1=\dim H_1$, where $H_1=F^{B_0+s-1}$.  The graded pieces
of $F^\bullet$ on the Koszul fibre have the dimensions
$[t^p]\mathcal H_{C,q}$ (Proposition~\ref{prop:model-lattice}(1)).  So
by Lemma~\ref{lem:spec-hodge-coefficient}
\[
 \dim H_1=[t^{B_0+s}]\mathcal H_{C,q}+[t^{B_0+s-1}]\mathcal H_{C,q}
 =1+nh+n^2l+\varepsilon_\nu .
\]
By Lemma~\ref{lem:spec-generation} with $D=1$, $\mathcal V_1=\mathcal T_1$
if $\nu\ge3$, and $\mathcal V_1=\mathcal T_1+\mathbb Cc$ if $\nu=2$; in
the latter case $c\notin\mathcal T_1$ by Lemma~\ref{lem:spec-extra} with
$a=1$.  Hence $\dim\mathcal T_1=\dim\mathcal V_1-\varepsilon_\nu
=1+nh+n^2l$.  Neither Lemma~\ref{lem:spec-generation} nor
Lemma~\ref{lem:spec-extra} uses the present lemma.
\end{proof}

For two vertices joined by three parallel edges and $q=3$ one has
$\mathcal H=t^4(1+17t+51t^2+17t^3+t^4)$, so $\dim\mathcal V_1=18$ and
$\dim\mathcal T_1=17=1+2\cdot2+4\cdot3$.

\begin{lemma}\label{lem:spec-marginals}
Let $\hat\beta_i=w_i\,\partial\log Z_H/\partial w_i$ be the true marginals, and let
$\lambda$ and $u$ be as in Section~\ref{sec:spec-scale}.  Then
$\sum_p\lambda_pu_p^2\ne0$ and, for every cell $i$,
\[
 \hat\beta_i=\frac{\sum_p\lambda_pu_p^2\,\beta_i(p)}{\sum_p\lambda_pu_p^2}.
\]
The right side does not depend on the choice of $u$ modulo
$\mathcal V_{s-1}$, nor on the scale of $\lambda$.  Consequently, if
$\lambda_0\in\mathcal D$ spans the line of $\lambda$ and $u\in\mathcal D$,
then $\mathsf L(x)=\operatorname{Tr}(\lambda_0u^2x)/\operatorname{Tr}(\lambda_0u^2)$,
with $\operatorname{Tr}$ the trace of $\mathcal D$ over $F$, is an
$F$-linear functional $\mathcal D\to F$ with $\mathsf L(1)=1$, and its
linear extension to functions on $\mathcal P$ satisfies
$\mathsf L(\beta_i)=\hat\beta_i$.
\end{lemma}

\begin{proof}
Write $(x,y)=(x,y)_\lambda$.  By the proof of
Proposition~\ref{prop:spec-graded}(ii), the Bethe pairing of
$f_{q,\infty}x$ and $f_{q,\infty}y$ is a nonzero constant multiple of
$(x,y)$.  Let $a\in H_s$ be a lift of the middle class and
$\tilde a=f_{q,\infty}^{-1}a\in\mathcal V_s$.  By
Lemma~\ref{lem:model-insertion}, for every belief cell $\beta$,
\begin{equation}\label{eq:spec-insertion}
 \beta\tilde a\in\mathcal V_s,\qquad(\tilde a,\tilde a)\ne0,\qquad
 (\tilde a,\beta\tilde a)=\hat\beta\,(\tilde a,\tilde a).
\end{equation}

\emph{The orthogonal of $\mathcal T_s$.}  By
Proposition~\ref{prop:spec-graded}(ii), $\mathcal V_{s-1}=\mathcal V_s^\perp$,
so $\mathcal V_{s-1}\perp\mathcal V_s$ and
$\dim\mathcal V_{s-1}+\dim\mathcal V_s=N$; by (iii),
$\mathcal V_{s-1}\subseteq\mathcal T_s$ and $\mathcal T_s$ is a
hyperplane of $\mathcal V_s$.  Hence $\mathcal T_s^\perp$ contains
$\mathcal V_{s-1}$ with
$\dim\mathcal T_s^\perp=\dim\mathcal V_{s-1}+1$.  Every element of
$\mathcal T_s$ is a sum of an element of
$\mathcal T_{s-1}\subseteq\mathcal V_{s-1}$ and products $\beta y$ with
$y\in\mathcal T_{s-1}$, and $(\tilde a,\beta y)=(\beta\tilde a,y)=0$ by
\eqref{eq:spec-insertion}.  So $\tilde a\in\mathcal T_s^\perp$, and
$\tilde a\notin\mathcal V_{s-1}$ because $(\tilde a,\tilde a)\ne0$.
Therefore
\begin{equation}\label{eq:spec-Ts-perp}
 \mathcal T_s^\perp=\mathcal V_{s-1}\oplus\mathbb C\tilde a .
\end{equation}

\emph{The element $u$.}  By its definition $u\in\mathcal V_s$ and the
class of $u$ in $\mathcal V_s/\mathcal V_{s-1}$ is orthogonal to the image
of $\mathcal T_s$; since $\mathcal V_{s-1}\perp\mathcal V_s$, this means
$u\in\mathcal T_s^\perp$.  Moreover $u\equiv c^n$ modulo $\mathcal T_s$,
and $c^n\notin\mathcal T_s$ by Proposition~\ref{prop:spec-graded}(iii)
(Lemma~\ref{lem:spec-extra} with $a=n$).  By~\eqref{eq:spec-Ts-perp},
$u=\xi\tilde a+v$ with $\xi\ne0$ and $v\in\mathcal V_{s-1}$.

\emph{The identity.}  Since $(\tilde a,v)=(v,v)=0$, we get
$(u,u)=\xi^2(\tilde a,\tilde a)\ne0$.  For a belief cell $\beta$,
$\beta v\in\mathcal V_1\mathcal V_{s-1}\subseteq\mathcal V_s$ by
Proposition~\ref{prop:spec-graded}(i), and $\beta\tilde a\in\mathcal V_s$;
so $(v,\beta\tilde a)=(\tilde a,\beta v)=(v,\beta v)=0$ and
$(u,\beta u)=\xi^2(\tilde a,\beta\tilde a)=\hat\beta(u,u)$.
This is the displayed formula for the cells of the graph on which the
spaces are computed, namely $C$ with absorbed weights; the marginal of a
cell of $C$ is the same for the original and the absorbed weights, since summing the trees preserves the weight of each fixed core
configuration after absorption.  For a
cell $i$ on a pendant tree attached at $v$, the exact marginal satisfies
$\hat\beta_i=\sum_a\kappa_{i,a}\hat\beta_{v,a}$ with the
$\kappa_{i,a}=Z_{S,i}(a)/Z_S(a)$ of Lemma~\ref{lem:spec-linear-rank}(i),
by the same factorization of the partition function at $v$, and the
formula follows by linearity.  The same computation with $u$ replaced by
$u+v'$, $v'\in\mathcal V_{s-1}$, shows that both sums are unchanged,
since $(u,v')=(v',v')=(\beta u,v')=(v',\beta v')=0$.

\emph{Descent.}  The line of $\lambda$ and the element $u$ descend
(Section~\ref{sec:spec-scale}), so we may take $\lambda_0,u\in\mathcal D$.
Then $\operatorname{Tr}(\lambda_0u^2x)=\sum_p\lambda_{0,p}u_p^2x_p\in F$ for
$x\in\mathcal D$, and $\operatorname{Tr}(\lambda_0u^2)\ne0$ by the first
part.
\end{proof}

\begin{proof}[Proof of Proposition~\ref{prop:spec-scale}(ii)]
Define $\omega(\partial)=\mathsf L\bigl(-(\partial\chi)(c)/(c\chi'(c))\bigr)$
for derivations $\partial$ of $F$ into $K$, with $\mathsf L$ from
Lemma~\ref{lem:spec-marginals}.  By Lemma~\ref{lem:spec-tangent}, for the
Euler derivation $\partial=w_i\,\partial/\partial w_i$ of $K$ restricted to $F$ the
argument is $(\beta_i(p))_p$, so $\omega(\partial)=\hat\beta_i=\partial\log Z_H$.
Thus $\omega\in\Omega^1_{F/\mathbb C}$ maps to $d\log Z_H$.  If $Z_H$
were transcendental over $F$, then $dZ_H$ would be free over
$\Omega^1_{F/\mathbb C}\otimes F(Z_H)$, a contradiction; so $Z_H$ is
algebraic over $F$.  In a normal closure, every conjugate $Z'$ satisfies
$d\log Z'=\omega$, hence $Z'/Z_H$ is a constant, and the constants are
$\mathbb C$.  The map from the Galois group to $\mathbb C^\times$ sending
$\tau$ to $\tau(Z_H)/Z_H$ is a homomorphism, since constants are fixed,
with image a finite cyclic group of order $k=[F(Z_H):F]$.  Hence
$Z_H^k$ is fixed, $Z_H^k\in F$.
\end{proof}

\begin{proof}[Proof of Proposition~\ref{prop:spec-scale}(i)]
Let $e$ be a section as in Proposition~\ref{prop:model-denominator}(3)
and $f_1$ the section of Lemma~\ref{lem:spec-sections}; both are global
untwisted sections, so $\mathcal B_z(e(1-z),e(z))$ and
$\mathcal B_z(e(1-z),f_1(z))$ are constant in $z$.  The first is
$(-1)^{B_0}Z_H$.  Evaluating the second at $z=1$, where $e(0)=e_0$, gives
$\mathcal B_1(e_0,f_1(1))=(-1)^{B_0}\ell_1(f_1(1))=(-1)^{B_0}$.

At infinity, $e_\infty/f_{q,\infty}\in\mathcal V_s$ and its class is the
middle class, so it is an element $\tilde a$ as in the proof of
Lemma~\ref{lem:spec-marginals}.  By~\eqref{eq:spec-Ts-perp} and the
decomposition $u=\xi\tilde a+v$ there,
$e_\infty/f_{q,\infty}\equiv\kappa u$ modulo $\mathcal V_{s-1}$ with
$\kappa=\xi^{-1}$, $u$ being as in Section~\ref{sec:spec-scale}.  By
Lemma~\ref{lem:spec-sections}(ii),
$f_{1,\infty}/f_{q,\infty}=(a_1/a_q)c^n=(a_1/a_q)(u+\pi c^n)$ with
$\pi c^n\in\mathcal T_s$.  Lower filtration steps do not contribute to
the middle pairing.  Write
$\mathcal B_\infty(f_{q,\infty}x,f_{q,\infty}y)=\mathfrak{b}\sum_p\lambda_px_py_p$.
The constant $\mathfrak{b}$ is nonzero and independent of the weights: the local
residue at $p$ is $R(p)$ times the square of the coefficient of the volume
form, divided by $\det\operatorname{Hess}\log R=(-1)^{B_0}\Delta_p$; in
coordinates moving the root to the origin the coefficient of $\Omega$ is
constant, and the remaining factors are $a_q^2$ and conventions.  Hence
\[
 \kappa\,\frac{a_1}{a_q}\,\mathfrak{b}\sum_p\lambda_pu_p^2=(-1)^{B_0},\qquad
 \kappa^2\mathfrak{b}\sum_p\lambda_pu_p^2=(-1)^{B_0}Z_H ,
\]
so $\kappa=Z_Ha_1/a_q$ and
\[
 \mathfrak{b}\Bigl(\frac{a_1}{a_q}\Bigr)^2\sum_p\lambda_pu_p^2=\frac{(-1)^{B_0}}{Z_H}.
\]
The line of $\lambda$ descends (Section~\ref{sec:spec-scale}); write
$\lambda=\kappa'\lambda_0$ with $\lambda_0\in\mathcal D$.  Since $u$
descends, $\operatorname{Tr}(\lambda_0u^2)\in F$ is nonzero
(Lemma~\ref{lem:spec-marginals}) and
$\kappa'=(-1)^{B_0}(a_q/a_1)^2/(\mathfrak{b} Z_H\operatorname{Tr}(\lambda_0u^2))$.
Hence $Z_H\lambda$ descends.  As $c$ descends,
$Z_H/(c^{2q-1}\Delta_p)$ and then $\Delta_p/Z_H$ descend.  If $Z_H\in F$
then $(\Delta_p)$ descends; conversely, if $(\Delta_p)$ descends then
$Z_H$ is the common value of the descending function
$\Delta_p\cdot(\Delta_p/Z_H)^{-1}$, a constant element of $\mathcal D$,
which lies in $F$.
\end{proof}

By (ii), $d\log\Delta_p=d\log(\Delta_p/Z_H)+\omega$ also descends:
conjugate models with matching Bethe values have the same logarithmic
derivatives of their update determinants.

\subsection{Stationary expansions and descent}\label{sec:spec-app-series}

\begin{proof}[Proof of Proposition~\ref{prop:spec-series}]
Choose Morse coordinates $y$ at $p$ with $\log(R/c_p)=-\sum_iy_i^2/2$,
$2B_0$ variables in all.  For a top form with local coefficient $\varphi(y)$,
define $\Phi_p$ by replacing each monomial $\prod_iy_i^{m_i}$ by $0$ if
some $m_i$ is odd and by $\prod_i(m_i-1)!!\,z^{-m_i/2}$ otherwise, and
multiplying by $(2\pi)^{B_0}z^{-B_0}$ and by $\Delta_p^{1/2}$.  Without the
last factor this is the formal Gaussian expansion of the integral of
$R^z$ times the form, with the factor $c_p^z$ removed.  Since $\Pi(z)^b$
has leading term $z^{B_0}/(n!)^b$, the leading term of that expansion for
$E_0$ is $C_p=(2\pi)^{B_0}g(0)/(n!)^b$, where $g(0)$ is the coefficient
of $\Omega$ at $p$ in Morse coordinates, and the local computation of
Appendix~\ref{app:periods} gives $C_p^2=1/\Delta_p$ (it uses
$\det\operatorname{Hess}\log R=(-1)^{B_0}\Delta_p$ and the fact that the
coefficient of $\Omega$ is the same constant at all roots in coordinates
centred at the root).  We choose the square root so that $\Phi_p(E_0)$
has leading term $1$.  Thus $\Phi_p$ is the formal Gaussian expansion
with the factor $c_p^z/\sqrt{\Delta_p}$ removed, and the removed factor
involves the weights only through $c_p$ and $\Delta_p$.

$\Phi_p$ kills the images of $\partial_{y_i}-zy_i$, which are the top
boundaries of the localized formal complex.  Infinitesimal changes of
coordinates are Lie derivatives of the whole product and are killed by the
same integration by parts; linear changes of Morse coordinates are
orthogonal and their orientation signs cancel in the normalization;
higher-order changes are joined to the linear part by
$y\mapsto t^{-1}g(ty)$.  Each order in $1/z$ involves finitely many terms.

To see the map on completed lattices, work over an algebraic closure
$L$ of $K$ and set $\epsilon=1/z$.  Restrict a class first to an affine
neighbourhood of $p$ and then to its formal germ, modulo each power of
$\epsilon$.  In top degree a representative $a(y,\epsilon)\,dy$ in the
infinity chart corresponds to $z^{B_0}a(y,1/z)\,dy$ in the finite chart,
by the transition $\epsilon^{2B_0-B_0}$ of Section~\ref{sec:model}.
This cancels the Gaussian factor $z^{-B_0}$.  The moment rule therefore
takes values in $L[[\epsilon]]$, kills the images of
$\epsilon\partial_{y_i}-y_i$ and reduces modulo $\epsilon$ to
$(n!)^b a(0,0)/g(0)$.  The completed source is free of rank $N$ by
Proposition~\ref{prop:model-lattice}.  On $E_0,\ldots,E_{N-1}$ the
matrix of the reductions is $(c_p^j)_{p,j}$, with nonzero determinant.
Thus the sum of the maps is an isomorphism onto $L[[\epsilon]]^N$.

Multiplication by $R$ inserts $c_p\exp(-\sum_i y_i^2/2)$.  For an even
monomial $y^{2\alpha}$ the exponential changes its moment by the factor
$(1+1/z)^{-B_0-|\alpha|}$ by the binomial series, exactly the change
from $z$ to $z+1$ including the Gaussian prefactor.  This proves the
shift formula and hence the formula for $E_j$.  Differentiating the
removed factor $c_p^z\Delta_p^{-1/2}$ gives the connection formula,
since coordinate-moving terms vanish by the same integration by parts.

Use $E_0,\ldots,E_{N-1}$ as a frame and expand $E_N$.  At infinity the
coefficient matrix is the Vandermonde matrix of the $c_p$, so there is a
unique monic relation $\sum_{j=0}^Ng_j(z)E_j=0$ with $g_j\in K(z)$ and
$\sum_jg_j(\infty)X^j=\chi(X)$.  Sections are separated by their integer
readings (Appendix~\ref{app:periods}), and $\ell_M(E_j(M))=A_{M+j}$.
Hence, after clearing denominators, a tuple $(g_j)\in K[z]^{N+1}$ is a
multiple of the relation exactly when $\sum_jg_j(M)A_{M+j}=0$ for all
large integers $M$.  These tuples span a line over $K(z)$, and the
argument in the proof of Corollary~\ref{cor:spec-incl} (a linear system
with coefficients in $F_{\rm cov}$ for the coefficients of tuples of
minimal degree) shows that the line contains a nonzero tuple in
$F_{\rm cov}[z]^{N+1}$.  Normalizing by $g_N=1$ gives
$g_j\in F_{\rm cov}(z)$.  Substituting $\Phi_p(E_j)=c_p^jD_p(z+j)$ gives
$\sum_jg_j(z)c_p^jD_p(z+j)=0$.  Write
$g_j(z)=g_j(\infty)+g_{j,1}z^{-1}+O(z^{-2})$.  The coefficient of
$z^{-1}$ in this relation is $d_{p,1}\chi(c_p)+\sum_jg_{j,1}c_p^j$, so
$\sum_jg_{j,1}c_p^j=0$.  If two solutions with leading term $1$ first
differ at $z^{-k}$, by $\varepsilon z^{-k}$, the difference satisfies the
same linear relation, and its coefficient of $z^{-k}$ is
$\varepsilon\chi(c_p)=0$.  Its coefficient of $z^{-k-1}$ is
\[
 \varepsilon\Bigl(-k\sum_jjg_j(\infty)c_p^j+\sum_jg_{j,1}c_p^j\Bigr)
 =-k\,c_p\chi'(c_p)\,\varepsilon,
\]
which is nonzero because $c_p\ne0$ and the roots of $\chi$ are simple.  So
$D_p$ is unique.  The same computation on $D_p$ itself shows that the
coefficient of $z^{-k-1}$ determines $d_{p,k}$ from $d_{p,1},\ldots,
d_{p,k-1}$ and the expansions of the $g_j$, with the factor
$-kc_p\chi'(c_p)$; hence $d_{p,k}=R_k(c_p)$ for rational functions
$R_k\in F_{\rm cov}(X)$ whose denominators are products of $k$ and of
powers of $X\chi'(X)$, a unit modulo $\chi$.  Reducing modulo $\chi$ gives
$P_k\in F_{\rm cov}[X]$.
In particular $d_{p,k}$ does not depend on coordinates, absorption of
trees, contraction of two-valent chains or diagonal gauge, since these
preserve all $A_M$ and all $c_p$.
\end{proof}

\begin{proof}[Proof of Proposition~\ref{prop:spec-descent}]
\emph{Finiteness.}  After absorbing trees and two-valent chains, normalize
a reference row and column of each path matrix to ones, collect the
factors at the vertices, and collect the reference-state weights of all
vertices into one overall scale.  Rows and columns of a returning path are
normalized separately.  The remaining $1+nh+n^2l$ parameters generate a
field $K_0$ containing $F_{\rm cov}$, since every $A_M$ is invariant under
diagonal gauge and transforms by the $M$th power of an overall scale.  By
Lemmas~\ref{lem:spec-tangent} and~\ref{lem:spec-linear-rank},
$\operatorname{trdeg}F=1+nh+n^2l=\operatorname{trdeg}K_0$.  Since
$F\subseteq F_{\rm cov}\subseteq K_0$, both extensions are finite.

\emph{Equivalence.}  If $F=F_{\rm cov}$ then $P_k\in F[X]$ by
Proposition~\ref{prop:spec-series}.  Conversely suppose every $P_k$ lies
in $F[X]$.  Let $\Omega_0$ be an algebraic closure of $K$ and $\tau$ an
$F$-embedding of $K_0$ into $\Omega_0$; its image is algebraic over $F$.
Choose a transcendence basis $T$ of $K$ over $K_0$.  It stays
algebraically independent over the algebraic closure of $F$ in
$\Omega_0$, so $\tau$ extends to $K_0(T)$ by $\tau(t)=t$ for $t\in T$, and
then to $K$, which is algebraic over $K_0(T)$.  Since $\tau$ is an
injective $\mathbb C$-homomorphism, $w'=\tau(w)$ is again a generic point
of the weight space, and we obtain a second generic model whose
weights, roots and Bethe values lie in $\Omega_0$.  We match its roots
with those of the first by $c_p$; this is possible because $\tau$ fixes
$\chi\in F[X]$.  Every derivation of $K$ extends uniquely to $\Omega_0$,
since the characteristic is zero.  The Laurent coefficients of the $g_j$ at $z=\infty$ are determined by the
$N$ equations $\sum_jg_j(z)c_p^jD_p(z+j)=0$, whose matrix at infinity is
the Vandermonde matrix of the $c_p$; as the $D_p$ have coefficients
$P_k(c_p)$ with $P_k\in F[X]$, these Laurent coefficients are symmetric in
the roots and lie in $F$.  Hence $\tau(g_j)$, which has the conjugate
Laurent coefficients, equals $g_j$, and the two models satisfy the same
relation.  Therefore the map sending $E_j$ to $E_j$ for
$0\le j<N$ is a rational isomorphism of the two bundles commuting with the
shift, hence matching $E_j$ for all integers $j$.  Both models send $E_j$
to $(c_p^jD_p(z+j))_p$ under $\bigoplus_p\Phi_p$, so the isomorphism
intertwines these two injective maps.  The Bethe values of matched roots
are equal, and so are the logarithmic derivatives of their update
determinants (end of Subsection~\ref{sec:spec-app-scale}).  By the connection
formula of Proposition~\ref{prop:spec-series}, the isomorphism therefore
also commutes with the connection.  Here a weight derivation acts on both
families as the same derivation of $\Omega_0$, not as the derivative in
the cell with the same name.

This isomorphism is regular and invertible at infinity, where both frames
are identified with the roots, and has finitely many poles and zeros at
finite $z$.  Since $S_z$ is regular and invertible for finite $z\ne0$,
integer translation extends it to an isomorphism near all positive integers
from the positive side and near all nonpositive integers from the negative
side; $S_0$ is not used.  In particular it matches the sections
$f_l=E_{-l}/Q_l^{\nu-1}$ and their iterated covariant derivatives.

Finally consider the fibre at $z=1$.  By
Lemma~\ref{lem:spec-W-generation} with $i=2s$,
$\mathcal W_{2s}=H^0(\mathcal U(s))$ is spanned by the sections
$z^a\nabla_If_l$ with $a+|I|+(q-l)(\nu-1)\le 2s$, and since every line
summand of $\mathcal U(s)$ has nonnegative degree, $\mathcal W_{2s}$ spans
the fibre at $z=1$.  Derivations of the first model suffice.  By
Lemma~\ref{lem:spec-sections}(iii), $\ell_1(f_l(1))=\mathbf 1_{l=1}$, and by
horizontality all derivatives of positive length read zero, in both
models.  So the isomorphism preserves $\ell_1$, and
$\ell_1(E_j(1))=A_{1+j}$ gives $\tau(A_{1+j})=A_{1+j}$ for all $j\ge0$.
Hence $\tau$ is the identity on $F_{\rm cov}$; as $\tau$ was arbitrary,
$F_{\rm cov}=F$.  Note that the equality of the two partition functions
was not assumed: the scale enters only through $d\log\Delta_p$, and is
fixed by $A_0=\ell_1(f_1(1))=1$.
\end{proof}

\subsection{Differential relations and the finite test}\label{sec:spec-app-finite}

On the $2$-core write $\phi_{va}$ for the vertex weights, $d_v$ for the
degrees, and $\beta_{va}$ for the vertex beliefs.

\begin{lemma}\label{lem:spec-diffeq}
For every $M\ge0$,
\[
 A_M=(M!)^{|V|-|E|}\sum\ \prod_{v,a}(n_{va}!)^{d_v-1}\phi_{va}^{n_{va}}
 \prod_{e,a,b}\frac{W_{e,ab}^{N_{e,ab}}}{N_{e,ab}!},
\]
the sum running over nonnegative integers $n_{va}$ with
$\sum_an_{va}=M$ and $N_{e,ab}$ whose two margins are the occupation
numbers of the endpoints.  Consequently:
\begin{enumerate}
\item[(i)] for any two distinct rows $a,c$ and columns $b,d$ of an edge
matrix,
\[
 (\partial_{W_{e,ab}}\partial_{W_{e,cd}}
 -\partial_{W_{e,ad}}\partial_{W_{e,cb}})A_M=0;
\]
\item[(ii)] for a vertex $v$ of degree $d\ge2$, distinct states $a,b$ and
a nonempty proper subset $S$ of its legs, written with $v$ on the row side,
\[
 \Bigl[(\theta_b+1)^{d-1-|S|}\prod_{i\in S}Y_i^{ab}
 -\frac{\phi_{va}}{\phi_{vb}}(\theta_a+1)^{|S|-1}
 \prod_{i\notin S}Y_i^{ba}\Bigr]A_M=0,
\]
where $\theta_a=\phi_{va}\partial_{\phi_{va}}$ and
$Y_i^{ab}=\sum_tW_{i,bt}\partial_{W_{i,at}}$.
\end{enumerate}
The same operators, with ordinary derivatives replaced by the connection
and coefficients placed on the left, annihilate the section $f_q$.
\end{lemma}

\begin{proof}
The formula follows from the multinomial count of colourings of the $M$
sheets at each vertex and the probability that a uniform permutation
produces a given edge table from fixed endpoint sequences.  In (i) both
terms return the same table with the same margins, and the factorials
cancel.  In (ii) the legs are distinct edges since there are no loops, so
the operators at different legs commute.  If $A,B$ are the occupation
numbers of $a,b$ before the action of the left term, the right term acts
on $A-1,B+1$.  Fixing the resulting tables, the coefficients to compare are
$(A!B!)^{d-1}(B+1)^{|S|}(B+1)^{d-1-|S|}$ and
$((A-1)!(B+1)!)^{d-1}A^{d-|S|}A^{|S|-1}$, which are equal; the vertex
weights match through the prefactor.  This includes $M=0$.

For $M\ge q$, $\ell_M(f_q(M))=A_{M-q}/Q_q(M)^{\nu-1}$ by
Lemma~\ref{lem:spec-sections}, and for $M<q$ the reading vanishes
identically.  By horizontality the operator applied to $f_q$ has all
readings zero, and by the separation of sections it is zero.
\end{proof}

\begin{proof}[Proof of Proposition~\ref{prop:spec-finite}]
\emph{The function $h$.}  Assume $F\ne F_{\rm cov}$ and let $k$ be the
least index with $P_k\notin F[X]$ (Proposition~\ref{prop:spec-descent}).
The variety of weights with a marked root is irreducible and the values
separate roots, so $\chi$ is irreducible over $K$, hence over $F_{\rm cov}$
and $F$.  Thus $F_{\rm cov}$ and $F(c_p)$ are linearly disjoint over $F$,
and
\[
 h_p=d_{p,k}-\frac{\operatorname{Tr}_{F_{\rm cov}(c_p)/F(c_p)}d_{p,k}}
 {[F_{\rm cov}:F]}
\]
has trace zero and is nonconstant.  Indeed, a constant $h_p$ would
give $d_{p,k}\in F(c_p)$.  Its representative of degree less than $N$
over $F$ would then equal $P_k$ by irreducibility over $F_{\rm cov}$,
contrary to the choice of $k$.
By linear disjointness, the second term is the average of the values
$d^{(2)}_{p,k}$ over the second models obtained from all $F$-embeddings
of $F_{\rm cov}$, matched with the first by $c_p$.  Here each embedding is
extended to $K_0$ and then to $K$ as in the proof of
Proposition~\ref{prop:spec-descent}, so that all second models have
weights in an algebraic closure $\Omega_0$ of $K$, and every derivation of
$K$ is extended uniquely to $\Omega_0$.  The value $d^{(2)}_{p,k}$ is the
image of $P_k$ under the embedding, evaluated at $c_p$, and does not
depend on the extension.

\emph{Comparison of a second model with the first.}  Let $P$ be one of
the operators of Lemma~\ref{lem:spec-diffeq}, of order $m_0$, with
principal symbol $\sigma(w,x)$, where $x_j$ is the symbol variable of
the ordinary derivative $\partial_{w_j}=\partial/\partial w_j$.
Apply $P$, with the coefficients and derivations of the
first model, to the section $f_q^{(2)}$ of a second model.  Divide by
$\Phi_p(f_q)$ in each model.  Since $P_i\in F[X]$ for $i<k$, the
coefficients $d_{p,i}$ with $i<k$ agree in the two models.  The
first-order factors differ by
\[
 \partial_{w_j}\log\frac{D^{(2)}_p(z-q)}{D^{(1)}_p(z-q)}
 =z^{-k}\partial_{w_j}\bigl(d^{(2)}_{p,k}-d^{(1)}_{p,k}\bigr)
 +O(z^{-k-1}),
\]
all other terms agreeing because $c_p$ and $d\log\Delta_p$ descend.  Each
first-order factor has leading term $z\,x_j$ with
$x_j=\partial_{w_j}\log c_p$.  Since $Pf_q^{(1)}=0$, only the terms in
which the difference is chosen once, with leading terms elsewhere,
contribute in order $m_0-1-k$; derivatives falling on coefficients and
lower-order parts of $P$ lose at least one more order.  Hence
$Pf_q^{(2)}$ is regular at finite $z$ and lies in
$\mathcal W^{(2)}_{m_0-1-k}$, and its leading value divided by
$f^{(2)}_{q,\infty}$ is $\sum_j\sigma_{x_j}(w,x)\,
\partial_{w_j}(d^{(2)}_{p,k}-d^{(1)}_{p,k})$.  The spaces $\mathcal V_j$
are the same for both models.  Averaging over the second models,
\[
 \Bigl(\sum_j\sigma_{x_j}(w,x)\,\partial_{w_j}h_p\Bigr)_p
 \in\mathcal V_{m_0-1-k}.
\]
If $m_0-1-k\le0$ the left side is zero: $\mathcal W^{(2)}_0$ consists of
the multiples of $f_q^{(2)}$, the multiple is detected by
$\ell_q(f_q^{(2)}(q))=1$, and the operators have no term of order zero
while all positive-order derivatives of this constant reading vanish.

\emph{Edge directions.}  For the operators (i) the right side is zero.  The
matrix of symbol variables of the edge $e=ij$ is
$g_ig_j^{\mathsf T}/(g_i^{\mathsf T}W_eg_j)$, of rank one.  The gradients
of the $2\times2$ minors span the directions $\dot W_e$ with
$\dot W_eg_j=0$ and $\dot W_e^{\mathsf T}g_i=0$; these fix the inputs of
the marked root and all vertex beliefs and give every direction fixing
the two margins of the edge table.  A model with a marked root, modulo
diagonal gauge and overall scale, has coordinates the vertex beliefs and
the edge tables with those margins: setting all inputs to $1$, the vertex
weights are $\beta_v$ and the edge weights are the table cells divided by
$\beta_v(a)\beta_u(b)$.  The function $h$ is invariant under gauge and under
the overall scale, which acts by $A_M\mapsto t^MA_M$, $c\mapsto tc$ and
preserves the normalized expansions.  Indeed, scaling acts by
automorphisms on both fields in the trace, so normalized trace commutes
with scaling.  Since $h$ is killed by all
table directions, $h_p=h((\beta_v(p))_v)$ for a rational function $h$ of the
vertex beliefs.

\emph{Vertex directions.}  For the operator (ii), with
$U_i=g_{ia}/g_{ib}$, the symbol of $Y_i^{ab}$ is $\beta_{vb}U_i$ and that of
$Y_i^{ba}$ is $\beta_{va}/U_i$, so the two leading symbols have the common
value
$L_S=\beta_{vb}^{d-1}\prod_{i\in S}U_i
=(\phi_{va}/\phi_{vb})\beta_{va}^{d-1}\prod_{i\notin S}U_i^{-1}$.
For this contraction write $u_j'=\log w_j$ and let $\sigma'$ be
the symbol in these coordinates, so
$\sigma'(u',x')=\sigma(w,(x_j'/w_j)_j)$.
With $x_j'=\partial_{u_j'}\log c_p$ the vector field
$\xi=\sum_j\sigma_{x_j}\partial_{w_j}=\sum_j\sigma'_{x_j'}\partial_{u_j'}$
is unchanged.  Along the roots $\sigma'(u',x'(u'))=0$ identically.
Differentiating in $\log\phi_{uc}$ and using
$\partial_{u_j'}x'_{uc}=\partial_{\log\phi_{uc}}x'_j$ (symmetry of mixed
second derivatives of $\log c_p$) gives
$\xi(x'_{uc})=-\partial\sigma'/\partial\log\phi_{uc}$, the derivative of
the explicit dependence at fixed $x'$.  Here $x'_{uc}=\beta_{uc}$
(Lemma~\ref{lem:spec-tangent}), and in logarithmic coordinates the only
explicit dependence of $\sigma'$ on vertex weights is the factor
$\phi_{va}/\phi_{vb}$ in front of the second term, whose symbol at the
root equals $L_S$.  Hence $\xi(\beta_{va})=L_S$, $\xi(\beta_{vb})=-L_S$, and
$\xi$ fixes all other vertex beliefs.  As the order
is $m_0=d-1$,
\[
 \bigl(L_S\,\partial_{v,a-b}h\bigr)_p\in\mathcal V_{d-2-k},
\]
and this is zero when $d-2-k\le0$.  Since $L_S\ne0$ at a generic root,
$\partial_{v,a-b}h=0$ whenever $d\le k+2$.  If $\delta\le k+2$, all
partial derivatives of $h$ vanish and $h$ is constant, a contradiction.
Hence the first non-descending index satisfies $k\le\delta-3$; in
particular $F=F_{\rm cov}$ if $\delta\le3$.

\emph{Finitely many coefficients.}  Let $J=\max(0,\delta-3)$ and
$F_*=F(\operatorname{coeff}P_k:1\le k\le J)\subseteq F_{\rm cov}$.  Repeat
the argument with $F_*$ in place of $F$: $\chi$ is still irreducible over
$F_*$; gauge and overall scale preserve $F_*$, since $c\mapsto tc$ sends
$P_k(X)$ to $P_k(X/t)$; the spaces $\mathcal V_j$ and the logarithmic
derivatives of $\Delta_p$ already descend to $F\subseteq F_*$; and the
proof of Proposition~\ref{prop:spec-descent} applies verbatim over $F_*$.
If $F_*\ne F_{\rm cov}$, the first index $k$ with $P_k\notin F_*[X]$ is
larger than $J$, and the vertex directions give a contradiction.  Hence
$F_{\rm cov}=F_*$.  This bounds the order of the formal series that must
be examined, not the number of covers.
\end{proof}

\subsection{The dual node test}\label{sec:spec-app-node}

Let $C$ be a connected $2$-core with $\nu\ge2$ and $D$ a set of edges.  For
$e\in D$ write
\[
 L_e=s_j^{\mathsf T}W_e^{-1}s_i=x_ey_e+t_e\Xi_e,\qquad
 x_e=\eta_i^{\mathsf T}s_i,\quad y_e=\eta_j^{\mathsf T}s_j,\quad
 \Xi_e=s_j^{\mathsf T}K_es_i ,
\]
with $\eta,K$, the other matrices and the vertex weights independent and
generic, and the $t_e$ independent.  The generic fibre is the original
generic model.  At $t_e=0$ either $e$ is \emph{cut}, $L_e$ becoming
$x_ey_e$, or $e$ is a \emph{node}, $x_e=y_e=0$ with $L_e$ replaced by
$\Xi_e$.  This degenerates the inverse matrices, not the original
interactions.

\paragraph{Choice of the dual side.}  At infinity call the Koszul complex
of $d\log R$ with twist by the denominators the primal side, and that of
$d\log(1/R)$ with twist by the numerators the dual side.  The pairing is
the plain product, and steps whose form degrees add to more than $2B_0$
are orthogonal.  On the dual side the degeneration above is a degeneration
of a numerator, and the relative forms and exact sequences of
Appendix~\ref{app:resonance} apply on this side only.  Their hypotheses
hold: on the resolution of each vertex the linear systems in each leg and
the bilinear systems in each edge are base-point free, so $x,y,\Xi$ can be
chosen transverse to all existing strata; each $t_e=0$ has boundary orders
$\pm1$; and the local block $xy+t\Xi$ is the same as there, the twist lying
outside it.  On any mixture of cuts and nodes the open complement is
affine.  Indeed, on the product of the leg spaces (restricted to the
chosen hyperplanes at nodes), the product of the boundary equations
has positive degree in every positive-dimensional factor, and all
resolution centres lie in the removed locus.  Thus the concentration
argument of Appendix~\ref{app:resonance} applies at each stage.
In each form degree the kernel of the projection to the cut is the
nodal group shifted up one form degree.  The local blocks use disjoint
normal coordinates, so taking this kernel for one edge commutes with
passing to the cut for another, by the termwise exact sequences
\eqref{eq:res-K} on both faces.  Iteration gives the intersection of
the kernels, supported at all nodes.

\begin{lemma}\label{lem:spec-node-degree}
If every connected component of $C-D$ contains a cycle, the part of the
dual side supported at all nodes of $D$ is nonzero and lies in the Hodge
step $F^{B_0-s+|D|}$.  If $C-D$ has $t$ tree components, isolated vertices
included, its lowest step is at least $B_0-s+|D|-nt$.
\end{lemma}

\begin{proof}
The nontrivial character of the double cover is the same for $R$ and
$1/R$, so the state-sum computation of the graded dimensions of
Appendix~\ref{app:foundations} applies to each cut subset.  On a cut edge
factor $C(a_i a_j)$ in \eqref{eq:model-A-hodge-edge} is replaced by
$C(a_i)C(a_j)$, the term $k=n-r_e=0$.  Inclusion--exclusion on the cut
projections therefore gives the following polynomial in the form degrees
of the ambient fibre, with the shifts already included:
\[
 u^{-B_0}\mathcal H_{\rm nodes}(u)=
 \sum_{\substack{0\le r_e\le n\\ r_e<n\ (e\in D)}}
 u^{-\sum_e r_e}\prod_v\mu_q\bigl(r_{e(i)}:i\in I_v;u\bigr).
\]
Here $B_0=n|E(C)|$ and $\mu_q$ is as in Proposition~\ref{prop:model-hodge}.
A monomial of the vertex polynomial coming from the $h_v$th power has
degree at least $h_v$, with $h_v\ge r_e$ for every edge at $v$.  In a
component of $C-D$ with a cycle, all vertices $v$ can be assigned to
distinct incident edges $e(v)$ outside $D$ (choose a cycle and trees
directed towards it); in a tree component all vertices but one can.  For
an assigned vertex $n-h_v\le n-r_{e(v)}$, for the $t$ unassigned vertices
$n-h_v\le n$, and $n-r_e\ge0$ for $e\notin D$, $n-r_e\ge1$ for $e\in D$.
Hence $\sum_e(n-r_e)-\sum_v(n-h_v)\ge|D|-nt$.  The exponent of a term is
at least $\sum_vh_v-\sum_er_e$, which equals this difference minus
$n(|E(C)|-|V(C)|)=s$, so the lowest exponent is at least
$-s+|D|-nt$.  If every component has a cycle, take label $n$ on the edges
of the $2$-cores of the components of $C-D$ and $n-1$ elsewhere; putting
all legs of each vertex into $n-1$ factors and, on the $2$-cores, the legs
of the core into one further factor gives an admissible term.  Indeed,
each chosen set of legs has size at least two, by the two minimum-degree
conditions.  When $n=1$, the empty product at vertices outside the
remaining cores contributes $1$.  All coefficients are nonnegative, so
this term proves nonvanishing.
\end{proof}

\begin{proof}[Proof of Proposition~\ref{prop:spec-node}]
\emph{Genericity of the special fibres.}  Choose leg inputs $s_i$ and
vertex weights with $f_v\ne0$.  On the remaining edges fix nonzero matrix
values and match the linear coefficients to the gradient, as for the
incidence variety of Appendix~\ref{app:foundations}.  On a cut leg take
$\eta_i$ proportional to $g_i$.  On a nodal leg take $\eta_i$ a generic
nonzero covector killing $s_i$, and on the two restricted hyperplanes give
$\Xi_e$ a nonzero value with linear part matching the tangential gradient.
These conditions are independent, $2n$ per edge in both cases.  So on an
open set of inputs and vertex weights the incidence family is irreducible
of the dimension of the parameter space and covers all critical points
off the boundary.  If the projection of the family to the parameters is
dominant, generic smoothness shows that the general special fibre is
finite and simple; otherwise it is empty.  Since the inputs and vertex
weights are free, at each root of a general special fibre all coordinates are nonzero and the vertex beliefs are
generic; in particular any prescribed nonzero rational function is regular
and nonzero there.

\emph{Lifting.}  At each node $\Xi_e$ is a unit.  Replacing $x_e$ by
$x_e/\Xi_e$ gives $1/R=g\prod Q_e$ with $g$ a unit and
$Q_e=x_ey_e+t_e$ near the limiting point, the product over its nodes.
In one block the normal equations $y+Q\partial_x\log g=x+Q\partial_y\log g=0$
have the exchange matrix as normal Jacobian.  So the critical points lift
holomorphically in all $t_e$, with $x,y=O(t_e)$ and $Q/t_e$ a unit; there
are no extra solutions with $Q=0$ for $t_e\ne0$, and the dimension count
of the exact sequences shows that all roots are obtained.  In the frame
$dx\wedge dy/Q$ of each nodal block, restriction to the coefficients at the
lifted roots is well defined even at the centre.  Indeed, writing
$a=\partial_x\log g$, $b'=\partial_y\log g$, the top boundaries from
$dx,dy$ give the ideal $(y+Qa,x+Qb')$.  The generator $d\log Q$
adds only $yb'-xa=b'(y+Qa)-a(x+Qb')$.  Together with the tangential
equations the local quotient thus has length one.  At a cut root
ordinary evaluation applies.  The exact sequences count precisely these
one-dimensional contributions, so evaluation is an isomorphism at the
centre and hence nearby by base change.  A cut projection keeps the cut
coordinates and kills the nodal ones, since the cut complex is acyclic
on its logarithmic boundary.  In particular the nonzero all-node part
in the lemma ensures the existence of an all-node root.

\emph{The test.}  Let $w\in\mathcal V_j$, $j<|D|$, be as in the statement.
Then $f_{q,\infty}w$ lies in the primal step $F^{B_0+s-j}$.  First remove the common weight factor $\prod_e\det(W_e^{-1})$
from $f_{q,\infty}$ on the generic fibre.  It comes from the change
$v_e=W_e^{-1}s_i$ in \eqref{eq:model-Omega} and may vanish at the
centre.  This rescaling preserves the step and the vanishing of the
pairing.  In fixed affine input charts the rescaled $R^{-q}\Omega$
is a nonzero constant times the ordinary volume form divided by
$\prod_v f_v^q$, regular and nonzero at every limiting point.  By the lemma, the exact
sequences and $j+1\le|D|$, the dual step
$F^{B_0-s+j+1}\supseteq F^{B_0-s+|D|}$ contains an element equal to $1$
at one chosen all-node root of the centre and $0$ at the others; lift it to
a regular section of the same step.  Its pairing with $f_{q,\infty}w$
vanishes identically by degree, since
$(B_0+s-j)+(B_0-s+j+1)>2B_0$.  In local residues each nodal edge
contributes exactly one factor $t_e$: the dual frame gives $1/Q_e$ and the
inverse Hessian determinant gives $Q_e^2$, because multiplying the two
normal rows of each node by $Q_e$ makes the Hessian at the centre block
triangular with the exchange matrix and a nondegenerate tangential block.
On a branch with node set $J\subseteq D$, the hypothesis on $w$
supplies the remaining product $\prod_{e\in D\setminus J}t_e$ since
the parameters are independent.  Divide the zero pairing by
$\prod_{e\in D}t_e$ before specializing.  All coefficients of the dual
section now multiply regular functions.  Its value at the centre kills
every term except the chosen all-node term, a unit times $w(0)$.
Hence $w(0)=0$.  We did not assume that the primal section itself extends
to the degenerate lattice.
\end{proof}

\subsection{Cavity ratios and the figure eight}\label{sec:spec-app-eight}

We first record a sufficient criterion valid for every graph.

\begin{lemma}\label{lem:spec-residue}
Suppose every rational function $h$ of the vertex beliefs, with complex
coefficients and the same for all generic weights, that satisfies
$\partial_{v,a-b}h=0$ at vertices of degree two and three and
\[
 \sum_{p}\frac{L_S(p)\,\partial_{v,a-b}h\bigl((\beta_u(p))_u\bigr)}{c_p^{2q-1}\Delta_p}\,
 P(p)=0\qquad\bigl(P\in\mathcal V_{2s-d_v+2}\bigr)
\]
at every vertex $v$ of degree $d_v\ge4$, for all $a\ne b$ and nonempty
proper $S$, is constant.  Then $F=F_{\rm cov}$.
\end{lemma}

\begin{proof}
If $F\ne F_{\rm cov}$, the function $h$ of
Proposition~\ref{prop:spec-finite} is nonconstant and satisfies
$L_S\partial_{v,a-b}h\in\mathcal V_{d_v-2-k}\subseteq\mathcal V_{d_v-3}$.
By Proposition~\ref{prop:spec-graded}(ii) this is equivalent to the
displayed condition, since $\mathcal V_{d_v-3}^\perp=\mathcal V_{2s-d_v+2}$.
\end{proof}

Since $2s=\sum_vn(d_v-2)\ge d_v-2$, the index $2s-d_v+2$ is nonnegative
and the constant $1$ is always a test function.
On the figure eight every vertex except the common vertex has degree
two.  Thus the first condition of Lemma~\ref{lem:spec-residue} already
eliminates every other vertex from $h$.

\begin{proof}[Proof of Proposition~\ref{prop:spec-eight} for $q\ge3$]
Write $v$ for the common vertex and fix $a\ne b$.
By Proposition~\ref{prop:spec-graded}(ii) the six functions
$L_{\{i,j\}}\partial_{v,a-b}h$ belong to $\mathcal V_1$, since $d_v=4$.
Write $s_i$ for the four input vectors at $v$, numbered so that the
returning paths pair $0,1$ and $2,3$.  Since
$g_{ia}s_{ia}=f_v\beta_{va}$, these six functions have the form
\[
 z_{ij}=D r_i r_j,\qquad r_i=s_{ib}/s_{ia},\qquad
 D=\beta_{vb}\beta_{va}^2\partial_{v,a-b}h,\qquad 0\le i<j\le3 .
\]
We show that at generic weights the only six functions in $\mathcal V_1$
pointwise proportional to $(r_i r_j)_{i<j}$ are zero.  This is a linear
test, with no need to specialize $h$.

\emph{A family of roots.}
The two path transfers vary independently.  Take their inverses to be
$I+tA$ and $I+tB$, with $A,B$ near the all-ones matrix $J$, and set the
vertex weights at $v$ to one.  After transfer along the paths, the
stationary function is
\[
 R=\frac{\sum_u s_{0u}s_{1u}s_{2u}s_{3u}}{L_A L_B},\qquad
 L_A=s_1^{\mathsf T}(I+tA)s_0,\quad L_B=s_3^{\mathsf T}(I+tB)s_2 .
\]
Indeed, the critical equations send each cavity vector to the opposite
input by the transfer or its transpose.  The interior inputs are then
recovered successively, and the path pairing is nonzero throughout
whenever its value at the ends is nonzero.

For each support $K$ of size $k=2,3$ fix a reference colour in $K$
and set its four input coordinates to one.  At $t=0$ take, on $K$,
\[
 (s_0,s_1,s_2,s_3)=(x,x^{-1},y,y^{-1})
\]
with componentwise inverses and all entries off $K$ zero.
These are admissible critical points with $R=1/k$.  In the normal
coordinates $p=s_0s_1$, $w=s_2s_3$ on $K$ (reference entries omitted)
and the off-support entries, the Hessian of $\log R$ is invertible.
Indeed the $p,w$ block has zero diagonal blocks and mixed block
$I_{k-1}/k-J_{k-1}/k^2$, where $J_m$ denotes the all-ones matrix.
Off $K$ each pair of opposite entries has mixed derivative $-1/k$,
with all remaining normal entries zero.  Solve the normal equations
analytically.  Up to the factor $-1/k$ the first-order term of the
resulting $\log R$ is
\[
 G_A(x)+G_B(y),\qquad G_A(x)=\sum_{i,j\in K} A_{ij}x_j/x_i .
\]
The normal corrections make no contribution at first order by
stationarity.  Thus any pair of simple critical points of $G_A,G_B$
lifts to a simple root for small nonzero $t$, by dividing the remaining
gradient by $t$ and applying the implicit function theorem.

For $A=J$, $G_A=(\sum x_i)(\sum x_i^{-1})$.  On pairs this is
$2+x+x^{-1}$, with two simple critical points $x=\pm1$.
On triples use all four sign vectors $\epsilon$ with reference entry
one.  In this case $\sum\epsilon_i\ne0$.
Their logarithmic Hessian is the reference minor of
$2((\sum\epsilon_i)\operatorname{diag}\epsilon-\epsilon\epsilon^{\mathsf T})$,
which is invertible by the determinant lemma.  On triples use also
$(1,\omega,\omega^2)$ and $(1,\omega^2,\omega)$, reference first,
with $\omega$ a primitive cube root of unity.  Both sums vanish and
their differentials are independent, so these points too are simple.
Continue these choices to nearby $A,B$ and take all pairs of them on
each $K$.  The resulting rows on each support form a rectangular array
indexed by $x,y$.

\emph{The limiting evaluation space.}
By Proposition~\ref{prop:spec-graded}(i) and
Lemma~\ref{lem:spec-linear-rank}, $\mathcal V_1=\mathcal T_1+\mathbb Cc$
has dimension at most $q+1+2(q-1)^2$.  Its columns include the $q$
vertex beliefs at $v$, $c$, and
\[
 s_{1i}s_{0j}/L_A,\qquad s_{3i}s_{2j}/L_B\qquad(i\ne j)
\]
by logarithmic differentiation in the inverse transfers, up to sign
(Lemma~\ref{lem:spec-tangent}).  At $t=0$ the first columns are
$\mathbf1_{i\in K}/k$ and $1/k$, and the last two sets are $x_j/(kx_i)$
and $y_j/(ky_i)$ on $K$, zero outside.  In particular every limiting
column is additive on each array, of the form $f(x)+g(y)$.

At $A=B=J$, variation within the triple arrays alone detects
$(q-1)^2$ independent columns per path, modulo functions constant on
each array.  In fact, if $\sum_{i\ne j}u_{ij}x_j/x_i$ restricted to
each triple is constant, the four sign choices give
$u_{ij}+u_{ji}=0$ on every pair by independence of the three nonconstant
sign characters.  Subtracting the two cube-root evaluations gives
$u_{ij}+u_{jl}+u_{li}=0$ on every oriented triangle.  Hence
$u_{ij}=b_j-b_i$, leaving at most $q-1$ dimensions of relations.
The two paths vary independently.  The first $q+1$ columns are
independent on pairs and triples together: a relation would give
$\sum_{i\in K}\alpha_i+\gamma=0$ for all such $K$, forcing all
coefficients to vanish.  Choose $(q-1)^2$ columns per path as above.
Their independence modulo constants on the triples persists for nearby
$A,B$.  Together with the first $q+1$ they are independent on the
selected rows in the limit.  Thus they give a basis of $\mathcal V_1$
at nearby generic weights, even after restriction to these rows.

\emph{The proportionality equations.}
For generic nearby $A,B$ every $s_{iu}$ off $K$ has order one in $t$.
For example its first coefficient for $i=0$ is $-(Ax)_u$, extending
$x$ by zero, and for $i=1$ it is $-(A^{\mathsf T}x^{-1})_u$.
Indeed $(I+tA)s_0$ is proportional to $g_1$, whose off-support entries
are $O(t^3)$, with a unit factor.  The other path is identical.
On each array all four $r_i$ therefore have the same order
$\mathbf1_{b\notin K}-\mathbf1_{a\notin K}$.  Remove this common power of
$t$ and denote the nonzero limits by $u_0(x),u_1(x),u_2(y),u_3(y)$.

On triples both $u_1/u_0$ and $u_3/u_2$ are nonconstant.  If $a,b\in K$,
compare the all-ones and cube-root choices at $J$.  Otherwise the row
and column of an absent colour against $K$ vary independently, without
changing the critical points of $G_A$ or $G_B$.  In particular varying
the row changes the ratio of its evaluations at two nonproportional
sign choices, with the column fixed.  This proves the claim generically.
On pairs $u_2$ is nonconstant, by the two signs if both colours are
present and by the same row argument otherwise.  These finitely many
open conditions hold simultaneously near $J$.

On a triple array suppose the limiting $z_{ij}$ are additive and
pointwise proportional to $u_i u_j$.  Put $U=u_1/u_0$, $V=u_3/u_2$.
For fixed $x',y'$ the function
\[
 (U(x)-U(x'))(V(y)-V(y'))z_{02}
 = z_{13}-V(y')z_{12}-U(x')z_{03}+U(x')V(y')z_{02}
\]
is additive and vanishes along $x=x'$ and $y=y'$, so it vanishes
everywhere.  At each $x,y$ choose $x',y'$ making both differences
nonzero.  Thus $z_{02}=0$ and all six columns vanish on every triple.
By the independence just proved, each has only the first $q+1$ basis
coefficients left, so is constant on each pair array.  There
$z_{02}/z_{01}$ would equal $u_2(y)/u_1(x)$ wherever the tuple is
nonzero, impossible by variation in $y$.  All coefficients vanish.

In the chosen basis, pointwise proportionality is a homogeneous linear
system on six coefficient vectors, obtained by cross multiplication.
Removing the common powers of $t$ row by row gives continuous entries
and, as just shown, full column rank at $t=0$.  At small nonzero $t$
this rank persists, and simplicity lets us perturb the weights freely,
including the vertex weights.  Thus the test holds on a nonempty
analytic open set, which meets the generic locus.  At a marked root the
vertex beliefs vary freely (Subsection~\ref{sec:spec-app-finite}), so a
nonzero rational derivative would be nonzero at generic roots there.
Consequently $\partial_{v,a-b}h=0$ for every pair, and
Lemma~\ref{lem:spec-residue} gives $F=F_{\rm cov}$.
\end{proof}

\paragraph{Two states.}
Now let $q=2$ and let the $2$-core consist of two cycles of length at least
two meeting in one vertex $v$, parallel edges being distinct.  Then
$d_v=4$, $s=1$, the other vertices are two-valent, and the test functions
$P$ are the constants.

\paragraph{The curve of roots.}
Contract the two-valent chains and use diagonal gauge to bring the transfer
of cycle $i$ to $\left(\begin{smallmatrix}\lambda_i&1\\1&\lambda_i
\end{smallmatrix}\right)$ and the weight of $v$ to $(\beta,1)$; for generic
original weights $\lambda_1,\lambda_2,\beta$ are generic, and we omit the
overall constant.  Let $x$ be the ratio of the two belief values at $v$,
and $u_i$ the cavity ratio common to the two ends of cycle $i$.  The
admissible roots are the points of the general fibre $B=\beta$ of the
smooth projective curve
\[
 x=u_i\frac{\lambda_iu_i+1}{u_i+\lambda_i}\quad(i=1,2),\qquad
 B=\frac{u_1^2u_2^2}{x^3}.
\]
Indeed the two-point table of cycle $i$ is proportional to
$\left(\begin{smallmatrix}\lambda_iu_i^2&u_i\\u_i&\lambda_i
\end{smallmatrix}\right)$, the input ratios at $v$ are $x/u_i$, and their
product times $\beta$ is $x$.  The cavity ratios at the two ends of cycle
$i$ do coincide at every admissible root.  If they are $u$ and $u'$, then
$x=u\,f(u')=u'f(u)$ with $f(u)=(\lambda_iu+1)/(u+\lambda_i)$, and
\[
 u(u+\lambda_i)(\lambda_iu'+1)-u'(u'+\lambda_i)(\lambda_iu+1)
 =(u-u')(\lambda_iuu'+u+u'+\lambda_i).
\]
If $u\ne u'$, the second factor vanishes, so $f(u')=-1/u$ and $x=-1$.
Then the unnormalized vector at $v$ has zero sum and the root is not
normalizable.  The curve is a fibre product of two double
covers of the $x$-line, each branched at two points distinct from the
other's, hence smooth and irreducible.  The two legs at each end are kept
distinct.  Contraction of chains preserves the cavity ratios and gauge
multiplies them by root-independent factors, so up to a common factor
\[
 L_S=(1+x)^{-3}u_1^{e_1}u_2^{e_2},\qquad e_i\in\{0,1,2\},\quad
 1\le e_1+e_2\le3 .
\]

\paragraph{The determinant and the value.}
Eliminating the two-valent interiors does not change $\Delta$, since the
interior part of the update derivative is nilpotent along finite chains.
With $w_i=d\log((\lambda_iu_i+1)/(u_i+\lambda_i))/d\log u_i$ and
$d\log x/d\log u_i=1+w_i$,
\[
 \Delta=(1-w_1^2)(1-w_2^2)\Bigl(1-\sum_i\frac{2w_i}{1+w_i}\Bigr)
 =(1-w_1^2)(1-w_2^2)\frac{d\log B}{d\log x},\qquad
 c=(1+x)^{-1}\prod_{i=1,2}(u_i+\lambda_i).
\]
The first follows from the linearization in logarithmic cavity ratios,
$I-J=I+J_0-\mathbf 1\mathbf 1^{\mathsf T}J_0$ with $J_0$ the exchange
matrix of each pair scaled by $w_i$.  For the second, write $T_i$ for
the displayed transfer and $s_i=(x/u_i,1)^{\mathsf T}$ for either input.
Then $T_i(u_i,1)^{\mathsf T}=(u_i+\lambda_i)s_i$, so the denominator
$s_i^{\mathsf T}T_i^{-1}s_i$ is $(1+x)/(u_i+\lambda_i)$ and the vertex
numerator is $1+x$.  Normalizing the bottom-right entry of each $T_i$
to one would divide $c$ by $\lambda_1\lambda_2$, a factor independent
of the root.  Writing
$h=\psi(x)$, the direction $\partial_{v,a-b}$ contributes $(1+x)^2\psi'(x)$, and
the condition of Lemma~\ref{lem:spec-residue} becomes
\[
 \sum_{B=\beta}\frac{(1+x)^{-1}u_1^{e_1}u_2^{e_2}}{c^3\Delta}\,\psi'(x)=0
 \qquad\text{for all admissible }(e_1,e_2),
\]
with one $\psi\in\mathbb C(x)$ for all $\lambda_1,\lambda_2,\beta$.

\begin{proof}[Proof of Proposition~\ref{prop:spec-eight} for two states]
\emph{No finite nonzero poles.}  Off $x\in\{0,-1,\infty\}$ the value $c$ is
a unit, and $1-w_i\ne0$ since
\[
 w_i=\frac{u_i(\lambda_i^2-1)}{(\lambda_iu_i+1)(u_i+\lambda_i)},\qquad
 1-w_i=\frac{\lambda_iu_i^2+2u_i+\lambda_i}{(\lambda_iu_i+1)(u_i+\lambda_i)}.
\]
The zeros of $(1+w_1)(1+w_2)$ are the branch points of the curve over the
$x$-line, simple and one factor at a time, so $1/\Delta$ is a unit divided
by $dB/dt$ in a local coordinate $t$.  At $x=-1$ all $w_i=1$,
$d\log B/d\log x=-1$, $c$ has order $-1$ and $\Delta$ order $2$, so the
coefficient of $\psi'$ is again a unit.  Hence the sum over a fibre of
contributions regular in $x$ is regular in $\beta$, even at branch points
of $B$: if $B-\beta_0=t^m$ locally, a regular function divided by
$mt^{m-1}$ summed over the $m$ branches has no negative powers.

A candidate pole $x_0\in\mathbb C^\times$ of $\psi$ is a constant.  For
generic $\lambda_i$ the points over it are unramified over $x$ and over
$B$: for $x_0\ne1$,
$d\log u_i/d\log x=x(u_i^2-1)/((x-1)(u_i^2+x))$ is nonconstant in
$\lambda_i$ when $x_0\ne-1$ and equals $1/2$ at $-1$; for $x_0=1$ one has
$u_i=\pm1$ and $d\log B/d\log x=-1+\sum_iu_i/\lambda_i$.  Two points over
distinct candidates with the same $B$: if one has $x=1$ so does the other;
otherwise independence of the variables forces $u_i'/u_i=\alpha_i$
constant, and writing $\lambda_i=(x-1)u_i/(u_i^2-x)$ gives
$\alpha_i=(x'-1)/(x-1)$ and $x'=\alpha_i^2x$, so apart from the point
itself only $x'=1/x$, $\alpha_i=-1/x$ is possible.  At these two points the
rows of total degree one and two in the exponents $(e_1,e_2)$ give
independent evaluation columns; at the four points over $x=1$ the
exponents realize all sign characters, the empty character by $e_i=2$.
Comparing the highest pole coefficients in $\beta$ then forces a nontrivial
relation among independent columns, a contradiction.  So $\psi$ has no pole in
$\mathbb C^\times$.

\emph{Zero and infinity.}  Suppose $\psi$ is not constant.  Then it has a
pole at $0$ or at $\infty$.  Exchanging the colours inverts $x$, $u_i$ and
$\beta$, preserves the curve and the form of the transfers, and the
condition is imposed for both orders of the two states; so we may assume
that the pole order $a$ at $x=\infty$ is positive and at least the pole
order $a_0\ge0$ at $0$.  Take $e_1=1$, $e_2=2$ and let $\beta\to0$; only
points with $B=0$ matter.  Over $x=0$ exactly one point has $B=0$, the
point with all $u_i=0$; there $B$ has a simple zero, $c$ and $\Delta$ are units and
$u_1u_2^2$ has order $3$, so its term is $O(\beta^{2-a_0})$.  At
the points over $x=\infty$ with $B=0$, $j\in\{1,2\}$ of the $u_i$ tend to $-\lambda_i$ and the others
grow like $x$; $B$ vanishes to order $2j-1$ in $1/x$, and $c,\Delta$ have
the orders of $x^{1-2j},x^{2j}$.  If $E\le2(2-j)$ is the sum of the $e_i$
over the growing indices, the exponent of $x$ in the term is
$-1+E-3(1-2j)-2j+(a-1)\le2j-1+a$.  So the divergence in $\beta$ is at most
of order $1+a/(2j-1)$, and the order $1+a$ is attained only for $j=1$ with
the finite index $i=1$, at a single point where $B$ has a simple zero and
the coefficient is nonzero.  The term over $x=0$ is
$O(\beta^{2-a_0})$ with $2-a_0\ge2-a>-(1+a)$, so this term cannot cancel,
a contradiction.  Hence $\psi$ is constant, and
Lemma~\ref{lem:spec-residue} gives $F=F_{\rm cov}$.
\end{proof}

For the comparison theorem in the binary case of cycle rank two
(Comparison theorem~(v)), the field $\mathbb C(r_2,\ldots,r_N)$ is
identified with $F_{\rm cov}$ using cover ratios alone in
Appendix~\ref{app:thresholds}.  Proposition~\ref{prop:spec-finite} gives
$F=F_{\rm cov}$ for the theta and dumbbell types, whose $2$-cores have
maximum degree three, and Proposition~\ref{prop:spec-eight} gives it for
the figure eight, the only type in which removing a vertex leaves two
trees.

\section{Endpoint corrections for real interactions}\label{app:gap}

We keep the conventions of Section~\ref{sec:gap}: $q=2$, spins
$s\in\{-1,+1\}$, a finite loopless multigraph $G=(V,E)$ with parallel edges
as separate factors, finite real couplings and fields, the local polytope
$\mathbb L$, the Bethe functional $-F_B$ and $Z_B^*$.  All tables below are
indexed by $\{-1,+1\}^2$ in the order $(-,+)$.  For tables $P,Q$ with
$P\ll Q$ put $\operatorname{KL}(P\|Q)=\sum P\log(P/Q)$, with $0\log0=0$.
We write $\epsilon(s,t)=st$, so $\epsilon$ is the matrix with entries $1$ on
the diagonal and $-1$ off it, and $\operatorname{cr}(P)$ is the cross ratio of a positive
table.  A function $f$ on $\{\pm1\}^2$ is a sum $\alpha(s)+\beta(t)$ if and
only if $\sum_{s,t}\epsilon(s,t)f(s,t)=0$.  Hence two positive tables have
the same cross ratio if and only if their entrywise quotient has rank one,
that is, if and only if one is obtained from the other by positive row and
column scalings.

More generally, a \emph{positive binary pair model} on $G$ has positive
vertex weights $\phi_i$ and positive edge factors $W_e$.  Its coupling is
$J_e=\frac14\log\operatorname{cr}(W_e)$, since $W_e(s,t)=c_e\,a_e(s)\,a'_e(t)\,e^{J_est}$
for positive $c_e,a_e,a'_e$.  Moving $a_e,a'_e$ and $c_e$ into the vertex
weights and a constant turns it into an Ising model with the same
partition function.  We use both descriptions.  The model is
\emph{attractive} if $J_e\ge0$ for every edge.

\subsection{One adjusted deletion}

\begin{lemma}\label{lem:gap-table}
Let $\mu,\mu'$ be positive probability vectors on $\{\pm1\}$ and
$\varsigma\in(0,\infty)$.
\begin{enumerate}
\item Every table with marginals $\mu,\mu'$ is
  $\mu\otimes\mu'+c\,\epsilon$ with $c$ equal to its determinant.
\item Along the positive tables with these marginals, the cross ratio is a
  strictly increasing bijection from the parameter $c$ onto $(0,\infty)$.
  In particular there is a unique positive table with marginals
  $\mu,\mu'$ and cross ratio $\varsigma$, and its determinant has the sign of
  $\varsigma-1$.
\end{enumerate}
\end{lemma}

\begin{proof}
The difference of two tables with the same marginals has zero row and
column sums, so it is a multiple of $\epsilon$.  Since $\epsilon=vv^{\mathsf
T}$ with $v=(1,-1)$, $\det(A+c\epsilon)=\det A+c\,v^{\mathsf T}\operatorname{adj}(A)v
=\det A+c\sum_{s,t}A(s,t)$.  Applied to $A=\mu\otimes\mu'$ this gives
(1).  As $c$ increases, both diagonal entries increase with slope one and
both off-diagonal entries decrease with slope one.  On the open interval
where all entries are positive, the cross ratio therefore increases
strictly, from $0$ at the left end to $\infty$ at the right end.  The
determinant is positive exactly when the cross ratio exceeds one.
\end{proof}

This is the binary instance of the edge table determined by two singleton
marginals in~\cite[Lemma~1]{WT}.  Fix $\beta\in\mathbb L$ with positive
vertex marginals $\mu_i=\beta_i$.  For each edge $e=ij$ let $\bar\beta_e$ be
the table of Lemma~\ref{lem:gap-table} with marginals $\mu_i,\mu_j$ and
cross ratio $\operatorname{cr}_e=e^{4J_e}$, and put
$\mathsf L_e=\bar\beta_e/(\mu_i\otimes\mu_j)$.  Thus
$\sum_t\mu_j(t)\mathsf L_e(s,t)=1$ for every $s$, and $\mathsf L_e\equiv1$ if
$J_e=0$.  Write $(\mu,\bar\beta)$ for the local table with vertex tables
$\mu_i$ and edge tables $\bar\beta_e$.  Define $S_{G'}(y)$ as in
Section~\ref{sec:gap} for spanning subgraphs $G'\subseteq G_{\ne}$ and
\emph{centred} fields, meaning $\sum_s\mu_i(s)y_i(s)=0$ for every $i$.

\begin{lemma}\label{lem:gap-reference}
\begin{enumerate}
\item $F_B(\beta)-F_B(\mu,\bar\beta)=\sum_{e\in E}\operatorname{KL}(\beta_e\|\bar\beta_e)$.
\item There are unique centred fields $y^0$ and a constant $c$ with
  $\log w=\sum_i\log\mu_i+\sum_{e\in G_{\ne}}\log\mathsf L_e+\sum_iy^0_i+c$,
  where $w$ is the Ising weight.  For them
  $S_{G_{\ne}}(y^0)=Z\,e^{F_B(\mu,\bar\beta)}$.
\item If $\beta$ is the family of beliefs of a positive BP fixed point, then
  $\bar\beta_e=\beta_e$ for every edge and $y^0=0$.
\end{enumerate}
\end{lemma}

\begin{proof}
(1) Fix $e=ij$ and $W_e(s,t)=e^{J_est}$.  The tables $\bar\beta_e$ and $W_e$
have the same cross ratio, so $\log\bar\beta_e-\log W_e$ is a sum of a
function of $s$ and a function of $t$.  As $\beta_e$ and $\bar\beta_e$ have
the same marginals, it has the same mean under both.  Hence
$\mathbb E_{\beta_e}[J_est]-\mathbb E_{\bar\beta_e}[J_est]
=\mathbb E_{\beta_e}\log\bar\beta_e-\mathbb E_{\bar\beta_e}\log\bar\beta_e$.
Since the product of the marginals is common,
$I(\beta_e)-I(\bar\beta_e)=\mathbb E_{\beta_e}\log\beta_e-\mathbb
E_{\bar\beta_e}\log\bar\beta_e$.  Subtracting, the contribution of $e$ to
$F_B(\beta)-F_B(\mu,\bar\beta)$ is
$\mathbb E_{\beta_e}\log\beta_e-\mathbb E_{\beta_e}\log\bar\beta_e
=\operatorname{KL}(\beta_e\|\bar\beta_e)$.  The vertex terms coincide.

(2) Let $w(\sigma)$ be the Ising weight.  For each edge,
$J_e\sigma_i\sigma_j-\log\mathsf L_e(\sigma_i,\sigma_j)$ has cross ratio one,
so it is a sum of one-vertex functions.  Hence
\[
  \log w(\sigma)-\sum_i\log\mu_i(\sigma_i)-\sum_{e\in G_{\ne}}\log\mathsf L_e(\sigma_i,\sigma_j)
  =\sum_i y^0_i(\sigma_i)+c
\]
with centred $y^0_i$, and this decomposition is unique.  Summing over
$\sigma$ gives $Z=e^{c}S_{G_{\ne}}(y^0)$.  Each term on the left depends on
one vertex or one edge, so its expectation under the local table
$(\mu,\bar\beta)$ is defined, and that of the right side is $c$.  The left
side has expectation
$\mathbb E[\log w]+\sum_iH(\mu_i)-\sum_eI(\bar\beta_e)=-F_B(\mu,\bar\beta)$,
because $\mathbb E_{\bar\beta_e}\log\mathsf L_e=I(\bar\beta_e)$ and
$\mathsf L_e\equiv1$ off $G_{\ne}$.

(3) Let $m_{e\to i}$ be the positive messages, so that
$\beta_i\propto e^{h_is}\prod_{e\ni i}m_{e\to i}$ and
$\beta_e\propto W_e\,(\beta_i/m_{e\to i})\otimes(\beta_j/m_{e\to j})$.
Then $\beta_e$ has marginals $\mu_i,\mu_j$ and cross ratio $\operatorname{cr}_e$, so
$\beta_e=\bar\beta_e$.  Substituting, $\prod_i\mu_i\prod_e\mathsf L_e$ is a
constant multiple of $w$, because every message occurs once in a numerator
and once in a denominator.  Hence $y^0=0$.
\end{proof}

Now fix a spanning subgraph $G'\subseteq G_{\ne}$, centred fields $y$ and an
edge $e=ij$ of $G'$.  Let $U$ be the normalized joint table of
$(\sigma_i,\sigma_j)$ under the sum $S_{G'}(y)$, and let $P$ be the table
with marginals $\mu_i,\mu_j$ and $\operatorname{cr}(P)=\operatorname{cr}(U)$.  Then
$\log(P/U)=\alpha(s)+\beta'(t)$ for functions $\alpha,\beta'$, so $P$ is
the information projection of $U$ onto the linear family of tables with
these marginals~\cite[Thm.~3.2 and Eq.~(4.4)]{CSi}.  Let $y'$ agree with
$y$ except at the two endpoints, where
\[
  y'_i=y_i+\alpha-\mathbb E_{\mu_i}\alpha,\qquad
  y'_j=y_j+\beta'-\mathbb E_{\mu_j}\beta' .
\]

\begin{lemma}\label{lem:gap-adjust}
The fields $y'$ are centred, the joint endpoint table under $S_{G'}(y')$ is
$P$, and
\[
   S_{G'}(y')=S_{G'}(y)\,e^{-\operatorname{KL}(P\|U)} .
\]
\end{lemma}

\begin{proof}
Put $a=\mathbb E_{\mu_i}\alpha+\mathbb E_{\mu_j}\beta'$.  Each summand of
$S_{G'}(y)$ is multiplied by $e^{\alpha(\sigma_i)+\beta'(\sigma_j)-a}$.
The endpoint table
becomes proportional to $Ue^{\alpha+\beta'}=P$, whose entries sum to one.
Hence the ratio $S_{G'}(y')/S_{G'}(y)$ is $e^{-a}$.  Since $P$ has marginals $\mu_i$
and $\mu_j$, we get
\[
  a=\mathbb E_P[\alpha+\beta']=\mathbb E_P\log(P/U)=\operatorname{KL}(P\|U).
\]
\end{proof}

The change of fields is a device of the proof.  It requires neither a new
BP solution nor the true marginals of the other vertices.

\begin{lemma}[Swapping one edge]\label{lem:gap-swap}
Let $W$ be a positive factor on $e=ij$ and $\Theta(s,t)$ the unnormalized
sum of a binary pair model on $G'-e$ with $\sigma_i=s$, $\sigma_j=t$.  Put
$S=\sum_{s,t}W(s,t)\Theta(s,t)$, let $P_*=W\Theta/S$ be the endpoint table
of the model on $G'$, and let
$S^\times=\sum_{s,t,u,v}\Theta(s,t)\Theta(u,v)W(s,v)W(u,t)$ be the
partition function of the two-sheeted cover of $G'$ in which only $e$ is
crossed.  With $\varsigma=\operatorname{cr}(W)$,
\[
  \frac{S^2-S^\times}{2S^2}=\frac{\det W\,\det\Theta}{S^2}
  =(1-\varsigma^{-1})P_*(-,-)P_*(+,+)-(\varsigma-1)P_*(-,+)P_*(+,-).
\]
\end{lemma}

\begin{proof}
In the cover the two copies of $G'-e$ contribute $\Theta(s,t)\Theta(u,v)$,
where $(s,t)$ and $(u,v)$ are the endpoint states of the two sheets, and
the crossed lifts of $e$ contribute $W(s,v)W(u,t)$.  Thus
$S^2-S^\times=\sum\Theta(s,t)\Theta(u,v)\bigl(W(s,t)W(u,v)-W(s,v)W(u,t)\bigr)
=2\det W\det\Theta$.  Expanding $\det W\det\Theta$ and writing
$W(s,t)\Theta(s,t)=SP_*(s,t)$, the four products are
$S^2P_*(-,-)P_*(+,+)$, $S^2P_*(-,+)P_*(+,-)$,
$\varsigma S^2P_*(-,+)P_*(+,-)$ and $\varsigma^{-1}S^2P_*(-,-)P_*(+,+)$, with signs
$+,+,-,-$.
\end{proof}

Comparisons of an individual double cover with the trivial one are known
for log-supermodular normal factor graphs of low degree~\cite[Thm.~5]{V2}.
Lemma~\ref{lem:gap-swap} is an identity for one swapped edge and any real
weights; the sign is supplied by Lemma~\ref{lem:gap-even} below.

Return to the adjusted fields $y'$ of Lemma~\ref{lem:gap-adjust}.  Let
$\Theta$ be the unnormalized endpoint table of $S_{G'-e}(y')$, put
$S^\circ=S_{G'}(y')$ and $S'=S_{G'-e}(y')=\sum\Theta$, and let $S^\times$
be the partition function of the two-sheeted cover of $(G',y')$ with only
$e$ crossed.  Define
\[
  d=P(+,+)-\bar\beta_e(+,+),\qquad
  \pi_e=\frac{1-S^\times/(S^\circ)^2}{2}.
\]

\begin{proposition}[One adjusted deletion]\label{prop:gap-step}
In this situation $P=\bar\beta_e+d\,\epsilon$ and the following hold.
\begin{enumerate}
\item $1-S'/S^\circ=d\,\det\bar\beta_e\sum_{s,t}\bar\beta_e(s,t)^{-1}$, and
  $d$ has the sign of $\det\Theta$.
\item $\pi_e=\det\mathsf L_e\det\Theta/(S^\circ)^2
  =(1-\operatorname{cr}_e^{-1})P(-,-)P(+,+)-(\operatorname{cr}_e-1)P(-,+)P(+,-)$.
\item For all finite real couplings and fields,
  \[
     \frac{S'}{S^\circ}=1-\pi_e-4\sinh^2(2J_e)\,d^2>0 .
  \]
\end{enumerate}
\end{proposition}

\begin{proof}
By Lemma~\ref{lem:gap-adjust} the endpoint table of $S_{G'}(y')$ is
$P=\mathsf L_e\Theta/S^\circ$, and $P$, $\bar\beta_e$ share their marginals,
so $P=\bar\beta_e+d\epsilon$ by Lemma~\ref{lem:gap-table}.  Then
$S'/S^\circ=\sum_{s,t}P(s,t)/\mathsf L_e(s,t)$.  The term $\bar\beta_e$
contributes $\sum\mu_i\otimes\mu_j=1$.  By Lemma~\ref{lem:gap-table}(1),
$\mu_i\otimes\mu_j=\bar\beta_e-(\det\bar\beta_e)\epsilon$, so
\[
  \sum_{s,t}\frac{\epsilon(s,t)}{\mathsf L_e(s,t)}
  =\sum_{s,t}\frac{\epsilon(s,t)\bigl(\bar\beta_e(s,t)-\det\bar\beta_e\,\epsilon(s,t)\bigr)}{\bar\beta_e(s,t)}
  =-\det\bar\beta_e\sum_{s,t}\bar\beta_e(s,t)^{-1}.
\]
This proves the identity in (1).  Since $\operatorname{cr}(P)=\operatorname{cr}_e\,\operatorname{cr}(\Theta)$,
Lemma~\ref{lem:gap-table}(2) shows that $d>0$ if and only if $\operatorname{cr}(\Theta)>1$,
that is $\det\Theta>0$, and similarly for $d<0$.

Part (2) is Lemma~\ref{lem:gap-swap} with $W=\mathsf L_e$, $S=S^\circ$ and
$P_*=P$.  For (3) substitute $P=\bar\beta_e+d\epsilon$ into the last
expression of (2).  The constant term is
$\operatorname{cr}_e^{-1}(\operatorname{cr}_e-1)\bigl(\bar\beta_e(-,-)\bar\beta_e(+,+)
-\operatorname{cr}_e\bar\beta_e(-,+)\bar\beta_e(+,-)\bigr)=0$.  The linear term is
\[
  d(\operatorname{cr}_e-1)\Bigl(\frac{\bar\beta_e(-,-)+\bar\beta_e(+,+)}{\operatorname{cr}_e}
  +\bar\beta_e(-,+)+\bar\beta_e(+,-)\Bigr)
  =d\,\det\bar\beta_e\sum_{s,t}\bar\beta_e(s,t)^{-1},
\]
because
\begin{align*}
  \det\bar\beta_e\,\bigl(\bar\beta_e(-,-)^{-1}+\bar\beta_e(+,+)^{-1}\bigr)
  &=(1-\operatorname{cr}_e^{-1})\bigl(\bar\beta_e(-,-)+\bar\beta_e(+,+)\bigr),\\
  \det\bar\beta_e\,\bigl(\bar\beta_e(-,+)^{-1}+\bar\beta_e(+,-)^{-1}\bigr)
  &=(\operatorname{cr}_e-1)\bigl(\bar\beta_e(-,+)+\bar\beta_e(+,-)\bigr).
\end{align*}
By (1) it equals
$1-S'/S^\circ$.  The quadratic term is
\[
  (1-\operatorname{cr}_e^{-1})d^2-(\operatorname{cr}_e-1)d^2
  =-(\operatorname{cr}_e-1)^2d^2/\operatorname{cr}_e=-4\sinh^2(2J_e)\,d^2 .
\]  Hence $\pi_e=1-S'/S^\circ-4\sinh^2(2J_e)d^2$.
Finally $S'>0$ as a sum of positive terms.
\end{proof}

The quantity $1-\pi_e=\bigl((S^\circ)^2+S^\times\bigr)/(2(S^\circ)^2)$ is the
average over the two wirings of $e$ alone, with all other edges wired
trivially, divided by $(S^\circ)^2$.  It differs from $A_2/Z^2$, which
averages over the wirings of all edges.

\paragraph{The endpoint tables in the quotient.}
At a step of the sequence in Section~\ref{sec:gap} the deleted model before
the adjustment is $(G'-e,y)$.  Let $\Theta^0$ be its unnormalized endpoint
table.  Only the component of $G'-e$ containing $i$ and $j$ matters, since
the other components cancel in every ratio below.

\begin{proposition}[Reading one step]\label{prop:gap-readout}
\begin{enumerate}
\item $U$ is the normalization of $\mathsf L_e\Theta^0$, and the adjusted
  table $\Theta$ is obtained from $\Theta^0$ by positive row and column
  scalings.  Consequently $P$, $d$, $\pi_e$, $\operatorname{KL}(P\|U)$ and
  $S'/S^\circ$ are determined by $\Theta^0/\sum\Theta^0$, $\mathsf L_e$, $\mu_i$
  and $\mu_j$.
\item Let $D$ be the component of $G'-e$ containing $i$ and $j$, with its
  current vertex weights $\mu_ve^{y_v}$ and edge factors $\mathsf L_f$, and
  let $b_D=|E(D)|$.  Degenerate $e$ in $D\cup\{e\}$ as in
  \eqref{eq:res-deg} with $a_e=b_e=(1,1)$, so that the model at $t=0$ is
  $D$ itself.  General legs $a_e,b_e$ with nonzero entries, as in
  Theorem~\ref{thm:resonance}, give the same model at $t=0$ if the endpoint
  weights before absorption are those of $D$ divided entrywise by $a_e$
  and $b_e$; this diagonal gauge changes neither $D$ nor the table
  below.  Suppose these weights lie in the open set on which
  Theorem~\ref{thm:resonance} holds at $M=1$ for a generic direction $B_e$.
  Let $p$ be the quotient by the image and
  $E_{st}=2^{b_D}[R_{st}\Omega/R]$, where $R_{st}$ is the function $R$ of \eqref{eq:model-R} for $D$
  with the vertex weights at $i$ and $j$ multiplied by $\mathbf 1_{\sigma_i=s}$
  and $\mathbf 1_{\sigma_j=t}$.  Then
  \[
    \frac{pE_{st}}{pE_0(1)}=\frac{\Theta^0(s,t)}{\sum_{u,v}\Theta^0(u,v)} .
  \]
\end{enumerate}
\end{proposition}

\begin{proof}
(1) The fields $y$ and $y'$ differ only at $i$ and $j$, so the summands of
$\Theta$ and $\Theta^0$ differ by factors depending on $\sigma_i$ and on
$\sigma_j$ separately.  The endpoint table of $S_{G'}(y)$ is proportional to
$\mathsf L_e\Theta^0$.  The table $P$ depends only on $\operatorname{cr}(U)$, $\mu_i$ and
$\mu_j$, then $d$ on $P$ and $\bar\beta_e$, and $\pi_e$ on $P$ and $\operatorname{cr}_e$
by Proposition~\ref{prop:gap-step}(2).  Finally $S'/S^\circ$ is given by
Proposition~\ref{prop:gap-step}(3).

(2) The edge $e$ is not a bridge of $D\cup\{e\}$, so by
Theorem~\ref{thm:resonance} the image is $\ker\ell^D_1$ and the quotient
$p$ is $\ell^D_1$ up to a nonzero factor.  Hence
$pE_{st}/pE_0(1)=\ell^D_1(E_{st})/\ell^D_1(E_0(1))$.  The class
$[R_{st}\Omega/R]$ is the class $C_g$ with $g=R_{st}$ of
Lemma~\ref{lem:res-class}, whose reading is $\int_\Gamma R_{st}\Omega$.
By the integral representation~\eqref{eq:model-integral} with $m=1$,
extended polynomially to vertex weights with zero entries,
$2^{b_D}\int_\Gamma R_{st}\Omega=\Theta^0(s,t)$ and
$\ell_1^D(E_0(1))=Z_D=\sum\Theta^0$.
\end{proof}

At weights outside that open set the right side of (2) is still a finite
sum with a positive denominator, and we evaluate it as such.  We make no
claim about the resonance rank there.  The sign of $\pi_e$ never comes
from (2), which is an identity of complex linear algebra.  It comes from
Lemma~\ref{lem:gap-even}, which uses positivity of real weights.

\subsection{The forest and the signs}

\begin{lemma}[Disagreement expansion]\label{lem:gap-even}
Let $(\phi,W)$ be an attractive positive binary pair model on $G'$.  For
$X\subseteq E(G')$ let $Z^{(X)}$ be the partition function of the
two-sheeted cover in which exactly the edges of $X$ are crossed.  There
are numbers $\omega(D,F)\ge0$, indexed by $D\subseteq V$ and even edge sets
$F$ of the induced subgraph $G'[D]$ and independent of $X$, such that
\[
  Z^{(X)}=\sum_{D,F}\omega(D,F)\,(-1)^{|F\cap X|} .
\]
Moreover $\omega(V,F)>0$ whenever every edge of $F$ has $J_f>0$.
Consequently $Z^{(X)}\le Z^{(\emptyset)}=Z_{G'}^2$ for every $X$, and for a
single edge $e$
\[
   \frac{Z_{G'}^2-Z^{(\{e\})}}{2Z_{G'}^2}
   =\frac{\sum_{F\ni e}\omega(D,F)}{\sum_{D,F}\omega(D,F)}\in[0,1).
\]
This is positive if and only if $e$ lies on a cycle of edges with positive
couplings.
\end{lemma}

\begin{proof}
Write $W_f(s,t)=c_fa_f(s)a'_f(t)e^{J_fst}$.  In any two-sheeted cover the two
lifts of $f$ contribute
$a_f(\sigma^1_i)a_f(\sigma^2_i)a'_f(\sigma^1_j)a'_f(\sigma^2_j)c_f^2$
whether $f$ is crossed or not.  We absorb these factors into the vertex
weights, which are then the same for all $X$.  Let $D$ be the set of
vertices where the two sheets disagree, let $c$ be the common spins off
$D$, and let $x$ be the spins of the first sheet on $D$, so the second sheet
has $-x$ there.  An edge with both ends off $D$ contributes the same factor
for every $X$.  An edge with exactly one end in $D$ contributes
$e^{J_f(x_ic_j-x_ic_j)}=1$ whether crossed or not.  An edge with both ends
in $D$ contributes $e^{2J_fx_ix_j}$ if it is not crossed and
$e^{-2J_fx_ix_j}$ if it is.  The vertex weights on $D$ contribute
$\phi_i(+)\phi_i(-)$, independent of $x$.  Writing
$e^{\pm2J_fx_ix_j}=\cosh(2J_f)(1\pm\tanh(2J_f)x_ix_j)$ and summing over $x$
leaves $2^{|D|}\prod_{f}\cosh(2J_f)\sum_F\prod_{f\in F}(-1)^{[f\in X]}\tanh(2J_f)$,
where $f$ runs over the edges of $G'[D]$ and $F$ over its even edge sets.
Summing over $c$ defines $\omega(D,F)$.  It is nonnegative because
$J_f\ge0$, and for $D=V$ it is a product of positive numbers when all
$J_f$, $f\in F$, are positive, and it vanishes if some $f\in F$ has $J_f=0$.  Taking
$X=\emptyset$ gives $Z^2_{G'}=\sum\omega$, and the inequality for general
$X$ follows.  For $X=\{e\}$ the difference $Z^2_{G'}-Z^{(\{e\})}$ is
$2\sum_{F\ni e}\omega$.  An even edge set is an edge-disjoint union of
cycles.  So a nonzero term with $e\in F$ exists only if $e$ lies on a cycle
of positive couplings, and then the term with $D=V$ and $F$ that cycle is
positive.  The ratio is below one because the term with $D=\emptyset$ is
positive.
\end{proof}

Applied to $S_{G'}(y')$, Lemma~\ref{lem:gap-even} shows that $\pi_e$ is the
probability that $e\in F$ under the distribution proportional to
$\omega$.  Then Proposition~\ref{prop:gap-step}(3) gives
$0<S'\le S^\circ\le S_{G'}(y)$ for attractive couplings, with any signs of
the fields.  A balanced model reduces to an attractive one by the change of
variables $\sigma_i\mapsto\tau_i\sigma_i$, applied to the local table and to
both sheets of every cover.  This change preserves $Z$, $F_B$, $Z_B^*$ and
every term of the gap identity, since it permutes the entries of the
tables, changes $d$ only by a sign and preserves partition functions of
covers.

Now let $T$, $e_1,\dots,e_k$, $G_l$, $y^{(l)}$, $U_l$, $P_l$, $d_l$, $\pi_l$,
$S^\circ_l$, $S'_l$, $Q_T$ and $Q'_T$ be as in Section~\ref{sec:gap}.
Lemma~\ref{lem:gap-adjust} and Proposition~\ref{prop:gap-step} apply at
every step with $G'=G_{l-1}$ and $e=e_l$.

\begin{proposition}[Gap identity]\label{prop:gap-identity}
For all finite real couplings and fields, the identity of the Application
in Section~\ref{sec:gap} holds, and every logarithm in it has a positive
argument.
\end{proposition}

\begin{proof}
By Lemma~\ref{lem:gap-reference},
$\log Z+F_B(\beta)=\sum_e\operatorname{KL}(\beta_e\|\bar\beta_e)+\log
S_{G_0}(y^{(0)})$.  By Lemma~\ref{lem:gap-adjust} and the definition of
$S'_l$,
\[
  \log S_{G_{l-1}}(y^{(l-1)})-\log S_{G_l}(y^{(l)})
  =\operatorname{KL}(P_l\|U_l)-\log(S'_l/S^\circ_l),
\]
and Proposition~\ref{prop:gap-step}(3) evaluates the last ratio.  It
remains to show $\log S_T(y^{(k)})=\operatorname{KL}(Q_T\|Q'_T)$.  On each
component of $T$ choose a root with law $\mu$ and move along each edge
$e=ij$ away from the root with the transition kernel
$\mu_j(t)\mathsf L_e(s,t)=\bar\beta_e(s,t)/\mu_i(s)$.  This shows that $Q_T$
is a probability with vertex marginals $\mu_i$.  Then
$S_T(y)=\mathbb E_{Q_T}e^{\sum_iy_i(\sigma_i)}$, and
$\operatorname{KL}(Q_T\|Q'_T)=\log S_T(y)-\sum_i\mathbb E_{\mu_i}y_i=\log
S_T(y)$ because the fields are centred.
\end{proof}

\begin{remark}[Continuing through the forest]\label{rem:gap-bridges}
One can continue the same procedure until no edge remains.  At a
bridge the endpoints lie in distinct components after deletion, so
the unnormalized endpoint table factors and has determinant zero,
both before and after adjusting the fields.  Thus
$\operatorname{cr}(U_l)=\operatorname{cr}_{e_l}$ and
$P_l=\bar\beta_{e_l}$ by uniqueness at fixed margins.
Proposition~\ref{prop:gap-step} gives $d_l=\pi_l=0$ and
$S'_l/S_l^\circ=1$.  Only the adjustment cost
$\operatorname{KL}(\bar\beta_{e_l}\|U_l)$ remains, and it need not vanish.
In particular, if the edges of $T$ are deleted in any order after
step $k$, ending at step $m=k+|T|$, telescoping gives
\[
 \operatorname{KL}(Q_T\|Q'_T)
 =\sum_{l=k+1}^{m}\operatorname{KL}(\bar\beta_{e_l}\|U_l)
  +\sum_i\log\!\left(\sum_s\mu_i(s)e^{y_i^{(m)}(s)}\right).
\]
The last sum is $\log S_\varnothing(y^{(m)})$.
If zero couplings are kept, their factors $\mathsf L_e$ equal one.
They too can be deleted, with $S'_l/S_l^\circ=1$ regardless of the cut.
\end{remark}

\begin{lemma}[Interior optimum]\label{lem:gap-interior}
Every maximizer of $-F_B$ on $\mathbb L$ has positive vertex marginals and
positive edge tables, and it is the family of beliefs of a positive BP fixed
point.
\end{lemma}

\begin{proof}
The polytope is compact and $-F_B$ is continuous, so a maximizer exists.
Suppose a maximizer $\beta$ has $\beta_i=\delta_{s_0}$ for some vertex $i$.
Then every edge table at $i$ equals $\beta_i\otimes\beta_j$.  Replace
$\beta_i$ by $(1-\varepsilon)\delta_{s_0}+\varepsilon\delta_{-s_0}$ and each edge
table at $i$ by the product of the new marginals.  The edge mutual
informations at $i$ stay zero, the vertex entropy grows by the binary
entropy $H(\varepsilon)$, and the energy changes by $O(\varepsilon)$.  This
contradicts maximality for small $\varepsilon$.  With positive vertex
marginals fixed, the dependence on each edge table is
$\mathbb E_{\beta_e}[J_est]-\operatorname{KL}(\beta_e\|\beta_i\otimes\beta_j)$.
Along the line of Lemma~\ref{lem:gap-table} its derivative is
$4J_e-\log\operatorname{cr}(\beta_e)$, so the maximum is attained at the interior table
$\bar\beta_e$.  An interior maximizer is a stationary point of the Bethe
free energy on the local polytope, hence the family of beliefs of a
positive BP fixed point~\cite[Thm.~2]{YFW}.
\end{proof}

\begin{proof}[Proof of the Application]
Part (1) is Proposition~\ref{prop:gap-identity}.  For (2) pass to the
attractive gauge.  Relative entropies are nonnegative.  By
Lemma~\ref{lem:gap-even} and Proposition~\ref{prop:gap-step}(3),
$S'_l/S^\circ_l\le1-\pi_l<1$, because $e_l$ lies on the cycle it closes
with $T\subseteq G_l$.  The converse in (2) is
Proposition~\ref{prop:gap-termsign} below.  For (3),
Lemma~\ref{lem:gap-interior} gives interiority.  In a balanced model the
identity at a maximizer $\beta^*$ gives
$\log Z-\log Z_B^*\ge-\log(S'_k/S^\circ_k)>0$ whenever $k\ge1$, that is,
whenever $G_{\ne}$ has a cycle.  If $G_{\ne}$ is a forest then $k=0$.
Take the Gibbs marginals on the vertices and on the edges of $G_{\ne}$, and
product tables on the edges with zero coupling.  The Bethe functional of
this table is $\log Z$ because it is exact on a forest, so $Z_B^*\ge Z$;
with the bound just proved, $Z=Z_B^*$.  At a
positive BP fixed point, Lemma~\ref{lem:gap-reference}(3) gives
$\bar\beta=\beta$ and $y^0=0$, so all terms vanish when $k=0$.
\end{proof}

\begin{proposition}[Signs of the deletion terms]\label{prop:gap-termsign}
Put $\varphi_l=-\log(S'_l/S^\circ_l)$.  If the model is balanced then
$\varphi_l>0$ for every step and every choice of fields, $\beta$, $T$ and
order.  If it is not balanced then, for every such choice, some
$\varphi_l$ is negative.
\end{proposition}

\begin{proof}
The first statement was shown above.  Suppose the model is not balanced.
Subgraphs of balanced graphs are balanced and $T$ is balanced, so there is
a first step $l$ such that $G_{l-1}$ is not balanced but $G_l$ is.  Gauge
so that all couplings of $G_l$ are positive; $\varphi_l$ does not change.
Then $J_{e_l}<0$, otherwise $G_{l-1}$ would be balanced, and the ends of
$e_l=ij$ are joined in $T\subseteq G_l$.  Let $\Theta$ be the adjusted
endpoint table of $S_{G_l}(y^{(l)})$.  Add to $G_l$ an auxiliary edge $f=ij$
with a positive factor $W_f$ of cross ratio larger than one.  It closes a
cycle of positive couplings, so Lemma~\ref{lem:gap-even} gives
$Z^2-Z^{(\{f\})}>0$, and by Lemma~\ref{lem:gap-swap} this equals
$2\det W_f\det\Theta$.  Hence $\det\Theta>0$.  By
Proposition~\ref{prop:gap-step}(1) $d_l>0$, while $\det\bar\beta_{e_l}<0$
because $\operatorname{cr}_{e_l}<1$.  Thus $1-S'_l/S^\circ_l<0$ and $\varphi_l<0$.
\end{proof}

This concerns each deletion term alone.  The sign of the whole step,
including $\operatorname{KL}(P_l\|U_l)$, and of the total gap is not
decided by it.

\begin{corollary}\label{cor:gap-r2}
In a balanced model every two-sheeted cover $\widetilde G$ satisfies
$(Z_B^*)^2\le Z_{\widetilde G}\le Z^2$, so $Z_B^*\le\sqrt{A_2}\le Z$.  With
$r_2=A_2/Z$ and $B$ either $Z_B^*$ or the Bethe value of a positive BP fixed
point,
\[
   \log\frac ZB\ \ge\ \Bigl|\log\frac{r_2}{B}\Bigr| .
\]
If $G_{\ne}$ has a cycle then $Z_B^*<\sqrt{A_2}<Z$.  If it is a forest both
are equalities.
\end{corollary}

\begin{proof}
The gauge lifts to $\widetilde G$, so $\widetilde G$ is balanced.  Lifting a
maximizing local table gives $-F_B^{\widetilde G}=-2F_B^G$, hence
$(Z_B^*)^2\le Z_B^*(\widetilde G)\le Z_{\widetilde G}$ by the Application.
The upper bound is Lemma~\ref{lem:gap-even}.  Averaging over wirings gives
$Z_B^*\le\sqrt{A_2}\le Z$.  Then $r_2\le Z$ and $B^2\le Zr_2$, which is the
displayed inequality.  If $G_{\ne}$ has a cycle, the trivial wiring gives a
strict lower bound by the Application, and crossing one edge of a cycle gives
a strict upper bound by Lemma~\ref{lem:gap-even}.  If $G_{\ne}$ is a forest,
every two-sheeted cover of it is two copies of the base, and the edges with
zero coupling contribute the factor one.
\end{proof}

The non-strict bounds also follow from Ruozzi's comparison of individual
covers and the Bethe lower bound~\cite[Thm.~4.1 and Cor.~4.2]{Ruo}.  The
proof above uses neither.

\paragraph{Omitting the adjustment.}
For attractive interactions and fixed pseudo-marginals that all lie on one
side of one half, Sudderth, Wainwright and Willsky~\cite[Thm.~1 and the
discussion after its proof]{SWW} show that adding a reparameterized
attractive edge cannot decrease the partition function.  Without the side
condition, and without the field adjustment of
Lemma~\ref{lem:gap-adjust}, a single step can reverse even when both
models have a unique positive BP fixed point.  We first record the tool that
identifies $Z_B^*$.

\begin{lemma}\label{lem:gap-contract}
Let a positive binary pair model have maximum degree at most three and
edge cross ratios $\operatorname{cr}_e\in(1/9,9)$.  Then it has exactly one positive BP
fixed point, and $Z_B^*$ is its Bethe value.
\end{lemma}

\begin{proof}
Write the messages as log-ratios.  The message from $e=ij$ to $j$ is
$x\mapsto\log\bigl((a e^x+b)/(ce^x+d)\bigr)$ applied to the cavity
log-ratio $x$ at $i$, where $a,b,c,d$ are the entries of $W_e$ in a suitable
order.  Its derivative is
$e^x(ad-bc)/\bigl((ae^x+b)(ce^x+d)\bigr)$.  Dividing numerator and
denominator by $e^x$ and using $ace^x+bde^{-x}\ge2\sqrt{abcd}$ gives
$|\cdot|\le|\sqrt{ad}-\sqrt{bc}|/(\sqrt{ad}+\sqrt{bc})
=|\sqrt{\operatorname{cr}_e}-1|/(\sqrt{\operatorname{cr}_e}+1)<1/2$.  The cavity log-ratio is a
constant plus at most two incoming messages.  So the update is a
contraction in the maximum norm and has a unique fixed point.  By
Lemma~\ref{lem:gap-interior} every maximizer of $-F_B$ is the family of beliefs
of a positive BP fixed point, hence of this one.
\end{proof}

\begin{example}[An unadjusted step that reverses]\label{ex:gap-unadjusted}
Take triangles $uac$ and $vbd$.  Let $H$ be their union with the edge $ab$,
and $G=H+uv$.  Let $\mu_u(+)=1/3$, $\mu_v(+)=2/3$ and let $\mu$ be uniform at
$a,b,c,d$.  Put $\xi_i=(\mathbf 1_{\sigma_i=+}-\mu_i(+))/\sqrt{\mu_i(+)\mu_i(-)}$,
so that $\mathbb E\xi_i=0$ and $\mathbb E\xi_i^2=1$.  Use the vertex weights
$\mu_i$ and the edge factors $F_{ij}=1+\vartheta_{ij}\xi_i\xi_j$ with
$\vartheta=1/3$ on the six triangle edges, $\vartheta_{ab}=1/576$ and
$\vartheta_{uv}=1/4$.

Every factor lies in $[1/2,3/2]$, and
$\det L_{ij}=\vartheta_{ij}(\xi_i(+)-\xi_i(-))(\xi_j(+)-\xi_j(-))>0$.  The
extremes are not attained on both diagonal entries and both off-diagonal
entries at once, so $1<\operatorname{cr}(F_{ij})<9$.  The model is therefore a finite
attractive Ising model on a simple graph.  We use the normalization
$Z=\sum_\sigma\prod_i\mu_i\prod L_{ij}$, which is $S_G(0)$ of
Section~\ref{sec:gap}, since the normalized factors of that section are
$F_{ij}$ themselves.
Since $\mathbb E_{\mu_j}F_{ij}(s,\cdot)=1$, constant messages form a
positive BP fixed point with beliefs $\mu_i$ and $\mu_i\otimes\mu_j\,F_{ij}$.
Its Bethe value is $1$: inserting these beliefs into $-F_B$, the entropy of
each edge table is $H(\mu_i)+H(\mu_j)-\mathbb E\log L_{ij}$, and everything
cancels.  The maximum degree is three, so by Lemma~\ref{lem:gap-contract}
$Z_B^*(G)=Z_B^*(H)=1$.

For the triangle $uac$ alone let $\gamma_u=\mathbb E\xi_u^3=1/\sqrt2$.
Expanding $\prod(1+\vartheta\xi\xi)$ and using vanishing first moments, unit
second moments and $\mathbb E\xi_a^3=\mathbb E\xi_c^3=0$,
\[
  Z_\triangle=1+\vartheta^3,\qquad
  \langle\xi_u\rangle=\frac{\gamma_u\vartheta^3}{1+\vartheta^3}=\frac1{28\sqrt2},\qquad
  \langle\xi_a\rangle=0,\qquad
  \langle\xi_u\xi_a\rangle=\frac{\vartheta+\vartheta^2}{1+\vartheta^3}=\frac37 .
\]
In the triangle $vbd$ only the sign of $\langle\xi_v\rangle$ changes.  Adding
$ab$ does not change the normalization, since $\langle\xi_a\rangle=0$, and
\[
  \langle\xi_u\xi_v\rangle_H=-\frac1{1568}+\frac1{576}\Bigl(\frac37\Bigr)^2
  =-\frac1{3136},\qquad
  \frac{Z_G}{Z_H}=1+\frac14\langle\xi_u\xi_v\rangle_H=1-\frac1{12544}<1 .
\]
The edge $uv$ is not a bridge.  With $y=0$ in the normalization of
Section~\ref{sec:gap}, removing $uv$ raises the sum although both Bethe
optima equal one.  The cause is the product of the opposite means at $u$
and $v$, which outweighs the positive covariance carried through $ab$.
\end{example}

The factor removed here is $F_{uv}$ itself, including the one-vertex parts it
carries in Ising form.  This is different from changing one coupling at
fixed Ising fields.  After the adjustment of Lemma~\ref{lem:gap-adjust} the
corresponding deletion term is positive by
Proposition~\ref{prop:gap-termsign}.  Clamping a variable and summing the two
optimized Bethe values also yields a monotone finite
sequence~\cite[Thms.~5 and~7]{WJ14}, and exact edge contractions are
monotone under bi-stability~\cite[Thm.~VII.2]{CCM}.  The existence of some
nonnegative telescoping sum is therefore not new.  The gap identity makes
the adjustment and the swap of a single edge explicit, once for each edge
outside the forest, for an arbitrary local table and arbitrary real fields.

\subsection{Fixed couplings and fixed fields}

\begin{lemma}[Pinning the exterior]\label{lem:gap-pin}
Let $V_0\subseteq V$ and fix fields $h^0$ on $V_0$.  For $R>0$ set
$h_i=h^0_i-\sum_{e=ij,\,j\notin V_0}J_e$ for $i\in V_0$ and $h_j=R$ for
$j\notin V_0$.  Let $c_R=\exp\bigl(R|V\setminus V_0|+\sum_{e\subseteq
V\setminus V_0}J_e\bigr)$ and let $G[V_0]$ carry the fields $h^0$.  Then
\[
   \lim_{R\to\infty}Z_G/c_R=Z_{G[V_0]},\qquad
   Z_B^*(G)/c_R\ \ge\ Z_B^*(G[V_0])\quad\text{for every }R .
\]
\end{lemma}

\begin{proof}
If all exterior spins are $+$, the field corrections cancel the edges
leaving $V_0$, and the weight is $c_R$ times the weight in $G[V_0]$.  Every
other configuration carries a factor $e^{-2R}$ times a bounded quantity,
and there are finitely many.  For the second claim, extend any local table
of $G[V_0]$ by point masses at $+$ outside $V_0$ and product tables on all
edges meeting the exterior.  The mean energy of an edge leaving $V_0$ is
$J_e\mathbb E\sigma_i$, which cancels its field correction; the exterior
contributes $\log c_R$; the added tables have zero entropy and zero mutual
information.  Boundary points of $\mathbb L$ are allowed here.
\end{proof}

A strict violation $Z<Z_B^*$ in the induced model thus persists for a large
but finite exterior field.

\begin{proof}[Proof of Proposition~\ref{prop:gap-fields}(1)]
If the model is balanced, the Application gives $Z\ge Z_B^*$ for every field.
Suppose it is not, and let $C$ be a shortest negative cycle of $G_{\ne}$.
In a simple graph $C$ has length at least three.  A chord would split $C$
into two shorter cycles whose sign product is the sign of $C$, so one of
them would be negative.  Hence $C$ is an induced cycle.  At zero field on
$C$ the even edge sets are $\emptyset$ and $C$, so with
$\zeta_C=2^{|C|}\prod_{e\in C}\cosh J_e$,
\[
   Z_C=\zeta_C\Bigl(1+\prod_{e\in C}\tanh J_e\Bigr)<\zeta_C\le Z_B^*(C).
\]
The last inequality uses the uniform vertex tables and
$\beta_e(s,t)=e^{J_est}/(4\cosh J_e)$, for which
$-F_B=\sum_{e\in C}\log(4\cosh J_e)-|C|\log2$.  Lemma~\ref{lem:gap-pin}
with $V_0=V(C)$ and $h^0=0$ gives fields with $Z_G<Z_B^*(G)$.  The couplings
are not changed.
\end{proof}

The exterior field can be made explicit.  Let
$k=|V\setminus V(C)|>0$, $J_{\rm out}=\sum_{e\notin C}|J_e|$ and
$\lambda=\prod_{e\in C}|\tanh J_e|$.  For a fixed configuration on $C$,
flipping a nonempty set of exterior spins multiplies the weight by at most
$e^{-2R+2J_{\rm out}}$.  Hence $Z_G/c_R<\zeta_C$ as soon as
\begin{equation}\label{eq:gap-pin}
   (2^k-1)\,e^{-2R+2J_{\rm out}}<\frac{\lambda}{1-\lambda}.
\end{equation}
The reverse bound $Z_C<Z_B^*(C)$ on a frustrated single cycle is due to
Weller~\cite[Sec.~6.3]{W15}; uniform cycles are analysed
in~\cite[Sec.~3]{WTJS}.  What is used here is that pinning reduces the
all-fields question for a simple graph to that cycle.

\begin{remark}\label{rem:gap-multigraph}
If parallel edges are allowed, fix only the signs of the couplings and
require $Z\ge Z_B^*$ for every choice of magnitudes and fields.  This is
again equivalent to balance.  Indeed, with all couplings off a negative
cycle $C$ set to zero, the displayed inequality for $Z_C$ applies, also when
$|C|=2$.  Restoring the other couplings with the prescribed signs and small
magnitudes keeps the strict inequality.  Here $Z$ is continuous, and
$\log Z_B^*$ is a supremum of affine functions of the couplings with slopes
of absolute value at most one, hence continuous.  At fixed magnitudes,
parallel edges behave differently (Appendix~\ref{app:gap-bundles}).
\end{remark}

\begin{proof}[Proof of Proposition~\ref{prop:gap-fields}(2)]
For every $\beta\in\mathbb L$ the functionals of $G$ and $H$ differ by
\[
  \textstyle\sum_{e\in E'}\bigl(\mathbb E_{\beta_e}[J_est]-I(\beta_e)\bigr)\le\varkappa,
\]
so
$Z_B^*(G)\le e^\varkappa Z_B^*(H)$.  The balancing signs of $H$ lift to
$\widetilde H$, and a local table of $H$ lifts to one of $\widetilde H$ with
twice the functional.  By the Application,
$Z_B^*(H)^2\le Z_B^*(\widetilde H)\le Z_{\widetilde H}$.  Hence
$Z_G/Z_B^*(G)\ge e^{-\varkappa}Z_G/\sqrt{Z_{\widetilde H}}$, which is the first
inequality.  Configuration by configuration, the weight of $G$ is at least
$e^{-\varkappa}$ times that of $H$, which gives the second.
\end{proof}

If $\widetilde H$ crosses a single edge $f$ of $H$, Lemma~\ref{lem:gap-swap}
with the factor $W_f$ and the endpoint table $U_f$ of $f$ in $H$, without
any adjustment, gives $Z_{\widetilde H}/Z_H^2=1-2\pi^0_f$ with
\[
  \pi^0_f=(1-\operatorname{cr}_f^{-1})U_f(-,-)U_f(+,+)-(\operatorname{cr}_f-1)U_f(-,+)U_f(+,-).
\]
Hence $Z_G\ge Z_B^*(G)$ whenever $\varkappa\le-\frac14\log(1-2\pi^0_f)$.  If $f$
lies on a cycle of $H_{\ne}$ then $\pi^0_f>0$ by Lemma~\ref{lem:gap-even}
after gauging.  The table $U_f$ is read from the quotient as in
Proposition~\ref{prop:gap-readout}.  Neither the global scale nor a new BP
solution is needed.  If $E'=\{uv\}$ is one negative edge, the middle term
of Proposition~\ref{prop:gap-fields}(2) has the exact numerator
$e^{-\varkappa}Z_G/Z_H=\Pr_H(\sigma_u\ne\sigma_v)+e^{-2\varkappa}\Pr_H(\sigma_u=\sigma_v)$.

\begin{example}[One coupling, two directions]\label{ex:gap-square}
Let $H$ be the square $1234$ with $\tanh J=1/2$ on its four edges and zero
field.  Let $G=H+24$ with $J_{24}=-\varkappa$ and $e^{-2\varkappa}=31/32$, so
$G=K_4-13$.  Crossing one edge of the square gives the eight-cycle, and by
the cycle formula
\[
  \frac{Z_{\widetilde H}}{Z_H^2}=\frac{1+2^{-8}}{(1+2^{-4})^2}=\frac{257}{289}
  <\Bigl(\frac{31}{32}\Bigr)^2 .
\]
Proposition~\ref{prop:gap-fields}(2) gives $Z_G>Z_B^*(G)$ at zero field.  On
the other hand the triangle $234$ is a negative cycle, with
$\tanh\varkappa=1/63$ and $\lambda=1/252$.  Take $V_0=\{2,3,4\}$, $h^0=0$ and
$R=5$, that is $h_2=h_4=-J$, $h_3=0$ and $h_1=5$.  Here $k=1$ and
$J_{\rm out}=2J$, and since $e^{2J}=3$,
$e^{-2R+2J_{\rm out}}=9e^{-10}<1/251=\lambda/(1-\lambda)$.  By
\eqref{eq:gap-pin} and Lemma~\ref{lem:gap-pin},
$Z_G/c_5<\zeta_C\le Z_B^*(G)/c_5$.  The couplings are the same in both cases.
Both inequalities are strict, so they persist under small changes of all
couplings and fields.
\end{example}

\subsection{Parallel factors}\label{app:gap-bundles}

Merging parallel edges into one edge with the summed coupling preserves
$Z$ but changes $Z_B^*$.  Consider a bundle of edges $e$ with nonzero
couplings $J_e$ between two vertices $u,v$.  Let
$\operatorname{sgn}_+(x)=1$ for $x\ge0$ and $-1$ otherwise, put
$\omega_e=4J_e\operatorname{sgn}_+(\sum_fJ_f)$ and $\omega=\sum_e\omega_e\ge0$,
and
\[
   D_*=e^{-\omega}-1-\sum_e\bigl(e^{-\omega_e}-1\bigr).
\]
For marginals $\mu_u,\mu_v$ let $\Phi_{\rm sep}(\mu_u,\mu_v)$ be the maximum
of $\sum_e\bigl(\mathbb E_{\beta_e}[J_est]-I(\beta_e)\bigr)$ over edge tables
$\beta_e$ with these marginals, chosen independently for each edge, and let
$\Phi_{\rm mrg}$ be the maximum of
$\mathbb E_{\beta}[(\sum_eJ_e)st]-I(\beta)$ over one such table.

\begin{lemma}\label{lem:gap-bundle}
$\Phi_{\rm mrg}\ge\Phi_{\rm sep}$ for all positive $\mu_u,\mu_v$ if and only if
$D_*\ge0$.  In that case, if the bundle has at least two edges, the
inequality is strict for all positive marginals.  If one marginal is a point
mass the two values are equal.
\end{lemma}

\begin{proof}
Flipping the spin at $v$ reverses all signs of the bundle and maps tables
bijectively, so we may assume $\sum J_e\ge0$, that is $\omega_e=4J_e$.  Use
the variables $x=(1+\sigma_u)/2$ and $x'=(1+\sigma_v)/2$, the probabilities
$p=\mu_u(+)$, $p'=\mu_v(+)$ and the independent table $P_0$.  For a table
$P$ with these marginals let $t=P(+,+)$.  Since
$\sigma_u\sigma_v=4xx'-2x-2x'+1$,
\[
   \mathbb E_P[J\sigma_u\sigma_v]-I(P)
   =J(1-2p)(1-2p')+4J(t-pp')-\operatorname{KL}(P\|P_0).
\]
Let $P(t)$ be the table with parameter $t$ and
$g(x)=\max_t\{x(t-pp')-\operatorname{KL}(P(t)\|P_0)\}$.  The first term is
linear in $J$, so
\[
   \Phi_{\rm mrg}-\Phi_{\rm sep}=g(\omega)-\sum_eg(\omega_e).
\]
As in the proof of Lemma~\ref{lem:gap-interior},
$\frac{d}{dt}\operatorname{KL}(P(t)\|P_0)=\log\operatorname{cr}(P(t))$.  So the maximizer
$t(x)$ is the table with cross ratio $e^x$.  Hence
$g(0)=g'(0)=0$ and $g'(x)=t(x)-pp'$.  Differentiating $\log\operatorname{cr}(P(t(x)))=x$
gives
\[
   g''(x)=t'(x)=\Bigl(\sum_{s,s'}P(s,s')^{-1}\Bigr)^{-1}>0,\qquad
   \bigl|(\log g'')'(x)\bigr|
   =\frac{|\sum\epsilon(s,s')P(s,s')^{-2}|}{(\sum P(s,s')^{-1})^2}<1 .
\]
Thus $e^xg''(x)$ is strictly increasing.

Let $y_+=\max(y,0)$ and
\[
  W(x)=\begin{cases}
     (\omega-x)_+-\sum_{\omega_e>0}(\omega_e-x)_+, & x\ge0,\\
     -\sum_{\omega_e<0}(x-\omega_e)_+, & x<0.
  \end{cases}
\]
Taylor's formula with integral remainder at $0$, applied to $g$ and to
$e^{-x}$, and $\omega=\sum\omega_e$ give
\begin{equation}\label{eq:gap-bundle}
   g(\omega)-\sum_eg(\omega_e)=\int_{\mathbb R}W(x)g''(x)\,dx,\qquad
   D_*=\int_{\mathbb R}W(x)e^{-x}\,dx .
\end{equation}
$W$ is continuous with bounded support and $W\le0$ for $x<0$.  If some
$\omega_e>\omega$ then $W\le0$ everywhere and $W\not\equiv0$, so $D_*<0$.
Otherwise $W$ is concave on $[0,\omega]$, $W(0)=\sum_{\omega_e<0}\omega_e\le0$,
$W(\omega)=0$ and $W=0$ beyond $\omega$.  So there is $c\in[0,\omega]$ with
$W\le0$ on $(-\infty,c)$ and $W\ge0$ on $(c,\infty)$.  Since $e^xg''(x)$ is
increasing,
\[
  \int Wg''-e^cg''(c)\int We^{-x}
  =\int W(x)e^{-x}\bigl(e^xg''(x)-e^cg''(c)\bigr)dx\ \ge\ 0,
\]
with strict inequality if $W\not\equiv0$.  This proves sufficiency.  If the
bundle has at least two edges then $W\not\equiv0$: with a negative edge
$W<0$ somewhere on $x<0$, and with only positive edges $W>0$ on
$(\max\omega_e,\omega)$.  If one marginal is a point mass, each table is the
product table, and both values equal $(\sum J_e)(1-2p)(1-2p')$.

For necessity let $p=\delta$, $p'=1-\delta$ and $r=p-t$.  The equation for
the cross ratio is $r=e^{-x}(\delta-r)^2/(1-2\delta+r)$.  Uniformly for $x$
in a compact interval, $r=O(\delta^2)$ and $r/\delta^2\to e^{-x}$.  The cells
are $\delta-r,r,1-2\delta+r,\delta-r$, so likewise $g''(x)/\delta^2\to
e^{-x}$ uniformly.  Dividing \eqref{eq:gap-bundle} by $\delta^2$, the left
side tends to $D_*$.  If $D_*<0$ the merged value is smaller for small
$\delta$.
\end{proof}

A bundle whose nonzero couplings sum to zero has $\omega=0$ and
$\sum_ee^{-\omega_e}>\#\{e\}$, so $D_*<0$.  Call the \emph{merged model} the
one in which each bundle is replaced by one edge with the summed coupling.

\begin{proposition}\label{prop:gap-merged}
Fix the couplings of a loopless multigraph $G$.
\begin{enumerate}
\item If $Z\ge Z_B^*$ for every choice of finite real fields, every bundle
  satisfies $D_*\ge0$.
\item If the nonzero couplings of the merged model are balanced and every
  bundle satisfies $D_*\ge0$, then $Z\ge Z_B^*$ for every field, with
  equality if and only if $G_{\ne}$ is a forest.
\end{enumerate}
\end{proposition}

\begin{proof}
(1) Suppose a bundle between $u$ and $v$ has $D_*<0$.  By
Lemma~\ref{lem:gap-bundle} there are positive $\mu_u,\mu_v$ with
$\Phi_{\rm sep}>\Phi_{\rm mrg}$.  The merged optimal table at these marginals
is positive and has the cross ratio of the merged factor, so it is obtained
from that factor by positive row and column scalings.  Hence it is the Gibbs
table of the two-vertex model for suitable finite fields $h^0_u,h^0_v$; undo
the orientation if it was reversed.  On one edge with two vertices the Bethe
functional at the Gibbs marginals equals $\log Z$.  The unmerged model on
$\{u,v\}$ has the same $Z$ and, at the same vertex marginals, a strictly
larger functional.  So its $Z_B^*$ exceeds its $Z$.  The induced model of
$G$ on $\{u,v\}$ is this bundle, and Lemma~\ref{lem:gap-pin} transfers the
violation to $G$.

(2) By Lemma~\ref{lem:gap-interior} the maximum of $-F_B$ for $G$ is
attained at positive vertex marginals.  There the bundles can be optimized
independently and merged one by one by Lemma~\ref{lem:gap-bundle}, so
$Z_B^*(G)\le Z_B^*(G_{\rm mrg})$.  The merged model is balanced, so
$Z_B^*(G_{\rm mrg})\le Z_{G_{\rm mrg}}=Z_G$ by the Application.  If some bundle
has two nonzero edges, the first inequality is strict at the interior
maximizer, and $G_{\ne}$ contains a cycle of length two.  Otherwise
$G_{\ne}$ coincides with the nonzero part of the merged model, and the
equality case of the Application applies.
\end{proof}

For example, let one bundle have $e^{-4J_e}=1/2,1/2,a$ with $1<a<4$.  There
are two positive couplings and one negative, the sum is positive and
$D_*=1-3a/4$.  On two vertices the all-fields lower bound therefore holds if
and only if $a\le4/3$, and for $a=4/3$ it is strict at every finite field.
Such bundles may replace the edges of any attractive simple graph.  Before
merging, the bundle contains negative cycles of length two, so by
Proposition~\ref{prop:gap-termsign} some deletion term is negative for every
choice in the gap identity.  The total is nevertheless nonnegative.

Proposition~\ref{prop:gap-merged}(2) assumes that the merged model is
balanced.  Without this, the bundle conditions do not settle the all-fields
question: if every bundle has a single edge then $D_*=0$ always, and the
negative cycles of Proposition~\ref{prop:gap-fields}(1) are the obstruction.

\clearpage
\phantomsection

\end{document}